\pdfoutput=1
\documentclass[10pt,a4paper]{article}
\usepackage[hmargin=18.5mm,vmargin=19mm,headheight=13pt,footskip=24pt]{geometry}
\usepackage[T1]{fontenc}
\usepackage{lmodern}
\ifdefined\pdfglyphtounicode
\InputIfFileExists{glyphtounicode-cmex.tex}{}{}
\pdfglyphtounicode{vextendsingle}{007C}
\pdfglyphtounicode{vextenddouble}{2016}
\fi

\usepackage{microtype}
\usepackage{amsmath,amssymb,amsthm,mathtools,mathrsfs}
\usepackage{booktabs,array,enumitem,longtable,tabularx}
\usepackage{needspace,xurl}
\usepackage[dvipsnames]{xcolor}
\usepackage{hyperref}
\hypersetup{
	pdftitle={Collective Dynamics of Packaging Systems: Foundations, Prediction, and Macroscopic Limits},
	pdfauthor={Rongchao Ma},
	pdfsubject={Foundations of collective dynamical packaging systems, structural admission, prediction and macroscopic limits},
	pdfkeywords={packaging systems, collective dynamical packaging systems, structural admission, observation, exact reduction, prediction, macroscopic limits, recovery},
	bookmarksopen=false,
	bookmarksnumbered=true,
	bookmarksdepth=3,
	colorlinks=true,
	linkcolor=blue,
	citecolor=blue,
	urlcolor=blue,
}
\setlist{nosep,leftmargin=*}
\makeatletter
\renewcommand\subsection{\@startsection{subsection}{2}{\z@}%
	{-2.6ex \@plus -.7ex \@minus -.2ex}{1.1ex \@plus .2ex}%
	{\normalfont\large\bfseries}}
\renewcommand\subsubsection{\@startsection{subsubsection}{3}{\z@}%
	{-2.1ex \@plus -.5ex \@minus -.2ex}{.85ex \@plus .15ex}%
	{\normalfont\normalsize\bfseries}}
\makeatother
\AtBeginDocument{%
	\setlength{\abovedisplayskip}{4.5pt plus 2pt minus 2pt}%
	\setlength{\belowdisplayskip}{4.5pt plus 2pt minus 2pt}%
	\setlength{\abovedisplayshortskip}{2pt plus 2pt}%
	\setlength{\belowdisplayshortskip}{3pt plus 2pt minus 1pt}%
	\setlength{\jot}{2pt}%
	\setlength{\topsep}{4pt plus 2pt minus 1pt}}

\numberwithin{equation}{section}
\newtheorem{theorem}{Theorem}[section]
\newtheorem{proposition}[theorem]{Proposition}
\newtheorem{lemma}[theorem]{Lemma}
\newtheorem{corollary}[theorem]{Corollary}

\theoremstyle{definition}
\newtheorem{definition}[theorem]{Definition}
\newtheorem{example}[theorem]{Example}

\theoremstyle{remark}
\newtheorem{remark}[theorem]{Remark}

\newcommand{\cK}{\mathcal K}
\newcommand{\cJ}{\mathcal J}
\newcommand{\Prob}{\mathbb P}
\newcommand{\Ex}{\mathbb E}
\newcommand{\Var}{\operatorname{Var}}
\newcommand{\one}{\mathbf 1}
\newcommand{\calL}{\mathcal L}

\title{\vspace*{19mm}\LARGE\bfseries
	Collective Dynamics of Packaging Systems:\\[6pt]
	\normalfont\Large Foundations, Prediction, and Macroscopic Limits}

\author{Rongchao Ma\\
	\textit{Department of Physics, University of Alberta}\\
	\textit{Edmonton, Alberta, Canada}}

\date{}

\theoremstyle{plain}
\newtheorem{assemblytheorem}{Theorem}

\newtheorem{assemblycorollary}[assemblytheorem]{Corollary}
\theoremstyle{remark}

\makeatletter
\newcommand{\outersectionlevels}{%
	\def\toclevel@section{0}\def\toclevel@subsection{1}%
	\def\toclevel@subsubsection{2}}
\makeatother

\makeatletter
\def\ps@partheads{%
	\def\@oddhead{\normalfont\small\itshape\rightmark\hfil}%
	\let\@evenhead\@oddhead
	\def\@oddfoot{\hfil\normalfont\thepage\hfil}%
	\let\@evenfoot\@oddfoot
	\let\sectionmark\@gobble\let\subsectionmark\@gobble}
\makeatother
\newcommand{\startpart}[2]{%
	\clearpage\pagestyle{partheads}%
	\ifnum\value{part}=2\addtocontents{toc}{\protect\newpage\protect\linespread{0.99}\protect\selectfont}\fi
	\ifnum\value{part}=5\addtocontents{toc}{\protect\newpage\protect\linespread{0.94}\protect\selectfont}\fi
	\part{#1}\label{#2}%
	\markright{Part \thepart\quad #1}\thispagestyle{plain}}

\renewenvironment{abstract}
{\begin{quotation}\normalsize\linespread{1.10}\selectfont
		\begin{center}\large\bfseries Abstract\end{center}\noindent}
	{\end{quotation}}

\begin{document}
	\maketitle

	\begin{abstract}
		We develop a mathematical framework for the collective dynamics of
		packaging systems. We ask what information about individual packages,
		their interactions and the rules of assembly suffices to predict how a
		collective observation evolves. Even at fixed size, the observation
		can evolve autonomously in each assembly while its law varies among
		assemblies that agree on the retained data.

		The admission relation specifies which package states can occur
		together. For any finite list of Markov generators on a common finite
		state space, we construct assemblies in which changing admission alone
		selects the observed generator. The inputs, interfaces, proposed
		updates and observation rule remain fixed. Every assignment to a
		proper subset of the inputs has the same number of admitted
		completions in all assemblies. For growing populations, we show that
		admission can likewise select among the flows of any finite list of
		Lipschitz vector fields preserving a common probability simplex.

		For a finite admission relation, we characterize when a reduced
		observation of the rest of an assembly leaves the optimal uniform
		prediction error unchanged for every admissible marked replacement of
		a given part. For finite continuous-time Markov chains with
		observations in a common compact subset of Euclidean space, we give a
		necessary and sufficient generator test for convergence to a
		prescribed Lipschitz flow, uniformly over admitted starts on bounded
		time intervals. The test uses approximations of the observation and
		its squared norm.

		Under additional hypotheses we study fluctuations, stationary
		selection, critical dynamics, transport, recovery and control. In a
		finite group model we count the conserved labels compatible with local
		readings. In a phase-locking model we recover pair and triple weights
		from the labelled response to changes in frequency.
	\end{abstract}

	\medskip
	\begin{quotation}
		\small
		\noindent\textbf{Keywords.}
		Packaging systems, collective dynamical packaging systems,
		structural admission, observation, exact reduction, prediction,
		macroscopic limits, recovery.
	\end{quotation}

	\clearpage
	\pdfbookmark[0]{Contents}{contentsroot}
	\begingroup\small\linespread{1.14}\selectfont
	\tableofcontents
	\endgroup
	
	\clearpage
	\begingroup
	\outersectionlevels
	\linespread{1.11}\selectfont
	\setlength{\parskip}{2.5pt plus 1pt}

	\section{Introduction}
	\label{sec:collective-intro}

	How do the rules for assembling packages and updating their states
	shape the collective dynamics of a packaging system? A proposed change
	to one package may depend only on its own state, yet whether that
	change is allowed can depend on the entire assembly.

	In this paper we develop a framework for comparing collective dynamics
	across packaging systems. Within an assembly, \emph{autonomy} means
	that the microscopic law induces a single evolution law for the
	observation, valid for every initial state. Across assemblies,
	\emph{determination} means that agreement on the retained data implies
	agreement of the observed laws.

	In Definition~\ref{def:system} we specify a \emph{collective dynamical
	packaging system} by giving a family of microscopic systems, their
	interactions, observations, scaling, initial data and tests of
	agreement. The microscopic laws may describe possible transitions,
	deterministic evolution or transition probabilities. The comparison
	may concern a fixed size or, under further hypotheses, a limit as the
	system grows.

	For example, consider an assembly in which each input package has
	a visible activity state and an auxiliary label. At rate one each
	package proposes to switch between active and inactive and to
	update its label. The proposal
	takes effect if the resulting configuration is admitted. Fix the
	states of any subset of the inputs, leaving at least one unspecified.
	Two assemblies with the same inputs, proposals and observation rule
	can agree on the \emph{number} of ways to complete every such assignment
	and differ in \emph{which} complete configurations they admit.

	In the example following Corollary~\ref{cor:formation-flows}, one
	assembly accepts only activations and the other only deactivations.
	The active fraction evolves autonomously in each, yet the common
	completion counts do not determine its law. If the initial fractions
	converge to the same value in $(0,1)$, the limiting active fraction
	rises in one assembly and falls in the other.

	\subsection{How packaged structure shapes collective dynamics}

	Paper~I~\cite[Definitions~2.5 and~2.13]{MaPackaging} assigns each
	package carrier an interior, a set of local candidates and a selected
	family. It distinguishes the resulting structure from its realization
	in a given context. In Paper~II~\cite[Definition~2.3]{MaStructural},
	interfaces test agreement of observations in an assembly. Admission
	specifies which tuples of input and output states are allowed.
	Different admission relations can satisfy the
	same interface tests. Paper~III~\cite[Definitions~2.22 and~2.35]{MaDynamical} introduces temporal laws, allows the structure
	itself to evolve and defines collective dynamical families with
	specified observations and comparison tests. We use these data to ask
	which changes in the way packages are formed, coupled or observed alter
	a collective law. Admission provides a first test.

	\paragraph{A formation with no internal units.}
	The effect of admission can already be seen with two packages and
	a single update. Let $A$ be a set with at least two elements.
	Take two realized input packages with empty interiors. For each,
	both the candidate set and the selected family are $A$. Choose
	for each input a context with one formation datum realizing this
	one-carrier structure. Use constant maps to a common singleton
	interface and suppress the unique prospective output state.
	For any involution $f:A\to A$, including the identity, admit exactly
	\[
	X_f=\{(u,v)\in A^2:v=f(u)\}.
	\]
	Every state of either input has exactly one completion. In every
	assembly, swap the two states at each step and observe the first
	coordinate, so $S(u,v)=(v,u)$ and $M(u,v)=u$. Since $f^2=\mathrm{id}$,
	the swap preserves $X_f$. The unique admitted state with initial
	reading $u$ is $(u,f(u))$, and the reading at step $k$ is
	\[
	M(S^k(u,f(u)))=f^k(u).
	\]
	Use the identity clock and allow every admitted start. Compare
	assemblies at equal steps from the same initial reading. If $f$ is the identity, the reading stays
	constant. If $f$ exchanges two values, a reading that starts at
	either one alternates between them.

	Thus the same update on whole packages gives different observed
	dynamics. A record that predicts the next reading at $u$ must
	distinguish involutions that differ at $u$
	(Definition~\ref{def:determination}). The incidence graph cannot
	do so, since neither package has internal units.

	A related question arises in models of higher-order
	interactions~\cite{BattistonEtAl2020,BattistonEtAl2026}.
	Different groupings can give the same number of joint occurrences
	for every pair of units~\cite{LaRockLambiotte2025}.
	Cozzo~\cite[Example~2]{Cozzo2026} gives two such groupings with
	different nonlinear update rates. A graph model can encode the
	grouping in its update functions~\cite{PeixotoEtAl2026,RommensEtAl2026}.
	What the graph predicts therefore depends on which functions the
	observer knows.

	Graphs, hypergraphs, join trees and lattices are optional in
	Definition~\ref{def:system}. Each can serve a specific purpose.
	For example, if the sets of coordinates form a cover admitting a
	join tree, nonempty local relations with identical projections on
	overlaps are the projections of a single global
	relation~\cite[Theorem~3.4]{BeeriEtAl1983}. A lattice can supply a
	spatial scale for particle transport~\cite{KipnisLandim1999}.

	\Needspace{32\baselineskip}
	\subsection{Four results on structural admission, prediction and limits}
	\label{sec:domains}

	\emph{Which observed laws can admission select?}
	In Theorem~\ref{thm:formation-choice} we realize any finite list of
	Markov generators on a common finite state space by varying admission
	alone. The input interiors are disjoint and all proper completion
	tables agree. For two or more pairwise distinct generators the full
	admission relation distinguishes them. The observed generator then has
	collective order equal to the number of inputs on this class
	(Corollary~\ref{cor:foundational-noncollapse}).

	\emph{Can this ambiguity persist as the population grows?}
	Given any finite list of Lipschitz vector fields preserving a common
	probability simplex, we construct growing populations for which
	admission selects the limiting flow
	(Corollary~\ref{cor:formation-flows}). The empirical distributions
	converge uniformly in probability on bounded time intervals when their
	initial values converge in probability.

	\emph{When does observing the rest of an assembly help?}
	For a finite admission relation, consider marked replacements of
	one part that leave its exterior fixed.
	Theorem~\ref{thm:exterior-information} gives two conditions that
	together characterize when observing the reduced exterior leaves
	the optimal uniform prediction error unchanged for every such
	admissible replacement.

	\emph{When does an observation approach a deterministic flow?}
	For finite continuous-time Markov chains observed in a common compact
	subset of Euclidean space, Theorem~\ref{thm:uniform-law} gives a
	necessary and sufficient generator test for convergence to a prescribed
	Lipschitz flow. The expected supremum of the distance to the trajectory
	from the initial reading must vanish on each bounded time interval,
	uniformly over admitted starts. For the paired carriers of
	Section~\ref{sec:paired-limit} this holds despite failure of exact
	autonomy at every even size $N\ge4$.

	\subsection{Relation to existing mathematical theory}
	\label{sec:existing-theory}

	For a finite discrete-time Markov chain, strong lumpability requires
	states with the same reading to have equal transition probabilities
	into each observation block~\cite[Theorem~6.3.2]{KemenySnell1976}.
	Probabilistic bisimulation uses a similar comparison~\cite{LarsenSkou1991,BaierEtAl2000}.
	In continuous time one compares total rates into each other block.
	In Theorem~\ref{thm:formation-choice}, admission selects which proposals
	contribute to those rates. Across assemblies with fixed observations
	and clock, a record $U$ determines the autonomous law exactly when
	that law is constant on each fiber of $U$ (Proposition~\ref{prop:determination}).

	Related tests compare acceptance probabilities for finite words in
	probabilistic automata~\cite{Tzeng1992} and predictions of observations
	under specified actions in predictive representations of
	state~\cite{LittmanEtAl2001}. Agreement on all observation sequences need
	not imply bisimulation~\cite[Theorem~6, extended version]{BianAbate2017}.
	In Example~\ref{ex:trace}, grouping states by their predictions
	fails to yield an autonomous Markov chain.

	Theorem~\ref{thm:exterior-information} connects constraint satisfaction
	with optimal recovery. Freuder's substitutability test~\cite{Freuder1991}
	identifies replacements that preserve every feasible completion.
	For each record, the optimal worst-case error is the radius of the
	set of compatible targets. The supremum over records is the
	radius of information~\cite{Donoho1994,Traub1988}.
	Here the targets are probability distributions and the distance is
	total variation. Observing the exterior can both narrow the set of
	possible targets and enlarge the set of admissible predictions.

	Classical estimates for approximating jump processes by ordinary
	differential equations~\cite{Kurtz1970,DarlingNorris2008} underlie
	Corollary~\ref{cor:formation-flows}. A drift error that changes sign
	rapidly can cancel upon integration even when its absolute value
	has a large integral. Theorem~\ref{thm:uniform-law} applies the
	generator to corrected versions of the observation and its squared
	norm. To prove necessity, we use the resolvent of the transition
	semigroup~\cite{EthierKurtz1986} to construct the corrections from
	trajectory convergence.

	\subsection{Organization of the paper}
	\label{sec:organization}

	In Part~\ref{part:foundations} we recall the definitions needed from
	Papers~I--III, formulate the six clauses of a collective dynamical
	packaging system (Definition~\ref{def:system}) and prove the four
	results of Section~\ref{sec:domains}.
	Parts~\ref{part:assembly}--\ref{part:inference} use these clauses to
	compare specific assemblies. Some comparisons depend on how packages
	are formed. Others use only the resulting state space, law and
	observations.

	Part~\ref{part:assembly} asks when local reductions preserve the
	admitted states and transitions of an assembly. Its controlled
	experiments (Section~\ref{sec:experiments}) lead to the prediction
	problem in Part~\ref{part:inference}. The reset models of
	Section~\ref{sec:paired-limit} have equal drifts but different
	variances. Part~\ref{part:limits} relates fluctuations to shared
	updates using density-dependent chains~\cite{Kurtz1978} and martingale
	convergence~\cite[Theorem~2.1]{Whitt2007}. Part~\ref{part:selection}
	asks which quantities shared updates conserve and which phases the
	dynamics select. Part~\ref{part:critical} uses the counting argument of
	Section~\ref{sec:stationary-selection} to relate admission constraints
	to equilibrium fluctuations and switching
	(Section~\ref{sec:equilibrium}).

	Part~\ref{part:transport} studies marked currents and recovers carrier
	weights from phase response, complementing time-series
	reconstruction~\cite{MaliziaEtAl2024,DelabaysEtAl2025}.
	Part~\ref{part:recovery} compares assemblies after a shock. Direct
	repair (Proposition~\ref{prop:repaircontrol}) is rate-limited as in
	population replacement~\cite{AlmeidaEtAl2020}.
	Part~\ref{part:inference} studies how observations of an assembly guide
	experiments and controls, including in partially observed Markov
	decision processes~\cite{XiongEtAl2022}. Section~\ref{sec:synthesis}
	compares the information these tasks require.
	\endgroup
	
	\startpart{Foundations of collective dynamical packaging systems}{part:foundations}
	\section{Packaged structure and collective laws}
	\label{sec:prediction-inference}
	
	A packaged structure records the carriers, the units incident to each,
	the local candidate spaces and the selected families. We recall how
	Papers~I--III connect these data to microscopic states and their
	evolution. Definition~\ref{def:system} specifies how to compare
	collective observations. Additional hypotheses define specializations
	(Definition~\ref{def:specialization}).
	\subsection{Axioms and morphisms of collective dynamical packaging systems}
	\label{sec:interaction}
	
	Time is microscopic unless a rescaling is specified. The table lists
	notation used across sections. Symbols used for a single model are local to it.
	
	\par\smallskip
	\begingroup\small
	\noindent\begin{tabularx}{\linewidth}{@{}l>{\raggedright\arraybackslash}X@{}}
		\toprule
		Symbol & Meaning and scope\\
		\midrule
		$\mathfrak P_N,\ \mathbb P_N$ & Packaged structure and realized base, respectively.
		The latter retains the formation datum and its context.\\
		$\mathsf L(K),\ \mathsf R(K)$ & Candidate space and selected family of a package.\\
		$\mathcal M_\alpha$ & Operational admission relation for formation $\alpha$ in a structural presentation.\\
		$V_N,\ \cK_N,\ I_{K,N}$ & Internal units, selected carriers and the units incident to carrier $K$.\\
		$X_N$ & Admitted states of the system, with structural data included when they evolve.\\
		$A_{v,N},\ X_K$ & In coordinate models, state space at unit $v$ and selected local tuples at $K$.\\
		$\cJ_N,\ S_N(J)$ & Interaction indices and support of interaction $J$. Several channels may act on the same support.\\
		$P,\ Q,\ \mu$ & A transition kernel, a generator and a law. On finite sets, laws act on the left and functions on the right.\\
		$M_N,\ m,\ m_*\mu$ & Collective observation, a reduction map and the image law under that map.\\
		$U,\ B,\ E_U$ & Retained descriptor, prediction target and equality of descriptor values.\\
		\bottomrule
	\end{tabularx}
	\par\endgroup\smallskip
	\noindent At fixed size we often omit $N$. We write $\one$ for the
	constant one and $\one_A$ for the indicator of $A$. For probability
	laws $\|\mu-\nu\|_{\rm TV}=\sup_A|\mu(A)-\nu(A)|$, with the supremum
	over measurable sets. On a finite set this is half the $\ell^1$
	distance. Logarithms are natural unless a base is shown, and
	$0\log 0=0$ in entropy formulas. The arrow $\Rightarrow$ between
	random elements denotes convergence in law in the specified space.
	
	\subsubsection{Admission, observation and interaction}
	
	An admitted state may be a selected package state, an assignment of
	states to the occurrences of a formation, or a configuration carrying
	further dynamical variables. The coupling specifies this interpretation.
	When an operational relation is retained, each transition must respect
	the required admission conditions. When the structure evolves, the law
	must also specify how the source and target structures are related.
	
	For a trajectory $x_i$ at index $i$, a clock $\tau_i$, a collective
	observation $M_i$ and a comparison map $j_i$ into a common space,
	the path compared across systems is
	\[
	t\longmapsto j_i\bigl(M_i(x_i(\tau_i(t)))\bigr).
	\]
	A relational law specifies possible paths, a deterministic law
	specifies a path for each initial state, and a stochastic law with
	an initialization specifies a distribution on paths. In each case
	the description of interactions depends on which parts of the
	system a change can read or affect.
	
	\begin{definition}[Interaction supports; compare {\cite[Definition~2.23]{MaDynamical}}]\label{def:interaction-assignment}
		\textup{(i)}~A marked interaction assignment specifies indices
		$\cJ_N$ and, for each $J$, the data read and changed by that
		interaction and their relation to the packaging system. In a unit
		representation, the support map $S_N:\cJ_N\to 2^{V_N}$ records the
		specified unit supports.\par
		\noindent\textup{(ii)}~A \emph{carrier-supported} assignment in
		this representation has a map $\iota_N:\cJ_N\to\cK_N$ with
		$S_N(J)=I_{\iota_N(J),N}$.\par
		\noindent\textup{(iii)}~An \emph{auxiliary} interaction has its
		own specified provenance. Any relation to observations generated
		by incidence must be supplied.
	\end{definition}
	
	\begin{remark}[Interactions and observations]
		An observation site need not be the support of an interaction.
		A single support may carry several distinct marks and transition
		laws. Transferring a reconstruction bound from observation sites
		to interactions requires a relation between the two families.
	\end{remark}
	
	\subsubsection{Axioms of a collective dynamical packaging system}
	\label{subsec:microscopic-data}
	\label{sec:axioms}
	
	We first recall the microscopic objects of Papers~I--III used in CD1.
	Work with sets in a fixed universe, allowing an ambient universe for
	collections of structures. All state spaces, indexing sets and families
	of tests under consideration are small in the chosen setting.
	
	\paragraph{Packaged outputs and realized bases \cite[Section~2]{MaPackaging}.}
	A packaged output in a structural domain $\mathscr C$ is a tuple
	\[
	\mathfrak P=(\mathcal K,V,\triangleleft,\mathsf L,\mathsf R),\qquad
	\mathcal K\subseteq\mathscr C,\quad
	\triangleleft\ \subseteq V\times\mathcal K,\quad
	\mathsf R(K)\subseteq\mathsf L(K)\quad(K\in\mathcal K).
	\]
	Here $\mathcal K$ is the carrier set, $V$ the set of internal units,
	$I_K=\{v:v\triangleleft K\}$ the interior, $\mathsf L(K)$ the local
	candidate set and $\mathsf R(K)$ its selected family. Repeated or empty
	interiors are allowed. The sets $V$ and $\mathsf L(K)$ are small.
	A context $\Xi$ specifies the domain $\mathscr C_\Xi$, permitted carriers
	$\operatorname{Car}_\Xi\subseteq\mathscr C_\Xi$, a set of formation data
	$\operatorname{Form}_\Xi$ and a relation
	\[
	\mathsf J_\Xi\subseteq\operatorname{Form}_\Xi\times\mathbf{PkgDat}_\Xi,
	\]
	where $\mathbf{PkgDat}_\Xi$ consists of the outputs in that domain with
	$\mathcal K\subseteq\operatorname{Car}_\Xi$.
	A realized base $\mathbb P=(\Xi,P,\mathfrak P)$ requires
	$(P,\mathfrak P)\in\mathsf J_\Xi$, written
	$\Xi\vdash P\rightsquigarrow\mathfrak P$. The relation may be partial
	or multivalued. An output alone suffices when the assertion uses only
	the five output data with their ambient type.
	
	\paragraph{Structural assemblies \cite[Section~2]{MaStructural}.}
	When an assembly is retained, fix a nonempty indexed family of realized
	bases. Give a partially ordered set of observation sites with candidate
	sets $\mathsf L(U)$ and maps $r_{V,U}:\mathsf L(V)\to\mathsf L(U)$ for
	$U\le V$. In a coherent presentation $r_{U,U}=\mathrm{id}$ and
	$r_{W,U}=r_{V,U}r_{W,V}$ for $U\le V\le W$. Each formation type has a
	selected family. An original type inherits both sets from its carrier,
	with occurrences distinguished as needed. A prospective output has its
	own declared sets. For each signature $\alpha:(K_1,\ldots,K_n)\to K$,
	$n\ge1$, compare specified pairs of positions by equality of their
	restrictions to specified common lower sites. Write
	$\operatorname{Match}_\alpha$ for the tuples passing these tests.
	Coherence requires
	\[
	\mathcal M_\alpha\subseteq\operatorname{Match}_\alpha
	\subseteq\Bigl(\prod_{k=1}^n\mathsf R(K_k)\Bigr)\times\mathsf R(K).
	\]
	Membership in $\mathcal M_\alpha$ is operational admission. A claim of
	native realization of the output also requires its judgment in a context.
	For a composite formation, retain witnesses at intermediate occurrences
	or specify the projection that forgets them.
	
	\paragraph{Microscopic evolution \cite[Definition~2.22]{MaDynamical}.}
	Write $\mathbf D=(\mathbb P,X,\mathcal T,\mathcal C)$, with the output
	substituted for $\mathbb P$ in an output-level assertion. The nonempty
	state set $X$ carries the structure needed by its temporal law
	$\mathcal T$. We use the following conventions.
	\begin{itemize}
		\item A relation $R\subseteq X^2$ gives the possible steps.
		A deterministic time action on a time monoid satisfies
		$S_0=\mathrm{id}$ and $S_{s+t}=S_s S_t$.
		\item On a measurable space a Markov kernel gives a discrete step.
		A Markov semigroup satisfies $P_0=I$ and $P_{s+t}=P_s P_t$ on bounded
		measurable functions. A finite conservative generator has
		$Q(x,z)\ge0$ for $z\ne x$, $Q\one=0$ and $P_t=\exp(tQ)$.
		\item A control or schedule specifies the available laws, permissible
		choices and their order of application. In a finite experiment
		$K_{a\ell}(x,z)$ is the joint probability of outcome $\ell$ and
		successor $z$ under action $a$, with $\sum_\ell K_{a\ell}\one=\one$.
	\end{itemize}
	The coupling $\mathcal C$ declares which of the following data are
	retained and the equations they satisfy. State interpretation specifies
	the maps or relations linking $X$ to native sorts, tuples or coordinates.
	Observation charts specify their sites and provenance, with chart maps
	$p_U$ satisfying $p_U=r_{V,U}p_V$ on comparable sites and coherent
	restrictions as above. Interactions specify occurrences, supports,
	channel laws and composition as in Definition~\ref{def:interaction-assignment}
	and CD2. Structural coupling specifies which admission conditions
	hold along the evolution. For changing structure use a disjoint union
	$\coprod_s X_s$ with a base at each configuration $s$, allowed transitions
	between configurations, identifications of persistent units and the
	required transports of observations. An uncoupled law may omit these
	enrichments. Any retained identification or preservation requirement
	must hold on its stated domain.
	
	\begin{definition}[Collective dynamical packaging systems (CD1--CD6)]
		\label{def:system}
		A collective dynamical packaging system is a presentation
		$\mathfrak C=(\mathcal D,\mathcal J,\mathcal M,\mathcal S,\mathcal I,\mathcal B)$
		satisfying the following clauses. Write $i=(N,\lambda)$ for the index,
		where $N$ ranges over an unbounded $\mathcal N\subseteq\mathbb N$
		and $\lambda$ ranges over a nonempty parameter set $\Theta$. Size need not equal the
		number of units unless explicitly prescribed. These clauses make
		the collective comparison data of Paper~III~\cite[Section~2.10 and Definition~2.35]{MaDynamical}
		explicit at each index.
		\begin{description}[style=nextline,leftmargin=2em]
			\item[(CD1) Microscopic inheritance.]
			$\mathcal D$ is the indexed family $\mathbf D_i=(\mathbb P_i,X_i,\mathcal T_i,\mathcal C_i)$
			of microscopic objects just specified, with a declared temporal law
			and nonempty state space at each index. For a structural packaging system the
			coupling records the retained bases, operational relations and
			interface comparisons, together with their state interpretation. An output-level specialization replaces the
			realized base by its output and is identified as such. A statement about a realized base retains its context, formation datum and
			realization judgment.
			
			\item[(CD2) Interaction compatibility.]
			$\mathcal J$ specifies, at each index, the marked channels, their
			provenance, read/write supports, channel laws and rule of composition,
			when these are used. Their interpretation and admissibility agree with
			$\mathcal C_i$ and their declared composition gives the retained temporal
			law (at the microscopic clock). For an unmarked temporal specialization
			one may retain the whole law as a single auxiliary channel without claiming
			a native carrier realization. A generator decomposition must sum to the actual generator. An energy requires
			a separate kinetic law.
			
			\item[(CD3) Observation.]
			$\mathcal M$ specifies maps $M_i:X_i\to Y_i$ and, if used, additional
			readouts with declared codomains and interpretation. These are total on the
			admitted state space. They need not be injective, surjective onto the
			ambient codomain, autonomous or determined by incidence.
			An observation used to push a law forward must be measurable. If a rule
			$M_i^*:W_i\to Y_i$ is specified before admission, then
			$M_i=M_i^*|_{X_i}$ for $X_i\subseteq W_i$. The rule and its
			restriction are distinct data.
			
			\item[(CD4) Scaling.]
			$\mathcal S$ specifies the size convention, microscopic normalization
			already reflected in the channel laws, and a map from collective time to
			microscopic time in the admitted time domain. For time-homogeneous laws
			the clock is an additive monoid homomorphism of the time domain preserving
			zero (in the continuous-time examples it is $t\mapsto c_i t$, $c_i>0$).
			If a structural convergence condition is to be used, its comparison data
			and topology are specified. No convergence is imposed by the primitive
			clause. Normalization is not applied twice.
			
			\item[(CD5) Initialization.]
			$\mathcal I$ specifies at each index a nonempty set of admissible
			initial states or a nonempty family of initial probability laws,
			according to the declared temporal type. Convergence of their
			observations, when needed, is an additional hypothesis.
			
			\item[(CD6) Comparison contract.]
			$\mathcal B$ specifies retained data and tests, the admissible comparison
			maps and, for a limit assertion, the common comparison space, maps from
			$Y_i$, path or distribution topology and parameter and time conventions.
			For laws, all comparison maps used for pushforward must be
			measurable. A path-law assertion specifies a path space on which
			the process is a random element. A finite-level contract may have no limiting test. A phase assertion
			additionally declares its phase criterion. To compare outputs of different types, first specify how to identify them.
		\end{description}
		A presentation satisfying a stated limit law is called a
		\emph{collective realization} relative to that limit contract.
	\end{definition}
	
	In the introductory swap, CD1 assigns states to two packages with empty
	interiors. CD2 specifies the swap, CD3 reads the first package and CD4
	counts steps. CD5 allows every admitted start. CD6 compares readings at
	equal steps from the same initial reading. A coordinate representation
	requires additional hypotheses (Definition~\ref{def:specialization}).
	
	A fixed-index assertion uses the data at one $i$. When size is only
	an index, we may repeat a fixed construction across sizes with a
	singleton parameter set, the same clock and the same finite comparison.
	This entails no limiting test. Assertions for all microscopic starts
	may be stronger than those restricted to the initializations in CD5.
	
	\begin{remark}[Dependence on the comparison data]
		\label{rem:clause-roles}
		Proposition~\ref{prop:clause-independence} shows that changing any
		one of CD2--CD6 while fixing the other data can change the answer
		to a collective question. This establishes relevance of the data.
		Logical independence of the six clauses is a separate question.
		Proposition~\ref{prop:conservative} gives an expansion when no
		additional collective tests are prescribed.
	\end{remark}
	
	\begin{proposition}[Separate relevance of the collective data]
		\label{prop:clause-independence}
		For each of $\mathcal J,\mathcal M,\mathcal S,\mathcal I,\mathcal B$
		there are two presentations satisfying CD1--CD6 that agree in the other
		five components and differ in the truth value of an assertion stated
		in the data of Definition~\ref{def:system}. Hence none of these five
		components is determined by the remaining data.
	\end{proposition}
	
	\begin{proof}
		Fix a realized base and use it at every index, with a coupling that
		records no channel decomposition. In the first four cases the family is
		constant in the index. Unless stated otherwise, the law is the
		two-state chain on $X=\{0,1\}$ with both rates equal to one, the
		observation is the identity into $Y=\{0,1\}$, the clock is the
		identity, the initial state is $0$, and the contract compares observed
		paths in $Y$.
		
		\noindent\emph{Interactions.} Let $X=\{a,b,c\}$ with rates $a\to c$
		and $b\to c$ equal to one, let $M$ send $a,b$ to $0$ and $c$ to $1$,
		and start at $a$. One assignment has the two channels $a\to c$ and $b\to c$. The
		other retains the whole law as one auxiliary channel, as CD2 permits.
		The assertion that every retained channel descends through $M$ holds
		for the second assignment. It fails for the first, because the channel
		$a\to c$ has rate one into $M^{-1}(1)$ from $a$ and rate zero from $b$
		(Theorem~\ref{thm:descent}; compare Example~\ref{ex:marked}).
		
		\noindent\emph{Observation.} Compare the identity with the constant
		observation $M\equiv0$. The observed state at time one differs from
		$0$ with probability $(1-e^{-2})/2>0$ in the first case and with
		probability zero in the second.
		
		\noindent\emph{Scaling.} Compare the clocks $t\mapsto t$ and
		$t\mapsto2t$. The observed state at collective time one equals $0$
		with probability $(1+e^{-2})/2$ and $(1+e^{-4})/2$, respectively.
		
		\noindent\emph{Initialization.} Compare the initial states $0$ and
		$1$, using the assertion that the observed state at time zero is $0$.
		
		\noindent\emph{Comparison contract.} Take the translation semiflow
		$S_tx=x+t$ on $X=\mathbb R$, initial state $0$ and observation
		$M_N=\one_{[1+1/N,\infty)}$ into $Y=\mathbb R$. The observed paths on
		$[0,2]$ are $\one_{[1+1/N,\infty)}$. They converge to
		$\one_{[1,\infty)}$ in the Skorokhod $J_1$ topology on
		$D([0,2],\mathbb R)$. They do not converge uniformly, since any two of
		them are at uniform distance one. The assertion that the observed paths
		converge therefore holds under the first contract and fails under the
		second.
	\end{proof}
	
	\paragraph{One example from specification to recovery.}
	To compare individual and shared clocks at the same size, take
	$N$ even. At the output level partition $N$ units into carriers
	of size $b\in\{1,2\}$, with all local binary tuples selected and
	$X_N=\{0,1\}^N$ (CD1). Independent rate-one carrier
	clocks reset all incident bits to zero (CD2). Observe the active
	fraction $Y_N$ (CD3), use the identity clock with no further rate
	scaling (CD4) and start from all ones (CD5). Compare means and
	scaled variances at the same time $t$ (CD6). Since each carrier
	survives independently with probability $q=e^{-t}$,
	\[
	\frac{N}{b}Y_N(t)\sim\operatorname{Binomial}(N/b,q),\qquad
	\Ex Y_N(t)=q,\qquad N\Var Y_N(t)=bq(1-q).
	\]
	The same calculation applies to components that fail together or
	items withdrawn in batches. The survival law and mean fraction agree.
	The gap in scaled variance, $q(1-q)$, is largest at $t=\log 2$.
	There the two values are $1/4$ and $1/2$, so the optimal worst-case
	absolute error is $1/8$, attained by reporting $3/8$
	(Theorem~\ref{thm:radius}).
	
	\begin{proposition}[Conservative extension of indexed families]
		\label{prop:conservative}
		Fix a Paper~III family as in CD1 with common time domain, an
		admissible initialization at every index and a composition allowed
		by CD2. In the absence of prescribed collective observations,
		normalization or limiting tests, it admits an expansion satisfying
		CD1--CD6. Thus an assertion in the inherited language valid in
		every such expansion holds for the whole base class.
	\end{proposition}
	
	\begin{proof}
		Keep the channels and normalization, using the auxiliary convention
		of CD2 if needed. Take a constant observation, identity clocks, the
		admissible initializations and the finite identity comparison.
		Forgetting these choices returns the given family.
	\end{proof}
	
	\subsubsection{Morphisms, restrictions and admissible specializations}
	\label{sec:comparisons}
	
	Presentations are compared by maps of states and observations that
	respect the law, the initialization and the comparison contract. Such
	maps need not lift to native morphisms of the realized bases.
	
	\begin{definition}[Collective morphisms]
		\label{def:collective-morphism}
		Fix the index set, temporal kind, time convention and the data to
		be compared, including whether marks are retained. Work over a
		fixed parameter set after any declared reindexing. Use the laws
		in collective time. Write $S_{i,t}$ for a time action, $R_i$ for
		a relation per step, $P_{i,t}$ for a Markov semigroup and $Q_i$
		for a finite generator. A discrete kernel can be tested at one
		step. A finite experiment uses common action and outcome labels.
		
		\noindent\textup{(i)}~A \emph{collective morphism}
		$\Phi:\mathfrak C\to\mathfrak C'$ has maps $f_i:X_i\to X'_i$
		and $\psi_i:Y_i\to Y'_i$ and the transports specified below.
		The following conditions hold at each index.
		\begin{enumerate}[label=\textup{(M\arabic*)},leftmargin=3.2em]
			\item \emph{Observation.} $M'_i f_i=\psi_i M_i$. Retained
			additional readouts obey their corresponding squares.
			\item \emph{Evolution.} Suppressing $i$, require the applicable identity
			\[
			\begin{aligned}
				f S_t &= S'_t f &&\text{for time actions},\\
				f(R(x)) &=R'(f(x)) &&\text{for one-step relations},\\
				P_t(g\circ f)&=(P'_t g)\circ f &&\text{for Markov laws},\\
				K_{a\ell}(g\circ f)&=(K'_{a\ell}g)\circ f
				&&\text{for finite controlled experiments}.
			\end{aligned}
			\]
			Test all times, states, actions and outcomes as applicable and
			every bounded measurable $g$ on $X'$. For finite generators the
			semigroup test is equivalent to $Q(g\circ f)=(Q'g)\circ f$.
			For a fixed schedule test the full step and all retained stages.
			Other control types require their own specified transports.
			\item \emph{Initialization.} Each admissible initial state has
			admissible image under $f_i$, and each admissible initial law $\mu$
			has admissible image $(f_i)_*\mu$.
			\item \emph{Contract.} With comparison maps $j_i:Y_i\to Z$ and
			$j'_i:Y'_i\to Z'$ require a single comparison map $h:Z\to Z'$ with
			$j'_i\psi_i=h j_i$ at every index. For comparisons over a fixed $Z$
			use $h=\mathrm{id}_Z$. When no comparison space is used take both
			spaces to be singletons. The permitted $h$ are part of the contract
			and compose, including identities.
			\item \emph{Marks.} For retained marks specify a bijection of
			occurrence sets and impose \textup{(M2)} on each matched channel
			in its own law type, in addition to the aggregate test. Transport
			any retained ordering of occurrences.
		\end{enumerate}
		For laws, the maps and induced path maps used in the comparison
		are measurable. Composition uses the component maps, including $h$
		and any mark transports.
		\par
		
		\noindent\textup{(ii)}~$\Phi$ is a \emph{reduction} if every $f_i$ and
		every $\psi_i$ is surjective.
		\par
		\noindent\textup{(iii)}~A \emph{strict isomorphism} consists of an
		invertible collective morphism together with chosen invertible
		microscopic transports at each index
		\cite[Sections~3.3--3.4]{MaDynamical}. These include bijections of
		carriers, units and corresponding candidate sets preserving types,
		incidence in both directions and selected families exactly.
		At the realized level they carry the context, formation and distinguished
		judgment to their counterparts, preserving and reflecting the whole
		realization relation when retained. The microscopic state map is $f_i$.
		All retained interpretation maps, site orders, chart restrictions,
		signatures, interfaces, admission relations, occurrences, supports and
		structural transports correspond under the specified bijections.
		The microscopic and collective laws, composition rules, normalizations,
		clocks, initial data and tests correspond in both directions, with
		the required regularity. Two lifts of the same state map may differ
		on the native data.
		\par
		
		\noindent\textup{(iv)}~A contract may admit only some collective
		morphisms. The admitted class contains identities and is closed
		under composition. For strict comparisons it also contains
		the inverse of every admitted strict isomorphism.
	\end{definition}
	
	One can forget marks or change time by first declaring a different
	comparison. In particular, intertwining a sum of generators tests the
	aggregate state law. Intertwining its individual generators also tests
	the marked channels. Recording every event, including a jump invisible
	in the reduced state, requires outcome probabilities. In a finite
	experiment, for an action $a$ and outcome $\ell$, the probability
	of that outcome and a successor in a reduced block $B$ is
	$\sum_{z\in B}K_{a\ell}(x,z)$. It can be specified on the reduced
	space exactly when this sum is constant on every source block,
	for every $a,\ell,B$. Necessity follows by starting at each
	representative. For sufficiency these common sums form probability
	rows after summing over outcomes and successor blocks, so the
	one-step law descends.
	
	\begin{definition}[Restrictions]
		\label{def:restriction}
		Let $\mathfrak C$ satisfy CD1--CD6.
		\par
		\noindent\textup{(i)}~\emph{Index restriction.} For an unbounded
		$\mathcal N'\subseteq\mathcal N$ and a nonempty
		$\Theta'\subseteq\Theta$, the presentation
		$\mathfrak C|_{\mathcal N'\times\Theta'}$ keeps all data at the indices
		in $\mathcal N'\times\Theta'$.
		\par
		\noindent\textup{(ii)}~\emph{Invariant restriction.} Let
		$X_i^\circ\subseteq X_i$ be nonempty and measurable when required.
		For $x\in X_i^\circ$ impose the applicable invariance condition
		\[
		S_{i,t}x\in X_i^\circ,\qquad R_i(x)\subseteq X_i^\circ,\qquad
		P_{i,t}(x,X_i^\circ)=1
		\]
		for every time or step. A finite generator must have zero exit rate.
		For a finite experiment require zero mass outside $X_i^\circ$ for
		every action and outcome. Require invariance also at the microscopic
		clock, for each retained channel and at every retained intermediate
		stage. Demand that composing the restricted channels gives the
		restriction of the composite law. These conditions concern actual
		channels after any acceptance rule.
		
		Give $X_i^\circ$ the induced structure. Require that the restricted
		microscopic data remain admissible, that the retained tests and any
		required path realization restrict to these data and that admissible
		starts remain. Keep precisely
		the admissible starts in $X_i^\circ$ and the admissible initial laws
		giving it mass one, according to the type of initialization.
		Restrict observations without changing their codomains. Use the
		inherited clocks, markings and tests. The resulting presentation is
		denoted $\mathfrak C|_{X^\circ}$.
		\par
		
		\noindent\textup{(iii)}~\emph{Local restriction.} Restrictions to
		subfamilies of inputs give local data rather than presentations. They
		are organized by the restriction systems of
		Definition~\ref{def:compatibility}.
	\end{definition}
	
	\begin{definition}[Admissible specializations]
		\label{def:specialization}
		An \emph{admissible specialization} is the class $\mathfrak S_\Sigma$ of
		presentations that satisfy CD1--CD6 and a declared family $\Sigma$ of
		additional conditions, subject to two requirements. First, $\Sigma$ is
		invariant under strict isomorphisms. Second, $\Sigma$ constrains only
		the data of Definition~\ref{def:system}; a limit law, a phase or a
		recovery property is never part of $\Sigma$. The specialization is
		\emph{proper} if some presentation satisfying CD1--CD6 violates
		$\Sigma$. A result proved for $\mathfrak S_\Sigma$ keeps $\Sigma$ among
		its hypotheses.
	\end{definition}
	
	We apply the specialization convention of
	Paper~I~\cite[Definition~2.17]{MaPackaging} to collective families as
	follows.
	
	\par\smallskip
	\begingroup\small
	\noindent\begin{tabularx}{\linewidth}{@{}l>{\raggedright\arraybackslash}Xl@{}}
		\toprule
		Specialization & Additional conditions $\Sigma$ & Principal use\\
		\midrule
		Finite stochastic & Finite $X_i$; conservative generator or kernel; finitely many marked channels with finite rates & Sections~\ref{sec:exact-prediction}, \ref{sec:limit}\\
		Structural & A retained operational relation; admitted states are tuples of selected states; admission is preserved & Theorem~\ref{thm:formation-choice}, Section~\ref{sec:local}\\
		Fixed supports & Fixed incidence and a specified state at each unit & Definition~\ref{def:collective-family}\\
		Reconfiguration & The state includes the current structural configuration & Definition~\ref{def:collective-reconfig}\\
		\bottomrule
	\end{tabularx}
	\par\endgroup\smallskip
	
	\begin{proposition}[Composition and transport of observations]
		\label{prop:transport}
		\textup{(i)}~For each fixed comparison convention in
		Definition~\ref{def:collective-morphism}, collective morphisms compose
		and have identities. Strict isomorphisms with their chosen transports
		form a groupoid. Forgetting the collective data gives a functor to
		the corresponding indexed groupoid of microscopic isomorphisms.
		\par
		\noindent\textup{(ii)}~Use the transported initial data and let
		$Z_i(t)=j_i M_i(X^{(i)}_{\tau_i(t)})$ denote the compared observation.
		For deterministic and Markov evolutions, the target readout has
		the finite-dimensional distributions of the source readout mapped
		by $\psi_i$. After comparison the corresponding map is $h$, so the
		target has the finite-dimensional distributions of $h\circ Z_i$. For path laws
		assume the stated path spaces have measurable evaluations and that
		the target path law is determined by these distributions, for example
		because evaluations generate its $\sigma$-field. Then the target path
		law is the image under $H:z\mapsto h\circ z$. For weak convergence on
		metric path spaces, if $Z_i\Rightarrow Z_\infty$ and $H$ is continuous
		at almost every limiting path, the target paths converge in law to
		$H(Z_\infty)$.
		\par
		\noindent\textup{(iii)}~For a relation, finite paths from $x$ map onto
		the finite paths from $f_i(x)$ of the same length. For finite experiments
		the joint laws of outcomes and compared readouts are transported for
		any common policy based on those transported histories.
	\end{proposition}
	
	\begin{proof}
		\textit{(i)}~Substitute twice in the observation and evolution
		equations and use functoriality of images for initial data.
		In \textup{(M4)} the composite satisfies
		$j''_i\psi'_i\psi_i=h'j'_i\psi_i=h'hj_i$. The same substitution
		works for matched marks. Identity maps satisfy all equations.
		Composition and inversion of the chosen microscopic transports
		are componentwise, so forgetting the additional components preserves
		identities and composition.
		\par
		\noindent\textit{(ii)}~For finite generators use the exponential
		series in one direction and differentiate at zero in the other.
		For Markov laws, iterate \textup{(M2)} from the last time to the
		first in a product of bounded measurable tests. Pullback by $f_i$
		commutes with multiplication, so integration against the initial
		law yields the target joint expectations. For a deterministic action
		the equality holds pathwise. Apply \textup{(M1)} and \textup{(M4)}.
		The path assumption gives equality of laws, and the continuous
		mapping theorem gives the limit.
		\par
		\noindent\textit{(iii)}~The successor-set equality maps each step
		forward and lifts the next step from any chosen representative.
		Induction proves the finite-path assertion. It makes no probability
		assignment to paths. For experiments the same backward calculation
		as in (ii) uses $K_{a\ell}$ at each step, together with the common
		conditional action probabilities at each observed history.
	\end{proof}
	
	\begin{proposition}[Restrictions and specializations]
		\label{prop:restriction}
		\textup{(i)}~Index and invariant restrictions satisfy CD1--CD6.
		For an invariant restriction, inclusion $X_i^\circ\hookrightarrow X_i$
		with identity observation and mark maps satisfies \textup{(M1)--(M5)}.
		It is an allowed arrow whenever the contract admits inclusions.
		From a retained start the compared path laws agree under the path
		hypotheses of Proposition~\ref{prop:transport}. For relations the
		finite path sets from such a start agree under inclusion.
		\par
		\noindent\textup{(ii)}~Restrictions compose wherever defined.
		A strict isomorphism transports an invariant restriction to a strict
		isomorphism of the corresponding restricted presentations.
		\par
		\noindent\textup{(iii)}~Every admissible specialization is closed under
		strict isomorphisms. The intersection of the specializations defined by
		$\Sigma$ and $\Sigma'$ is the specialization defined by
		$\Sigma\cup\Sigma'$.
	\end{proposition}
	
	\begin{proof}
		\textit{(i)}~An index restriction retains the data at each remaining
		index. For an invariant restriction, microscopic admissibility and
		the nonempty initialization give CD1 and CD5. Invariance of the
		channels and compatibility with composition give CD2. Restricting
		observations and keeping scales and tests gives CD3, CD4 and CD6.
		For the inclusion $\iota$, \textup{(M1)}, \textup{(M3)} and
		\textup{(M4)} hold by construction. The restricted maps and successor
		sets agree with the original ones on the subset. A kernel started
		there puts all its mass there, so
		$P^\circ_t(g\circ\iota)=(P_tg)\circ\iota$.
		The same identities hold for each retained channel or outcome.
		This proves \textup{(M2)} and \textup{(M5)}. Apply
		Proposition~\ref{prop:transport} with the identity comparison.
		\par
		\noindent\textit{(ii)}~Successive restriction to nested subsets
		keeps exactly the data on the smaller subset. Restriction of indices
		commutes with this operation. A strict isomorphism and its inverse
		transport every stage, the initial data and each compatibility
		equation. For instance,
		$P'_{i,t}(f_i x,f_i(X_i^\circ))=P_{i,t}(x,X_i^\circ)=1$
		for $x\in X_i^\circ$. The restricted bijections with their induced
		microscopic transports are therefore strict inverses.
		\par
		\noindent\textit{(iii)}~The defining conditions are invariant, and
		their union imposes both sets of conditions.
	\end{proof}
	
	\paragraph{When aggregate invariance suffices.}
	For a finite sum $Q=\sum_jQ^j$ of conservative generators the exit
	rate at $x\in X^\circ$ is $\sum_j\sum_{z\notin X^\circ}Q^j(x,z)$.
	Every term is nonnegative. Zero exit rate forces each channel to
	restrict, and restriction commutes with the sum. For a schedule on
	$\{0,1\}$ consisting of two successive flips $x\mapsto1-x$, the
	composite is the identity and preserves $\{0\}$. Neither flip
	preserves it. Retaining both stages precludes this restriction.
	
	\subsubsection{Coordinate models and carrier supports}
	\label{subsec:coordinate-models}
	
	The coordinate models here and in Section~\ref{sec:families} are
	specializations in the sense of Definition~\ref{def:specialization}.
	
	A coordinate model assigns states to units. A structural presentation may instead place
	states directly on package occurrences, as in
	Theorem~\ref{thm:formation-choice}.
	For the finite-alphabet specialization at size $N$, let
	$\mathfrak P_N$ be a packaged structure with internal unit set $V_N$,
	finite nonempty alphabets $(A_{v,N})_{v\in V_N}$, admissible state space
	$X_N\subseteq\prod_{v\in V_N}A_{v,N}$ and selected observed carriers
	$\cK_N$. Other coordinate spaces require the structure appropriate
	to the stated temporal law.
	
	As in Papers I and III, the incidence support of a carrier $K$ is
	\begin{equation*}
		I_{K,N}=\{v\in V_N:v\triangleleft_{\mathfrak P_N}K\}.
	\end{equation*}
	Supports may repeat or be empty. An observation cover has union $V_N$.
	In a tuple model take $\mathsf L(K)=\prod_{v\in I_{K,N}}A_{v,N}$ and
	$\mathsf R(K)=X_K$, using all candidates when the carrier imposes no
	local restriction. Agreement on shared units gives the largest
	compatible set $\Join_K X_K$ of tuples whose restrictions lie in the
	respective $X_K$. Additional admission constraints may select a proper
	subset. Theorem~\ref{thm:exterior-information} uses the actual
	relation. These data describe a packaged output. A realized base
	$\mathbb P_N=(\Xi_N,P_N^{\rm form},\mathfrak P_N)$ also retains its
	realization judgment. A singleton formation context can realize an
	output without recovering its original formation.
	
	\subsubsection{Fixed and changing carrier structure}
	\label{sec:families}
	
	\begin{definition}[Fixed-support coordinate family]
		\label{def:collective-family}
		Fix the supports at each index of Definition~\ref{def:system} and
		consider the family $(\mathbf D_{N,\lambda})_{N\in\mathcal N,\,\lambda\in\Theta}$,
		where $\mathcal N$ is the declared unbounded set of sizes, with
		the finite unit sets, nonempty coordinate spaces, admitted states and
		selected carriers of Section~\ref{subsec:coordinate-models}. At each index
		the transition law $P_{N,\lambda}$ (or generator) and the observation
		$M_N:X_N\to Y_N$ are specified separately.
	\end{definition}
	
	\begin{definition}[Carrier reconfiguration]
		\label{def:collective-reconfig}
		Let $\mathcal P_N$ be a nonempty finite set of structural
		configurations and let $X_s$ be the admitted states at $s\in\mathcal P_N$. A reconfiguration law
		acts on $\mathfrak X_N=\coprod_{s\in\mathcal P_N}X_s$.
		Specify the allowed changes of base, operational relations or carrier
		membership, the identifications of persistent units and the required
		transports of observations. A transition kernel, a transition relation
		or a continuous-time generator may be used as appropriate.
		Results that require fixed supports retain that restriction.
	\end{definition}
	
	\subsection{Non-collapse, irreducibility and universality in package assemblies}
	\label{sec:noncollapse}
	
	Assemblies with identical records can differ in a collective quantity
	of interest. To make this precise, fix a nonempty small set $\mathcal
	C$ of objects, a descriptor $U$ of the retained data and a target $B$.
	Ordinarily
	$\mathcal C$ consists of presentations modulo specified isomorphisms.
	Then every descriptor, restriction and target must be well defined on
	these classes. Labelled comparisons fix the labels or specify their
	transport. The same definitions of fibers, determination, restriction
	and order apply to any specified set. The definitions of morphisms
	and quotients still require the appropriate presentations.
	
	\begin{definition}[Determination and non-collapse]
		\label{def:determination}
		On such a set $\mathcal C$, let $U$ record the retained data and
		$B$ the target, both maps with values in sets.
		
		\noindent\textup{(i)}~\emph{Determination.} The descriptor $U$
		determines $B$ if $B=b\circ U$ for some map $b$ on $U(\mathcal C)$.
		
		\noindent\textup{(ii)}~\emph{Separation witness.} A
		\emph{$B$-separation witness} for $U$ is a pair $C,C'\in\mathcal C$ with
		$U(C)=U(C')$ and $B(C)\ne B(C')$.
		
		\noindent\textup{(iii)}~\emph{Non-collapse.} The class is
		\emph{non-collapsing for $B$ relative to $U$} if a $B$-separation
		witness for $U$ exists, that is, if $U$ does not determine $B$
		(Proposition~\ref{prop:determination}). This is the comparison-relative
		non-collapse of Paper~I~\cite[Definition~2.34 and Lemma~2.35]{MaPackaging},
		with comparison relation $\ker U$ and datum $B$. If $U$ is merely not
		injective on $\mathcal C$, we call $U$ \emph{ambiguous}. Ambiguity alone
		establishes non-collapse for no particular target.
		
		\noindent A separation witness gives one test of collective emergence
		relative to the chosen comparison.
	\end{definition}
	
	\begin{proposition}[Determination on fibers]
		\label{prop:determination}
		$B$ is determined by $U$ if and only if it is constant on every fiber
		of $U$; the factor on the image is then unique. If $U_0=hU_1$, then
		determination by $U_0$ implies determination by $U_1$, and
		non-determination by $U_1$ implies non-determination by $U_0$.
	\end{proposition}
	
	\begin{proof}
		Define the factor at $u$ to be the common value of $B$ on the nonempty
		fiber over $u$. This proves existence and uniqueness; the converse and
		monotonicity follow by composition. For presentations modulo isomorphism, a separating target
		therefore distinguishes two different isomorphism classes.
	\end{proof}
	
	\paragraph{Two tests for emergence.}
	For the first test, find two systems with the same retained data
	and different values of a specified collective observable.
	For instance the two clock assignments above agree on each
	individual survival law and disagree on the variance of the
	active fraction.
	
	For the second test, follow a single family through a specified
	rescaling. To establish a gain of symmetry, for example, exhibit a
	transformation of the collective variables under which the limiting
	generator is equivariant and the finite dynamics are not. This tests
	a property of the limiting dynamics even when $U$ specifies the entire
	model. In the disjoint-pair example, the difference in variances is already
	exact at finite size.
	
	\begin{definition}[Recovery fibers and rigidity]
		\label{def:recovery}
		\textup{(i)}~For a declared small set $\mathcal A$ of objects, such as
		realizations modulo the specified comparison isomorphism, and a
		retained-data map $R:\mathcal A\to B$, the recovery fiber at $b$ is
		$R^{-1}(b)$. \par
		\noindent\textup{(ii)}~A datum $b$ is realizable if the fiber is nonempty and
		rigid if it is a singleton. Its recovery ambiguity is the cardinality
		of that fiber. \par
		\noindent\textup{(iii)}~Rigidity of a target invariant means constancy on a
		nonempty fiber, even if the full realization is not rigid.
	\end{definition}
	The autonomous law may have several realizations.
	In Definition~\ref{def:recovery} a datum with a nonempty fiber is called
	\emph{realizable}. The word \emph{compatible} is reserved for agreement
	of local data on overlaps, as in Paper~I.
	
	\subsubsection{Compatibility, irreducibility and universality}
	\label{subsec:structural-notions}
	
	Restricting a presentation to a subfamily of its inputs does not in
	general produce a presentation. The projected process need not be
	Markov, and a projected admitted set need not be the admitted set of any
	assembly. Local data are therefore organized separately.
	
	\begin{definition}[Restriction systems, compatibility and globalization]
		\label{def:compatibility}
		Let $\mathcal C$ be as in Definition~\ref{def:determination}
		and let $E$ be a finite input set with $|E|=n\ge1$.
		\par
		\noindent\textup{(i)}~A \emph{restriction system} $\rho$ on
		$\mathcal C$ over $E$ consists of sets $\mathcal S(H)$ for
		$H\subseteq E$, maps $r^H_{H'}:\mathcal S(H)\to\mathcal S(H')$ for
		$H'\subseteq H$ with
		\[
		r^H_H=\mathrm{id},\qquad
		r^{H'}_{H''}\circ r^H_{H'}=r^H_{H''}\quad(H''\subseteq H'\subseteq H),
		\]
		and maps $\rho_H:\mathcal C\to\mathcal S(H)$ with
		$\rho_{H'}=r^H_{H'}\circ\rho_H$ for $H'\subseteq H$.
		\par
		\noindent\textup{(ii)}~Let $\mathcal H$ be a family of subsets of $E$.
		An \emph{$\mathcal H$-atlas} is a family $s=(s_H)_{H\in\mathcal H}$ with
		$s_H\in\mathcal S(H)$. It is \emph{compatible} if
		\[
		r^H_{H\cap H'}(s_H)=r^{H'}_{H\cap H'}(s_{H'})\qquad(H,H'\in\mathcal H),
		\]
		and \emph{realizable} if some $C\in\mathcal C$ satisfies
		$\rho_H(C)=s_H$ for every $H\in\mathcal H$. The set of such $C$ is the
		\emph{realization fiber} of $s$. It is the recovery fiber of
		Definition~\ref{def:recovery} for the descriptor
		$\rho_{\mathcal H}=(\rho_H)_{H\in\mathcal H}$.
		\par
		\noindent\textup{(iii)}~\emph{Universal globalization} holds for
		$(\mathcal C,\rho,\mathcal H)$ if every compatible $\mathcal H$-atlas
		with $s_H\in\rho_H(\mathcal C)$ for all $H\in\mathcal H$ is realizable.
	\end{definition}
	
	This is the atlas compatibility and exact extension of
	Paper~I~\cite[Definition~4.1]{MaPackaging}, with local structures
	replaced by restricted collective data. It differs from the
	packaging-context compatibility of~\cite[Definition~2.10]{MaPackaging}
	and from the interaction compatibility of CD2.
	
	\begin{example}[Completion counts, supports and path laws]
		\label{ex:restriction-systems}
		\textup{(i)}~\emph{Static admission.} Fix selected families
		$D_k=\mathsf R(K_k)$ for $k\in E$, write $D_H=\prod_{k\in H}D_k$
		and take $D_\varnothing$ to be a singleton. Suppress a constant
		output. For a finite nonempty admitted set $X\subseteq D_E$, put
		\[
		\mathcal S(H)=\{c:D_H\to\mathbb Z_{\ge0}:|\operatorname{supp}c|<\infty\},
		\qquad \rho_H(X)(a)=c_H(a)=\#\{x\in X:x|_H=a\}.
		\]
		Here and below $\rho_H(X)$ abbreviates the descriptor of a presentation
		with admitted set $X$. The map $r^H_{H'}$ sums over the omitted
		coordinates. Finite support makes every sum finite, even for infinite
		$D_k$. Successive sums compose, $c_\varnothing=|X|$,
		$\operatorname{supp}c_H=\pi_H(X)$ and $c_E=\one_X$.
		\par
		\noindent\textup{(ii)}~\emph{Supports.} Use projections $\pi_H(X)$
		with projection as restriction. Let $E=\{1,2,3\}$ and let every
		input be binary. Allow all nonempty admitted subsets of
		$\{0,1\}^3$. On charts $\{1,2\}$ and $\{2,3\}$ prescribe the
		two equal pairs and on $\{1,3\}$ the two unequal pairs. Each
		chart occurs individually by leaving the remaining input free.
		All one-input projections are $\{0,1\}$, so the charts agree on
		overlaps. No tuple satisfies all three requirements. Thus
		compatibility need not imply globalization
		(compare~\cite{BeeriEtAl1983}).
		\par
		\noindent\textup{(iii)}~\emph{Path laws.} At a fixed index and
		initialization take path laws on $D_H$, with $\rho_H$ the law of the
		projected path and $r^H_{H'}$ marginalization. Use path spaces closed
		under the stated measurable projections.
	\end{example}
	
	\begin{definition}[Collective order and collective irreducibility]
		\label{def:collective-irreducible}
		Let $\rho$ be a restriction system on $\mathcal C$ over $E$, $|E|=n$,
		and let $B$ be a target on $\mathcal C$. For $0\le k\le n$ write
		$\rho_{\le k}=(\rho_H)_{|H|\le k}$.
		\par
		\noindent\textup{(i)}~The \emph{collective order} of $B$ relative to
		$\rho$ is
		\[
		\operatorname{ord}_\rho(B)=\min\{k:\ \rho_{\le k}\text{ determines }B\},
		\]
		with $\operatorname{ord}_\rho(B)=\infty$ if even $\rho_{\le n}$ does not
		determine $B$.
		\par
		\noindent\textup{(ii)}~$B$ is \emph{collectively irreducible} relative
		to $\rho$ if $\operatorname{ord}_\rho(B)\ge n$, equivalently if the joint
		descriptor $\rho_{\le n-1}$ of all proper subfamilies fails to
		determine $B$. Order $n$ means that the full restriction determines
		$B$ and the proper ones together do not. Order $\infty$ means
		that even $\rho_E$ fails. A constant target has order zero, as
		does any target determined by the empty-input datum.
	\end{definition}
	
	Collective irreducibility differs from the quotient irreducibility of the
	next definition and from communication irreducibility of a Markov chain.
	
	\begin{definition}[Universality and quotient irreducibility]
		\label{def:universality}
		\label{def:irreducible}
		Fix a subcategory $\mathsf A$ of collective morphisms whose
		arrows are reductions. Require each allowed arrow $a$ to be an
		epimorphism in $\mathsf A$, meaning that
		$ga=g'a$ implies $g=g'$ for parallel arrows out of its target.
		This holds for surjections on all retained sorts when those maps
		determine the arrow. For additional transports one must check
		cancellation as well. Fix a preservation condition $\Phi$, such
		as preservation of specified readouts, satisfied by identities
		and closed under composition.
		\par
		\noindent\textup{(i)}~A $\Phi$-preserving arrow
		$q:\mathfrak C\to\mathfrak Q$ of $\mathsf A$ is a \emph{universal
			quotient} of $\mathfrak C$ if every $\Phi$-preserving arrow
		$a:\mathfrak C\to\mathfrak A$ of $\mathsf A$ admits a unique arrow
		$h:\mathfrak A\to\mathfrak Q$ of $\mathsf A$ with $h\circ a=q$.
		\par
		\noindent\textup{(ii)}~$\mathfrak C$ is \emph{quotient-irreducible} if
		every $\Phi$-preserving arrow of $\mathsf A$ with source $\mathfrak C$
		has an inverse in $\mathsf A$.
		\par
		\noindent\textup{(iii)}~\emph{Universal globalization} is the property
		of Definition~\ref{def:compatibility}\textup{(iii)}.
		\par
		\noindent\textup{(iv)}~Let $U$ be a descriptor and $B$ a target on a
		class $\mathcal C$, and let $\mathcal T$ be a set of possible values of
		$B$. The class is \emph{realization-universal for $\mathcal T$ over
			$U$} if every finite subset of $\mathcal T$ is contained in
		$B(U^{-1}(u))$ for some value $u$ of $U$.
	\end{definition}
	
	A universal quotient is terminal in the category whose objects are
	the $\Phi$-preserving reductions out of $\mathfrak C$ and whose
	arrows are the commuting factor maps in $\mathsf A$. Sections~\ref{sec:universal}
	and~\ref{sec:markovquot} construct universal quotients for readouts of
	semiflows and of finite Markov generators.
	
	\begin{proposition}[Basic properties of the structural notions]
		\label{prop:structural-notions}
		\textup{(i)}~\emph{Order.} The set of $k$ for which $\rho_{\le k}$
		determines $B$ is upward closed in $\{0,\ldots,n\}$. For $k\le n$ the
		descriptor $\rho_{\le k}$ is determined by $(\rho_H)_{|H|=k}$, so
		$\operatorname{ord}_\rho(B)\le k$ exactly when the restrictions to the
		$k$-element subfamilies determine $B$. For every map $g$ and targets
		$B_1,B_2$,
		\[
		\operatorname{ord}_\rho(g\circ B)\le\operatorname{ord}_\rho(B),\qquad
		\operatorname{ord}_\rho(B_1,B_2)=\max\{\operatorname{ord}_\rho(B_1),
		\operatorname{ord}_\rho(B_2)\}.
		\]
		\noindent\textup{(ii)}~\emph{Transfer of non-collapse.} If $B$ is
		collectively irreducible relative to $\rho$, the class is
		non-collapsing for $B$ relative to every descriptor
		$h\circ\rho_{\le n-1}$.\par
		\noindent\textup{(iii)}~\emph{Compatibility.} Every realizable atlas is
		compatible. Universal globalization is the converse for atlases whose
		charts are individually realized. The class is non-collapsing for $B$
		relative to $\rho_{\mathcal H}$ exactly when $B$ is not constant on the
		realization fiber of some realizable $\mathcal H$-atlas.\par
		\noindent\textup{(iv)}~\emph{Universality.} A universal quotient is
		unique up to a unique isomorphism under $\mathfrak C$, and its target
		is quotient-irreducible. If the source itself is quotient-irreducible,
		its identity is universal. The existence of a preserving reduction
		to a quotient-irreducible target alone does not guarantee a universal
		quotient of the source.\par
		\noindent\textup{(v)}~\emph{Realization universality.} If the class is
		realization-universal for $\mathcal T$ over $U$ and $|\mathcal T|\ge2$,
		it is non-collapsing for $B$ relative to $U$. If $\mathcal T$ is
		infinite, then for every $m$ some fiber of $U$ contains $m$
		presentations with pairwise distinct values of $B$, so the recovery
		ambiguity of Definition~\ref{def:recovery} is not bounded uniformly in
		the value of $U$.
	\end{proposition}
	
	\begin{proof}
		\textit{(i)}~If $k\le k'$, then $\rho_{\le k}$ is a subfamily of
		$\rho_{\le k'}$, so determination by the former implies determination
		by the latter (Proposition~\ref{prop:determination}). If $|H'|\le k\le n$,
		choose $H\supseteq H'$ with $|H|=k$; then $\rho_{H'}=r^H_{H'}\rho_H$.
		If $B=b\circ\rho_{\le k}$, then $g\circ B=(g\circ b)\circ\rho_{\le k}$.
		A pair of targets factors through a descriptor exactly when each
		component does. Both identities hold with the convention $\infty$.\par
		\noindent\textit{(ii)}~Apply Proposition~\ref{prop:determination} with
		$U_0=h\circ\rho_{\le n-1}$ and $U_1=\rho_{\le n-1}$.\par
		\noindent\textit{(iii)}~If $C$ realizes $s$, then
		$r^H_{H\cap H'}(s_H)=\rho_{H\cap H'}(C)=r^{H'}_{H\cap H'}(s_{H'})$. The
		fibers of $\rho_{\mathcal H}$ are the realization fibers of realizable
		atlases, so the last statement is
		Definition~\ref{def:determination}\textup{(iii)}.\par
		\noindent\textit{(iv)}~If $q$ and $q'$ are universal, the universal
		property gives $h$ and $h'$ with $hq'=q$ and $h'q=q'$. Then $hh'q=q$,
		and uniqueness for $a=q$ gives $hh'=\mathrm{id}$; similarly
		$h'h=\mathrm{id}$. Let $b:\mathfrak Q\to\mathfrak B$ be a
		$\Phi$-preserving arrow of $\mathsf A$. Then $bq$ is such an arrow out
		of $\mathfrak C$, so there is $h$ with $hbq=q$. Uniqueness for $a=q$
		gives $hb=\mathrm{id}$. Hence $(bh)b=b$, and cancellation gives
		$bh=\mathrm{id}$. If $\mathfrak C$ itself is quotient-irreducible,
		then $\mathrm{id}_{\mathfrak C}$ is preserving and for each preserving
		$a$ the unique factor with $ha=\mathrm{id}_{\mathfrak C}$ is
		$h=a^{-1}$. In Remark~\ref{rem:quotient-universality}\textup{(ii)}
		a reducible source has two incomparable irreducible quotient targets
		and no universal quotient.\par
		\noindent\textit{(v)}~A two-element subset of $\mathcal T$ lies in
		$B(U^{-1}(u))$ for some $u$, which gives a separation witness. The
		second statement applies the definition to an $m$-element subset.
	\end{proof}
	
	\subsubsection{Structural admission and laws of the whole assembly}
	\label{sec:admission-dynamics}
	
	We now ask how much the law of a collective observation can vary when
	only the admission relation changes at a fixed size. We hold fixed the
	realized inputs, interfaces, proper completion counts, labelled
	proposals and the observation rule \emph{before} admission. In CD3 the
	observation on an admitted set $X\subseteq W$ is $M=M^*|_X$ for an
	ambient map $M^*:W\to S$.
	Recording the restricted map with its domain would disclose $X$.
	For a finite candidate space $W$, take finitely many marks $c$ and
	finite proposal rates $r_c(x,z)\ge0$ for transitions from $x$ to $z$.
	Assume $X$ is nonempty. An inadmissible proposal leaves the state
	unchanged. The generator on $X$ is then
	\[
	(Q_X f)(x)=\sum_c\sum_{z\in X} r_c(x,z)\bigl(f(z)-f(x)\bigr).
	\]
	This rejection rule is a choice of dynamics. Redistributing the
	rejected rates among admissible moves would define a different model.
	For $b\ne M(x)$ the observed rate into $b$ is
	\[
	R_X(x,b)=\sum_c\sum_{z\in X:\,M(z)=b} r_c(x,z).
	\]
	By strong lumpability~\cite{KemenySnell1976}
	(Theorem~\ref{thm:descent}\textup{(iii)}), $M$ has an autonomous
	Markov law on its image for all starts exactly when these sums are
	constant on each observation fiber.
	The sums involve admitted completions of a proposed change. Knowing
	the projections of $X$ can leave those completions undetermined.
	
	\begin{assemblytheorem}[Selection of a visible law by structural admission]
		\label{thm:formation-choice}
		Let $n\ge2$, let $A_1,\ldots,A_n$ be finite nonempty sets, and let
		$S$ be a nonempty subset of $\prod_i A_i$. Fix any finite list
		$Q^1,\ldots,Q^m$ of conservative Markov generators on $S$, with $m\ge1$.
		There exist fixed realized inputs with pairwise disjoint interiors,
		fixed selected families, a common formation signature and interfaces,
		a common finite candidate space $W$, one marked proposal law with
		rejection of inadmissible moves and one map $M^*:W\to S$ with the
		following properties. Write $X_j$ for the admitted set in assembly
		$j$ and $M_j=M^*|_{X_j}$ for its observation.
		\begin{enumerate}[label=\textup{(\roman*)}]
			\item Changing only the operational admission relation gives $m$
			assemblies. For every proper subfamily of the inputs, every assignment
			to that subfamily has the same number of completions in all assemblies.
			Each visible state also has the same number of lifts in all assemblies.
			\item Every $y\in S$ has a common lift, so every $M_j$ is onto.
			From any admitted lift of $y$ in assembly $j$, the process
			observed through $M_j$ has generator $Q^j$ and initial state $y$.
			\item For $S=\prod_i A_i$, if each $Q^k$ is a sum of single-input
			generators with rates depending only on the acting input, then the
			common proposals can have the same locality. Admission is still tested on the full tuple.
		\end{enumerate}
	\end{assemblytheorem}
	\begin{proof}
		Choose $G=(\mathbb Z/2\mathbb Z)^r$ with $2^r\ge m+1$ and distinct
		nonzero $u_1,\ldots,u_m\in G$. Use one carrier for each input, with
		a private unit. Both its candidate space and its selected family
		are $A_i\times G$.
		Take $W=S\times G^n$ as the proposal space.
		Choose a native context admitting this packaged structure with
		a single formation datum and the corresponding realization judgment. Give the
		prospective output a singleton selected set and use constant maps to
		a singleton interface. All tuples match. Write $(y_i,h_i)$ for the
		state of input $i$, suppress the constant output and put
		\[
		H(h)=\sum_{i=1}^n h_i,\qquad
		X_j=\{(y,h):y\in S,\ H(h)\in\{0,u_j\}\},\qquad M^*(y,h)=y .
		\]
		Use $X_j$ as the operational relation, with the constant output restored.
		This gives coherent structural presentations. Every $y$ has the common
		lift $(y,0)$. If $I$ is a proper subset of the inputs and the entries
		on $I$ are prescribed, the number of completions is
		\[
		2|G|^{n-|I|-1}\,
		\#\{y\in S:y|_I\text{ equals the prescribed visible entries}\}.
		\]
		Indeed all but one of the missing group coordinates are free and the last has
		two choices. For a fixed full visible state the lift count is
		$2|G|^{n-1}$.
		
		For every $k$ and $z\ne y$ in $S$, propose the change $y\to z$ at
		rate $Q^k(y,z)$ and add $u_k$ to the group coordinate of the first
		input whose visible entry changes. All other group coordinates stay
		fixed. The subgroup $\{0,u_j\}$ is preserved by translation by $u_k$
		exactly for $k=j$. Every other translation used here carries it to
		a disjoint coset. Thus, on $X_j$,
		\[
		Q_{X_j}(f\circ M_j)=(Q^j f)\circ M_j\qquad(f:S\to\mathbb R).
		\]
		Exponentiating gives the semigroup identity and hence the observed
		path law. For part~\textup{(iii)} write $Q^k$ as a sum of the
		given local generators $Q_i^k$. At input $i$ propose
		$(a,h_i)\mapsto(b,h_i+u_k)$ at rate $Q_i^k(a,b)$ for $b\ne a$.
		These proposals implement the same rates on $W$ and read and
		write only input $i$. The acceptance test still uses $X_j$.
	\end{proof}
	
	The list of alternatives is built into the common proposals. The
	structural choice selects among them. The equalities in part~\textup{(i)}
	concern admissible states and their counts. Observing paths on a proper
	subfamily can reveal which relation is in force.
	
	\begin{assemblycorollary}[Selection of macroscopic trajectories]
		\label{cor:formation-flows}
		Let $F^1,\ldots,F^m$ be Lipschitz vector fields on the probability simplex
		$\Delta_d=\{p\in[0,1]^d:\sum_a p_a=1\}$ with flows in $\Delta_d$.
		For every $N\ge2$ one can use the same realized inputs, ambient
		observation rule, proposal mechanism and clock across $j$, with all the completion
		equalities of Theorem~\ref{thm:formation-choice}, so that the empirical
		distribution $P_N$ of the visible input states in assembly $j$ converges
		uniformly in probability to the solution of $\dot p=F^j(p)$ on every bounded time interval
		whenever $P_N(0)\to p(0)$ in probability. The selected families have
		size bounded independently of $N$. Each proposal writes one input and
		may read the empirical distribution.
	\end{assemblycorollary}
	\begin{proof}
		Take $S=\{1,\ldots,d\}^N$. For one of the fields write
		$F_a^+=\max(F_a,0)$, $F_a^-=\max(-F_a,0)$ and
		$R=\sum_a F_a^+=\sum_a F_a^-$. Invariance gives $F_a^-=0$ at $p_a=0$.
		At empirical distribution $p$ let each input in state $a$ propose
		state $b\ne a$ at rate
		\[
		\frac{F_a^-(p)F_b^+(p)}{p_a R(p)}
		\]
		when the denominator is positive and at rate zero otherwise.
		These rates define one visible generator for each field.
		Theorem~\ref{thm:formation-choice} places all of them in a common
		proposal law. Compose $M^*$ with the empirical distribution
		map and restrict to each admitted set to obtain $P_N$.
		The number of alternatives $m$ is fixed, so the same group $G$
		works for every $N$, with $d|G|$ selected states per input. The aggregate rate from $a$ to $b$ after selection is
		$N F_a^-F_b^+/R$ for $R>0$. The increment $(e_b-e_a)/N$ gives drift
		$F(p)$ and summed rate times squared jump length $2R(p)/N$, with
		both expressions zero at $R=0$. If $L$ is a Lipschitz constant of $F$,
		Theorem~\ref{thm:master} with zero drift defect and
		$v_N(T)\le2T\|R\|_\infty/N$ gives
		\[
		\mathbb E\sup_{t\le T}\|P_N(t)-p(t)\|
		\le e^{LT}\left(\mathbb E\|P_N(0)-p(0)\|
		+2\sqrt{2T\|R\|_\infty/N}\right).
		\]
		Compactness gives convergence of the initial mean error.
	\end{proof}
	
	\paragraph{Two directions of motion with disjoint packages.}
	For binary visible states, propose $0\to1$ and $1\to0$ at rate one
	when applicable, with their respective group increments. The first
	relation accepts only activation and the second only deactivation.
	Suppose both initial active fractions converge in probability to
	$p_0\in[0,1]$. The limiting fractions solve $\dot p=1-p$ and
	$\dot p=-p$, respectively. Thus $p_+(t)=1-(1-p_0)e^{-t}$ and
	$p_-(t)=p_0e^{-t}$. Their difference $1-e^{-t}$ is independent
	of $p_0$. Each proposal uses only the state of the acting package.
	Every proper input tuple has the same number of completions in both
	assemblies. Uniform sampling of admitted tuples even gives the same
	law for the entire visible configuration.
	
	\begin{corollary}[Non-collapse, irreducibility and realization universality of admission]
		\label{cor:foundational-noncollapse}
		Fix $n\ge2$, finite nonempty $A_1,\ldots,A_n$ and nonempty
		$S\subseteq\prod_i A_i$. Use labelled data at one index with a
		fixed unit of time. Let $\mathfrak S_{\rm aut}$ consist of finite
		structural presentations with the following data and properties.
		\begin{itemize}
			\item The $n$ input occurrences have finite selected families.
			A candidate set $W$ of input tuples, a labelled proposal law on
			$W$, the rejection rule above and an ambient map $M^*:W\to S$
			are specified. Suppress a constant output. The admitted set
			$X\subseteq W$ is nonempty.
			\item The restriction $M=M^*|_X$ is onto the fixed labelled set $S$
			and has one autonomous Markov law for all microscopic starts.
			Denote its generator by $B(\mathfrak C)$.
		\end{itemize}
		Use fixed labels for equality of all recorded data, allowing finite
		auxiliary alphabets to vary across the class. Define $U$ to record
		the realized inputs, selected families, signature, interface data,
		$W$, the proposals with their marks and supports, the rejection rule,
		$M^*$ and all proper completion tables $\rho_{\le n-1}$ of
		Example~\ref{ex:restriction-systems}\textup{(i)}. Tables include
		their input alphabets. The descriptor omits $X$ and the restricted
		map $M$, whose domain would reveal $X$.
		
		For parts~\textup{(i)--(iii)} let $Q^1,\ldots,Q^m$ be pairwise
		distinct conservative generators on $S$, with $m\ge2$, and let
		$\mathcal C_m=\{\mathfrak C_1,\ldots,\mathfrak C_m\}$ be
		the assemblies constructed in Theorem~\ref{thm:formation-choice}.
		\begin{enumerate}[label=\textup{(\roman*)}]
			\item $\mathcal C_m\subseteq\mathfrak S_{\rm aut}$ and
			$B(\mathfrak C_j)=Q^j$.
			\item On $\mathcal C_m$ all proper completion tables agree and
			the full admitted sets are pairwise distinct. Consequently
			$\operatorname{ord}_\rho(B)=n$ on this class.
			\item The descriptor $U$ is constant on $\mathcal C_m$ and fails
			to determine $B$ there, even when augmented by incidence,
			proposal-support pair counts, the lift count of each visible state
			and the visible law under uniform sampling of admitted states.
			Any function of these common data also fails.
			\item For every nonempty $S$ as above, the class
			$\mathfrak S_{\rm aut}$ is realization-universal over $U$ for
			the set of conservative generators on $S$. For each finite list
			there is a value $u$ such that every generator in the list belongs
			to $B(U^{-1}(u))$. The value $u$ may depend on the list.
		\end{enumerate}
	\end{corollary}
	
	\begin{proof}
		Surjectivity makes $B$ single-valued. For each $y\in S$ choose
		$x$ with $M(x)=y$. The law started at $x$ fixes the transition
		probabilities from $y$ at all times, hence the generator row at
		time zero by differentiation. Without surjectivity, for example,
		a constant observation $0$ into $\{0,1\}$ leaves the rate from $1$
		to $0$ arbitrary when $0$ is absorbing.
		
		Part~\textup{(i)} follows from the common lifts and the generator
		identity in Theorem~\ref{thm:formation-choice}. For \textup{(ii)},
		the completion formula is independent of $j$ on every proper input
		set. For $j\ne k$ the tuple $(y,(u_j,0,\ldots,0))$ lies in $X_j$
		and outside $X_k$. The full table is $\one_{X_j}$, so on this
		finite class it identifies $j$ and therefore $B$. Distinctness of
		the generators proves the claimed order.
		
		For \textup{(iii)}, each recorded proposal has the same rate,
		mark and support on $W$ for every choice of admission. The private
		units, interfaces and map $M^*$ are fixed. There are $2|G|^{n-1}$
		lifts per visible state, so the visible law is uniform on $S$.
		Apply Proposition~\ref{prop:determination}. For \textup{(iv)}, use
		Theorem~\ref{thm:formation-choice} for any nonempty finite list,
		including a singleton. The same computation gives one common value
		of $U$ for that list. The empty list imposes no further condition.
	\end{proof}
	
	\begin{remark}[What the non-collapse statement asserts]
		\label{rem:noncollapse-scope}
		The indistinguishable data in
		Corollary~\ref{cor:foundational-noncollapse} include the common
		proposals before rejection and all proper \emph{static} counts.
		The accepted channels on $X_j$ and the projected path laws on proper
		subfamilies may depend on $j$. The exact order $n$ is asserted on
		the constructed class $\mathcal C_m$. On a larger class the full
		admitted set alone need not determine a generator if proposals vary.
		The realization statement allows a different common mechanism for
		each finite list.
	\end{remark}
	
	\begin{remark}[Existence and recovery]\label{rem:core-map}
		For a given family of restrictions one can ask whether any
		assembly realizes the specified local data. Where such assemblies
		exist, one can ask whether the observed law is constant over them.
		Example~\ref{ex:restriction-systems}\textup{(ii)} illustrates
		failure of existence. Theorem~\ref{thm:formation-choice} gives
		realizable data for which the second question has a negative
		answer when the list contains distinct generators.
	\end{remark}
	\subsection{Predicting collective quantities from partial information}
	\label{sec:information}
	Fix a class with common labels, units and clocks. Exact reports distinguish
	fibers. A report with bounded error can also confuse nearby fibers.
	Theorem~\ref{thm:radius} quantifies the resulting loss.
	
	\begin{definition}[Information, refinement and error]
		\label{def:information}
		Let $\mathcal C$ be a nonempty small set of objects as in
		Definition~\ref{def:determination}.
		Write $U$ for the descriptor and $B$ for the target on $\mathcal C$.
		
		\noindent\textup{(i)}~\emph{Information.} The equivalence
		$E_U=\ker U$ records equality of descriptor values. For noiseless
		determination we identify descriptors with the same fibers.
		
		\noindent\textup{(ii)}~\emph{Refinement.} Write $U\preceq V$ if $U$
		factors through $V$. A family $(B_j)_{j\in J}$ is sufficiently
		represented by $U$ when each $B_j$ factors through $U$.
		
		\noindent\textup{(iii)}~\emph{Error.} At positive resolution specify
		the descriptor metric $d_U$ and admissible reports. A coordinate
		change must transport this error model. For a target in $(Z,d_Z)$ put
		\[
		\omega_{B|U}(r)=\sup\{d_Z(B(C),B(C')):
		C,C'\in\mathcal C,\ d_U(U(C),U(C'))\le r\}.
		\]
		At $r=0$ this is the supremal fiber diameter. Equal target values
		can occur on nonisomorphic presentations.
	\end{definition}
	
	\begin{remark}[The refinement order]
		\label{thm:lattice}
		By Proposition~\ref{prop:determination}, descriptors up to
		mutual factorization are partitions ordered by refinement, with
		finer partitions higher. They form a complete lattice. Joint
		observations intersect kernels and common coarsening takes the
		equivalence generated by their union. Consequently the least
		refinement of $U_0$ determining $(B_j)_j$ is $(U_0,(B_j)_j)$.
		Every sufficient refinement maps onto this image uniquely over
		$\mathcal C$, hence has at least its cardinality. These facts follow
		by comparing kernels, including the universal and diagonal relations
		for the empty intersection and empty generated join, respectively.
		Appending the targets does not specify a way to
		measure them. In particular the extra data may be unavailable
		on the permitted observation sites.
	\end{remark}
	
	The next theorem combines two classical bounds. Part~(i) gives the
	radius of information~\cite[Chapter~4]{Traub1988} in the present
	setting (see also~\cite{Donoho1994} on optimal recovery).
	Part~(ii) is Le~Cam's two-point bound~\cite{Yu1997}. The descriptor
	specifies which assemblies an observer can distinguish.
	
	\begin{theorem}[Recovery radii and statistical lower bounds]
		\label{thm:radius}
		\textup{(i)}~Suppose the descriptor takes values in a normed real space and the
		target $B$ is real and bounded. Allow any report $v$ in the ambient
		normed space satisfying
		$\|v-U(C)\|\le\eta$. Over arbitrary deterministic decoders $a(v)$,
		with no continuity or statistical measurability requirement, the exact
		worst-case absolute error is
		\begin{equation}\label{eq:radius}
			\inf_a\sup_{C,\,\|v-U(C)\|\le\eta}|a(v)-B(C)|
			=\frac12\omega_{B|U}(2\eta).
		\end{equation}
		For a general metric target, the corresponding radius is the supremum
		of the enclosing radii (centers in the declared output space) of the
		nonempty noisy fibers; it is at least half their supremal diameter.
		For scalar targets the equality at $\eta=0$ also holds in the extended
		sense for unbounded $B$, with infinite error if a fiber is unbounded.
		
		\noindent\textup{(ii)}~Separately, suppose an experiment has probability law $P_C$ on a
		common data space, and let $\widehat B$ be any measurable estimator
		(possibly randomized with independent randomness) of a metric target.
		For every two models $C,C'$ the maximal expected metric error satisfies
		\begin{equation}\label{eq:statlower}
			\sup_{D\in\{C,C'\}}\Ex_D d_Z(\widehat B,B(D))
			\ge \frac{d_Z(B(C),B(C'))}{2}
			(1-\|P_C-P_{C'}\|_{\rm TV}).
		\end{equation}
		For $m$ independent repetitions, the factor on the right can be
		replaced by $(1-\|P_C-P_{C'}\|_{\rm TV})^m$.
		In particular, exact observational equivalence cannot be remedied by
		any number of repetitions of the same retained experiment.
	\end{theorem}
	\begin{proof}
		\textit{(i)}~For the optimal recovery calculation~\cite{Donoho1994}, minimize
		separately on each feasible report fiber, using arbitrarily small
		common slack if a metric center is unattained. The triangle inequality
		gives the half-diameter bound, attained for bounded scalar sets by
		the midrange. Unbounded scalar fibers have infinite radius.
		Two descriptor balls intersect exactly at separations at most
		$2\eta$ by the midpoint test. This uses the full report space.
		For a restricted report set one must take diameters over feasible
		reports only. This gives \eqref{eq:radius}.
		
		\noindent\textit{(ii)}~For the two-point argument~\cite{Yu1997}, integrate the triangle
		inequality for the two losses against the common part of $P_C,P_{C'}$
		(the smaller density relative to their sum). Its mass is
		$1-\|P_C-P_{C'}\|_{\rm TV}$. The larger risk is at least half
		the resulting sum bound. Independent randomization preserves this
		mass, and the product of $m$ copies of the common part is dominated
		by both product laws.
	\end{proof}
	\paragraph{Emergence at changing resolution.}
	Let a report at size $N$ have deterministic error at most $\eta_N$.
	For bounded real targets, \eqref{eq:radius} gives uniform recovery
	with vanishing error exactly when
	$\omega_{B_N\mid U_N}(2\eta_N)\to0$. Equivalently, every sequence
	of pairs with data at distance at most $2\eta_N$ must have target
	differences tending to zero. If the modulus stays positive along a
	subsequence, choose pairs approaching its supremum there.
	
	Suppose now that the model class and normed data space are fixed.
	Write $\epsilon_N=\sup_C\|U_N(C)-U(C)\|$ and
	$\delta_N=\sup_C|B_N(C)-B(C)|$, both finite. For $r\ge2\epsilon_N$,
	\[
	\omega_{B\mid U}(r-2\epsilon_N)-2\delta_N
	\ \le\ \omega_{B_N\mid U_N}(r)\
	\le\ \omega_{B\mid U}(r+2\epsilon_N)+2\delta_N .
	\]
	Indeed the two data distances for a pair differ by at most $2\epsilon_N$
	and the two target gaps by at most $2\delta_N$. Taking suprema over
	the nested sets of pairs gives both bounds. Thus a gap $g$ on a fiber
	of $U$ forces error at least $g/2-\delta_N$ whenever
	$\eta_N\ge\epsilon_N$. More precise reports may distinguish the pair.
	
	In the opposite direction, suppose the class is compact metric, $U,B$
	are continuous and $B$ factors through $U$. Then
	$\omega_{B\mid U}(s)\to0$ as $s\downarrow0$. Otherwise a convergent
	subsequence of pairs would give a positive gap on one fiber.
	The upper bound, applied at $r=2\max(\eta_N,\epsilon_N)$, now gives
	recovery if all three errors vanish. For sampled paths the relevant
	lower bound is \eqref{eq:statlower}.
	\begin{remark}[Prediction on a fiber]
		\label{rem:foundation-status}
		The minimax bound of Theorem~\ref{thm:radius} is classical. The
		construction in Theorem~\ref{thm:formation-choice} identifies how
		large a single fiber of proper completion counts can be in dynamical
		terms. Even with fixed proposals, its observed laws can include any
		prescribed finite list of generators.
	\end{remark}
	
	\Needspace{10\baselineskip}
	\section{Exact reduction and prediction in packaging systems}
	\label{sec:exact-prediction}
	
	A collective observation may preserve the evolution of an assembly
	while losing the identity of the package that changed. We test the
	aggregate law and, when required, each marked channel. The quotients
	act on states of a fixed system with any realization allowed in CD1.
	
	\paragraph{Quotients of a fixed source.}
	Use the state space and its law together with the specified readouts.
	Retain further sorts only when declared. A readout $O$ takes values
	in its attained image, with labels fixed, and on a quotient
	$a:X\twoheadrightarrow A$ the induced readout satisfies $O_A a=O$.
	Use identity maps on common observation labels and comparison spaces,
	the same tests, normalization and clock, and fixed labels for retained
	marks, actions and outcomes. For a list of readouts take their joint
	image. An assertion about the state quotient does not assert existence
	of a corresponding native realization.
	
	For an initialized quotient, give $A$ \emph{exactly} the images
	$a(I)$ of the allowed initial states $I$ or the laws
	$\{a_*\mu:\mu\in\mathcal I\}$ for the prescribed initial laws
	$\mathcal I$. Use the same rule for subsequent arrows. For a factor
	$h$ with $ha=q$, the image through $h$ of the data on $A$ is precisely
	the data on the target of $q$, since $h(a(I))=q(I)$ and
	$h_*a_*\mu=q_*\mu$. Thus any induced exact factor preserving the
	retained sorts satisfies the initialization requirement as well.
	When initialization plays no role one may work with all initial states.
	
	These conventions give a category of surjections with factor maps
	determined on each retained sort.
	In each such category the asserted greatest quotient is universal
	in the sense of Definition~\ref{def:universality}. Its uniqueness
	and the irreducibility of its target follow from
	Proposition~\ref{prop:structural-notions}\textup{(iv)}.
	
	\subsection{Autonomy of a collective observation}
	\label{sec:rigidity}
	
	Let $a:X\twoheadrightarrow Y$ be a surjective observation on a
	nonempty set. Autonomy means the temporal law descends through $a$
	for every microscopic start. The target has state space $Y$ and
	identity readout, so the state and observation maps of the reduction
	are $a$ and $\mathrm{id}_Y$. The following tests concern the stated
	law. If marks must descend, apply the tests to each retained channel
	as well.
	
	\begin{theorem}[Criteria for autonomous descent]
		\label{thm:descent}
		\textup{(i)}~\emph{Semiflows.} A deterministic semiflow $S_t$ descends
		uniquely through $a$ exactly when $a(x)=a(x')$ implies
		$a(S_tx)=a(S_tx')$ for every $t\ge0$. If $a$ is a quotient map,
		continuity of each $S_t$ passes to its factor. Joint continuity passes
		when $\mathrm{id}\times a$ is also a quotient map.
		\par
		\noindent\textup{(ii)}~\emph{One-step relations.} Write
		$R(x)=\{z:(x,z)\in R\}$ for $R\subseteq X\times X$. A relation
		$\bar R$ on $Y$ with $a(R(x))=\bar R(a(x))$ for all $x$ exists exactly
		when $a(x)=a(x')$ implies $a(R(x))=a(R(x'))$. Every finite path of
		$\bar R$ then lifts from every representative of its initial state.
		\par
		\noindent\textup{(iii)}~\emph{Finite generators.} A finite generator
		$Q$ admits a single factor for all initial laws exactly when
		$\sum_{z:a(z)=y}Q(x,z)$ depends only on $a(x)$ and $y$. These sums
		give the unique reduced generator.
		\par
		\noindent\textup{(iv)}~\emph{Finite kernels.} A finite Markov kernel
		$P$ admits a single factor for all initial laws exactly when
		$\sum_{z:a(z)=y}P(x,z)$ depends only on $a(x)$ and $y$. These sums
		give the reduced kernel. Orbits of kernel symmetries satisfy the
		criterion.
	\end{theorem}
	\begin{proof}
		\textit{(i)}~The formula $T_t(a(x))=a(S_tx)$ gives the deterministic
		claims by surjectivity and the quotient topology.\par
		\noindent\textit{(ii)}~The common set $a(R(x))$ defines the successors
		of $a(x)$, and exactness forces that set. Induction on the length
		lifts paths.\par
		\noindent\textit{(iii)}~This is the continuous-time form of strong
		lumpability~\cite{KemenySnell1976}, as recorded in
		Paper~III~\cite{MaDynamical}. Differentiation at zero gives necessity,
		and exponentiating the identity on fiber indicators gives
		sufficiency.\par
		\noindent\textit{(iv)}~This is the Kemeny--Snell
		criterion~\cite[Theorem~6.3.2]{KemenySnell1976} (see
		also~\cite[Theorem~3.4, published edition]{WolferWatanabe2024}). A symmetry permutes the
		summands within each target orbit.
	\end{proof}
	
	Part~\textup{(ii)} uses a law in which consecutive allowed steps can be
	composed freely. History constraints require a state that retains the
	information needed to enforce them. In particular, a retained formation
	witness can be part of that state.
	
	\begin{remark}[Finite closure and limiting autonomy]
		\textup{(i)}~Incidence-preserving symmetry need not act transitively on
		states with the same empirical mean. Hence $M_N$ may fail the criteria
		of parts~\textup{(iii)} and~\textup{(iv)} even when the microscopic
		process is Markov.\par
		\noindent\textup{(ii)}~A large-$N$ autonomous limit is a separate
		statement. Section~\ref{sec:limit} illustrates this distinction
		with shared clocks acting on pairs.
	\end{remark}
	
	\begin{proposition}[Joint factors and the Markov obstruction]
		\label{prop:joint-factors}
		\textup{(i)}~Exact autonomous surjective factors compose. For any small family of
		exact deterministic factors $a_j:X\twoheadrightarrow Y_j$, the joint
		observation $a=(a_j)_j$ onto its image is an exact factor and is the
		coarsest set quotient through which every $a_j$ factors.
		\par
		\noindent\textup{(ii)}~The corresponding joint assertion fails in general for Markov factors.
	\end{proposition}
	\begin{proof}
		\textit{(i)}~Composition follows by substitution. The kernel of the joint map is the
		intersection of the kernels of its components, hence is invariant under
		$S_t$. Any map preserving each component has kernel contained in that
		intersection, and thus uniquely factors onto the joint image.
		\par
		\noindent\textit{(ii)}~For the Markov counterexample take $X=\{0,1\}^3$ with coordinates
		$(a,b,h)$. At $h=0$ flip both visible bits simultaneously at rate one;
		at $h=1$ flip each visible bit separately at rate one. Never change $h$.
		Each single bit is a two-state rate-one Markov factor for all initial
		states. But the joint readout $(a,b)$ does not satisfy the row-sum
		criterion: from visible state $(0,0)$ the rate into $(1,1)$ is one or
		zero according to $h$. This can be realized with auxiliary marked
		channels on the admitted product state set; no native support
		restriction is needed for the counterexample.
	\end{proof}
	
	\subsection{Universal deterministic quotients}
	\label{sec:universal}
	The fiber test checks a proposed quotient. We now fix the readout and ask for
	the coarsest quotient that preserves its entire future.
	
	Here the arrows are surjective maps intertwining the semiflows and
	preserving the readout under the convention of
	Section~\ref{sec:exact-prediction}. Quotient irreducibility concerns
	these arrows. Communication classes of Markov chains and product
	decompositions of packaged structures answer different questions.
	
	For a single deterministic update, Paper~III
	\cite[Proposition~3.29]{MaDynamical} identifies states by their future
	readouts. We apply that argument to a semiflow using every time shift.
	
	\begin{theorem}[Coarsest deterministic observation quotient]
		\label{thm:detquot}
		For a semiflow on a nonempty small set $X$ with readout $O:X\to Z$,
		let $x\sim x'$ mean that $O(S_tx)=O(S_tx')$ for all $t\ge0$.
		The quotient $q:X\to X/{\sim}$ is autonomous and preserves $O$.
		Each surjective exact quotient $a$ preserving $O$ factors uniquely
		onto it over $X$. It is irreducible and uniquely isomorphic over $X$
		to every irreducible such quotient. For finite $X$ it has minimum size,
		attained only up to this isomorphism.
	\end{theorem}
	\begin{proof}
		Time shifts preserve $\sim$, and time zero recovers $O$.
		By Theorem~\ref{thm:descent} the law descends. Every such
		$a$ preserves the entire future readout, so $\ker a\subseteq\sim$.
		The forced map $a(x)\mapsto q(x)$ is a surjective exact factor.
		It preserves the induced readout and maps the initial data onto
		those of $q$ by the image convention.
		Thus $q$ is a universal quotient (Definition~\ref{def:universality}).
		Proposition~\ref{prop:structural-notions}\textup{(iv)} gives
		irreducibility and uniqueness. If $a$ is quotient-irreducible, its
		factor onto $q$ is invertible. Surjectivity of the factor gives the size
		claim.
	\end{proof}
	
	\begin{corollary}[Compact trajectory realization]
		\label{cor:topquot}
		The quotient of Theorem~\ref{thm:detquot} is canonically represented
		by the image of $x\mapsto (O(S_tx))_{t\ge0}$, with the shift action. If
		$X$ is compact Hausdorff, $Z$ Hausdorff, and $O$ and the jointly continuous
		semiflow are continuous, the image with the product topology is compact
		Hausdorff, the quotient map is continuous and quotient, and the induced
		semiflow is jointly continuous. The universal property holds among
		continuous surjective exact quotients onto Hausdorff spaces.
	\end{corollary}
	\begin{proof}
		The trajectory map is continuous coordinatewise with kernel $\sim$
		and intertwines time shifts. It is a closed surjection onto a compact
		Hausdorff image. Its product with the time identity remains closed:
		over a point outside the image of a closed set, finitely many open
		rectangles avoiding that set cover the compact fiber. Intersect their
		time intervals and exclude the image of the uncovered part of $X$.
		This gives an open neighborhood in the complement. Now apply
		Theorem~\ref{thm:descent}. Every other continuous surjection
		onto a Hausdorff image is quotient as well, so the induced factor is
		continuous and a homeomorphism if bijective.
	\end{proof}
	
	\subsection{Finite Markov quotients that preserve interaction marks}
	\label{sec:markovquot}
	For a Markov law, two states can have the same readout and send different
	probabilities to a future readout. We refine the partition until the transition
	sums agree for every retained generator. Fix the generator labels
	and require exact factors for each generator. This also gives a factor
	for their sum when it is the aggregate law. The question here
	concerns the generator for each mark. Recording every event,
	including events within a block, can require more information.
	
	\begin{theorem}[Coarsest common Markov quotient]
		\label{thm:markovquot}
		For finite nonempty $X$, a readout $O$ and conservative generators
		$Q^1,\ldots,Q^m$ ($m\ge1$), start from the readout fibers $\pi_0$.
		Split each current block by equality of the signatures
		\[
		\left(\sum_{z\in C}Q^j(x,z)\right)_{j,\,C\in\pi_n}.
		\]
		After at most $|X|-|\pi_0|$ strict refinements this gives the coarsest
		partition preserving $O$ and strongly lumpable for each generator.
		It has the factorization, irreducibility and minimum-size properties
		of Theorem~\ref{thm:detquot} in this category.
	\end{theorem}
	\begin{proof}
		Use the usual stable-partition argument~\cite{LarsenSkou1991,BaierEtAl2000}.
		Every admissible partition refines $\pi_0$. Its block sums add to
		the sums on any coarser partition, so no refinement step splits an
		admissible pair. Strict steps increase the block count. At stability
		Theorem~\ref{thm:descent} applies to every generator. The induced
		maps are exact by the same addition of rows and unique by surjectivity.
		They preserve the labels and the images of the initial data. As in
		Theorem~\ref{thm:detquot}, every admissible quotient maps onto this
		one. An irreducible quotient has an invertible factor, and at equal
		finite size the factor is a bijection whose inverse preserves the
		induced laws, readouts and initial data.
	\end{proof}
	
	\begin{example}[Aggregate and channel lumpability differ]
		\label{ex:marked}
		Let $X=\{a,b,c\}$ with readout blocks $\{a,b\}$ and $\{c\}$.
		Let $Q^1$ have just the rate-one transition $a\to c$ and $Q^2$ just
		$b\to c$. The aggregate generator has an exact two-state factor, but
		neither marked channel descends to that factor. The marked universal
		quotient has three states. Thus retaining only aggregate evolution can
		lose interaction provenance even when an autonomous reduced law exists.
	\end{example}
	
	\begin{remark}[Limits of quotient universality]
		\label{rem:quotient-universality}
		\textup{(i)}~The preceding quotient theorems concern specified state-and-observation
		categories. A quotient may fail to retain a realized packaging base,
		structural admission, local read/write supports, smooth coordinates, or
		a prescribed finite-dimensional representation. Universality in a
		smaller native category requires that the canonical quotient and all
		factor maps be admissible there. This is a genuine extra hypothesis.
		\par
		\noindent\textup{(ii)}~For example on a three-point identity system with constant readout,
		admit only the identity quotient and two distinct two-block partitions,
		with the induced factor arrows between them. Neither two-block partition
		refines the other; both are irreducible in this restricted category,
		but there is no greatest admissible quotient. The one-block quotient is
		excluded and the only arrows out of either two-block object are
		identities. Thus the original reducible source has irreducible
		quotient targets without having a universal quotient. An
		irreducible source has its identity as universal quotient. \par
		\noindent\textup{(iii)}~The forward condition \textup{(M3)} alone
		does not suffice for irreducibility of initialized quotients.
		On $\{0,1\}$ take identity dynamics and the identity readout.
		The identity on states gives a reduction from allowed starts
		$\{0\}$ to allowed starts $\{0,1\}$, with all other data fixed.
		Both systems have the minimum state count for that readout.
		The inverse fails \textup{(M3)}. The exact image convention
		excludes this enlargement of the initial set.
	\end{remark}
	
	\subsection{When does the rest of an assembly improve a prediction?}
	\label{sec:local}
	
	Consider a replacement that depends only on one part of an assembly
	and leaves its exterior unchanged. We ask when observing the reduced
	exterior improves prediction of the outcome and the reduced successor.
	The acting part and its exterior can each be an entire formation.
	Their finite relation of admitted completions may be given directly or
	obtained by projecting a witness relation. No coordinate or separator
	representation is required.
	
	Let $X\subseteq U\times E$ be a nonempty finite relation, with both
	projections onto. A state is written $(u,e)$. Here $U$ denotes possible states of the acting part and $E$ those of
	the retained exterior. They may be typed states of subassemblies.
	Define
	\[
	C(u)=\{e:(u,e)\in X\},\qquad
	u\preceq v\quad\Longleftrightarrow\quad C(u)\subseteq C(v).
	\]
	A replacement $u\to v$ with $e$ fixed preserves every completion
	exactly when $u\preceq v$. This is the substitutability condition of
	Freuder~\cite{Freuder1991} applied to the part as a single variable. If the state must keep a particular internal witness, the
	witness must be included in the relevant data.
	
	Fix reductions $p:U\to A$ and $q:E\to B$, with codomains restricted
	to their images. Write $\bar X=(p,q)(X)$. Put
	\[
	U_a=p^{-1}(a),\quad B_a=\{b:(a,b)\in\bar X\},\quad
	U_{ab}=\{u\in U_a:b\in q(C(u))\},\quad
	T_a=\{a'\in A:B_a\subseteq B_{a'}\}.
	\]
	Thus $U_{ab}$ lists the representatives possible after observing the
	exterior, and $T_a$ lists destinations available for every such exterior.
	
	A marked action chooses an outcome in a nonempty finite set $L$ and
	a replacement $v$ by a probability row depending only on $u$, supported
	on $u\preceq v$. Denote the row of the outcome and $p(v)$ by $R_u$.
	For a nonempty set $H\subseteq U$ and a nonempty set of destinations
	$T\subseteq A$ let
	\[
	r(H,T)=\min_{\nu\in\Delta(L\times T)}
	\max_{u\in H}\|R_u-\nu\|_{\rm TV},
	\]
	where $\Delta$ denotes probability laws, extended by zero to
	$L\times A$. Row error is measured uniformly over admitted fine
	sources, for the outcome and the entire reduced successor. A rule with access to the whole reduced state
	may choose any probability law on $L\times\bar X$ at each $(a,b)$.
	
	\begin{assemblytheorem}[The information supplied by an exterior]
		\label{thm:exterior-information}
		The minimum error using the whole reduced state and the minimum error
		using only $a$ to choose a row while keeping $b$ fixed are respectively
		\[
		\varepsilon_{\rm all}=\max_{(a,b)\in\bar X}r(U_{ab},A),
		\qquad
		\varepsilon_{\rm part}=\max_{a\in A}r(U_a,T_a).
		\]
		These two errors coincide for every such action and every nonempty finite
		outcome set if and only if both of the following conditions hold for
		each $a$.
		\begin{enumerate}[label=\textup{(\roman*)}]
			\item There is some $b\in B_a$ with $U_{ab}=U_a$.
			\item If $u\in U_a$ and $u\preceq v$, then $p(v)\in T_a$.
		\end{enumerate}
	\end{assemblytheorem}
	\begin{proof}
		Fix $(a,b)$. Projection onto the mark and the new reduced part
		contracts total variation, giving the first lower bound. A minimizing
		center exists by compactness. Move its mass outside the union of the
		row supports to one point of the union. This operation fixes the rows
		and cannot increase the error. Each destination in that union is
		admissible with $b$, by taking a source representative in $U_{ab}$
		and applying its valid replacement. Inserting the fixed $b$ preserves
		the distances. For a rule using $a$ alone the feasible destinations
		are exactly $T_a$, giving the second formula.
		
		Under \textup{(i)}, one observed exterior already requires a center
		for all rows over $a$. Under \textup{(ii)}, every such row is supported
		on $L\times T_a$. The same transfer of mass gives a feasible center,
		so information about the exterior cannot improve the optimum.
		
		If \textup{(i)} fails at $a$, preserve the state and emit distinct
		deterministic marks for the $s=|U_a|$ representatives. Use one constant
		mark on every other fiber. For $k$ different point masses the radius is
		$1-1/k$, since a center assigns mass at most $1/k$ to at least one
		point and the uniform center attains the bound. Every $U_{ab}$ has
		size strictly less than $s$, so the first error is strictly smaller.
		If \textup{(ii)} fails, use a single outcome, send the offending $u$
		to $v$, and leave all other representatives unchanged. The second
		error is one. The first is at most $1/2$, by mixing the two possible
		destinations equally wherever both occur. This proves necessity.
	\end{proof}
	
	Full lifting, meaning $U_{ab}=U_a$ for every admitted $(a,b)$,
	implies both conditions. In particular an admissible replacement
	can then be performed over each $b\in B_a$. Full lifting is stronger
	than necessary. Take $X=\{(u,0),(v,0),(v,1)\}$, identify $u,v$ under
	$p$, and retain the exterior exactly. Both conditions hold although
	$u$ has no lift over $1$.
	
	\paragraph{When the exterior is informative.}
	Consider two binary input packages with an admission relation
	requiring their states to agree. The admitted pairs are
	$(0,0)$ and $(1,1)$. Take the first package as the acting part.
	For prediction, reduce it to a single label and retain the second
	package exactly. Consider an action that leaves the state unchanged
	and reports the first bit as its mark. With the exterior the mark
	is known. Without it the same row must predict both point masses.
	Reporting either bit with probability $1/2$ is optimal, so
	$\varepsilon_{\rm all}=0$ and $\varepsilon_{\rm part}=1/2$.
	The first condition of Theorem~\ref{thm:exterior-information} fails
	even though the action changes no state.
	
	\Needspace{10\baselineskip}
	\section{Macroscopic limits for observations of packaging systems}
	\label{sec:limit}\label{sec:coarse}
	A collective observation can fail the exact reduction test at every
	size and still approach a deterministic trajectory. For a finite
	continuous-time Markov chain the convergence test uses the admitted
	states (CD1), the generator formed from the channels (CD2), the
	observation (CD3) and the clock (CD4). We distinguish a prescribed
	initialization from uniform control over admitted starts.
	For a finite nonempty set of units with coordinates, one can
	compare averages over the units with averages over the carriers.
	For scalar coordinates and bounded functions $\psi_v$, define
	\begin{equation*}
		m_N(x)=\frac1{|V_N|}\sum_{v\in V_N}\psi_v(x_v).
	\end{equation*}
	A separate package-level functional observable is
	\begin{equation*}
		c_N(x)=\frac1{|\cK_N|}\sum_{K\in\cK_N}
		g_{K,N}(x|_{I_{K,N}}),\qquad |\cK_N|>0.
	\end{equation*}
	For example, take four binary units, the two carriers $\{1,2\}$ and
	$\{3,4\}$, $\psi_v(x_v)=x_v$ and $g_{K,N}=\prod_{v\in I_{K,N}}x_v$.
	Then $1100$ and $1010$ both have unit mean $1/2$, but their carrier
	means are $1/2$ and $0$. Even with identical carrier sizes and unit
	degrees, the unit mean does not determine this functional observation.
	
	\paragraph{One observation at two resolutions.}
	Give the pairs independent rate-one reset clocks as in
	Section~\ref{sec:interaction}. Now allow every initial configuration.
	In $1100$ a single ring can take the active fraction to zero,
	whereas in $1010$ it cannot. The aggregate transition rates
	therefore fail Theorem~\ref{thm:descent}\textup{(iii)}. The same
	obstruction holds at each even $N\ge4$ by setting every further
	bit to zero. We next test whether the active fraction nevertheless
	has a common deterministic approximation.
	\subsection{Finite-time error bounds for collective observations}
	\label{sec:master}
	We use the generator method~\cite{Kurtz1970}. For a localized
	probability estimate see Darling and Norris~\cite[Theorem~4.1]{DarlingNorris2008}.
	The estimate applies to any finite chain. In a packaging system, each
	admitted update contributes to the drift and squared jump size of the
	observation, even when the observation itself is not Markov.
	
	If $X$ is a finite chain with generator $Q$, the
	semigroup identity $P_t h-h=\int_0^t P_s Qh\,ds$ and conditioning
	at the earlier time make
	$h(X_t)-h(X_0)-\int_0^t Qh(X_s)\,ds$ a martingale.
	For a real test $h$ the rate of its squared jumps is
	\[
	Q(h^2)(x)-2h(x)Qh(x)
	=\sum_{z\ne x}Q(x,z)(h(z)-h(x))^2.
	\]
	Its time integral is the predictable quadratic variation, by
	compensating each transition count with its integrated rate.
	For a vector test, the expected squared norm of the martingale
	equals the sum of the expected coordinate brackets.
	These identities give the finite-time bound and the sufficiency
	direction of Theorem~\ref{thm:uniform-law}.
	
	\begin{theorem}[Finite-time generator error bound]
		\label{thm:master}
		Let $X^{(N)}$ be a finite-state continuous-time Markov chain with
		generator $Q_N$ in collective time. Let $Y_N=M_N(X^{(N)})$ take
		values in a common subset $D\subseteq\mathbb R^d$. Define
		\[
		b_N(x)=Q_N M_N(x),\qquad
		a_N(x)=\sum_{z\ne x}Q_N(x,z)\|M_N(z)-M_N(x)\|^2.
		\]
		Suppose $F:D\to\mathbb R^d$ is Lipschitz with constant $L$ and
		$y:[0,T]\to D$ solves $\dot y=F(y)$ with prescribed $y(0)$. Set
		\[
		\delta_N=\Ex\|Y_N(0)-y(0)\|,\quad
		e_N(T)=\Ex\int_0^T\|b_N(X^{(N)}_s)-F(Y_N(s))\|\,ds,
		\quad v_N(T)=\Ex\int_0^T a_N(X^{(N)}_s)\,ds.
		\]
		Then
		\begin{equation}\label{eq:master}
			\Ex\sup_{t\le T}\|Y_N(t)-y(t)\|
			\le e^{LT}\bigl(\delta_N+e_N(T)+2\sqrt{v_N(T)}\bigr).
		\end{equation}
		In particular, if the three error contributions vanish, there is
		uniform finite-time convergence in mean and in probability. Uniqueness
		of the proposed solution of the ordinary differential equation (ODE) in $D$ follows from Lipschitz continuity;
		existence and invariance of $D$ are not inferred from CD1--CD6.
	\end{theorem}
	\begin{proof}
		The martingale $Z_N=Y_N-Y_N(0)-\int_0^\cdot b_N(X^{(N)}_s)\,ds$
		has $\Ex\|Z_N(T)\|^2=v_N(T)$ by the summed coordinate brackets.
		Doob's inequality gives $\Ex\sup_{t\le T}\|Z_N(t)\|\le2\sqrt{v_N(T)}$.
		Subtract the ODE, insert $F(Y_N)$ and apply Gronwall pathwise to
		the running error with the initial discrepancy, integrated absolute
		drift defect and martingale maximum through $T$ as forcing.
		Taking expectations gives \eqref{eq:master}.
	\end{proof}
	
	\begin{corollary}[Channel bounds on drift and noise]
		\label{cor:scaling}
		Suppose $Q_N=\sum_J w_{J,N}Q_{J,N}$ with nonnegative weights and
		conservative channel generators. Let $R_{J,N}(x)$ be the channel exit
		rate and $d_{J,N}(x)$ a bound on the norm of its nonzero-rate
		observation jumps (zero for an empty jump set). Then
		\[
		\|b_N(x)\|\le\sum_J w_{J,N}R_{J,N}(x)d_{J,N}(x),\qquad
		a_N(x)\le\sum_J w_{J,N}R_{J,N}(x)d_{J,N}(x)^2.
		\]
		Uniform total weighted activity $O(N)$ and maximum jump $O(N^{-1})$
		yield $v_N(T)=O(T/N)$ for fixed $T$. This estimate controls fluctuations around the drift. Identification and
		closure of the drift enter separately.
	\end{corollary}
	\begin{proof}
		Expand the generator and the squared-jump sum channel by channel;
		apply the triangle inequality for drift and nonnegativity for the
		second moment. Integrating the uniform bound gives the conclusion.
	\end{proof}
	
	\subsection{A generator criterion for a uniform macroscopic law}
	\label{subsec:uniform-macroscopic}
	Theorem~\ref{thm:master} bounds the absolute drift discrepancy
	along the path. Rapid changes of sign can make that bound large
	even when the path converges. For a fixed family the generators are
	often known, while the variables needed for a closed macroscopic
	equation are uncertain. We use the generator and semigroup methods of
	Kurtz~\cite{Kurtz1970} and Ethier and Kurtz~\cite{EthierKurtz1986} to
	test small corrections to the observation and its squared norm on the
	full admitted space. The space need not have a product representation.
	
	\begin{assemblytheorem}[Uniform deterministic evolution on admitted states]
		\label{thm:uniform-law}
		Let $X^{(N)}$ be finite continuous-time Markov chains on nonempty
		admitted spaces $X_N$, with generators $Q_N$ in collective time.
		Let $M_N:X_N\to D$ take values in a common compact set
		$D\subseteq\mathbb R^d$. Let $F:D\to\mathbb R^d$ be Lipschitz with
		flow $\phi_t$ in $D$. Write $Y_N(t)=M_N(X^{(N)}_t)$. The following
		conditions are equivalent.
		\begin{enumerate}[label=\textup{(\roman*)}]
			\item For each finite $T$,
			$\sup_{x\in X_N}\mathbb E_x\sup_{0\le t\le T}
			\|Y_N(t)-\phi_t(M_N(x))\|\to0$.
			\item There exist functions $f_N:X_N\to\mathbb R^d$ and
			$g_N:X_N\to\mathbb R$ such that, uniformly on $X_N$,
			\[
			\begin{aligned}
				f_N-M_N&\longrightarrow0,&
				Q_Nf_N-F(M_N)&\longrightarrow0,\\
				g_N-\|M_N\|^2&\longrightarrow0,&
				Q_Ng_N-2\langle M_N,F(M_N)\rangle&\longrightarrow0 .
			\end{aligned}
			\]
		\end{enumerate}
	\end{assemblytheorem}
	\begin{proof}
		Suppose \textup{(i)} holds. Denote the transition semigroup by $P^N_t$.
		For $h(y)=y$ or $h(y)=\|y\|^2$, put
		$D_Fh(y)=\left.\frac{d}{dt}h(\phi_t(y))\right|_{t=0+}$ and set
		\[
		u_N=\int_0^\infty e^{-t}P^N_t\bigl((h-D_Fh)\circ M_N\bigr)\,dt .
		\]
		On bounded time intervals \textup{(i)} and uniform continuity allow
		replacement of the integrand's expectation by its value along the
		flow, uniformly in the initial state. The tails are uniformly bounded
		by a constant times $e^{-T}$. Integrating the negative derivative of
		$e^{-t}h(\phi_t(y))$ gives $h(y)$. Thus $u_N-h\circ M_N\to0$
		uniformly. The finite semigroup identity
		$(I-Q_N)u_N=(h-D_Fh)\circ M_N$ gives the other two limits.
		
		Conversely put $d_N=\|f_N\|^2-g_N$ and
		$w_N=Q_Ng_N-2\langle f_N,Q_Nf_N\rangle$. Both tend uniformly to zero.
		The martingale
		\[
		Z_t=f_N(X^{(N)}_t)-f_N(X^{(N)}_0)
		-\int_0^t Q_Nf_N(X^{(N)}_s)\,ds
		\]
		has expected squared norm at $T$ equal to the expected integral of
		$Q_N\|f_N\|^2-2\langle f_N,Q_Nf_N\rangle=Q_N d_N+w_N$.
		Taking expectations in the generator identity for $d_N$ bounds this
		by $2\|d_N\|_\infty+T\|w_N\|_\infty$, uniformly over starting states.
		Doob's inequality makes the expected running maximum of $\|Z_t\|$
		vanish. The integral equation for $Y_N$ now differs from that for the
		flow by at most
		\[
		2\|f_N-M_N\|_\infty+T\|Q_Nf_N-F(M_N)\|_\infty
		+\sup_{t\le T}\|Z_t\|
		\]
		before the Lipschitz error is added. Gronwall's inequality proves
		\textup{(i)}.
	\end{proof}
	
	For example, let a hidden sign $s\in\{-1,1\}$ reverse at rate $N$
	and observe $M_N=s/N$. The limiting flow is constant with $F=0$.
	The raw drift $Q_N M_N=-2s$ does not tend to zero, whereas
	$f_N=g_N=0$ meet the criterion. A condition uniform over all starting
	states is stronger than a limit for one specified initial law.
	The latter may hold even if some admitted states violate the uniform
	test.
	
	\begin{corollary}[Limits under further observation]
		\label{cor:limitcompat}
		Suppose $Y_N$ converges uniformly on $[0,T]$ in probability to a
		deterministic continuous $y$ in a metric comparison space and
		$\Gamma$ is Lipschitz on the relevant domain. If
		$\sup_{t\le T}d(\widetilde Y_N(t),\Gamma(Y_N(t)))\to0$ in probability,
		then $\widetilde Y_N\to\Gamma(y)$ uniformly in probability. If $y$
		is generated by a semiflow and $\Gamma$ is an exact autonomous factor,
		the transported limit is generated by its unique factor semiflow.
	\end{corollary}
	\begin{proof}
		Apply the triangle inequality and Lipschitz bound to the two errors;
		autonomy and uniqueness follow from Theorem~\ref{thm:descent}.
	\end{proof}
	
	\begin{corollary}[Conservation passes to the limit]
		\label{cor:conservation}
		Under uniform finite-time convergence in probability to a deterministic
		continuous $y$, let $C$ be a Lipschitz readout on the common comparison
		space. Suppose $C_N(X^{(N)}_t)=C_N(X^{(N)}_0)$ for all $t\le T$
		almost surely and $\sup_x\|C_N(x)-C(M_N(x))\|\to0$. Then
		$C(y_t)=C(y_0)$ for every $t\le T$.
	\end{corollary}
	\begin{proof}
		The running difference of $C(Y_N(t))$ from $C(Y_N(0))$ is bounded by
		twice the uniform approximation error, by microscopic conservation.
		Uniform convergence and the Lipschitz bound identify its deterministic
		limit with the running difference of $C(y_t)$ from $C(y_0)$, hence
		that difference is zero.
	\end{proof}
	The converse fails. A single irreversible rate-one flip among $N$ bits
	changes the active fraction by at most $1/N$, so a converging initial
	fraction has a constant limit despite the microscopic change.
	
	\subsection{Singleton and pair carriers with a common macroscopic limit}
	\label{sec:paired-limit}
	Use the reset clocks of Section~\ref{sec:interaction}, now allowing
	every initial state. For a partition into singletons or pairs, let
	$k_K(x)$ count the active units in $K$. The active fraction is
	$M_N(x)=N^{-1}\sum_K k_K(x)$. A ring at $K$ changes it by
	$-k_K(x)/N$. Thus for every admitted state
	\[
	b_N(x)=-M_N(x),\qquad
	a_N(x)=N^{-2}\sum_K k_K(x)^2\le 2M_N(x)/N .
	\]
	For a prescribed start $x$, use $y(t)=M_N(x)e^{-t}$ in
	Theorem~\ref{thm:master}. Uniformly over starts,
	\[
	\sup_x\Ex_x\sup_{t\le T}|Y_N(t)-M_N(x)e^{-t}|
	\le 2e^T\sqrt{2T/N}.
	\]
	The uncorrected tests $f_N=M_N$ and $g_N=M_N^2$
	work in Theorem~\ref{thm:uniform-law}, since
	$Q_Ng_N=-2M_N^2+a_N$. With every unit initially active the
	exact scaled variance is still twice as large for disjoint pairs
	as for singletons. A uniform limit for the trajectory settles
	neither exact autonomy nor the magnitude of finite-size noise.
	
	\startpart{Assembly and reduction of packaging systems}{part:assembly}
	
	\section{Local observations and the dynamics of an assembly}
	\label{sec:assembly-reduction}
	When do local reductions preserve the collective dynamics after
	assembly? Even if each input law descends, a reduced tuple may have no
	admitted lift, or a lifted update may violate an interface condition.
	We separate these tests from the choice of how to form the packages.
	In the quotient specialization of Paper~I~\cite[Definition~2.17
	and Example~2.19(ii)]{MaPackaging}, the datum $(X,\sim)$
	realizes a package containing the quotient map $X\to X/{\sim}$.
	An action of $G$ on $X$ gives the orbit quotient
	via $x\sim y$ if and only if $Gx=Gy$.
	
	In access--commutant packaging the input
	algebra $M=M_2(\mathbb C)\otimes I_3$ on
	$\mathbb C^2\otimes\mathbb C^3$ gives the commutant
	$M'=I_2\otimes M_3(\mathbb C)$. Their complex dimensions are
	$4$ and $9$, so no surjective complex-linear algebra homomorphism
	$M\to M'$ exists
	\cite[Example~2.43 and Proposition~2.47]{MaPackaging}.
	
	For a channel example, fix finite nonempty sets $X,L$ and write
	$\Delta(L)$ for the probability laws on $L$. Take as formation
	data the channels $K:X\to\Delta(L)$. In a fixed context let each
	$K$ realize a single carrier with empty interior, candidate space
	$\Delta(L)^X$ and selected family $\{K\}$. The package retains the
	full channel, including its probabilities.
	
	\paragraph{Which states can be identified?}
	Now fix the realized channel and take $X$ as the state space.
	The map $x\mapsto K(\cdot\mid x)$ is a deterministic readout in CD3.
	A sampled label is an experimental outcome. Equal rows give the
	same law for one report. Let $X=\{a,b,c\}$,
	$L=\{0,1\}$ and
	$K(1\mid a)=K(1\mid b)=1/2$, $K(1\mid c)=1$. Apply a deterministic
	update that fixes $a,c$ and sends $b$ to $c$. After one step the
	chance of reporting $1$ is $1/2$ from $a$ and $1$ from $b$.
	The row partition fails the descent test of Theorem~\ref{thm:descent}.
	This test concerns the dynamics on $X$, independently of how
	the channel was formed.
	
	\subsection{When local projection data admit a common realization}
	\label{sec:global-supports}
	In Example~\ref{ex:restriction-systems}\textup{(ii)}, three supports
	agree on their overlaps and admit no common tuple. There is an exact
	criterion for excluding this obstruction for every support atlas.
	Use the finite input set $E$ and the alphabets $D_k$ of
	Example~\ref{ex:restriction-systems}. Let $\mathcal H$ be a family
	of subsets of $E$. A chart $H\in\mathcal H$ records the projection
	$\pi_H(X)$ of the admitted relation $X\subseteq D_E$. Two chart
	records agree on their overlap if their projections to the
	intersection coincide. A realization must have exactly the given
	projection on each chart.
	
	Suppose all $D_k$ are finite and
	nonempty, every nonempty subset of $D_E$ occurs as an admitted set
	and $\mathcal H$ covers $E$. Delete every coordinate with $|D_k|=1$
	from the charts, then discard empty charts and duplicates. Universal
	globalization of supports holds exactly when the remaining cover
	admits a join tree, with the empty cover allowed. A join tree has the
	charts as vertices, with the charts containing each coordinate forming
	a connected subtree.
	
	\begin{proof}[Proof of the support criterion]
		An individually attained support is nonempty. Deleting forced
		coordinates gives a bijection on tuples, so it preserves and reflects
		compatibility and exact extension. The projections to empty charts
		are forced and compatibility identifies duplicates. Conversely each
		nonempty local relation occurs individually by extending it freely
		in the other coordinates. If no coordinate remains, extension is
		immediate.
		
		On a join tree, fix a tuple in any one chart, root the tree there
		and extend to each child by agreement on its intersection with the
		parent. Running intersection makes these choices consistent.
		The natural join therefore projects onto every given relation.
		
		For necessity, join two remaining coordinates by an edge if they
		occur together in a chart. By the acyclicity characterization
		\cite[Theorem~3.4]{BeeriEtAl1983}, failure of a join tree gives
		either an induced cycle of length at least four or a clique contained
		in no chart. In each case use two values $0,1$ on the indicated
		coordinates and fix all other coordinates to one value.
		
		On an induced cycle require equal bits on each edge except one,
		where they must differ. Each chart meets the cycle in at most
		one edge or a single vertex, so these local relations agree on
		overlaps. The cycle conditions have no simultaneous solution.
		
		In the other case choose an inclusion-minimal uncovered clique $D$
		of size $d\ge3$. Each $D\setminus\{i\}$ occurs as a chart trace
		on $D$. On every chart with this trace impose the equation
		$\sum_{j\in D\setminus\{i\}}x_j=b_i$ over $\mathbb F_2$.
		Leave smaller traces free. Every proper projection of each parity
		relation is full, so the atlas is compatible. For odd $d$ choose
		$\sum_i b_i=1$. Summing all equations gives a contradiction.
		For even $d$ put every $b_i=0$. Subtraction forces all bits equal,
		and then all are zero. This sole solution cannot project onto a
		parity relation of size $2^{d-2}$. Thus in both cases exact
		extension fails.
	\end{proof}
	
	\noindent
	The deletion matters even for three charts $AB,AC,BC$. If
	$D_C=\{*\}$, every compatible nonempty support atlas extends as
	$R_{AB}\times\{*\}$, although the original triangle has no join
	tree. For counts or path laws one must instead test extension with
	the respective restriction maps.
	
	\subsection{Coordinate quotients that preserve package carriers}
	\label{sec:native}
	Theorems~\ref{thm:detquot} and~\ref{thm:markovquot} compare
	states by their effect on prescribed readings. We now impose an
	additional condition on the admissible reductions. They must
	act separately on the coordinates and use the same map at every
	occurrence of a given unit. The coarsest such reduction can
	therefore retain distinctions that an unrestricted state quotient
	would erase.
	
	A separate issue is which distinctions survive as the system grows.
	Example~\ref{ex:noncommute} uses a growing count alphabet, whereas
	Theorem~\ref{thm:profile} compares predictive profiles for a fixed
	alphabet.
	
	Here we retain the state interpretation, observation and interaction
	provenance, and composition in (C1)--(C4) of Paper~III~\cite{MaDynamical}.
	Realizing a quotient on a native base also requires the descended
	operations, markings and coherent comparisons of (NQ) in
	Paper~II~\cite{MaStructural}.
	
	\begin{definition}[Coordinate quotients on products]
		\label{def:coordinate}
		\textup{(i)}~Fix a finite nonempty unit set $V$, its selected marked carrier family
		$(I_K)_K$, and finite nonempty alphabets $A_v$. In the full-product
		specialization let $X=\prod_{v\in V}A_v$. Keep the carrier names, incidence,
		read and write sets $W_j\subseteq R_j\subseteq V$, channel names and
		collective clock fixed. Each marked generator $Q^j$ is the extension
		of a local conservative generator on $A_{R_j}$: it changes only $W_j$,
		and its off-diagonal rates depend only on the source and target in
		$R_j$. The aggregate law is $\sum_jQ^j$. Retain a finite list of total
		readouts $O$ on $X$ (including any separately required chart readouts,
		composed with their restrictions). \par
		\noindent\textup{(ii)}~A coordinate quotient is specified by
		equivalences $\theta_v$ on $A_v$ and the product surjection $q_\theta$.
		It is admissible if $O$ factors through $q_\theta$ and each marked
		$Q^j$ is strongly lumpable through $q_\theta$. The new alphabets are
		$A_v/\theta_v$, and the selected charts are their products on $I_K$.
		\par
		\noindent\textup{(iii)}~Comparisons are coordinatewise surjections over the source preserving
		these data, with initial laws pushed forward. This is an output-level
		contract; any additional typed operations, formation or interface
		relations must be preserved by separate tests before calling it a
		realized-base contract.
	\end{definition}
	
	\begin{lemma}[Local tests for coordinate descent]
		\label{lem:locality}
		For the full-product contract, each descended marked law retains its
		declared read and write sets as supports (not necessarily minimal supports).
		Global marked lumpability is equivalent to lumpability of each local
		generator through the coordinate quotient on $R_j$. Chart restriction
		maps commute with the quotient; for any cover, the reduced global state
		space is exactly the join of the reduced chart state spaces.
	\end{lemma}
	\begin{proof}
		For a local source $u\in A_{R_j}$, choose a global extension with a fixed
		outside configuration. Summing rates into a global quotient block with
		that outside coordinate value equals the local generator row sum into
		the corresponding local quotient block, including the diagonal when
		appropriate. Comparing two local representatives with the same quotient
		and using the same outside configuration proves necessity. Conversely,
		for a global source, sums into blocks with different outside quotient
		coordinates vanish; for the other blocks they equal the local sums.
		Local lumpability gives equality for any two global representatives.
		The descended off-diagonal jumps cannot change outside $W_j$ and their
		rates are the local descended row sums. Restrictions commute because
		the maps act independently on coordinates. Full products map onto full
		products, and the join of all reduced product charts over a cover is
		that product. Thus there is no new state-admission obstruction in this
		class.
	\end{proof}
	
	\begin{theorem}[Greatest carrier-preserving coordinate quotient]
		\label{thm:native}
		Under Definition~\ref{def:coordinate}, there is a greatest admissible
		family $\theta^*$ under componentwise inclusion. Its quotient
		preserves the action of each channel generator on functions of the
		reduced state, with the inherited carrier atlas and local supports. Every
		admissible coordinate quotient factors uniquely onto it by admissible
		coordinate maps over the source. It is irreducible relative to this
		contract and uniquely isomorphic over the source to every irreducible
		admissible quotient. Each reduced alphabet and the total reduced state
		space have minimum cardinality among admitted coordinate quotients.
		For a finite list of marks with exactly testable readout equalities
		and marked row sums, a finite construction tests all coordinate
		equivalence families and takes the componentwise join of those
		that pass. The same input convention applies to the refinement
		algorithm below.
	\end{theorem}
	\begin{proof}
		The identity family is admissible. For a finite collection of admissible
		families $\theta^k$, let $E_k=\ker q_{\theta^k}$ on $X$. The kernel $E$
		of the product of their componentwise joins equals the equivalence
		relation generated by $\bigcup_k E_k$. Indeed, one inclusion follows
		from containment; for the converse, change coordinates one at a time
		along finite chains of the constituent equivalences, keeping the others
		fixed. All intermediate configurations belong to the full product.
		For a partition relation $D$, write $\mathcal F_D$ for the real functions
		constant on $D$-classes. Strong lumpability of a finite generator is
		precisely invariance of $\mathcal F_D$ under that generator, as follows
		by testing class indicators. Now $\mathcal F_E=\bigcap_k\mathcal F_{E_k}$,
		so every marked generator preserves $\mathcal F_E$. The readouts are
		constant along each constituent relation and therefore along their
		transitive closure. Thus the componentwise join is admissible. The
		finite collection of all admissible equivalence families has an admissible join
		$\theta^*$, which is greatest. Lemma~\ref{lem:locality} gives its
		local realization in the specified output-level coordinate class.
		For $\theta\subseteq\theta^*$ the unique coordinate factor sends a
		$\theta_v$-class to its $\theta_v^*$-class. The induced marked generators
		intertwine because both source quotient maps intertwine and the first
		is surjective. All other specified data descend coordinatewise. Further
		admissible coarsening of $\theta^*$ would yield a larger admissible
		source family, which is impossible. If another quotient is irreducible,
		its factor to $\theta^*$ must be invertible. Coordinatewise surjectivity
		proves the cardinality assertions. The enumeration gives a finite test. Its running time can depend on the full
		list of candidates.
	\end{proof}
	
	\paragraph{Channel generators and recorded events.}
	Take two bits $(a,h)$ with readout $a$ and separate flip channels.
	The first flips
	at rate one. The second flips at rate one from $h=0$ and two from
	$h=1$. Retaining $a$ alone gives the greatest coordinate quotient.
	The second generator acts as zero on functions of $a$, since its
	diagonal cancels the hidden transition. Yet the probabilities of no
	second-channel event before $t$ are $e^{-t}$ and $e^{-2t}$.
	If the record includes every actual jump, test the sums of
	\emph{off-diagonal} rates for each mark into every reduced block,
	including the source block. This is the outcome test of
	Theorem~\ref{thm:instrument} under the common proposal clock
	of Definition~\ref{def:experiment}, with null proposals separate.
	The marked paths of Theorem~\ref{thm:entropy} retain the jump
	labels.
	
	For the refinement algorithm see
	Proposition~\ref{prop:refine} in Section~\ref{sec:finite-tests}.
	
	\begin{corollary}[Coordinate rigidity and realizability]
		\label{cor:coordinate}
		\textup{(i)}~The source is irreducible under this contract if and only if $\theta^*$ is the
		identity family. Equivalently, irreducibility means that no merger of two
		distinct values at a single coordinate extends to an admissible family when the
		proposed merger initially leaves all other values and coordinates distinct. \par
		\noindent\textup{(ii)}~The unrestricted marked
		quotient of Theorem~\ref{thm:markovquot} is a factor of the canonical
		coordinate quotient. It is realizable by a coordinate quotient exactly
		when its kernel is a product of coordinate equivalences.
	\end{corollary}
	\begin{proof}
		\textit{(i)}~Any nonidentity admissible family identifies a distinct pair at some
		coordinate and is an extension of its elementary merger (the merger
		itself need not be admissible). Conversely such an extension is
		nonidentity. \par
		\noindent\textit{(ii)}~Every coordinate quotient is a marked state quotient, so
		the unrestricted universal property gives the factor. If the unrestricted
		kernel is a product, its coordinate family is admissible and must be
		both coarser than and finer than the greatest coordinate family; the
		converse is immediate.
	\end{proof}
	
	\begin{example}[Coordinate rigidity with a state reduction]
		\label{ex:product-parity}
		Take two binary units, zero marked generator, and retain their parity
		$O(x_1,x_2)=x_1+x_2\pmod 2$. The unrestricted quotient has two states.
		Any nontrivial coordinate merger changes parity for two configurations
		with the other coordinate fixed, so the canonical coordinate quotient
		has four states. Thus even a universal autonomous quotient may be
		inadmissible under a fixed carrier-coordinate interpretation.
	\end{example}
	
	\begin{example}[Constraints can exclude a greatest quotient]
		\label{ex:constraint}
		On $X=\{(0,0),(1,1)\}$ with zero generator, retain the common bit as
		readout. In the analogous image-state contract $q(X)$, either coordinate
		can be collapsed while retaining the other, and each of these reductions
		is irreducible relative to the allowed coordinate coarsenings. Collapsing
		both loses the readout, so no greatest coordinate family exists. The
		componentwise join argument fails because its intermediate states need
		not be admitted. This example does not contradict the full-product result.
	\end{example}
	
	\begin{corollary}[Lifting to realized systems]
		\label{cor:lift}
		Suppose the category of admitted realized native quotients over a fixed
		source decodes into the above coordinate quotient category, with the
		canonical coordinate family in its essential image. Assume the decoding
		is full and faithful on these quotient comparisons (each coordinate
		comparison between decoded objects has exactly one admitted lift).
		Then any native object decoding to the canonical family is universal
		and irreducible in that native category.
	\end{corollary}
	\begin{proof}
		Theorem~\ref{thm:native} supplies the unique coordinate factor from
		every decoded quotient. Fullness lifts it and faithfulness gives
		uniqueness. Any arrow out of the canonical object decodes to an
		isomorphism, whose inverse lifts by fullness; faithfulness makes the
		composites identities. Hence the native object is irreducible. Terminal
		objects are uniquely isomorphic, giving rigidity over the source.
	\end{proof}
	Uniqueness of lifts must hold even between objects with identical decoded
	families.
	
	\subsection{Typed quotients under admission constraints}
	\label{sec:typed-constraints}
	Example~\ref{ex:constraint} shows how admission constraints can
	invalidate independent coordinate reductions. To recover a greatest quotient we
	specify which formation data must descend and when admissible families remain
	closed under joins.
	
	\begin{definition}[Typed quotients under constraints]
		\label{def:typed}
		\textup{(i)}~Fix finite alphabets, a fixed carrier atlas, a nonempty admitted set
		$X\subseteq\prod_v A_v$, and chart sorts $X_I=\operatorname{pr}_I X$,
		including the global sort $X$. Additional finite sorts may be used if their
		quotient equivalences are declared. A family $\theta$ induces on each chart
		sort the relation $E_I(\theta)$ of equality of coordinate quotient values.
		Take the image of the chart as the reduced sort. The chart determines which
		combinations of reduced coordinates occur. \par
		\noindent\textup{(ii)}~A typed signature consists of specified relations on finite
		products of sorts and specified partial operations between such products
		and sorts (including any retained formation operations). A quotient must
		preserve and reflect membership of each relation and definedness of each
		partial operation; on its domain the operation must respect equivalence of
		inputs. Thus the relations and operations descend exactly, including their
		domains. \par
		\noindent\textup{(iii)}~Retained readouts must be constant on quotient classes, and each
		specified global or chart marked generator must be strongly lumpable on
		its own sort. Restriction maps are retained. The native comparison fixes
		all names and sorts, and uses the induced surjections over the source.
		Only operations and relations actually specified are retained; arbitrary
		native formation data are not implicitly included.
	\end{definition}
	
	\begin{theorem}[Join lifting gives a greatest quotient]
		\label{thm:typedjoin}
		In Definition~\ref{def:typed}, suppose the permitted coordinate families
		form a finite join-closed set containing the identity. For each finite
		collection $(\theta^k)_k$ of admissible families and every sort $I$, assume
		\[
		E_I(\bigvee_k\theta^k)=\bigvee_k E_I(\theta^k),
		\]
		where the right side is the equivalence generated within the admitted sort.
		For additional sorts require the same identity for their declared
		relations and identity at the identity family. Then there is a greatest
		admissible family. Its reduced typed system is universal and irreducible
		among these image-state quotients, with a unique comparison over the source
		from every admitted quotient. If extra realization requirements are imposed
		(e.g. exact globalization of chart images or native formation realization),
		the conclusion extends to those requirements only if the joined quotient
		also satisfies them and the induced comparisons are admitted.
	\end{theorem}
	\begin{proof}
		The identity satisfies the stated descent tests. Take any finite collection
		of admissible families. On a sort the functions constant on classes of the
		join are exactly the intersection of the spaces of functions constant on
		each constituent relation. Hence each marked generator preserves this space,
		and each retained readout descends. On a product of sorts the product of
		joined equivalences is the join of the products of constituent equivalences:
		change one input at a time along chains, holding all other inputs fixed.
		Each constituent relation saturates every specified typed relation and
		partial-operation domain, so membership and definedness remain constant along
		those chains. If an operation is defined, all intermediate inputs remain in
		its domain and their outputs form a chain in the output join. This proves
		descent of each operation. The sort join identities identify these joins
		with the coordinate quotient relations. Chart restrictions commute with
		coordinate quotient maps. Thus the joined family satisfies every stated
		test. Joining the finite list of all admissible families gives a greatest
		one. The induced maps on coordinate classes and on each image sort are
		unique by surjectivity; the descended laws, operations and relations are
		consistent since they descend exactly from the same source. Any further
		admitted coarsening would contradict greatestness. The same factorization
		then gives uniqueness up to isomorphism over the source of every
		irreducible quotient. Any additional realization requirements must be checked separately.
	\end{proof}
	
	Acyclic joins concern the existence of global tuples from locally compatible
	ones~\cite{BeeriEtAl1983}. Here each link in a chain of equivalences must lie in
	the admitted sort. The join-lifting hypothesis makes the stability argument for
	block sums~\cite{BaierEtAl2000} work there. It does not ensure that all compatible
	reduced charts globalize, and compatibility of chart marginals alone supplies
	no chain of admissible moves. Whether every compatible atlas of reduced
	charts is realizable is the universal globalization question of
	Definition~\ref{def:compatibility}. For supports over fixed finite
	alphabets, Section~\ref{sec:global-supports} answers
	this question when every nonempty global relation is available.
	Additional typed constraints can exclude the proposed extension.
	
	\begin{corollary}[Quotients of synchronized blocks]
		\label{cor:syncquot}
		Partition the unit set into disjoint nonempty blocks $B$ with nonempty finite
		latent alphabets $L_B$. For $v\in B$ let $\iota_v:L_B\to A_v$ be bijective
		(after restricting alphabets to their admitted projections). Admit precisely
		$x_v=\iota_v(\ell_B)$ for a single $\ell_B\in L_B$ on each block, with latent
		values independent across blocks. Permit only reductions transported from
		one common equivalence on $L_B$ to all coordinates of $B$. Use the typed
		contract above with no additional sorts, and retain any finite collection
		of chart or global readouts, relations, partial operations and marked laws.
		There is a greatest admissible synchronized-block quotient. If the chart
		family covers the units and the graph joining two coordinates of a block
		when they occur in a common chart is connected within every block, the
		image global state space equals the join of its reduced chart spaces.
		Consequently the state-exact assembly requirement also holds. The result
		retains the fixed carrier and chart names; the quotient remains of the
		same synchronized-block form.
	\end{corollary}
	\begin{proof}
		Each chart projection is a product of latent alphabets, one for each block
		meeting the chart, bijectively represented by its visible coordinates.
		Permitted families are componentwise latent equivalences. On each such
		product, chains changing one latent coordinate at a time realize the
		componentwise join, just as in Theorem~\ref{thm:native}. Theorem~\ref{thm:typedjoin}
		applies. The reduced latent alphabets are $L_B/\theta_B$, with the same
		synchronized constraints. Every tuple in the join of reduced charts has
		equal decoded latent classes on any two coordinates of a block occurring
		in a common chart. Connectivity propagates this equality to all coordinates
		of that block. The tuple therefore comes from a global reduced latent
		configuration, which lifts to a fine one. The reverse inclusion holds by
		restriction. This proves exactness for states. Applying Theorem~\ref{thm:reduce} to
		the canonical stochastic law also requires its row-law hypotheses.
	\end{proof}
	
	\begin{example}[Rigidity from typed formation]
		\label{ex:typedrigid}
		Use a single two-coordinate synchronized block with latent alphabet
		$\{0,1,2\}$ and identity dynamics. Retain the readout distinguishing $2$
		from $0,1$. Without additional operations, the greatest synchronized
		quotient merges $0,1$. Add a total formation operation on the global sort
		induced by the latent cycle $0\mapsto1\mapsto2\mapsto0$. The merger
		$0\sim1$ would force $1\sim2$, contradicting the readout. The identity
		is therefore the only admitted quotient. This shows explicitly that a
		formation-preserving quotient can be more rigid than the state-and-law
		quotient. In Example~\ref{ex:constraint}, restricting reductions to
		synchronized coordinate equivalences also restores universality, but
		changes the admissible comparison contract; it does not repair the original
		unrestricted contract.
	\end{example}
	
	\subsection{Refinement by sorts and realization by coordinates}
	\label{sec:sorted}
	Without the coordinate restriction of Theorem~\ref{thm:typedjoin},
	we can refine partitions directly on finite sorts~\cite{PaigeTarjan1987}.
	For total operations and the relation lifting condition, the structural
	refinement is that of Paper~II~\cite[Theorem~2.31 and Eqs.~(2.8)--(2.9)]{MaStructural}.
	Here the signatures also test definedness of partial operations, allow
	a second relation convention and compare the rates of each marked generator.
	
	\begin{theorem}[Coarsest admissible quotient of finite sorts]
		\label{thm:sorted}
		Let finitely many nonempty finite sorts $X_i$ carry specified readouts,
		typed partial operations (including restriction maps), typed relations,
		and finitely many marked Markov generators on each relevant sort. A
		family of sort equivalences is admissible if readouts descend, partial
		operations preserve and reflect definedness and descend on their domains,
		and each marked generator is strongly lumpable. For each retained
		relation $R\subset\prod_{j=1}^k X_{i_j}$ prescribe one of two contracts:
		\begin{enumerate}[label=\textup{(\roman*)}]
			\item membership is preserved and reflected under equivalent arguments;
			\item the image relation has the following lifting property: for every
			image tuple and every position $j$, any chosen representative of its
			$j$th class extends to a fine relation tuple representing that image tuple.
		\end{enumerate}
		Positions are retained even when sorts repeat. Then a greatest admissible
		family exists. Its quotient is universal over the source, irreducible in
		this quotient category, and of minimum cardinality on each sort. For a finite signature and finite readout list, successive partition
		refinement uses polynomially many arithmetic and equality tests
		in the size of the fully expanded tables, including all argument
		tuples and generator entries. With rational rates in binary and
		explicitly encoded labels the bit complexity is polynomial in the
		expanded input length.
	\end{theorem}
	\begin{proof}
		\textit{Refinement for both contracts.}~Initialize the partition $\pi_{i,0}$ of each sort by the common fibers of its readouts (the
		one-block partition if none). At each round split a block by the following
		signatures, computed using the current partitions. For each partial
		operation, each input position and every fixed fine tuple of the remaining
		arguments, record whether the operation is defined and, if defined, its
		output block. For a relation of kind (i), record membership for each
		position and fixed fine context. For kind (ii), record at each position
		and element the set of tuples of current blocks in the remaining
		positions which extend that element to a fine relation tuple. For each
		marked generator record the row sums to every current block on its sort.
		Include the old block label in every signature. Empty tables, nullary
		operations and repeated sorts present no difficulty (a nullary value
		requires no comparison of inputs).
		
		\noindent\textit{Maximality.}~Inductively every admissible family refines the current partitions. For
		operations, definedness agrees on an admitted pair in a fixed context,
		and equal admitted output classes imply equal current classes. Reflected
		relations have equal fine-context membership. For (ii), a witness for
		one representative has an admitted image tuple; lifting with the other
		representative in the specified position gives a witness in the same
		current blocks. The reverse direction is identical. For two states in one admitted block, strong lumpability gives
		equal row sums into each admitted block. Adding these equalities gives
		equal sums into each current block. This step compares only pairs
		already equivalent in the admitted partition.
		Thus no admissible equivalence is ever split. Each strict round increases
		the total number of blocks, so there are at most
		$\sum_i(|X_i|-|\pi_{i,0}|)$ strict rounds. At a stable partition the
		operation and reflected-membership tests extend from one changed argument
		at a time to all arguments; definedness remains constant at each step.
		The kind (ii) signature equality is precisely the required one-position
		lifting property. The row sums give strong lumpability separately for
		every mark. The stable family is itself admissible and contains every
		admissible family. All comparisons to it are unique surjections induced
		by the source; they respect descended operations, relation images and
		marked laws. In kind (ii), the map between two such quotients has the
		lifting property: lift a prescribed intermediate representative to the
		source, use lifting for the coarser quotient, and project back. The
		greatest quotient cannot be coarsened further without violating the
		contract; any irreducible quotient equals it up to isomorphism over the
		source. \par
		\noindent\textit{Cost of refinement.}~Each round takes polynomial work in the expanded table size. It scans the
		tables, groups signatures and sums rows. Each new sum uses entries
		of an original row. With rational input, the product of their denominators
		has bit length bounded by the sum of their bit lengths plus one.
		The numerators after addition also have polynomial bit length.
		Comparing these sums by cross multiplication and comparing the
		explicit labels thus cost polynomial time. The expanded representation may have
		exponentially many states in the number of units.
	\end{proof}
	
	\begin{proposition}[Criterion for coordinate realization]
		\label{prop:coordinate}
		Include all coordinate sorts $A_v$ (restricted to admitted values),
		all admitted chart sorts $X_I$, the global state sort $X$, and the
		coordinate projection maps in the signature of
		Theorem~\ref{thm:sorted}. Write $E_I^*$ for its greatest sorted
		relation on each chart and the global sort and $\theta_v^*$ for that on
		$A_v$. The sorted quotient is represented by these coordinate quotients
		if and only if, on every such sort,
		\[
		E_I^*=\{(x,x'):\ x_v\mathrel{\theta_v^*}x'_v\text{ for all }v\in I\}.
		\]
		If the equalities hold, the canonical sorted quotient is also greatest
		among coordinate quotients satisfying the same tests, provided any
		additional native realization requirements and comparisons are verified.
		Failure of the test alone does not decide greatestness in the coordinate
		category.
	\end{proposition}
	\begin{proof}
		Projection descent implies inclusion in the relation on the right. Its
		kernel is exactly that of the coordinate image map. Equality is equivalent
		to the induced map from $X_I/E_I^*$ to that image being bijective.
		These bijections commute with restrictions and transport all descended
		data. Every admissible coordinate quotient determines a sorted quotient
		by its kernels; greatestness on all sorts proves the asserted factorization
		when the canonical one is admissible. If equality fails, the sorted
		candidate need not lie in the coordinate category at all.
	\end{proof}
	
	\begin{example}[Parity obstructs coordinate realization]
		\label{ex:coordinate-parity}
		Take $X=\{0,1\}^2$, identity dynamics, projections, and retain parity on
		$X$. The greatest sorted relation on $X$ merges equal-parity states and
		forces the coordinate sorts to be indiscrete (both coordinate values
		occur within one parity class). Parity prevents the indiscrete relation
		on $X$, so the kernel test fails. Either nontrivial coordinate merger
		would lose parity; the identity is nevertheless the greatest coordinate
		quotient. This is distinct from nonexistence of a greatest quotient.
	\end{example}
	
	\begin{example}[Lifting without reflection]
		\label{ex:relation}
		On two copies of the binary alphabet let the sole relation be equality,
		with no nonconstant readouts and identity dynamics. Merging both
		alphabets into singletons satisfies one-position lifting: choose the
		same value at the other position. Membership reflection forbids this
		merger and indeed forbids any proper merger on either sort. Thus the
		relation contract, not just its image, affects rigidity.
	\end{example}
	
	\subsection{Assembly and reduction when charts admit a join tree}
	\label{subsec:reduction}
	
	\label{sec:assembly}
	Which reduced tuples lift to a single admitted configuration?
	For this question we specialize to a finite join whose coordinate
	sets admit a join tree. The tree describes the overlaps between
	these sets and may vary with size.
	A join tree is a tree of coordinate sets, called bags, covering
	the coordinates, in which the bags containing any given coordinate
	form a connected subtree. Adjacent bags $I,J$ have separator
	$I\cap J$. The natural join $\Join_I X_I$ consists of the global
	tuples whose restrictions to all bags $I$ belong to $X_I$.
	
	To extend Lemma~\ref{lem:locality}, take a finite join tree with
	$X_I\subseteq A_I$, $X=\Join_I X_I$, coordinate surjections $m_v$, $\bar
	X_I=m_I(X_I)$ and $\bar X=\Join_I\bar X_I$. Assume adjacent charts have
	identical projections on $B=I\cap J$. On each side, every $\bar x_I\in\bar
	X_I$ must lift to $x_I\in X_I$ with $x_I|_B=b$ for \emph{each} projected
	fine tuple $b$ satisfying $m_B(b)=\bar x_I|_B$.
	
	\begin{proposition}[Exact state reduction on trees]
		\label{prop:assembly}
		Under these conditions $m(X)=\bar X$. If the fine local kernels have
		exact local factors and satisfy the row consistency hypotheses of
		Theorem~\ref{thm:reduce}, its state-exactness hypothesis is therefore
		satisfied. If, in addition, each fine row separator reduction is injective
		on its positive separator support, canonical globalization and reduction
		commute exactly by Proposition~\ref{prop:separator-reduction}.
	\end{proposition}
	\begin{proof}
		One inclusion follows by restriction. Given $\bar x\in\bar X$, choose a
		fine lift of its root-chart restriction. Traverse the rooted tree; at
		each child the already chosen separator tuple belongs to the parent
		projection and hence to the child projection by equality. The joint
		lifting condition gives a child lift with that tuple and the required
		coarse values. The running intersection property gives a consistent
		global configuration from these local lifts. It projects to $\bar x$.
		The remaining claims are applications of the cited theorems, whose
		row-law hypotheses are additional to state exactness.
	\end{proof}
	\begin{example}[Coarse join larger than the image]
		\label{ex:assembly}
		Let the two charts be $(u,s)$ and $(s,v)$ with binary alphabets and
		admitted tuples $(0,0),(1,1)$ in both charts. Collapse the separator $s$
		and retain $u,v$. The coarse join contains all four pairs $(u,v)$, while
		the image of the fine join contains only $(0,0),(1,1)$. The joint lifting
		condition fails. This is a state obstruction, even with identity kernels;
		vanishing dynamical discrepancy cannot repair the missing state lifts.
	\end{example}
	
	\paragraph{Reduction of the laws.}
	
	We recall the finite construction of
	Paper~III~\cite[Theorem~9.3]{MaDynamical}.
	Let $X=\Join_I X_I$ be nonempty and project onto each finite bag
	space $X_I$. For every $x\in X$, require the local probability rows
	$p_I=P_I(x_I,\cdot)$ to have common marginals $p_B$ on each
	separator $B=I\cap J$. Root the tree. Draw the root tuple from its
	row, then draw each child's private coordinates from its row
	conditional on the already sampled separator. A zero-probability
	separator is never encountered. By induction each child has its
	prescribed row, since its separator has the required marginal.
	Running intersection prevents conflicting assignments. Multiplying
	these conditional probabilities gives the canonical row
	\[
	P^*(x,y)=\frac{\prod_I p_I(y_I)}
	{\prod_{I-J}p_{I\cap J}(y_{I\cap J})}
	\]
	on the join of the positive local supports, and zero elsewhere.
	Every denominator there is positive. The formula also gives
	independence of the chosen root. Let coordinate maps
	$m_v:A_v\to \overline A_v$ define maps $m,m_I$ on the global and
	local states. Put $\overline X_I=m_I(X_I)$ and
	$\overline X=\Join_I\overline X_I$, and retain the state-exactness
	assumption $m(X)=\overline X$ (this is not automatic). Suppose each
	$P_I$ has an exact stochastic factor $\overline P_I$ through $m_I$.
	The coarse row separator test then holds: choose a lift $x$ of any
	coarse state $\bar x$, and push the fine matching separator marginals
	through the coordinate maps. Write $\overline P^*$ for the resulting
	canonical coarse join.
	
	\begin{theorem}[Commutation defect and path error]
		\label{thm:reduce}
		\textup{(i)}~Under the preceding assumptions put
		$\mu_x=m_*P^*(x,\cdot)$ and $\eta_x=\overline P^*(m(x),\cdot)$.
		For finite laws use the Shannon entropy
		$\mathsf H(p)=-\sum_{i:p_i>0}p_i\log p_i$ and the relative entropy
		$D_{\rm KL}(p\Vert q)=\sum_{i:p_i>0}p_i\log(p_i/q_i)$, taking the
		latter to be $+\infty$ if $q_i=0<p_i$ for some $i$.
		Define the reduction defect
		\begin{align*}
			\Delta(x)&=D_{\rm KL}(\mu_x\Vert\eta_x)\\
			&=\sum_I \mathsf H(\overline P_I(m_I(x_I),\cdot))
			-\sum_{I-J}\mathsf H(\overline p_{I\cap J,x})-\mathsf H(\mu_x),
		\end{align*}
		where $\overline p_{I\cap J,x}$ is the common coarse row separator
		marginal. This defect is finite and nonnegative. Exact commutation of
		canonical globalization with reduction, i.e.
		$m_*P^*(x,\cdot)=\overline P^*(m(x),\cdot)$ for all $x$, holds if and
		only if every $\Delta(x)=0$. In particular it holds if every coarse
		row gluing fiber is rigid. Under a rooted tree ordering,
		$\Delta(x)$ is the sum over added sites of the conditional mutual
		information of the new private variables and the preceding variables
		outside the separator, conditioned on that separator, under $\mu_x$.
		
		\noindent\textup{(ii)}~Let $\varepsilon=\sup_x\|\mu_x-\eta_x\|_{\rm TV}$. If a fine chain with kernel
		$P^*$ starts from $\lambda$, and the coarse canonical chain starts
		from $\bar\lambda$, put $\delta=\|m_*\lambda-\bar\lambda\|_{\rm TV}$.
		Their coarse path laws through time $n$ differ in total variation by
		at most
		\begin{equation}\label{eq:reduction-bound}
			1-(1-\delta)(1-\varepsilon)^n\le\min\{1,\delta+n\varepsilon\},
			\qquad
			\varepsilon\le\min\{1,\sqrt{\tfrac12\sup_x\Delta(x)}\}.
		\end{equation}
		The comparison includes the case where the projected fine chain is
		not Markov. For a size-indexed sequence, a sufficient condition for
		transfer of any limiting law of a common measurable statistic of
		paths through horizons $n_N$ is
		$\delta_N+n_N\sqrt{\sup_x\Delta_N(x)/2}\to0$. This conclusion does not
		supply existence of the limiting law or a stationary-limit exchange.
	\end{theorem}
	\begin{proof}
		\textit{(i)}~Both rows have the same coarse local marginals, by local factorization.
		They are supported on the joined positive coarse row support, and
		$\eta_x$ is positive there. In $D_{\rm KL}(\mu_x\Vert\eta_x)=-\mathsf H(\mu_x)-\Ex_{\mu_x}\log\eta_x$,
		insert the product formula above for the coarse row. Its bag and
		separator terms have the same expectations under $\mu_x$ and
		$\eta_x$, by their matching marginals. This gives the displayed
		entropy difference. The log-sum inequality gives nonnegativity
		and equality exactly when the rows agree, recovering the identity
		of Paper~III~\cite[Theorem~9.1]{MaDynamical}. For the mutual-information
		expression use the entropy chain rule in a parent-before-child order:
		each new site's contribution is the conditional entropy of its
		private variables given the separator minus their conditional entropy
		given the entire preceding union. The differences are the indicated
		conditional mutual informations.
		
		\noindent\textit{(ii)}~For the bound, couple the initial projected fine state with the coarse
		state with equality probability $1-\delta$. One can sample the fine
		initial state conditional on its projection. Whenever the projected
		fine and coarse states agree, couple their next coarse states with
		conditional disagreement at most $\varepsilon$, by maximal coupling
		of $\mu_x$ and $\eta_x$ given the actual fine state $x$. Lift the chosen
		fine next observation by sampling the fine next state conditionally
		under $P^*(x,\cdot)$. On disagreement use any coupling of the two
		correct marginals. This constructs both correct path laws and gives
		probability at least $(1-\delta)(1-\varepsilon)^n$ of no disagreement.
		The probability of disagreement bounds the total variation of paths.
		The last inequality is Pinsker's inequality
		(see~\cite[Lemma~2]{Canonne2022}). Group the event
		where $\mu_x>\eta_x$ and its complement. The log-sum inequality bounds
		relative entropy below by binary relative entropy with parameter
		difference $\|\mu_x-\eta_x\|_{\rm TV}$. The second derivative of binary
		relative entropy in its first parameter is $1/t+1/(1-t)\ge4$, and at
		equality its value and first derivative vanish. Hence the bound is
		$2\|\mu_x-\eta_x\|_{\rm TV}^2$; endpoints follow by limits. Finally
		pushforward cannot increase total variation, so vanishing path error
		transfers convergence of the compared statistics on the declared
		common spaces.
	\end{proof}
	
	\begin{proposition}[Separator criteria for commutation]
		\label{prop:separator-reduction}
		\textup{(i)}~In Theorem~\ref{thm:reduce}, exact commutation holds if for
		every fine row and every edge, the separator reduction is injective
		on the positive fine row separator support.
		\par
		\noindent\textup{(ii)}~For two sites write $B=I\cap J$, and fix one fine row. At a coarse
		separator value $s$ of positive probability $p_s$, denote the conditional
		law of its fine separator $b$ by $\theta_s(b)$. Denote the conditional
		laws of the reduced left and right private coordinates given $b$ by
		$\alpha_b,\beta_b$. Conditional on $s$, commutation holds exactly when
		\begin{equation}\label{eq:sep-covariance}
			\sum_b\theta_s(b)\alpha_b\otimes\beta_b
			=\left(\sum_b\theta_s(b)\alpha_b\right)\otimes
			\left(\sum_b\theta_s(b)\beta_b\right).
		\end{equation}
		Thus each coordinatewise covariance between the two conditional
		probability vectors must vanish. If the positive fiber consists of
		exactly two fine values $b_1,b_2$ with conditional weights $t,1-t$,
		$0<t<1$, this is equivalent to $\alpha_{b_1}=\alpha_{b_2}$ or
		$\beta_{b_1}=\beta_{b_2}$. \par
		\noindent\textup{(iii)}~Its contribution to row total variation is
		exactly
		\begin{equation}\label{eq:sep-two-tv}
			2p_st(1-t)\,\|\alpha_{b_1}-\alpha_{b_2}\|_{\rm TV}
			\|\beta_{b_1}-\beta_{b_2}\|_{\rm TV}.
		\end{equation}
		The total row defect in total variation is the sum of the contributions
		of all coarse separator fibers, with the general conditional covariance
		norm from~\eqref{eq:sep-covariance} for larger fibers.
	\end{proposition}
	\begin{proof}
		\textit{(i)}~At a fine row, the tree construction makes each newly added private
		block independent of preceding variables conditional on its fine
		separator. If that fine separator is a function of the reduced separator
		almost surely, applying coordinatewise maps preserves these conditional
		independences. The reduced row is then the canonical join by the rooted conditional construction above,
		as in Paper~III~\cite[Theorem~9.1]{MaDynamical}. \par
		\noindent\textit{(ii)}~For two sites, conditional on
		$b$ the two private blocks are independent, and the reduced separator
		$s$ is a function of $b$. Thus their conditional joint given $s$ is
		the mixture on the left of~\eqref{eq:sep-covariance}; the coarse
		join uses the product of its conditional marginals on the right.
		When only two $b$ values occur, subtracting the right side from the
		left gives
		\[
		t(1-t)(\alpha_{b_1}-\alpha_{b_2})\otimes
		(\beta_{b_1}-\beta_{b_2}).
		\]
		\par
		\noindent\textit{(iii)}~An outer product vanishes exactly when one factor vanishes, and its
		$\ell^1$ norm is the product of the factors' $\ell^1$ norms. Multiply
		by $p_s/2$ to obtain~\eqref{eq:sep-two-tv}; different separator
		fibers are disjoint. In particular the conditional defect is at most
		$1/2$ in a two-value fiber, with equality possible at $t=1/2$ and
		disjoint private supports on both sides.
	\end{proof}
	
	\begin{example}[Local factors can fail to commute]
		\label{ex:coarse-fail}
		Again take the two binary sites $ab$ and $bc$, with full state spaces.
		At every source state let each next-state row choose the separator bit
		$b'$ uniformly, setting $a'=b'$ and $c'=b'$, respectively. The fine
		canonical kernel is supported on $000,111$ with equal probabilities
		in every row. Reduce $b$ to a single value while retaining $a,c$.
		Each local factor is exact and has a uniform next private bit;
		coarse state exactness holds. The coarse canonical join is now the
		independent uniform law on the four $(a',c')$ pairs, while the projected
		fine row has equal masses on $00,11$. Thus the two kernels differ,
		with $\Delta=\log2$ and total variation $1/2$. The projected fine
		chain is itself Markov in this example, but is not the canonical
		coarse joining of the local factors. The missing dependence is
		created by discarding the shared separator bit. Two-site rigidity
		of the coarse gluing fiber would exclude this phenomenon. Starting at
		matching point-mass initial states, the next $n$ projected fine pairs
		are independent uniform diagonal pairs, whereas the coarse chain
		assigns probability $2^{-n}$ to all $n$ pairs being diagonal. The former
		path law is the latter conditioned on this event, so the path total
		variation is exactly $1-2^{-n}$. Thus the product-form bound in
		\eqref{eq:reduction-bound} is sharp in this example.
	\end{example}
	
	\Needspace{4\baselineskip}
	\begin{corollary}[Path and stationary errors]
		\label{cor:continuous-stationary}
		\textup{(i)}~Work in the coordinatewise setting of Theorem~\ref{thm:reduce}. Assume
		that the uniformized local kernels satisfy its row consistency, exact
		local factor and state-exactness hypotheses. Choose both global generators by the
		canonical row joins at a common rate $\Lambda$. Write $m:X\twoheadrightarrow Y$ for the reduction,
		$Q,\overline Q$ for these generators and $\delta$ for the
		total variation distance of the projected fine and coarse
		initial laws. With diagonal terms included, put
		\[
		d=\frac12\sup_{x\in X}\sum_{y\in Y}
		\left|\sum_{z:m(z)=y}Q(x,z)-\overline Q(m(x),y)\right|.
		\]
		This is the defect in~\cite[Equation~(108)]{MaDynamical}.
		It satisfies
		\[
		d\le\Lambda\sqrt{\tfrac12\sup_x\Delta(x)},
		\]
		where $\Delta$ is the relative-entropy defect of the uniformized rows in Theorem~\ref{thm:reduce}. Hence the condition
		\[
		\delta_N+T_N\Lambda_N\sqrt{\sup_x\Delta_N(x)/2}\longrightarrow0
		\]
		suffices for finite-window collective transfer. \par
		\noindent\textup{(ii)}~Separately, suppose $\pi$ and $\overline\pi$ are stationary laws of $Q$ and $\overline Q$, and for some $\tau>0$ the coarse semigroup $\overline P_\tau=e^{\tau\overline Q}$ has total-variation contraction coefficient $\kappa<1$. Then
		\begin{equation*}
			\|m_*\pi-\overline\pi\|_{\rm TV}
			\le\min\left\{1,\frac{1-e^{-\tau d}}{1-\kappa}\right\}.
		\end{equation*}
		For size-indexed stationary comparisons, vanishing of the right-hand side is a sufficient transfer condition, not implied by a finite-window comparison alone.
	\end{corollary}
	\begin{proof}
		\textit{(i)}~At the common positive uniformization rate $\Lambda$, the supremum
		of the projected row total-variation distances is $d/\Lambda$, by
		\cite[Equation~(108)]{MaDynamical}. Pinsker's bound in Theorem~\ref{thm:reduce} gives the first estimate. To control paths, use the uniformization argument of
		Paper~III~\cite[Theorem~9.17]{MaDynamical}.
		Condition on the common Poisson clock through time $T$. With $n$
		proposals, the coupling in Theorem~\ref{thm:reduce} keeps
		the projected paths equal with probability at least
		$(1-\delta)(1-d/\Lambda)^n$. Averaging gives a path error at
		most $1-(1-\delta)e^{-Td}\le\delta+Td$, proving the finite-window
		transfer assertion. \par\noindent\textit{(ii)}~Now take stationary fine law $\pi$, matched coarse law $\mu=m_*\pi$ and $T=\tau$. The time-$\tau$ marginals differ by at most $1-e^{-\tau d}$, so $\|\mu-\mu\overline P_\tau\|_{\rm TV}$ has that bound. Stationarity of $\overline\pi$, the triangle inequality, and contraction give
		\[
		\|\mu-\overline\pi\|_{\rm TV}\le1-e^{-\tau d}+\kappa\|\mu-\overline\pi\|_{\rm TV}.
		\]
		Rearrange and use the trivial upper bound one. The size-indexed assertion follows by contraction of total variation under common statistics.
	\end{proof}
	
	\subsection{Controlled experiments and autonomous quotients}
	\label{sec:experiments}
	Drawing on finite word equivalence and predictive
	representations~\cite{Tzeng1992,LittmanEtAl2001}, we distinguish the
	data needed to predict every allowed experiment from the state
	quotients that implement those predictions autonomously.
	
	\begin{definition}[Controlled experiments and proposal clocks]
		\label{def:experiment}
		\textup{(i)}~Let $X$ be a nonempty finite admitted state space, $o:X\to O$ a
		finite retained readout (a tuple of all required readouts), and $A$ a
		finite set of admitted actions. An action $a\in A$ has finitely many
		outcomes $\ell$ and nonnegative matrices $K_{a\ell}$ such that
		$\sum_\ell K_{a\ell}\one=\one$. Given $x$, the entry
		$K_{a\ell}(x,y)$ is the probability of outcome $\ell$ and new state
		$y$. Observe the outcome and the new readout; the initial readout is
		also observed. An experiment uses a finite number of steps, choosing
		its actions using only the previously retained observations, with
		optional independent randomization. Finite shock kernels, identity
		readouts and repair kernels may be included among these actions.
		They must be admitted under the fine structural and temporal contract.
		
		\noindent\textup{(ii)}~For continuous-time finite marked jump laws, one specialization uses a
		common state-independent Poisson proposal clock of rate $\Lambda>0$
		bounding all total exit rates of the finitely many selectable
		generators. The matrices for actual marked jumps are $q_{a\ell}/\Lambda$
		with zero diagonal and the null-outcome matrix is diagonal with entries
		$1-\sum_{\ell,y\ne x}q_{a\ell}(x,y)/\Lambda$. The clock and the null outcome are optional comparison data. Their inclusion as
		intrinsic carrier events is a further choice. Actions can be selected at
		proposals, or by a predictable retained-history rule with the selected
		rate used at each proposal. A shock at an externally declared time
		is a separate kernel. For comparison across models use a common
		clock bound and common outcome meanings. Even when each finite instrument exists, a common native realization of the
		quotients need not follow.
	\end{definition}
	For $c\in O$ let $M_c$ denote multiplication by $\one_{\{o=c\}}$ on column
	functions. Products of $K_{a\ell}$ and $M_c$ applied to $\one$ give word
	probabilities. Omitted readouts are marginalized and simultaneous tests
	intersect.
	
	\begin{theorem}[Minimal predictive information]
		\label{thm:predictive}
		Use all finite open-loop action words, observing the initial readout
		and every outcome and ensuing readout as in
		Definition~\ref{def:experiment}\textup{(i)}. Put
		$V_0=\operatorname{span}\{\one\}$ and iterate
		\[
		V_{r+1}=V_r+\sum_{a,\ell}K_{a\ell}V_r+\sum_{c\in O}M_cV_r.
		\]
		The spaces stabilize to $V_*$ after at most $|X|-1$ strict increases.
		Let $d=\dim V_*$. For two initial probability laws $\mu,\nu$ the
		following are equivalent:
		\begin{enumerate}[label=\textup{(\roman*)}]
			\item $\mu v=\nu v$ for every $v\in V_*$;
			\item all prescribed finite open-loop experiment transcripts have the
			same law;
			\item all finite retained-history adaptive experiment transcripts have
			the same law, under every common admissible policy.
		\end{enumerate}
		A basis of $V_*$ gives a sufficient list of $d$ linear expectations,
		including the normalization, and can be chosen from individual word
		probabilities of operator length at most $|X|-1$. Given the initial
		readout and then an observed outcome/readout at any step, the
		conditional predictive vector is updated using the matrices of the
		operators on $V_*$. In particular no additional state variables are
		needed for the predictions on positive-probability histories. Among
		affine encodings of all initial probability laws that determine all
		these experiment laws, the minimum number of real coordinates is
		$d-1$ (the normalization coordinate can be suppressed).
		For a finite family of models the construction applies to their
		disjoint union using block-diagonal operators and common output labels.
		It then provides a finite separating list for all distinguishable
		initial laws of that family. The dimension bound depends on the size of this finite family and its state
		spaces.
	\end{theorem}
	\begin{proof}
		\textit{Stabilization.}~By induction $V_r$ is the span of words of length at most $r$ applied
		to $\one$. Every strict increase adds at least one dimension, and
		an equality at one round implies invariance and stability at all
		subsequent rounds. This proves termination and the basis assertion.
		\par
		\noindent\textit{Equivalence of (i)--(iii).}~Open-loop cylinder probabilities are exactly the corresponding words
		evaluated against the initial law. Conversely every word is either such
		a cylinder probability, a marginal of one, or zero, by the readout
		interpretation above. For an adaptive policy the probability of each
		specified finite transcript is its fixed-action cylinder probability
		multiplied by the product of the common conditional probabilities of
		choosing the specified actions along that transcript. This includes
		stopping or randomized policies by recording their decisions, so
		(i)--(iii) are equivalent. For a common exogenous Poisson clock,
		condition on its finite proposal history on a bounded horizon and
		apply the same recursion, including any prescribed shock kernels
		in the library. Equality on $V_*$ thus implies equality of the
		corresponding timed records and of their measurable projections.
		The converse for the full proposal record follows by conditioning
		on exactly $n$ proposals, an event of positive probability for
		each $n$ at a positive rate and horizon, and executing the given
		open-loop word. If clock ticks or null outcomes are hidden, this
		last argument need not recover the full proposal experiment.
		
		\noindent\textit{Updating the predictor.}~For a basis $v_1=\one,v_2,\ldots,v_d$, an observation of outcome $\ell$
		and readout $c$ after action $a$ updates the posterior row law to
		$\mu K_{a\ell}M_c/(\mu K_{a\ell}M_c\one)$ when the denominator is
		positive (the initial readout uses just $M_c$). The numerator evaluated
		on every basis vector is computed by invariance of $V_*$. Hence the
		predictive vector is closed under these conditional updates, although
		the updates need not be linear after normalization. \par
		\noindent\textit{Minimal dimension.}~For minimality,
		on the affine hyperplane of probability vectors the map to the $d-1$
		nonconstant basis expectations has rank $d-1$: independence modulo
		constants is equivalent to independence of the functionals on the
		zero-sum row space. Any affine encoding with lower rank has a
		zero-sum direction in its kernel not annihilating $V_*$. Adding and
		subtracting a sufficiently small multiple of this direction at the
		strictly positive uniform law gives two probability laws with the
		same encoding and different word probabilities. This is impossible
		for a sufficient encoding. The disjoint-union assertion follows by
		applying the same proof to the larger finite space.
	\end{proof}
	
	\Needspace{5\baselineskip}
	\begin{theorem}[Coarsest autonomous intervention quotient]
		\label{thm:instrument}
		An equivalence $E$ on $X$ is admissible for a retained experiment
		contract if $o$ is constant on its classes and, for each $a,\ell$ and
		each class $C$,
		\begin{equation}\label{eq:instrument}
			\sum_{y\in C}K_{a\ell}(x,y)=\sum_{y\in C}K_{a\ell}(x',y)
			\qquad(x\mathrel E x').
		\end{equation}
		\par
		\noindent\textup{(i)}~There is a greatest admissible $E^*$. Its quotient is universal and
		irreducible in this category, unique up to isomorphism over $X$, and
		has minimum cardinality. It is obtained by starting with the readout
		partition and repeatedly refining by all the row sums in
		\eqref{eq:instrument} to the current blocks, in at most $|X|-|o(X)|$
		strict rounds. \par
		\noindent\textup{(ii)}~Equivalently, the algebra of all functions constant on
		its blocks is the smallest unital real pointwise algebra containing
		all readout indicators and invariant under the $K_{a\ell}$.
		The equivalence given by equality of the point-state evaluations on
		$V_*$ of Theorem~\ref{thm:predictive} contains $E^*$; it equals
		$E^*$ exactly when it satisfies \eqref{eq:instrument} on its own
		blocks. Closure of $V_*$ under pointwise multiplication is sufficient
		for equality. With typed operations and relations the row-sum tests
		can be added to the refinement of Theorem~\ref{thm:sorted},
		with the same greatestness assertion in that expanded sorted contract.
	\end{theorem}
	\begin{proof}
		\textit{(i)}~Every admissible equivalence refines the initial partition. If it
		refines the current one, its equalities to its own blocks imply
		those to every union of such blocks. No admissible pair is split
		by the next round. A strict round increases the number of blocks;
		at stability the row sums define nonnegative descended instruments
		whose sum is stochastic. The resulting partition is admissible and
		coarser than every admissible partition. The canonical factor maps
		are induced by the source maps and preserve the readouts and all
		instrument row sums. Any additional admissible coarsening must equal
		$E^*$, and any irreducible candidate maps isomorphically to it.
		
		\noindent\textit{(ii)}~For a unital algebra $\mathcal A\subset\mathbb R^X$, group states by
		all evaluations on $\mathcal A$. The algebra contains every function
		constant on these groups: for each group, choose for every other
		group a function separating the two, subtract its value at the other
		group, divide by the nonzero difference, and multiply the resulting
		functions. This constructs the group indicator. Invariance of the
		algebra under the instruments is then precisely the row-sum condition.
		The readout containment is equivalent to refining its partition.
		Smallest invariant algebra and greatest equivalence are thus the same
		construction. This algebra contains every word generating $V_*$,
		which proves the containment of equivalences. If the larger relation
		itself satisfies the tests, greatestness forces equality. If $V_*$
		is an algebra it is invariant and contains the readouts, proving the
		sufficient condition. In the sorted construction the proof of the
		induction is unchanged: row sums to coarser blocks are sums of those
		to finer blocks. Other admissibility tests remain exactly those of
		Theorem~\ref{thm:sorted}.
	\end{proof}
	
	The block test is probabilistic bisimulation with outputs~\cite{LarsenSkou1991,BaierEtAl2000}.
	For each action, put mass $K_{a\ell}(x,y)$ on the labelled successor $(y,\ell)$
	and retain its label together with $o(y)$. For a block $C$, the mass on
	$C\times\{\ell\}$ is the row sum in the test. Refinement computes the coarsest
	stable partition. Trace agreement alone need not imply this
	stability~\cite{BianAbate2017}. Comparing the block algebra with the predictive span
	identifies the additional test for autonomous prediction.
	
	\begin{example}[Predictive equality without autonomy]
		\label{ex:trace}
		Take one unlabelled stochastic step on seven states $x,y,p,q,r,0,1$.
		The readout is $*$ at the first five and the corresponding binary
		value at $0,1$. The two binary states are absorbing. Let $x$ move to
		$p,q$ with probabilities $1/2,1/2$, let $y$ move to $r$ surely, and
		let $p,q$ move to $0,1$ respectively. From $r$ move to $0,1$ with
		probabilities $1/2,1/2$. From both $x,y$, the observed readout remains
		$*$ at step one, then becomes the same fair binary value forever.
		They are indistinguishable by every readout transcript. However
		$p,q,r$ have distinct one-step binary distributions. Hence $x,y$
		have different transition probabilities into the predictive class
		of $p$, and their predictive equivalence fails
		\eqref{eq:instrument}. This discrete-time example concerns states and observations. One can realize it
		on a finite alphabet with the declared whole-law channel. Universality for
		native formation uses a different comparison. It separates predictive sufficiency
		from Markov descent even without unknown parameters or limit errors.
		The same pair shows that trace agreement does not imply
		bisimulation, as discussed after~\cite[Theorem~4]{BianAbate2017}: one
		start randomizes the branch before the last visible step, the other only
		at that step.
	\end{example}
	
	\begin{theorem}[Controlled transcript error bounds]
		\label{thm:approx}
		Take $\delta_0,\delta,\delta_s\in[0,1]$ whenever used.
		Let $m:X\to Y$ be a surjection retaining the declared readout exactly, and let
		$\overline K_{a\ell}$ be coarse stochastic instruments. For every fine state
		and action, assume that the pushforward law of $(\ell,m(y))$ from that state
		lies within total variation distance $\delta$ of the corresponding coarse row. If the initial coarse
		laws differ in total variation by at most $\delta_0$, then for $n$
		steps the observed transcript laws under every common retained-history
		policy differ in total variation by at most
		\begin{equation}\label{eq:tv}
			1-(1-\delta_0)(1-\delta)^n.
		\end{equation}
		For a common Poisson proposal clock of rate $\Lambda$ up to time $T$
		the bound is $1-(1-\delta_0)e^{-\Lambda T\delta}$; if there are also
		$m_s$ fixed shock steps with row error at most $\delta_s$, multiply the
		success term by $(1-\delta_s)^{m_s}$. Thus all common measurable functions of the retained transcript
		with values in $[0,1]$ and their optimal or minimax values over the same policy and shock
		classes differ by no more than the corresponding bound. This does
		not require continuity of the survival or recovery event. It makes
		no uniform relative-entropy bound from TV alone, nor a comparison
		of policies with different retained information.
	\end{theorem}
	\begin{proof}
		Use the coupling argument for trace error
		(cf.~\cite[Theorem~4]{BianAbate2017}). Couple the initial coarse states
		maximally. While states and transcripts agree, share the action
		randomization, couple the two outcome-and-state rows maximally
		and sample the fine successor conditionally. The probability of
		continued agreement is at least $1-\delta$ per step. Multiplying
		the conditional bounds gives \eqref{eq:tv}. For a shared
		Poisson clock condition on its times and use
		$\Ex(1-\delta)^J=e^{-\Lambda T\delta}$ for its count $J$.
		Shock steps contribute their own factors. Bounded payoffs and
		common suprema and infima preserve the uniform error bound.
	\end{proof}
	For matched clocks and fixed $T$, bounded payoffs transfer when
	$\delta_{0,N},\Lambda_N T\delta_N$ and total shock error vanish. The
	trajectory estimate of Proposition~\ref{prop:resiliencetransfer} avoids
	row matching but requires margins for discontinuous tests.
	Theorem~\ref{thm:recovery-region-transfer} uses the transcript bound
	directly for recovery events.
	
	\subsection{Predictive complexity of independent carrier components}
	\label{sec:complexity}
	
	At each size, Theorem~\ref{thm:predictive} gives the dimension needed for
	prediction and Theorem~\ref{thm:instrument} gives the coarsest autonomous
	quotient. We compare their growth when experiments retain component labels and
	when they report only histograms.
	
	\begin{definition}[Predictive and autonomous complexity]
		\label{def:complexity}
		Fix a finite controlled experiment contract on the fine state space $X_N$. Specify the retained
		carrier identities, outcome counts, correlations, interventions and
		initial-law mixtures.
		
		\noindent\textup{(i)}~\emph{Predictive complexity.} For the invariant
		word span $V_{*,N}$ of Theorem~\ref{thm:predictive}, let
		$E_{P,N}$ identify states with equal evaluations on that span.
		The predictive dimension $d_N$ includes the constant function, and
		$k_N$ counts distinct point-state signatures. Thus
		\[
		d_N=\dim V_{*,N},\qquad k_N=|X_N/E_{P,N}|.
		\]
		The affine dimension on all initial laws is $d_N-1$. Restricting the
		initial laws may lower the minimum dimension.
		
		\noindent\textup{(ii)}~\emph{Autonomous complexity.} Let $E_N^*$ be
		the greatest admissible instrument equivalence. The minimum cardinality
		of an autonomous fine-state quotient is $m_N=|X_N/E_N^*|$, with
		$1\le d_N\le k_N\le m_N\le |X_N|$. A native formation-preserving
		quotient may require more states or additional admissibility tests.
		
		\smallskip\noindent When meaningful, compare $\log d_N$ and $\log m_N$,
		possibly per persistent unit by dividing by $N$. These
		contract-dependent quantities carry no general interpretation as
		running times or thermodynamic entropies.
	\end{definition}
	Word functions are constant on predictive classes, so $d_N\le k_N$.
	Theorem~\ref{thm:instrument} gives $k_N\le m_N$.
	
	\begin{theorem}[Labelled and anonymous product complexity]
		\label{thm:tensor}
		Let a fixed nonempty finite admitted carrier component have a finite
		controlled instrument library, predictive space $V$ of dimension $d$,
		$k$ distinct point-state predictive signatures and $m$ autonomous quotient
		classes. Take $n$ independent copies, with product-admitted state space
		$X^n$. For components of fixed size $b$ the persistent-unit count is
		$N=bn$. Conditional on a fine configuration and chosen actions, updates
		in different copies use independent innovations. The following contracts
		have the stated exact complexities.
		\begin{enumerate}[label=\textup{(\roman*)}]
			\item In the labelled contract, independently address any component,
			allow the other components to remain idle, and retain all labelled local
			readouts and outcomes. Then the word span is $V^{\otimes n}$ and
			\[
			d_N=d^n,\qquad k_N=k^n,\qquad m_N=m^n.
			\]
			\item In the anonymous contract, apply the same local instrument to all
			components, independently conditional on the current configuration.
			Retain only histograms of local readouts and outcome labels. In addition
			to the ordinary synchronous actions admit the following single compound
			probe: choose a basis $v_1=\one,v_2,\ldots,v_d$ of $V$ consisting of
			individual finite word probabilities. Independently in each component
			choose a basis experiment $j$ with fixed probability $\pi_j>0$,
			$\sum_j\pi_j=1$, perform its declared finite local protocol, and return
			the category $j$ and a success bit for that word. Retain the histogram
			of these joint category--bit labels, not their assignment to components.
			The protocol leaves the component in its resulting local state; the
			unit state and outcome probability are described by a nonnegative
			instrument kernel. For $v_1$ one can use an identity step with certain
			success. This is an admitted compound action only when these local
			protocols and independent selections are permitted by the comparison
			contract. Its local action and outcome alphabets do not grow with $n$.
			The collective histogram alphabet does grow with $n$.
			
			The anonymous word span is the symmetric part of $V^{\otimes n}$, and
			\begin{equation}\label{eq:symdim}
				d_N=\binom{n+d-1}{d-1},\qquad
				k_N=\binom{n+k-1}{k-1},\qquad
				\binom{n+k-1}{k-1}\le m_N\le\binom{n+m-1}{m-1}.
			\end{equation}
			In particular if $k=m$ the anonymous autonomous quotient is exactly the
			histogram of component autonomous classes. For $k\ne m$ the formula gives lower and upper bounds on the cardinality.
		\end{enumerate}
		Both predictive-dimension assertions are for all initial probability laws,
		including correlated laws on the product-admitted state space. The
		anonymous dimension is unchanged if the initial-law class is restricted
		to all permutation-invariant laws. Independence of initial components
		is not required for these assertions. The comparison concerns two
		explicitly different retained experiment contracts, not invariance of
		complexity under a change of contract.
	\end{theorem}
	
	\begin{proof}
		\textit{(i)}~Identify tensor products of functions on $X$ with functions on the
		Cartesian power, by evaluating the factors separately. This map is
		injective (extend any basis of $V$ to a basis of $\mathbb R^X$ and use
		its tensor basis). The labelled instrument and readout operators
		preserve $V^{\otimes n}$. Conversely, by addressing one component at a
		time and marginalizing unneeded readouts and outcomes, one can evaluate
		an arbitrary product of local word probabilities. These products span
		$V^{\otimes n}$. Evaluating a tensor with $\one$ in every slot but one
		recovers each local predictive signature, giving $k^n$ classes. The
		smallest invariant function algebra for the labelled contract contains
		each lifted local invariant algebra: it contains the lifted readout
		indicators and is closed under the separately addressed operators and
		pointwise products. It therefore contains their products, i.e. all
		functions constant on the componentwise autonomous classes. Conversely
		that algebra is invariant and contains the labelled readouts. The
		algebra characterization in Theorem~\ref{thm:instrument} proves
		the formula for $m_N$.
		
		\noindent\textit{(ii)}~For anonymity, every operator for a histogram of readouts or of outcomes
		is a sum of local tensor operators, summed over all labelled assignments
		having the prescribed histogram. It preserves $V^{\otimes n}$ and commutes
		with permutations. The compound probe kernels have the same invariance:
		for the selected protocol, the success kernel is the product of its
		local outcome and readout operators, and the failure kernel is the sum
		over its complementary transcripts. Both are nonnegative and preserve
		$V$. The success probability of category $j$ is $\pi_j v_j(x)$.
		Thus the anonymous span is contained in the symmetric subspace. For
		nonnegative integers $r_1,\ldots,r_d$ with $\sum_j r_j=n$, the probability
		of the one compound-probe event in which every component succeeds and
		$r_j$ of them select category $j$ is
		\[
		\left(\prod_j\pi_j^{r_j}\right)
		\sum_{(j_1,\ldots,j_n):\,\#\{i:j_i=j\}=r_j}
		\prod_{i=1}^n v_{j_i}(x_i).
		\]
		These are nonzero multiples of the symmetric tensor basis, one for each
		weak composition of $n$ into $d$ parts. They are linearly independent
		by the tensor basis, span the invariant subspace under permutations,
		and are retained word probabilities (sum over irrelevant readouts).
		Counting gives the first equality in \eqref{eq:symdim}.
		
		The probability-generating polynomial of the compound-probe histogram
		from a point configuration is
		\[
		\prod_{i=1}^n\left\{
		\sum_{j=1}^d\pi_j\big[v_j(x_i)t_{j,1}+(1-v_j(x_i))t_{j,0}\big]
		\right\}.
		\]
		Every factor is a nonzero linear form normalized to one when all
		indeterminates are one. Uniqueness of factorization over the reals
		therefore recovers the multiset of its factors, including repeated
		factors, from the polynomial. Each factor determines the local
		predictive evaluation vector since $\pi_j>0$. Hence indistinguishable
		point configurations have the same histogram of local predictive
		classes. Conversely such configurations agree on every symmetric
		word function just proved to span the predictive space. This gives
		$k_N$. The histogram of local autonomous blocks is an admissible
		quotient: the local readouts and local outcome/final-block probabilities
		are determined by the local blocks, and permuting their assignments
		leaves the joint histogram distribution unchanged. All compound local
		kernels also preserve the local autonomous algebra, by the same
		product and sum argument. This supplies the upper bound; $m_N\ge k_N$
		supplies the lower one. If the two bounds coincide, no admissible
		further coarsening of the block histogram exists.
		
		Finally the anonymous functions are symmetric, so symmetrizing any
		initial law leaves their expectations unchanged. The image of all laws
		in predictive coordinates is consequently identical to the image of
		all permutation-invariant laws. In particular the dimension of its
		affine hull is unchanged, as asserted.
	\end{proof}
	For fixed $d>1$, labelled dimension is exponential and anonymous dimension
	is asymptotic to $n^{d-1}/(d-1)!$. In Example~\ref{ex:trace} the five
	independent functions $\one$, the two binary readout indicators and their
	one-step images span a space invariant under transitions and readout masks,
	as direct substitution shows. Exactly $x,y$ merge predictively, and
	refinement separates them, giving $(d,k,m)=(5,6,7)$. Anonymous copies thus
	have dimension $\binom{n+4}{4}$ and $\binom{n+5}{5}$ predictive classes. Any
	autonomous quotient retains the predictive histogram and its next-step
	expectation. Only $y$ moves to $r$, surely, so the expected next $r$-count
	gives the current $y$-count, hence also the $x$-count. This attains
	$m_N=\binom{n+6}{6}$. For a fully observed binary component, $d=k=m=2$ and
	all three complexities equal $n+1$ anonymously and $2^n$ with labels. Both
	constructions use independent whole-carrier copies.
	
	Part~\ref{part:inference} continues with the approximation
	of predictive means and the complexity of exact laws.
	
	\subsection{Computing the completion test on a join tree}
	\label{subsec:join-completion}
	Return to the finite relation of Section~\ref{sec:local}. For
	an acting state $u$ write $C(u)$ for its admissible exteriors.
	The test $u\preceq v$ means $C(u)\subseteq C(v)$. We retain the
	reductions $p,q$, the marked rows $R_u$ and the radii defined there.
	Theorem~\ref{thm:exterior-information} applies to the actual relation.
	The recursion below additionally assumes a full join.
	
	For a coordinate model the part $u$ can be the state of one
	carrier and $e$ the tuple on the units outside its interior.
	A join tree allows the inclusion $C(u)\subseteq C(v)$ to be
	checked branch by branch.
	
	Use the finite tuple specialization of Paper~I~\cite{MaPackaging}.
	For each named carrier $K$, take
	$\mathsf L_{\mathfrak P}(K)=\prod_{v\in I_K}A_v$ and a nonempty
	selected family $X_K=\mathsf R_{\mathfrak P}(K)$ of admitted tuples.
	Take the carriers as nodes of a finite join tree covering the units and set
	$X=\Join_K X_K$. Distinct nodes may have identical interiors.
	Assume that adjacent packages have the same image on their
	separator. This gives state coverage as in Paper~II~\cite{MaStructural}
	and the acyclic join criterion~\cite{BeeriEtAl1983}. In particular, two
	matching tuples on adjacent nodes extend together, by growing the
	tree from that edge. We work with this specified state assembly.
	Any further formation relations still require the tests of
	Definition~\ref{def:typed}.
	
	For an oriented edge $K\to L$ put $B=I_K\cap I_L$ and let
	$V_{L|K}$ be the union of the interiors on the $L$ side of the cut.
	For a realized tuple $b$ on $B$ put
	\[
	D_{L|K}(b)=\{w\text{ on }V_{L|K}\setminus B:
	(b,w)|_{I_J}\in X_J\text{ for every }J\text{ on that side}\}.
	\]
	Write $b\preceq_{L|K} b'$ when $D_{L|K}(b)\subseteq D_{L|K}(b')$.
	We evaluate the substitutability condition for the entire tuple
	on $I_K$ by applying these comparisons to its branches.
	
	\begin{lemma}[Admissible interface changes]
		\label{lem:interface}
		\textup{(i)}~A replacement $u\to v$ in $X_K$ leaving all units outside $I_K$
		fixed preserves admission for every completion of $u$ exactly when
		\begin{equation}\label{eq:inclusion}
			u|_{I_K\cap I_L}\preceq_{L|K}v|_{I_K\cap I_L}
			\qquad\text{for each neighbor }L\text{ of }K .
		\end{equation}
		Both directions are permitted exactly when the corresponding sets
		of assignments coincide on every branch.
		
		\noindent\textup{(ii)}~One can compute the relations from the leaves toward $K$. To test
		$b\preceq_{L|K} b'$, take each $x_L\in X_L$ with $x_L|_B=b$ and
		replace $b$ by $b'$ in it, obtaining $x'_L$. Require $x'_L\in X_L$
		and, for every neighbor $J\ne K$ of $L$, require
		\[
		x_L|_{I_L\cap I_J}\preceq_{J|L}x'_L|_{I_L\cap I_J}.
		\]
		The test succeeds precisely when all these requirements hold.
	\end{lemma}
	\begin{proof}
		\textit{(i)}~By running intersection, a branch meets $I_K$ exactly in its
		separator. Distinct branches are disjoint outside $I_K$. Hence the
		possible exteriors of $u$ form the Cartesian product of the indicated
		branch sets. Each factor is nonempty by state coverage, so inclusion
		of the products is equivalent to inclusion in each factor.
		This proves \eqref{eq:inclusion} and its two-way version.
		
		\noindent\textit{(ii)}~Within a branch fix $x_L$ over $b$. Every such tuple extends, and
		the choices beyond it again form a product of nonempty branch sets.
		Changing $b$ to $b'$ fixes all entries of $x_L$ outside $B$.
		The only possible new tuple there is $x'_L$. If it is admitted,
		every old exterior remains possible precisely when the product for
		$x_L$ is contained in the product for $x'_L$. A coordinate from $B$
		that occurs farther down a branch lies in each intervening separator,
		so these comparisons account for every changed entry. Applying the
		same product argument recursively proves the test, ending with
		membership in $X_L$ at a leaf.
	\end{proof}
	
	For example, take the three binary interiors $\{a,s\},\{s,b\},\{s,c\}$
	in this path order. Allow every tuple in the first two packages and
	require $c=s$ in the last. A change of $s$ by the first package
	passes the middle package's membership test but cannot leave $c$
	unchanged. The last edge transmits the obstruction to the first.
	
	\paragraph{Optimal reduction of a local action.}
	Use the coordinate maps $m$ and full separator lifting hypotheses
	of Proposition~\ref{prop:assembly}. Fix an action $a$ in
	Definition~\ref{def:experiment} with outcome set $E_a$.
	It reads $u=x|_{I_K}$ alone and samples an outcome $\ell$ and
	replacement $v$ with probabilities $p^K_{a\ell}(u,v)$.
	All positive replacements satisfy \eqref{eq:inclusion}.
	The outside coordinates stay fixed. Write $m_K$ for the coordinate
	map on the package, $\bar X_K=m_K(X_K)$, and
	\[
	R_a(u)(\ell,\bar v)=\sum_{v:\,m_K(v)=\bar v}p^K_{a\ell}(u,v).
	\]
	Let $P_a(x)$ be the law of the outcome and the entire reduced
	successor in $\bar X=m(X)$. Write $\Delta(F)$ for the probability
	simplex on a finite set $F$. The metric recovery principle of
	Theorem~\ref{thm:radius} gives a radius on each global fiber.
	We ask whether the local fibers give the same radius.
	
	\begin{theorem}[Optimal local reduction error]
		\label{thm:local-radius}
		Among all stochastic rows $Q_a(\bar x)$ on $E_a\times\bar X$,
		even those using the entire reduced source, the optimal uniform
		one-step error is
		\begin{equation}\label{eq:local-radius}
			\min_{Q_a}\max_{x\in X}\|P_a(x)-Q_a(m(x))\|_{\rm TV}
			=\max_{\bar u\in\bar X_K}
			\min_{\nu\in\Delta(E_a\times\bar X_K)}
			\max_{u:\,m_K(u)=\bar u}\|R_a(u)-\nu\|_{\rm TV}
			=:\rho_a .
		\end{equation}
		An optimizer reads only the reduced package and leaves the exterior
		unchanged. Exact descent holds precisely when $R_a$ is constant on
		each $m_K$-fiber.
	\end{theorem}
	\begin{proof}
		Apply Theorem~\ref{thm:exterior-information} with
		$U=X_K$, exterior the projection of $X$ onto the units outside $I_K$,
		and reductions $m_K$ and the corresponding exterior coordinate map.
		By Lemma~\ref{lem:interface}, every positive replacement preserves
		all its completions. Root the lifting construction of
		Proposition~\ref{prop:assembly} at $K$. For every admitted reduced
		state, any representative of its restriction to $K$ extends to a
		lift of that same state. Thus full lifting holds in
		Theorem~\ref{thm:exterior-information}. All representatives of a
		given $\bar u$ occur together over every reduced exterior admitted with $\bar u$,
		and state coverage realizes every $\bar u$. The two radii therefore
		agree and reduce to \eqref{eq:local-radius}. A radius vanishes exactly
		when the rows in the corresponding fiber coincide.
	\end{proof}
	
	For example, let a package contain a visible shared bit $s$ and a
	hidden unit $h\in\{1,2,3\}$. An adjacent package contains $s$ and a
	visible bit $v$, with $s\le v$. All local pairs $(s,h)$ are admitted.
	The action setting $s$ to zero and reporting $h$ passes the interface
	test, whereas setting $s$ to one can fail at $v=0$. Forgetting $h$
	satisfies full separator lifting. The three possible rows for the
	first action are point masses at different outcomes. Their diameter
	is one and their radius is $2/3$: some outcome has mass at most
	$1/3$ under any center, and the uniform center attains the bound.
	
	\paragraph{Why the lifting hypothesis matters.}
	Take binary packages on $\{r,h\}$ and $\{h,v\}$. Admit all pairs
	in the first and impose $v=h$ in the second. Forget $h$ and retain
	$r,v$. Every reduced pair $(r,v)$ lifts, but fixing $v$ forces the
	fine separator value $h$. Let the first package report $h$ without
	changing the state. At each $r$ its two local rows are distinct
	point masses, so their optimal error is $1/2$. A rule reading the
	entire reduced state reports $v$ with zero error. Surjectivity
	onto the reduced join alone therefore does not give
	\eqref{eq:local-radius}.
	
	\begin{corollary}[Transfer to collective observations]
		\label{cor:transfer}
		Consider a finite nonempty library of marked actions on a common
		admitted state space $X$ with a common reduction $m$.
		For each action $a$, use any decomposition of the state and reduction
		as in Theorem~\ref{thm:exterior-information}, and put
		$\rho_a=\varepsilon_{\rm part}$ for that action. In the join-tree
		case of Theorem~\ref{thm:local-radius} this gives \eqref{eq:local-radius}.
		Suppose all retained readouts factor through $m$. Set
		$\rho=\max_a\rho_a$. With equal
		initial reduced laws, the local optimizers give transcript error in
		total variation at most $1-(1-\rho)^J$ after $J$ steps under any
		common retained-history policy. Thus if $J_N\rho_N\to0$, any common
		measurable function of the transcript has the same weak limit in
		either model whenever one limit exists in a common metric space.
		For a common Poisson proposal clock on $[0,T]$, the corresponding
		sufficient condition is $\Lambda_N T\rho_N\to0$.
	\end{corollary}
	\begin{proof}
		For each action choose minimizing rows from
		Theorem~\ref{thm:exterior-information}. The resulting instruments on
		the common reduced space satisfy Theorem~\ref{thm:approx} with
		$\delta_0=0$ and $\delta=\rho$.
		The bounds are at most $J\rho$ and $\Lambda T\rho$, respectively.
		Total variation contracts under observation and controls differences
		of expectations of bounded continuous tests.
	\end{proof}
	
	\begin{remark}[What a reduction preserves]
		\label{rem:exact-status}
		Classical indistinguishability and stable partitions preserve readouts
		and transition laws~\cite{KemenySnell1976,LarsenSkou1991,BaierEtAl2000,HermannKrener1977}.
		Predictive spans preserve experiment probabilities~\cite{Tzeng1992,LittmanEtAl2001}.
		Theorems~\ref{thm:native} and~\ref{thm:typedjoin} also require the
		reduction to respect specified packaging data. For partial operations,
		partition refinement~\cite{PaigeTarjan1987} must account for definedness
		(Theorem~\ref{thm:sorted}).
		
		Even exact local factors leave a possible discrepancy in the canonical
		join of Paper~III~\cite[Theorem~9.3]{MaDynamical}.
		Theorem~\ref{thm:reduce} isolates that discrepancy and bounds its
		effect by Pinsker's inequality and maximal coupling. The transcript
		bound in Theorem~\ref{thm:approx} allows policies based on retained
		histories, proposal clocks and shocks (compare~\cite[Theorem~4]{BianAbate2017}).
	\end{remark}
	
	\Needspace{14\baselineskip}
	\section{Finite tests for admission and reduction}
	\label{sec:finite-tests}
	
	Theorem~\ref{thm:exterior-information} tests the value of an exterior
	observation using the completions admitted by the assembly. Listing
	them is always possible in a finite system. We ask when counts on
	separators or queries to individual charts suffice.
	
	\subsection{Refinement and finite admission tests}\label{subsec:refinement}
	Theorem~\ref{thm:native} identifies the greatest coordinate quotient. We
	now ask what must be enumerated to compute it and to test admission.
	
	\begin{proposition}[Computing the greatest coordinate quotient]
		\label{prop:refine}
		The greatest family of Theorem~\ref{thm:native} can alternatively
		be computed without enumerating all equivalence families. Start at each
		coordinate $v$ with the partition identifying $a,b\in A_v$ precisely when
		$O(a,x_{-v})=O(b,x_{-v})$ for every outside configuration $x_{-v}$, for all
		retained readouts. At each step, within each current coordinate block,
		split by equality of signatures consisting of all marked generator row
		sums from $(a,x_{-v})$ into all current global product blocks, indexed by
		all fine outside configurations $x_{-v}$ and channel marks. Iterate until
		no coordinate partition changes. There are at most
		$\sum_v(|A_v|-|\pi_{v,0}|)$ strict simultaneous refinement steps, and
		the final family is $\theta^*$.
	\end{proposition}
	\begin{proof}
		Any admissible family refines the starting partitions by observation
		preservation on configurations differing only at $v$. Conversely the
		initial product preserves the observations, by single-coordinate
		replacement. Suppose an admissible family refines the current family.
		Two values equivalent in that admissible coordinate partition, with
		outside coordinates fixed, give global states in the same admissible
		block. Since each current global block is a union of admissible global
		blocks, marked lumpability implies equality of the signatures. Thus
		the admissible family survives the next refinement. Every strict step
		increases the sum of coordinate block counts. At a stable family,
		row sums are equal under replacement of any one coordinate within a
		block, and hence under all replacements between two states in one
		global product block. It is therefore admissible, and by the induction
		it contains all admissible families. This proves the claim. The test reads the global product tables, whose size can grow exponentially
		with the number of units.
	\end{proof}
	
	Stable partition refinement splits states by their behavior toward current
	blocks~\cite{BaierEtAl2000,PaigeTarjan1987}. Each symbol must pass the readout and
	marked tests in every surrounding coordinate context. Splitting alphabets in
	place of whole states produces the greatest product quotient. The round count
	bounds strict refinements and gives no implementation-time bound of the kind
	studied for unrestricted partitions.
	
	\begin{proposition}[Finite test without join lifting]
		\label{prop:finitecriterion}
		In a finite fixed-atlas coordinate contract with a specified finite set of
		permitted families with the identity admissible, suppose admissibility and
		comparisons are determined by explicit finite tests and by coordinate
		coarsening, respectively. List every family passing the tests, and take
		its componentwise join $\theta^{\dagger}$ in the ambient coordinate
		lattice. A greatest admissible family exists if and only if
		$\theta^{\dagger}$ is permitted and passes the tests. Every maximal
		admissible family yields an irreducible quotient
		(Definition~\ref{def:irreducible}) relative to further
		admitted coordinate coarsenings. If the join fails, no terminal quotient
		exists in this order category.
	\end{proposition}
	\begin{proof}
		A greatest admissible family must dominate all the admissible families and
		is itself on the list, so must equal their ambient join. Conversely a join
		on the list dominates every member. Finiteness gives maximal elements and
		maximality is precisely the absence of a proper further coarsening under
		the assumed comparison rule. A terminal object in an order category is a
		greatest element. Enumeration decides the question exactly. The cost depends on the full search
		space.
	\end{proof}
	
	\subsection{Separators and information preserved by assembly}
	\label{sec:separator}
	For overlapping charts on a fixed atlas or covering tree, small separators
	simplify counting by tree sum--product~\cite{KschischangEtAl2001}. They need not
	reduce the dimension of the predictive space.
	
	\begin{theorem}[Separator counts, entropy and chart queries]
		\label{thm:separatorcount}
		\textup{(i)}~Let $X=\Join_{I\in\mathcal T}X_I\ne\varnothing$ be a nonempty join of
		finite chart spaces on a finite join tree with root $I_0$. Its bags are $I$,
		and $B_I=I\cap\operatorname{parent}(I)$ for $I\ne I_0$.
		Define the integer subtree messages, starting at the leaves, by
		\begin{equation}\label{eq:messages}
			m_I(b)=\sum_{x_I\in X_I:\,x_I|_{B_I}=b}
			\prod_{J:\,\operatorname{parent}(J)=I}m_J(x_I|_{B_J}).
		\end{equation}
		Then the exact count is
		\begin{equation}\label{eq:joincount}
			|X|=\sum_{x_{I_0}\in X_{I_0}}
			\prod_{J:\,\operatorname{parent}(J)=I_0}m_J(x_{I_0}|_{B_J}).
		\end{equation}
		With direct table access the computation uses at most a constant multiple of
		$\sum_I(1+\deg_{\mathcal T}I)|X_I|$ integer additions and multiplications. This
		count treats each arithmetic operation as one step, regardless of bit length.
		If the adjacent separator projections agree and every child chart has
		exactly $c_I$ extensions of each admitted parent-separator tuple, then
		\begin{equation}\label{eq:uniformfiber}
			|X|=|X_{I_0}|\prod_{I\ne I_0}c_I
			=\frac{\prod_I |X_I|}{\prod_{I\ne I_0}|\operatorname{pr}_{B_I}X_I|}.
		\end{equation}
		For general nonconstant extension counts the last product formula need
		not hold.
		
		\noindent\textup{(ii)}~For any law $P$ on $X$, let $P_I,P_{B_I}$ be its chart and separator
		marginals, and $P^{\rm gl}$ the law obtained by drawing the root from
		$P_{I_0}$ and then each child conditionally from $P_I$ given its
		separator. Write $\mathsf H$ for finite Shannon entropy. The exact
		entropy identity is
		\begin{equation}\label{eq:joinentropy}
			\mathsf H(P)=\sum_I\mathsf H(P_I)-\sum_{I\ne I_0}\mathsf H(P_{B_I})
			-D_{\rm KL}(P\Vert P^{\rm gl}).
		\end{equation}
		The uniform law on the admitted join has zero defect, hence its
		$\log|X|$ equals the chart entropy sum minus the separator entropy sum
		computed using its actual marginals. These marginals need not be
		uniform on the separate chart spaces.
		
		\noindent\textup{(iii)}~For a coordinate quotient $m$ satisfying Proposition~\ref{prop:assembly},
		apply these formulas to the reduced charts $\bar X_I$ and the image
		$\bar X=m(X)$. Suppose the retained experiment library contains the
		labelled nondestructive query of every reduced chart, and every other
		retained action and readout descends through $m$ in the sense of
		Theorem~\ref{thm:instrument}. Then its canonical predictive and
		autonomous complexities of Definition~\ref{def:complexity} are
		\[
		d_N=k_N=m_N=|\bar X|.
		\]
		The same conclusion holds for the fine join with its identity quotient
		and labelled full chart queries. The equality uses sequential nondestructive queries. Separate one-time chart
		marginals give a different observation contract.
	\end{theorem}
	\begin{proof}
		\textit{(i)}~For a fixed separator tuple $b$, a subtree assignment consists of its
		root chart state and a compatible assignment in each child subtree.
		By running intersection, different child subtrees have no shared
		coordinate outside the chart of their parent. Once that chart state
		is fixed, their assignments are independent choices in this counting
		argument. Induction therefore gives \eqref{eq:messages}, with
		empty products equal to one, and \eqref{eq:joincount} at the root.
		For each chart row, compute the product of its child messages and add
		it to the entry for its separator tuple (or the root sum). This proves
		the operation count; the integers themselves can grow exponentially.
		If the adjacent projections agree and the stated extension counts
		are constant, every leaf message is constant on its separator
		projection. Inductively the same is true for each internal message,
		with value $c_I$ times the product of its child message values.
		Since $|X_I|=c_I|\operatorname{pr}_{B_I}X_I|$, this gives
		\eqref{eq:uniformfiber}.
		
		\noindent\textit{(ii)}~The conditional construction of $P^{\rm gl}$ has all the required
		chart marginals by induction, with arbitrary conditional choices on
		separator events of probability zero. Running intersection guarantees
		admitted assembly. On every state of positive $P$ mass its probability
		is the root mass times the product of the positive child conditional
		masses. Hence $-\Ex_P\log P^{\rm gl}$ is the sum of the chart entropies
		minus the separator entropies. The same cross-entropy under $P^{\rm gl}$
		equals $\mathsf H(P^{\rm gl})$, because its marginals agree. This proves
		\eqref{eq:joinentropy}. If $P$ is uniform on $X$, then
		$\mathsf H(P)=\log|X|$ is the maximum entropy among laws on $X$;
		$\mathsf H(P^{\rm gl})-\mathsf H(P)=D_{\rm KL}(P\Vert P^{\rm gl})\ge0$
		forces equality. The count product cannot in general be inferred from
		this identity by replacing every marginal by a uniform law. For example, take two charts with a binary separator. Let the private fiber
		counts be $(2,1)$ on the left and either $(2,1)$ or $(1,2)$ on the right. The
		joins have size $5$ and $4$, respectively. The raw count product divided by the
		separator size gives $9/2$ in both cases.
		
		\noindent\textit{(iii)}~For the quotient assertion, Proposition~\ref{prop:assembly} gives
		$\bar X=\Join_I\bar X_I$. All retained word functions on the source
		factor through $m$, by the instrument row-sum tests. Conversely the
		probability of obtaining specified answers to all nondestructive
		chart queries is the indicator of the corresponding global coarse
		state (zero for an inconsistent tuple). These indicators span every
		function on $\bar X$, and separate all its point states. Thus $d_N$ and
		$k_N$ equal $|\bar X|$. The map $m$ is admissible, giving the same upper
		bound for $m_N$, and $k_N\le m_N$ gives equality. The identity case is
		identical. The count measures distinguishable information. Enumerating a global transcript
		with little memory and constructing a dynamical quotient from bag sizes alone
		are separate problems.
	\end{proof}
	
	The identification of join size with the three complexities in
	Theorem~\ref{thm:separatorcount} relies on the ability to query
	charts sequentially without changing the state. For a local action,
	the corresponding information is contained in the possible
	completions of the acting coordinates.
	
	\begin{theorem}[Descent and error for local actions]
		\label{thm:localdescent}
		Under the local action and lifting hypotheses of
		Theorem~\ref{thm:local-radius}, suppose all further readouts
		factor through $m$. Put
		\[
		\delta_a=\max_{m_K(u)=m_K(u')}\|R_a(u)-R_a(u')\|_{\rm TV},
		\qquad \delta=\max_a\delta_a.
		\]
		Global marked descent holds exactly when $\delta=0$. The descended
		actions then preserve the exterior, and under the chart-query
		hypothesis of Theorem~\ref{thm:separatorcount} its count gives
		the canonical quotient size. In general
		$\delta_a/2\le\rho_a\le\delta_a$. Thus a global row error at most
		$\eta$ for action $a$ requires $\delta_a\le2\eta$. With matching
		initial reduced laws one can attain transcript error at most
		$1-(1-\delta)^J$ after $J$ actions, or $1-e^{-\Lambda T\delta}$
		on a common proposal clock of rate $\Lambda$ through time $T$.
	\end{theorem}
	\begin{proof}
		The triangle inequality bounds the diameter by twice the radius.
		Taking a member of each row family as center gives the other bound.
		Apply Theorem~\ref{thm:local-radius} and
		Corollary~\ref{cor:transfer}. When the chart queries separate
		all reduced configurations, no further merger preserves their laws.
	\end{proof}
	These tests concern successive local actions. Simultaneous assembly
	of local stochastic rows requires the separator conditions of
	Theorem~\ref{thm:reduce}. Retained formation relations require
	their own descent tests.
	
	\begin{proposition}[Equal pair data on different parity chains]
		\label{prop:paritychain}
		There exist two connected carrier families of bounded size and degree with
		identical weighted pairwise co-incidence matrices. They share the local
		proposal conventions and have one-bit separators in a declared bag tree. For
		$n$ bags their exact predictive complexities under labelled chart queries have
		ratio $2^n$. In detail, the two admitted-state counts
		(and all three complexities $d_N,k_N,m_N$ under the declared query
		contract) are $2^{2n+1}$ and $2^{n+1}$ respectively. The families may
		have nontrivial local updates including joint changes in neighboring
		bags. The distinction concerns how admission affects complexity. The comparison
		leaves the full passive laws of the fine states unspecified.
	\end{proposition}
	\begin{proof}
		In one bag take the six binary coordinates of the two Pasch
		families in Example~\ref{ex:pasch-energy} and an auxiliary bit $t$
		pinned to zero.
		Impose even parity over each of the triples, and in both libraries add
		the same unary constraint $t=0$ and the same four-coordinate constraint
		$x_1+x_2+x_3+t=0$ over $\mathbb F_2$. Thus there is no need to count a
		duplicate triple as a new support. The Pasch pair lists coincide;
		all extra supports are common. For $\mathcal A$, the admitted
		six-tuples are precisely
		\[
		(a,b,a+b,d,a+d,b+d),\qquad a,b,d\in\mathbb F_2.
		\]
		For $\mathcal B$, before the common four-coordinate constraint they
		are $(a,b,c,a+b,a+c,b+c)$. The common constraint imposes $c=a+b$,
		so these become $(a,b,a+b,a+b,b,a)$. All arithmetic is over
		$\mathbb F_2$. There are respectively eight and four admissible
		bag states. Both the left bit $x_1$ and the right bit $x_6$ are
		surjective. For $\mathcal A$ their joint projection is the entire
		binary square, each tuple with two extensions; for $\mathcal B$ it
		is the diagonal, also with two extensions. In particular, given the
		left bit, the numbers of extensions are four and two.
		
		Take $n$ such bags in a chain, identifying the right bit of one bag
		with the left bit of the next, and keeping all other coordinates
		private. This is a join tree of bags; the original triple constraints
		inside a bag need not themselves form a join tree. All local carrier
		supports have bounded size and each coordinate lies in a bounded
		number of supports, independent of $n$. Both pair projections remain
		equal after identification because the common local labelled pair
		lists are mapped by exactly the same identifications. The count
		formula \eqref{eq:uniformfiber} gives $8\cdot4^{n-1}=2^{2n+1}$
		and $4\cdot2^{n-1}=2^{n+1}$ on $6n+1$ persistent bits (including pins).
		The two chain endpoint constraints are different: the first permits
		arbitrary separator sequences, whereas the second requires equality
		of every successive endpoint bit.
		
		For a nontrivial temporal realization in both cases, allow two updates. Add
		$(0,1,1,1,1,0)$ to the six-tuple of a bag at rate one plus its left bit. Also
		allow simultaneous addition of this vector in two adjacent bags at rate one
		plus the product of their second bits.
		The auxiliary bits and endpoints are unchanged by these updates.
		Both linear admission spaces contain this increment, and the
		simultaneous update therefore preserves every incident constraint.
		Declare the extra support of each such marked channel to be its bag
		or the union of its two neighboring bags; these extra supports are
		identical in both constructions, retain bounded size and degree, and
		do not add further admission constraints. The latter channel couples
		neighboring bag dynamics, so the construction need not have independent
		bag updates. The chain has no assumption of a moving separator.
		Labelled nondestructive queries of the original charts recover every
		bit because the charts cover the units. Equivalently the bag queries
		can be retained. The last assertion of
		Theorem~\ref{thm:separatorcount} gives equality of the three
		complexities with the counts. The ratio is $2^n$. Both the counting and query contracts are essential. The conclusion leaves
		passive scalar observability undecided when only the parity ranks are given.
	\end{proof}
	
	\begin{remark}[Chart queries and pair data]
		\label{rem:finite-tests-status}
		The count and entropy in Theorem~\ref{thm:separatorcount}\textup{(i)--(ii)}
		follow from the sum--product and junction-tree formulas
		\cite{KschischangEtAl2001,WainwrightJordan2008} under running
		intersection~\cite{BeeriEtAl1983}. The query in part~\textup{(iii)}
		can reveal an entire chart. Restricting an observer to pairs can
		leave the global law ambiguous even along a chain
		(Proposition~\ref{prop:paritychain}).
	\end{remark}
	
	\startpart{Macroscopic limits of packaging systems}{part:limits}
	\section{Population limits and fluctuations under carrier interactions}
	\label{sec:population}
	A carrier specifies which units belong together. The update law
	specifies which of them change together. In the reset models of
	Section~\ref{sec:paired-limit}, clock rings act on whole carriers.
	Grouping the units in pairs preserves the drift and changes the
	variance. We compute both effects from the marked jumps, allowing
	carrier membership itself to evolve.
	
	\subsection{Scaling, initial states and type averages}
	
	The scale depends on the law and the quantity being compared.
	For instance, when each $r$-subset of $N$ units carries one clock
	and $1\le r\le N$, a given unit belongs to $\binom{N-1}{r-1}$
	subsets. Giving every clock rate $\binom{N-1}{r-1}^{-1}$ makes the
	total incident rate one. For an extensive Hamiltonian with bounded
	local terms a corresponding normalization is $N/\binom Nr$.
	
	The finite-type and dense-kernel limits below use different convergence
	hypotheses. Sparse families may require local weak limits or label-dependent
	fields. See~\cite{AyiEtAl2026} for general hypergraph mean-field methods.
	
	\paragraph{Type partitions.}
	\label{subsec:typed-partitions}
	Fix a finite type alphabet $\mathcal A=\{1,\ldots,d\}$ and an
	incidence-compatible partition
	\[
	V_N=\coprod_{a=1}^d V_{a,N},\qquad |V_N|=N,\qquad
	N_a=|V_{a,N}|,\qquad N_{\min}=\min_a N_a.
	\]
	Types are additional data. For example, one may use structural orbits.
	Assume $N_a/N\to p_a>0$, so $N_{\min}\to\infty$. For binary coordinates
	define
	\begin{equation}\label{eq:hetero-type-density}
		\mathbf m_N(x)=(m_{1,N}(x),\ldots,m_{d,N}(x)),\qquad
		m_{a,N}(x)=\frac1{N_a}\sum_{i\in V_{a,N}}x_i.
	\end{equation}
	The total density is
	$\overline m_N(x)=\sum_{a=1}^d(N_a/N)m_{a,N}(x)$.
	Even when the type vector has an autonomous limit, its weighted sum
	may fail to have one.
	
	\label{sec:pillars}
	For a fixed comparison in CD6 the triangle inequality gives uniqueness
	of deterministic limits in probability. Weak limits are unique when
	bounded continuous tests separate laws.
	
	\begin{remark}[Clocks and limits]
		\label{rem:clock-limits}
		Proposition~\ref{prop:clause-independence} shows that the clock is not
		determined by the other data of a presentation. The difference survives
		in the limit. Take $N$ independent irreversible unit-rate flips
		$1\to0$, all started at one, and observe the active fraction. With the
		clocks $t\mapsto t$ and $t\mapsto2t$ the active fraction converges
		uniformly in probability on compact time intervals to $e^{-t}$ and
		$e^{-2t}$, respectively, by Theorem~\ref{thm:master}. The collective
		realization is therefore non-collapsing relative to the data that forget
		the clock (Definition~\ref{def:determination}). No assertion is made
		modulo orbital time changes.
	\end{remark}
	
	Corollaries~\ref{hoc:cor:sharp} and~\ref{cg:cor:emergence} vary the supports
	instead of the clock.
	
	\paragraph{Prediction on a single observation fiber.}
	\label{par:prediction-fiber}
	Theorem~\ref{thm:master} also gives a comparison between fine
	initializations. Fix $m$ and a solution starting from $m$. Suppose the
	integrated errors $e_N(T)$ and $v_N(T)$ in that theorem are bounded
	by $e$ and $v$ uniformly over $M_N^{-1}(m)$. Then every measurable
	path functional $G$ with Lipschitz constant one for the uniform norm
	satisfies
	\[
	\sup_{x,x'\in M_N^{-1}(m)}
	\big|\Ex_x G(Y_N)-\Ex_{x'}G(Y_N)\big|
	\le 2e^{LT}(e+2\sqrt v).
	\]
	Indeed subtract $G(y)$ in each expectation and use the estimate twice
	with zero initial discrepancy. The same conclusion holds for mixtures
	supported on this fiber. Thus a macroscopic prediction can become
	accurate even where exact finite-state lumpability fails. Indicators
	of boundary contact need additional control, as in
	Section~\ref{sec:collapse}.
	
	\subsection{A kinetic model for complete carrier families}
	We first evaluate the drift and jump variation for a population of identical
	units. For each package order we count the active tuples incident to a unit.
	
	Fix a finite nonempty set $\mathcal R\subseteq\{2,3,\ldots\}$ of
	package orders and parameters $\alpha\in\mathbb R$,
	$\beta_r\in\mathbb R$ ($r\in\mathcal R$), $\mu\ge0$.
	For each $N\ge\max\mathcal R$, take $V_N=\{1,\ldots,N\}$,
	$X_N=\{0,1\}^N$, and a selected carrier for every $r$-subset
	$J\subset V_N$, $r\in\mathcal R$, with incidence support exactly $J$.
	Each field term uses one of these carriers. The flip at $i$ reads the
	fields of all incident carriers and writes only $i$. Thus the support
	of this interaction in CD2 may be the whole population. The activation
	rate need not split into a sum of rates on individual carriers.
	
	Let $\ell:\mathbb R\to[0,\Lambda]$ be a bounded, globally Lipschitz
	activation-rate function. Define the local package field
	\begin{equation*}
		h_{i,N}(x)=\alpha+\sum_{r\in\mathcal R}
		\frac{\beta_r}{\binom{N-1}{r-1}}
		\sum_{\substack{J\subset V_N:\, |J|=r,\ i\in J}}
		\prod_{j\in J\setminus\{i\}}x_j.
	\end{equation*}
	The continuous-time jump process $X^{(N)}(t)$ flips a zero coordinate
	to one at rate $\ell(h_{i,N}(x))$ and flips a one coordinate to zero
	at rate $\mu$. Its generator is
	\begin{equation*}
		\begin{split}
			(\calL_Nf)(x)
			={}&\sum_{i:x_i=0}\ell(h_{i,N}(x))
			[f(x^{i,+})-f(x)]\\
			&+\sum_{i:x_i=1}\mu[f(x^{i,-})-f(x)].
		\end{split}
	\end{equation*}
	The specified rate uses the full higher-order support. The birth and death
	mechanisms are additional dynamical data.
	
	Set $m_N(t)=N^{-1}\sum_iX_i^{(N)}(t)$ and define
	\begin{equation}\label{eq:limiting-drift}
		F(m)=(1-m)\ell\Bigl(\alpha+\sum_{r\in\mathcal R}
		\beta_r m^{r-1}\Bigr)-\mu m,
		\quad 0\le m\le1.
	\end{equation}
	The function $F$ is Lipschitz on $[0,1]$ and points inward at the
	boundary: $F(0)\ge0$ and $F(1)\le0$. Hence the ODE
	$\dot m=F(m)$ has a unique solution in $[0,1]$ for any initial value.
	
	\begin{lemma}[Sampling without replacement]\label{lem:hypergeom}
		For each fixed integer $s\ge1$ there exists $C_s<\infty$ such that,
		for all $N>s$ and integers $0\le n\le N-1$,
		\[
		\left|
		\frac{\binom ns}{\binom{N-1}s}
		-\left(\frac nN\right)^s
		\right|\le \frac{C_s}{N-1}.
		\]
		Here $\binom ns=0$ if $n<s$.
	\end{lemma}
	\begin{proof}
		In $s$ independent draws from $N-1$ objects the chance of a collision
		is at most $\binom s2/(N-1)$. Conditioning on no collision changes the
		all-marked probability $(n/(N-1))^s$ by at most this amount and
		gives the binomial ratio. Replacing $N-1$ by $N$ in the power costs
		at most $s/(N-1)$ by the mean value theorem.
	\end{proof}
	
	\begin{theorem}[Complete-carrier density limit]
		\label{thm:packaged-meanfield}
		Let $m_0\in[0,1]$, and let $m$ solve $\dot m=F(m)$,
		$m(0)=m_0$, with $F$ defined by \eqref{eq:limiting-drift}.
		Assume $\Ex|m_N(0)-m_0|\to0$ as $N\to\infty$.
		Then for every $T<\infty$,
		\[
		\Ex\left[\sup_{0\le t\le T}|m_N(t)-m(t)|\right]\longrightarrow0.
		\]
		More precisely, for a constant $C$ depending only on
		$\ell,\alpha,(\beta_r),\mathcal R$, and the Lipschitz constant
		$L_F$ of $F$, for all sufficiently large $N$,
		\begin{equation*}
			\Ex\sup_{0\le t\le T}|m_N(t)-m(t)|
			\le e^{L_F T}\left[
			\Ex|m_N(0)-m_0|
			+\frac{CT}{N-1}
			+2\sqrt{\frac{(\Lambda+\mu)T}{N}}
			\right].
		\end{equation*}
	\end{theorem}
	\begin{proof}
		For $n=\sum_i x_i<N$ each inactive unit sees exactly
		$\binom n{r-1}$ all-active neighbor sets of order $r-1$.
		Thus the birth rate is
		$(N-n)\ell(\alpha+\sum_r\beta_r\binom n{r-1}/\binom{N-1}{r-1})$
		and the death rate is $\mu n$. Lemma~\ref{lem:hypergeom} and
		Lipschitz continuity give drift error at most $C/(N-1)$, also
		at $n=N$ where births vanish. Jumps of size $1/N$ give
		$a_N\le(\Lambda+\mu)/N$. Substitute in \eqref{eq:master}. The same
		bound, with another constant, is the case $d=1$ of
		Theorem~\ref{thm:heterogeneous-packaged-limit}: complete supports
		give $\Delta_N=O(N^{-1})$ in
		Corollary~\ref{cor:hetero-tensor-certificate}.
	\end{proof}
	
	\begin{remark}[Scope of the scalar limit]
		The normalized incidence field produces the finite combinatorial
		factor in the density-dependent argument of Kurtz~\cite{Kurtz1970}.
		Complete support permits a scalar density. Heterogeneous supports may
		require additional coordinates, and passage to stationarity requires
		a separate time estimate.
	\end{remark}
	
	\subsection{Heterogeneous populations and mixing of carrier types}
	\label{subsec:hetero-limit}
	In a heterogeneous population, the type of the focal unit and the types on its
	carrier can both affect the interaction. The mixing condition below makes type
	densities sufficient and includes the homogeneous complete-package model as a
	special case.
	
	Fix a finite set of package orders $\mathcal R\subseteq\{2,3,\ldots\}$
	and take the unconstrained microscopic state space $X_N=\{0,1\}^N$.
	For $i\in V_{a,N}$ and $r\in\mathcal R$, let
	$\mathfrak D_{i,r,N}$ denote the ordered $(r-1)$-tuples
	$\mathbf j=(j_1,\ldots,j_{r-1})$ with all indices distinct and
	$j_s\ne i$. Choose coefficients $W^{(r,N)}_{i;\mathbf j}\in\mathbb R$
	that are invariant under permutations of the neighbor slots and
	vanish unless $\{i,j_1,\ldots,j_{r-1}\}$ is an assigned interaction
	support. Multiple carriers with the same support may contribute
	additively. Define the higher-order incidence field
	\begin{equation*}
		H^{(r,N)}_i(x)=\sum_{\mathbf j\in\mathfrak D_{i,r,N}}
		W^{(r,N)}_{i;\mathbf j}\prod_{s=1}^{r-1}x_{j_s}.
	\end{equation*}
	The choice of ordered tuples is a normalization convention: for an
	unordered carrier $J$ with participant-specific coefficient $c_{iJ}$,
	the corresponding coefficient is $c_{iJ}/(r-1)!$ on each ordering of
	$J\setminus\{i\}$.
	
	Let $\kappa^{(r)}_{a,b_1,\ldots,b_{r-1}}\in\mathbb R$ be fixed typed
	couplings, symmetric in their neighbor-type indices, and put
	\begin{equation*}
		h_{a,r}(\mathbf m)=\sum_{b_1,\ldots,b_{r-1}=1}^d
		\kappa^{(r)}_{a,b_1,\ldots,b_{r-1}}
		\prod_{s=1}^{r-1}m_{b_s},\qquad
		\mathbf h_a(\mathbf m)=(h_{a,r}(\mathbf m))_{r\in\mathcal R}.
	\end{equation*}
	Here $\mathbf m\in[0,1]^d$. The coefficients specify the large-population interaction law in addition to
	the incidence data.
	
	For binary coordinates use the type densities in
	\eqref{eq:hetero-type-density}.
	
	\begin{definition}[Typed incidence discrepancy]
		\label{def:hetero-incidence-mixing}
		The type-resolved package fields have \emph{vanishing average incidence
			mixing error} if
		\begin{equation}\label{eq:hetero-mixing-error}
			\varepsilon_N:=\sup_{x\in\{0,1\}^N}
			\max_{1\le a\le d}\frac1{N_a}\sum_{i\in V_{a,N}}
			\sum_{r\in\mathcal R}
			|H^{(r,N)}_i(x)-h_{a,r}(\mathbf m_N(x))|
			\longrightarrow0.
		\end{equation}
		The supremum over microscopic configurations makes this a structural,
		initial-law-independent sufficient condition. It is stronger than
		convergence of a few aggregate package counts; it is not assumed for
		arbitrary sparse or highly clustered supports.
	\end{definition}
	
	For each type $a$, choose an activation function
	$\ell_a:\mathbb R^{|\mathcal R|}\to[0,\Lambda]$, globally
	$L$-Lipschitz in the $\ell^1$ norm, and a deactivation rate
	$0\le\mu_a\le\mu_*$. For $x\in\{0,1\}^N$, a zero at $i\in V_{a,N}$
	activates at rate $\ell_a((H^{(r,N)}_i(x))_{r\in\mathcal R})$;
	a one deactivates at rate $\mu_a$. These rates define a finite-state
	continuous-time Markov chain without any exchangeability assumption.
	
	\begin{theorem}[Finite-type density limit]
		\label{thm:heterogeneous-packaged-limit}
		Suppose $d$ and $\mathcal R$ are fixed, $N_a/N\to p_a>0$,
		and \eqref{eq:hetero-mixing-error} holds. Let
		$\mathbf m^N(t)=\mathbf m_N(X^{(N)}(t))$.
		Define the vector field
		\begin{equation*}
			F_a(\mathbf m)=(1-m_a)\ell_a(\mathbf h_a(\mathbf m))
			-\mu_a m_a,\qquad a=1,\ldots,d,
		\end{equation*}
		and let $\mathbf m(t)$ solve
		$\dot{\mathbf m}=\mathbf F(\mathbf m)$ with deterministic initial
		state $\mathbf m(0)=\mathbf m_0\in[0,1]^d$.
		Put
		$K_{a,r}=\sum_{\mathbf b\in\mathcal A^{r-1}}
		|\kappa^{(r)}_{a,\mathbf b}|$ and
		\[
		L_F=\Lambda+\mu_*+L\sum_{a=1}^d\sum_{r\in\mathcal R}(r-1)K_{a,r}.
		\]
		Then $\mathbf F$ is $L_F$-Lipschitz in $\ell^1$ and the limiting
		ODE has a unique solution in $[0,1]^d$. For every finite $T>0$,
		\begin{equation}\label{eq:hetero-quantitative-bound}
			\begin{split}
				&\mathbb E\sup_{0\le t\le T}
				\|\mathbf m^N(t)-\mathbf m(t)\|_1\\
				&\quad\le e^{L_F T}\left[
				\mathbb E\|\mathbf m^N(0)-\mathbf m_0\|_1
				+dL\varepsilon_N T
				+2\sqrt{(\Lambda+\mu_*)T}\sum_{a=1}^dN_a^{-1/2}
				\right].
			\end{split}
		\end{equation}
		In particular, if the expected initial $\ell^1$ error tends to
		zero, then the expected maximal deviation tends to zero for every
		fixed $T$.
	\end{theorem}
	
	\begin{proof}
		The generator drift for type $a$ is
		\[
		B_{a,N}(x)=N_a^{-1}\sum_{i\in V_{a,N}}(1-x_i)
		\ell_a((H^{(r,N)}_i(x))_r)-\mu_a m_{a,N}(x).
		\]
		Replacing the fields by their typed values costs at most
		$L\varepsilon_N$ by \eqref{eq:hetero-mixing-error}, and the resulting
		drift is $F_a(\mathbf m_N(x))$. Telescoping each product gives
		$|h_{a,r}(u)-h_{a,r}(v)|\le(r-1)K_{a,r}\|u-v\|_1$.
		Summing the bounds for $F_a$ yields $L_F$. The signs at $m_a=0,1$
		give invariance of the cube, hence global existence and uniqueness.
		
		Type $a$ jumps by $1/N_a$ in absolute value at total rate at most
		$N_a(\Lambda+\mu_*)$. Its martingale maximum has expectation at
		most $2\sqrt{(\Lambda+\mu_*)T/N_a}$ by the argument of
		Theorem~\ref{thm:master}. Summing the coordinate bounds
		\emph{before} applying Gronwall in $\ell^1$ gives
		\eqref{eq:hetero-quantitative-bound}.
	\end{proof}
	
	\paragraph{A sufficient incidence condition.}
	The uniform field-mixing condition is stated directly in terms of
	microscopic fields; a stronger, explicit condition on the package
	weights suffices to verify it.
	For $i\in V_{a,N}$ and an admissible ordered distinct neighbor tuple
	$\mathbf j=(j_1,\ldots,j_{r-1})$, write $b_s$ for the type of $j_s$
	and define the complete typed reference coefficient
	\[
	\bar W^{(r,N)}_{i;\mathbf j}
	=\frac{\kappa^{(r)}_{a,b_1,\ldots,b_{r-1}}}
	{N_{b_1}\cdots N_{b_{r-1}}}.
	\]
	Set
	\begin{equation*}
		\Delta_N=\max_a\frac1{N_a}\sum_{i\in V_{a,N}}
		\sum_{r\in\mathcal R}
		\sum_{\mathbf j\in\mathfrak D_{i,r,N}}
		|W^{(r,N)}_{i;\mathbf j}-\bar W^{(r,N)}_{i;\mathbf j}|.
	\end{equation*}
	
	\begin{corollary}[Sufficient condition for incidence mixing]
		\label{cor:hetero-tensor-certificate}
		For $N_{\min}\ge\max\mathcal R$, the mixing discrepancy satisfies
		\begin{equation}\label{eq:hetero-discrepancy-certificate}
			\varepsilon_N\le\Delta_N+
			\frac1{N_{\min}}\max_a\sum_{r\in\mathcal R}
			\binom r2K_{a,r}.
		\end{equation}
		Consequently, with fixed types and orders and $N_a/N\to p_a>0$,
		$\Delta_N\to0$ implies the mixing hypothesis of
		Theorem~\ref{thm:heterogeneous-packaged-limit}. In particular,
		complete type-indexed package supports (containing all supports
		with nonzero reference coefficients) with weights $\bar W$
		have $\Delta_N=0$ and satisfy the required mixing condition
		with error $O(N_{\min}^{-1})$.
	\end{corollary}
	\begin{proof}
		First compare $H^{(r,N)}_i(x)$ with the same field using the
		reference coefficients $\bar W$. The error is at most the total
		absolute coefficient discrepancy at focal unit $i$.
		For any fixed neighbor-type tuple $(b_1,\ldots,b_{r-1})$,
		the product $\prod_sm_{b_s,N}(x)$ is the probability that
		$r-1$ independent uniformly sampled neighbors of those types are
		all active, with replacement. The reference field removes
		samples with repeated indices or an index equal to $i$.
		A union bound over the $\binom{r-1}2$ pairs of sampled neighbors
		and the $r-1$ possible collisions with $i$ bounds the excluded
		probability by $\binom r2/N_{\min}$.
		Multiplying by $|\kappa^{(r)}_{a,\mathbf b}|$, summing the type
		tuples and package orders, and averaging focal units proves
		\eqref{eq:hetero-discrepancy-certificate}.
	\end{proof}
	
	\begin{example}[Two-type, three-body interaction]
		\label{ex:hetero-three-body}
		Take two types $A,B$ of equal size with typed third-order fields
		$h_A(m_A,m_B)=m_B^2$ and $h_B(m_A,m_B)=m_A^2$.
		Choose $\mu_A=\mu_B=0$ and rates, on $0\le z\le1$,
		$\ell_A(z)=\tfrac14+\tfrac12z$,
		$\ell_B(z)=\tfrac14+\tfrac14z$; extend each by clipping $z$
		into $[0,1]$ to obtain bounded globally Lipschitz rates.
		The vector equation is
		\[
		\dot m_A=(1-m_A)(\tfrac14+\tfrac12m_B^2),\qquad
		\dot m_B=(1-m_B)(\tfrac14+\tfrac14m_A^2).
		\]
		States $(m_A,m_B)=(1,0)$ and $(0,1)$ have the same total density
		$1/2$, but their total-density derivatives are, respectively,
		$1/4$ and $3/8$. Thus a type-resolved vector can close even when
		the scalar aggregate does not.
	\end{example}
	
	\begin{remark}[Scope of typed mixing]
		Theorem~\ref{thm:heterogeneous-packaged-limit} is a finite-time,
		finite-type, density-dependent martingale limit specialized to
		declared incidence-supported higher-order fields. At $d=1$ its
		limiting ODE specializes to the preceding homogeneous law (with
		$\ell_1((z_r)_r)=\ell(\alpha+\sum_r z_r)$ and
		$\kappa^{(r)}_{1,\ldots,1}=\beta_r$), although the two
		finite-$N$ normalization conventions differ by $O(N^{-1})$. The approximation controls type densities over finite times. It leaves
		propagation of chaos, stationary behavior and equilibrium transitions
		undecided. Its uniform microscopic mixing assumption must
		not be inferred from package incidence alone. More general
		nonexchangeable and sparse higher-order systems require different
		structural limits; see \cite{Kurtz1970,AyiEtAl2026,KuehnXu2025}.
	\end{remark}
	
	\subsection{Fluctuations and the covariance of marked jumps}
	\label{sec:fluctuation}
	We use the density-dependent central limit theorem (CLT)
	\cite{EthierKurtz1986,Kurtz1978}. Its covariance adds one
	outer product per event. Units that change together therefore
	contribute cross terms, even at fixed individual hazards.
	
	\begin{theorem}[Finite-channel fluctuation limit]
		\label{thm:clt}
		Suppose the observation $Y_N$ has an exact finite-state Markov law with
		marked jumps $\nu_j/N$ at rates $N\beta_j(Y_N)$, $1\le j\le m$, for fixed
		vectors $\nu_j\in\mathbb R^d$. Assume the admitted observation states
		belong to a common compact convex set $K$, the rates are nonnegative and
		bounded there, and the functions $\beta_j$ extend as $C^1$ functions to
		an open neighborhood of $K$. Only admitted jumps may have positive
		rates. Put
		\[
		F(y)=\sum_j\beta_j(y)\nu_j,\qquad
		A(y)=\sum_j\beta_j(y)\nu_j\nu_j^{\mathsf T}.
		\]
		Suppose the solution $y$ of $\dot y=F(y)$, $y(0)=y_0\in K$, stays in $K$
		through $T$ and $Z_N(0)=\sqrt N(Y_N(0)-y_0)\Rightarrow Z_0$. Construct the
		marked chain with independent unit-rate Poisson clocks, independent of
		the initial state. Then $Y_N\to y$ uniformly in probability, and in the
		Skorohod $J_1$ path topology on $[0,T]$,
		\[
		Z_N=\sqrt N(Y_N-y)\Rightarrow Z,\qquad
		dZ_t=DF(y_t)Z_t\,dt+\sum_j\nu_j\sqrt{\beta_j(y_t)}\,dW^j_t,
		\]
		where the $W^j$ are independent standard Brownian motions independent of
		$Z_0$. The limiting martingale covariance intensity is $A(y_t)$.
		If $Z_0$ is Gaussian, $Z$ is Gaussian. When $Z_0$ has finite covariance,
		$C(t)=\operatorname{Cov}(Z_t)$ satisfies
		\[
		\dot C=DF(y)C+C DF(y)^{\mathsf T}+A(y),\qquad C(0)=\operatorname{Cov}(Z_0).
		\]
		The covariance equation describes the limiting process. Weak convergence alone
		does not imply convergence of microscopic second moments.
	\end{theorem}
	\begin{proof}
		Boundedness turns the initial convergence $Y_N(0)\to y_0$ into
		mean convergence. Apply Theorem~\ref{thm:master} with drift
		$F$ and intensity $\operatorname{tr}A/N$. The integrated clocks
		$B_{j,N}=\int_0^\cdot\beta_j(Y_N(s))\,ds$ thus converge uniformly
		in probability to $B_j=\int_0^\cdot\beta_j(y_s)\,ds$.
		
		In the Poisson representation~\cite{EthierKurtz1986,Kurtz1978},
		the compensated term in $Z_N$ is
		$D_N=\sum_j\nu_j U_{j,N}(B_{j,N})$, with
		$U_{j,N}(t)=(P_j(Nt)-Nt)/\sqrt N$ for the independent unit clocks.
		The Poisson functional central limit theorem and continuity of
		time change at continuous paths give
		$D_N\Rightarrow\sum_j\nu_j W^j(B_j)$ jointly with $Z_N(0)$.
		Here the clock limits are deterministic and the driving processes
		are independent of the initial state.
		
		Gronwall applied to
		$Z_N=Z_N(0)+D_N+\sqrt N\int_0^\cdot(F(Y_N)-F(y))\,ds$
		gives $\sup_{t\le T}\|Z_N(t)\|=O_{\mathbb P}(1)$.
		Uniform continuity of $DF$ on the convex compact set now replaces
		the scaled integrand by $DF(y)Z_N$ with uniform $o_{\mathbb P}(1)$
		error. The linear solution map is continuous at continuous inputs
		by Gronwall. The limiting noise has deterministic covariance
		intensity $A(y_t)$, giving the displayed stochastic integral in law.
		Variation of constants gives Gaussianity for Gaussian starts and
		the covariance equation when second moments exist.
	\end{proof}
	
	\begin{proposition}[Equal drifts with different fluctuations]
		\label{prop:fluctsep}
		For even $N$ there are two carrier-supported binary population systems with the
		same per-unit decay law. Both start with active fraction one and have limiting
		drift $F(m)=-m$. On the accessible count states their collective fluctuation
		covariances are $A_1(m)=m$ and $A_2(m)=2m$.
		Their limiting fluctuations at time $t>0$ have variances respectively
		$e^{-t}(1-e^{-t})$ and $2e^{-t}(1-e^{-t})$. Thus the deterministic
		collective law does not determine the marked fluctuation law, even
		when the unit decay hazard and collective clock are fixed.
	\end{proposition}
	\begin{proof}
		In the first architecture use $N$ singleton carriers, each resetting its
		bit to zero at rate one. In the second use $N/2$ disjoint two-unit
		carriers, each resetting both its bits to zero at rate one. Both admit
		the full binary product and use the declared carrier-supported channel
		sum; redundant self-events contribute no generator jump. Starting all
		ones, the second architecture remains in the equal-bit pair sector.
		There the active fraction jumps by $-2/N$ at rate $Nm/2$; the first
		jumps by $-1/N$ at rate $Nm$. Each active bit has rate-one decay in
		both systems, including on the full product before restriction to the
		accessible sector. Apply Theorem~\ref{thm:clt} to the accessible
		count laws on $[0,1]$. The drift is the same and the covariance
		intensities are as stated. The scalar covariance equation
		$C'=-2C+a e^{-t}$ with $C(0)=0$ has solution $C=a(e^{-t}-e^{-2t})$
		for $a=1,2$. Equivalently, independent carrier survival gives binomial
		counts with $N$ or $N/2$ trials. These systems are compared by their
		limiting drift and unit hazards, not by equality of pairwise incidence
		or of full microscopic generators. The pair is a separation witness:
		the class is non-collapsing for the fluctuation law relative to the
		limiting drift, the unit hazard and the clock
		(Definition~\ref{def:determination}).
	\end{proof}
	
	\paragraph{When do simultaneous updates become detectable?}
	For the two reset systems of Proposition~\ref{prop:fluctsep}, write
	$q=e^{-t}$. The active fraction $Y_N(t)$ averages $N$ or $N/2$
	independent Bernoulli variables with parameter $q$, according to
	carrier size. Thus $N\operatorname{Var}Y_N(t)$ already equals
	$q(1-q)$ or $2q(1-q)$ at finite $N$. Given only the unit hazard and
	the limiting trajectory, the best worst-case error for this scaled
	variance on the pair is $q(1-q)/2$, attained by the midpoint.
	The gap is largest at $t=\log 2$, when half the units survive in
	expectation. In Corollary~\ref{cor:aggregate} even the Gaussian fluctuations agree.
	Which moment first reveals a shared update depends on the mechanism.
	
	\begin{proposition}[Observed fluctuations and critical modes]
		\label{prop:flucttransport}
		In Theorem~\ref{thm:clt}, let $q$ be a $C^2$ observation on a
		neighborhood of $K$, with values in $\mathbb R^\ell$. \par
		\noindent\textup{(i)}~Then, without
		assuming that $q(Y_N)$ is Markov,
		\[
		\sqrt N\bigl(q(Y_N(t))-q(y_t)\bigr)\Rightarrow Dq(y_t)Z_t
		\]
		in the same path topology. If $Z_0$ has finite second moment, the covariance of the limit at
		time $t$ is $Dq(y_t)C(t)Dq(y_t)^{\mathsf T}$.
		Regardless of that moment assumption its martingale covariance
		intensity is $Dq(y_t)A(y_t)Dq(y_t)^{\mathsf T}$.
		\par
		\noindent\textup{(ii)}~If in addition $Dq(y)F(y)=G(q(y))$ holds on an open neighborhood of
		a limiting equilibrium $y_*$, with $G$ continuously differentiable,
		then, writing $P=Dq(y_*)$, $L=DF(y_*)$ and $L'=DG(q(y_*))$,
		\[
		PL=L'P,\qquad A_{\rm obs}=PA(y_*)P^{\mathsf T}.
		\]
		The same identity holds at each fixed parameter of a
		parameter family. If $P$ is injective on the real generalized critical
		subspace of $L$, its image retains the restricted linear critical law
		up to linear conjugacy. The conjugacy concerns the image of this subspace. Whether it exhausts the
		critical subspace of $L'$ and which critical fluctuations receive noise are
		separate questions.
	\end{proposition}
	\begin{proof}
		\textit{(i)}~Uniform convergence and tightness of $\sup_t\|Z_N(t)\|$ in the proof of
		Theorem~\ref{thm:clt} make the uniform Taylor remainder in the
		scaled observation difference tend to zero in probability. Multiplication
		by the continuous matrix $Dq(y_t)$ is continuous at continuous paths,
		which proves the limit. The covariance identity follows by linearity;
		the deterministic matrix product rule gives the martingale intensity.
		\par
		\noindent\textit{(ii)}~At an equilibrium the derivative of $Dq(y)F(y)$ is $PL$, since $F(y_*)=0$.
		Differentiating the right hand side gives $L'P$. Consequently the image
		of any invariant critical subspace under $P$ is invariant under $L'$,
		and injectivity gives the asserted restricted similarity. This connects
		linear critical visibility in Definition~\ref{def:critical-visibility}
		to finite-size fluctuations. A stationary central limit theorem at a nonhyperbolic equilibrium requires a
		separate argument. The nonlinear conclusion of
		Theorem~\ref{thm:center-observation} still requires its center-manifold
		hypotheses.
	\end{proof}
	
	\subsection{Fluctuations without exact Markov closure}
	\label{sec:nonmarkov}
	The observation in Theorem~\ref{thm:clt} is Markov. We can instead
	control its drift and predictable covariance on the microscopic state space.
	The limiting fluctuation equation can then include a first-order drift
	correction.
	
	\begin{theorem}[Martingale limit for observed fluctuations]
		\label{thm:nonmarkov}
		Let $X_N$ be finite-state continuous-time Markov chains with generators
		$Q_N$, and $Y_N=M_N(X_N)$ with values in a common compact convex set
		$K\subset\mathbb R^d$. Define $b_N=Q_N M_N$ and the matrix
		\[
		B_N(x)=\sum_{w\ne x}Q_N(x,w)(M_N(w)-M_N(x))(M_N(w)-M_N(x))^{\mathsf T}.
		\]
		Let $F$ be $C^1$ on a neighborhood of $K$, and $y$ the deterministic
		solution through $y_0$ remaining in $K$ on $[0,T]$. Suppose
		$Z_N(0)=\sqrt N(Y_N(0)-y_0)\Rightarrow Z_0$, and that all positive-rate
		observation jumps satisfy $\sqrt N\|M_N(w)-M_N(x)\|\le j_N\to0$.
		Assume for deterministic continuous $g:[0,T]\to\mathbb R^d$ and continuous
		positive semidefinite matrix $A(t)$, uniformly in time in probability,
		\[
		\begin{split}
			\sqrt N\int_0^t(b_N(X_N(s))-F(Y_N(s)))\,ds&\longrightarrow\int_0^t g(s)\,ds,\\
			N\int_0^t B_N(X_N(s))\,ds&\longrightarrow\int_0^t A(s)\,ds.
		\end{split}
		\]
		Then $Y_N\to y$ uniformly in probability, and in $J_1$ on $[0,T]$,
		$Z_N=\sqrt N(Y_N-y)\Rightarrow Z$, where
		\[
		dZ_t=(DF(y_t)Z_t+g(t))\,dt+A(t)^{1/2}\,dW_t.
		\]
		Here $W$ may be taken independent of $Z_0$. The observation need not be
		Markov, and neither its drift nor its covariance need be functions of its
		current value before taking the limit.
	\end{theorem}
	\begin{proof}
		The compensated observation martingale $D_N$ after multiplication by
		$\sqrt N$ has jumps bounded by $j_N$ and predictable bracket
		$N\int B_N(X_N(s))\,ds$. The martingale functional central limit theorem
		with deterministic continuous limiting bracket gives a continuous
		Gaussian martingale with independent increments and this limiting bracket,
		jointly with the initial fluctuation, with the martingale limit independent
		of the initial variable. For joint convergence, include $Z_N(0)$ in the initial sigma field. Localize
		the bracket trace at fixed levels. Bounded jumps and the stopped bracket give
		uniform fourth-moment bounds by the martingale moment inequalities. Pass the
		martingale and bracket identities to subsequential limits. Then apply the
		continuous martingale characterization with deterministic bracket in the
		enlarged filtration. Deterministic bracket
		then gives the conditional Gaussian characteristic function for each
		increment given the enlarged past, including time zero. Tightness follows
		from the martingale functional central limit theorem (FCLT), since the
		predictable bracket converges uniformly in probability and the jumps
		vanish. The bounded limiting trace permits removal of the localization. For the martingale central limit method,
		see~\cite[Chapter~7, Section~1]{EthierKurtz1986}.
		For a limiting bracket linear in time,
		see~\cite[Theorem~2.1]{Whitt2007}.
		The integrated scaled drift defect $R_N$ is tight in supremum norm by
		hypothesis. Subtracting the limiting equation gives
		\[
		Z_N(t)=Z_N(0)+D_N(t)+R_N(t)
		+\sqrt N\int_0^t(F(Y_N(s))-F(y_s))\,ds.
		\]
		Lipschitz continuity and Gronwall imply $\sup_t\|Z_N(t)\|=O_{\mathbb P}(1)$,
		hence the law of large numbers. The segment formula for $F$ and uniform
		continuity of $DF$ on $K$ show that the last integral equals
		$\int_0^t DF(y_s)Z_N(s)\,ds+o_{\mathbb P}(1)$ uniformly. The linear
		integral solution map is continuous at continuous inputs in $J_1$.
		Combining joint martingale convergence with the deterministic limit of
		$R_N$ proves the assertion, using the continuous square root of $A$ to
		represent the Gaussian martingale. No moment convergence or stationary
		approximation follows from this path convergence alone.
	\end{proof}
	
	\begin{example}[A non-Markov density with a fluctuation limit]
		\label{ex:hidden-density}
		Take $N$ binary units initially active, with a hidden immutable bit
		$h\in\{0,1\}$ chosen with both probabilities positive. Given $h$, each
		active unit decays independently at rate $1+h/N$. The active fraction is
		not a strongly lumpable Markov factor: its rates at any positive fraction
		differ with the hidden bit. Its drift differs from $F(m)=-m$ by at most
		$1/N$, so the scaled integrated defect tends to zero. Its scaled covariance
		intensity is $(1+h/N)m$. Theorem~\ref{thm:master} gives uniform convergence
		to $m=e^{-t}$, and Theorem~\ref{thm:nonmarkov} gives
		$dZ=-Z\,dt+e^{-t/2}\,dW$, $Z_0=0$. If instead the rate is $1+h/\sqrt N$,
		the scaled defect has a random limiting integral, not the deterministic
		$g$ required above. That case cannot be treated by ignoring the hidden
		variable. Thus first-order closure alone is insufficient for a fluctuation
		theorem.
	\end{example}
	
	\subsection{Joint evolution of states and carrier structure}
	\label{sec:adaptive}
	In this model the carriers partition a persistent set of labelled
	units. Each event redistributes the units and preserves their types.
	Counting the admissible choices of source carriers gives a closed
	law for the inventory before any limit is taken.
	\begin{definition}[Adaptive carriers and recipes]
		\label{def:inventory}
		\textup{(i)}~A finite list of species consists of admitted nonempty bounded-size
		carrier patterns on persistent labelled units, retaining immutable types
		and mutable states. At any time the carriers partition the units.
		\par
		\noindent\textup{(ii)}~A finite list of marked recipes $r$ consumes $s_{ra}$ distinct carriers
		of each source species $a$ and produces a prescribed finite multiset of
		output species. The recipe assigns each source unit exactly once to an
		output carrier, preserving labels and immutable types, with admitted
		mutable patterns; any extra choices have a declared law giving the same
		species-count increment $\nu_r$. Fix a deterministic convention for
		ordering the source slots (including distinct slots of the same species).
		Write $m_r=\sum_a s_{ra}\ge1$. \par
		\noindent\textup{(iii)}~Every ordered selection has rate
		$N^{1-m_r}\kappa_r(z)$, where $z$ is the current count vector divided by
		persistent-unit count $N$. Each $\kappa_r$ is bounded and Lipschitz on a neighborhood of the relevant
		compact nonnegative inventory domain. We require nonnegativity on that domain.
		For fluctuations we also require $\kappa_r$ to be $C^1$ there. These channels may change
		states and carrier membership in the same event. Readout and clock are
		part of the collective contract. Recovery of the fine labelled
		architecture from these counts is a different inverse problem.
	\end{definition}
	
	\begin{proposition}[Inventory rates and conservation]
		\label{prop:count}
		\textup{(i)}~In Definition~\ref{def:inventory} the count process $Z_N=C/N$ is
		Markov, with jumps $\nu_r/N$ at rates $N\beta_{r,N}$, where
		\[
		\beta_{r,N}(z)=\kappa_r(z)N^{-m_r}\prod_a(Nz_a)_{\underline{s_{ra}}},
		\qquad \beta_r(z)=\kappa_r(z)\prod_a z_a^{s_{ra}}.
		\]
		Here $(n)_{\underline s}=\prod_{j=0}^{s-1}(n-j)$, with empty
		product one. It vanishes for integers $0\le n<s$. Uniformly
		on admitted inventories $\beta_{r,N}=\beta_r+O(N^{-1})$. \par
		\noindent\textup{(ii)}~Immutable-type
		mass is conserved pathwise. With $w_a$ the size and $w_{a,j}$ the count
		of immutable type $j$ in species $a$, the corresponding limiting domain
		$K=\{z\ge0:\sum_aw_a z_a=1,\ \sum_a w_{a,j}z_a=p_j\}$ is forward
		invariant under $\dot z=\sum_r\beta_r(z)\nu_r$ for fixed feasible $p$.
		The ODE has a unique global solution there. For varying finite type
		proportions tending to $p$, one may use the common compact simplex
		$\sum_aw_az_a=1$ for comparison.
	\end{proposition}
	\begin{proof}
		\textit{(i)}~Counting ordered distinct slots gives the product of falling factorials.
		The total rate and increment depend only on the inventory, giving
		strong lumpability of each marked reaction. A positive rate means enough
		source carriers exist, and the admitted recipe gives an admitted target.
		Expansion of the fixed-degree falling factorials on bounded counts gives
		the uniform error. \par
		\noindent\textit{(ii)}~The immutable-type row vectors annihilate every
		$\nu_r$, proving conservation. If $z_a=0$, a negative increment in that
		coordinate requires $s_{ra}>0$, hence has zero limiting rate. The vector
		field is Lipschitz on the compact simplex and is quasi-positive at the
		boundary. For a direct proof let $\Pi$ be Euclidean projection
		onto the nonempty compact convex polytope $K$. The field $F$ is
		tangent to all affine constraints and satisfies $F_a(u)\ge0$
		when $u_a=0$. Hence $u+hF(u)\in K$ for every $u\in K$ and
		all sufficiently small $h\ge0$ depending on $u$. Use the globally
		Lipschitz extension $F\circ\Pi$. For $u=\Pi z$, the projection
		inequality gives $\langle z-u,F(u)\rangle\le0$ by testing at
		$u+hF(u)$. This is the derivative of half the squared distance
		to $K$ along the extended solution. Starting in $K$ the distance
		remains zero, proving invariance and global existence. If all type totals
		vary with $N$, the same conservation holds at their respective levels.
	\end{proof}
	
	\begin{theorem}[Inventory limit and shared fluctuations]
		\label{thm:inventory}
		Put $F=\sum_r\beta_r\nu_r$, $A=\sum_r\beta_r\nu_r\nu_r^{\mathsf T}$.
		Let $z(t)$ be the limiting solution in the common compact simplex and
		$\delta_N=\Ex\|Z_N(0)-z(0)\|$. \par
		\noindent\textup{(i)}~Then for each $T<\infty$ there are constants
		$L,C_1,C_2$ independent of $N$ such that
		\[
		\Ex\sup_{t\le T}\|Z_N(t)-z(t)\|
		\le e^{LT}(\delta_N+C_1T/N+2\sqrt{C_2T/N}).
		\]
		\par
		\noindent\textup{(ii)}~If the rate functions are $C^1$, $\sqrt N(Z_N(0)-z(0))\Rightarrow\xi_0$,
		and the reaction innovations are mutually independent and
		independent of the initial inventory, then
		\[
		\sqrt N(Z_N-z)\Rightarrow\xi,\qquad
		d\xi_t=DF(z_t)\xi_t\,dt+\sum_r\nu_r\sqrt{\beta_r(z_t)}\,dW_t^r.
		\]
		The Brownian drivers are independent of the initial limit. Gaussianity
		holds for Gaussian $\xi_0$. For linear state and architectural
		observations $P_sZ_N,P_aZ_N$ the instantaneous cross covariance is
		\[
		A_{sa}=P_s A P_a^{\mathsf T}
		=\sum_r\beta_r(P_s\nu_r)(P_a\nu_r)^{\mathsf T}.
		\]
	\end{theorem}
	\begin{proof}
		\textit{(i)}~By Proposition~\ref{prop:count}, the finite drift differs
		from $F$ by at most $C_1/N$ and the trace intensity is bounded
		by $C_2/N$. Equation~\eqref{eq:master} gives the estimate.
		\par
		\noindent\textit{(ii)}~In the proof of Theorem~\ref{thm:clt}, using $\beta_{r,N}$
		changes each integrated clock by $O(T/N)$ at fixed path and adds at
		most $C_1T/\sqrt N$ to the scaled drift integral. Both vanish.
		A recipe contributes the same Brownian driver to both projections,
		giving $P_s A P_a^{\mathsf T}$ without conditioning on future
		membership.
	\end{proof}
	
	Treating unit and carrier counts as coordinates of a single population vector
	recovers the density-dependent chain
	limit~\cite{Kurtz1970,EthierKurtz1986,Kurtz1978}. The inventory
	calculation gives jumps $\nu_r/N$ and normalized rates $\beta_r+O(N^{-1})$, so
	the rate error vanishes also at the fluctuation scale. The two projections of
	the same jump reveal which events generate the state--architecture covariance.
	
	\begin{proposition}[Mixed dimers obstruct joint closure]
		\label{prop:mixeddimers}
		Use singleton species $S_0,S_1$ and dimer species $D_0,D_1,D_2$, where
		subscripts count active units. Allow binding of singleton pairs into the
		corresponding dimer, and fragmentation back into the corresponding
		singletons, at nonnegative fixed reaction constants; same-state pair
		binding uses the distinct-slot convention above. Each singleton flips
		at rate one and each unit in a dimer at rate two (thus $D_i\to D_{i+1}$
		at rate $2(2-i)$, $D_i\to D_{i-1}$ at rate $2i$). Additionally allow
		$S_0+S_1\to D_2$ with normalized rate $\chi s_0s_1$. Put
		$m=s_1+d_1+2d_2$, $a=d_0+d_1+d_2$. Then $A_{ma}=\chi s_0s_1$ and
		$(m,a)$ does not give a common autonomous deterministic factor.
	\end{proposition}
	\begin{proof}
		The inventory law applies to every channel. Ordinary binding and
		fragmentation preserve $m$, and internal flips preserve $a$; only the
		contact conversion contributes to the product of their increments,
		both equal to one in counts. The projected drift is
		$\dot m=s_0-s_1+4(d_0-d_2)+\chi s_0s_1$. At the admitted vectors
		$(0,1/2,1/4,0,0)$ and $(1/2,0,0,0,1/4)$ the two readouts are both
		$(1/2,1/4)$, but the drifts are $1/2$ and $-1/2$. Exact autonomy requires the derivative to be constant on each fiber. This
		obstruction concerns the reduced variables. The full inventory limit still
		applies.
	\end{proof}
	
	\subsection{Memory after eliminating fluctuations in carrier structure}
	\label{sec:memory}
	The inventory records both the unit states and the carrier structure. If we
	retain only the state fluctuations, how much of the omitted structure persists
	as memory? Proposition~\ref{prop:memory} separates the memory kernel from
	the effects of hidden initial data and noise.
	
	\begin{proposition}[Memory and autonomous projection]
		\label{prop:memory}
		Consider the joint linear diffusion on the full Euclidean state space
		\begin{align*}
			dU&=(AU+BV)\,dt+\Sigma_1\,dW,\\
			dV&=(CU+DV)\,dt+\Sigma_2\,dW,
		\end{align*}
		with constant matrices and architectural dimension $q$. The common
		Brownian motion is allowed to contribute to both coordinates. \par
		\noindent\textup{(i)}~Exact
		elimination of $V$ gives
		\begin{align*}
			dU_t={}&\left(AU_t+Be^{Dt}V_0+
			\int_0^t Be^{D(t-s)}CU_s\,ds\right)dt+\Sigma_1\,dW_t\\
			&+B\left(\int_0^t e^{D(t-s)}\Sigma_2\,dW_s\right)dt.
		\end{align*}
		\par
		\noindent\textup{(ii)}~The memory kernel $K(t)=Be^{Dt}C$ vanishes identically if and only if
		$BD^jC=0$ for $j=0,\ldots,q-1$. \par
		\noindent\textup{(iii)}~A common autonomous state projection
		valid for every fine initial state over the same $U_0$ exists if and
		only if $B=0$. A zero kernel need not eliminate initial forcing or
		colored noise, and special restricted initial laws may have additional
		reductions.
	\end{proposition}
	\begin{proof}
		\textit{(i)}~Variation of constants in the $V$ equation and substitution give the
		identity, retaining the same driving Brownian motion. \par
		\noindent\textit{(ii)}~Differentiation
		at zero gives necessity of the matrix equalities; Cayley--Hamilton
		reduces every higher power of $D$ to the first $q$, so its exponential
		series proves sufficiency. \par
		\noindent\textit{(iii)}~If $B=0$ the first stochastic differential equation (SDE) is autonomous. If
		$B\ne0$ choose two deterministic $V_0$ with different $BV_0$ and the
		same deterministic $U_0$. The derivatives of the first-coordinate
		expectations at zero differ, contradicting a common law. These tests
		are distinct: $C=0$, $B\ne0$ gives a zero kernel but can leave both
		hidden initial forcing and colored noise. This elimination describes linear memory in finite dimensions. A Markov
		quotient for all initial states must also meet the autonomy test above.
	\end{proof}
	
	\begin{theorem}[A non-Markov stationary projection]
		\label{thm:stationarymemory}
		Give every persistent binary unit $x_i$ a potential singleton carrier
		with binary activity mark $a_i$. With $m_N=N^{-1}\sum_i x_i$ and
		$a_N=N^{-1}\sum_i a_i$, flip each inactive unit at rate $1/2+a_N$ and
		each active unit at rate $3/2-a_N$. Flip each inactive mark at rate
		$1/2+m_N$ and active mark at rate $3/2-m_N$. These globally coupled
		marked channels retain the immutable units and change only the selected
		family and unit states. The joint mean drift is
		\[
		\dot m=\tfrac12+a-2m,\qquad \dot a=\tfrac12+m-2a.
		\]
		The finite chain is irreducible and its unique stationary law satisfies
		\[
		\Var(m_N)=\Var(a_N)=\frac1{3N+1},\qquad
		\operatorname{Cov}(m_N,a_N)=\frac1{2(3N+1)}.
		\]
		Under stationary initialization the scaled centered process converges to
		the stationary Gaussian diffusion
		\[
		dZ=JZ\,dt+dW^{(2)},\qquad
		J=\begin{pmatrix}-2&1\\1&-2\end{pmatrix},\quad
		S=\frac16\begin{pmatrix}2&1\\1&2\end{pmatrix},
		\]
		where $S$ is its stationary covariance. The first coordinate of this limiting diffusion
		is not Markov in stationarity.
	\end{theorem}
	\begin{proof}
		All single-coordinate flips have positive rates, giving communication
		irreducibility. The joint count drift follows by summing flips; the
		instantaneous covariance at scale $\sqrt N$ is diagonal, with entries
		$1-2uv$ and $1-2uv$ for $u=m_N-1/2$, $v=a_N-1/2$. A single event
		changes exactly one coordinate. The affine drift is $(-2u+v,u-2v)$,
		with unique stable equilibrium zero. Stationarity of the first moments
		gives zero means. By the exchange symmetry of the unique stationary
		law, write $s=\Ex u^2=\Ex v^2$, $r=\Ex uv$. The exact stationary
		second-moment generator identities are
		\[
		0=-4s+2r+\frac{1-2r}{N},\qquad 0=2s-4r.
		\]
		Thus $s=(3N+1)^{-1}$, $r=s/2$. These identities give tightness of the
		stationary scaled initial laws. The finite-channel CLT
		(Theorem~\ref{thm:clt}) applies along any subsequence with a
		convergent scaled initial law, since the projected count rates are
		exact density-dependent rates. The limit has drift $J$ and noise
		covariance $I_2$. It is stationary, by convergence of its finite-time
		laws from stationary chains. Since $J$ has eigenvalues $-1,-3$, its
		unique invariant law is the centered Gaussian with $JS+SJ^{\mathsf T}=-I$.
		Uniqueness identifies every subsequence without an assumed exchange of
		stationary and population limits.
		The first-coordinate covariance is
		$R(t)=\frac14e^{-|t|}+\frac1{12}e^{-3|t|}$. For a centered stationary
		Gaussian Markov process with nonzero variance, conditional independence
		of times $0,2t$ given the value at $t$ forces
		$R(2t)R(0)=R(t)^2$ (the conditional covariance of two Gaussian variables).
		Here the difference is
		\[
		R(2t)R(0)-R(t)^2=\tfrac1{48}(e^{-t}-e^{-3t})^2>0\quad(t>0).
		\]
		Hence the unit coordinate alone is not Markov, even in stationarity. The example
		uses global current readouts, not the bounded-radius sparse class.
	\end{proof}
	
	Both fluctuation modes, with decay rates $1$ and $3$, survive
	projection. Their sum violates the covariance identity for a
	stationary scalar Gaussian Markov process~\cite{Doob1942}.
	Take $U$ to be the unit fluctuation and $V$ the carrier fluctuation
	in this example. Proposition~\ref{prop:memory} gives $K(t)=e^{-2t}$ since
	$B=C=1$ and $D=-2$. A change in the unit fraction affects future
	carrier activity, which in turn changes the unit drift. Eliminating
	activity therefore leaves a convolution in the unit equation. The
	covariance test above rules out even a stationary Markov description
	of the unit coordinate alone.
	
	\begin{remark}[What the mean law omits]
		\label{rem:limit-status}
		The density-dependent limit uses the drift, whereas the fluctuation
		theorem also uses products of simultaneous increments
		\cite{Kurtz1970,DarlingNorris2008,EthierKurtz1986,Kurtz1978}.
		The shared resets in Proposition~\ref{prop:fluctsep} change the latter
		without changing the former. For a hidden carrier the issue can extend
		beyond the size of the noise. Theorem~\ref{thm:stationarymemory}
		shows that the projected fluctuations may themselves retain memory.
	\end{remark}
	
	\Needspace{14\baselineskip}
	\section{Incidence profiles, closure and local limits}
	\label{sec:observables-consolidated}
	
	The carrier data of Section~\ref{sec:population} enter two different
	limits. In dense systems we encode weighted interactions by kernels and
	ask which moments of the density profile evolve autonomously. In sparse
	systems we retain neighborhoods of units and carriers and study
	fluctuations of their local observations.
	
	\subsection{Continuum types and weighted package incidence}
	\label{subsec:continuum-kernel-limit}
	
	For dense systems with bounded kernels, a continuous type label leads to a
	profile of local densities. We test convergence on finite time intervals by
	weighted empirical averages. A binary field need not converge in $L^1$ to that
	profile.
	
	\begin{definition}[Incidence kernels and product cuts]
		\label{def:continuum-incidence-kernel}
		\textup{(i)}~Partition $[0,1]$ into $I_{1,N}=[0,1/N]$ and
		$I_{i,N}=((i-1)/N,i/N]$ for $2\le i\le N$.
		Fix a finite nonempty $\mathcal R\subset\{2,3,\dots\}$ and constants
		$B_r<\infty$. For each $N$ and $r\in\mathcal R$, choose weights
		\[
		0\le w^{(r,N)}_{i_1,\dots,i_r}\le B_r,
		\quad i_j\in\{1,\dots,N\},
		\]
		which vanish whenever two indices coincide and are symmetric in the
		neighbor indices $i_2,\dots,i_r$. A nonzero weight must have a declared
		$r$-unit interaction support from the packaging interaction assignment;
		its magnitude and focal orientation are additional kinetic data.
		Let $W_{r,N}$ be the step kernel with value
		$w^{(r,N)}_{i_1,\dots,i_r}$ on
		$I_{i_1,N}\times\cdots\times I_{i_r,N}$.
		\par
		\noindent\textup{(ii)}~Suppose there are measurable limit kernels
		$W_r:[0,1]^r\to[0,B_r]$ such that
		\[
		\begin{aligned}
			\|U\|_{\square,\otimes}
			&:=\sup_{\|g_j\|_\infty\le1}
			\left|\int_{[0,1]^r}U(u_1,\dots,u_r)
			\prod_{j=1}^r g_j(u_j)\,d\mathbf u\right|,\\
			\delta_N&:=\sum_{r\in\mathcal R}
			\|W_{r,N}-W_r\|_{\square,\otimes}\longrightarrow0.
		\end{aligned}
		\]
		The test functions $g_j$ are separately measurable and need not be
		equal. This is a labelled, product-test cut norm; no convergence up to
		unspecified relabelings is assumed.
	\end{definition}
	
	\begin{remark}[Scope of product-cut convergence]
		\label{rem:kernel-limit-scope}
		The interaction weights may be directed toward the focal coordinate;
		undirected packaged interactions are included as a special case.
		The finite uniform bound $B_r$ and the $N^{-(r-1)}$ normalization below
		place this theorem in a dense-interaction regime. Sparse structures with
		unbounded renormalized weights, general hypergraphons carrying latent
		higher-dimensional coordinates, or time-changing package incidence
		require other limit theories. Product-cut convergence is weaker than
		entrywise or $L^1$ convergence, but its labelled interpretation must be
		maintained. Related graphon and higher-order mean-field results already
		exist \cite{AyiEtAl2026,KuehnXu2025,AllmeierGast2025}.
	\end{remark}
	
	For $f:[0,1]\to[0,1]$, define the interaction field
	\begin{equation}\label{eq:continuum-incidence-field}
		\mathcal H_W(f)(u)
		=\sum_{r\in\mathcal R}\int_{[0,1]^{r-1}}
		W_r(u,v_2,\dots,v_r)\prod_{j=2}^r f(v_j)
		\,dv_2\cdots dv_r.
	\end{equation}
	Let $\ell:[0,1]\times[0,B_*]\to[0,\Lambda]$ be measurable in the
	first argument and uniformly $L$-Lipschitz in the second, where
	$B_*=\sum_rB_r$. Let $0\le\mu(u)\le\mu_*$ be measurable.
	The continuum packaged evolution equation is
	\begin{equation}\label{eq:continuum-packaged-ode}
		\partial_t f_t(u)=(1-f_t(u))
		\ell\bigl(u,\mathcal H_W(f_t)(u)\bigr)
		-\mu(u)f_t(u),\qquad f_{t=0}=f_0\in L^1([0,1];[0,1]).
	\end{equation}
	
	For the microscopic system, write
	\[
	H_i^N(x)=\sum_{r\in\mathcal R}\frac1{N^{r-1}}
	\sum_{j_2,\dots,j_r=1}^N
	w^{(r,N)}_{i,j_2,\dots,j_r}
	\prod_{a=2}^r x_{j_a}.
	\]
	The microscopic chain has only single-site jumps.
	The $0\to1$ flip rate is $\ell_{i,N}(H_i^N(x))$ and the $1\to0$ flip rate is $\mu_{i,N}$,
	where $\ell_{i,N}:[0,B_*]\to[0,\Lambda]$ is uniformly
	$L$-Lipschitz, $0\le\mu_{i,N}\le\mu_*$, and $\ell_N,\mu_N$
	are the associated step functions on the $I_{i,N}$.
	Assume the rate discrepancy
	\begin{equation*}
		\eta_N=\int_0^1\left[
		\sup_{0\le z\le B_*}|\ell_N(u,z)-\ell(u,z)|
		+|\mu_N(u)-\mu(u)|\right]du\longrightarrow0.
	\end{equation*}
	Assume independent Bernoulli initial variables with means
	$p_{i,N}^0$, and let $f_{0,N}$ be their stepwise mean profile.
	The initial approximation assumption is
	$\|f_{0,N}-f_0\|_{L^1}\to0$.
	For any $\varphi\in L^\infty([0,1])$ set
	$\varphi_{i,N}=N\int_{I_{i,N}}\varphi(u)du$ and
	\[
	M_N^{\varphi}(t)=\frac1N\sum_{i=1}^N
	\varphi_{i,N}X_i^N(t).
	\]
	
	\begin{lemma}[Field bounds from product cuts]
		\label{lem:product-cut-field-control}
		Put $C_*:=\sum_{r\in\mathcal R}(r-1)B_r$. For
		$0\le f,g\le1$ and bounded kernels $U_r,W_r$ with
		$0\le W_r\le B_r$,
		\begin{align*}
			\|\mathcal H_U(f)-\mathcal H_W(g)\|_{L^1}
			&\le\sum_{r\in\mathcal R}\|U_r-W_r\|_{\square,\otimes}
			+C_*\|f-g\|_{L^1},\\
			\|\mathcal H_W(f)-\mathcal H_W(g)\|_{L^1}
			&\le C_*\|f-g\|_{L^1}.
		\end{align*}
		Both estimates use the bounds $B_r$ only for $W_r$.
	\end{lemma}
	\begin{proof}
		Separate the kernel difference from the argument difference.
		For each order $r$, the $L^1$ norm of the kernel-difference field is
		the supremum of its integral against a bounded sign function in the
		first coordinate. The other $r-1$ test functions are copies of $f$,
		so the result is bounded by $\|U_r-W_r\|_{\square,\otimes}$.
		For the argument difference, telescope
		$\prod_{j=2}^rf(v_j)-\prod_{j=2}^rg(v_j)$, use that each factor
		lies in $[0,1]$, and integrate against $0\le W_r\le B_r$.
		The resulting bound is $(r-1)B_r\|f-g\|_1$.
	\end{proof}
	
	\begin{theorem}[Continuum limit for heterogeneous incidence]
		\label{thm:heterogeneous-continuum-kernel}
		Under Definition~\ref{def:continuum-incidence-kernel} and the rate
		and initial-law assumptions above, equation
		\eqref{eq:continuum-packaged-ode} has a unique global solution
		$f\in C([0,\infty);L^1([0,1]))$, with $0\le f_t\le1$ almost
		everywhere. Define
		\[
		L_*:=\Lambda+\mu_*+LC_*,\quad
		K_T:=1+(\Lambda+\mu_*)T+2\sqrt{(\Lambda+\mu_*)T}
		+LC_*T e^{LC_*T}.
		\]
		Then for every $T<\infty$ and every $\|\varphi\|_\infty\le1$,
		\begin{equation}\label{eq:hetero-kernel-rate}
			\begin{split}
				\mathbb E\sup_{t\le T}
				\left|M_N^\varphi(t)-\int_0^1\varphi(u)f_t(u)du\right|
				\le{}&\frac{K_T}{\sqrt N}\;+
				e^{L_*T}\left[\|f_{0,N}-f_0\|_{L^1}
				+T\bigl(\eta_N+L\delta_N\bigr)\right].
			\end{split}
		\end{equation}
		In particular, the weighted macroscopic observations converge
		uniformly on compact time intervals in expected supremum norm.
	\end{theorem}
	
	\begin{proof}
		The drift on the right of \eqref{eq:continuum-packaged-ode}
		acts Lipschitz-continuously on the $[0,1]$-valued part of $L^1$,
		with Lipschitz constant $L_*$, by
		Lemma~\ref{lem:product-cut-field-control}. Compose the drift with
		pointwise clipping to $[0,1]$, a contraction in $L^1$. This gives a
		globally Lipschitz vector field on all of $L^1$ and hence a unique
		global solution. By Fubini the integral equation gives an absolutely
		continuous time representative at almost every $u$. There the clipped
		drift is nonnegative below zero and nonpositive above one. Thus the
		negative part and the excess above one cannot increase from zero.
		Clipping is inactive along this solution.
		
		Let $p^N(t)=(p_i(t))$ be the unique deterministic finite-dimensional
		mean-field solution obtained by replacing $W_r$ with $W_{r,N}$ and
		$\ell,\mu$ with $\ell_N,\mu_N$. It satisfies
		\[
		\dot p_i=(1-p_i)\ell_{i,N}(H_i^N(p))
		-\mu_{i,N}p_i,
		\quad p_i(0)=p_{i,N}^0.
		\]
		Its step profile $f_N(t)$ satisfies the corresponding kernel equation.
		Lemma~\ref{lem:product-cut-field-control}, the rate discrepancy,
		and Gronwall's lemma give
		\begin{equation}\label{eq:continuum-step-stability}
			\sup_{t\le T}\|f_N(t)-f_t\|_1
			\le e^{L_*T}\bigl[\|f_{0,N}-f_0\|_1
			+T(\eta_N+L\delta_N)\bigr].
		\end{equation}
		
		Construct independent time-inhomogeneous spin processes $Y_i(t)$,
		starting from the same independent Bernoulli variables as $X_i^N(0)$,
		whose birth rates are the deterministic quantities
		$\ell_{i,N}(H_i^N(p(t)))$ and whose death rates are $\mu_{i,N}$.
		The $Y_i(t)$ remain independent and satisfy
		$\mathbb E Y_i(t)=p_i(t)$. Write
		$D_N(t)=N^{-1}\sum_i|X_i^N(t)-Y_i(t)|$.
		Use a basic coupling of the two spin systems: while the spins agree,
		new disagreement at site $i$ can be created only at rate at most
		$L|H_i^N(X)-H_i^N(p)|$. By telescoping products and using
		$|w^{(r,N)}|\le B_r$,
		\[
		\frac1N\sum_i|H_i^N(X)-H_i^N(Y)|
		\le C_*D_N.
		\]
		Since the $Y_j(t)$ are independent and the coefficients vanish when
		indices are repeated, $\mathbb E H_i^N(Y)=H_i^N(p)$.
		Changing one $Y_j$ changes the field by at most $C_*/N$;
		therefore a bounded-differences variance estimate gives
		$\mathbb E|H_i^N(Y)-H_i^N(p)|\le C_*/\sqrt N$.
		Counting created disagreements and using Gronwall yields
		\begin{equation}\label{eq:continuum-coupling}
			\mathbb E\sup_{t\le T}D_N(t)
			\le \frac{LC_*T}{\sqrt N}e^{LC_*T}.
		\end{equation}
		
		For $\|\varphi\|_\infty\le1$, the independent comparison spins
		satisfy
		\[
		\mathbb E\sup_{t\le T}
		\left|\frac1N\sum_i\varphi_{i,N}
		\bigl(Y_i(t)-p_i(t)\bigr)\right|
		\le \frac{1+(\Lambda+\mu_*)T
			+2\sqrt{(\Lambda+\mu_*)T}}{\sqrt N}.
		\]
		Indeed, the centered weighted sum has an initial variance at most
		$1/N$, a martingale of predictable quadratic variation at most
		$(\Lambda+\mu_*)T/N$, and an integrated drift which, at every fixed
		time, is a sum of independent centered terms bounded in absolute
		value by $\Lambda+\mu_*$. Doob's inequality and Cauchy--Schwarz
		prove this estimate.
		Finally,
		$N^{-1}\sum_i\varphi_{i,N}p_i(t)=\int_0^1\varphi(u)f_N(t,u)du$.
		Combining this identity, \eqref{eq:continuum-step-stability},
		\eqref{eq:continuum-coupling}, and the comparison-spin estimate
		proves \eqref{eq:hetero-kernel-rate}.
	\end{proof}
	
	Ayi, Pouradier Duteil and Poyato allow nonexchangeable systems of continuous
	trajectories with interactions of unbounded rank~\cite{AyiEtAl2026}. Graphon
	approximations of stochastic systems also give quantitative
	estimates~\cite{AllmeierGast2025}. Here bounded-order incidence kernels govern
	binary jumps. The bound controls the expected time supremum for each fixed
	bounded test, with separate kernel, rate and sampling errors. A strong
	spin-field limit and unbounded interaction orders are outside its scope.
	
	\begin{corollary}[Convergence of package activity]
		\label{cor:continuum-package-activity}
		Under Theorem~\ref{thm:heterogeneous-continuum-kernel}, fix
		$r\in\mathcal R$ and define the weighted $r$-package activity
		\[
		C_{r,N}(t)=\frac1{N^r}\sum_{i_1,\dots,i_r=1}^N
		w^{(r,N)}_{i_1,\dots,i_r}\prod_{a=1}^r X_{i_a}^N(t),
		\qquad
		c_r(t)=\int_{[0,1]^r}W_r(\mathbf u)
		\prod_{a=1}^rf_t(u_a)d\mathbf u.
		\]
		Then for each $T<\infty$,
		\[
		\sup_{t\le T}\mathbb E|C_{r,N}(t)-c_r(t)|
		\le \frac{rB_r}{\sqrt N}
		\bigl(1+LC_*Te^{LC_*T}\bigr)
		+\|W_{r,N}-W_r\|_{\square,\otimes}
		+rB_r\sup_{t\le T}\|f_N(t)-f_t\|_1,
		\]
		where the last term is bounded by $rB_r$ times the right side of
		\eqref{eq:continuum-step-stability}. Consequently
		$\sup_{t\le T}\mathbb E|C_{r,N}(t)-c_r(t)|\to0$.
		This is a bound on the \emph{supremum of expected errors}, not
		on the expected temporal supremum.
	\end{corollary}
	\begin{proof}
		Use the comparison spins $Y_i$ from the preceding proof.
		A change in one coordinate affects the normalized package
		activity by at most $rB_r/N$, and telescoping products gives
		$|C_{r,N}(X)-C_{r,N}(Y)|\le rB_rD_N$.
		At any fixed time, the $Y_i$ are independent Bernoulli variables
		with means $p_i$, and repeated indices have zero coefficient. Hence
		$\mathbb EC_{r,N}(Y)=\int_{[0,1]^r}W_{r,N}(\mathbf u)\prod_{a=1}^r f_N(t,u_a)\,d\mathbf u$.
		Bounded differences give
		$\mathbb E|C_{r,N}(Y)-\mathbb EC_{r,N}(Y)|\le rB_r/\sqrt N$.
		The difference between the deterministic product integrals is
		bounded by the product-test cut norm and
		$rB_r\|f_N-f\|_1$. Combine these bounds with
		\eqref{eq:continuum-coupling}.
	\end{proof}
	
	\paragraph{Error constants for the three limits.}
	If $L_\ell$ is a Lipschitz constant of $\ell$, then
	$F$ is Lipschitz with the conservative constant
	\[
	L_F\le\Lambda+\mu+L_\ell\sum_{r\in\mathcal R}|
	\beta_r|(r-1).
	\]
	The sampling lemma gives a usable drift-error constant
	$C=L_\ell\sum_{r\in\mathcal R}|
	\beta_r|(r-1)r/2$.
	For the continuum-type result, the product-cut field Lipschitz
	constant is $C_*=\sum_r(r-1)B_r$ and a drift Lipschitz constant is
	$L_*=\Lambda+\mu_*+LC_*$. The bounded-difference and coupling
	argument controls weighted empirical observations, not the binary
	step field in $L^1$.
	For the heterogeneous finite-type result, the conservative Lipschitz constant
	$L_F$ is specified in Theorem~\ref{thm:heterogeneous-packaged-limit};
	the tensor certificate contributes an $O(N_{\min}^{-1})$ sampling
	error plus $\Delta_N$. These are finite-time controls; they do not
	imply uniform-in-time stability as $T\to\infty$.
	
	\subsection{Finite-dimensional closure and moment equations}
	\label{subsec:structural-macro-closure}
	The profile in Theorem~\ref{thm:heterogeneous-continuum-kernel} evolves
	autonomously. Can a finite list of its moments do the same for \emph{every}
	initial profile? Even for finite-rank kernels, invariance of one prepared
	family is a weaker property.
	
	\begin{definition}[Autonomous moment closure]
		\label{def:all-profile-moment-closure}
		Let $\mathcal X=L^\infty([0,1];[0,1])$ and let
		$\dot f=\mathcal F(f)$ define a well-posed evolution on $\mathcal X$.
		For a finite-dimensional subspace $E\subset L^\infty([0,1])$ with
		basis $\phi_1,\ldots,\phi_d$, write
		$M_E(f)=(\int\phi_j f)_{j=1}^d$.
		The moments in $E$ have \emph{universal autonomous closure} if there is
		a locally Lipschitz vector field $G$ on their attainable range, or an
		extension to a neighborhood of that range, such that every solution
		satisfies $\frac d{dt}M_E(f_t)=G(M_E(f_t))$.
		Here \emph{universal} refers to all solutions; it is unrelated to the
		universality notions of Definition~\ref{def:universality}.
		An \emph{invariant-family reduction} instead requires this only for
		initial profiles in a specified finite-dimensional invariant subset of
		$\mathcal X$.
	\end{definition}
	
	\begin{proposition}[Factor criterion for moments]
		\label{prop:macro-factor-criterion}
		In Definition~\ref{def:all-profile-moment-closure}, universal closure
		holds exactly when some admissible locally Lipschitz $G$ satisfies
		\begin{equation*}
			M_E(\mathcal F(f))=G(M_E(f))\qquad(f\in\mathcal X).
		\end{equation*}
		In particular the left side is constant on each $M_E$-fiber.
	\end{proposition}
	\begin{proof}
		Differentiate at time zero for necessity. Conversely the chain
		rule gives the moment equation and uniqueness gives the factor
		of Theorem~\ref{thm:descent}.
	\end{proof}
	
	\begin{theorem}[Quadratic criterion for moment closure]
		\label{thm:quadratic-moment-factorization}
		Let $W\in L^\infty([0,1]^2;[0,\infty))$ and consider the
		birth-only equation $\dot f=(1-f)Wf$, with
		$(Wf)(u)=\int_0^1W(u,v)f(v)\,dv$.  Let $E$ be any
		finite-dimensional subspace of $L^\infty([0,1])$.  For $\phi\in E$
		define the linear and symmetric bilinear forms
		\begin{align*}
			L_\phi(g)&=\int_0^1\phi(u)(Wg)(u)\,du,\\
			S_\phi(g,h)&=\frac12\iint_{[0,1]^2}
			[\phi(u)W(u,v)+\phi(v)W(v,u)]g(u)h(v)\,du\,dv.
		\end{align*}
		Then $M_E$ has universal autonomous closure if and only if, for
		every $\phi\in E$ and $g\in\ker M_E$,
		\begin{equation}\label{eq:quadratic-factor-test}
			L_\phi(g)=0,
			\qquad S_\phi(g,h)=0\quad\text{for all }h\in L^\infty([0,1]).
		\end{equation}
		When these conditions hold, the exact quotient vector field is a
		polynomial of degree at most two in the chosen moment coordinates.
	\end{theorem}
	\begin{proof}
		For $0\le f\le1$ the observable derivative is
		$D_\phi(f)=L_\phi(f)-S_\phi(f,f)$.  If
		\eqref{eq:quadratic-factor-test} holds, both the linear form and
		the symmetric bilinear form factor through the finite-dimensional
		quotient by $\ker M_E$.  Thus $D_\phi$ is a degree-at-most-two
		polynomial in $M_E(f)$, giving an autonomous, locally Lipschitz ODE.
		
		Conversely, let $g\in\ker M_E$ be bounded.  For any profile $f$
		strictly between zero and one in the $L^\infty$ sense, and sufficiently
		small $\varepsilon$, the two profiles $f\pm\varepsilon g$ have the
		same moments.  Universal closure forces
		$D_\phi(f+\varepsilon g)=D_\phi(f-\varepsilon g)$, giving
		$L_\phi(g)-2S_\phi(f,g)=0$.  Set $f\equiv1/2$ and then replace
		$f$ by $1/2+\delta h$ for an arbitrary bounded $h$ and sufficiently
		small $\delta$.  Subtracting these identities gives
		$S_\phi(h,g)=0$ for every $h$, and then $L_\phi(g)=0$.
		This proves necessity.
	\end{proof}
	
	\begin{theorem}[Block closure for all profiles]
		\label{thm:all-profile-block-closure}
		Suppose $[0,1]=\dot\bigcup_{a=1}^dU_a$ is a finite measurable
		partition with $p_a=|U_a|>0$.  For every package order $r$, suppose
		$W_r$ is constant almost everywhere on each product block
		$U_{a_1}\times\cdots\times U_{a_r}$, with block values
		$w^{(r)}_{a_1,\dots,a_r}$.  Suppose the activation and death rates
		are blockwise constant in the focal coordinate:
		$\ell(u,z)=\ell_a(z)$ and $\mu(u)=\mu_a$ for $u\in U_a$.
		Then for \emph{every} admissible initial profile $f_0$, not only
		block-constant profiles, the block means
		\[
		m_a(t)=p_a^{-1}\int_{U_a}f_t(u)\,du
		\]
		obey the exact $d$-dimensional system
		\begin{equation}\label{eq:all-profile-block-ode}
			\dot m_a=(1-m_a)\ell_a\!\left(
			\sum_{r\in\mathcal R}\sum_{b_2,\ldots,b_r=1}^d
			w^{(r)}_{a,b_2,\ldots,b_r}
			\prod_{j=2}^r p_{b_j}m_{b_j}\right)-\mu_a m_a.
		\end{equation}
		If $f_0$ is block constant, the \emph{whole profile} remains
		block constant and the same equations describe the complete profile.
	\end{theorem}
	\begin{proof}
		For any profile $f$, factorization of the integrals on the product
		blocks shows that $\mathcal H_W(f)(u)$ is constant for almost every
		$u\in U_a$ and equals the field in parentheses in
		\eqref{eq:all-profile-block-ode}.  Integrating the continuum
		vector field over $U_a$ yields
		\[
		\dot m_a=p_a^{-1}\int_{U_a}(1-f(u))\ell_a(h_a(\mathbf m))\,du
		-\mu_a m_a
		=(1-m_a)\ell_a(h_a(\mathbf m))-\mu_a m_a.
		\]
		The derivation uses no within-block homogeneity of $f_0$.
		For block-constant $f_0$, the continuum vector field preserves the
		space of block-constant profiles, so uniqueness proves the last
		assertion.  The block ODE is globally well posed on $[0,1]^d$ under
		the bounded Lipschitz rate hypotheses of the continuum theorem.
	\end{proof}
	
	This gives the limiting ODE in Section~\ref{subsec:hetero-limit}
	when the response uses the sum of the order-specific fields and
	$\kappa^{(r)}_{a,b_2,\ldots,b_r}
	=w^{(r)}_{a,b_2,\ldots,b_r}\prod_{j=2}^r p_{b_j}\ge0$.
	\begin{remark}[Sufficiency of block structure]
		Block-constant interaction kernels give an all-profile finite-dimensional
		quotient.  They are \emph{not necessary}: more general source-variable
		heterogeneity can be retained by finitely many weighted moments.  The
		next theorem gives an exact rank-one classification and shows why
		finite operator rank alone is insufficient.
	\end{remark}
	
	\begin{theorem}[Rank-one closure criterion]
		\label{thm:rank-one-exact-moment-classification}
		Let $a,b\in L^\infty([0,1])$ be nonnegative with $\int b>0$ and
		consider the well-posed logistic birth-only flow
		\begin{equation}\label{eq:rank-one-continuum-flow}
			\partial_t f_t(u)=a(u)(1-f_t(u))\,B(f_t),
			\qquad B(f)=\int_0^1 b(v)f(v)\,dv.
		\end{equation}
		Its pairwise kernel $W(u,v)=a(u)b(v)$ has rank one unless
		$a=0$ almost everywhere, in which case the flow is stationary.
		For a finite-dimensional
		$E\subset L^\infty([0,1])$ containing $1$ and $b$, the following
		are equivalent:
		\begin{enumerate}[label=\textup{(\roman*)}]
			\item The moments $M_E$ have universal autonomous closure for all
			initial profiles $0\le f_0\le1$.
			\item $aE\subseteq E$, where $aE=\{a\phi:\phi\in E\}$.
		\end{enumerate}
		Consequently, \emph{there exists} such a finite-dimensional moment
		space $E$ if and only if $a$ has finite essential range.  If $a$ has
		$s$ essential values, one may take
		\begin{equation}\label{eq:rankone-explicit-observable-space}
			E=\operatorname{span}\bigl\{\one_{\{a=a_j\}},
			b\one_{\{a=a_j\}}:1\le j\le s\bigr\},
			\qquad\dim E\le 2s.
		\end{equation}
		If $a$ has infinite essential range, no finite family of
		\emph{linear moments} whose span contains both $1$ and $b$ has exact
		autonomous closure for all initial profiles.
	\end{theorem}
	\begin{proof}
		\textit{(ii) $\Rightarrow$ (i).}~For $\phi\in E$, the derivative of its moment along
		\eqref{eq:rank-one-continuum-flow} is
		\begin{equation}\label{eq:rankone-moment-derivative}
			\frac d{dt}\int\phi f_t
			=B(f_t)\left(\int\phi a-\int(\phi a)f_t\right).
		\end{equation}
		If $aE\subseteq E$, the right-hand side is an explicit quadratic
		polynomial in the coordinates $M_E(f_t)$ because $b\in E$; hence it
		defines a globally Lipschitz quotient vector field on the bounded
		attainable moment set (and a locally Lipschitz extension).
		This proves sufficiency.
		
		\noindent\textit{(i) $\Rightarrow$ (ii).}~For necessity, choose the constant profile $f_*=1/2$, so
		$B(f_*)=\frac12\int b>0$.  Let $h\in L^\infty$ annihilate all
		moments in $E$, $\int\phi h=0$ for every $\phi\in E$.
		For sufficiently small $\varepsilon>0$, the profiles
		$f_*\pm\varepsilon h$ are admissible and have exactly the same
		$M_E$ values, including $B(f_*\pm\varepsilon h)=B(f_*)$.
		Universal closure forces equality of their derivatives in
		\eqref{eq:rankone-moment-derivative}; subtracting gives
		$\int(\phi a)h=0$ for every $\phi\in E$.  Since $E$ is finite
		dimensional, the double-annihilator identity (or $L^2$ orthogonal
		projection) implies $\phi a\in E$.  Thus $aE\subseteq E$.
		
		\noindent\textit{Existence of a finite space.}~If $1\in E$ and $aE\subseteq E$, then $1,a,a^2,\ldots\in E$.
		Finite dimensionality yields a nonzero polynomial $P$ with
		$P(a)=0$ almost everywhere, so the essential range of $a$ is finite.
		Conversely, if $a$ takes the finitely many values $a_1,\ldots,a_s$,
		the space in \eqref{eq:rankone-explicit-observable-space} contains
		$1,b$, is finite dimensional, and is preserved by multiplication by
		$a$.  This proves the final equivalence.
	\end{proof}
	
	Li and Rabitz characterize exact finite-dimensional linear lumping by common
	invariant spaces of transposed Jacobians~\cite{LiRabitz1989}. For polynomial systems, CLUE preserves prescribed linear observables
	under lumping. See Algorithm~1 in the preprint of~\cite{OvchinnikovEtAl2021}. R\'ozsa and T\'oth give an invariant-kernel criterion for linear
	evolution in abstract spaces~\cite[Theorem~4]{RozsaToth2004}. For the
	continuum birth flow the relevant operator on tests is multiplication by $a$.
	Requiring $1,b\in E$ converts invariance into an exact existence criterion in
	terms of the essential range of $a$.
	
	\begin{example}[Finite rank without finite closure]
		\label{ex:rank-one-hierarchy}
		Take $a(u)=b(u)=u$, so $W(u,v)=uv$ has operator rank one.
		With $m_k(t)=\int_0^1u^kf_t(u)\,du$, equation
		\eqref{eq:rank-one-continuum-flow} gives the infinite hierarchy
		\begin{equation*}
			\dot m_k=m_1\left(\frac1{k+2}-m_{k+1}\right),
			\qquad k=0,1,2,\ldots.
		\end{equation*}
		No finite-dimensional linear-moment family containing $m_0$ and
		$m_1$ closes for every initial profile, by
		Theorem~\ref{thm:rank-one-exact-moment-classification}.
		However, if $f_0(u)\equiv c\in[0,1]$, the one-parameter family
		\[
		f_t(u)=1-(1-c)e^{-uA(t)},\qquad
		\dot A=\frac12-(1-c)\int_0^1u e^{-uA}\,du,\quad A(0)=0
		\]
		is invariant.  This is a valid \emph{restricted-initial-family}
		reduction, not universal moment closure.
	\end{example}
	
	\begin{example}[Finite closure beyond step kernels]
		\label{ex:rank-one-weighted-closure}
		Let $a=1$ on $[0,1/2]$, $a=2$ on $(1/2,1]$, and let
		$b(u)=u$.  Although the source dependence is continuous and
		$W(u,v)=a(u)v$ is not constant on any finite product-block partition
		in the source variable, the four moments
		\[
		p_j=\int_{U_j}f(u)\,du,\qquad
		q_j=\int_{U_j}u f(u)\,du,\qquad j=1,2,
		\]
		close for \emph{every} initial profile:
		\[
		\dot p_j=a_j(q_1+q_2)(|U_j|-p_j),\qquad
		\dot q_j=a_j(q_1+q_2)
		\left(\int_{U_j}u\,du-q_j\right).
		\]
		This shows that finite block kernels are sufficient, but not
		necessary, for all-profile finite-dimensional macroscopic closure.
	\end{example}
	
	\begin{remark}[Antecedents of the closure criterion]
		Universal moment closure is an exact factor condition for a
		nonlinear flow.  Classical Koopman theory distinguishes invariant observable algebras from
		finite-dimensional invariant linear spaces. The latter require a \emph{linear}
		quotient flow. Here the quotient flow may be nonlinear.  In coupled-cell networks, balanced partitions characterize synchrony
		subspaces invariant under all admissible vector fields
		\cite{StewartEtAl2003}.
		Here the rank-one criterion concerns a nonlinear kinetic flow
		on the entire admissible profile class.
	\end{remark}
	
	\begin{example}[Profile closure without density closure]
		\label{ex:continuum-no-scalar}
		Take a pairwise kernel $W_2(u,v)=uv$, the rates
		$\ell(u,z)=z$ on the attained interval $0\le z\le1$ (extended by
		clipping outside it), and $\mu=0$. Then
		\[
		\partial_t f(u)=(1-f(u))u\int_0^1vf(v)dv.
		\]
		The two initial profiles $f_0(u)=1/2$ and
		$g_0(u)=\one_{[0,1/2]}(u)$ both have aggregate density $1/2$, but
		\[
		\left.\frac d{dt}\int f_t\right|_{t=0}=\frac1{16},
		\qquad
		\left.\frac d{dt}\int g_t\right|_{t=0}=\frac3{64}.
		\]
		Thus the continuum profile has an autonomous evolution but the
		scalar total density does not close, even for a symmetric pairwise
		kernel. With higher-order $W_r$ the same issue persists.
	\end{example}
	
	\begin{proposition}[Cut convergence without strong convergence]
		\label{prop:hadamard-kernel-approximation}
		There exist symmetric, nonnegative, uniformly bounded pair-package
		weights with distinct-index supports for which
		$\|W_{2,N}-\tfrac12\|_{\square,\otimes}\to0$ but
		$\|W_{2,N}-\tfrac12\|_{L^1}\not\to0$.
		More explicitly, for $N=2^m$ choose a symmetric Sylvester Hadamard
		matrix $H_N=(h_{ij})$ with $H_NH_N^\mathsf T=NI$. Set
		$w_{ii}=0$ and $w_{ij}=\tfrac12+\tfrac14h_{ij}$ when $i\ne j$.
		Then
		\[
		\|W_{2,N}-\tfrac12\|_{L^1}
		=\tfrac14+\frac1{4N},\qquad
		\|W_{2,N}-\tfrac12\|_{\square,\otimes}
		\le\frac1{4\sqrt N}+\frac3{4N}.
		\]
	\end{proposition}
	\begin{proof}
		Every off-diagonal entry differs from $1/2$ by absolute value
		$1/4$; every diagonal entry differs by $1/2$. This gives the
		$L^1$ identity. Without the diagonal deletion, the product-test
		norm of $(1/4)H_N$ is at most $1/(4\sqrt N)$, by
		$\|H_N\|_{\mathrm{op}}=\sqrt N$ and the Euclidean bounds for test
		vectors in $[-1,1]^N$. Correcting the diagonal entries contributes
		at most $3/(4N)$ to the product-test norm. For an intervening size
		$N$, take the leading principal submatrix of $H_M$ for the next
		power of two $M<2N$. Its operator norm is at most $\sqrt M$, so the
		cut bound becomes $\sqrt M/(4N)+3/(4N)$ and the $L^1$ identity is
		unchanged.
	\end{proof}
	
	\begin{remark}[Failure of microscopic $L^1$ convergence]
		\label{rem:no-spin-l1}
		If the spins are independent Bernoulli$(1/2)$ at time zero and
		$f_0\equiv1/2$, then the stepwise spin field $x_N$ satisfies
		$\mathbb E\|x_N-f_0\|_{L^1}=1/2$ for every $N$.
		The estimate in \eqref{eq:hetero-kernel-rate} therefore controls each fixed
		weighted observation on a bounded time interval. Interchanging the expectation
		and the supremum over all bounded tests would instead control the raw spin
		field, contradicting this example. Uniform estimates over all times, stationary
		limits and phase transitions lie outside this finite-time result.
	\end{remark}
	
	\subsection{Higher-order interactions and approximate moment closure}
	\label{subsec:higher-order-approx-closure}
	To extend Theorem~\ref{thm:quadratic-moment-factorization} to higher orders,
	specialize \eqref{eq:continuum-packaged-ode} to activation affine in the
	field on its attained bounded range.
	
	Fix a finite set $\mathcal R\subset\{2,3,\ldots,R\}$, bounded
	nonnegative functions $\alpha,\mu$, and nonnegative kernels
	$W_r\in L^\infty([0,1]^r)$.  For bounded arguments define the
	$(r-1)$-linear field
	\[
	T_r(g_2,\ldots,g_r)(u)=\int_{[0,1]^{r-1}}
	W_r(u,v_2,\ldots,v_r)\prod_{j=2}^rg_j(v_j)\,d\mathbf v,
	\]
	and consider the birth--death profile evolution
	\begin{equation}\label{eq:higher-order-flow}
		\dot f=\mathcal F(f):=(1-f)
		\left(\alpha+\sum_{r\in\mathcal R}T_r(f,\ldots,f)\right)-\mu f,
		\qquad 0\le f\le1.
	\end{equation}
	It is a polynomial vector field on $L^\infty$, bounded and Lipschitz on bounded sets, and generates
	well-posed forward dynamics on the invariant cube $0\le f\le1$.
	For the finite-dimensional space $E$ and moment map $M_E$ of
	Definition~\ref{def:all-profile-moment-closure}, and $\phi\in E$, set
	\begin{equation}\label{eq:observed-polynomial}
		\begin{split}
			D_\phi(f):=\int_0^1\phi\mathcal F(f)
			={}&\int\phi\alpha-\int\phi(\alpha+\mu)f\\
			&+\sum_{r\in\mathcal R}\left[\int\phi\,T_r(f^{\otimes(r-1)})
			-\int\phi f\,T_r(f^{\otimes(r-1)})\right].
		\end{split}
	\end{equation}
	There is a unique homogeneous decomposition
	$D_\phi(f)=\sum_{k=0}^{R}P_{\phi,k}(f)$.
	For $k\ge1$ let $B_{\phi,k}$ denote the unique symmetric continuous
	$k$-linear polarization of $P_{\phi,k}$, so
	$P_{\phi,k}(f)=B_{\phi,k}(f,\ldots,f)$.
	The polarizations are taken after summing contributions from all
	interaction orders of the same homogeneous polynomial degree.
	Factorization is tested on these combined forms.
	
	\begin{theorem}[Polynomial criterion for moment closure]
		\label{thm:higher-order-polarization}
		Under \eqref{eq:higher-order-flow}, for any finite-dimensional
		$E\subset L^\infty([0,1])$ the following are equivalent.
		\begin{enumerate}[label=\textup{(\roman*)}]
			\item The moments $M_E(f)$ have universal autonomous closure for
			all initial profiles $0\le f_0\le1$.
			\item For every $\phi\in E$, every $1\le k\le R$, every
			$h\in\ker M_E$, and all $g_2,\ldots,g_k\in L^\infty$,
			\begin{equation}\label{eq:kernel-polarization}
				B_{\phi,k}(h,g_2,\ldots,g_k)=0.
			\end{equation}
		\end{enumerate}
		When they hold, the exact quotient vector field is a polynomial of
		degree at most $R$ on the finite-dimensional moment space.
	\end{theorem}
	\begin{proof}
		\textit{(ii) $\Rightarrow$ (i).}~If \eqref{eq:kernel-polarization} holds, each symmetric
		multilinear form $B_{\phi,k}$ descends to the quotient
		$L^\infty/\ker M_E$.  Since the moment map identifies that quotient
		with a finite-dimensional vector space, every $D_\phi$ is a
		polynomial in $M_E(f)$.  This produces a locally Lipschitz
		finite-dimensional vector field and proves sufficiency by
		Proposition~\ref{prop:macro-factor-criterion}.
		
		\noindent\textit{(i) $\Rightarrow$ (ii).}~For necessity, universal closure implies that $D_\phi$ is constant
		on each attainable moment fiber.  Fix any $h\in\ker M_E$ and any
		profile $f$ in an open $L^\infty$-ball centered at $1/2$ whose
		values lie strictly between zero and one.  For sufficiently small
		$\varepsilon$, the profiles $f\pm\varepsilon h$ are admissible and
		have identical moments.  Thus the directional derivative
		$D D_\phi(f)[h]$ vanishes throughout this open ball.  As a
		continuous polynomial in $f$, it then vanishes identically on
		$L^\infty$: restrict it to a line through the center of the ball
		and use the usual one-variable polynomial identity.  Evaluate at
		$f=tg$ and equate powers of $t$ to get
		$B_{\phi,k}(h,g,\ldots,g)=0$ for every $k$.  Polarization gives
		\eqref{eq:kernel-polarization} for arbitrary remaining
		arguments.
	\end{proof}
	
	For example, with only two-body and three-body interactions, the
	homogeneous degrees of \eqref{eq:observed-polynomial} are
	\[
	\begin{array}{ll}
		P_{\phi,1}(f)=-\int\phi(\alpha+\mu)f+\int\phi T_2(f),
		&P_{\phi,2}(f)=\int\phi T_3(f,f)-\int\phi fT_2(f),\\[2pt]
		P_{\phi,3}(f)=-\int\phi fT_3(f,f).
	\end{array}
	\]
	Thus quadratic and cubic compatibility must both be checked; a
	rank bound on the integral operator $T_r$ is not sufficient.
	
	\begin{corollary}[Moment tests for separable kernels]
		\label{cor:separable-moment-module}
		Suppose each kernel is a finite sum of separated terms,
		\[
		W_r(u,v_2,\ldots,v_r)
		=\sum_{\ell=1}^{L_r}a_{r\ell}(u)
		\prod_{j=2}^rb_{r\ell j}(v_j),
		\]
		with bounded functions and nonnegative resulting rates.  Let
		$E\subset L^\infty$ be finite dimensional, contain $1$ and every
		source factor $b_{r\ell j}$, and satisfy
		\[
		(\alpha+\mu)E\subseteq E,
		\qquad a_{r\ell}E\subseteq E\quad\text{for all }r,\ell.
		\]
		Then the moments in $E$ have universal autonomous closure.  Their
		closed vector field is polynomial of degree at most $R$.
	\end{corollary}
	\begin{proof}
		For each $\phi\in E$, use \eqref{eq:observed-polynomial}
		and separation to write the derivative as
		\[
		\begin{split}
			D_\phi(f)={}&\int\phi\alpha-\int\phi(\alpha+\mu)f\\
			&+\sum_{r,\ell}\left(\prod_{j=2}^r\int b_{r\ell j}f\right)
			\left(\int\phi a_{r\ell}-\int\phi a_{r\ell}f\right).
		\end{split}
		\]
		By the module-stability assumptions every factor depends only on
		moments in $E$; constants are known.  This yields the quotient
		polynomial.
	\end{proof}
	
	\begin{corollary}[Higher-order obstruction to closure]
		\label{cor:higher-order-rank-one}
		Fix $r\ge2$, nonnegative $a,b\in L^\infty$ with $\int b>0$, and
		consider
		\begin{equation*}
			\dot f(u)=a(u)(1-f(u))\left(\int bf\right)^{r-1}.
		\end{equation*}
		For a finite-dimensional $E$ containing $1,b$, its moments close
		for every initial profile if and only if $aE\subseteq E$.  Such an
		$E$ exists if and only if $a$ takes finitely many essential values.
	\end{corollary}
	\begin{proof}
		Sufficiency follows from
		Corollary~\ref{cor:separable-moment-module} with
		$W_r=a\otimes b^{\otimes(r-1)}$.  Conversely, use
		$f_*=1/2$ and an arbitrary bounded $h\in\ker M_E$.  Both
		$f_*\pm\varepsilon h$ have the same moments and the same strictly
		positive value $\int bf_*$.  Equality of their observed drift
		forces $\int\phi ah=0$ for every $\phi\in E$, hence
		$aE\subseteq E$ by the finite-dimensional annihilator theorem.
		As $1\in E$, it follows that $1,a,a^2,\ldots\in E$.  A finite
		linear dependence gives a nonzero polynomial vanishing on the
		essential range of $a$, so that range is finite.  Conversely,
		if $a$ has finitely many essential values, the space in
		\eqref{eq:rankone-explicit-observable-space} is finite dimensional,
		contains $1,b$, and is invariant under multiplication by $a$.
	\end{proof}
	
	\begin{example}[An infinite triple-interaction hierarchy]
		\label{ex:triple-infinite-moments}
		Take $W_3(u,v,w)=uvw$, $\alpha=\mu=0$.  Then
		\[
		\dot f(u)=u(1-f(u))m_1^2,
		\qquad m_j=\int_0^1u^jf(u)\,du,
		\]
		so that for all $k\ge0$,
		\begin{equation*}
			\dot m_k=m_1^2\left(\frac1{k+2}-m_{k+1}\right).
		\end{equation*}
		This third-order kernel has rank one in the separated-tensor
		sense, but no finite family of linear moments containing $m_0,m_1$
		closes for all profiles.  A concrete three-moment obstruction is
		obtained from
		\[
		f_\pm(u)=\tfrac12\pm\tfrac14
		\bigl(20u^3-30u^2+12u-1\bigr).
		\]
		These profiles lie in $[0,1]$ and have the same $m_0,m_1,m_2$
		by shifted-Legendre orthogonality, but
		\[
		\dot m_2^{(+)}(0)=\frac{69}{8960}
		\ne \frac{71}{8960}=\dot m_2^{(-)}(0).
		\]
		This example rules out \emph{all-profile linear-moment closure}. A nonlinear
		invariant family restricted to particular profiles is a different question.
	\end{example}
	
	\begin{proposition}[Error from a closure defect]
		\label{prop:residual-gronwall}
		Let $M$ be a bounded linear observation map into a finite-dimensional normed space, $\dot f=\mathcal F(f)$
		a well-posed evolution, and $G$ an $L_G$-Lipschitz vector field on an
		invariant macroscopic domain containing all $M(f_t)$.  Suppose
		\[
		\|M\mathcal F(f)-G(Mf)\|\le\Delta
		\qquad\text{for every admissible }f.
		\]
		If $z$ solves $\dot z=G(z)$ with $z(0)=Mf_0$, then
		\begin{equation}\label{eq:residual-bound}
			\sup_{0\le t\le T}\|Mf_t-z(t)\|
			\le\Delta\frac{e^{L_GT}-1}{L_G},
		\end{equation}
		with the quotient interpreted as $T$ when $L_G=0$.
	\end{proposition}
	\begin{proof}
		Subtract the integral equations for $Mf_t$ and $z(t)$, bound
		the uniform residual by $\Delta$, and apply Gronwall's inequality.
	\end{proof}
	
	The general residual bound becomes an explicit incidence-level
	statement when the comparison equation is generated by a finite
	block model.
	
	\begin{theorem}[Block approximation error]
		\label{thm:approx-higher-order-block}
		Let $[0,1]=\dot\bigcup_{a=1}^dU_a$ be a measurable partition with
		$p_a=|U_a|>0$, $p_{\min}=\min_a p_a$.  Let the actual bounded
		nonnegative data in \eqref{eq:higher-order-flow} be
		$\alpha,\mu,W_r$, and choose blockwise constant nonnegative
		reference coefficients $\bar\alpha_a,\bar\mu_a,\bar w^{(r)}_{a_1,\ldots,a_r}$.
		Let $\bar\alpha,\bar\mu,\bar W_r$ denote the corresponding step
		functions and define
		\begin{equation}\label{eq:block-error}
			\Delta_{\mathrm{blk}}=
			\|\alpha-\bar\alpha\|_\infty+
			\|\mu-\bar\mu\|_\infty+
			\frac1{p_{\min}}\sum_{r\in\mathcal R}
			\|W_r-\bar W_r\|_{\square,\otimes},
		\end{equation}
		using Definition~\ref{def:continuum-incidence-kernel} for the
		product-test cut norm.  Let
		$m_a(f)=p_a^{-1}\int_{U_a}f$ and put
		\[
		\begin{split}
			\bar h_a(m)&=\sum_{r\in\mathcal R}
			\sum_{b_2,\ldots,b_r=1}^d
			\bar w^{(r)}_{a,b_2,\ldots,b_r}
			\prod_{j=2}^rp_{b_j}m_{b_j},\\
			G_a(m)&=(1-m_a)(\bar\alpha_a+\bar h_a(m))
			-\bar\mu_a m_a.
		\end{split}
		\]
		Write $\bar B_r=\|\bar W_r\|_\infty$ and
		\[
		L_G=\|\bar\alpha\|_\infty+\|\bar\mu\|_\infty
		+\sum_{r\in\mathcal R}r\bar B_r.
		\]
		For every admissible initial profile $f_0$, let $f_t$ solve the
		actual continuum equation and let $z_t$ solve
		$\dot z=G(z)$ with $z_0=(m_a(f_0))_a$.  Then for each finite $T$,
		\begin{equation}\label{eq:block-approx-bound}
			\sup_{0\le t\le T}\|m(f_t)-z_t\|_\infty
			\le \Delta_{\mathrm{blk}}
			\frac{e^{L_GT}-1}{L_G}.
		\end{equation}
		The usual $T$ convention applies when $L_G=0$.
		No regularity, homogeneity, or mixing assumption is imposed on the
		within-block profile $f_0$.  The estimate controls only the
		specified macroscopic observables, not the full microscopic profile.
	\end{theorem}
	\begin{proof}
		For any admissible $f$, the reference kernel field
		$\mathcal H_{\bar W}(f)$ is constant on each focal block $U_a$ and
		equals $\bar h_a(m(f))$.  Consequently the reference observed
		drift is exactly $G(m(f))$ for every profile, without any
		within-block constancy assumption.
		
		For the actual drift, $\alpha$ and $\mu$ discrepancies contribute
		at most $\|\alpha-\bar\alpha\|_\infty$ and
		$\|\mu-\bar\mu\|_\infty$ to each block-mean derivative.
		The order-$r$ interaction discrepancy is an integral of
		$(W_r-\bar W_r)$ tested against
		$\one_{U_a}(1-f)$ in its focal coordinate and against $f$ in
		all other coordinates.  The product-test cut norm bounds this
		integral by $\|W_r-\bar W_r\|_{\square,\otimes}$; dividing by
		$p_a$ gives the third term in \eqref{eq:block-error}.
		Thus $\|m(\mathcal F(f))-G(m(f))\|_\infty\le\Delta_{\mathrm{blk}}$.
		The product telescoping inequality gives
		$\|G(m)-G(n)\|_\infty\le L_G\|m-n\|_\infty$
		for $m,n\in[0,1]^d$; since the nonnegative birth--death vector
		field points inward at the boundary, the cube is invariant.
		Proposition~\ref{prop:residual-gronwall} now proves
		\eqref{eq:block-approx-bound}.
	\end{proof}
	
	\begin{remark}[Scope of block approximation]
		\label{rem:closure-scope}
		Polynomial polarization tests exact factorization. Finite tensor rank
		alone does not establish closure. The stability estimate requires a
		specified block approximation. For a common intermediate trajectory
		and the same observed means, the triangle inequality adds its error to
		the finite-population error. In
		Theorem~\ref{thm:heterogeneous-continuum-kernel} use
		$\varphi=\one_{U_a}$ and divide the resulting bound by $p_a$ for
		block $a$. Summing these bounds controls the expected maximum over
		the fixed partition. In Theorem~\ref{thm:heterogeneous-packaged-limit}
		the type coordinates are already normalized. For finite-dimensional spaces of Koopman observables,
		see~\cite{BruntonEtAl2016}. For a hierarchy of observables
		indexed by directed hypertrees, see Remark~6.5 in
		arXiv:2406.04691v2~\cite{AyiEtAl2026}.
	\end{remark}
	
	\subsection{Optimal observables and long-time reduction}
	\label{subsec:optimal-macro-observables}
	When exact closure fails, the best observation depends on what we wish to
	predict, for how long, from which initial states and in which norm. We give a
	linear benchmark and tests for long-time prediction.
	
	\begin{definition}[Discrepancy for a specified output]
		\label{def:target-relative}
		\textup{(i)}~Let $\mathcal B$ be a nonempty set of admissible initial states for a global
		semiflow $S_t$ and let $Q:\bigcup_{t\ge0}S_t\mathcal B\to\mathbb R$
		be a scalar collective output, bounded on $\bigcup_{0\le t\le T}S_t\mathcal B$
		for each finite $T$. For a finite observation
		map $M:\mathcal B\to\mathbb R^d$, define
		\begin{equation*}
			D_T(M;Q)=\sup_{0\le t\le T}\
			\sup_{\substack{f,g\in\mathcal B\\M(f)=M(g)}}
			|Q(S_tf)-Q(S_tg)|.
		\end{equation*}
		\par
		\noindent\textup{(ii)}~An output predictor is any function
		$\widehat Q:[0,T]\times M(\mathcal B)\to\mathbb R$.
		This definition does not demand that $M(S_tf)$ evolve autonomously.
		If the observation functions are required to be supported by the
		selected package charts, the optimization below is restricted to the
		corresponding admissible class of maps; the intrinsic package incidence
		does not itself choose an error metric or an optimal observation space.
	\end{definition}
	
	\begin{proposition}[Minimax error of output prediction]
		\label{prop:fiber-minimax}
		For the preceding bounded scalar target,
		\begin{equation*}
			\inf_{\widehat Q}\ \sup_{\substack{f\in\mathcal B\\0\le t\le T}}
			|Q(S_tf)-\widehat Q(t,Mf)|
			=\frac12D_T(M;Q).
		\end{equation*}
		Consequently, among a nonempty admissible family $\mathfrak M_d$ of
		dimensionality-at-most-$d$ observations, the best possible
		finite-horizon error is
		$\frac12\inf_{M\in\mathfrak M_d}D_T(M;Q)$.
		For each fixed $M$ the midpoint rule attains the error. The
		infimum over $\mathfrak M_d$ need not be attained.
	\end{proposition}
	\begin{proof}
		Fix $t\in[0,T]$ and $z\in M(\mathcal B)$. Let
		$a(t,z)$ and $b(t,z)$ be the infimum and supremum of
		$Q(S_tf)$ over $M(f)=z$. Any scalar prediction has worst-case
		error at least $(b-a)/2$ on that fiber; its midpoint $(a+b)/2$
		attains this bound, even if the extrema themselves are not attained.
		The same midpoint rule works simultaneously for every $(t,z)$,
		which proves the formula after taking the supremum. For failure of
		attainment let $S_t$ be the identity on $[0,1]^2$, $Q(x,y)=x$
		and $\mathfrak M_1=\{M_a:0<a\le1\}$ with $M_a(x,y)=x+ay$.
		On each fiber the $x$ values differ by at most $a$, with equality
		at $(a,0)$ and $(0,1)$. Thus $D_T(M_a;Q)=a$ and the infimum
		is zero although every admissible observation has positive error.
	\end{proof}
	
	\begin{theorem}[Optimal linear history measurements]
		\label{thm:svd-optimal}
		Let $\mathcal O_T:H\to Y=L^2([0,T];\mathbb R^p)$ be a compact
		linear history operator on a Hilbert space, with decreasing singular
		values $\sigma_j$ extended by zeros. Measure $M_E f$ in orthonormal
		coordinates of $E\subset H$. For bounded linear reconstruction $R$,
		\begin{equation*}
			\inf_{\dim E\le d}\inf_R\|\mathcal O_T-RM_E\|_{H\to Y}=\sigma_{d+1}.
		\end{equation*}
		For Hilbert--Schmidt $\mathcal O_T$ one also has
		\begin{equation*}
			\inf_{\dim E\le d}\inf_R\|\mathcal O_T-RM_E\|_{\mathrm{HS}}^2
			=\sum_{j>d}\sigma_j^2.
		\end{equation*}
		Retain the leading $d$ right singular directions (all nonzero
		ones if fewer). If $E$ must contain $E_0$, $\dim E_0\le d$, use
		the same formulas on $E_0^\perp$ with the remaining budget.
	\end{theorem}
	\begin{proof}
		For the best finite-rank approximation of a compact operator in
		operator norm and of a Hilbert--Schmidt operator in Hilbert--Schmidt
		norm, see~\cite[Theorem~A.2.3]{Mollenhauer2022}.
		For the matrix and model-reduction settings, see
		\cite{EckartYoung1936,Antoulas2005}.
		Take $E_0=\{0\}$ in the unrestricted case. On $E_0^\perp$ write
		$A=\mathcal O_T|_{E_0^\perp}$, $k=d-\dim E_0$, and let $s_j$ be
		the singular values of $A$. The extra measurements span
		$F=E\cap E_0^\perp$ of dimension at most $k$. Every reconstruction
		vanishes on $E^\perp$, and reconstructing exactly on $E$ attains
		the error of $A(I-P_F)$ in either norm, where $P_F$ is orthogonal
		projection in $E_0^\perp$. If $s_{k+1}>0$, the first $k+1$ right
		singular vectors span a space containing a unit vector orthogonal to
		$F$, giving the lower bound $s_{k+1}$ in operator norm. For the
		Hilbert--Schmidt norm the captured squared norm is
		$\sum_j s_j^2\|P_F v_j\|^2$ over the nonzero right singular directions
		$v_j$. The weights belong to $[0,1]$ and sum to at most $k$, so this
		is at most $\sum_{j\le k}s_j^2$. Taking the leading directions
		attains both bounds, including the case of fewer than $k$ nonzero
		singular values.
	\end{proof}
	
	\begin{remark}[Restrictions on optimal measurements]
		Optimal history measurements need not evolve autonomously or belong
		to the allowed carrier dictionary. The next result instead selects
		among permitted partitions.
	\end{remark}
	
	\begin{proposition}[Certificate for block selection]
		\label{prop:block-selection}
		In the setting of Theorem~\ref{thm:approx-higher-order-block},
		fix $d$, an allowed set of partitions $\mathfrak P_d$ into $d$
		non-null blocks, and a bound $L_*$ on the Lipschitz constants of
		the corresponding reference block dynamics. Define the structural
		approximation score
		\[
		\mathcal A_d=\inf_{(\mathcal P,\bar\alpha,\bar\mu,\bar W)\in\mathfrak P_d^*}
		\Delta_{\mathrm{blk}}(\mathcal P,\bar\alpha,\bar\mu,\bar W),
		\]
		where $\mathfrak P_d^*$ consists of admissible bounded block
		models from that theorem with partition in $\mathfrak P_d$ and
		Lipschitz constant at most $L_*$, and $\Delta_{\mathrm{blk}}$ is defined
		in \eqref{eq:block-error}. Assume $\mathfrak P_d^*\ne\varnothing$.
		Taking the infimum of the individual guaranteed error bounds gives
		\begin{equation*}
			\inf_{\mathfrak P_d^*}\sup_{0\le t\le T}
			\|m_{\mathcal P}(f_t)-z_t^{\mathcal P}\|_\infty
			\le \mathcal A_d\frac{e^{L_*T}-1}{L_*},
		\end{equation*}
		with the usual $T$ convention. Here both the observed block means
		and the reference ODE are allowed to depend on $\mathcal P$.
		For a finite incidence array, if the allowed partitions are finite,
		the admissible coefficient set for each partition is bounded and
		closed, and block masses are bounded below by a positive constant,
		a minimum of $\Delta_{\mathrm{blk}}$
		exists. For arbitrary measurable continuum partitions the optimization is stated as an
		infimum. Since the block observables vary with the
		partition, minimizing this structural certificate is not the same
		as minimizing the error for a fixed target observable $Q$ in
		Definition~\ref{def:target-relative}.
	\end{proposition}
	\begin{proof}
		Apply Theorem~\ref{thm:approx-higher-order-block}
		to each admissible block model, replace its Lipschitz constant by
		the common upper bound $L_*$, and take the infimum.
		For the finite-array assertion, the number of partitions is finite;
		for each partition the coefficient parameter set is compact and
		the discrepancy score is continuous. Thus the minimum is attained.
	\end{proof}
	
	\begin{theorem}[Long-time error under contraction]
		\label{thm:dissipative-residual}
		Suppose $m(t)=M(f_t)$ satisfies
		$\dot m=G(m)+e(t)$ with $\|e(t)\|\le\delta$ for all $t\ge0$,
		and let $z$ solve $\dot z=G(z)$.
		Use an inner-product norm and locally absolutely continuous
		solutions. Assume the same forward-invariant convex macroscopic
		domain contains both trajectories and that
		\[
		\langle x-y,G(x)-G(y)\rangle\le-\kappa\|x-y\|^2
		\quad\text{for all }x,y,
		\qquad\kappa>0.
		\]
		Then
		\begin{equation}\label{eq:uniform-longtime}
			\|m(t)-z(t)\|\le e^{-\kappa t}\|m(0)-z(0)\|
			+\frac\delta\kappa(1-e^{-\kappa t}),\qquad t\ge0.
		\end{equation}
		Thus a uniformly small closure residual controls the error for
		all time when the proposed macroscopic dynamics are strictly
		contractive, in contrast to the finite-time exponential estimate
		\eqref{eq:residual-bound}.
	\end{theorem}
	\begin{proof}
		For $w=m-z$, the one-sided Lipschitz assumption gives
		$\frac12\frac d{dt}\|w\|^2\le-\kappa\|w\|^2+\delta\|w\|$.
		The norm $\|w\|$ is absolutely continuous on compact time intervals.
		Where $w\ne0$, division gives $(d/dt)\|w\|\le-\kappa\|w\|+\delta$.
		At an interior time where the norm vanishes and is differentiable,
		its derivative is zero by nonnegativity. The same inequality thus
		holds almost everywhere. Scalar integral comparison proves
		\eqref{eq:uniform-longtime}.
	\end{proof}
	
	\begin{example}[A small defect can accumulate]
		\label{ex:slow-hidden-feedback}
		Let $x\in[0,1]$, $y,z\in\{0,1\}$ and
		\[
		\dot x=\varepsilon(yz-x),\qquad\dot y=\dot z=0,
		\qquad 0<\varepsilon<1.
		\]
		The interaction $yz$ is supported on the three-unit package
		$\{x,y,z\}$. Observe only $M(x,y,z)=x$.
		For $G(x)=\varepsilon(\tfrac12-x)$ the uniform closure defect is
		$\delta=\varepsilon/2$. Yet two initial configurations with
		$x(0)=1/2$ and $yz=0$ or $1$ produce
		\[
		x_-(t)=\tfrac12e^{-\varepsilon t},\qquad
		x_+(t)=1-\tfrac12e^{-\varepsilon t}.
		\]
		Any predictor using only the initial value $x(0)=1/2$ has
		worst-case error at least
		$\frac12(1-e^{-\varepsilon t})$.
		At $t=(\log2)/\varepsilon$ this is $1/4$, however small
		$\varepsilon$ may be. This does not contradict
		Theorem~\ref{thm:dissipative-residual}, since its contraction
		rate is $\kappa=\varepsilon$ and $\delta/\kappa=1/2$.
	\end{example}
	
	\begin{theorem}[Persistent modes obstruct continuous reduction]
		\label{thm:persistent-modes}
		Let $H=\ell^2(\mathbb N;\mathbb R^2)$ and equip it with the
		strongly continuous group of independent package oscillators
		\[
		(x_j(t),y_j(t))=
		(x_j(0)\cos jt+y_j(0)\sin jt,
		-x_j(0)\sin jt+y_j(0)\cos jt),\qquad j\ge1.
		\]
		Let the target collective observable be the continuous functional
		\[
		Q(x,y)=\sum_{j\ge1}2^{-j}x_j
		\]
		on the closed unit ball $\mathcal B\subset H$.
		For every integer $d\ge1$, every continuous measurement
		$M:\mathcal B\to\mathbb R^d$, and every (not necessarily
		continuous) prediction map
		$\widehat Q:[0,\infty)\times\mathbb R^d\to\mathbb R$,
		\begin{equation}\label{eq:persistent-lower}
			\sup_{h\in\mathcal B}\limsup_{t\to\infty}
			\bigl|Q(S_th)-\widehat Q(t,Mh)\bigr|
			\ge\frac{2^{-(d+1)}}{\sqrt2}.
		\end{equation}
		Thus there is no fixed finite-dimensional continuous observation
		scheme that gives arbitrarily accurate worst-case long-time
		prediction of this collective output for all admissible initial
		states. The lower bound depends on $d$ and tends to zero as
		$d\to\infty$; it does not rule out increasingly accurate
		higher-dimensional approximations.
	\end{theorem}
	\begin{proof}
		Fix $d$ and put $n=d+1$. Restrict $M$ to the unit sphere
		$S^{2n-1}$ in the first $n$ package modes. By the classical
		Borsuk--Ulam theorem \cite{Matousek2003} (since $2n-1\ge d$), there is a unit
		vector $h$ such that $M(h)=M(-h)$.
		The two initial states therefore receive the same prediction,
		while their true outputs are opposite:
		$Q(S_t(-h))=-Q(S_th)$. At every $t$, at least one of the two
		prediction errors is at least $|Q(S_th)|$.
		Since the frequencies $1,\ldots,n$ are distinct positive integers,
		orthogonality of sine and cosine on a full period gives
		\[
		\frac1{2\pi}\int_0^{2\pi}|Q(S_th)|^2\,dt
		=\frac12\sum_{j=1}^n4^{-j}(x_j^2+y_j^2)
		\ge \frac12\,4^{-n}.
		\]
		Hence $|Q(S_th)|\ge2^{-n}/\sqrt2$ at some time in every
		period. The pair of opposite states is fixed, and one member
		must exhibit the stated limsup error at arbitrarily late times.
		This proves \eqref{eq:persistent-lower}.
	\end{proof}
	
	\begin{remark}[Scope of the persistence obstruction]
		\label{rem:optimal-scope}
		The fiber criterion expresses factorization of the observable.
		The singular-value, contraction and Borsuk--Ulam arguments apply
		classical results to the chosen observations. Persistent independent
		modes can obstruct prediction, whereas strong dissipation or a spectral
		gap may permit accurate long-time reduction. For the connections with
		Koopman observables and reduced-order modeling,
		see~\cite{BruntonEtAl2016,Antoulas2005}.
	\end{remark}
	
	\paragraph{Failure of scalar closure.}
	\begin{proposition}[Persistent failure of scalar closure]\label{prop:nonclosure}
		Let $N=6L$ be partitioned into $L$ independent six-unit blocks,
		each containing two disjoint triple packages $\{1,2,3\}$ and
		$\{4,5,6\}$. A zero unit activates at rate
		$\ell(\alpha+\beta\prod_{j\in J\setminus\{i\}}x_j)$,
		where $J$ is its unique package, and a one unit deactivates at
		rate $\mu$. Assume $\ell(\alpha+\beta)\ne\ell(\alpha)$.
		Take deterministic initial blocks of type
		$x=(1,1,0,0,0,0)$, or of type $y=(1,0,0,1,0,0)$.
		Both sequences have the same initial empirical density $m_N(0)=1/3$.
		For each sequence the empirical density converges, at each fixed
		$t$, to a deterministic expected block density, but their limiting
		right derivatives at $t=0$ differ by
		\[
		\frac{\ell(\alpha+\beta)-\ell(\alpha)}6\ne0.
		\]
		Hence no universal autonomous scalar law $\dot m=\Phi(m)$ can
		describe all such initial states solely through $m(0)$.
	\end{proposition}
	\begin{proof}
		In initial block $x$, three of the four inactive units activate at
		rate $\ell(\alpha)$ and one at rate $\ell(\alpha+\beta)$.
		In block $y$, all four inactive units activate at rate
		$\ell(\alpha)$. Both blocks have two active units, so their
		initial total deactivation rates agree and equal $2\mu$.
		Dividing the resulting total-density drift difference by six
		gives the formula. Blocks evolve independently as copies of a
		finite-state Markov chain. For each fixed $t$, the law of large
		numbers over $L$ blocks gives convergence to the expected block
		density; these expected densities have distinct right derivatives
		at zero. This precludes a single autonomous scalar evolution for
		both initial sequences.
	\end{proof}
	
	\subsection{Reduction rank and limits on observation}
	\label{sec:rank}
	The preceding examples show that a fixed number of measurements can miss
	persistent modes. We now ask how many continuous coordinates an exact
	autonomous representation needs, and how the answer changes under a uniform
	prediction error.
	
	\begin{definition}[Collective reduction rank]
		\label{def:rank}
		Fix a topological deterministic semiflow $S_t$ on $X$ and a continuous readout
		$O:X\to Z$. Define $r_{\rm coll}(X,S,O)$ as the least integer $d\ge0$ for which
		there is a continuous surjection $a:X\twoheadrightarrow Y\subseteq\mathbb R^d$
		with the following property. The space $Y$ admits a continuous descended
		semiflow $T_t$ and a continuous readout $o:Y\to Z$ satisfying $aS_t=T_ta$ and
		$O=oa$. If none exists set the rank to $+\infty$.
		Continuity of the semiflow here is joint in time and state; the time
		domain is fixed. The singleton is the zero-dimensional Euclidean space.
		If additional native tests are required, take the minimum over that
		smaller declared category instead. Rank is not Markov communication
		irreducibility or minimum finite quotient cardinality.
	\end{definition}
	
	\begin{proposition}[Monotonicity and trajectory bounds for rank]
		\label{prop:rank}
		Use the continuous representations of Definition~\ref{def:rank}
		without additional native tests.\par
		\noindent\textup{(i)}~If $O_1=g\circ O_2$ for a continuous $g$ on the declared codomain, then
		$r_{\rm coll}(X,S,O_1)\le r_{\rm coll}(X,S,O_2)$. \par
		\noindent\textup{(ii)}~For a compact Hausdorff
		state space, Hausdorff readout codomain and continuous jointly defined semiflow, a finite-dimensional
		Euclidean embedding of the canonical continuous observation quotient of
		Corollary~\ref{cor:topquot} gives an upper bound on rank by its
		embedding dimension. \par
		\noindent\textup{(iii)}~A lower bound is obtained whenever there is a
		subspace $D\subset X$ homeomorphic to the closed $k$-ball such that distinct
		points of $D$ have distinct full future $O$-trajectories: the rank is at
		least $k$. In particular arbitrarily large such balls imply infinite
		rank.
	\end{proposition}
	\begin{proof}
		\textit{(i)}~Any representation preserving $O_2$ preserves $O_1$ by composition.
		\par
		\noindent\textit{(ii)}~The embedded canonical quotient itself is an admissible representation.
		\par
		\noindent\textit{(iii)}~On $D$, every exact observation-preserving autonomous factor is
		injective: equality of reduced states implies equality of their full
		future readouts. If $d<k$, a continuous injection of the open $k$-ball
		into $\mathbb R^d$, followed by the standard inclusion into $\mathbb R^k$,
		contradicts invariance of domain~\cite[Theorem~2B.3]{Hatcher2002},
		since its image lies in a proper linear subspace. The case $k=0$ is
		immediate. This proves the bound.
		The embedding dimension of the canonical quotient gives an upper bound. A
		continuous image of a low-dimensional space need not embed in that same
		dimension, so the argument gives no converse bound.
	\end{proof}
	
	\begin{proposition}[Dimension bounds for stable prediction]
		\label{prop:packing}
		Let $(Z,d_Z)$ be the metric observation space. On a class of initial states
		with finite path distances set
		$D_T(x,x')=\sup_{0\le t\le T}d_Z(O(S_tx),O(S_tx'))$. Suppose $a:X\to\mathbb R^d$ has image in the closed Euclidean
		ball of radius $R$, and a predictor $p(t,u)$ satisfies, for every $x,t$,
		\[
		d_Z(O(S_tx),p(t,a(x)))\le\varepsilon,
		\qquad d_Z(p(t,u),p(t,v))\le L\|u-v\|
		\]
		on the image, with $L>0$. If $X$ contains $M$ states pairwise at
		$D_T$-distance at least $s>2\varepsilon$, then for $d\ge1$
		\[
		M\le\left(1+\frac{2RL}{s-2\varepsilon}\right)^d.
		\]
		For $d=0$, necessarily $M\le1$. The result also applies to autonomous
		reduced models whose time-indexed readouts obey the stated uniform
		Lipschitz bound.
	\end{proposition}
	\begin{proof}
		The triangle inequality yields $D_T(x,x')\le2\varepsilon+L\|a(x)-a(x')\|$.
		Thus the $M$ reduced points are separated by $\rho=(s-2\varepsilon)/L$.
		Disjoint open balls of radius $\rho/2$ centered at them are contained
		in the ball of radius $R+\rho/2$. Euclidean volume comparison gives
		$M(\rho/2)^d\le(R+\rho/2)^d$. In dimension zero, two distinct outputs
		at distance $s$ cannot both be predicted by the single value. The
		bounds depend on the stable prediction contract, not on cardinality
		of a set-theoretic quotient alone.
	\end{proof}
	
	\begin{example}[Rank of independent modes]
		\label{ex:rank}
		Take $k$ independent scalar package coordinates $x\in[-1,1]^k$ with
		$S_tx=(e^{-\alpha_i t}x_i)_i$, distinct positive $\alpha_i$, and scalar
		readout $O(x)=\sum_i x_i$. The identity gives rank at most $k$.
		If two future readouts agree, differentiating at $t=0$ through order
		$k-1$ gives a Vandermonde system with nonzero determinant, so the
		initial coordinates agree. Proposition~\ref{prop:rank} on an
		inscribed ball gives rank at least $k$. Thus $r_{\rm coll}=k$ in the
		continuous autonomous observation contract despite a scalar target.
		This output-level deterministic example complements the existing
		persistent oscillatory-mode obstruction in Theorem~\ref{thm:persistent-modes};
		it makes no assertion about arbitrary discontinuous encodings.
	\end{example}
	
	\subsection{Sparse carriers and local reconfiguration}
	\label{sec:sparse}
	For bounded degrees we follow a typical unit and its surrounding carriers. A
	continuous-time graphical construction shows how far an update can affect a
	local observation in a fixed time. For related limits on sparse networks
	see~\cite{LackerEtAl2023}.
	
	\begin{theorem}[Bounded-degree carrier limit]
		\label{thm:sparse}
		For each $N$, let $V_N$ have $N$ units, unit and carrier types
		from fixed finite sets, carrier arity at most $k$, and at most $D$ carriers incident to any unit,
		with $k,D\ge1$ fixed. Carrier types specify ordered slots (or equivalently
		marked incidence edges), finite alphabets and fixed local update rules.
		Use full-product admission and independent initial unit states with laws
		specified by unit type. Each carrier has an independent Poisson clock
		of rate at most $\Lambda$, determined by its type; at a clock time a
		random mark updates its local tuple by the specified rule, reading and
		writing only that carrier. The clocks are independent of the initial
		states. Marks are independent of both and independent at distinct events.
		All type-dependent laws and rates are fixed across $N$. Include singleton
		updates as carriers. All architectures are deterministic. Suppose the
		empirical distributions of rooted, typed, radius-$r$ unit neighborhoods
		(with carrier slots and all carriers wholly contained in the neighborhood)
		converge for every fixed $r$. Unit distance is graph distance with two
		units adjacent if they share a carrier. Equivalently, one may specify a
		consistent limiting random rooted carrier environment with these laws.
		
		For a bounded type-dependent unit test $f$, set
		$M_N(t)=N^{-1}\sum_v f(v,X_v(t))$, where the dependence on $v$ is only
		through type. For every finite $T$ there exists a deterministic continuous
		function $m(t)$ such that
		\[
		\sup_{t\le T}|M_N(t)-m(t)|\xrightarrow{\mathbb P}0.
		\]
		The function $m(t)$ is the expectation of the root test in the limiting
		local environment with its independent initial states and clocks, defined
		by finite-neighborhood approximation. It need not satisfy a closed
		finite-dimensional autonomous equation.
	\end{theorem}
	\begin{proof}
		Write $B=\sup|f|$ and truncate the evolution for root $v$ to the radius-$r$
		unit ball by deleting carriers not wholly contained there. Couple with the
		original process using the same clocks, marks and initial states inside.
		A discrepancy at the root by time $T$ requires a backward chain of carrier
		events whose successive carriers share a unit, beginning at a carrier
		incident to the root and reaching outside the retained ball. Each event
		can propagate dependence across at most one unit graph edge. In particular
		for $r\ge1$ such a chain has at least $r$ strictly time-ordered events.
		There are at most $(Dk)^r$ possible sequences of $r$ carrier names from
		the root. The expected number of ordered event tuples for each sequence
		is bounded by $(\Lambda T)^r/r!$ by Poisson factorial moment measures,
		also for repeated carrier names since the times are distinct. Thus the
		probability of any root discrepancy through $T$ is bounded by
		\[
		\epsilon_r(T)=\min\{1,(Dk\Lambda T)^r/r!\}.
		\]
		In the coupling the expected supremum difference of the full and truncated
		averages is at most $2B\epsilon_r(T)$. For each fixed $r$, two truncated
		root tests with disjoint unit balls use disjoint independent random inputs.
		The number of vertices within distance $2r$ of any root is bounded by a
		constant $c_r$ depending only on $D,k,r$. The truncated average at any
		fixed time therefore has variance at most $4B^2c_r/N$. Its expectation
		converges by the rooted type distribution assumption, because the
		truncated process is determined by a finite marked neighborhood type.
		These expectations, as functions of time, are uniformly Lipschitz with
		constant $2BD\Lambda$: the root can change only at incident clock events.
		They converge uniformly on $[0,T]$ to a continuous function $m_r$. The
		coupling bound, first on finite systems and then in the limit, makes
		$(m_r)_r$ uniformly Cauchy. Its uniform limit $m$ is Lipschitz and agrees
		with the indicated infinite-environment root expectation. The same
		backward-chain estimate constructs the local dynamics on any bounded-degree
		limiting environment (the probabilities of chains of length $r$ are
		summable); finite-horizon root histories stabilize under coupled truncation.
		
		For each fixed time, the variance bound followed by $r\to\infty$ yields
		convergence in probability to $m(t)$. To upgrade to uniform convergence,
		use a deterministic mesh of width at most $\delta$ with finitely many
		intervals. The full average can vary over an interval by at most $2Bk/N$
		times the number of carrier clock events on that interval. The total
		carrier rate is at most $ND\Lambda$, and the Poisson variance bound gives,
		for fixed mesh, an upper bound in probability of $2BkD\Lambda\delta+o(1)$
		for the maximal such variation. Convergence on the finite mesh and the
		Lipschitz bound for $m$ complete the proof by sending $\delta\downarrow0$.
		No assertion about long-time limits or random architectures with only
		annealed local convergence is needed.
	\end{proof}
	
	\begin{example}[Sparse structure beyond the mean]
		\label{ex:sparse}
		On an even population compare disjoint two-unit carriers with singleton
		carriers, initially active. Synchronized pair decay and independent
		singleton decay have the same unit marginal $e^{-t}$. On the paired
		architecture the probability that both units of a specified carrier
		remain active is $e^{-t}$, not $e^{-2t}$ as for a separately observed pair
		of independent singleton units. The local rooted limit retains the joint
		carrier history that the unit mean discards. This is compatible with the
		covariance separation of Proposition~\ref{prop:fluctsep}.
	\end{example}
	
	\begin{proposition}[Monomer--dimer evolution]
		\label{prop:rewire}
		Use persistent labelled units and an admitted structure consisting of a
		matching (dimer carriers and singleton carriers). Each carrier is entirely
		active ($1$) or inactive ($0$). Two singleton carriers with the same bit
		$i$ merge at rate $\kappa/N$ per unordered pair; each dimer splits at rate
		$\mu$. An active singleton decays at rate $\lambda$, and an active dimer
		synchronously decays at rate $\rho$. All four constants are nonnegative.
		Let $s_i,d_i$ be the counts of singleton and dimer carriers of bit $i$,
		divided by $N$. If these initial observations converge in mean to a point
		in the simplex $s_0+s_1+2d_0+2d_1=1$, the observation converges uniformly
		in probability on finite horizons to the unique solution of
		\[
		\begin{aligned}
			\dot s_1&=-\kappa s_1^2+2\mu d_1-\lambda s_1,&
			\dot d_1&=\tfrac\kappa2 s_1^2-\mu d_1-\rho d_1,\\
			\dot s_0&=-\kappa s_0^2+2\mu d_0+\lambda s_1,&
			\dot d_0&=\tfrac\kappa2 s_0^2-\mu d_0+\rho d_1.
		\end{aligned}
		\]
		The finite-time expected supremum error is bounded by a constant
		(depending only on rates and horizon) times the initial mean error plus
		$N^{-1/2}$. The total active fraction $m=s_1+2d_1$ obeys
		$\dot m=-\lambda s_1-2\rho d_1$; for $\lambda\ne\rho$ it is not an
		autonomous description on the whole limiting simplex.
	\end{proposition}
	\begin{proof}
		The admitted microscopic state is a finite disjoint union over matchings,
		with the bit constraint on every carrier. Each channel preserves admission.
		The count law is an exact Markov factor: its merge rate for bit $i$ is
		$\kappa (Ns_i)(Ns_i-1)/(2N)$, its split rate $N\mu d_i$, and its decay
		rates $N\lambda s_1,N\rho d_1$. All normalized jumps have bounded norm
		times $1/N$. Thus drift is the displayed polynomial up to a uniform
		$O(1/N)$ defect, and fluctuation intensity is $O(1/N)$. The polynomial
		preserves the simplex mass, is inward-pointing on each nonnegative face,
		and is Lipschitz there. Apply Theorem~\ref{thm:master}. Differentiating
		the active fraction gives the formula. For instance the all-active
		singleton and all-active dimer states have the same $m=1$ but distinct
		initial derivatives when the decay rates differ. Reconfiguration can
		therefore require an enlarged observation even in a finite-type limit.
		The construction treats the specified finite-type reconfiguration rule.
	\end{proof}
	
	\subsection{Conditional limits in exogenous environments}
	\label{sec:env}
	The local rules may depend on an external process shared by many units. We
	condition on that process to separate the fluctuations generated by local
	updates from those due to the common environment.
	
	\begin{theorem}[Conditional fluctuation limit]
		\label{thm:env}
		Let $H$ be a standard Borel valued environment of fixed law. Conditional
		on $H=h$, assume the finite-state observation martingale decomposition
		of Theorem~\ref{thm:nonmarkov} holds with bounded measurable
		time-dependent coefficients. More precisely, for almost every $h$ let
		$F_h(t,\cdot)$ be uniformly Lipschitz and continuously differentiable on
		a common compact convex observation domain, with a bounded derivative
		having a uniform spatial modulus of continuity on $[0,T]$. Let $y_h$
		be the unique admitted solution of $\dot y_h=F_h(t,y_h)$. Assume under
		the regular conditional laws that
		$\sqrt N(Y_N(0)-y_h(0))\Rightarrow Z_{0,h}$ and that every
		positive-rate observation jump on $[0,T]$ satisfies
		$\sqrt N\|\Delta Y_N\|\le j_N(h)$ with $j_N(h)\to0$, deterministic
		given $h$. Assume also, uniformly in conditional probability on $[0,T]$,
		\begin{align*}
			\sqrt N\int_0^t(b_{N,h}(s,X_N)-F_h(s,Y_N))\,ds
			&\longrightarrow \int_0^t g_h(s)\,ds,\\
			N\int_0^t B_{N,h}(s,X_N)\,ds
			&\longrightarrow \int_0^t A_h(s)\,ds.
		\end{align*}
		Here $g_h,A_h$ are deterministic given $h$, integrable in time, and
		$A_h$ is positive semidefinite. Assume the coefficients and $y_h$ are jointly measurable in
		$(h,t)$ and the limiting initial law is a measurable kernel in $h$. Then $Y_N-y_H\to0$ uniformly in
		probability and the fluctuation $\sqrt N(Y_N-y_H)$ converges stably
		relative to $H$ in $D([0,T],\mathbb R^d)$ with the $J_1$ topology,
		to the conditional solution law of
		\[
		dZ_t=[D_xF_H(t,y_H(t))Z_t+g_H(t)]\,dt+A_H(t)^{1/2}\,dW_t.
		\]
		Given $H=h$, the initial fluctuation has the law of $Z_{0,h}$
		and the Brownian driver is independent of it.
		Conditional Gaussianity requires a conditional Gaussian
		initial law. The conditioning is on the exogenous environment. Neither unconditional
		Gaussianity nor conditioning on the future of an endogenous process follows
		from this result.
	\end{theorem}
	\begin{proof}
		For almost every $h$, use the conditional martingale decomposition.
		Under the conditional law, the limiting bracket is deterministic.
		The joint convergence argument in the proof of
		Theorem~\ref{thm:nonmarkov} gives convergence together with
		the initial random variable and shows that the limiting noise is
		independent of it. For the martingale limit method, see
		\cite{EthierKurtz1986,Whitt2007}. The integrated drift error and
		martingale supremum are tight at the scaled level. Subtract the
		integral equation for $y_h$ and use Gronwall to bound the supremum of
		the scaled error in probability. The uniform spatial derivative modulus
		then bounds the integrated Taylor remainder by $T\omega_h(\sup|Y_N-y_h|)
		\sup|\sqrt N(Y_N-y_h)|=o_P(1)$. The linear integral solution map is
		continuous at continuous driving paths, by Gronwall (measurable
		bounded time dependence of the coefficient suffices). This proves the
		conditional assertions. For any bounded measurable $a(H)$ and bounded
		continuous path test $f$, integrate the conditional expectations of
		$a(H)f(Z_N)$; dominated convergence gives the claimed stable limit.
		Apply the same argument to the conditional probabilities of a fixed
		positive fluid error. The martingale hypothesis concerns the conditional
		law itself, not merely the unconditional martingale.
	\end{proof}
	
	\begin{proposition}[Random correction to decay]
		\label{prop:envdecay}
		Take $N$ initially active units, with conditionally independent decay
		at rate $\lambda+N^{-1/2}c(H_t)$, $\lambda>0$, where $H$ is an autonomous
		finite-state environment independent of the microscopic innovations,
		and $c$ is bounded (take $N$ sufficiently large). For $y(t)=e^{-\lambda t}$,
		\[
		\sqrt N(Y_N-y)\Rightarrow
		G_t-e^{-\lambda t}\int_0^t c(H_s)\,ds
		\]
		stably relative to $H$, with $G$ a centered Gaussian process independent
		of $H$ solving $dG=-\lambda G\,dt+\sqrt{\lambda e^{-\lambda t}}\,dW$,
		$G_0=0$. Its one-time variance after adding the random correction is
		\[
		e^{-\lambda t}(1-e^{-\lambda t})+
		e^{-2\lambda t}\Var\left(\int_0^t c(H_s)\,ds\right).
		\]
		For a nonconstant immutable Bernoulli environment with $c(h)=h$, the
		one-time law at $t>0$ is a non-Gaussian two-normal mixture.
	\end{proposition}
	\begin{proof}
		Conditional on $H$, the observable has jump $-1/N$, rate
		$N Y_N(\lambda+N^{-1/2}c(H_t))$, drift defect $-N^{-1/2}c(H_t)Y_N$,
		and scaled bracket intensity $(\lambda+N^{-1/2}c(H_t))Y_N$. The
		integrated absolute drift defect is at most $T\|c\|_\infty/\sqrt N$
		and the unscaled martingale has expected squared maximum at most
		$4T(\lambda+\|c\|_\infty)/N$ by Doob's inequality. Conditional
		Gronwall comparison with $y$ gives uniform convergence in probability
		and hence convergence of both integrated coefficients with $Y_N$
		replaced by $y$. Apply Theorem~\ref{thm:env} and variation of
		constants. The Gaussian variance solves $C'=-2\lambda C+\lambda y$,
		$C(0)=0$. Its law does not depend on $H$, so it can be realized
		independently. For the Bernoulli case, a nonconstant bounded two-point
		shift of an independent Gaussian cannot be Gaussian (divide the
		characteristic functions; a nonconstant bounded law is not normal).
	\end{proof}
	
	\subsection{Random initial marks and local dependence}
	\label{sec:randomlocal}
	We next allow randomness in the initial marks. The incidence graph keeps track
	of which local observations can depend on the same initial data.
	
	Lift Theorem~\ref{thm:sparse} to the incidence graph distinguishing
	units from nonempty potential carriers. Assume uniformly bounded degree,
	arity, event radius and rates. Immutable finite local types determine
	finite-alphabet rules and Poisson rates. Independent marks govern rejection
	and updates. The local topology retains the types and any specified initial
	states. Observe bounded functions of fixed-radius unit-rooted balls.
	
	A discrepancy at the root by $T$ under fixed deterministic boundary freezing
	at radius $r$ requires at least $\lfloor(r-R)/\ell\rfloor$ ordered
	proposals, where $R,\ell$ depend on the observable and event radii. Each
	backward step has boundedly many predecessors. For any $k$ anchors,
	including repetitions, the Poisson factorial moment bound for an ordered
	sequence is $(\Lambda T)^k/k!$. Summing gives
	\[
	\epsilon_r(T)\le C\sum_{k\ge\lfloor(r-R)/\ell\rfloor}\frac{a^k}{k!}
	\]
	for fixed $a,C$. This tail decays faster than exponentially in $r$. On every
	finite horizon the dependency cluster of a finite root ball is almost surely
	finite, so localization constructs the infinite process and approximates
	local path expectations uniformly.
	
	\begin{theorem}[Local trajectory limit in random environments]
		\label{thm:randomlocal}
		Allow both the bounded-degree potential architecture and the entire
		initial configuration to be random, with arbitrary dependence. Conditional
		on their values use independent proposal clocks and update marks as above.
		Let $L_N$ be the empirical probability measure of unit-rooted graphs
		marked with their actual initial configuration. Suppose $L_N\Rightarrow L$
		in the space of probability measures for the rooted local topology.
		For a finite family of bounded local readouts let $Y_N(t)$ be their
		vector of averages over the $N$ unit roots at time $t$. Let
		$\Psi_T(\lambda)$ be the vector of root expectations at each time, averaged over
		$\lambda$ and evolved from the indicated initial marks. Then $\Psi_T$ is
		continuous into $C([0,T])$ with the supremum norm and
		\[
		\sup_{t\le T}|Y_N(t)-\Psi_T(L_N)(t)|\xrightarrow{P}0,\qquad
		(L_N,Y_N)\Rightarrow(L,\Psi_T(L)).
		\]
		The limiting path can be random. The result holds on growing connected
		components and does not presume a closed finite-dimensional limiting ODE.
	\end{theorem}
	\begin{proof}
		Conditional expectations of the root observables, with initial marks
		fixed, are precisely those entering $\Psi_T(L_N)$, since the empirical
		measure includes the finite graphs themselves. Finite-ball expectations
		are continuous local functions of the marked graph; the factorial
		localization bound gives uniform approximation for all $t\le T$.
		The expectations are equi-Lipschitz in time, since a fixed root
		observable can jump only at a uniformly bounded total rate. Pointwise
		weak convergence of measures therefore implies uniform convergence of
		these time functions. This proves continuity of $\Psi_T$.
		
		Conditional on the initial data, truncated readouts at two roots with
		disjoint enlarged balls have independent innovations. For fixed $r$ the
		variance of their empirical average is bounded by $C_r/N$ at any time.
		The expected truncation error is $O(\epsilon_r(T))$ uniformly for the
		whole path; first $N\to\infty$ and then $r\to\infty$ gives concentration
		at every time. To upgrade to uniform concentration, fix a time mesh.
		The absolute change of the empirical observable on a mesh interval is
		bounded by $C/N$ times the number of proposals on that interval, since
		an event affects only a bounded number of roots. The total proposal
		rate is bounded by $CN$. Conditional Poisson concentration (or the
		variance bound of the Poisson count) at each of the finitely many mesh
		intervals bounds their maximal change by $C'$ times the mesh size with
		probability tending to one. Equi-Lipschitz continuity of the means
		and the fixed mesh concentration now give the uniform assertion on
		letting the mesh go to zero. All estimates are uniform in the initial
		data. The joint weak limit follows from continuity and Slutsky's lemma.
	\end{proof}
	
	\begin{example}[Random and averaged limits differ]
		\label{ex:randomlocal}
		Initialize every binary unit to the same Bernoulli variable $H$ of mean
		$p\in(0,1)$, then let units decay independently at rate $\lambda$.
		The full marked empirical local law has a random limit, and
		$Y_N(t)\to He^{-\lambda t}$ uniformly in probability. Its limiting
		variance is $p(1-p)e^{-2\lambda t}$, whereas the averaged trajectory is
		$p e^{-\lambda t}$. Convergence of an averaged local law cannot replace
		convergence of the random empirical law in the theorem.
	\end{example}
	
	\subsection{Local limits for switching carriers}
	\label{sec:adaptive_sparse}
	In the sparse models of Section~\ref{sec:sparse}, the incidence
	graph specifies the possible neighborhoods. Here we keep that
	graph fixed and let each potential carrier switch between active
	and inactive states. The joint limit must then track correlations between carrier
	marks and unit states.
	
	\begin{theorem}[Joint limit for adaptive carriers]
		\label{thm:adaptivesparse}
		On the bounded-degree potential incidence structures of
		Theorem~\ref{thm:randomlocal}, attach a finite dynamic mark $A_e$
		to each potential carrier $e$, selected precisely when its mark belongs
		to a specified active set. Allow a proposal to update $A_e$, incident
		unit states, or both, with its local rule depending on current unit
		states and carrier marks within the fixed support radius. Assume all
		positive-rate events preserve the declared admission (in the local
		infinite process as well as the finite ones), and conditional on the
		initial marked graph use independent graphical innovations. If the
		full random initial-marked empirical measures converge as in that
		theorem, the joint empirical readouts, in particular
		\[
		\frac1N\sum_v\left(f(X_v),\sum_{e\ni v}\frac{h(A_e,X_e)}{|e|}\right),
		\]
		converge uniformly in probability to their conditional trajectory map
		at the empirical initial measure, and jointly in law with that measure
		to the corresponding limiting random measure and path. Here $f,h$ are
		bounded local functions with finite immutable type dependence. The
		potential supports stay fixed; arbitrary creation of potential neighbors
		is not included.
	\end{theorem}
	\begin{proof}
		The lifted graph has the unit coordinates and the carrier-mark coordinates
		as its vertices. Every event remains local with uniform radius and bounded
		rate, including events which change both kinds of coordinates. Thus the
		graphical construction and Theorem~\ref{thm:randomlocal} apply
		directly to the lifted state. The displayed second root readout counts
		carrier $e$ exactly once after summation since $\sum_{v\in e}|e|^{-1}=1$.
		This is the persistent-unit normalization, not normalization by the
		random number of selected carriers. No conditional independence of
		future marks and unit states is required.
	\end{proof}
	
	\begin{example}[Correlations needed for adaptive selection]
		\label{ex:sparsecorr}
		Use disjoint two-unit potential carriers, binary states, and an active
		edge transmitting from an active unit to an inactive unit at rate one.
		Let edge selection also respond to the two endpoint states (for example,
		activation at rate $1+x+y$ and deactivation at rate $1+\one_{x\ne y}$).
		Compare identical even numbers of active edges with all these edges
		having discordant endpoints, versus half having both endpoints active
		and half both inactive. Keep all other edges and states identical.
		The active-unit fraction and selected-edge density agree, but the active
		discordant-edge count and hence the transmission drift differ. The
		local correlation observables, not just the two means, are necessary
		for this model.
	\end{example}
	
	\paragraph{Joint Gaussian fluctuations.}
	\label{sec:sparseclt}
	For fluctuations of local correlations we strengthen the hypotheses of
	Theorem~\ref{thm:adaptivesparse}. Take a deterministic, locally
	convergent scaffold of uniformly bounded degree with finite immutable types
	and lifted alphabets. Use the fixed local rules, radius, rate bound and
	graphical construction of Section~\ref{sec:randomlocal}. Initialize
	all unit and carrier coordinates independently by type, independently of the
	Poisson innovations. Assume local admission initially and its preservation
	by the rules. Anchor each proposal at a nonempty potential carrier, allowing
	singletons for unit updates and finitely many separately marked channels per
	carrier with the same allocation.
	For a bounded local rooted observable $f$ write
	\[
	Y_N^f(t)=N^{-1}\sum_{v\in V_N} f_v(\eta_N(t)),\qquad
	Z_N^f(t)=\sqrt N\bigl(Y_N^f(t)-\Ex Y_N^f(t)\bigr).
	\]
	Here $V_N$ denotes the $N$ persistent unit vertices, $\eta_N$ the entire
	lifted state, and all root observables are evaluated on their typed balls.
	
	\begin{proposition}[Local drift and shared-event brackets]
		\label{prop:brackets}
		For each bounded local $f$ there is a bounded local function
		$\mathscr L f$ such that $Q_N Y_N^f=Y_N^{\mathscr L f}$. For each pair
		$f,g$ there is a bounded local function $\mathscr B(f,g)$ such that the
		centered empirical martingales at scale $\sqrt N$ satisfy
		\begin{align*}
			Z_N^f(t)&=Z_N^f(0)+\int_0^t Z_N^{\mathscr L f}(s)\,ds+\mathcal M_N^f(t),\\
			\langle\mathcal M_N^f,\mathcal M_N^g\rangle_t
			&=\int_0^t Y_N^{\mathscr B(f,g)}(s)\,ds.
		\end{align*}
		The bracket includes cross terms between distinct roots affected by one
		proposal. Indicators of finite typed state-marked rooted balls form a
		countable sufficient linear family: each local observable and each
		fixed application of $\mathscr L$ or $\mathscr B$ is a finite linear
		combination of such indicators. This representation allows the family of correlations to grow as the operators
		are iterated.
	\end{proposition}
	\begin{proof}
		For a root $v$, only a bounded number of anchors can affect $f_v$.
		The rates, read sets and target changes are determined by a larger but
		fixed-radius ball. Thus $Q_N f_v=(\mathscr L f)_v$ is local, uniformly
		bounded and independent of $N$ as a rule on typed balls. For a proposal
		at carrier $e$ with auxiliary mark $u$, denote by
		$H_e^f(\eta,u)=\sum_v(f_v(\eta^{e,u})-f_v(\eta))$ the total increment.
		Then the exact scaled bracket intensity is
		\[
		\frac1N\sum_e\lambda_e\Ex_u[H_e^fH_e^g].
		\]
		Indeed the jump of the scaled empirical martingale is $H_e^f/\sqrt N$;
		its compensator is continuous. All terms affected by $e$ are within a
		fixed-radius ball, and $H_e^f,H_e^g$ are uniformly bounded. Allocate the
		entire bracket contribution of $e$ to its incident units with weights
		$1/|e|$ as in Theorem~\ref{thm:adaptivesparse}. This yields
		$\mathscr B$ and the exact bracket formula. The centered Dynkin equation
		follows by subtracting its expectation. Finite local alphabets and bounded
		degrees give only finitely many typed ball patterns at every fixed radius;
		expansion in their indicator functions proves the last assertion.
		For example, an edge activation changing two allocated root readouts by
		$1/2$ each contributes $(1/2+1/2)^2=1$, not the sum of their squares
		$1/2$. Thus independently adding root variances would be incorrect.
	\end{proof}
	
	\begin{lemma}[Localization gives summable dependence]
		\label{lem:dependence}
		Fix two bounded local observables and $s,t\le T$. A function of the root
		distance bounds the absolute covariance of their root values. This function
		decays faster than every exponential, uniformly in $N$, $s,t$ and the graph. On a random rooted local
		limit the same assertion concerns covariance conditional on the
		immutable graph. Values in distinct components are independent
		given that graph.
		Consequently the sum of absolute covariances over second unit roots is
		bounded uniformly in the first root, and its distance-$r$ tail tends
		uniformly to zero. In particular
		$\sup_{N,t\le T}\Ex|Z_N^f(t)|^2<\infty$.
	\end{lemma}
	\begin{proof}
		Use the graphical bound of Section~\ref{sec:randomlocal} to truncate
		both root processes at radii less than one third of their separation
		(after enlarging by the fixed proposal support radius). The two
		truncated variables depend on disjoint sets of independent initial
		coordinates and graphical innovations, hence are independent. The
		probability of discrepancy between original and truncated paths is at
		most $C\epsilon_r(T)$, and boundedness bounds the covariance difference
		by a constant times that probability. The number of roots at a given
		distance grows at most exponentially, whereas the factorial bound
		decays faster than every exponential. Summing proves the uniform tails.
		The infinite graph argument uses the same local construction and
		constants. Summing the covariance bound in the variance of the centered
		empirical sum proves the final assertion.
	\end{proof}
	
	\begin{theorem}[Joint Gaussian limit for local correlations]
		\label{thm:sparseclt}
		Under the stated product-initialized deterministic local-convergence
		contract, let $\lambda$ be the weak limit of the empirical immutable
		unit-rooted graph measures. For every fixed finite family $f_1,\ldots,f_d$
		and $T<\infty$, $(Z_N^{f_1},\ldots,Z_N^{f_d})$ converges in law in
		$D([0,T],\mathbb R^d)$ to a continuous centered Gaussian process with
		covariance
		\[
		\Ex[Z^f(s)Z^g(t)]=
		\int \sum_{w\in V(G)}
		\operatorname{Cov}_{G}(f_o(\eta(s)),g_w(\eta(t)))\,\lambda(d[G,o]).
		\]
		The sum is over unit vertices of the rooted component and is absolutely
		convergent with uniform tails. Covariances use the joint local dynamics
		with the prescribed independent type-dependent initial marks. The
		limiting noise brackets are deterministic:
		\[
		\langle\mathcal M_N^f,\mathcal M_N^g\rangle_t
		\longrightarrow \int_0^t b_{f,g}(s)\,ds,
		\qquad b_{f,g}(s)=\int \Ex_G[(\mathscr B(f,g))_o(\eta(s))]\,d\lambda,
		\]
		uniformly in probability on $[0,T]$. The limit obeys the centered
		linear correlation equations in Proposition~\ref{prop:brackets}
		with continuous Gaussian martingales having these brackets (for every
		fixed finite collection of equations). No finite-dimensional Markov
		property or nondegeneracy follows solely from the conclusion.
	\end{theorem}
	\begin{proof}
		\emph{Covariance.} The covariance of the finite scaled sum is the
		empirical average of root pair covariance sums. Restrict second roots
		to distance $r$ and truncate both graphical evaluations at radius $R$.
		For fixed $r,R$ the resulting pair sum is a bounded continuous function
		of one enlarged immutable rooted ball; it retains all the types
		needed for the independent initial laws and rates. Local convergence
		therefore identifies its limit. For fixed $r$ the truncation error is
		uniformly small as $R\to\infty$; the omitted distances are uniformly
		small by Lemma~\ref{lem:dependence}. This proves convergence to
		the displayed absolutely convergent sum, including cross-time
		covariances. In particular, local convergence at a single root
		suffices for this pair sum under the stated dependence bounds.
		
		\emph{Gaussian finite-dimensional distributions.} Fix a finite
		linear combination of observations and evaluation times. The root
		summands are bounded uniformly. Truncate their entire paths at radius
		$r_N=R+\lceil 8\ell\log N/\log\log N\rceil$ for sufficiently large $N$,
		where $\ell$ is the propagation step radius in the graphical bound.
		By the factorial estimate and Stirling's formula the discrepancy
		probability per root is at most $N^{-8+o(1)}$. By Cauchy--Schwarz, the expected square of the difference
		of the two centered normalized sums is at most $C N\epsilon_{r_N}=o(1)$.
		Each truncated root variable depends only on the independent inputs
		in its enlarged ball. A dependency graph thus has maximal degree
		$D_N=N^{o(1)}$, since the ball volume grows at most exponentially in
		$r_N$. For any fixed $k\ge3$, the joint cumulant of $k$ bounded variables
		is bounded by a constant depending only on $k$ and the uniform bound;
		it vanishes if the tuple splits into two independent groups. The
		number of ordered connected $k$-tuples (repetitions allowed) is at most
		$C_k N(D_N+1)^{k-1}$, by choosing a spanning tree on the positions,
		a root vertex and then a neighbor or repeated vertex for each edge.
		Hence the $k$th cumulant of the normalized centered sum is bounded by
		$C_k N^{1-k/2}(D_N+1)^{k-1}\to0$. Its variance has the identified limit
		by the preceding $L^2$ error and covariance argument. The moment-cumulant
		formula now gives convergence of all fixed moments of the truncated
		sum to those of a centered Gaussian (including variance zero). Gaussian
		moment determinacy and tightness give weak convergence; transfer the
		vanishing $L^2$ truncation error. Cram\'er--Wold proves the joint
		finite-dimensional assertions. This is the classical dependency-graph
		cumulant argument~\cite{Janson1988}, applied here to the local adaptive dynamics.
		
		\emph{Brackets and path tightness.} The bracket integrand in
		Proposition~\ref{prop:brackets} is itself bounded local. Its variance
		is $O(1/N)$ by the lemma. Its mean converges at each time by local
		convergence and uniform localization, to the stated $b_{f,g}$. Boundedness
		and integration give uniform-in-time $L^1$ convergence of the cumulative
		bracket. The martingales have jumps $O(N^{-1/2})$ and uniformly bounded
		predictable trace bracket intensity. Their increments over bounded
		stopping-time intervals of length at most $\delta$ have second moments
		at most $C\delta$ by optional isometry; the initial value is zero.
		The martingale tightness criterion and vanishing jumps give tightness
		with continuous limits. The drift integral in the centered equation
		has modulus of continuity bounded by
		$\sqrt\delta(\int_0^T|Z_N^{\mathscr L f}(s)|^2ds)^{1/2}$; the integral
		has uniformly bounded expectation by the lemma. Initial fluctuations
		are tight by their variance bound. This establishes continuous-limit
		path tightness and, together with the finite-dimensional convergence,
		identifies the asserted Gaussian process in the Skorohod topology.
		Apply the same argument to any finite enlarged family containing the
		required $\mathscr L f$ to pass the centered integral identities to the
		limit. This also gives joint convergence of the martingales as
		residuals in those identities. To preserve the martingale property
		in the joint filtration, test both the martingale increments and
		the increments of the products minus their predictable brackets
		against bounded continuous functions of finitely many past values
		of the enlarged family. The martingales have uniformly bounded
		fourth moments on $[0,T]$ by the martingale moment inequalities,
		since their bracket intensities and jumps are uniformly bounded.
		Uniform integrability and the continuous limits pass the identities
		to the limit, and a monotone class argument gives them for the joint
		past. The deterministic brackets now identify continuous Gaussian
		martingales as in Theorem~\ref{thm:nonmarkov}
		(cf.~\cite{EthierKurtz1986,Whitt2007}). The equations are therefore
		consistent for each finite collection of correlations. Closing a finite hierarchy is a separate condition.
	\end{proof}
	
	Penrose obtains process limits for spatial sums on growing lattice
	regions~\cite{Penrose2008}. Local weak convergence results for sparse
	systems allow more general graph geometry and, in the jump setting of
	Ganguly and Ramanan, history
	dependence~\cite{LackerEtAl2023,GangulyRamanan2024}. For the carrier
	systems considered here, we use a uniform degree bound, finite types
	and local clocks to obtain a temporal Gaussian limit with an
	absolutely summable rooted covariance and deterministic brackets.
	
	\begin{corollary}[Criterion for limiting-mean centering]
		\label{cor:center}
		Let $m_N^f(t)=\Ex Y_N^f(t)$, and $m^f(t)$ its local limiting mean.
		If $\sqrt N(m_N^f-m^f)\to h^f$ uniformly for each retained observable,
		then centering at $m^f$ instead gives the limit $Z^f+h^f$.
		Conversely, convergence in $J_1$ after this change of centering
		requires uniform convergence of the scaled deterministic correction
		to some continuous path. Local convergence alone does not give this rate.
	\end{corollary}
	\begin{proof}
		Add the deterministic correction and use uniform convergence.
		Conversely, if both centerings converge in law, the pair is tight.
		Along each jointly convergent subsequence one can subtract the two
		paths in $J_1$ since the exactly centered limit is continuous.
		The differences are deterministic continuous functions. Their laws
		are thus relatively compact and any limit is a point mass at a
		continuous function, since continuous paths are closed in $J_1$.
		Any two such shifts give the same translated Gaussian law and
		hence agree at every time. This yields convergence of the entire
		sequence, uniformly since the limit is continuous.
		For a counterexample to the rate under local convergence alone,
		take independent static units of two immutable types,
		with first-type frequency $p+N^{-1/4}+O(N^{-1})$, $0<p<1$, and read out
		the first-type indicator. Local convergence holds, but the limiting-mean
		centered scaled observation diverges, while exact-mean centering is zero.
	\end{proof}
	
	\subsection{Closure of correlations in finite components}
	\label{sec:finitecorr}
	The preceding fluctuation limit uses local correlations. When the system
	consists of finite components, we can ask which additional correlations
	determine both the drift and the fluctuation covariance.
	Theorem~\ref{thm:finitecorr} gives a finite construction.
	
	\begin{theorem}[Minimal drift--bracket closure and fluctuations]
		\label{thm:finitecorr}
		Let a fixed finite component state space $E$ with $b$ persistent units
		have generator $Q$. A population consists of $n$ copies, $N=bn$, with
		independent dynamical innovations conditional on the initial states.
		For retained real observables on $E$, let $V_0$ be their span with $1$;
		iterate
		\[
		V_{r+1}=V_r+QV_r+\operatorname{span}\{\Gamma(f,g):f,g\in V_r\},\quad
		\Gamma(f,g)=Q(fg)-fQg-gQf.
		\]
		\par
		\noindent\textup{(i)}~The iteration terminates at the smallest unital linear space closed
		under $Q,\Gamma$ containing the readouts. For any basis $1,g_1,\dots,g_d$,
		write $Qg=c+Lg$ and $\Gamma(g,g)=G_0+\sum_\ell g_\ell G_\ell=G(g)$.
		For $h_N=n^{-1}\sum_i g(X_i)$ the exact drift is $c+Lh_N$ and the
		scaled martingale bracket intensity is $bG(h_N)$ at scale $\sqrt N$.
		\par
		\noindent\textup{(ii)}~If $\sqrt N(h_N(0)-h_0)\Rightarrow\xi_0$, then with $h'=c+Lh$,
		$h(0)=h_0$,
		\[
		h_N\to h,\qquad \sqrt N(h_N-h)\Rightarrow\xi,\qquad
		d\xi_t=L\xi_t\,dt+\sigma(t)dW_t,
		\quad\sigma(t)\sigma(t)^{\mathsf T}=bG(h(t)).
		\]
		The limit is Gaussian for Gaussian initial limit and the limiting noise
		is independent of the initial limit. Initial component states may be
		dependent, subject to this aggregate initial hypothesis.
	\end{theorem}
	\begin{proof}
		\textit{(i)}~Every strict inclusion increases dimension, bounded by $|E|$; bilinearity
		of $\Gamma$ and linearity of $Q$ give closure at stabilization, and
		induction gives inclusion in any other admitted linear space. For a
		jump of component $i$, the empirical increment is $\Delta g/n$.
		Summing the generators gives the affine drift and the bracket of
		$\sqrt N$ times the martingale is $N/n^2\sum_i\Gamma_i=bG(h_N)$.
		\par
		\noindent\textit{(ii)}~The jumps are $O(N^{-1/2})$ at that scale. Initial scaled tightness gives $h_N(0)\to h_0$ in probability
		and boundedness upgrades this to convergence in mean.
		In particular $h_0$ lies in the closed convex hull of $g(E)$. Write
		$h_0=\nu g$ for a probability row $\nu$ on $E$. Then
		$h(t)=\nu e^{tQ}g$ solves the affine equation by $Qg=c+Lg$
		and stays in this hull. Theorem~\ref{thm:master} gives the fluid
		limit, since the affine drift has zero defect and the unscaled
		bracket intensity is $O(N^{-1})$. The observable fluctuation theorem
		(Theorem~\ref{thm:nonmarkov}) then gives the stated CLT. The
		covariance function is positive semidefinite on the convex hull of
		$g(E)$, which contains the limiting path. Minimality is relative to linear spaces closed under the drift and bracket
		operations. Native quotients have a different admissibility test.
	\end{proof}
	
	\begin{proposition}[Five-coordinate adaptive edge closure]
		\label{prop:edge}
		A two-unit component has binary states $x,y$, and a binary potential
		edge mark $a$. Each inactive unit activates at rate $\alpha$, plus
		rate $\lambda$ if the edge is active and the other unit is active;
		each active unit recovers at rate $\mu$. The inactive edge activates
		at rate $r+sxy$ and the active edge deactivates at rate
		$t+u\one_{x\ne y}$. Each jump changes just one bit. All constants
		are nonnegative. Use the symmetric
		component state $(k,a)$, $k=x+y\in\{0,1,2\}$, and the vector
		\[
		g=(i,a,p,j,q)=(k/2,a,xy,ak/2,axy).
		\]
		Then $1,g$ is a basis of the six-state symmetric function space, and
		its drift is exactly
		\begin{align*}
			Qi&=\alpha-(\alpha+\mu)i+\lambda(j-q),\\
			Qa&=r-(r+t)a+sp-2uj+(-s+2u)q,\\
			Qp&=2\alpha i-(2\alpha+2\mu)p+2\lambda(j-q),\\
			Qj&=\alpha a+ri+sp-(\alpha+\mu+r+t+u-\lambda)j
			+(-\lambda-s+u)q,\\
			Qq&=(r+s)p+(2\alpha+2\lambda)j
			-(2\alpha+2\mu+2\lambda+r+s+t)q.
		\end{align*}
		At the all-one rate choice every unital $Q$-invariant linear space on
		this symmetric sort containing $i,a$ is the full six-dimensional space.
		At these rates the stationary distribution, in the order
		\[
		(0,0),\ (0,1),\ (1,0),\ (1,1),\ (2,0),\ (2,1),
		\]
		is $(48,38,106,66,45,74)/377$. For stationary independent components
		the limiting fluctuation covariance of the five observations at a time
		is $2\operatorname{Cov}_\pi(g)$, which is positive definite.
	\end{proposition}
	\begin{proof}
		The symmetric rate table is
		\[
		\begin{array}{c|c}
			\text{target}&\text{rate from }(k,a)\\\hline
			(k+1,a)&(2-k)\alpha+a\lambda\one_{k=1}\\
			(k-1,a)&k\mu\\
			(k,1)&(1-a)(r+s\one_{k=2})\\
			(k,0)&a(t+u\one_{k=1})
		\end{array}.
		\]
		Omit zero-rate and self targets. This table also gives the entire bracket
		matrix: for every row $w=(k,a)$ let $d_{wv}=g(v)-g(w)$ for each table
		target $v$; then $\Gamma(g,g)(w)=\sum_v Q(w,v)d_{wv}d_{wv}^{\mathsf T}$.
		This is an explicit affine bracket in the empirical means, since the
		six probabilities, in the order stated, are reconstructed from
		$(\bar i,\bar a,\bar p,\bar j,\bar q)$ as
		\begin{align*}
			(&1-2\bar i-\bar a+\bar p+2\bar j-\bar q,\quad
			\bar a-2\bar j+\bar q,\\
			&2\bar i-2\bar p-2\bar j+2\bar q,\quad 2\bar j-2\bar q,
			\quad\bar p-\bar q,\quad\bar q).
		\end{align*}
		They sum to one, and substitution recovers all five means. The drift
		formulas follow by applying the rate table to each column (equivalently
		by summing the corresponding increments). At all-one rates the matrix
		of columns $[1,i,a,Qi,Qa,Q^2i]$ evaluated on the ordered states has
		determinant $1/4$, as can also be checked directly using the displayed
		table and drift. Every invariant linear space containing $1,i,a$
		contains these six independent columns. The rate table is irreducible
		at these rates; multiplying the displayed probability row by $Q$ gives
		zero, and its entries sum to one. The ordinary finite-component CLT
		with $b=2$ gives the covariance. A nonzero linear combination of $g$
		cannot be constant on the six states by the basis property, and all
		stationary probabilities are positive. Thus the covariance is strictly
		positive definite. Minimality is relative to the symmetric sort, which records the two endpoints
		without distinguishing their labels.
	\end{proof}
	
	\begin{proposition}[Local convergence without Gaussian fluctuations]
		\label{prop:initialbias}
		Even on a deterministic scaffold of isolated units with identity
		dynamics, convergence in probability of the full initial marked local
		measure is insufficient for the product-initialized CLT conclusion.
		Let $H$ be a fair random sign. Conditional on $H$, initialize
		independent binary units with success probability $1/2+H N^{-\alpha}$
		for sufficiently large $N$. If $\alpha=1/4$ the exactly centered scaled
		mean is not tight; if $\alpha=1/2$ it converges to $H+G$ with
		$G\sim\mathcal N(0,1/4)$ independent of $H$, a non-Gaussian law.
	\end{proposition}
	\begin{proof}
		The empirical marked measure converges in probability to the fixed
		fair-bit law by conditional variance and the vanishing bias. The exact
		unconditional mean is $1/2$. Conditional on $H$, the centered binomial
		fluctuation around its conditional mean is tight and converges to the
		same centered normal for both signs. The scaled bias is
		$HN^{1/2-\alpha}$. It escapes every bounded interval for $\alpha=1/4$
		up to the tight binomial error. At $\alpha=1/2$ the two limits are
		translates of a Gaussian; their mixture is not Gaussian, for instance
		its characteristic function has zeros. Identity dynamics transfers the
		conclusions to all times. These witnesses motivate verifiable mixing
		and initial fluctuation conditions for general dependent initialization.
	\end{proof}
	
	\begin{remark}[Exact closure and approximation]
		\label{rem:profile-status}
		In the dense limit, product cuts control the effect of the incidence
		kernel on the profile (compare~\cite{AyiEtAl2026,KuehnXu2025,AllmeierGast2025}).
		Theorem~\ref{thm:higher-order-polarization} turns the invariant-subspace
		approach to exact lumping~\cite{LiRabitz1989,OvchinnikovEtAl2021,RozsaToth2004}
		into a criterion for polynomial continuum flows. Approximation of output
		histories instead uses the compact-operator rank bound
		\cite[Theorem~A.2.3]{Mollenhauer2022}
		(compare~\cite{EckartYoung1936,Antoulas2005}) and, for continuous
		reductions, Borsuk--Ulam~\cite{Matousek2003}.
		
		For sparse families, bounded arity and incidence permit
		finite-propagation couplings~\cite{LackerEtAl2023,GangulyRamanan2024}.
		Theorem~\ref{thm:finitecorr} identifies the closure needed for both
		drift and bracket. The Gaussian limit uses martingale convergence
		\cite{EthierKurtz1986,Whitt2007} and dependency-graph cumulants
		\cite{Janson1988}.
	\end{remark}
	
	\Needspace{12\baselineskip}
	\subsection{Spatially dependent initial data and joint fluctuations}
	\label{sec:mixing}
	We replace the product initialization of Theorem~\ref{thm:sparseclt}
	by a spatial coding condition, retaining the graphical rules of
	Section~\ref{sec:randomlocal} and the normalization, drift and bracket
	of Proposition~\ref{prop:brackets}.
	
	\begin{definition}[Spatial coding assumptions]
		\label{def:coding}
		\textup{(i)}~Fix $B>1$ such that lifted balls of radius $r$ have at most $C B^r$
		vertices, uniformly on the finite scaffolds and their local limits.
		Attach independent uniform seeds to the lifted vertices (a seed can
		encode several independent variables). On each typed scaffold let the
		initial field be a measurable isomorphism-equivariant function of these
		seeds. Suppose that at every lifted vertex $x$ there are common
		radius-$r$ coding rules $\eta_x^{[r]}$, using only the immutable typed
		ball and seeds in that ball, with
		\[
		\sup_{G,x}\Prob\{\eta_x(0)\ne\eta_x^{[r]}\}
		\le C_0 e^{-\alpha r},\qquad \alpha>10\log B.
		\]
		\par
		\noindent\textup{(ii)}~The supremum includes the admitted finite scaffolds and their local
		limits. The initial field is admitted and independent of future
		proposal innovations. Realize this product law using seeds independent
		of those innovations. A finite-radius code satisfies this condition
		with an adjusted constant. \par
		\noindent\textup{(iii)}~The approximate fields need not satisfy
		global admission: in graphical truncations extend the finite local
		proposal functions arbitrarily to inadmissible inputs, with the same
		support and rate bounds. The true process is admitted, so this extension
		does not change its law. Equivariance here includes any recorded local
		ports, orientations and immutable types used by the coding rule.
	\end{definition}
	
	\begin{lemma}[Summable dependence for coded fields]
		\label{lem:coding}
		For any bounded local readout $f$, its root path on $[0,T]$ admits a radius-$r$
		approximation using only the independent initial seeds and graphical
		innovations in that ball. The discrepancy probability is at most $C_T e^{-a r}$
		for some $a>3\log B$. Constants may depend on
		$f,T$ but not on the scaffold. For fixed finite sets of readouts and
		times the same bound holds for a linear combination of their values.
		For each such bounded root variable $X_v$ and its bounded approximation
		$X_v^{[r]}$, the centered normalized sums satisfy
		\[
		\lim_{r\to\infty}\sup_N\Ex\left|N^{-1/2}\sum_v
		\left(X_v-X_v^{[r]}-\Ex[X_v-X_v^{[r]}]\right)\right|^2=0.
		\]
		For bounded scalar variables averaged over a fixed subcollection
		of independent inputs, the local approximations satisfy the same
		exponential bound in mean absolute error and the same centered
		sum estimate. Pair covariances have uniformly summable distance tails
		on each fixed scaffold. These conclusions use only the local approximations
		and their uniform mean absolute errors, not independence of the
		actual coded states.
	\end{lemma}
	\begin{proof}
		Simulate the root path inside the ball of radius $k=\lfloor r/2\rfloor$,
		with initial codes of radius $k$ for every coordinate there. All inputs
		lie in the radius-$r$ ball. With the actual initial states, the graphical
		error is bounded by the factorial tail in
		Section~\ref{sec:randomlocal}; it is smaller than any prescribed
		exponential for large $r$. The probability that any initial code inside
		the simulation ball disagrees is at most $C B^k C_0 e^{-\alpha k}$ by
		the union bound. Hence one can choose $3\log B<a<(\alpha-\log B)/2$.
		At the boundary retain only proposals whose whole support lies
		in the simulation ball. For small radii where the readout itself
		does not fit, use a constant and increase $C_T$. The same argument
		works on infinite local limits. Conditional expectation contracts the
		mean absolute approximation error, and approximations obtained by
		integrating independent inputs remain functions of the retained local
		inputs. This proves the asserted bounds (in mean absolute error for
		conditional expectations).
		
		For two bounded root variables at distance $d$, use approximations at
		radius $k'=\lfloor(d-1)/3\rfloor$ when $d\ge 1$. They depend on disjoint
		independent inputs. The covariance error is at most a constant times
		$e^{-a k'}$. The number of second roots at distance $d$ is bounded by
		$C B^d$, so $a>3\log B$ gives summability and uniform tails. For different
		components covariance is zero. To control the truncation remainder
		$U_v=X_v-X_v^{[r]}$, first note $\Ex |U_v|\le C e^{-ar}$, so all pair
		covariances of remainders are bounded by $C'e^{-ar}$. For $d>3r+3$,
		approximate $U_v$ by $X_v^{[k']}-X_v^{[r]}$, and do the same at the
		second root. Since $k'\ge r$ the two approximations are independent;
		the covariance is bounded by $C'e^{-a k'}$. Summing over $d\le3r+3$
		and its complement bounds the per-root absolute covariance sum by
		\[
		C'' B^{3r+3}e^{-ar}+C''\sum_{d>3r+3}B^d e^{-a\lfloor(d-1)/3\rfloor},
		\]
		which tends to zero. The variance of the normalized sum is bounded by
		this quantity. The same calculation applies to the conditional
		expectations. No rate of convergence of empirical rooted measures
		has been used.
	\end{proof}
	
	\begin{theorem}[Joint fluctuations under spatial coding]
		\label{thm:codedclt}
		Under the deterministic local-convergence scaffold assumptions of
		Theorem~\ref{thm:sparseclt}, replace product initialization by
		Definition~\ref{def:coding}. Then all conclusions of that theorem
		hold, with covariances and expectations computed under the coded
		initial law. In particular the initial centered local correlation field
		has joint Gaussian finite-dimensional limits, the process limit is
		continuous Gaussian for every finite group of correlations, and the
		empirical martingale brackets converge uniformly in probability to
		the deterministic integrated local bracket expectations. Centering is
		by exact finite-system means. The necessary and sufficient bias
		condition of Corollary~\ref{cor:center} applies to convergence after
		replacing them by a limiting mean.
	\end{theorem}
	\begin{proof}
		For each fixed radius the truncated path expectations and pair moments
		are bounded functions of enlarged immutable typed balls. Local
		convergence identifies their averages, and Lemma~\ref{lem:coding}
		allows removal of the truncation and the covariance distance cutoff.
		The same argument as for the rooted pair sum in
		Theorem~\ref{thm:sparseclt} therefore identifies the covariance
		under the coded law, including all time-zero and mixed-time entries.
		
		For fixed radius $r$ and any finite combination of readouts and times,
		the truncated root variables have a dependency graph with degree bounded
		independently of $N$. The connected-tuple cumulant argument of
		Theorem~\ref{thm:sparseclt} gives a centered normal limit for the
		truncated normalized sum, with variance determined by local convergence.
		The uniform $L^2$ bound of Lemma~\ref{lem:coding} allows $r\to\infty$
		after $N\to\infty$; convergence of the full covariance gives the limiting
		variance. Cram\'er--Wold proves Gaussian finite-dimensional convergence.
		This two-step truncation avoids needing a logarithmic cutoff with a
		small dependency graph at the same time as a vanishing uncentered error.
		
		For $f$, $\mathscr L f$ and $\mathscr B(f,g)$ the lemma gives uniform
		variance bounds for the centered scaled sums on $[0,T]$. The bracket
		integrands themselves have variance $O(N^{-1})$ and their means converge
		by local approximation; integration gives uniform $L^1$ bracket
		convergence. For tightness, the exact centered Dynkin equation has
		a drift integral whose increment on any interval of length at most
		$\delta$ is bounded by
		$\sqrt\delta(\int_0^T |Z_N^{\mathscr L f}(s)|^2ds)^{1/2}$,
		which is $O_P(\sqrt\delta)$. Initial values are tight and the martingale
		has bounded bracket intensity and jumps $O(N^{-1/2})$. The martingale
		increment criterion gives tightness with continuous limits. Apply the
		same reasoning jointly to any finite set of generator images; the
		martingale FCLT and continuous integral map identify the Gaussian
		martingale residuals and the correlation equations. This proves the
		functional assertion, not only the initial-field CLT.
	\end{proof}
	
	Coding-radius estimates for finitary factors give spatial central
	limit theorems, including Brownian-sheet limits in the work of
	Brice\~no, Kosloff and Paviato~\cite{BricenoEtAl2026}. We combine
	approximation in probability by local seed functions with
	$\alpha>10\log B$ and graphical evolution on a convergent graph
	sequence. We index the process by physical time and center it by its
	finite means. This gives no spatial rate of normal approximation.
	
	\begin{example}[Correlated finite-radius coding]
		\label{ex:coded}
		On directed cycles of $N\ge 3$ units with independent fair binary seeds
		$U_v$, initialize $X_v=U_v U_{v+1}$. The unit mean is $1/4$ and
		$\Var(X_v)=3/16$. Neighbor covariance is $1/16$, and nonneighbor
		covariance is zero on cycles of size at least four. Thus for $N\ge 4$
		the variance of $\sqrt N(N^{-1}\sum_v X_v-1/4)$ is $5/16$.
		The finite-radius coding satisfies Definition~\ref{def:coding}.
		The time-zero limit is normal with variance $5/16$, not the independent
		Bernoulli variance $3/16$. Carrier activity marks can also be initialized
		by a common local code of unit and carrier seeds, with the same proof.
		An infinite-range instance on oriented lines or cycles uses the first
		success in the forward sequence of independent flags (with failure
		probability $q$); take the independent binary seed at that successful
		vertex, or zero when a finite cycle contains no success. In the lifted incidence graph each forward step between units
		traverses a carrier and costs two edges. A radius-$r$ code can
		inspect the starting unit and $\lfloor r/2\rfloor$ successors,
		using zero if no success is seen. Its error is at most
		$q^{\lfloor r/2\rfloor+1}$ until the entire cycle is inspected,
		and zero afterwards. Taking $0<q<B^{-20}$ gives the required decay. These examples give sufficient mixing conditions. A Gibbs initialization must
		be checked against the hypotheses.
	\end{example}
	
	\begin{proposition}[Fluctuations with random centering]
		\label{prop:randomtransfer}
		Let the typed potential scaffold $\mathcal A_N$ be random, with empirical
		immutable rooted measure converging in probability to a deterministic
		$\lambda$. Given the scaffold use the uniform spatial coding contract
		and independent proposal innovations. For fixed retained readouts write
		$B_N=\Ex[Y_N\mid\mathcal A_N]$ (as a time path). The conditional law of
		$\sqrt N(Y_N-B_N)$ converges weakly in probability to the Gaussian law
		of Theorem~\ref{thm:codedclt} at $\lambda$. If for deterministic
		paths $m_N$ the random paths $\sqrt N(B_N-m_N)\Rightarrow H$ in
		$C([0,T])$, the two centered processes converge jointly to independent
		limits $Z,H$, and $\sqrt N(Y_N-m_N)\Rightarrow Z+H$.
		The second limit need not be Gaussian.
	\end{proposition}
	\begin{proof}
		From every subsequence of the scaffold convergence in probability take
		a further subsequence with almost sure convergence of the rooted
		measures. For each deterministic realization on that full-probability
		event the uniform conditional contract and
		Theorem~\ref{thm:codedclt} give convergence of the conditional path
		law with the same deterministic covariance. Equivalently its bounded
		continuous test expectations converge in probability to constants.
		Multiplication by any bounded scaffold-measurable test (even depending
		on $N$) and integration give asymptotic factorization, since the
		conditional test errors are bounded and tend to zero in probability.
		Joint tightness and products of continuous tests identify the independent
		joint limit. Addition is continuous at continuous limits. The same
		argument transfers any additional deterministic bias when its scaled
		path converges. No graph CLT follows from the empirical local limit alone.
	\end{proof}
	
	\begin{theorem}[Three independent sources of fluctuations]
		\label{thm:three}
		Let deterministic base lifted scaffolds be locally convergent with
		bounded degrees, finite types and fixed unit count $N$. Independently
		mark base vertices (including carrier vertices) by finite immutable
		random marks with type-dependent laws. The marked base graph is the
		retained scaffold $\mathcal A_N$; in particular its local rules may
		disable potential carriers by a fixed finite-radius test of these
		immutable marks, thereby inducing random potential supports inside the
		base. All resulting rates, readouts and codes are local rules on the
		marked base with uniform bounds as above. Given $\mathcal A_N$ use
		Definition~\ref{def:coding} with fresh independent seeds and then
		independent graphical innovations. Let $\mathcal I_N$ denote the actual
		initial field, and define the continuous paths
		\[
		C_N=\Ex[Y_N\mid\mathcal A_N,\mathcal I_N],\quad
		B_N=\Ex[Y_N\mid\mathcal A_N],\quad m_N=\Ex Y_N.
		\]
		For every fixed finite family of local readouts the three processes
		\[
		D_N=\sqrt N(Y_N-C_N),\quad J_N=\sqrt N(C_N-B_N),\quad
		G_N=\sqrt N(B_N-m_N)
		\]
		converge jointly in $J_1$ on each fixed horizon to independent
		continuous centered Gaussian processes $D,J,G$. Their covariance kernels are the
		rooted pair sums on the deterministic base local limit, with pair terms
		respectively
		\begin{align*}
			&\Ex\operatorname{Cov}(f_o(s),g_w(t)\mid\mathcal A,\mathcal I),\\
			&\Ex\operatorname{Cov}(C_o^f(s),C_w^g(t)\mid\mathcal A),\\
			&\operatorname{Cov}(B_o^f(s),B_w^g(t)).
		\end{align*}
		Here $C_v^f(s)$ and $B_v^f(s)$ are the analogous conditional root
		expectations on the base local limit. Compute all three pair terms
		for each fixed immutable base graph and root, integrating the indicated
		marks, seeds and clocks. Then sum over second unit roots and average
		over the rooted base law.
		All three sums are absolutely convergent. The total centered limit is
		$D+J+G$, with the sum of the three covariance kernels. Its dynamical
		martingale brackets are the deterministic local bracket limits from
		Proposition~\ref{prop:brackets}. This theorem includes random
		carrier deletion, but not arbitrary random rewiring outside a common
		bounded-degree potential base.
	\end{theorem}
	\begin{proof}
		First consider the empirical finite-ball frequencies of the independently
		marked base. At fixed radius the covariance vanishes beyond a bounded
		separation, so the variance is $O(1/N)$. The mean is a local function of the
		base. The frequencies therefore converge in probability to those of the base
		local limit with independent marks. After initial coding, the same statement
		holds for frequencies with the actual initial field added. Indeed use
		Lemma~\ref{lem:coding} at time zero conditionally on the marked
		base; conditional variance is $O(1/N)$, and the mean is uniformly
		approximable by finite-ball functions. This identifies a deterministic
		marked local limit in probability (finite-alphabet balls form a
		countable convergence-determining family). These arguments work also
		for disabled carriers recorded by their immutable marks.
		
		Given the entire initial marked scaffold, the field is deterministic.
		Theorem~\ref{thm:sparseclt} applies with deterministic type-dependent
		point-mass initial states (regard the initial configuration as additional
		immutable marks for the purpose of initialization). Its conditional
		centered limit is $D$ with zero time-zero fluctuation and the first
		covariance formula. The subsequence and conditional-test argument of
		Proposition~\ref{prop:randomtransfer} gives a deterministic limiting
		law in probability. Its conditional covariance sum, integrated over
		the deterministic fully marked local limit, equals the first displayed
		kernel on the base local limit.
		
		Given $\mathcal A_N$, conditioning on all initial seeds gives
		the same root expectations $C_v^f(t)$ as conditioning on the initial
		field. Indeed, the dynamics use the seeds only through that field,
		and the graphical innovations are independent. Their approximations are conditional
		expectations of the localized graphical paths and have the bounds of
		Lemma~\ref{lem:coding}. For fixed times, the fixed-radius dependency
		graph CLT, followed by removal of the truncation in $L^2$, gives
		conditional Gaussian finite-dimensional limits with the second kernel.
		For path tightness, the finite-state backward equation gives
		$\partial_t C_N^f=C_N^{\mathscr L f}$ and
		$\partial_t B_N^f=B_N^{\mathscr L f}$. The uniform variance bound of the
		lemma for those conditional root expectations bounds
		$\Ex\int_0^T|J_N^{\mathscr L f}(s)|^2ds$. Thus increments of the drift
		integral are $O_P(\sqrt\delta)$ uniformly on intervals of length
		$\delta$, and the initial vector is tight by the same fixed-time CLT.
		The limiting law of $J_N$ given the scaffold is deterministic in
		probability, by the deterministic subsequence argument above.
		
		Finally $B_v^f(t)$ integrates both clocks and initial seeds. It is a
		function of immutable random marks alone and is uniformly approximable
		in mean absolute error by functions of their radius-$r$ balls (indeed
		the error bound conditional on the scaffold is uniform). For fixed
		radius those functions depend on independent immutable marks on the
		base, with bounded dependency degree. The same covariance-tail,
		fixed-radius CLT, $L^2$ approximation and time derivative argument
		prove the unconditional CLT and tightness for $G_N$, with the third
		kernel. In these applications the local approximants for the conditional
		expectations are obtained by integrating the localized input variables
		with their independent laws, so no conditional dependence of distant
		seeds or clocks is silently assumed.
		
		Conditional-test factorization first given $(\mathcal A_N,\mathcal I_N)$
		separates $D_N$ from $(J_N,G_N)$ in the limit, and then given
		$\mathcal A_N$ separates $J_N$ from $G_N$. The three tightness assertions
		and products of bounded continuous path tests give joint independence.
		For absolute summability, let $K(X)$ denote the covariance
		of the indicated pair of root values of a field $X$ on a fixed
		base. The three terms are $K(f)-K(C)$, $K(C)-K(B)$ and $K(B)$,
		with $K(f)$ using the two original readouts, by total covariance.
		Each covariance has summable distance tails by local approximation
		on the base and Lemma~\ref{lem:coding}. Here proposal innovations
		can use independent dominating clocks at each anchor and fresh uniform marks,
		with thinning according to the local immutable types. Thus the
		primitive random inputs are independent across base vertices even
		when proposal rates depend on the marks. The local empirical
		bracket means converge to the deterministic fully averaged local
		expectations by the same local-law and variance argument; conditioning
		on initial marks also gives the martingale limit with these brackets.
		Adding the three continuous limiting paths proves the result. If a
		limiting deterministic trajectory rather than $m_N$ is used, the extra
		scaled deterministic bias must still be controlled.
	\end{proof}
	
	\Needspace{22\baselineskip}
	\begin{example}[Gaussian fluctuations from random edges]
		\label{ex:randomedges}
		Take disjoint two-unit blocks with independent immutable potential-edge
		indicators of success probability $p\in(0,1)$. Use the edge dynamics of
		Proposition~\ref{prop:edge} on present edges, with absent edges
		permanently disabled. If $m_1(t)$ and $m_0(t)$ are expected values of a
		fixed block readout under the two types, then the scaffold contribution
		at $N=2n$ units is a scalar normal variable of variance $2p(1-p)$
		multiplying $m_1(t)-m_0(t)$. This follows directly from the binomial CLT
		for the number of present edges, and agrees with the rooted pair sum
		(two roots per block). For the immutable edge-presence readout it is
		nonzero while the initial and dynamical contributions vanish. For
		selected-edge activity with all rates one and initially inactive
		edges, a present edge has positive probability both to activate and
		stay active and to remain inactive up to any fixed $t>0$. Hence
		the dynamical contribution has positive variance there. Arbitrary global random graph fluctuations need not
		be normal: a common random perturbation of order $N^{-1/2}$ to the
		conditional mean can produce the mixture mechanism in
		Proposition~\ref{prop:initialbias}.
	\end{example}
	
	\begin{remark}[Conditioning and centering]
		\label{rem:spatial-initial-status}
		Local convergence of the random environment~\cite{GangulyRamanan2024}
		and coding of the initial field~\cite{BricenoEtAl2026} enter at
		different stages of Theorem~\ref{thm:three}. Centering by $C_N$
		isolates the dynamic innovations. Replacing $C_N$ by $B_N$ adds the
		variation from the initial seeds. Centering by $m_N$ includes the
		graph marks as well. Joint Gaussianity turns the orthogonality of
		these three contributions into independence.
	\end{remark}
	
	\startpart{Conservation and phase selection in package assemblies}{part:selection}
	
	\section{Conserved quantities and order under package updates}
	\label{sec:conservation-transport}
	
	For a finite jump law a quantity is conserved exactly when its values
	agree at both ends of every positive-rate transition, even between
	communicating classes. A package can affect this test through admission
	or through the units updated together. In the group model, each carrier
	permits a common multiplication on its interior. We count the conserved
	labels consistent with local readings (Theorem~\ref{hoc:thm:profile}).
	For every order $h\ge2$ and prime $p>h$, two assemblies with identical
	projected dynamics for matched starts have stability thresholds that
	differ by a factor of $p$ (Theorem~\ref{ccc:thm:separation}).
	
	\subsection{Phase criteria}\label{sec:phase-criteria}
	We now specify the target when the observation is a phase. Its definition
	depends on whether we compare macroscopic dynamics, equilibrium energies or
	stationary laws.
	
	\begin{definition}[Phase criteria]
		\label{def:collective-phase}
		Let $|V_N|\to\infty$, choose parameters $\lambda$, probability
		measures $\mu_{N,\lambda}$ on $X_N$, and observables $M_N$.
		\par
		\noindent\textup{(i)}~A macroscopic phase can be defined through an explicitly specified
		limiting macro law, an extremal infinite-volume state, or a stable
		invariant regime. These definitions are not identical.
		\par
		\noindent\textup{(ii)}~For equilibrium energies $H_{N,\lambda}$, write
		\[
		Z_N(\lambda)=\sum_{x\in X_N}e^{-H_{N,\lambda}(x)},
		\quad p_N(\lambda)=|V_N|^{-1}\log Z_N(\lambda).
		\]
		A thermodynamic phase transition may be detected by a failure of
		analyticity of the limiting pressure, when the limit exists, or by
		changes of limiting equilibrium states under separately declared
		hypotheses. \par
		\noindent\textup{(iii)}~A nonequilibrium collective transition concerns changes
		in stable dynamical regimes or invariant laws and is different.
	\end{definition}
	
	\begin{proposition}[Phase preservation under conjugacy]
		\label{prop:phase}
		Let $S_{\lambda,t}$ and $S'_{\lambda,t}$ be deterministic semiflows on
		metric state spaces and let $h_\lambda$ be homeomorphisms with
		$h_\lambda S_{\lambda,t}=S'_{\lambda,t}h_\lambda$ for every $t\ge0$ and
		$\lambda\in\Theta$. Then at each parameter $h_\lambda$ bijects their
		equilibria, preserving Lyapunov stability and local asymptotic stability.
		Consequently the sets of parameters with any specified number of
		locally asymptotically stable equilibria are identical. For an exact
		finite Markov comparison $f$ (a collective morphism, Definition~\ref{def:collective-morphism}), the image of any stationary probability
		is stationary for the target. If stationary observed laws converge
		weakly and the comparison of observations is a fixed continuous map,
		then the corresponding transported stationary observed laws converge
		to its pushforward.
	\end{proposition}
	\begin{proof}
		An equilibrium is fixed at every time; the conjugacy and its inverse
		preserve this property. Neighborhood stability is transported by the
		homeomorphism, and convergence to the equilibrium is equivalent to
		convergence to its image. This proves the equality of the indicated
		parameter sets. For Markov laws use the semigroup identity in
		\textup{(M2)} and stationarity, then apply weak
		convergence against bounded continuous functions composed with the
		observation map.
	\end{proof}
	A noninvertible factor can hide equilibria or phases. Stability under
	conjugacy alone gives no classification of smooth germs, exponents or
	pressure singularities.
	
	\subsection{Exchange driven by the activity of three-unit packages}
	\label{sec:nonequilibrium}
	
	In a two-population exchange, the total mass stays fixed while the contrast
	between populations can grow. We first study stability at fixed mass and then
	couple fragments with matched masses. Shared group updates in the next
	subsection give a different source of conserved quantities.
	
	\subsubsection{Stability and conservative exchange}\label{subsec:conservative-order}
	A scalar stability test applies along a conserved leaf once we have chosen the
	varying coordinate. The exchange model below uses the contrast between the two
	populations.
	
	For differentiable $\ell$ and $m^*\in[0,1]$ with $F(m^*)=0$ in
	\eqref{eq:limiting-drift}, the equilibrium attracts locally if $F'(m^*)<0$
	and repels in the interior if $F'(m^*)>0$. Linearization is inconclusive at
	zero derivative. A bifurcation requires a sufficiently regular parameter
	family and a qualitative change of dynamics.
	
	The structural contrast of Section~\ref{subsec:interaction-visibility}
	has a dynamical counterpart. In the following model it detects a
	nonequilibrium bifurcation invisible to total density.
	
	Fix a selected triple-package architecture $\mathcal A$ on six stationary
	\emph{anchor} units with binary anchor state $z\in\{0,1\}^6$. Its
	catalytic activity is
	\begin{equation}\label{eq:catalytic-factor}
		C_{\mathcal A}(z)=\sum_{K\in\mathcal A}\prod_{i\in K}z_i,
		\qquad \kappa_{\mathcal A}(z)=1+\vartheta C_{\mathcal A}(z),
		\qquad\vartheta\ge0.
	\end{equation}
	The anchors stay fixed throughout an experiment. We choose $\kappa_{\mathcal
		A}$ as an additional interaction parameter determined by package activity.
	
	For each $N$, take two populations $A,B$, each of $N$ binary units, with
	active fractions $x_N,y_N$. A paired exchange converts one inactive $A$
	unit and one active $B$ unit into one active $A$ unit and one inactive $B$
	unit; the reverse exchange is also allowed. Besides a baseline exchange
	intensity $\mu>0$, each direction is reinforced by two \emph{distinct}
	active catalyst units from the receiving group. For fixed
	$\lambda\ge0$ and $\kappa=\kappa_{\mathcal A}(z)>0$, the exact aggregate
	jump rates are
	\begin{equation}\label{eq:micro-rates}
		\begin{aligned}
			N r_+^{(N)}(x,y)
			&=N(1-x)y\bigl[\mu+\lambda\kappa\,x(x-N^{-1})\bigr],\\
			N r_-^{(N)}(x,y)
			&=Nx(1-y)\bigl[\mu+\lambda\kappa\,y(y-N^{-1})\bigr].
		\end{aligned}
	\end{equation}
	The autocatalytic term counts ordered pairs of distinct active catalysts.
	The formulas are nonnegative on the discrete state space, and all exchanges
	conserve $x_N+y_N$. We treat the anchor triple packages and the moving
	four-unit exchange packages as \emph{different typed interaction families}.
	
	\begin{proposition}[Finite-time limit on mass leaves]
		\label{prop:mean-field-limit}
		Let $m_0\in(0,1/2)$, and consider a sequence of $N$ for which
		$2Nm_0$ is integral. Start the exchange process in deterministic states satisfying
		$(x_N(0)+y_N(0))/2=m_0$ and $c_N(0):=x_N(0)-y_N(0)\to c_0$
		with $|c_0|\le2m_0$. Let $c(t)$ be the unique solution of
		\begin{equation}\label{eq:exact-contrast}
			\dot c=F_{\lambda,\kappa,m_0}(c):=
			2\bigl[\lambda\kappa(1-2m_0)m_0^2-\mu\bigr]c
			-\frac{\lambda\kappa}{2}(1-2m_0)c^3,
			\qquad c(0)=c_0.
		\end{equation}
		For every $T<\infty$, with
		$L=2\mu+8\lambda\kappa(1-2m_0)m_0^2$,
		\begin{equation*}
			\mathbb E\sup_{t\le T}|c_N(t)-c(t)|\le
			e^{LT}\left[|c_N(0)-c_0|+
			\frac{\lambda\kappa T}{2N}
			+4\sqrt{\frac{2(\mu+\lambda\kappa)T}{N}}\right].
		\end{equation*}
		The exact macroscopic observation $m_N=(x_N+y_N)/2$ equals $m_0$
		for all times, both at finite $N$ and in the limit.
	\end{proposition}
	\begin{proof}
		Exchange conserves $m_0$ and outward jumps have zero rate. With
		$x=m_0+c/2$, $y=m_0-c/2$ the contrast drift is
		\[
		2(r_+^{(N)}-r_-^{(N)})=F_{\lambda,\kappa,m_0}(c)
		+2\lambda\kappa xyc/N.
		\]
		Since $xy\le m_0^2<1/4$ and $|c|\le2m_0<1$, the drift error
		is at most $\lambda\kappa/(2N)$. For random starts on this leaf,
		conditioning gives the same estimate with the initial absolute
		error averaged over the starting law.
		Jumps of absolute size $2/N$ give squared-jump intensity at most
		$8(\mu+\lambda\kappa)/N$. On $[-2m_0,2m_0]$ the drift is
		$L$-Lipschitz and $F(\pm2m_0)=\mp4\mu m_0$, so the interval is
		invariant. Equation~\eqref{eq:master} gives the claim.
	\end{proof}
	
	\begin{theorem}[Transverse pitchfork coefficients]
		\label{thm:pitchfork}
		On each conserved mass leaf $m=m_0\in(0,1/2)$, put
		\begin{equation*}
			\lambda_c(\mathcal A,z,m_0)
			=\frac{\mu}{\kappa_{\mathcal A}(z)(1-2m_0)m_0^2}.
		\end{equation*}
		The symmetric equilibrium $c=0$ is exponentially attracting on the
		mass leaf for $\lambda<\lambda_c$, nonhyperbolic and attracting for
		$\lambda=\lambda_c$, and unstable for $\lambda>\lambda_c$.
		For $\lambda>\lambda_c$ there are exactly two other equilibria,
		\begin{equation}\label{eq:branches}
			c_\pm(\lambda)=\pm2m_0\sqrt{1-\lambda_c/\lambda},
		\end{equation}
		which are asymptotically stable within that leaf. As
		$\lambda\downarrow\lambda_c$ from above, the branches obey
		$ c_\pm(\lambda)=\pm2m_0\lambda_c^{-1/2}\sqrt{\lambda-\lambda_c}
		+O((\lambda-\lambda_c)^{3/2})$. The exact reduced
		normal form near $(\lambda_c,0)$ is
		\begin{equation*}
			\dot c=a(\lambda-\lambda_c)c-b(\lambda)c^3,
			\qquad a=2\kappa(1-2m_0)m_0^2>0,
			\qquad b(\lambda)=\tfrac12\lambda\kappa(1-2m_0)>0.
		\end{equation*}
		In particular, its critical cubic coefficient is
		\begin{equation}\label{eq:cubic-coefficient}
			-b(\lambda_c)=-\frac{\mu}{2m_0^2}<0.
		\end{equation}
		Hence $\lambda_c$ is a supercritical, $\mathbb Z_2$-symmetric pitchfork
		boundary for the \emph{restricted leaf dynamics}. Stability is relative to the mass leaf. Conservation of $m$ leaves a neutral
		direction in the full two-dimensional system.
	\end{theorem}
	\begin{proof}
		Equation~\eqref{eq:exact-contrast} has the form
		$F(c)=Ac-Bc^3$, with
		$A=2[\lambda\kappa(1-2m_0)m_0^2-\mu]$ and
		$B=\lambda\kappa(1-2m_0)/2>0$ when $\lambda>0$.
		The symmetric equilibrium has transverse eigenvalue $A$.
		For $A>0$ the nonzero roots $c=\pm\sqrt{A/B}$ are exactly
		\eqref{eq:branches}; they lie strictly inside the invariant interval
		$(-2m_0,2m_0)$, and $F'(c_\pm)=-2A<0$. At $A=0$,
		$F(c)=-Bc^3$ attracts from both sides. The derivative
		$\partial_\lambda A=2\kappa(1-2m_0)m_0^2$ is positive, and the
		critical cubic term is \eqref{eq:cubic-coefficient}. Reflection
		$(x,y)\mapsto(y,x)$ sends $c\mapsto-c$ and leaves the law invariant.
		These facts establish the claimed supercritical pitchfork on the leaf.
	\end{proof}
	
	\begin{proposition}[Visibility of the transverse transition]
		\label{prop:boundary-observation}
		The aggregate-density observation $M_m(x,y)=(x+y)/2$ is constant along
		every trajectory, for every $\lambda$ and every anchor architecture.
		It therefore cannot determine the transverse bifurcation boundary from
		its output histories. By contrast, for fixed known $m_0$, the contrast
		$M_c(x,y)=x-y$ is a one-to-one coordinate on the invariant mass leaf
		and carries the exact cubic law~\eqref{eq:exact-contrast}. It
		preserves the critical value, critical eigenvalue crossing, cubic
		coefficient, and both bifurcating branches. More generally the pair
		$(M_m,M_c)$ gives an invertible linear macroscopic coordinate system
		on the state square. For $\lambda>0$, $M_c$ alone is not autonomous on the full variable-mass region. At $\lambda=0$, it obeys $\dot c=-2\mu c$ independently of $m$.
	\end{proposition}
	\begin{proof}
		Every microscopic exchange increases one population count and
		decreases the other by the same amount. Thus $\dot m=0$, and equal
		initial $m$ yields identical aggregate-density histories regardless
		of the critical behavior. On the fixed mass leaf,
		$x=m_0+c/2$ and $y=m_0-c/2$, so $c$ parametrizes the state
		uniquely and obeys~\eqref{eq:exact-contrast}. The tangent
		critical mode is proportional to $(1,-1)$, which is annihilated
		by $DM_m$ but not by $DM_c$. At positive reinforcement the derivative of the contrast drift at fixed $c$ with respect to $m$ is $\lambda\kappa c(4m-12m^2+c^2)$, not identically zero on the admissible mass interval for nonzero interior contrast. At $\lambda=0$ the drift is $-2\mu c$.
	\end{proof}
	
	\begin{remark}[Finite-size stationary symmetry]
		\label{rem:finite-size}
		For $\mu>0$ and fixed conserved total count, the finite-$N$ exchange
		chain is irreducible on its accessible count states and has a unique
		stationary distribution. Interchanging populations preserves its law,
		so the stationary distribution is symmetric and
		$\mathbb E_{\pi_N}c_N=0$ at every finite $N$. The pitchfork theorem
		concerns stability of the deterministic limiting ODE, whose microscopic
		approximation holds on finite time intervals. It implies neither
		nonanalyticity of the finite-$N$ stationary law nor interchange of
		the limits $N\to\infty$ and $t\to\infty$.
	\end{remark}
	
	\begin{theorem}[Complete invariants and Lyapunov decay]
		\label{dinv:thm:collective-mass-quotient}
		\textup{(i)}~Fix the anchors and parameters of the conservative exchange model,
		with $\mu>0$, $\kappa>0$, $\lambda\geq0$. On the region
		\[
		\mathcal S=\{(m,c):0<m<1/2,\ |c|\leq2m\}
		\]
		use the macroscopic law of Proposition~\ref{prop:mean-field-limit},
		with $\dot m=0$ and, on each leaf,
		\[
		\dot c=a_m c-b_m c^3,\qquad
		a_m=2[\lambda\kappa(1-2m)m^2-\mu],\quad
		b_m=\lambda\kappa(1-2m)/2.
		\]
		Every continuous real-valued first integral $I$ on $\mathcal S$ is
		uniquely of the form $I(m,c)=g(m)$ for a continuous function
		$g:(0,1/2)\to\mathbb R$. Conversely every such function is conserved.
		The same factorization holds for any continuous first integral with
		values in a Hausdorff space. Thus the conserved mass is a complete
		quotient for continuous conserved quantities, including above the
		pitchfork where there are two distinct attracting equilibria.
		For the finite aggregate count chain, on its attainable mass values in this
		region every pathwise conserved function factors through the total
		count. Every real generator-harmonic function also factors through
		that count. These statements do not identify stationary probabilities.
		
		\noindent\textup{(ii)}~On a fixed leaf the potential
		\[
		U_m(c)=-\frac{a_m}{2}c^2+\frac{b_m}{4}c^4
		\]
		is a strict Lyapunov function away from the equilibria:
		\[
		\frac{d}{dt}U_m(c(t))=-(a_m c(t)-b_m c(t)^3)^2.
		\]
		At the critical parameter of Theorem~\ref{thm:pitchfork}, $a_m=0$
		and $b_m>0$. The exact critical relaxation law is
		\[
		c(t)=\frac{c(0)}{\sqrt{1+2b_m c(0)^2t}}.
		\]
		In particular, each nonzero initial contrast has magnitude asymptotic
		to $(2b_m t)^{-1/2}$ as $t\to\infty$. The exponent is sharp for this
		critical leaf. The stability statements hold on individual leaves of the limiting system, with
		the finite-size and long-time limits kept separate.
	\end{theorem}
	\begin{proof}
		\textit{(i)}~Mass is conserved by the exchange mechanism. For $a_m\leq0$, every
		solution on the leaf converges to zero: the drift has the opposite
		sign to any nonzero contrast, and the only zero is zero (when
		$\lambda=0$, $b_m=0$ and $a_m=-2\mu<0$). If $a_m>0$, the equilibria
		are zero and $\pm\sqrt{a_m/b_m}$, the nonzero ones lie inside the leaf,
		and uniqueness prevents a nonzero solution from crossing zero.
		The sign of the drift makes all positive solutions converge to the
		positive equilibrium and all negative ones to the negative equilibrium.
		A continuous conserved function is therefore constant on the leaf
		in the first regime. In the second regime it is constant on each open
		half-leaf; taking contrasts tending to zero and using continuity
		makes both constants equal to the value at zero. The same argument
		uses uniqueness of limits for Hausdorff target spaces. Evaluating on
		$c=0$ defines $g$ and proves its continuity and uniqueness.
		For the count chain, at every nonterminal count the exchange rates
		in each admissible direction are strictly positive because $\mu>0$.
		The count states on a mass leaf form a connected finite path; a
		pathwise conserved function is constant across each allowed edge.
		A real harmonic function attains its maximum on the leaf, and the
		zero-generator equation at a maximizer forces equality with every
		adjacent state having positive rate. Connectivity propagates equality
		throughout the leaf. This proves both microscopic assertions.
		\par
		\noindent\textit{(ii)}~Finally $U_m'(c)=-(a_mc-b_mc^3)$ gives the Lyapunov identity by the
		chain rule. At $a_m=0$ integrate $\dot c=-b_m c^3$ (including the
		zero solution separately), obtaining the stated exact formula and
		asymptotic. All conclusions concern the explicitly fixed leaf law.
	\end{proof}
	\begin{remark}[Visibility on conserved leaves]
		Continuity is essential to the macroscopic quotient theorem. Above the
		pitchfork the indicators of the positive and negative contrast basins
		are discontinuous conserved quantities. The complete continuous
		conservation quotient thus forgets the transverse bifurcation, even
		though the contrast resolves it. The theorem refines the observation
		limitation of Proposition~\ref{prop:boundary-observation}; it does
		not say that the full flow is conjugate to its mass quotient.
	\end{remark}
	
	\subsubsection{Conservation and critical stability in mass-matched networks}
	\label{nlc:sec:collective}
	For finitely many exchange fragments we first match masses as in
	Theorem~\ref{dinv:thm:collective-mass-quotient}. Adding symmetric contrast
	diffusion then changes the constituent laws.
	
	Take $n\ge1$ fragments on a common mass $0<m<1/2$, with parameters
	$\mu_i>0$, $\kappa_i>0$, $\lambda_i\ge0$ as in
	\eqref{eq:exact-contrast}. Write
	\[
	a_i(m)=2[\lambda_i\kappa_i(1-2m)m^2-\mu_i],\qquad
	b_i(m)=\lambda_i\kappa_i(1-2m)/2.
	\]
	Let $J_{ij}=J_{ji}\ge0$ be fixed weights, with $J_{ii}=0$. On the cube
	$K_m=[-2m,2m]^n$ use the new collective law
	\begin{equation}\label{nlc:eq:coupled-exchange}
		\dot m=0,\qquad \dot c_i=a_i(m)c_i-b_i(m)c_i^3+
		\sum_j J_{ij}(c_j-c_i).
	\end{equation}
	For $J=0$, this is exactly the invariant common-mass fiber product of
	the original exchange flows. Every individual initial state and
	trajectory at that mass has an extension, and the compatible local
	trajectories have a unique assembly. For nonzero $J$, the new term
	must be prescribed separately. The finite graph may have cycles.
	
	\begin{theorem}[Conserved masses and equilibrium bounds]
		\label{nlc:thm:collective-network}
		The region $\{(m,c):0<m<1/2,\ c\in K_m\}$ is forward invariant and
		the law \eqref{nlc:eq:coupled-exchange} is forward complete. For each
		fixed $m$, every trajectory converges to a single equilibrium. There
		are at most $3^k$ distinct equilibria, where
		$k=\#\{i:b_i(m)>0\}$. For $k=n$ the bound is sharp even on any given
		connected graph with sufficiently small positive edge weights and
		$a_i(m)>0$ for all $i$. At least $2^n$ of these equilibria are then
		locally asymptotically stable.
		
		Every continuous first integral on the entire mass-matched region is
		uniquely $I(m,c)=f(m)$ with $f$ continuous, and conversely. The same
		statement holds with continuous replaced by $C^r$ for any finite $r$
		or $\infty$ (using the product-with-corners coordinates
		$(m,c/(2m))$), or with a continuous Hausdorff target. For $J=0$ every
		such scalar first integral extends to an integral on the independent
		product of the original fragments, by using $f(m_1)$. Thus exact mass
		matching alone creates no new continuous or smooth scalar conservation
		law. The nonzero coupling case establishes completeness of the mass
		quotient for the new collective law, not trajectory equivalence to the
		independent system.
	\end{theorem}
	\begin{proof}
		At $c_i=2m$, the single-fragment drift is $-4\mu_i m$ because
		$a_i-4b_i m^2=-2\mu_i$; each diffusion term is nonpositive. At
		$c_i=-2m$ the drift is strictly inward by the corresponding reversed
		inequalities. The cube is invariant, and smooth bounded evolution on
		it is forward complete. Let $L_J$ be the symmetric graph Laplacian,
		$A_m=\operatorname{diag}(a_i(m))-L_J$, and define
		\begin{equation}\label{nlc:eq:collective-potential}
			V_m(c)=-\tfrac12 c^T A_m c+\tfrac14\sum_i b_i(m)c_i^4.
		\end{equation}
		The law on the leaf is $\dot c=-\nabla V_m(c)$ and
		$\frac{d}{dt}V_m(c(t))=-\|\dot c(t)\|^2$.
		
		For the bound, fix $m$ and divide the coordinates into $P$ with $b_i>0$
		and $Z$ with $b_i=0$. On $Z$, $a_i=-2\mu_i<0$, so the principal matrix
		$(A_m)_{ZZ}$ is strictly negative definite, hence invertible, when
		$Z$ is nonempty. The equilibrium equations on $Z$ solve uniquely for
		$c_Z$ as a linear function of $c_P$. After substitution, the remaining
		$k$ equations have form $b_i c_i^3=\sum_{j\in P}M_{ij}c_j$ with fixed
		real coefficients (the Schur complement). Over $\mathbb C$, the quotient
		of the polynomial ring by these equations is spanned by monomials with
		each exponent at most two: replacing a cubic power by a linear form
		strictly reduces total degree, and repeated replacement terminates.
		Its dimension is at most $3^k$. For any finite list of distinct common
		zeros the evaluation map from this quotient onto the functions on that
		list is surjective. Indeed, for each point and each other point choose
		a coordinate distinguishing them; the product of the corresponding
		normalized linear differences is one at the chosen point and zero at
		every other point in the list. Hence every finite list has size at most
		$3^k$, proving the bound on the entire complex zero set, and therefore
		on the real equilibria in the cube. If $k=0$, the linear negative
		definite system has the unique zero equilibrium.
		
		For convergence, the decreasing potential has a finite limit on the
		compact cube and $\int_0^\infty\|\dot c\|^2dt<\infty$. The velocity is
		uniformly continuous, since the vector field and its derivative are
		bounded on the cube. Thus $\dot c\to0$: otherwise intervals of uniform
		positive length with speed bounded away from zero contradict the finite
		integral. The omega-limit set is nonempty and connected (it is the nested
		intersection of compact connected closures of the trajectory tails),
		and lies in the finite equilibrium set. It is therefore a singleton;
		compactness gives convergence to that equilibrium.
		
		At zero coupling, if all $a_i>0$, each coordinate has three distinct
		interior equilibria $0,\pm\sqrt{a_i/b_i}$, since $a_i<4b_i m^2$.
		Each is nondegenerate, and the two nonzero ones are stable in the
		scalar dynamics. Thus the product has $3^n$ nondegenerate equilibria
		and $2^n$ strict nondegenerate minima. The implicit function theorem
		preserves all these equilibria in the cube at sufficiently small
		coupling, and the strict minima retain their positive definite
		Hessians. The preceding upper bound rules out any more equilibria.
		
		A continuous first integral on a fixed leaf takes its value at the
		limiting equilibrium of each trajectory. Its image is therefore
		finite. The cube is connected, so its image in any Hausdorff target
		is a singleton. Evaluating at $c=0$ gives the unique descended
		function $f(m)$; the section is smooth, so the asserted $C^r$ equivalence
		also holds. Conversely mass is constant along every trajectory.
		For $J=0$, the ambient independent product conserves $m_1$ and
		$f(m_1)$ restricts to the given first integral on the common-mass
		subsystem. This proves the extension assertion.
	\end{proof}
	
	\begin{corollary}[Spectral threshold and critical decay]
		\label{nlc:cor:spectral}
		Fix $m$ and put $\alpha_m=\lambda_{\max}(A_m)$ for the real symmetric
		matrix in \eqref{nlc:eq:collective-potential}. The zero contrast is the
		unique equilibrium and globally asymptotically stable on $K_m$ if
		and only if $\alpha_m\le0$. If $\alpha_m<0$, every solution satisfies
		$\|c(t)\|\le e^{\alpha_m t}\|c(0)\|$. If $\alpha_m=0$, there is a
		constant $\gamma_m>0$ depending on the fixed leaf and parameters with
		\[
		\|c(t)\|^2\le\frac{\|c(0)\|^2}{1+2\gamma_m\|c(0)\|^2 t}.
		\]
		The uniform exponent $1/2$ for the norm is sharp in this class.
		If $\alpha_m>0$, zero is unstable and the potential has a pair of
		opposite nonzero interior minimizing equilibria. Thus the mass
		quotient remains complete through the exact collective stability
		boundary. This threshold concerns stability. A simple pitchfork requires additional
		bifurcation conditions.
	\end{corollary}
	\begin{proof}
		Write $R=\|c\|^2$, so $\dot R=2c^TA_m c-2\sum_i b_i c_i^4$.
		If $\alpha_m\le0$, an equilibrium must make both nonpositive
		contributions vanish. Hence it is supported on $Z$ and lies in
		$\ker A_m$, impossible for a nonzero vector because $(A_m)_{ZZ}$ is
		negative definite. The convergence theorem gives global attraction;
		$\dot R\le0$ gives Lyapunov stability. For negative $\alpha_m$ integrate
		$\dot R\le2\alpha_m R$. At zero $\alpha_m$, put $R_{\max}=4nm^2$.
		For $c=\sqrt R v$ with $\|v\|=1$ and $R>0$,
		\[
		c^T(-A_m)c+\sum_i b_i c_i^4
		\ge R^2\left[R_{\max}^{-1}v^T(-A_m)v+\sum_i b_i v_i^4\right].
		\]
		The bracket is continuous and strictly positive on the unit sphere:
		if it vanished, $v$ would be supported on $Z$ and killed by $A_m$.
		Its minimum $\gamma_m>0$ gives the displayed bound by scalar integration.
		To attain the exponent, use identical parameters with $a_i=0$, $b_i=b>0$.
		The diagonal $c_i=u$ is invariant for every symmetric graph coupling,
		with $\dot u=-bu^3$ and the exact $t^{-1/2}$ relaxation for $u(0)\ne0$.
		
		If $\alpha_m>0$, a sufficiently small nonzero multiple of a top
		unit eigenvector is in the cube with $V_m<0=V_m(0)$. The compact cube
		has a global potential minimizer of negative value; no boundary point
		can minimize because the vector field points strictly inward in every
		active face. Evenness gives two opposite nonzero interior minimizers,
		which are equilibria. To prove instability, take a small ball about
		zero containing no other equilibrium, possible by the finite bound.
		If zero were Lyapunov stable, sufficiently close negative-potential
		initial states would remain in that ball and converge to zero by the
		convergence theorem, contradicting nonincrease of the potential.
		This proves all assertions.
	\end{proof}
	
	\begin{proposition}[Finite-count realization with conserved masses]
		\label{nlc:prop:coupled-count}
		\textup{(i)}~Fix an attainable common $m\in(0,1/2)$ and use population sizes $N$ with
		$2Nm$ integral. For each fragment use the exact baseline and catalytic
		exchange rates of \eqref{eq:micro-rates} with its own parameters.
		Additionally, on every edge $i<j$ let the contrast vector jump by
		$(2/N)(e_i-e_j)$ at rate $(N/2)J_{ij}(c_j-c_i)_+$ and by its negative
		at rate $(N/2)J_{ij}(c_i-c_j)_+$, where $(u)_+=\max(u,0)$.
		These simultaneous count exchanges preserve every fragment's total
		count and stay in its admissible count grid. The chain on each common
		mass leaf is irreducible. Hence every pathwise conserved function and
		real generator-harmonic function is constant on each such leaf.
		
		\noindent\textup{(ii)}~For $C_N(t)$ the count contrast vector and $c(t)$ the solution of
		\eqref{nlc:eq:coupled-exchange}, fix $T<\infty$ and let $L_m$ be any
		Lipschitz constant of the leaf vector field. Then
		\begin{equation}\label{nlc:eq:collective-limit}
			\mathbb E\sup_{t\le T}\|C_N(t)-c(t)\|
			\le e^{L_mT}\left[\mathbb E\|C_N(0)-c(0)\|+
			K T/N+2\sqrt{V T/N}\right],
		\end{equation}
		where the norm is Euclidean and one may take
		\[
		K=\tfrac12\Big(\sum_i(\lambda_i\kappa_i)^2\Big)^{1/2},\qquad
		V=8\left[\sum_i(\mu_i+\lambda_i\kappa_i)+\sum_{i<j}J_{ij}\right].
		\]
		The construction realizes the added coupling at the count level. Its rates are
		extra data beyond the original uncoupled incidence. No interchange of long-time and population-size limits is
		needed for the conservation statements.
	\end{proposition}
	\begin{proof}
		\textit{(i)}~A positive cross rate raises the smaller contrast and lowers the
		larger one by one grid step. The strict inequality ensures both jumps
		are allowed on the common count grid. This is a simultaneous pair of
		within-fragment count exchanges, conserving both masses. The original
		baseline exchanges have positive rates in all admissible nearest
		neighbor directions since $\mu_i>0$. Their independent coordinate
		moves connect the product of finite mass grids, and adding edges
		cannot destroy this connectivity. Constancy for pathwise conserved
		functions follows along the allowed edges. For generator-harmonic real
		functions use the maximum principle on the finite connected leaf as
		in Theorem~\ref{dinv:thm:collective-mass-quotient}.
		
		\noindent\textit{(ii)}~The cross drift is exactly $\sum_jJ_{ij}(c_j-c_i)$ in coordinate $i$.
		The remaining coordinate drift error from
		Proposition~\ref{prop:mean-field-limit} is at most
		$\lambda_i\kappa_i/(2N)$ in absolute value, giving vector error $K/N$.
		Subtract the limiting ODE from the compensated jump equation. Up to time $T$, the expected trace of the predictable quadratic variation of
		$M_N$ is at most $VT/N$. Each original jump has squared norm $4/N^2$, with
		total rate at most $2N(\mu_i+\lambda_i\kappa_i)$. Each cross jump has squared
		norm $8/N^2$, with total rate at most $NJ_{ij}$ because $|c_j-c_i|\le4m<2$. Thus
		$\mathbb E\sup_{t\le T}\|M_N(t)\|\le2\sqrt{VT/N}$ by the $L^2$ maximal
		inequality. Lipschitz continuity on the cube and Gronwall's inequality
		give \eqref{nlc:eq:collective-limit}.
	\end{proof}
	
	The network drift is of graph Allen--Cahn
	type~\cite{MacKaySepulchre1995,VanGennipEtAl2014}. We compare common and
	independent mass matching, allow vanishing cubic coefficients in the
	equilibrium bound for arbitrary weights, and give a finite-count
	realization.
	
	\subsection{Shared updates on package carriers with group-valued states}\label{sec:group-order}
	For group-valued units a single update can act on every coordinate of a
	carrier. The resulting orbits replace the mass leaves of the exchange model. We
	first identify these orbits, then ask how their sizes affect the onset of
	order.
	
	\subsubsection{Conserved orbits under shared group updates}
	\label{cg:sec:group-collective}
	Simultaneous support updates conserve left-action orbits in $H\backslash
	G^I$ and hence their population masses. Here $H$ need not be normal, unlike
	the defect subgroup in the endomorphism quotient $Q/D_L$ of Paper
	III~\cite{MaDynamical}.
	
	Fix a finite nonempty set $I$ of fragment labels, a finite group $G$,
	and a nonempty finite family $\mathcal S$ of nonempty subsets of $I$
	whose union is $I$. A selected carrier is assigned to each support
	$S\in\mathcal S$, with that set as its interior. The native cell state is
	$x\in X=G^I$. For $a\in G$, write $\Delta_S(a)\in X$ for the tuple equal
	to $a$ on $S$ and to the identity elsewhere. A package update sends
	$x$ to $\Delta_S(a)x$, using coordinatewise multiplication, and thus
	writes exactly the declared support (or does nothing if $a=1$).
	Define the marked update subgroup and quotient map by
	\begin{equation}\label{cg:eq:group}
		H=\langle\Delta_S(G):S\in\mathcal S\rangle\leq G^I,
		\qquad q(x)=Hx\in H\backslash X.
	\end{equation}
	No normality of $H$ is assumed. The phase invariant is a coset value,
	not necessarily an element of a quotient group. The incidence atoms
	$\mathcal A$ partition $I$ by the equivalence $i\sim j$ if and only if
	$i\in S\Leftrightarrow j\in S$ for every $S\in\mathcal S$.
	
	\begin{theorem}[Classification for perfect phase groups]
		\label{cg:thm:incidence}
		For a finite perfect group $G=[G,G]$, the update subgroup is
		\begin{equation}\label{cg:eq:atoms}
			H=\prod_{A\in\mathcal A}\Delta_A(G).
		\end{equation}
		Consequently, for each atom choose a representative $i_A$. The map
		\[
		x\longmapsto (x_{i_A}^{-1}x_i)_{A\in\mathcal A,\ i\in A\setminus\{i_A\}}
		\]
		identifies $H\backslash X$ bijectively with $G^{|I|-|\mathcal A|}$.
		For arbitrary finite $G$, the property that \eqref{cg:eq:atoms} holds
		for every finite covering family is equivalent to perfection.
	\end{theorem}
	\begin{proof}
		Every generator is constant on each atom, giving the inclusion into
		the right side of \eqref{cg:eq:atoms}. For two subsets $U,V$,
		coordinatewise commutation gives
		\[
		[\Delta_U(a),\Delta_V(b)]=\Delta_{U\cap V}([a,b]).
		\]
		Thus if both full diagonal copies on $U,V$ lie in $H$, so does the
		full diagonal copy on $U\cap V$, by perfection. Moreover
		$\Delta_{U\setminus V}(a)=\Delta_U(a)\Delta_{U\cap V}(a^{-1})$.
		Fix an atom $A$, choose a support containing it, intersect successively
		with every other support containing it, and remove every support not
		containing it. All resulting diagonal copies lie in $H$, and the last
		one is $\Delta_A(G)$. This proves equality. The relative group elements
		are constant under common left multiplication within an atom. Conversely,
		equality of these values gives exactly one common multiplier in each
		atom mapping one tuple to the other. Choosing the representative coordinate
		to be the identity shows surjectivity onto the stated product.
		
		If $G$ is not perfect, its abelianization $D=G/[G,G]$ is nontrivial.
		Use $I=\{1,2,3\}$ and the supports $\{1,3\},\{2,3\}$. All atoms are
		singletons, but in $D^3$ every generator satisfies $d_3=d_1d_2$.
		The image of $H$ is contained in that proper subgroup and so cannot be
		all of $G^3$. This proves necessity of perfection for the universal
		incidence assertion.
	\end{proof}
	For diagonal commutators in subdirect powers see~\cite{KearnesEtAl2018}.
	
	\begin{corollary}[Conserved labels lost by splitting]
		\label{cg:cor:emergence}
		For perfect $G$, splitting a package support into smaller nonempty
		supports forming a partition of it, with independent update events,
		refines the incidence-atom partition from $\mathcal A$ to $\mathcal A'$.
		The old update subgroup $H$ lies in the new update subgroup $H'$.
		The natural conserved-quotient comparison has fibers of cardinality
		\[
		[H':H]=|G|^{|\mathcal A'|-|\mathcal A|}.
		\]
		For nontrivial $G$, all conserved functions are retained exactly when
		$\mathcal A'=\mathcal A$. In the opposite direction, synchronization
		creates precisely this factor of additional coset distinctions.
	\end{corollary}
	\begin{proof}
		Membership in the original support is recovered as the disjunction of
		membership in the pieces. Hence the partition refines, and a common
		multiplier on the old support is the product of the same multipliers
		on its pieces. Apply \eqref{cg:eq:atoms} to the two covers. Each fiber
		of $H\backslash X\to H'\backslash X$ has $[H':H]$ elements. Functions
		on finite sets separate their points, giving the last assertion.
	\end{proof}
	
	Kearnes, Mayr and Ru\v{s}kuc study subdirect products of perfect groups using
	commutators~\cite{KearnesEtAl2018}. For the diagonal support generators here the
	atoms specify the independent factors, so a split divides the number of
	conserved cosets by the index $|G|^{|\mathcal A'|-|\mathcal A|}$.
	\paragraph{Conservation with identical one-unit paths.}
	Take $G=A_5$, $|I|=n\ge2$ and start all coordinates at the identity.
	Use a rate-one Poisson clock with a uniform multiplier on the single
	support $I$, or independent copies of that clock and multiplier on
	the singletons. Each individual coordinate has exactly the same path
	law in the two systems. Synchronization creates $60^{n-1}$ conserved
	labels where independent updates give one. For any $i\ne j$ the
	probability that $x_i(t)=x_j(t)$ is respectively
	\[
	1 \qquad\text{and}\qquad e^{-2t}+(1-e^{-2t})/60 .
	\]
	Indeed after either independent clock first rings, at least one
	coordinate is uniform and independent of the other, conditional on
	the clock histories. The pair agreement probability therefore distinguishes these two
	update rules at every positive time for each $n\ge2$.
	
	\subsubsection{Interacting populations and macroscopic conservation}
	The orbit labels identify where a cell can move. We now let the rates depend on
	the population and ask how the mass of each orbit constrains the limiting flow.
	
	Let $N$ cells carry the same incidence pattern and phase alphabet.
	The selected supports are the disjoint cell copies of $\mathcal S$.
	For a labelled configuration $(x^1,\ldots,x^N)\in X^N$, set
	\[
	u_N=\frac1N\sum_{j=1}^N\delta_{x^j}\in\mathcal P(X).
	\]
	Here $\mathcal P(X)$ is the simplex of probability vectors on the
	finite set $X$ (not the power set). For each $S$ choose a Lipschitz
	rate $\lambda_S:\mathcal P(X)\to[\ell_S,L_S]$, with $0<\ell_S\le L_S$.
	In cell $j$, a package $S$ updates at rate $\lambda_S(u_N)$, drawing
	$a$ uniformly from $G$ and replacing $x^j$ by $\Delta_S(a)x^j$.
	The multiplier is shared across that package. The empirical rate
	feedback couples cells, although every jump writes only one declared
	carrier. The rate feedback is additional mathematical data, and is
	not inferred from static incidence.
	
	Let $P_S$ be the linear operator on column vectors indexed by $X$
	that averages their translates by $\Delta_S(G)$. Each $P_S$ is an
	orthogonal projection in Euclidean norm: the average of a finite
	group of permutation matrices is self-adjoint and idempotent. Put
	$\Lambda=\sum_S L_S$, let $L_F$ be a Lipschitz constant on the simplex
	for the vector field $F$ below, and write $q_*u$ for the vector of
	orbit masses on the finite coset space $H\backslash X$.
	
	\begin{theorem}[Conservation, population limit and relaxation]
		\label{cg:thm:population}
		\textup{(i)}~For every finite group $G$, the communicating classes of the labelled
		chain are exactly the products of its cell cosets $Hx^j$. On the
		empirical chain they are exactly the fibers of $q_*u_N$. All pathwise
		conserved functions and all real generator-harmonic functions on
		these finite chains factor uniquely through the respective class
		labels. In particular $q_*u_N$ is conserved exactly at every $N$.
		
		\noindent\textup{(ii)}~The simplex ODE
		\begin{equation}\label{cg:eq:ode}
			\dot u=F(u)=\sum_{S\in\mathcal S}\lambda_S(u)(P_S-\mathrm{Id})u
		\end{equation}
		is forward complete. For any initial probability vector $u(0)$ and
		any initial empirical law, its solution satisfies, for every $T\geq0$,
		\begin{equation}\label{cg:eq:limit}
			\Ex\sup_{0\le t\le T}\|u_N(t)-u(t)\|_2
			\le e^{L_F T}\left(\Ex\|u_N(0)-u(0)\|_2+
			2\sqrt{2\Lambda T/N}\right).
		\end{equation}
		The macroscopic orbit masses $q_*u$ are conserved. For every such
		mass vector $w$, there is a unique equilibrium $u^*(w)$ with those
		masses, uniform on each coset with its prescribed mass. Every
		trajectory converges to $u^*(q_*u(0))$. If the orthogonal complement
		of the common fixed space of the $P_S$ is nonzero, let $\gamma>0$ be
		the least eigenvalue there of $\sum_S\ell_S(\mathrm{Id}-P_S)$.
		Then
		\[
		\|u(t)-u^*(w)\|_2\le e^{-\gamma t}\|u(0)-u^*(w)\|_2.
		\]
		If that complement is zero, the ODE is stationary. All continuous
		scalar first integrals of \eqref{cg:eq:ode} are exactly the functions
		$f(q_*u)$ with $f$ continuous on $\mathcal P(H\backslash X)$.
	\end{theorem}
	\begin{proof}
		\textit{(i)}~Each jump stays in its cell coset. Conversely a finite word in the
		package multipliers and their inverses sends any state in a coset to
		any other; inverses are themselves allowed, with strictly positive
		rates. Other cells can be left unchanged along this sequence. This
		proves the labelled class statement. For an empirical configuration
		with a fixed mass vector, distribute its target counts among cells
		with the prescribed cosets and use the same finite-word construction;
		this proves the empirical class statement. Pathwise invariance
		requires equality on every positive-rate edge, hence on each class.
		A generator-harmonic real function attains a maximum on each finite
		class; the nonnegative rates force equality at every outgoing
		neighbor of a maximizer, and irreducibility propagates equality.
		The converse for both notions is immediate.
		
		\noindent\textit{(ii)}~The vector field in \eqref{cg:eq:ode} is Lipschitz on the compact
		simplex. Its coordinate sum vanishes; at a zero coordinate its drift
		is nonnegative. More explicitly it is a sum of nonnegative inflows
		minus a bounded multiple of the coordinate, so solutions retain
		nonnegativity by the usual positive-system argument. One may extend
		the rate functions Lipschitzly using projection onto the simplex and
		solve the associated local ODE; the inward condition gives invariance,
		and boundedness gives global existence. Every jump changes $u_N$ by
		$(\delta_y-\delta_x)/N$ with squared norm at most $2/N^2$. Directly
		summing the jump rates gives drift $F(u_N)$ with no finite-size
		correction. The total event rate is at most $N\Lambda$. The centered
		empirical process has the martingale decomposition
		\[
		u_N(t)=u_N(0)+\int_0^t F(u_N(v))\,dv+M_N(t),
		\qquad \Ex\|M_N(T)\|_2^2\le 2\Lambda T/N.
		\]
		The last bound follows by summing the predictable quadratic variations
		of its coordinates. Doob's $L^2$ inequality for the norm submartingale
		and Cauchy--Schwarz give $\Ex\sup_{t\le T}\|M_N(t)\|_2\le
		2\sqrt{2\Lambda T/N}$. Subtracting the ODE integral equation and
		applying Gronwall proves \eqref{cg:eq:limit}.
		
		The common fixed space of the $P_S$ consists exactly of vectors
		constant on the cosets: being fixed by one averaging projection is
		equivalent to invariance under that diagonal subgroup. All the
		projections preserve orbit sums, so $w=q_*u$ is constant. Let
		$v=u-u^*(w)$. It lies in the orthogonal complement of the common
		fixed space, and $P_Su^*(w)=u^*(w)$. Then
		\[
		\tfrac12\frac d{dt}\|v\|_2^2
		=-\sum_S\lambda_S(u)\|v-P_Sv\|_2^2
		\le-\gamma\|v\|_2^2.
		\]
		The positive lower spectral bound exists by finite dimensionality and
		the common-kernel characterization. This proves exponential
		convergence and equilibrium uniqueness on each mass fiber. If the
		complement is zero all $P_S$ are identities. Any continuous first
		integral equals its value at the limiting equilibrium, which is a
		continuous function of $w$ since $u^*(w)$ is linear in $w$. Conversely
		any such function is conserved. This also proves that the displayed
		quotient of the simplex is complete, not merely one set of conserved
		linear readouts.
	\end{proof}
	The estimates are for a fixed finite architecture and fixed group. They imply no uniform spectral gap for growing groups or support families.
	
	For perfect $G$ there are $|G|^{|I|-|\mathcal A|}$ coset labels. The mass
	simplex has dimension one less. The positive lower rate bound ensures
	communication and contraction within mass fibers in \eqref{cg:eq:ode}. Both
	may fail without it.
	
	\subsubsection{Intersections of package supports and recovery of conserved labels}
	\label{cfc:sec:filtered}
	For perfect $G$ the lower central series is constant. For general $G$ the
	order of each support intersection matters. Keep \eqref{cg:eq:group} and the
	population assumptions of Theorem~\ref{cg:thm:population}. Unlike the
	conserved homomorphic quotient of Paper III~\cite{MaDynamical}, the orbits
	$Hx$ need not form a group.
	
	Write $S_1,\ldots,S_m$ for the supports and $U_T=\bigcap_{j\in T}S_j$ for
	$\varnothing\ne T\subseteq[m]$. Empty supports give trivial multipliers. Put
	$\gamma_1G=G$ and $\gamma_{k+1}G=[\gamma_kG,G]$, so
	$[\gamma_iG,\gamma_jG]\leq\gamma_{i+j}G$. On Boolean patterns $U_T$
	specifies an upper face whose multipliers fix the empty-pattern coordinate.
	We adapt the collection argument of Green and Tao~\cite[Definition~6.3,
	Lemma~6.4 and Eq.~(6.1)]{GreenTao2012} to finite groups, restrict to realized
	patterns and copy each coordinate over its incidence atom.
	
	\begin{theorem}[Support formula for the lower central series]
		\label{cfc:thm:collect}
		For any finite group and covering support family, the update subgroup is the ordered set product
		\begin{equation}\label{cfc:eq:collect}
			H=\prod_{\varnothing\ne T\subseteq[m]}\Delta_{U_T}(\gamma_{|T|}G),
		\end{equation}
		where factors are ordered by nondecreasing $|T|$, with any fixed order among ties. If $G$ has nilpotency class $c$, factors of order $|T|>c$ are trivial. Let $\mathcal A$ be the set of incidence atoms. In particular $H$ is the image of the full nonempty Boolean-pattern update group on $2^m-1$ coordinates under restriction to the patterns that actually occur, followed by copying each coordinate over its atom.
		
		In the full-pattern case (every nonempty pattern occurs), the collecting coefficients $a_T\in\gamma_{|T|}G$ are unique after choosing the order. Consequently
		\begin{equation*}
			|H|=\prod_{k=1}^m|\gamma_kG|^{\binom mk},\qquad
			|H\backslash G^I|=\frac{|G|^{|I|}}{\prod_{k=1}^m|\gamma_kG|^{\binom mk}}.
		\end{equation*}
		For the special case with one coordinate per pattern, a prescribed multiplier tuple $(x_R)_{\varnothing\ne R\subseteq[m]}$ belongs to $H$ precisely when the recursively computed elements
		\[
		a_R=\left(\prod_{\varnothing\ne T\subsetneq R}a_T\right)^{-1}x_R
		\]
		lie in $\gamma_{|R|}G$ for every $R$, where the product uses the same collecting order. Thus the lower central series gives an exact hierarchy of constraints, not merely a bound on the number of conserved values.
	\end{theorem}
	\begin{proof}
		For every $T$ the subgroup $\Delta_{U_T}(\gamma_{|T|}G)$ lies in $H$. This is immediate for singletons; for larger $T$, choose $j\in T$, use the induction hypothesis on $T\setminus\{j\}$ and the identity
		\[
		[\Delta_U(a),\Delta_V(b)]=\Delta_{U\cap V}([a,b]).
		\]
		The commutators of $\gamma_{|T|-1}G$ with $G$ generate $\gamma_{|T|}G$, proving the assertion. Denote the factors in \eqref{cfc:eq:collect} by $H_T$. Their pairwise commutators lie in $H_{T\cup T'}$, since $|T\cup T'|\leq|T|+|T'|$. For distinct factors in the collecting order, the union factor occurs no earlier than the later one (and strictly later unless the union is that later set). Hence every factor normalizes the group generated by the later factors. Descending induction shows that their ordered product is a subgroup: the last factor is a group, and adjoining a factor that normalizes the later product preserves the subgroup property. This product contains all original update subgroups and lies in $H$, giving equality.
		
		On the Boolean pattern set, support $S_j$ consists of patterns containing $j$. Each factor $H_T$ has value $a_T$ precisely on patterns containing $T$. Restriction to the observed patterns maps original generators to original generators, and copying on repeated patterns gives exactly the original subgroup. In the full-pattern case the coordinate at $R$ reads the ordered product of $a_T$ over $T\subseteq R$, with $a_R$ last. Increasing cardinality therefore determines every $a_R$ uniquely from the tuple. All allowed choices occur by the product formula, proving the count and the recursive membership test. Repeated patterns do not change the order of the update subgroup and do change the ambient order $|G|^{|I|}$ as stated.
	\end{proof}
	
	\paragraph{A two-order incidence invariant for class-two exponent-$p$ dynamics.}
	Projection in Theorem~\ref{cfc:thm:collect} may identify coefficients. For
	odd prime $p$, let $V_0,Z$ be finite-dimensional over $k=\mathbb F_p$ and
	$\beta:V_0\times V_0\to Z$ alternating bilinear. Take
	\[
	G=V_0\oplus Z,\qquad (v,z)(w,t)=(v+w,z+t+\tfrac12\beta(v,w)).
	\]
	Then $D_0=\operatorname{span}_k\beta(V_0,V_0)\leq Z$ is the commutator
	subgroup. This presentation includes nonsplit Heisenberg groups. In $k^I$
	put
	\begin{equation*}
		W=\operatorname{span}\{\mathbf 1_{S_j}:1\leq j\leq m\},\qquad
		W_2=\operatorname{span}\{uv:u,v\in W\},\qquad r_i=\dim W_i,
	\end{equation*}
	where products are pointwise and $W_1=W$. In particular $W\leq W_2$, since support indicators are idempotent. Put $v=\dim V_0$, $z=\dim Z$, $d=\dim D_0$, and $a=|\mathcal A|$.
	
	\begin{theorem}[Two incidence ranks determine orbit counts]
		\label{cfc:thm:ranks}
		In the displayed group coordinates, the update subgroup is the linear subspace
		\begin{equation}\label{cfc:eq:subspace}
			H=(W\otimes V_0)\oplus\big((W\otimes Z)+(W_2\otimes D_0)\big).
		\end{equation}
		Consequently the number of conserved microscopic labels is
		\begin{equation}\label{cfc:eq:rankcount}
			|H\backslash G^I|=p^{(v+z-d)(|I|-r_1)+d(|I|-r_2)}.
		\end{equation}
		The discrepancy in the exponent relative to the atom-only formula $|G|^{|I|-a}$ is
		\[
		(v+z-d)(a-r_1)+d(a-r_2).
		\]
		For nontrivial $G$, the atom-only classification is exact if and only if $r_1=a$. If a support is replaced by disjoint supports covering it (with other supports unchanged), the resulting $W'_i$ contain $W_i$. Writing $H'$ for the new update subgroup, the exact index is
		\[
		[H':H]=p^{(v+z-d)(r'_1-r_1)+d(r'_2-r_2)}.
		\]
		Under the positive empirical-rate assumptions of Theorem~\ref{cg:thm:population}, the complete macroscopic conserved-mass simplex has dimension $|H\backslash G^I|-1$ with the cardinality in \eqref{cfc:eq:rankcount}, and each of its mass fibers has the unique exponentially attracting equilibrium established there.
	\end{theorem}
	\begin{proof}
		All coordinatewise products and commutators are taken in the displayed group. A subgroup of this exponent-$p$ group is a $k$-linear subspace in these coordinates: powers give scalar multiples, commutators give $(0,\beta(v,w))$, and multiplication followed by subtracting one half of the central commutator gives vector addition. Thus the subgroup generated by the original multipliers contains $W\otimes V_0$ and $W\otimes Z$. The commutator identity gives the central span of all $\mathbf 1_{S_i}\mathbf 1_{S_j}\otimes\beta(v_0,w_0)$, which is $W_2\otimes D_0$ by bilinearity and the definition of $D_0$. Conversely the right side of \eqref{cfc:eq:subspace} contains the generators and is closed under sums, inverses and the group law, since the bracket of primary vectors with coefficients in $W$ has coefficients in $W_2$ and lies in $D_0$. This proves equality. Choosing a complement to $D_0$ in $Z$ gives dimension $(v+z-d)r_1+dr_2$, which proves the quotient formula. Both $W_i$ are contained in the space of functions constant on incidence atoms, of dimension $a$. Since $v+z-d>0$ for a nontrivial such group (if $v=0$, then $d=0$), the discrepancy vanishes exactly when $r_1=a$; that equality also forces $r_2=a$. For a split support the old indicator is the sum of the new indicators and the old generator is the product of the new diagonal generators for the same multiplier. Thus $W_i\leq W'_i$ and $H\leq H'$, proving the index formula. The population theorem applies to all finite groups, so substituting the exact coset count gives the final assertion without changing the limiting differential equation or its hypotheses.
	\end{proof}
	
	\begin{example}[The second rank matters]
		\label{cfc:ex:rank}
		Use four supports and eight distinct incidence patterns. In the first architecture take all seven nonempty subsets of $\{1,2,3\}$, together with $\{4\}$. In the second take the four singleton patterns and the four pair patterns $12,13,23,14$. Support $j$ is the set of patterns containing $j$. Both architectures have eight singleton atoms and $r_1=4$ over every $k=\mathbb F_p$. In the first, the degree-one and square-free degree-two monomials on the first three labels give a six-dimensional span on the seven patterns: their values on singleton and pair patterns prove independence, and these six monomials are all of them. The fourth indicator adds one independent dimension, so $r_2=7$. In the second, evaluating first on the four singleton patterns and then on the four pair patterns gives a triangular evaluation matrix for the four degree-one and corresponding four degree-two monomials, proving $r_2=8$. For the Heisenberg group ($v=2,z=d=1$), the two conserved-label counts are $p^9$ and $p^8$, respectively. Thus even the pair consisting of incidence atoms and first incidence rank does not determine the collective conservation quotient size. The second-order product space records the commutator-enabled interactions.
	\end{example}
	
	\paragraph{Exact recovery of conserved labels from local quotient readouts.}
	The same model gives a direct link to intrinsic recovery ranks in Paper III. For a chart $U\subseteq I$, project the native state and the update subgroup onto $G^U$. Its local conserved phase readout is
	\[
	q_U(x)=(\operatorname{pr}_U H)\operatorname{pr}_U x.
	\]
	It is a well-defined function of $Hx$ and is invariant under the actual global updates. For a subspace $W'\leq k^I$ and a family of charts $\mathcal U$, put
	\[
	W'_{\mathcal U}=\{w\in k^I:\operatorname{pr}_U w\in\operatorname{pr}_U W'\text{ for every }U\in\mathcal U\}.
	\]
	Write $(W')^\perp$ for the dual under the standard coordinate pairing, and $k^U\subseteq k^I$ for coordinate vectors supported in $U$.
	
	\begin{corollary}[Recovery and ambiguity from local charts]
		\label{cfc:cor:local}
		For the class-two model, every attained family of chart conserved
		readouts has exactly $p^\eta$ global conserved labels extending it,
		where
		\begin{equation}\label{cfc:eq:ambiguity}
			\eta=(v+z-d)(\dim W_{\mathcal U}-r_1)
			+d(\dim (W_2)_{\mathcal U}-r_2).
		\end{equation}
		The local readouts determine the global label if and only if $\eta=0$.
		Equivalently, for each of the coefficient spaces $W'=W,W_2$ with
		positive weight $v+z-d,d$ respectively, one has
		\begin{equation}\label{cfc:eq:dual}
			(W')^\perp=\sum_{U\in\mathcal U}((W')^\perp\cap k^U).
		\end{equation}
		When all subsets of at most $k_0$ coordinates may be read, the least
		required $k_0$ is the maximum, over the positively weighted spaces, of
		the least support size needed for dual codewords to span
		$(W')^\perp$. On the complete macroscopic conserved-mass simplex these
		local mass pushforwards need not jointly determine the global mass
		vector.
	\end{corollary}
	\begin{proof}
		The group law $(v,z)(w,t)=(v+w,z+t+\frac12\beta(v,w))$ is the BCH law
		$\exp(x)\exp(y)=\exp(x+y+\frac12[x,y])$ of the Lie algebra
		$\mathfrak g=V_0\oplus Z$ with bracket $[(v,z),(w,t)]=(0,\beta(v,w))$.
		This algebra has class at most $2<p$ and $\mathfrak g_2=D_0$, so
		$d_1=v+z-d$ and $d_2=d$, while the spaces $W_1,W_2$ of
		Section~\ref{hoc:sec:filtered} are $W$ and $W_2$.
		Theorem~\ref{hoc:thm:profile}\textup{(ii)} gives the count, the dual
		criterion and the arity statement. For the last assertion take a
		Heisenberg phase group, one support $\{1,2,3\}$ and the two charts
		$\{1,2\},\{1,3\}$. Then $H$ is diagonal. Every orbit has a
		unique representative $(1,a,b)$, with chart labels identified with
		$a$ and $b$. Fix $g\ne1$. One mass vector gives equal mass to
		$(a,b)=(1,1),(g,g)$, and another gives equal mass to all four
		pairs in $\{1,g\}^2$. Both chart marginals are uniform on
		$\{1,g\}$, although the mass vectors differ. The joint chart
		label in this example recovers the entire orbit.
	\end{proof}
	
	In the Heisenberg model with patterns $1,2,12$, $W=\{(a,b,a+b):a,b\in k\}$
	and $W_2=k^3$. The $p^2$ labels are invisible on proper charts since every
	proper projection of $W$ is full. The dual generator $(1,1,-1)$ gives arity
	three. For $m\ge2$ singleton patterns and the full pattern, $W$ is the graph
	of the sum and $W_2=k^{m+1}$ since a pair product isolates the last
	coordinate. Thus the same $p^2$ labels have unbounded recovery arity $m+1$.
	
	The rank separation distinguishes conserved labels. With rates bounded
	below, the coset masses exhaust the continuous first integrals on the
	population simplex. Symmetry breaking requires a further mechanism.
	
	\subsubsection{Higher-order conservation in nilpotent groups}
	\label{hoc:sec:filtered}
	Keeping the updates of Section~\ref{cg:sec:group-collective}, we extend the
	two incidence spaces of Section~\ref{cfc:sec:filtered} to all orders,
	allowing missing patterns. In nilpotence class below the characteristic, the
	Lazard correspondence~\cite{CicaloEtAl2012} identifies Lie subalgebras
	with Baker--Campbell--Hausdorff (BCH) subgroups and respects projections. The dimension formulas use the
	field specified below.
	
	Let $k=\mathbb F_p$ and let $\mathfrak g$ be a finite-dimensional
	nilpotent Lie algebra of class $c<p$; put $G=\exp(\mathfrak g)$ with its
	finite BCH group law. Denote its lower central series by
	$\mathfrak g_1=\mathfrak g$, $\mathfrak g_{j+1}=[\mathfrak g_j,\mathfrak g]$,
	$\mathfrak g_{c+1}=0$. Let $I$ be the coordinate labels, $S_1,\ldots,S_m$
	the covering package supports, $W_1=\operatorname{span}_k\{1_{S_i}\}$
	and, for $1\le j\le c$, let $W_j$ be the span of all pointwise products
	of $j$ elements of $W_1$. The indicator generators are idempotent, so
	$W_j\le W_{j+1}$; equivalently $W_j$ is the span of indicators of intersections of between
	one and $j$ supports (the intersection, if empty, contributes
	the zero indicator). Put $r_j=\dim W_j$ and $d_j=\dim(\mathfrak g_j/\mathfrak g_{j+1})$.
	
	\begin{theorem}[Orbit counts and chart ambiguity]
		\label{hoc:thm:profile}
		Let $k=\mathbb F_p$, let $\mathfrak g$ be a nilpotent Lie algebra over
		$k$ of class $c<p$ with $G=\exp(\mathfrak g)$ under its BCH law, and
		let $S_1,\ldots,S_m$ be supports covering the coordinate set $I$.
		Define $W_j$, $r_j$ and $d_j$ as above.\par
		\noindent
		\textup{(i)}~The native update group $H=\langle\Delta_{S_i}(G):1\le i\le m\rangle$
		satisfies the intrinsic filtered Lie-algebra identity
		\begin{equation*}
			\log H=\sum_{j=1}^c W_j\otimes\mathfrak g_j\le k^I\otimes\mathfrak g.
		\end{equation*}
		Consequently its conserved-label count is
		\begin{equation}\label{hoc:eq:count}
			\boxed{|H\backslash G^I|=p^{\sum_{j=1}^c d_j(|I|-r_j)}}.
		\end{equation}
		The right side is invariant under marked support and group isomorphisms.
		If each of a collection of supports is split into disjoint smaller
		supports, with the old remaining supports retained, the new spaces $W'_j$
		contain the old ones. The update group increases to $H'$, and the exact
		index is $[H':H]=p^{\sum_j d_j(r'_j-r_j)}$.
		
		\noindent\textup{(ii)}~For coordinate chart readouts $q_U(x)=(\operatorname{pr}_U H)\operatorname{pr}_U x$
		and a family $\mathcal U$ of such charts, define
		\[
		(W_j)_{\mathcal U}=\{w\in k^I: \operatorname{pr}_Uw\in
		\operatorname{pr}_UW_j\text{ for every }U\in\mathcal U\}.
		\]
		Every attained family of local conserved labels has exactly $p^\eta$
		global conserved labels extending it, with
		\begin{equation}\label{hoc:eq:ambiguity}
			\eta=\sum_{j=1}^c d_j(\dim (W_j)_{\mathcal U}-r_j).
		\end{equation}
		In particular it determines the global label exactly when, for every
		$j$ with $d_j>0$,
		\begin{equation}\label{hoc:eq:dual}
			W_j^\perp=\sum_{U\in\mathcal U}(W_j^\perp\cap k^U).
		\end{equation}
		Here $k^U$ is embedded by zero extension. If every subset of at most
		$h$ coordinates may be observed, the minimum required $h$ is the
		maximum, over the positive $d_j$, of the least support bound for
		spanning $W_j^\perp$ by its codewords. The bound for the zero dual
		and the maximum over an empty family are both taken as zero.
	\end{theorem}
	\begin{proof}
		\textit{(i)}~We use the finite BCH law in class $c<p$ \cite{CicaloEtAl2012}.
		For the generation argument write
		$L=\sum_{a=1}^c W_a\otimes\mathfrak g_a$ and
		$F^j=\sum_{a=j}^c W_a\otimes\mathfrak g_a$, with $F^{c+1}=0$.
		Pointwise multiplication gives $[F^i,F^j]\subset F^{i+j}$ by
		$[u\otimes x,v\otimes y]=uv\otimes[x,y]$, interpreting the right
		filtration as zero beyond $c$. Hence $\exp L$ is a subgroup by the
		finite BCH formula and contains all the simultaneous multipliers.
		Moreover $\exp F^j/\exp F^{j+1}$ is additive in logarithmic coordinates,
		with scalar multiples over the prime field realized by integer powers.
		
		For the reverse inclusion, use group commutators with convention
		$aba^{-1}b^{-1}$. The logarithm of a left-nested commutator of $j$
		support multipliers, modulo $F^{j+1}$, is
		\[
		(1_{S_{i_1}}\cdots 1_{S_{i_j}})\otimes
		[\cdots[[x_1,x_2],x_3],\ldots,x_j].
		\]
		For $j=1$ this means the generator itself. Induction follows by
		collecting the first nonzero commutator term in BCH, since terms of
		higher bracket length lie in $F^{j+1}$. The indices, with repetition,
		and the $x_l$ can be chosen independently. The products span $W_j$,
		and the brackets span $\mathfrak g_j$ by its recursive definition.
		Thus $H\cap\exp F^j$ maps onto the full additive quotient at each
		level. Starting at $F^{c+1}=0$ and lifting one level at a time proves
		$H=\exp L$. This also covers the abelian case. No splitting of the
		lower central series as Lie algebras is required.
		
		Choose vector complements $V_j$ of $\mathfrak g_{j+1}$ in
		$\mathfrak g_j$. Then the sum is the direct sum $\bigoplus_j W_j\otimes V_j$,
		because $W_i\le W_j$ for $i\le j$. Its dimension is $\sum_j d_j r_j$;
		the BCH exponential is a bijection, proving \eqref{hoc:eq:count}.
		The formula is independent of the chosen complements. Splitting supports
		expresses each old indicator as a sum of the new ones, so all coefficient
		spaces increase. Alternatively the old simultaneous multiplier is the
		product of the new multipliers with the same group element. The order
		ratio gives the asserted index.
		
		\noindent\textit{(ii)}~Put $K_U=\operatorname{pr}_U^{-1}(\operatorname{pr}_U H)$ and
		$K=\bigcap_{U\in\mathcal U}K_U$. Equality of the local readouts of $x,y$
		is exactly $yx^{-1}\in K$. Thus each attained joint readout has
		$[K:H]$ conserved labels, since the fiber through $x$ is $Kx$
		and the orbits within it are $Hkx$ for $k\in K$. Normality of $H$
		plays no role. The BCH product is evaluated coordinatewise, so
		$\log(\operatorname{pr}_U H)=\operatorname{pr}_U L$ even for
		overlapping charts. Expand independently in a fixed basis of each
		$V_j$. Each coefficient must restrict into $\operatorname{pr}_UW_j$
		on every chart, and these are all the conditions. Thus
		$\log K=\bigoplus_j(W_j)_{\mathcal U}\otimes V_j$. Subtracting dimensions proves
		\eqref{hoc:eq:ambiguity}. Under the standard coordinate pairing, a
		vector passes the $U$ test exactly when it annihilates
		$W_j^\perp\cap k^U$. Therefore $(W_j)_{\mathcal U}$ is the annihilator of
		the sum on the right of \eqref{hoc:eq:dual}. All dimension defects are
		nonnegative; equality is precisely the stated dual generation for
		positive weights. Taking all charts of size at most $h$ gives the final
		assertion.
	\end{proof}
	\begin{remark}[Globalization in the terms of Section~\ref{sec:prediction-inference}]
		\label{rem:profile-globalization}
		Take $\mathcal C=H\backslash G^I$ to be the set of conserved
		labels, with target $B$ the identity on $\mathcal C$.
		The chart readouts $q_U$ form a restriction system on this set
		(Definition~\ref{def:compatibility}). For $U'\subseteq U$ the readout
		$q_{U'}$ is a function of $q_U$, because
		$\operatorname{pr}_{U'}\operatorname{pr}_UH=\operatorname{pr}_{U'}H$.
		Part~\textup{(ii)} of Theorem~\ref{hoc:thm:profile} says that every
		realizable atlas has a realization fiber of the same size $p^\eta$. The
		atlas recovers the label, that is, its fiber is rigid, exactly when
		$\eta=0$. When all charts of at most $h$ coordinates are read, the least
		admissible $h$ is the collective order of the global label
		(Definition~\ref{def:collective-irreducible}). In the two examples
		after Corollary~\ref{cfc:cor:local} the order equals $|I|$, so the
		label is collectively irreducible, and the second example shows that
		the order is unbounded.
		
		Compatibility does not imply realizability in this class, so universal
		globalization fails in general. Take $c=1$, $\mathfrak g=k$,
		$I=\{1,2,3\}$, the single support $S_1=I$, and the three charts of two
		coordinates. Then $H$ is the diagonal, $q_{\{i,j\}}(x)$ is the
		difference $x_i-x_j$, and every one-point projection of $H$ is all of
		$G$, so every atlas $(s_{12},s_{23},s_{13})$ is compatible. It is
		realizable only if $s_{12}+s_{23}=s_{13}$. Here the local objects are coset labels. The same three-chart
		cover occurs in Example~\ref{ex:restriction-systems}\textup{(ii)},
		where the local objects are supports.
	\end{remark}
	
	Recovery in Corollary~\ref{cfc:cor:local} uses attained joint cell readouts.
	Separate marginals need not determine their joint law. By projection and
	intersection duality~\cite{Forney2014} (Sections~3.3--3.4 of
	arXiv:1306.6264v2), arity measures
	the support needed to \emph{span} the dual. Minimum weight alone is
	insufficient. Layers of weight zero impose no constraint.
	
	\begin{corollary}[Every incidence order can matter]
		\label{hoc:cor:sharp}
		For every integer $h\ge2$ and prime $p>h$, there are two covering support
		architectures with the same number of supports, the same number of
		singleton incidence atoms, and equal $r_1,\ldots,r_{h-1}$, but distinct
		$r_h$. For a fixed nilpotent phase Lie algebra of class $h$ the two
		conserved-label counts have ratio $p^{d_h}$.
	\end{corollary}
	\begin{proof}
		Use $m=h+2$ support labels. Put $B=\{1,\ldots,h+1\}$ and
		$C=\{1,\ldots,h-1,h+2\}$. Define a common family $\mathcal F_0$ of
		incidence patterns consisting of all nonempty proper subsets of $B$ and
		all nonempty proper subsets of $C$. Add the pattern $B$ for the first
		architecture and the pattern $C$ for the second. Each resulting family
		$\mathcal F$ is closed under taking nonempty subsets. Its coordinate
		labels are precisely its distinct nonempty patterns; support $i$ is the
		set of patterns containing $i$. All support labels occur and every
		coordinate is covered. The number of coordinates is the same, and its
		incidence atoms are singletons. The square-free monomial with label
		$T$ has evaluation $1$ at a pattern $P$ exactly when $T\subseteq P$.
		If $T\notin\mathcal F$ it evaluates to zero. For $T\in\mathcal F$,
		these evaluations are independent: the full matrix indexed by $T,P$
		is triangular with diagonal ones in an inclusion-compatible ordering.
		Thus $r_j=\#\{P\in\mathcal F:|P|\le j\}$ over every field. The two
		ranks agree through $h-1$, while at order $h$ the second exceeds the
		first by one. Formula \eqref{hoc:eq:count} gives the ratio: the first architecture has $p^{d_h}$ times as many conserved labels as the second. Such a phase
		Lie algebra exists for every $h$, for example the strictly upper
		triangular $(h+1)$-by-$(h+1)$ matrices over $\mathbb F_p$ under commutator,
		with class $h$ and $d_h=1$. This includes genuinely nonabelian groups.
	\end{proof}
	
	\par\smallskip\noindent\emph{Incidence and filtration.}
	For $\Psi(t)=\sum_i t_i1_{S_i}$ and $1\le j\le c$,
	\[
	W_j=\operatorname{span}_{\mathbb F_p}
	\{\Psi(t)^{\odot j}:t\in\mathbb F_p^m\},
	\]
	where the power is coordinatewise. Expansion gives one inclusion.
	Conversely, summing $(-1)^{j-|D|}(\sum_{i\in D}w_i)^{\odot j}$
	over $D\subseteq\{1,\ldots,j\}$ gives $j!\,w_1\cdots w_j$ for
	$w_i\in W_1$, and $j!$ is invertible. Compare the real power spaces
	for linear forms discussed by Kuca~\cite{Kuca2021}
	(Section~7, Eq.~(28) of arXiv:2001.05220)
	and the filtered cube groups in~\cite[Section~6]{GreenTao2012}.
	Indicator idempotence gives nesting here. The ranks must be computed
	over $\mathbb F_p$. Theorem~\ref{hoc:thm:profile} uses these spaces
	for generation by the specified carriers and for reconstruction
	from chart projections.
	
	Local recovery depends on the coefficient spaces themselves. Their ranks
	suffice for the conserved-mass simplex, of dimension $p^{\sum_j
		d_j(|I|-r_j)}-1$ by Theorem~\ref{cg:thm:population} under its positive-rate
	hypotheses in the stated Lazard range.
	
	\begin{corollary}[Complexity of conserved chart observations]
		\label{cor:incidencecomplex}
		Use the native nilpotent-group carrier cell of
		Theorem~\ref{hoc:thm:profile}, with $k=\mathbb F_p$, phase group
		$G=\exp(\mathfrak g)$ of class $c<p$, update subgroup $H\le G^I$,
		incidence spaces $W_j$ and layer dimensions $d_j$ as defined there.
		Let $\mathcal U$ be a finite family of admitted coordinate charts.
		Use as experiments the native left multiplications (or mixtures of
		these with state-independent probabilities and retained selection
		marks), together with non-destructive queries of the local conserved
		label
		\[
		q_U(x)=(\operatorname{pr}_U H)\operatorname{pr}_U x,
		\qquad U\in\mathcal U.
		\]
		Each query returns the indicated label and leaves the cell unchanged.
		There are no other retained state observations or state-dependent
		selection probabilities in this contract; the base readout can be
		constant. Declare these chart queries admissible. Put
		\[
		R_{\mathcal U}=\sum_{j=1}^c d_j
		(|I|-\dim(W_j)_{\mathcal U}),\qquad
		M_{\mathcal U}=p^{R_{\mathcal U}},
		\]
		where $(W_j)_{\mathcal U}$ is the space in
		Theorem~\ref{hoc:thm:profile} (for no chart tests it is $k^I$).
		Then the local predictive dimension, number of predictive classes and
		canonical autonomous quotient cardinality are all $M_{\mathcal U}$.
		They equal the complete conserved-label count precisely when the dual
		recovery conditions of that theorem hold. For $n$ independent such cells
		these three complexities are all $M_{\mathcal U}^n$ in the labelled
		contract and all $\binom{n+M_{\mathcal U}-1}{M_{\mathcal U}-1}$ in the
		anonymous contract with the compound probe of
		Theorem~\ref{thm:tensor}.
		
		In particular, apply the equal-lower-order-rank constructions of
		Corollary~\ref{hoc:cor:sharp} for any $h\ge2$ and a fixed class-$h$
		phase Lie algebra with $d_h>0$. When the complete conserved label is
		queried in each cell (or recovered by a family satisfying the dual
		conditions), the ratio of the labelled predictive dimensions of the
		two $n$-cell families is $p^{nd_h}$, in the orientation of that
		corollary. The growth rates differ for the same conserved-information target. Whether the
		pairwise co-incidence matrices agree is a separate question. For anonymity the two dimension growth powers are
		$M_1-1$ and $M_2-1$, where $M_1=p^{d_h}M_2$ are the complete cell label
		counts. The comparison is per $n$ cells, or per $N=n|I|$ persistent
		units with the same $|I|$ in the two architectures.
	\end{corollary}
	\begin{proof}
		As in the proof of Theorem~\ref{hoc:thm:profile}, equality of all chart
		labels is precisely equality of the orbits $Kx$ for
		$K=\bigcap_{U\in\mathcal U}\operatorname{pr}_U^{-1}(\operatorname{pr}_U H)$.
		The number of attained tuples is $|K\backslash G^I|=M_{\mathcal U}$:
		each tuple has $p^\eta$ complete conserved labels above it, where
		$\eta=\sum_j d_j(\dim(W_j)_{\mathcal U}-r_j)$, and the complete label
		count is \eqref{hoc:eq:count}. The dual condition is exactly $\eta=0$.
		Every native multiplication by an element of $H$ leaves every chart
		label unchanged. Its selection mark distribution is independent of
		the fine state by hypothesis. Querying all charts sequentially reveals
		the joint conserved tuple; the corresponding transcript indicator
		functions are the indicators of its distinct fibers. All other
		word probabilities are functions of that tuple, so these indicators
		span the complete predictive space. The tuple partition is also
		instrument-admissible, as queries and updates leave the tuple fixed and
		the outcome law is determined by it. No coarser partition preserves
		all query transcripts. This proves the three equal local complexities.
		Apply Theorem~\ref{thm:tensor} to the finite native library and
		the chart queries. A word basis for the compound probe consists
		of $\one$ and all but one of the tuple indicators. Even if all
		state-independent mixtures are allowed, adding them leaves the
		result unchanged. Each new marked kernel is a scalar multiple
		or a sum of the original kernels, and in the anonymous experiment
		the outcome law still depends only on the tuple histogram.
		The ratio now follows from Corollary~\ref{hoc:cor:sharp}. State-
		dependent channel probabilities or additional state readouts could
		refine the predictive classes; they are expressly not included.
	\end{proof}
	
	\subsubsection{Averaging, biased updates and symmetry breaking}
	\label{hoc:sec:breaking}
	To obtain order we specify a reinforcing multiplier within each
	coset. The binary nonlinear voter model is an antecedent~\cite{CastellanoEtAl2009}.
	The conditional equation \eqref{hoc:eq:ode} is the annealed
	multistate voter equation~\cite{NowakEtAl2021}. In
	\cite[Eqs.~(7) and~(16)]{NowakEtAl2021} take two draws, $s$ states,
	noise probability $\mu/(\mu+a)$ and time multiplier $\mu+a$.
	The lower spinodal $1/(s+1)$ gives $\mu_c=a/s$. Here $s=q$,
	and in \eqref{ccc:eq:conditional} below $s=m$, $a=a_0$.
	The package calculation determines which states compete and the
	mass available to them.
	
	\begin{proposition}[Symmetric averaging excludes stable nonuniform attractors]
		\label{hoc:prop:nogo}
		In the setting of \eqref{cg:eq:ode}, allow the Lipschitz rates
		$\lambda_S$ to be merely nonnegative and bounded. Let $w=q_*u$, using the
		cosets of the group generated by all prescribed supports, and let
		$u^*(w)$ be uniform within each such coset with its prescribed mass.
		The orbit masses remain conserved. On this mass fiber, $u^*(w)$ is an
		equilibrium and Lyapunov stable, and every equilibrium $v$ satisfies
		$P_Sv=v$ for each $S$ with $\lambda_S(v)>0$. No nonuniform equilibrium
		$v\ne u^*(w)$ is locally asymptotically stable relative to the whole mass
		fiber, even when some rates vanish.
	\end{proposition}
	\begin{proof}
		The same simplex invariance and orbit-mass identities apply without the
		strict lower bound. Every $P_S$ fixes $u^*(w)$. Orthogonal projection gives
		\[
		\tfrac12\tfrac d{dt}\|u-u^*(w)\|_2^2
		=-\sum_S\lambda_S(u)\|u-P_Su\|_2^2\le0.
		\]
		This proves stability of $u^*(w)$ and the necessary equilibrium condition;
		that condition also implies the vector field vanishes. If $v\ne u^*(w)$,
		points $(1-\epsilon)v+\epsilon u^*(w)$ on the same simplex fiber are
		arbitrarily close to $v$ and have strictly smaller distance from $u^*(w)$.
		Their distance cannot increase, so they cannot converge to $v$. This
		excludes asymptotic stability relative to the whole fiber, but not
		additional stationary sets or stability relative to a smaller invariant
		face. It also makes no assertion about the communicating classes of the
		degenerate finite chain.
	\end{proof}
	
	\paragraph{A native target-biased update law.}
	For an explicit contrasting model take one shared support $S=I$, a finite
	nonabelian phase group $G$ of order $q\ge3$, and $X=G^I$.
	Here $H=\Delta_I(G)$, the coset labels $C\in H\backslash X$ have size $q$,
	and all relative group elements within a cell are conserved by the
	multipliers. For $N$ labelled cells let $u_N$ be their empirical law.
	For a cell currently in $x\in C$, prescribe a jump to $y\in C$ at rate
	\begin{equation*}
		\mu/q+\lambda u_N(y)^2,\qquad \mu\ge0,\quad\lambda>0.
	\end{equation*}
	This is a single shared package update: there is a unique $a\in G$ with
	$y=\Delta_I(a)x$. Self events may be omitted. The second term models two
	independently sampled cells in the same target state; it vanishes when
	that target has zero population. The law is equivariant under simultaneous
	left $H$-translation of all cells, and in fact under permutations of the
	states within each coset. Its stronger symmetry is explicit, not inferred
	from nonabelian multiplication. Unlike the original averaging law, rates
	here depend on the target multiplier as well as the empirical state.
	
	\begin{theorem}[Conserved masses and ordered-state stability]
		\label{hoc:thm:breaking}
		The microscopic coset masses $w_C=q_*u_N(C)$ (with $q_*$ denoting the
		coset pushforward, not the group order) are exactly conserved. The
		macroscopic equation on a coset of positive mass $w$ in conditional
		coordinates $p_i=u_i/w$ is
		\begin{equation}\label{hoc:eq:ode}
			\dot p_i=\mu(1/q-p_i)+a\left(p_i^2-p_i\sum_jp_j^2\right),
			\qquad a=\lambda w^2>0.
		\end{equation}
		It has the following properties for $q>2$.
		\begin{enumerate}[label=\textup{(\roman*)}]
			\item The uniform equilibrium has tangent eigenvalue $a/q-\mu$.
			It is exponentially stable for $\mu>a/q$, unstable for $\mu<a/q$,
			and is also unstable at equality.
			\item Set $\mu_{\rm sn}=a q/[4(q-1)]$. For $0<\mu<\mu_{\rm sn}$
			there are exactly $q$ asymptotically stable nonuniform equilibria,
			obtained by choosing one ordered state with probability
			\begin{equation}\label{hoc:eq:ordered}
				x_+=\frac{1+\sqrt{1-4(q-1)\mu/(aq)}}2,
				\qquad y=\frac{1-x_+}{q-1}
			\end{equation}
			and assigning probability $y$ to every other state. No nonuniform
			equilibrium is asymptotically stable for $\mu\ge\mu_{\rm sn}$.
			For $\mu\in(a/q,\mu_{\rm sn})$ the uniform and these $q$ ordered
			attractors coexist. At $\mu=0$ the $q$ pure states are asymptotically
			stable, and microscopic consensus on any one state in each occupied
			coset is absorbing.
			\item Every macroscopic trajectory converges to a single equilibrium,
			including at the two thresholds and at $\mu=0$. Every continuous
			scalar first integral on the entire simplex has the form $f(q_*u)$,
			where $f$ is continuous on the mass simplex. Thus the complete
			continuous conservation quotient does not change across the stability
			transition, despite the nonuniform attracting states.
			\item Let $L_F$ be a Lipschitz constant of the resulting full-simplex
			vector field. For every $T\ge0$ the finite population satisfies
			\[
			\mathbb E\sup_{0\le t\le T}\|u_N(t)-u(t)\|_2
			\le e^{L_F T}\left(\mathbb E\|u_N(0)-u(0)\|_2+
			2\sqrt{2(\mu+\lambda)T/N}\right).
			\]
			For $\mu>0$ the labelled chain is irreducible on the prescribed
			product of cell cosets; the empirical chain is irreducible on each
			attained mass fiber. Macroscopic symmetry breaking thus refers to several symmetry-related
			attracting equilibria of the limiting ODE. It is compatible with the finite-$N$
			irreducibility just proved for $\mu>0$.
		\end{enumerate}
	\end{theorem}
	\begin{proof}
		Each jump stays within its coset. In the empirical drift the inflow
		at $i$ is $w(\mu/q+\lambda u_i^2)$, and the total outflow is
		$u_i(\mu+\lambda\sum_{j\in C}u_j^2)$; including self events cancels
		exactly. Dividing by the constant $w>0$ gives \eqref{hoc:eq:ode}; an
		empty coset stays empty. The full drift is polynomial, Lipschitz on
		the compact simplex, has zero sum and nonnegative inflows at zero
		coordinates, so the simplex is invariant and solutions are global.
		
		\noindent\textit{(i) and (ii).}~Write $s_2=\sum_i p_i^2$. Differentiating at uniform on the tangent
		hyperplane $\sum_i v_i=0$ gives $(a/q-\mu)v$. For $\mu>0$ all stationary
		coordinates are positive. They solve the same quadratic
		\[
		a p_i^2-(\mu+a s_2)p_i+\mu/q=0,
		\]
		so a nonuniform equilibrium has exactly two distinct values $x>y>0$,
		with $k$ high coordinates, $1\le k\le q-1$. Subtracting the equations
		for the two roots and using their product gives
		\[
		\mu=a(x+y-s_2),\qquad xy=\mu/(aq),\qquad kx+(q-k)y=1.
		\]
		Conversely these last two conditions imply the first by
		$x+y-s_2=qxy$ and hence give equilibria. If $k\ge2$, a tangent vector
		supported on the high coordinates with sum zero is a Jacobian
		eigenvector with eigenvalue $a(x-y)>0$, since the variation of $s_2$
		is zero. These equilibria are unstable. For $k=1$, the low-coordinate
		splitting directions have eigenvalue $a(y-x)<0$. The remaining
		direction changes $x$ with $y=(1-x)/(q-1)$, and on this invariant line
		\[
		\dot x=\frac{q-1}{q}(x-y)\left[-\mu+\frac{aq}{q-1}x(1-x)\right].
		\]
		At a nonuniform stationary point its derivative is
		$a(x-y)(1-2x)$. Thus the upper root in \eqref{hoc:eq:ordered} is stable
		for strict inequality $0<\mu<\mu_{\rm sn}$ (and $x_+>1/2>1/q$).
		The lower root, if it is a high-coordinate state at all, is unstable.
		At the double root $x=1/2$ the line field is negative on either side
		in a neighborhood not containing the uniform state; below the root
		it points away, so the equilibrium is not Lyapunov stable. For
		$\mu=a/q$ the line field is positive immediately to the right of
		$x=1/q$ (since $q>2$ and $x(1-x)$ increases there); nearby points move
		out of a fixed small neighborhood. This proves instability at the
		uniform threshold. At $\mu=0$ the equilibria are exactly uniform
		probability vectors on nonempty supports: on a positive coordinate
		$p_i=s_2$. For a pure state $e_i$, $1-p_i$ is a local tangent distance
		and, when $p_i$ is sufficiently close to one, $p_i-s_2\ge c(1-p_i)$
		for some $c>0$, since $s_2\le p_i^2+(1-p_i)^2$.
		Thus $\dot p_i\ge acp_i(1-p_i)$ gives local asymptotic stability.
		At finite $N$, when every occupied coset is concentrated at one state
		and $\mu=0$, no jump to a different state has positive rate.
		
		\noindent\textit{(iii)}~For $\mu>0$, solutions eventually stay a positive distance from the
		boundary because $\dot p_i\ge \mu/q-(\mu+a)p_i$. On the interior put
		\[
		V(p)=\frac{\mu}{q}\sum_i\log p_i+\frac a2\sum_i p_i^2.
		\]
		Writing $v_i=\partial_i V$ and $\bar v=\sum_i p_i v_i$, the equation is
		$\dot p_i=p_i(v_i-\bar v)$, so $\dot V=\sum_i p_i(v_i-\bar v)^2\ge0$,
		with equality only at equilibria. For $\mu=0$ the same argument uses
		$V=(a/2)\sum_i p_i^2$ on the closed simplex; equality again characterizes
		stationary points, allowing zero coordinates. In either case the
		omega-limit set of each trajectory is compact and connected (the
		intersection of the nested compact connected closures of forward tails),
		and is contained in the stationary set by monotonicity and continuity
		of $V$ on the eventual compact region. For $\mu>0$ the stationary set
		is finite: each choice of the $k$ high indices gives at most two roots
		of the preceding quadratic relation; for $\mu=0$ it is also finite.
		Thus the omega-limit set is a single equilibrium. The mass fiber is
		a product of connected simplexes, with a finite product of equilibrium
		sets. Every continuous first integral takes on that fiber values in
		its finite set of equilibrium values, by convergence. Connectedness
		forces it to be constant. Evaluating at the continuously chosen uniform
		vector on each coset shows that its factor $f$ is continuous. The converse
		is immediate from conserved masses.
		
		\noindent\textit{(iv)}~Finally each event changes the empirical vector by a vector of squared
		norm at most $2/N^2$. The total event rate per cell is bounded by
		$\mu+\lambda$, using $\sum_{j\in C}u_N(j)^2\le1$. Writing $F$ for the full polynomial drift computed above, the
		compensated process
		$M_N(t)=u_N(t)-u_N(0)-\int_0^t F(u_N(s))\,ds$ is a martingale.
		Summing the coordinate brackets gives
		$\mathbb E\|M_N(T)\|_2^2\le 2(\mu+\lambda)T/N$.
		The Doob--Gronwall argument of Theorem~\ref{cg:thm:population} gives the
		stated bound. For $\mu>0$ every target in the same coset is directly
		available at positive rate, and cells can be changed one at a time,
		proving both class statements.
	\end{proof}
	
	For example, $A_5$ has no nontrivial abelian character, yet acts freely and
	transitively on the $60$ ordered equilibria of a mass-one coset in this
	range. Each breaks the transitive symmetry. The larger permutation symmetry
	makes the threshold depend only on order and mass.
	
	\subsubsection{Commutators and the onset of collective order}
	\label{ccc:sec:critical}
	In Section~\ref{hoc:sec:breaking} a single support determines the orbit. We
	now reinforce along iterated commutators of several supports and refresh
	over the full update group. For nilpotent groups the rank profile determines
	subgroup sizes and hence thresholds.
	
	\paragraph{Native update classes.}
	Let $G$ be a finite group, $X=G^I$, and
	$H=\langle\Delta_{S_i}(G):1\le i\le m_0\rangle$ as in
	Section~\ref{cg:sec:group-collective}. Fix an order $h\ge2$ and take
	$C=\gamma_h(H)$. It is characteristic in $H$. The left multiplier orbits
	$O=Hx$ partition $X$, and each $O$ is partitioned into $C$-orbits $D=Cx'$.
	Write $m=|C|$, $k=[H:C]$, $q=km=|H|$; assume $m>2$ in the ordering
	classification below. With $N$ labelled cells and empirical law $u_N$,
	prescribe for each cell at $x$ the jump to $y\ne x$ at rate
	\begin{equation}\label{ccc:eq:rates}
		r_N(x,y)=\frac{\mu}{q}\,1_{\{y\in Hx\}}
		+\lambda u_N(y)^2 1_{\{y\in Cx\}},
		\qquad \mu\ge0,\ \lambda>0.
	\end{equation}
	These are explicit composite native updates: a refresh selects a uniform
	element of $H$, and a reinforcement event samples two independent cells
	and copies their state if they coincide in $Cx$. Each multiplier is a
	finite word in the original support multipliers; each $C$ multiplier is
	a product of commutator words. The whole word is one event. Intermediate
	word states are not separate events. Thus this is a specified new
	interaction law using the original native group, not the old
	single-support generator with modified notation. Both operations are
	equivariant under left $H$ translation within an orbit, since $C$ is
	normal. There is additional permutation symmetry within the $C$-orbits.
	
	\begin{theorem}[Block dynamics and fine stability thresholds]
		\label{ccc:thm:threshold}
		The microscopic $H$-orbit masses are conserved. For $\mu>0$ the labelled
		chain is irreducible on the product of its prescribed $H$-orbits, and the
		empirical chain is irreducible on each attainable $H$-mass fiber.
		The macroscopic full-simplex drift is, for $y\in D\subset O$,
		\begin{equation}\label{ccc:eq:drift}
			\dot u_y=\mu(w_O/q-u_y)+\lambda\bigl(w_D u_y^2-u_y\sum_{j\in D}u_j^2\bigr),
			\qquad w_O=\sum_{j\in O}u_j,\quad w_D=\sum_{j\in D}u_j.
		\end{equation}
		The $C$-orbit mass process is independent of the internal reinforcement:
		for a cell in one such orbit its jump rate to any other $C$-orbit in
		$O$ is $\mu/k$. In particular, its projected macroscopic equation is
		\begin{equation}\label{ccc:eq:projection}
			\dot w_D=\mu(w_O/k-w_D).
		\end{equation}
		For each fixed mass $w=w_O>0$, items (i)--(ii) concern $\mu>0$; item (iii) also treats $\mu=0$.
		\begin{enumerate}[label=\textup{(\roman*)}]
			\item At equilibrium all $C$-orbit masses are $w/k$. The equal-mass
			slice is invariant. On it the conditional probabilities $p_y=u_y/(w/k)$
			within each $D$ obey independent equations
			\begin{equation}\label{ccc:eq:conditional}
				\dot p_y=\mu(1/m-p_y)+a_0(p_y^2-p_y\sum_{j\in D}p_j^2),
				\qquad a_0=\lambda(w/k)^2.
			\end{equation}
			\item The fully uniform state on $O$ has tangent eigenvalues $-\mu$
			with multiplicity $k-1$ and $a_0/m-\mu$ with multiplicity $k(m-1)$.
			Its exact stability threshold and the ordered-state saddle-node threshold are
			\begin{equation}\label{ccc:eq:thresholds}
				\mu_c=\frac{\lambda w^2}{k^2m},\qquad
				\mu_{\rm sn}=\frac{\lambda w^2}{k^2}\frac{m}{4(m-1)}.
			\end{equation}
			It is locally exponentially stable for $\mu>\mu_c$ and unstable for
			$\mu\le\mu_c$. Each $C$-orbit has $m$ asymptotically stable ordered
			conditional states for $0<\mu<\mu_{\rm sn}$, with the dominant probability
			$(1+\sqrt{1-\mu/\mu_{\rm sn}})/2$ and equal other probabilities.
			The number of asymptotically stable equilibria on the full $O$ mass simplex is
			\begin{equation}\label{ccc:eq:number}
				\begin{cases}
					m^k,&0<\mu\le\mu_c,\\
					(m+1)^k,&\mu_c<\mu<\mu_{\rm sn},\\
					1,&\mu\ge\mu_{\rm sn}.
				\end{cases}
			\end{equation}
			For $\mu>\mu_{\rm sn}$ the uniform equilibrium is the only equilibrium.
			At equality additional saddle-node equilibria can exist but are not
			asymptotically stable.
			\item Every macroscopic trajectory converges to one equilibrium.
			For $\mu>0$ the complete continuous conservation algebra consists
			exactly of functions of the $H$-orbit masses. For $\mu=0$ the complete
			continuous conservation algebra instead consists of functions of the
			$C$-orbit masses; ordering at $\mu=0$ is considered relative to those
			smaller fixed-mass fibers.
		\end{enumerate}
		If $L_F$ is a Lipschitz constant of the drift on the full finite simplex,
		then for all $T\ge0$,
		\begin{equation}\label{ccc:eq:limit}
			\mathbb E\sup_{0\le t\le T}\|u_N(t)-u(t)\|_2
			\le e^{L_FT}\left(\mathbb E\|u_N(0)-u(0)\|_2
			+2\sqrt{2(\mu+\lambda)T/N}\right).
		\end{equation}
	\end{theorem}
	\begin{proof}
		Every jump is within $O$. For $\mu>0$ a cell can move directly to any
		state of its orbit, giving both irreducibility claims. Summation of
		inflows and outflows in \eqref{ccc:eq:rates}, with self events cancelling,
		gives \eqref{ccc:eq:drift}. Inflow to a zero coordinate is nonnegative,
		and the total drift sums to zero, proving simplex invariance. The drift
		is polynomial and Lipschitz on this compact simplex. Reinforcement never
		changes $D$. Refresh sends a cell to each specified other
		block at rate $\mu m/q=\mu/k$. This proves the exact projected finite-cell and macroscopic laws.
		\par
		\noindent\textit{(i)}~Solving \eqref{ccc:eq:projection} gives $w_D(t)=w/k+(w_D(0)-w/k)e^{-\mu t}$.
		In particular at equilibrium all are positive for positive $w,\mu$.
		For $w_D>0$ the conditional equation, without assuming equal masses, is
		\begin{equation}\label{ccc:eq:nonaut}
			\dot p_y=\frac{\mu w}{kw_D}(1/m-p_y)
			+\lambda w_D^2(p_y^2-p_y\sum_{j\in D}p_j^2).
		\end{equation}
		It follows by differentiating $p_y=u_y/w_D$. When $w_D=w/k$ it gives
		\eqref{ccc:eq:conditional}. \par
		\noindent\textit{(ii)}~The Jacobian in these mass and conditional
		coordinates is block triangular: the mass block is $-\mu$ on the
		$(k-1)$-dimensional mass tangent space, and the conditional blocks have
		exactly the spectra of the one-orbit equation in
		Theorem~\ref{hoc:thm:breaking}. Its conditional stability proof
		uses only the simplex equation and the number of states, so it
		applies with $q$ there replaced by any $m>2$, even when $C$ is
		abelian. This proves the displayed spectra and thresholds. Stable combinations have strictly negative spectra in every
		block and are therefore exponentially stable for the full system.
		An unstable conditional equilibrium is unstable in the invariant
		equal-mass slice, hence in the full mass fiber. This includes the
		nonhyperbolic unstable threshold cases proved in that theorem. Multiplying
		the independent block choices gives \eqref{ccc:eq:number}. To verify
		uniqueness above the saddle-node threshold, a nonuniform conditional
		stationary state has two values $x>y>0$ with $j$ high coordinates for
		$1\le j\le m-1$, $jx+(m-j)y=1$, and $xy=\mu/(a_0m)$, as in the proof
		of Theorem~\ref{hoc:thm:breaking}. But $xy\le 1/(4j(m-j))\le1/(4(m-1))$,
		which excludes it above the threshold.
		
		\noindent\textit{(iii)}~For convergence when $\mu>0$, all conditional probabilities are bounded
		away from zero eventually: in \eqref{ccc:eq:nonaut} the mutation coefficient
		approaches $\mu>0$, while the reinforcement coefficient stays bounded;
		the inequality $\dot p_y\ge \mu_*/m-(\mu^*+\lambda)p_y$ holds for late
		$t$ with $0<\mu_*\le\mu w/(kw_D)\le\mu^*$. On that eventual compact
		interior set the conditional vector field differs by $O(e^{-\mu t})$
		uniformly from the limiting autonomous field in \eqref{ccc:eq:conditional}.
		Its potential
		\[
		V(p)=\frac\mu m\sum_y\log p_y+\frac{a_0}2\sum_y p_y^2
		\]
		therefore satisfies $\dot V=\mathcal D(p)+O(e^{-\mu t})$, where
		$\mathcal D(p)=\sum_y p_y(\partial_yV-\sum_jp_j\partial_jV)^2\ge0$.
		The potential is bounded on the eventual compact set, so integration
		shows $\int^\infty\mathcal D(p(t))dt<\infty$. The function $\mathcal D$
		is smooth there and the conditional velocities are bounded. Hence
		$\mathcal D(p(t))\to0$: otherwise uniform continuity supplies disjoint
		intervals with a fixed positive lower bound, contradicting integrability.
		The omega-limit set is connected and contained in the finite stationary
		set of the limiting equation. It is a singleton. This argument works on every $C$-orbit in an $H$-orbit with positive
		conserved mass $w$, including a $C$-orbit initially of zero mass, since
		\eqref{ccc:eq:projection} makes its mass positive for $t>0$. An entire
		$H$-orbit of zero conserved mass remains empty.
		When $\mu=0$ each $w_D$ is fixed, and the conditional equation is exactly
		the mutation-free equation of Theorem~\ref{hoc:thm:breaking} with coefficient
		$\lambda w_D^2$ on each positive block, proving convergence also then.
		On a fixed conserved mass fiber the equilibrium set is finite and the
		fiber connected. By convergence a continuous first integral takes values
		in the finite set of its equilibrium values, hence is constant there.
		Evaluating at the distribution uniform within each relevant orbit
		shows that the function of masses is continuous. This proves completeness
		for both cases without identifying their mass maps.
		
		\noindent\textit{Finite-population estimate.}~Finally the total event rate per cell is bounded by $\mu+\lambda$ since
		$\sum_{y\in Cx}u_N(y)^2\le1$. The squared jump norm of $u_N$ is at most
		$2/N^2$ and the drift compensator is exactly \eqref{ccc:eq:drift} at $u_N$.
		The martingale second-moment bound $2(\mu+\lambda)T/N$, Doob's inequality
		and Gronwall's lemma give \eqref{ccc:eq:limit}, just as in
		Theorem~\ref{cg:thm:population}.
	\end{proof}
	
	\paragraph{Symmetry and scope.}
	Each ordered block has one high coordinate, breaking the free transitive
	$C$-action. Within-block zero-sum functions form the unstable space at
	uniformity for $0<\mu<\mu_c$ and are critical at $\mu_c$. These reduced
	regular representations have the nontrivial characters as a complex basis
	for abelian $C$. For abelian $H$ and $h\ge2$, $\gamma_h(H)=1$, so
	reinforcement changes nothing and refresh alone gives no transition.
	Permutation symmetry still prevents identification of multiplication laws
	from marked block sizes.
	
	\begin{theorem}[Threshold separation at prescribed incidence order]
		\label{ccc:thm:separation}
		\textup{(i)}~Use a finite BCH phase group of nilpotence class $h<p$, with $h\ge2$,
		and write $d_j$ and $r_j$ for the layer dimensions and incidence ranks
		of Section~\ref{hoc:sec:filtered}. Then
		\begin{equation*}
			|\gamma_h(H)|=p^{d_h r_h},\qquad
			[H:\gamma_h(H)]=p^{\sum_{j<h}d_j r_j}.
		\end{equation*}
		\par
		\noindent\textup{(ii)}~For every $h\ge2$ and prime $p>h$ there are two covering architectures on the
		same phase group with the following properties. They have the same numbers of
		coordinates and supports, singleton incidence atoms and equal ranks through
		$h-1$. Their groups $H/\gamma_h(H)$ are isomorphic.
		Use the composite law \eqref{ccc:eq:rates} with common refresh and
		reinforcement attempt rates. In each system put all cells on one
		$H$-orbit and observe only their $C$-orbit labels. Under the quotient
		identification and matched projected starts, these laws agree at
		every population size, as do the projected macroscopic equations.
		Yet the thresholds \eqref{ccc:eq:thresholds} differ. The uniform
		stability thresholds have ratio $p$. At a common mutation rate
		strictly between the two saddle-node thresholds one assembly has
		multiple attracting ordered states and the other has only the
		uniform equilibrium.
	\end{theorem}
	\begin{proof}
		\textit{(i)}~By Theorem~\ref{hoc:thm:profile} (the all-order incidence formula), the
		Lie algebra of $H$ is $\sum_{j=1}^h W_j\otimes\mathfrak g_j$ and is
		generated by $W_1\otimes\mathfrak g$. Its $h$th lower-central subspace is
		exactly $W_h\otimes\mathfrak g_h$: expand all $h$-fold brackets of these
		generators using pointwise multiplication of coefficients. They span the
		stated tensor product. Brackets with more than $h$ entries vanish, and
		the $h$th lower-central subspace of the generated Lie algebra is spanned
		by $h$-fold brackets of generators, as follows by bilinearity and the
		Jacobi identity. The Lazard correspondence preserves the lower central
		series in this class. Alternatively the $h$-fold group commutators have
		logarithms equal to the $h$-fold Lie brackets because all higher terms
		vanish. The first identity follows; dividing the all-order size formula
		for $H$ gives the second.
		
		\noindent\textit{(ii)}~For the separation take $\mathfrak g$ to be strictly upper triangular
		$(h+1)$-by-$(h+1)$ matrices over $k_p=\mathbb F_p$. Write
		$\mathfrak g^{(j)}$ for its $j$th superdiagonal layer, so
		$[\mathfrak g^{(i)},\mathfrak g^{(j)}]\subseteq\mathfrak g^{(i+j)}$ and
		$\mathfrak g_j=\bigoplus_{l\ge j}\mathfrak g^{(l)}$.
		Take the two downward-closed families of nonempty incidence patterns of
		Corollary~\ref{hoc:cor:sharp}. They agree on all patterns of size at most
		$h-1$ and have respective $h$th ranks $r$ and $r+1$. For a pattern family
		$\mathcal F$ the coefficient monomials $e_T(P)=1_{\{T\subseteq P\}}$
		with $T\in\mathcal F$, $1\le|T|\le j$, are a basis of $W_j$, and
		$e_Te_R=e_{T\cup R}$ if that union is in $\mathcal F$ and zero otherwise.
		The lower quotient Lie algebra has the graded vector-space description
		\[
		\log(H/\gamma_h(H))\cong
		\bigoplus_{j=1}^{h-1} W_j\otimes\mathfrak g^{(j)}.
		\]
		Indeed the full algebra has the same sum through $h$ by nesting of the
		$W_j$, and the $h$th summand is the central commutator subspace just
		computed. Matching the common monomial bases in layers below $h$ gives
		an isomorphism of the two quotient Lie algebras: a nonzero product
		contributing below degree $h$ involves a union of size at most that
		layer degree, where the two families agree. Brackets reaching degree
		$h$ vanish in the quotient. The BCH group isomorphism follows. Thus the
		lower-order projected update law (uniform refresh, no reinforcement
		movement) agrees even on the finite labelled population, not only after
		taking a mean-field limit.
		
		The top layer has $d_h=1$, hence the two central orbit sizes are
		$m_A=p^r$ and $m_B=p^{r+1}$, both at least $3$, and the same quotient
		size $k$ occurs. Fix identical $\lambda>0$ and mass $w=1$. The function
		$m\mapsto m/(m-1)$ strictly decreases for $m>1$, as does $1/m$.
		Thus both thresholds are strictly larger in architecture A than B.
		Choose any common $\mu$ strictly between the two saddle-node thresholds.
		By Theorem~\ref{ccc:thm:threshold}, B has the unique uniform equilibrium,
		whereas A has stable ordered states (indeed all combinations of stable
		ordered states in its $k$ central orbits). This proves the exact
		separation, including existence at identical native rate parameters.
	\end{proof}
	
	\paragraph{What the block labels conceal.}
	In \eqref{ccc:eq:rates}, reinforcement stays within one block and
	refresh sends a cell to each other block at rate $\mu/k$. Once the
	partition is specified, the law uses only its blocks and their sizes.
	The group construction realizes this partition by carrier updates.
	It matches the lower monomial multiplication tables, a stronger
	condition than equality of ranks. The comparison is on one occupied
	orbit. The full number of blocks $|G|^{|I|}/m$ need not agree.
	Even $\sum_i|S_i|=\sum_{P\in\mathcal F}|P|$ differs by one, since
	Corollary~\ref{hoc:cor:sharp} adds patterns of sizes $h+1$ and $h$.
	
	For $m_A=m$, $m_B=pm$ and common $\lambda$, \eqref{ccc:eq:thresholds}
	gives
	\[
	\frac{\mu_{c,A}}{\mu_{c,B}}=p,\qquad
	\frac{\mu_{{\rm sn},A}}{\mu_{{\rm sn},B}}
	=1+\frac{p-1}{p(m-1)} .
	\]
	The second ratio controls the interval used in the proof. At uniform
	composition in A the two draws agree in the focal block with
	probability $m/(km)^2$. The corresponding rate, including self-copies,
	is precisely $\mu_{c,A}$. Excluding the focal state gives the
	state-changing reinforcement rate $\lambda(m-1)/(k^2m^2)$. Thus
	the unbounded factor compares equal attempt rates. In units of the
	matching rate including self-copies, both uniform thresholds equal
	one. Stationary selection is a separate question
	(Theorem~\ref{nrs:thm:ldp}).
	
	\begin{corollary}[Stationary block law and rate function]
		\label{ccc:cor:stationary}
		Fix $\mu>0$ and $N_O$ labelled cells in an occupied $H$-orbit. Under the
		unique finite-chain stationary distribution on the prescribed product of
		cell orbits, their projected $C$-orbit labels are independent uniform
		labels on the $k$ blocks of $O$. In particular, the stationary block
		counts have multinomial law with $N_O$ trials and uniform probabilities.
		For $N_O\to\infty$ their conditional empirical proportions satisfy the
		large-deviation principle on the $k$-simplex with speed $N_O$ and rate
		\[
		\mathcal I(r)=\sum_{D=1}^k r_D\log(kr_D),\qquad 0\log0=0.
		\]
		The normalized log moment generating function is exactly
		$\log(k^{-1}\sum_D e^{t_D})$. Both are independent of $m$ and $\lambda$.
		For the two architectures of Theorem~\ref{ccc:thm:separation} these
		stationary projected quantities agree, even in the parameter region
		where their deterministic higher-order equilibrium classifications differ.
	\end{corollary}
	\begin{proof}
		The labelled block process in Theorem~\ref{ccc:thm:threshold} has
		independent uniform refreshes at rate $\mu$ on $k$ states for each cell.
		Its unique stationary distribution is their product of uniform measures.
		The pushforward of the full stationary distribution must be stationary
		for this exactly projected process, proving the claim. The moment
		formula follows by multiplication. A type $r_D=n_D/N_O$ has probability
		$N_O!\,k^{-N_O}/\prod_D n_D!$. Stirling's estimate (with zero counts
		omitted) gives $-N_O\mathcal I(r)+O(k\log(N_O+1))$ for its log probability,
		uniformly in the type. There are at most $(N_O+1)^k$ types, and types
		approximate every simplex point. These facts give the closed-set upper
		bound and open-set lower bound of the large-deviation principle.
		The quantities therefore agree whenever the lower projected laws agree.
		The equality concerns the projected stationary marginal. The conditional laws
		on higher-order phase fibers require a separate comparison.
	\end{proof}
	\paragraph{How much of the stability threshold can the projection conceal?}
	In the pair constructed in Theorem~\ref{ccc:thm:separation} let $m_A=m$ and $m_B=pm$.
	Take one orbit of mass one, common $\lambda,\mu>0$ and matching
	projected initial laws. Even the entire projected path has the same
	law in both architectures. By \eqref{ccc:eq:thresholds},
	\[
	\mu_{c,A}=\frac{\lambda}{k^2m},\qquad
	\mu_{c,B}=\frac{\lambda}{k^2pm},\qquad
	\inf_{\widehat\mu>0}\ \max_{i=A,B}
	\mathbb E_i\left|\log\frac{\widehat\mu}{\mu_{c,i}}\right|
	=\tfrac12\log p .
	\]
	Here the estimator uses the projection and the two candidates are
	known. Under the common data law the sum of the two absolute errors
	is at least $\log p$ pointwise. The constant geometric mean of the
	two thresholds attains the bound. Thus the relative uncertainty can
	grow without bound as the prime varies, even with exact knowledge of
	the projected law. Supplying the last incidence rank resolves it.
	
	\paragraph{Stability under small changes in the projected rates.}
	Keep the two architectures and $\lambda$ fixed. In a separate
	experiment let candidate $i$ have a known positive refresh rate
	$\mu_{i,N}$, possibly different between the candidates. Observe
	the projected labelled path of $N$ cells for time $T_N$ from a common
	projected initial law. The critical values above are unchanged.
	Define
	\[
	D_N^2=NT_N(1-1/k)
	\bigl(\sqrt{\mu_{A,N}}-\sqrt{\mu_{B,N}}\bigr)^2 .
	\]
	By Theorem~\ref{ccc:thm:threshold} every cell jumps to each other block at rate
	$\mu_{i,N}/k$. The number of changes of block label is Poisson with mean
	$t_i=NT_N(1-1/k)\mu_{i,N}$. Conditional on this count, jump times,
	cell choices and destinations have the same joint law in both models.
	Thus the Hellinger affinity of the paths equals that of the counts,
	\[
	\sum_{j\ge0}e^{-(t_A+t_B)/2}
	\frac{(t_A t_B)^{j/2}}{j!}=e^{-D_N^2/2}.
	\]
	For densities $f,g$ with affinity $A=\int\sqrt{fg}$, the overlap
	$\int\min(f,g)$ lies between $1-\sqrt{1-A^2}$ and $A$.
	The lower bound follows by applying Cauchy--Schwarz to
	$|\sqrt f-\sqrt g|(\sqrt f+\sqrt g)$ and the upper bound is pointwise.
	
	Consequently the minimax expected log error tends to $(\log p)/2$
	if $D_N\to0$, and tends to zero exactly when $D_N\to\infty$.
	Indeed \eqref{eq:statlower} gives the lower bound
	$(\log p)(1-\sqrt{1-e^{-D_N^2}})/2$. The geometric mean still gives
	the constant upper bound, and choosing the threshold of the more likely
	candidate gives error at most $(\log p)e^{-D_N^2/2}$ since the sum
	of the two error probabilities equals the overlap. The information here
	comes from knowing which rate accompanies each architecture.
	At a common rate, increasing the observation horizon cannot reveal
	the missing incidence rank.
	
	This calculation concerns loss of stability of the uniform state.
	Theorem~\ref{nrs:thm:ldp} treats stationary phase selection for the original
	nonreversible law. Section~\ref{rss:sec:stationary} treats a reversible
	variant.
	
	\begin{remark}[From incidence to a stability threshold]
		\label{rem:conservation-status}
		The collection argument of Green and Tao
		\cite[Definition~6.3 and Lemma~6.4]{GreenTao2012} is restricted here
		to realized incidence patterns. The finite Baker--Campbell--Hausdorff
		law and Lazard correspondence~\cite{CicaloEtAl2012}, together with
		projection and intersection duality~\cite{Forney2014}, give the
		chart count in Theorem~\ref{hoc:thm:profile}. The conditional evolution
		in Theorem~\ref{hoc:thm:breaking} is an annealed multistate voter
		equation~\cite{CastellanoEtAl2009,NowakEtAl2021}. The incidence ranks
		determine which labels enter that equation and can separate stability
		thresholds even for identical projected dynamics
		(Theorem~\ref{ccc:thm:separation}).
	\end{remark}
	
	\Needspace{14\baselineskip}
	\section{Stationary selection and transitions between phases}\label{sec:stationary-selection}
	In the group assemblies of Section~\ref{ccc:sec:critical}, the
	intersections of package supports affect the sizes of the orbits on
	which the dynamics act. For the nonreversible law we identify the
	phases selected for $0<\mu<\mu_c$ and $\mu>\mu_{\rm sn}$
	(Theorem~\ref{nrs:thm:ldp}). For a separate reversible law we compute
	coexistence weights (Theorem~\ref{rss:thm:transition}). The directed
	trees in the selection argument describe transitions between states or
	regimes. They impose no tree structure on the packages.
	
	\subsection{Stationary transfer without uniform mixing}
	\label{subsec:stationary}\label{rem:boundary}
	Without the contraction gap of
	Corollary~\ref{cor:continuous-stationary}, we give a test-specific
	finite-state estimate and identify subsequential stationary limits.
	Finite-time convergence alone leaves critical weights undetermined.
	
	\begin{proposition}[Stationary transfer for one observable]
		\label{prop:poisson}
		Let $Q$ be a finite fine generator, $m$ a coarse map to a finite set $Y$,
		$\pi$ stationary for $Q$, and $\bar Q$ a coarse generator with stationary
		law $\bar\pi$. For a test $f:Y\to\mathbb R$ suppose a solution $h$ of the
		Poisson equation $\bar Qh=f-\bar\pi(f)\mathbf1$ exists. Put
		\[
		d(x)=\tfrac12\sum_{y\in Y}|\sum_{z:m(z)=y}Q(x,z)-\bar Q(m(x),y)|.
		\]
		Then
		\begin{equation*}
			|(m_*\pi)(f)-\bar\pi(f)|\le
			\operatorname{osc}(h)\sum_x\pi(x)d(x).
		\end{equation*}
		For a sequence of such systems the right side tending to zero suffices
		for transfer of that observable, without requiring uniform mixing of
		all tests or uniform control of the row defect. In particular a coarse
		irreducible finite generator admits a solution for every test, but its
		oscillation can depend on system size and the observable.
	\end{proposition}
	\begin{proof}
		Since $\pi Q(h\circ m)=0$ by stationarity, the difference of test expectations is
		\[
		\sum_x\pi(x)[\bar Qh(m(x))-Q(h\circ m)(x)].
		\]
		The difference of the
		aggregated rows has zero sum, so its pairing with $h$ has absolute value
		at most its total positive mass $d(x)$ times the oscillation of $h$.
		Summing proves the estimate. In a finite irreducible chain the nullspace
		of $\bar Q$ consists of constants, so its image is the codimension-one
		space annihilated by its stationary row; this gives existence of the
		Poisson solution. A quantitative bound on the solution requires information beyond
		irreducibility.
	\end{proof}
	
	\begin{theorem}[Stationary limits from averaged dynamics]
		\label{thm:stationary-limit}
		Let fine finite Markov processes have semigroups $P^N_t$, stationary
		laws $\pi_N$, and maps $m_N$ into a compact metric macroscopic space $K$.
		Let $T_t$ be a Markov semigroup on $K$ mapping continuous functions to
		continuous functions. Suppose for each $t\ge0$ and $f\in C(K)$,
		\begin{equation*}
			\int\left|P^N_t(f\circ m_N)(x)-T_tf(m_N(x))\right|\,d\pi_N(x)
			\longrightarrow0.
		\end{equation*}
		Then every weak subsequential limit of $\mu_N=(m_N)_*\pi_N$ is invariant
		for $T_t$. If the limiting semigroup has a unique invariant probability
		law, the entire sequence converges weakly to it. More generally every
		continuous test constant in expectation over all its invariant laws has
		convergent stationary expectations to that value. The same proof works
		on a noncompact Polish space with tight projected laws and bounded
		continuous tests preserved by $T_t$. No uniform mixing assumption on
		the finite processes or the limiting semigroup is required.
	\end{theorem}
	\begin{proof}
		For a subsequence $\mu_N\Rightarrow\mu$, fine stationarity gives
		$\int f\,d\mu_N=\int P^N_t(f\circ m_N)\,d\pi_N$. The assumed averaged
		error yields $\int(f-T_tf)\,d\mu_N\to0$. Since $f$ and $T_tf$ are
		continuous (bounded in the noncompact formulation), weak convergence
		gives $\int f\,d\mu=\int T_tf\,d\mu$ for each test and time. This is
		invariance of the probability measure. Compactness, or tightness and
		subsequence compactness in the noncompact case, ensures weak limit
		points; if they coincide the sequence converges. The assertion for a
		common test expectation follows by the same subsequence argument.
	\end{proof}
	
	Bena\"im and Le Boudec (Theorem~1) transfer invariance using
	convergence to deterministic evolution from converging initial states
	and allow more general prelimit processes~\cite{BenaimLeBoudec2011}.
	We allow a stochastic limit and measure the mean absolute error under
	the stationary fine law. This permits bounded errors on sets of
	vanishing stationary mass. We pass stationarity to the limit using
	continuous tests.
	
	\begin{example}[Finite-time agreement misses stationary selection]
		\label{ex:stationary-limit}
		On two macroscopic states $0,1$, take continuous-time rates
		$0\to1$ equal to $a\epsilon_N$ and $1\to0$ equal to $b\epsilon_N$ with
		$a,b>0$, $\epsilon_N\downarrow0$. The probability of any jump before a
		fixed $T$ is bounded above by $T\epsilon_N\max(a,b)$. Thus every such
		family converges on finite time windows to the same identity semigroup.
		Nevertheless its stationary mass at $1$ is $a/(a+b)$, which can be any
		value in $(0,1)$. Alternating two such parameter pairs gives no limit
		of stationary weights while keeping the finite-time limit. Every limit
		is invariant for the identity semigroup, just as the theorem predicts.
		Hence uniqueness or an additional selection condition is essential for
		identifying competing stationary phases; finite-window commutation
		alone cannot justify phase-weight exchange.
	\end{example}
	
	\subsection{Selection among competing stationary phases}
	\label{subsec:phase-selection}
	When Theorem~\ref{thm:stationary-limit} admits multiple invariant
	limits, separated microscopic scales or a justified finite phase generator
	can select the weights.
	
	\begin{theorem}[Slow transitions select fast classes]
		\label{thm:slow-phase}
		Let $X=\bigsqcup_{i=1}^k X_i$ be a fixed finite partition into nonempty
		classes. Let $Q^0$ be block diagonal with irreducible generator on each
		$X_i$, with stationary probability row $\eta_i$ on that class.
		For $\epsilon_N>0$, $\epsilon_N\to0$, suppose finite generators satisfy
		entrywise
		\[
		Q_N=Q^0+\epsilon_N Q^1+o(\epsilon_N).
		\]
		Define a $k$-state generator $R$ by its off-diagonal entries
		\[
		R_{ij}=\sum_{x\in X_i}\eta_i(x)\sum_{y\in X_j}Q^1(x,y)
		\quad(i\ne j),\qquad R_{ii}=-\sum_{j\ne i}R_{ij}.
		\]
		Every subsequential limit of stationary probability rows $\pi_N$ is
		$\sum_i w_i\eta_i$ for some stationary probability row $wR=0$.
		If $R$ has a unique stationary probability row $w$ (in particular if
		irreducible), the entire sequence converges to that mixture, even
		though $Q^0$ may have many stationary laws. No uniform mixing time
		for $Q_N$ is required. If $R$ is reducible with multiple stationary
		laws, this scale does not by itself determine their weights.
	\end{theorem}
	\begin{proof}
		Off-block entries of $Q^0$ vanish, so nonnegativity of $Q_N$ and the
		expansion imply $Q^1(x,y)\ge0$ for $x,y$ in distinct blocks. All row
		sums of $Q^1$ vanish by the expansion. Thus $R$ is a generator.
		By compactness any sequence of stationary rows has a convergent
		subsequence. Passing to the limit in $\pi_N Q_N=0$ gives
		$\pi Q^0=0$, so irreducibility within each closed block gives the
		stated mixture. For the indicator $\mathbf1_{X_j}$ one has
		$Q^0\mathbf1_{X_j}=0$. Divide $\pi_N Q_N\mathbf1_{X_j}=0$ by
		$\epsilon_N$ and pass to the limit. The result is
		$0=\sum_i w_i\eta_i Q^1\mathbf1_{X_j}=(wR)_j$, using the zero row
		sums for the diagonal entry. If the stationary row of $R$ is unique,
		all subsequential limits coincide, proving convergence. No transient
		classes of $Q^0$ are included in this statement.
	\end{proof}
	
	A related exact reduction requires no fixed microscopic space. Let
	$Q_N$ be a finite generator with a stationary row $\pi_N$ and a
	partition into $k$ nonempty phase sets $X_{N,i}$, with every phase of
	positive stationary mass $w_{N,i}$. Put, for $i\ne j$,
	\[
	R_{N,ij}=\frac{1}{w_{N,i}}
	\sum_{x\in X_{N,i}}\pi_N(x)\sum_{y\in X_{N,j}}Q_N(x,y),
	\qquad R_{N,ii}=-\sum_{j\ne i}R_{N,ij}.
	\]
	Stationarity on the phase indicators gives $w_N R_N=0$ exactly.
	These flux rates are stationary-conditional quantities and are not
	autonomous phase dynamics in general. Estimating them independently
	of the unknown phase masses is an additional analytical task. If
	$R_N/\epsilon_N\to R$ with a unique stationary row, the same compactness
	argument yields convergence of $w_N$ without uniform mixing. More
	generally an asymptotic hierarchy of rates can select phases even
	when the first-scale limiting generator has more than one stationary probability row.
	
	\begin{theorem}[Phase weights from minimal trees]
		\label{thm:phase-tree}
		Suppose finite $k$-state generators $R_N$ have a fixed strongly connected
		off-diagonal support graph $G$. For each edge $i\to j$ suppose
		\[
		R_{N,ij}=c_{ij}\epsilon_N^{a_{ij}}(1+o(1)),\qquad
		c_{ij}>0,\quad a_{ij}\ge0,\quad \epsilon_N\downarrow0.
		\]
		All off-graph rates vanish. For each root $i$ let $\mathcal T_i$ be the
		finite set of directed spanning trees with all arrows toward $i$,
		and define
		\[
		A_i=\min_{T\in\mathcal T_i}\sum_{e\in T}a_e,\qquad
		C_i=\sum_{T\in\mathcal T_i:\,\sum_{e\in T}a_e=A_i}\prod_{e\in T}c_e,
		\qquad A_*=\min_i A_i.
		\]
		Use the empty tree with exponent zero and coefficient one for $k=1$.
		Then the stationary phase weights satisfy
		\begin{equation}\label{eq:phase-weights}
			w_{N,i}\sim
			\frac{C_i\epsilon_N^{A_i-A_*}}
			{\sum_{j:A_j=A_*}C_j}.
		\end{equation}
		Hence the selected phases are precisely those with $A_i=A_*$, and
		their limiting relative weights are the coefficients $C_i$. This
		applies also to the stationary flux reduction above whenever its
		rates satisfy the hypotheses. The rates enter as hypotheses. Finite-time or thermodynamic convergence alone
		leaves them undetermined.
	\end{theorem}
	\begin{proof}
		By the Markov chain tree theorem~\cite[Theorem~1.1]{PitmanTang2018}
		the weights are proportional to $\sum_{T\in\mathcal T_i}\prod_{e\in T}R_{N,e}$.
		Uniformization multiplies every product by the same factor because
		each tree has $k-1$ edges. Each finite sum has positive leading term
		$C_i\epsilon_N^{A_i}$ by strong connectivity. Normalization gives
		\eqref{eq:phase-weights}.
	\end{proof}
	
	\begin{example}[Selection beyond the limiting dynamics]
		\label{ex:phase-tree}
		On three phases use only the directed cycle
		$1\to2\to3\to1$, with rates $\epsilon_N,\epsilon_N^2,\epsilon_N^3$.
		The finite-time limiting dynamics are the identity; stationarity makes
		the mass at each vertex inversely proportional to its outgoing rate.
		Equivalently the three rooted-tree exponents are $5,4,3$, so phase $3$
		is selected. Permuting the rate exponents selects any designated phase
		with the identical limiting identity semigroup. If all three exponents
		coincide, the limiting weights instead depend on the coefficients.
		This illustrates the necessity of separate rate-scale information.
	\end{example}
	
	For a concrete comparison, retain only the limiting semigroup and
	ask for the limiting stationary mass of phase $3$. Exchange the
	exponents on the first and third edges. The answer changes from
	one to zero, giving sharp worst-case error $1/2$ on this pair.
	Keeping the identity of the slowest edge resolves this example.
	The next question is how to obtain the phase rates from microscopic
	carrier dynamics.
	
	\subsection{Microscopic transition rates between phases}
	\label{subsec:phase-rates}
	The preceding phase comparisons require transition rates between cores. An
	excursion can pass through many transient states, so we first sum over its
	possible returns.
	
	We derive the reduced rates of Theorems~\ref{thm:slow-phase}
	and~\ref{thm:phase-tree} from finite microscopic
	generators by eliminating excursions outside declared phase cores.
	For a finite continuous-time generator $Q$ on $X=C\sqcup T$, assume
	$C$ nonempty and every state of $T$ hits $C$ almost surely. Let
	$\tau_C$ be this hitting time and $H(z,y)=\Pr_z(X_{\tau_C}=y)$ for
	$z\in T$, $y\in C$. Write $Q_{AB}$ for the matrix block of $Q$.
	
	\begin{theorem}[Trace rates and stationary weights]
		\label{thm:trace}
		The matrix
		\begin{equation}\label{eq:trace}
			Q^C=Q_{CC}+Q_{CT}(-Q_{TT})^{-1}Q_{TC}
			=Q_{CC}+Q_{CT}H
		\end{equation}
		is a generator on $C$. Its off-diagonal entry from $x$ to $y$ is the
		sum of the direct rate and the rates of excursions initiated at $x$
		that next hit $C$ at $y$. It is the generator of the trace process
		whose clock records accumulated time spent in $C$, not the elapsed
		physical time of the original process. For any stationary law $\pi$ with
		$\pi(C)>0$, its conditional row on $C$ is stationary for $Q^C$.
		Moreover
		\begin{equation}\label{eq:outside}
			\frac{\pi(T)}{\pi(C)}\le
			\max_{x\in C}\sum_{z\in T}Q(x,z)\,\mathbb E_z\tau_C.
		\end{equation}
		In particular if each phase has one core state and the right-hand
		side tends to zero, the trace stationary weights determine the
		microscopic phase weights up to vanishing total-variation error for
		any partition assigning each core to its own phase. This conclusion
		is absolute, not relative, even for phases of vanishing weight. The formulas
		hold for variable finite microscopic state spaces separately at every
		size. Empty $T$ uses zero excursion terms.
	\end{theorem}
	\begin{proof}
		Transience of $Q_{TT}$ gives the nonnegative inverse
		$(-Q_{TT})^{-1}=\int_0^\infty e^{tQ_{TT}}\,dt$. First-step conditioning
		(or integrating the absorption flux) gives
		$H=(-Q_{TT})^{-1}Q_{TC}$ and $H\mathbf1=\mathbf1$. Also
		$(-Q_{TT})^{-1}\mathbf1$ is the vector of expected hitting times.
		Consequently $Q^C$ has nonnegative off-diagonal entries and row sums
		zero. Starting at a core state, each departure is either a direct
		jump or an excursion; erase the excursion time and resume at its
		first core hit. By the Markov property, excursions returning to the
		same core are invisible self-events, while those hitting another
		core give exactly the off-diagonal rate in~\eqref{eq:trace}.
		This gives the trace generator (or equivalently thin the exponential
		departure clock by the return probabilities). The stationary block
		balance on $T$ gives $\pi_T=\pi_CQ_{CT}(-Q_{TT})^{-1}$, where here
		$\pi_C,\pi_T$ denote unnormalized restricted rows. Substitution into
		balance on $C$ gives $\pi_CQ^C=0$. Summing the first equality and
		dividing by $\pi(C)$ proves~\eqref{eq:outside}. Suppose the partition assigns one distinct core to each phase. The original
		phase masses mix the conditional core weights with the phase masses outside
		$C$. The latter component has weight $\pi(T)$, so the total variation distance
		from the core weights is at most $\pi(T)$.
	\end{proof}
	This outside-mass comparison is an absolute total-variation estimate. Relative errors, logarithmic rates and prefactors for exponentially small
	weights require finer estimates.
	
	\begin{proposition}[Relative error of core rates]
		\label{prop:phase-accuracy}
		Partition a finite trace state set $C=\bigsqcup_i C_i$ and let
		$A_i$ be the within-$C_i$ generator formed by dropping inter-core
		transitions and restoring zero row sums. Suppose $A_i$ is irreducible,
		with stationary row $\eta_i$. Let $\mu_i$ be the stationary trace law
		conditional on $C_i$ of positive mass. Put
		\[
		e_i=\max_{x\in C_i}\sum_{y\notin C_i}Q^C(x,y),\qquad
		r_{ij}(x)=\sum_{y\in C_j}Q^C(x,y),\qquad
		\widehat R_{ij}=\eta_i r_{ij}\quad(j\ne i).
		\]
		If $e^{t_i A_i}$ contracts total variation between probability rows
		by a factor $\kappa_i<1$ at some $t_i>0$, then
		\begin{equation*}
			\|\mu_i-\eta_i\|_{\rm TV}\le \frac{t_i e_i}{1-\kappa_i},\qquad
			|R_{ij}-\widehat R_{ij}|\le
			\frac{t_i e_i}{1-\kappa_i}\operatorname{osc}(r_{ij}),
		\end{equation*}
		where $R_{ij}=\mu_i r_{ij}$ are the exact stationary phase flux rates.
		Thus along a sequence with fixed phase count, if for each nonzero
		$\widehat R_{ij}$ the right-hand error bound is $o(\widehat R_{ij})$,
		then every such flux rate has the same relative asymptotics as the
		rate computed using the autonomous within-core equilibrium $\eta_i$.
		An identically zero $\widehat R_{ij}$ forces $r_{ij}=0$ and hence
		$R_{ij}=0$. A sufficient uniform relative condition within phase $i$
		is $t_i e_i/((1-\kappa_i)\min_x\eta_i(x))\to0$. Under the fixed
		strongly connected support and rate-scale hypotheses of
		Theorem~\ref{thm:phase-tree} for the computed rates, these
		conditions determine the stationary phase weights of the trace.
		If the microscopic stationary mass outside $C$ vanishes, the same
		limiting weights hold for any phase partition extending the $C_i$.
	\end{proposition}
	\begin{proof}
		Let $w_i$ be the trace mass of phase $i$. The balance equation on
		$C_i$ reads $w_i\mu_i A_i=\text{outflow row}-\text{inflow row}$.
		Both rows are nonnegative with equal total mass
		$w_i\mu_i\sum_{j\ne i}r_{ij}\le w_i e_i$, by phase balance. Hence
		$\|\mu_i A_i\|_{\rm TV}\le e_i$ for the zero-sum row, where the norm
		is half the $\ell^1$ norm. Integrating $\mu_i A_i e^{s A_i}$ and
		using stochastic contraction gives
		$\|\mu_i e^{t_i A_i}-\mu_i\|_{\rm TV}\le t_i e_i$. By the triangle
		inequality and the assumed contraction relative to $\eta_i$,
		$(1-\kappa_i)\|\mu_i-\eta_i\|_{\rm TV}\le t_i e_i$. Pairing with a
		nonnegative exit-rate function yields the second bound via its
		oscillation. Irreducibility gives $\eta_i(x)>0$ for every state;
		$\operatorname{osc}(r_{ij})\le\max_x r_{ij}(x)\le
		\widehat R_{ij}/\min_x\eta_i(x)$. These facts prove all relative
		claims. The exact flux rates satisfy $w R=0$ by stationarity on
		phase indicators, as in the stationary-conditional flux reduction
		following Theorem~\ref{thm:slow-phase}. On the fixed support graph, relative
		asymptotics therefore permit use of the finite phase-tree formula.
		For a stationary law $\pi$ of the original chain, the full phase
		law is a mixture of the conditional trace weights with weight $\pi(C)$
		and the allocation of the remaining mass $\pi(C^c)$. Its total
		variation distance from the trace weights is at most $\pi(C^c)$,
		as in Theorem~\ref{thm:trace}.
	\end{proof}
	The flux identity $wR=0$ is a stationary balance statement; without additional lumpability or reduction hypotheses, it does not identify an autonomous phase process.
	
	The forest calculation below applies the harmonic tree formula
	\cite{PitmanTang2018} to the jump chain during an excursion and
	then restores the rates of departure from the cores.
	
	\begingroup
	\thickmuskip=5mu plus 7mu
	\begin{theorem}[Forest formulas for trace rates]
		\label{thm:forest-rates}
		Assume a fixed finite off-diagonal support graph of microscopic
		rates, every transient vertex reaching a core, and positive edge
		asymptotics $Q_N(x,y)=c_{xy}\epsilon_N^{a_{xy}}(1+o(1))$ with
		$\epsilon_N\downarrow0$ and finite exponents $a_{xy}\ge0$. For each
		$z\in T$, $y\in C$, let $\mathcal F_y(z)$ be the directed forests
		with one outgoing edge from every vertex of $T$, no outgoing edges
		from $C$, no cycles, and the path from $z$ ending at $y$. Let
		$\mathcal F$ be all such forests without the last condition. Put
		$W_N(F)=\prod_{e\in F}Q_{N,e}$. Then
		\begin{equation}\label{eq:forest-hitting}
			H_N(z,y)=\frac{\sum_{F\in\mathcal F_y(z)} W_N(F)}
			{\sum_{F\in\mathcal F} W_N(F)}.
		\end{equation}
		An empty numerator means zero. For a nonempty family $\mathcal G$
		write $a(\mathcal G)=\min_{F\in\mathcal G}\sum_{e\in F}a_e$ and
		$c(\mathcal G)=\sum_{F:\,\sum a_e=a(\mathcal G)}\prod_{e\in F}c_e$,
		where the sum is over that family. Then every nonzero hitting
		probability has asymptotics
		\[
		H_N(z,y)\sim\frac{c(\mathcal F_y(z))}{c(\mathcal F)}
		\epsilon_N^{a(\mathcal F_y(z))-a(\mathcal F)}.
		\]
		Each nonzero off-diagonal trace rate in~\eqref{eq:trace} is
		therefore asymptotic to a positive coefficient times a power of
		$\epsilon_N$: take the minimum of the direct exponent (if present)
		and the excursion exponents $a_{xz}+a(\mathcal F_y(z))-a(\mathcal F)$,
		adding coefficients at ties. For one core per phase, a strongly
		connected trace graph and vanishing outside mass give the exact
		leading conditional phase weights by Theorem~\ref{thm:phase-tree},
		with the original phase weights converging to the same limiting weights.
		The derivation uses no stationary masses as input to the rates.
	\end{theorem}
	\endgroup
	\begin{proof}
		Fix $N,z$. Modify the finite chain to make every core vertex have
		only an outgoing jump to $z$ of rate one, retaining all outgoing
		transient rates and their diagonals. Every vertex reaches $z$ in
		this modified graph. Hence it has one recurrent communicating class;
		all vertices reachable from $z$ lie in it. The directed spanning-tree formula for stationary weights used in
		Theorem~\ref{thm:phase-tree} assigns zero weight to inaccessible roots.
		To obtain it, add strictly positive rates and let them tend to zero. At least
		one rooted spanning tree has positive weight, so the normalization remains well
		defined. A tree rooted at a core
		$y$ must include the edges from all other cores to $z$. Removing
		these edges leaves precisely a forest in $\mathcal F_y(z)$: if $z$
		ended at another core, the added edge back to $z$ would make a
		cycle. Conversely adding those unit edges to any such forest gives
		a directed spanning tree to $y$. Thus the conditional stationary
		weights of the modified chain on $C$ are the forest ratios.
		Alternatively compute the modified stationary block equations. If
		its total core mass is $w$, the transient row is
		$w e_z^{\mathsf T}(-Q_{TT})^{-1}$, since total core departure rate
		is $w$. Balance at each core gives stationary mass $w H(z,y)$,
		proving~\eqref{eq:forest-hitting}. The denominator is positive
		because each transient vertex can reach the cores, so a forest
		exists (choose successive edges reducing graph distance to $C$).
		
		All sums contain finitely many nonnegative terms; their leading
		powers are given by the minimum exponent and the stated positive
		coefficient. The numerator families are subsets of the denominator
		family, so their exponent differences are nonnegative. Multiplication
		by the initiating rate and addition of the direct rate yield the
		trace asymptotics without cancellation. The final phase statement
		follows from Theorems~\ref{thm:trace} and~\ref{thm:phase-tree}.
		For a changing microscopic graph, this finite sum asymptotic argument
		needs additional uniform estimates; the exact hitting and trace
		identities still hold separately at each size.
	\end{proof}
	
	\begin{example}[Selection by a suppressed excursion]
		\label{ex:excursion}
		Take cores $0,1$ and transient vertex $t$, with rates
		$0\to t$ equal to $\epsilon^a$, $t\to0$ equal to $1$,
		$t\to1$ equal to $\epsilon^b$, and $1\to0$ equal to $\epsilon^c$,
		where $a,b,c>0$. The next-core hitting probability from $t$ to $1$
		is $\epsilon^b/(1+\epsilon^b)$. The trace rates are therefore
		$\epsilon^{a+b}/(1+\epsilon^b)$ and $\epsilon^c$. The conditional
		stationary mass at $1$ tends to $0,1/2,1$ according as
		$a+b>c$, $a+b=c$, or $a+b<c$. Outside mass is bounded by
		$\epsilon^a$, using~\eqref{eq:outside}. The exponent $a+b$
		comes from an initiating transition and a competing escape probability,
		not from the initiating rate alone.
	\end{example}
	
	\subsection{Large deviations for nonreversible group updates}
	\label{nrs:sec:nonreversible}
	
	We return to the original updates of
	Theorems~\ref{ccc:thm:threshold} and~\ref{ccc:thm:separation}.
	Corollary~\ref{ccc:cor:stationary} gives the stationary marginal.
	We now ask which phases the full dynamics select.
	For \eqref{ccc:eq:rates} fix one occupied $H$-orbit of mass one,
	$k=[H:C]\ge2$, $m=|C|>2$,
	$q=km$, and $\mu,\lambda>0$. All architecture parameters are fixed as
	$N\to\infty$. Label its states by $(b,i)$, $1\le b\le k$, $1\le i\le m$;
	no transversal-dependent copying is added. Let $u=(u_x)$ denote a
	probability vector on these $q$ states. Define $a=\lambda/k^2$,
	$\mu_c=a/m$ and $\mu_{\rm sn}=am/(4(m-1))$ as in
	Theorem~\ref{ccc:thm:threshold}. The rates per unit population for the
	empirical process are
	\begin{equation*}
		a_{xy}(u)=u_x\left(\mu/q+\lambda u_y^2
		1_{\{b(x)=b(y)\}}\right),\quad x\ne y.
	\end{equation*}
	The per-cell rates $c_{xy}(u)=\mu/q+\lambda u_y^2 1_{\{b(x)=b(y)\}}$
	are uniformly positive; the empirical flux rates $a_{xy}=u_xc_{xy}$ can
	vanish at the simplex boundary. Write $B(u)$ for the drift \eqref{ccc:eq:drift}, $e_x$ for the
	coordinate vectors, and $\Delta$ for the probability simplex. The
	Hamiltonian and its tangent-space Legendre transform are
	\begin{align}
		\mathscr H(u,\xi)&=\sum_{x\ne y}a_{xy}(u)
		(e^{\xi_y-\xi_x}-1),\label{nrs:eq:ham}\\
		\mathscr L(u,v)&=\sup_\xi\{\xi\cdot v-\mathscr H(u,\xi)\}.
		\notag
	\end{align}
	The action of an absolutely continuous simplex path $u:[0,T]\to\Delta$
	is $\int_0^T\mathscr L(u,\dot u)\,dt$; other paths have infinite action.
	Denote by $\mathscr V(x,y)$ the infimum of this action over finite-time
	paths from $x$ to $y$. In the interior, the equivalent flux
	representation minimizes $\sum_{x\ne y}\ell(j_{xy}|a_{xy}(u))$ subject
	to $v=\sum j_{xy}(e_y-e_x)$, $j_{xy}\ge0$, with
	$\ell(j|a)=j\log(j/a)-j+a$. Set $\ell(0|a)=a$ and $\ell(j|0)=+\infty$ for $j>0$. For fixed $u$,
	the minimum as a function of $v$ is proper, convex and lower
	semicontinuous. Bounded cost bounds all fluxes by entropy duality, so
	limits of minimizing sequences retain feasibility. Its convex conjugate
	is exactly \eqref{nrs:eq:ham}, by taking the independent one-edge
	suprema. Convex biconjugation~\cite{Rockafellar1970} gives the formula
	on every face of $\Delta$. To construct a measurable minimizing flux
	along a finite-cost path, proceed as follows. On each of the finitely many patterns of positive
	nominal rates, enumerate rational nonnegative flux vectors supported
	on those edges. At accuracy $1/n$ take the first whose divergence
	differs from $v$ by less than $1/n$ and whose cost is below
	$\mathscr L(u,v)+1/n$. These choices exist by continuity in the
	allowed fluxes, including zero, and are measurable since the dual
	supremum may be taken over rational momenta. At each finite-cost
	point the chosen sequence is bounded, and every limit point is
	feasible and minimizes the cost. Strict convexity on the allowed
	edges gives uniqueness and hence pointwise convergence. Choose the
	nominal flux on any exceptional time set of measure zero.
	
	Put $l_{xy}=j_{xy}/u_x$ where $u_x>0$
	and take the original rate when $u_x=0$, where finite cost forces
	$j_{xy}=0$ almost everywhere. Then $\dot u=l^{\mathsf T}u$ with
	row sums of $l$ zero, and the cost is precisely the controlled-rate
	integral of \cite[Eq.~(2.8)]{BorkarSundaresan2012}. Conversely every such
	control gives feasible fluxes. This identification uses integrability
	of the fluxes, with no positive lower bound on the empirical masses.
	
	Zero action recovers the mean-field law. To apply Borkar and
	Sundaresan~\cite[Theorems~2.1--2.2]{BorkarSundaresan2012}, we verify recurrence
	for these nonreversible rates.
	
	\begin{lemma}[Lyapunov control of zero-action classes]
		\label{nrs:lem:classes}
		Every deterministic equilibrium $e$ is an interior point. For each
		such $e$ its equivalence class under mutual zero quasipotential is
		exactly $\{e\}$: if $\mathscr V(e,x)=\mathscr V(x,e)=0$, then $x=e$.
	\end{lemma}
	\begin{proof}
		There are finitely many equilibria and every trajectory converges to
		one by Theorem~\ref{ccc:thm:threshold}. The drift satisfies
		$B_y(u)\ge\mu/q-(\mu+\lambda)u_y$, so all equilibria have strictly
		positive coordinates. The same scalar inequality gives a uniform
		positive lower bound at time one from any initial state.
		
		We first give a uniform small-action estimate. On an interval of
		length at most one, let $E_0$ be the action and use approximately
		minimizing nonnegative fluxes. The sum of the nominal fluxes is
		uniformly bounded. The inequalities
		\[
		j\le\ell(j|a)+(e^1-1)a,\qquad
		(j-a)^2\le2(j+a)\ell(j|a)
		\]
		follow from entropy duality and the elementary scalar logarithm
		inequality, respectively (and extend to zero by the entropy
		conventions). Cauchy--Schwarz therefore bounds the integral of the
		absolute flux errors by $C(\sqrt{E_0}+E_0)$, uniformly over these
		intervals. Since $B$ is Lipschitz, Gronwall's inequality gives the
		same bound, with an enlarged constant, for the distance of a controlled
		path from the native trajectory with the same initial value, throughout
		the interval. Taking approximating fluxes proves the estimate for the
		action itself. For a path starting at a fixed equilibrium with total
		action tending to zero, compare on $[0,1]$ to that equilibrium and
		at each later time to the trajectory starting one unit of time earlier.
		The scalar lower bound shows that all such paths, of arbitrary durations,
		remain in one compact interior set $\Delta_\delta=\{u:u_x\ge\delta\}$
		for sufficiently small total action, with $\delta>0$ independent of duration.
		
		On a compact interior set write $w_b=\sum_i u_{bi}$, $p_{bi}=u_{bi}/w_b$,
		and $w_0=1/k$. The exact equations \eqref{ccc:eq:projection} and
		\eqref{ccc:eq:nonaut} give
		\[
		\dot w_b=\mu(w_0-w_b),\qquad
		\dot p_{bi}=p_{bi}\big(\partial_i V_{w_b}(p_b)
		-\sum_jp_{bj}\partial_j V_{w_b}(p_b)\big),
		\]
		where
		\[
		V_w(p)=\frac{\mu}{kmw}\sum_i\log p_i+
		\frac{\lambda w^2}{2}\sum_i p_i^2.
		\]
		Put $V_0=V_{w_0}$ and let $D(p)$ be the variance of its gradient
		coordinates under $p$. On the compact interior set, the difference of
		the two gradients of $V_w$ and $V_0$ is bounded by a constant times
		$|w-w_0|$. Thus the derivative of $V_0(p_b)$, a weighted covariance,
		is at least $D(p_b)/2-C|w_b-w_0|^2$. Choose $c$ sufficiently large in
		\[
		W(u)=\sum_b V_0(p_b)-c\sum_b(w_b-w_0)^2.
		\]
		For constants $c_1,c_2>0$, uniformly on this set,
		\begin{align*}
			\nabla W\cdot B&\ge c_1\mathcal D(u),\\
			\|\nabla_{\!\Delta}W\|^2&\le c_2\mathcal D(u),\\
			\mathcal D(u)&=\sum_b D(p_b)+\sum_b(w_b-w_0)^2.
		\end{align*}
		The second estimate follows because the coordinates $(w,p)$ are smooth
		on the compact interior set and the variance with all probabilities
		bounded below controls the squared norm of the tangent gradient of
		$V_0$. The nonnegative $\mathcal D$ vanishes precisely at equilibria.
		Here and below gradients may be taken on the affine tangent space of
		$\Delta$, since adding a constant to a momentum does not change
		\eqref{nrs:eq:ham}. The Hamiltonian has bounded momentum Hessian on
		compact momentum sets and $\partial_\xi\mathscr H(u,0)=B(u)$.
		Consequently, for sufficiently small $\epsilon>0$,
		\begin{equation}\label{nrs:eq:subsolution}
			\mathscr H(u,-\epsilon\nabla W(u))\le0
			\quad (u\in\Delta_\delta).
		\end{equation}
		By Legendre duality every path segment in this set costs at least
		$\epsilon(W(u_{\rm start})-W(u_{\rm end}))$.
		
		If $x\ne e$ were mutually equivalent to $e$, concatenation would
		produce loops based at $e$, visiting $x$, with total action tending
		to zero. They stay in a common $\Delta_\delta$ by the first estimate.
		Applying \eqref{nrs:eq:subsolution} to both portions of a loop at any
		intermediate point shows that all its $W$-values differ from $W(e)$
		by at most total action divided by $\epsilon$. Every such loop must
		cross a fixed sufficiently small sphere around $e$ containing no
		equilibrium on it and not containing $x$ in its ball. Pass to a
		subsequence of these crossing points converging to $z$ on the sphere.
		Append a unit of waiting at $e$ at the end of each loop, at zero cost.
		The small-action estimate then shows that one unit of time after the
		crossing the points converge to the deterministic time-one image of
		$z$. This image has strictly larger $W$ than $z$, since the limiting
		trajectory stays in $\Delta_\delta$ and $z$ is not stationary. This
		contradicts the uniform $W$-value bound along the loops. Hence the
		mutual zero-action class is a singleton.
	\end{proof}
	
	\begin{theorem}[Stationary large deviations and phase selection]
		\label{nrs:thm:ldp}
		Fix $k,m,\mu,\lambda$ as $N\to\infty$. Let $\mathcal E$ denote the finite deterministic equilibrium set of the original law, and for each $e\in\mathcal E$ define the directed-tree cost
		\[
		T_e=\min_{\mathcal T\text{ rooted at }e}
		\sum_{(f,g)\in\mathcal T}\mathscr V(f,g),
		\]
		where a tree has one outgoing edge at every vertex other than its root,
		and all edges lead to the root. Then the unique stationary empirical
		laws of the original model satisfy a full large-deviation principle (LDP)
		of speed $N$ on $\Delta$ with good rate function
		\begin{equation}\label{nrs:eq:rate}
			I_{\rm nr}(u)=\min_{e\in\mathcal E}
			\{T_e+\mathscr V(e,u)\}-\min_{e\in\mathcal E}T_e.
		\end{equation}
		In particular:
		\begin{enumerate}[label=\textup{(\roman*)}]
			\item If $\mu>\mu_{\rm sn}$ the uniform point $u_*$ is the unique zero,
			and $I_{\rm nr}(u)=\mathscr V(u_*,u)$; the stationary laws converge
			weakly to $\delta_{u_*}$.
			\item If $0<\mu<\mu_c$, the zeros are exactly the $m^k$ equilibria
			obtained by choosing one stable ordered phase in each block, all of
			mass $1/k$. The stationary laws converge weakly to the uniform mixture
			of these $m^k$ atoms.
			\item In the bistability interval $\mu_c<\mu<\mu_{\rm sn}$, provided
			all conditional equilibria are hyperbolic, only stable equilibria can
			be zeros. The directed-tree costs at stable equilibria are constant
			on the classes indexed by the number of ordered blocks, hence selection
			reduces to comparing $k+1$ such costs. This variational criterion leaves the cost comparison, and hence
			the coexistence threshold, undetermined.
			A sufficient explicit hyperbolicity condition is exclusion of
			$\mu=\mu_c$ and the finitely many values
			$\mu=am/[4j(m-j)]$, $1\le j\le m-1$.
		\end{enumerate}
		The contraction of \eqref{nrs:eq:rate} to the block masses is exactly
		$\sum_b w_b\log(kw_b)$, for every positive mutation rate.
	\end{theorem}
	\begin{proof}
		\textit{Rate formula for (i)--(iii).}~The empirical proportions have jumps $(e_y-e_x)/N$ at
		rates $Na_{xy}(u)$. Indeed the two samples in
		\eqref{ccc:eq:rates} are independent draws with replacement. The
		complete directed graph is irreducible. The single-cell rates have
		Lipschitz constant at most $2\lambda$ in the supremum norm and lie
		in $[\mu/q,\mu/q+\lambda]$, uniformly in $N$. This verifies (A1)--(A3)
		of \cite{BorkarSundaresan2012}, including at unoccupied source states.
		Irreducibility on the prescribed orbit gives uniqueness at each $N$.
		
		For (B), take $K_e=\{e\}$ for \emph{all} equilibria, including unstable
		and degenerate ones. These sets are compact and finite in number.
		Waiting gives zero self-cost, and Lemma~\ref{nrs:lem:classes}
		excludes equivalence to any point outside the singleton.
		Theorem~\ref{ccc:thm:threshold} gives convergence to one equilibrium
		even from faces, so every omega-limit set is contained in a single
		$K_e$. No hyperbolicity condition enters this step. In
		\cite[Eqs.~(2.11)--(2.14), Theorem~2.2]{BorkarSundaresan2012}
		the tree edges use unrestricted quasipotentials directed toward the
		root. In particular the offsets are $T_e-\min_fT_f$. To see why restrictions on intermediate visits give the same
		minimum here, approximate each tree edge by a finite-time path to
		within an arbitrary positive error. Record successive visits to
		\emph{different} equilibria. There are finitely many such visits by
		uniform continuity and positive separation of the finite equilibrium
		set. On each leg start at the last visit to its departure equilibrium
		and stop at the first visit to the next one. Each such leg avoids all
		equilibria in its interior, and discarded portions have nonnegative
		cost. The resulting directed graph still connects each vertex to
		the root. Keeping one outgoing edge that reduces graph distance to
		the root gives a tree of no greater cost. Let the approximation
		error decrease to zero. The converse follows by allowing all paths.
		
		The remaining term in the theorem is the cost
		on a backward half-line tending to the chosen equilibrium.
		
		This action is exactly $\mathscr V(e,u)$. For a finite-cost path
		$v$ from $e$ to $u$ on $[0,T]$, take the minimizing control $l$
		from the flux representation. Set $\widehat v(t)=v(T-t)$ and
		$\widehat l(t)=l(T-t)$ on $[0,T]$. Then
		$\dot{\widehat v}=-\widehat l^{\mathsf T}\widehat v$ almost everywhere,
		and the cost is unchanged by substitution in the time integral.
		Continue at $e$ with the native rates at zero cost.
		Conversely a reverse path tending to $e$
		may be truncated sufficiently close to $e$ and connected to $e$ by a
		path with arbitrarily small action. Such local connections exist
		because the equilibrium is interior and all rates between distinct
		states there are strictly positive; straight segments of duration
		proportional to their length can be realized by bounded nonnegative
		fluxes on a compact interior neighborhood. Indeed, send the negative
		components of the unit tangent velocity to the positive ones in
		amounts matching their magnitudes. The required fluxes are bounded,
		and the nominal rates in that neighborhood are bounded away from
		zero. Reversing the truncated segment after this connection gives
		a finite path to $u$ whose cost exceeds the half-line cost by at
		most the cost of the connection. This proves
		\eqref{nrs:eq:rate}, including its statement on the boundary by the
		general theorem. \par
		\noindent\textit{Block contraction.}~The contraction to block masses is the multinomial
		large-deviation rate of Corollary~\ref{ccc:cor:stationary}, by uniqueness
		of rate functions under contraction.
		
		\noindent\textit{Stability and case (i).}~At any exponentially stable equilibrium, $W$ from the preceding proof has a
		strict local maximum. On the equal-mass slice, each conditional vector field is
		the gradient of $V_0$ for the positive simplex replicator metric. Negative
		eigenvalues therefore give a negative definite tangent Hessian of $V_0$. In $(w,p)$ coordinates the additional negative
		quadratic block-mass term is independent of $p$. By
		\eqref{nrs:eq:subsolution}, escape from any sufficiently small closed
		ball about this equilibrium has strictly positive cost. Thus
		$\mathscr V(e,u)>0$ for every $u\ne e$ when $e$ is exponentially stable.
		Above the upper spinodal there is only the uniform equilibrium and it
		is exponentially stable, proving (i).
		
		\noindent\textit{Cases (ii) and (iii).}~Below the lower spinodal, every nonstable equilibrium has zero cost
		to some stable ordered product equilibrium. To see this, perturb it
		arbitrarily slightly on the equal-mass slice so that every block has
		pairwise distinct conditional coordinates. The equation of their
		difference is
		\[
		\frac d{dt}(p_i-p_j)=
		[-\mu+a(p_i+p_j-\sum_\ell p_\ell^2)](p_i-p_j).
		\]
		Their strict order is preserved. At the uniform equilibrium the
		coefficient is positive below $\mu_c$. At a two-value equilibrium
		with two or more high coordinates $x>y$, the coefficient for two high
		coordinates is $a(x-y)>0$, by the stationary quadratic. Neither type
		can be the limit of distinct coordinates: the corresponding nonzero
		difference would eventually grow exponentially instead of tending to
		zero. The lower one-high root does not give a distinct high coordinate
		below $\mu_c$. Convergence and the equilibrium classification from
		Theorem~\ref{ccc:thm:threshold} therefore force the ordered stable
		limit in every block. Connect the original equilibrium to the perturbed
		point with arbitrarily small cost, follow its zero-cost trajectory,
		and connect to its limiting equilibrium with arbitrarily small cost.
		As there are finitely many limits, some stable one is reached in the
		quasipotential infimum at zero cost. For (iii), the same zero-cost
		conclusion holds under the stated hyperbolicity assumption. For the
		explicit sufficient condition, at a nonuniform stationary point with
		$j$ high coordinates, the within-high and within-low difference
		eigenvalues are $a(x-y)$ and $-a(x-y)$, respectively, when present.
		The remaining tangent direction varies the common high value $x$ and
		common low value $y=(1-jx)/(m-j)$; its eigenvalue vanishes only at a
		repeated root of $xy=\mu/(am)$, since the nonuniform scalar drift
		factors as $(x-y)(a xy-\mu/m)$ times a nonzero positive constant.
		Indeed on that line $\dot x=(m-j)(x-y)(a xy-\mu/m)$ and
		$dy/dx=-j/(m-j)$, so the derivative at a nonuniform root is
		$a(x-y)((m-j)y-jx)$. The repeated-root value is $am/[4j(m-j)]$. The uniform eigenvalue is
		$\mu_c-\mu$. This verifies the sufficiency. Now within the
		invariant equal-mass slice the finite hyperbolic unstable equilibria
		have stable manifolds of smaller dimension, hence their basins have
		Lebesgue measure zero in the equal-mass slice. Nearby points off their finite union converge to
		stable product equilibria. The same small connections prove the claim.
		
		\noindent\textit{Tree comparison for (ii) and (iii).}~If $f$ is a nonstable equilibrium with $\mathscr V(f,e)=0$ for a stable
		$e$, take a minimizing tree rooted at $f$, add the edge $f\to e$ and
		remove the outgoing edge of $e$. This makes a tree rooted at $e$ and
		strictly lowers the cost, since escaping $e$ has positive cost. Thus
		$f$ cannot minimize the directed-tree costs. The symmetry of the actual
		rates under independent permutations of states within each block and
		permutations of the blocks preserves action and tree costs. Below the
		lower spinodal this action is transitive on the stable products; in
		the bistability interval it is transitive for any fixed number of
		ordered blocks. This proves the rate-zero statements using the strictly
		positive escape cost at every stable equilibrium. Concentration on the
		finite zero set follows from the LDP and compactness. In (ii) symmetry
		makes every subsequential weak limit the same uniform mixture, proving
		convergence. In (iii) the selection rule is conditional on the ordering of the tree costs.
		At the spinodals or at nonhyperbolic parameters outside the stated selection
		cases, the conclusion is the rate formula.
	\end{proof}
	
	The tree formula comes from~\cite[Theorem~2.2]{BorkarSundaresan2012}.
	For the present chain, the recurrence and action estimates justify
	its use. Symmetry determines the outer mixtures but leaves $k+1$
	cost classes to compare in the hyperbolic bistable regime.
	
	\paragraph{Stationary phases hidden by one incidence rank.}
	Return to the two architectures of Theorem~\ref{ccc:thm:separation} with one orbit of
	mass one and $k$ common blocks. Fix $m_A=m$, $m_B=pm$ and
	$0<\mu<\lambda/(k^2pm)$ before taking $N\to\infty$.
	The stationary block counts have the same multinomial law at every
	$N$ by Corollary~\ref{ccc:cor:stationary}. In the full stationary limit, however,
	part~(ii) gives $m_i$ choices of the ordered state in each block.
	Writing $L_i$ for the number of atoms and $\mathsf H_i$ for the entropy of
	the index of the limiting atom, we obtain
	\[
	L_A=m^k,\qquad L_B=(pm)^k,\qquad
	L_B/L_A=p^k,\qquad \mathsf H_B-\mathsf H_A=k\log p .
	\]
	Indeed the limiting weights are $1/L_i$, so $\mathsf H_i=\log L_i$.
	Every atom projects to the same uniform block vector. The entropy
	difference measures the choice of phase within the blocks. It
	requires no passage to the limit in the entropy of the finite chain.
	
	Above both saddle-node thresholds part~(i) gives a single limiting
	atom for each architecture. The count in the low-mutation regime
	therefore depends on the dynamics as well as the orbit sizes.
	Between the thresholds one must distinguish the existence of
	attractors from their stationary weights, as in part~(iii).
	
	For the synchronized calculation write
	$F_\theta(p)=\sum_{c=1}^m[-p_c\log p_c+\int_0^{p_c}\log(\theta+u^2)\,du]$
	as in \eqref{rss:eq:potential}. Section~\ref{rss:sec:stationary} derives
	this potential for the reversible variant.
	
	\begin{theorem}[Synchronized action and a one-block bound]
		\label{nrs:thm:action}
		Let $\iota p$ denote the state $u_{bi}=p_i/k$ with the same phase
		probabilities in every block (arbitrary fixed relabelings of phases in
		individual blocks give the same assertion). For an interior probability
		vector $p$ and tangent vector $v$,
		\begin{equation}\label{nrs:eq:action}
			\mathscr L(\iota p,\iota v)=\mathscr L_1(p,v),
		\end{equation}
		where $\mathscr L_1$ is the Legendre transform of the single-block
		Hamiltonian with rates $p_i(\mu/m+a p_j^2)$, $i\ne j$.
		In particular the action of every interior synchronized path is exactly
		its one-block action, not just an approximation. Put
		$\theta=\mu/(am)$ and let $F_\theta$ be the potential of
		Section~\ref{rss:sec:stationary}. If the one-block trajectory from an
		interior $p$ converges to an equilibrium $p^e$, then
		\begin{equation}\label{nrs:eq:upper}
			\mathscr V(\iota p^e,\iota p)\le F_\theta(p^e)-F_\theta(p).
		\end{equation}
		Equality holds for the infimum restricted to interior synchronized
		paths. The argument supplies no lower bound for paths that leave
		this slice.
	\end{theorem}
	\begin{proof}
		In the Legendre supremum at $(\iota p,\iota v)$, average the momentum
		under the block permutations. The linear term is unchanged and the
		Hamiltonian cannot increase by convexity and permutation invariance.
		Thus it suffices to use a momentum $\xi_i$ common to all blocks.
		The sum over all refresh transitions is then
		$\sum_{ij}p_i(\mu/m)(e^{\xi_j-\xi_i}-1)$, and the sum over the same-block
		reinforcement transitions is
		$\sum_{ij}a p_i p_j^2(e^{\xi_j-\xi_i}-1)$. The linear term is $\xi\cdot v$.
		This proves \eqref{nrs:eq:action}. For the one-block Hamiltonian put
		$U=-F_\theta$. Its rates $r_{ij}=p_i(\mu/m+a p_j^2)$ obey
		$r_{ji}/r_{ij}=\exp(\partial_j U-\partial_i U)$ in the interior.
		Thus $\mathscr H_1(p,\nabla U-\xi)=\mathscr H_1(p,\xi)$, and the
		Legendre transform obeys
		$\mathscr L_1(p,v)-\mathscr L_1(p,-v)=\nabla U\cdot v$.
		In particular $\mathscr H_1(p,\nabla U)=0$, giving the lower bound
		$U(p)-U(p^e)$ for every interior synchronized path. Reverse the native
		one-block trajectory from $p$ toward $p^e$: on this reversed path the
		cost equals the increase of $U$, because its forward velocity had
		zero cost. Truncate near $p^e$ and connect from $p^e$ at arbitrarily
		small action using interior positivity of rates. This attains the
		lower bound in the infimum. The full infimum permits all these paths,
		so \eqref{nrs:eq:upper} follows. The identity is on the synchronized
		slice only; other paths may use asynchronous masses or phases.
	\end{proof}
	
	Theorem~\ref{nrs:thm:action} leaves open whether asynchronous paths
	lower the restricted cost. Its upper bound alone does not rank the
	trees of Theorem~\ref{nrs:thm:ldp}. Even equal exponents can have
	different prefactors. Growing architectures require uniform estimates.
	
	\subsection{Phase selection in a reversible commutator model}
	\label{rss:sec:stationary}
	To go beyond the stationary marginal in Corollary~\ref{ccc:cor:stationary},
	we introduce a reversible law marking the highest commutator coordinate. It
	preserves the lower process and matches the mean-field thresholds at equal
	block masses. Its rates yield a different potential, analyzed by types and
	Laplace estimates as in mean-field spin systems~\cite{EllisWang1990}.
	
	\begin{proposition}[Nonreversibility with multiple blocks]
		\label{rss:prop:nonreversible}
		Restrict the model of Section~\ref{ccc:sec:critical} to a single occupied
		$H$-orbit of mass one with $k=[H:C]\ge2$ commutator orbits of size
		$m=|C|\ge2$. For $N\ge2$ and $\mu,\lambda>0$, its labelled finite chain
		is irreducible and is not reversible. The same is true of its empirical
		count chain. Thus a product-form reversible computation for the one-block
		model cannot simply be applied to the full multi-block law.
	\end{proposition}
	\begin{proof}
		Every cell can be moved to any phase by the positive uniform refresh,
		so both chains are irreducible. On labelled states, transitions between
		different $C$-orbits have the same rate $\mu/(km)$ in both directions.
		Their edges alone connect the entire labelled state space: to change
		a single cell within its present block, use an intermediate state in
		another block. A reversible law must therefore be uniform on labelled
		states. But a transition from the configuration with every cell at $x$
		to one with a specified cell at $y\ne x$ in $Cx$ has rate $\mu/(km)$;
		its reverse rate is $\mu/(km)+\lambda((N-1)/N)^2$. This contradicts
		uniform detailed balance. For the count chain the cross-block rates
		are $n_x\mu/(km)$ and $(n_y+1)\mu/(km)$ in reverse; their connected
		edge graph forces the multinomial weights $N!/\prod_z n_z!$ up to a
		constant. The same within-block move violates detailed balance after
		canceling the multiplicity factor. Hence the count chain is not
		reversible either. This does not rule out some other explicit
		nonreversible stationary solution.
	\end{proof}
	
	\paragraph{A different native law with independent marked coordinates.}
	Fix an occupied orbit $O=Hx$ and take $C=\gamma_h(H)$ as before. More
	generally the following construction works for any normal subgroup
	$C\trianglelefteq H$ with $m\ge3$. Choose a marked transversal
	$(r_b)_{b\in H/C}$, so that every state of $O$ has the unique form
	$c r_bx$ with $c\in C$. This identifies $O$ with a product of a
	$k$-state block label and an $m$-state phase label. All $N$ cells are in
	$O$ (mass one). We declare two independent single-cell event mechanisms:
	\begin{enumerate}[label=(\roman*)]
		\item refresh the block $b$ to any block $b'$ at rate $\mu/k$, keeping
		$c$ fixed;
		\item change $c$ to any $c'\ne c$ at rate
		\begin{equation}\label{rss:eq:rate}
			w_N(n_{c'})=\frac\mu m+\lambda\left(\frac{n_{c'}}{kN}\right)^2,
		\end{equation}
		keeping $b$ fixed. Here $n_c$ is the number of cells with marked phase
		$c$, across all blocks.
	\end{enumerate}
	The second rate uses the mean empirical target mass across blocks,
	not the mass of a target state in the cell's own block. Both operations
	are native: the first uses $c r_{b'} r_b^{-1}c^{-1}\in H$, the second
	uses $c'c^{-1}\in C$. These multipliers are composite words in the
	original support operations. The chosen transversal is part of the
	interaction data, and changing it need not preserve this law. Put
	$a=\lambda/k^2>0$, $t=\mu/a>0$, $\theta=t/m$. The marked phase
	marginal has the same mean-field equation as \eqref{ccc:eq:conditional}
	on a mass-one equal-block-mass slice, with coefficient $a$; but now
	it is an exact marginal independently of the block distribution.
	When $k=1$ this is exactly the original one-block model.
	
	\begin{theorem}[Stationary weights and empirical rate function]
		\label{rss:thm:stationary}
		\textup{(i)}~For the marked model \eqref{rss:eq:rate}, $\mu>0$, the block process is
		independent of the phase process at the level of generators. Under the
		unique stationary law the labelled blocks are independent uniform
		labels, independent of the labelled phases. The phase counts have law
		\begin{equation}\label{rss:eq:gibbs}
			\pi_N(n)=\frac1{Z_N(\theta)}\frac{N!}{\prod_c n_c!}
			\prod_c\prod_{j=0}^{n_c-1}(\theta+(j/N)^2),
			\qquad \sum_c n_c=N,
		\end{equation}
		where $Z_N$ is the sum of the numerator over counts. Empty products
		are one. \par
		\noindent\textup{(ii)}~For $p$ in the $m$-simplex define
		\begin{equation}\label{rss:eq:potential}
			F_\theta(p)=\sum_{c=1}^m\left[-p_c\log p_c+
			\int_0^{p_c}\log(\theta+u^2)\,du\right],
			\qquad F_*(\theta)=\max_p F_\theta(p).
		\end{equation}
		Then $N^{-1}\log Z_N\to F_*(\theta)$, and the phase empirical distribution
		has a large-deviation principle of speed $N$ and rate $F_*-F_\theta$.
		\par
		\noindent\textup{(iii)}~For the complete empirical distribution $v=(v_{bc})$ on $O$, with
		$p_c=\sum_b v_{bc}$, the exact stationary rate function is
		\begin{equation}\label{rss:eq:fullrate}
			\mathcal I(v)=F_*(\theta)-F_\theta(p)
			+\sum_{b,c}v_{bc}\log\frac{k v_{bc}}{p_c}.
		\end{equation}
		Terms with $v_{bc}=0$ are zero. Its zeros are precisely $v_{bc}=p_c/k$
		where $p$ maximizes $F_\theta$. The projected block counts still have
		exactly the multinomial stationary distribution of
		Corollary~\ref{ccc:cor:stationary}, including its rate function and
		moment-generating function.
	\end{theorem}
	\begin{proof}
		\textit{(i)}~The two labelled update generators act on different coordinate sets and
		have rates depending only on the respective coordinates; both are
		irreducible for positive mutation. The invariant law of the full
		labelled chain is their product by uniqueness. Let $b_N(l)=\theta+(l/N)^2$.
		If a specified cell changes from phase $c$ to $c'$, its forward and
		reverse rates are $a b_N(n_{c'})$ and $a b_N(n_c-1)$, respectively.
		The labelled weight $\prod_c\prod_{j=0}^{n_c-1}b_N(j)$ changes by exactly
		the ratio $b_N(n_{c'})/b_N(n_c-1)$. This proves detailed balance.
		Counting labelled phase assignments gives \eqref{rss:eq:gibbs}.
		\par
		\noindent\textit{(ii)}~For fixed $\theta>0$ and fixed architecture $(k,m)$, Stirling's estimate and a uniform Riemann
		sum estimate for the smooth function $\log(\theta+u^2)$ give
		\[
		\log\left(\frac{N!}{\prod n_c!}\prod_c\prod_{j<n_c}b_N(j)\right)
		=N F_\theta(n/N)+O(m\log(N+1)),
		\]
		uniformly including zero counts. Since at most $(N+1)^m$ count types
		occur and their normalized grids are dense, the maximum principle for
		finite sums proves the normalization limit and the closed-set upper
		and open-set lower large-deviation bounds. \par
		\noindent\textit{(iii)}~Conditional on the phase
		labels, the block labels are independently uniform. The joint type
		weight, conditional on its phase counts, is
		$k^{-N}\prod_c n_c!/\prod_{b,c}n_{bc}!$. The same uniform estimate and
		polynomial count of joint types give \eqref{rss:eq:fullrate}. The last
		term is a weighted sum of relative entropies of block distributions
		within phases from the uniform block law, hence nonnegative with
		exactly the stated equality condition. The projected law follows
		also directly from the independent refresh mechanism.
	\end{proof}
	Summing rate times jump gives the polynomial drift, with marginals $\dot
	p_c=\mu(1/m-p_c)+a(p_c^2-p_c\sum_jp_j^2)$ and $\dot r_b=\mu(1/k-r_b)$.
	Per-cell rates total at most $2\mu+a$ and squared empirical jumps at most
	$2/N^2$. As in Theorem~\ref{cg:thm:population}, the finite-time $L^2$
	martingale bound before Gronwall is $2\sqrt{2(2\mu+a)T/N}$.
	
	\begin{theorem}[Unique transition and coexistence weights]
		\label{rss:thm:transition}
		For each integer $m\ge3$ there is a unique $\theta_*(m)$ in the open
		interval
		\[
		\theta_c=\frac1{m^2}<\theta_*(m)<\theta_{\rm sn}=\frac1{4(m-1)}.
		\]
		Write $u=(1/m,\dots,1/m)$ and, for $0<\theta<\theta_{\rm sn}$, let
		$o^{(j)}(\theta)$ have high coordinate
		\[
		x=\frac{1+\sqrt{1-4(m-1)\theta}}2,
		\qquad y=\frac{1-x}{m-1}
		\]
		in position $j$ and value $y$ elsewhere. The maximizers of $F_\theta$
		are exactly the $m$ ordered vectors for $0<\theta<\theta_*(m)$;
		$u$ alone for $\theta>\theta_*(m)$; and $u$ together with all $m$
		ordered vectors at equality. The transition is characterized by the
		single scalar equality $F_\theta(o^{(1)})=F_\theta(u)$.
		The stationary normalizing pressure $F_*$ is continuous with a strict
		first-derivative jump at $\theta_*(m)$.
		
		Off coexistence, stationary phase empirical laws converge to the uniform
		mixture of ordered point masses or to the point mass at $u$, respectively.
		At coexistence put, for a maximizing $p$,
		\[
		A(p)=\prod_{c=1}^m\sqrt{\frac{\theta}{p_c(\theta+p_c^2)}},\qquad
		L(p)=\frac{A(p)}{\sqrt{\det(-D^2_{\rm red} F_\theta(p))}},
		\]
		where $D^2_{\rm red}$ is the Hessian in coordinates
		$p_1,\dots,p_{m-1}$ with $p_m=1-\sum_{c<m}p_c$.
		The reduced Hessians $D^2_{\rm red}F_\theta(p)$ are negative definite
		at every listed maximum at coexistence, so the matrices under the
		determinants in $L(p)$ are positive definite. The limiting stationary weight of a maximizing $p$ is
		$L(p)/\sum_{p'}L(p')$ (the sum runs over the $m+1$ maxima).
		The complete empirical laws have the same mixture weights with
		$v_{bc}=p_c/k$ in place of $p$.
	\end{theorem}
	\begin{proof}
		Write $F_\theta=\sum_c f_\theta(p_c)$ with the scalar function from
		\eqref{rss:eq:potential}. A maximizer cannot have a zero coordinate,
		since transferring a small positive mass to it gives a positive
		$-\epsilon\log\epsilon$ term dominating all other changes for fixed
		$\theta>0$. On the interior,
		\[
		f_\theta'(x)=\log((\theta+x^2)/x)-1,\qquad
		f_\theta''(x)=\frac{x^2-\theta}{x(\theta+x^2)}.
		\]
		All stationary positive coordinates therefore solve the same quadratic
		$x^2-bx+\theta=0$ for a constant $b$. If two distinct roots occur,
		write them $x>y$, so $xy=\theta$, $x>\sqrt\theta>y$. At least two high
		coordinates give a positive second variation in their difference
		and exclude a maximum. Thus only one-high-coordinate stationary
		vectors and the uniform vector can maximize. The one-high equation
		is $x(1-x)=(m-1)\theta$. On the line with one high coordinate and all
		others equal, the second derivative at a two-root point is
		\[
		\frac{x-y}{x+y}\left(\frac1x-\frac1{1-x}\right).
		\]
		The lower branch $x<1/2$ is excluded. At $x=1/2$ (saddle-node) the line
		potential is strictly decreasing through that point: for nearby
		$x>y$ the sign of its derivative is the sign of
		$(x-y)(1-\theta/(xy))$, negative on both sides at $\theta_{\rm sn}$.
		This excludes the saddle-node itself as a maximum. On the upper branch
		$x>1/2$, the low-coordinate zero-sum directions have negative second
		variation, and the remaining tangent direction is the line just
		computed (orthogonal for the Hessian). Hence that stationary vector
		is a strict nondegenerate local maximum. The uniform vector has
		negative definite tangent Hessian for $\theta>\theta_c$ and positive
		definite tangent Hessian for $\theta<\theta_c$. At equality its Hessian
		vanishes, but $f'''_{\theta_c}(1/m)>0$ and the tangent vector
		$(m-1,-1,\ldots,-1)$ has positive sum of cubes for $m>2$. The positive
		cubic variation excludes a local maximum at $\theta_c$.
		
		It follows that the gap $\Delta_m(\theta)=F_\theta(o^{(1)}(\theta))-
		F_\theta(u)$ is positive at $\theta_c$ and strictly negative at
		$\theta_{\rm sn}$ (where it is evaluated by continuity). In the open
		interval its derivative is the difference of partial $\theta$ derivatives:
		the derivative of the moving stationary vector contributes zero by the
		constraint. For fixed $\theta$ the function
		$h_\theta(x)=\int_0^x(\theta+v^2)^{-1}dv$ is strictly concave on the
		positive axis. Thus Jensen's strict inequality gives
		$\Delta_m'(\theta)=\sum h_\theta(o_c)-m h_\theta(1/m)<0$.
		There is exactly one crossing, and the pressure, which is the maximum
		of the two branches there, has distinct one-sided derivatives. This
		proves the classification, including all parameter intervals outside
		the bistability region. It also proves the nondegeneracy at coexistence.
		
		The large-deviation bounds force stationary mass into neighborhoods of
		the finitely many maxima. Permutation invariance gives equal weights
		on the ordered ones. For the remaining coexistence comparison, use
		Stirling and the one-sided Euler summation formula locally, uniformly
		in any compact interior neighborhood of a maximum:
		\[
		\frac{N!}{\prod n_c!}\prod_c\prod_{j<n_c}b_N(j)
		=(2\pi N)^{-(m-1)/2} A(p)e^{NF_\theta(p)}(1+O(N^{-1})),\quad p=n/N.
		\]
		Indeed the endpoint correction in each log product is
		$\frac12(\log\theta-\log(\theta+p_c^2))$. Taylor expansion at the
		nondegenerate maximum and the lattice Gaussian sum in the reduced
		coordinates give a contribution proportional to
		$A(p)e^{NF_*}/\sqrt{\det(-D^2_{\rm red}F_\theta(p))}$. For detail,
		restrict first to distances $N^{-2/5}$, on which the cubic error times
		$N$ tends to zero; the mesh in rescaled coordinates is $N^{-1/2}$, so
		its Gaussian Riemann sum converges. The rest of a fixed small
		neighborhood is exponentially smaller by negative definiteness and
		the complement of all such neighborhoods has a strict potential gap.
		The same reduced-coordinate lattice density and common powers of
		$N$ and $2\pi$ occur at each maximum, even if its center is not a grid
		point; the rescaled lattice shifts are at most one mesh in each
		coordinate. Thus the relative prefactors are exactly the displayed
		$L(p)$, proving the claimed normalized weights. The conditional block entropy in
		\eqref{rss:eq:fullrate}, or the conditional multinomial concentration,
		then gives the asserted complete empirical laws.
	\end{proof}
	For this reversible law the pressure uses the normalizer in
	\eqref{rss:eq:gibbs}. Unnormalized rates add $\log a$. In $t=\mu/a$,
	coexistence occurs at $t_*(m)=m\theta_*(m)$ strictly between the spinodals
	$1/m$ and $m/(4(m-1))$.
	
	\begin{theorem}[Stationary separation at arbitrary incidence order]
		\label{rss:thm:separation}
		Let $x_\infty\in(1/2,1)$ be the unique solution of
		$-\log(1-x)=2x$, and put $t_\infty=x_\infty(1-x_\infty)$. Then
		\begin{equation}\label{rss:eq:asymptotic}
			t_*(m)=t_\infty+\pi\sqrt{t_\infty}(1-x_\infty)m^{-1/2}+O(m^{-1})
			\quad(m\to\infty).
		\end{equation}
		For every incidence order $h\ge2$ and prime $p_0>h$, there are two
		architectures over the same finite BCH phase group of class $h$ as in
		Theorem~\ref{ccc:thm:separation}. Their quotients $H/\gamma_h(H)$ are
		isomorphic and their incidence ranks agree below $h$. Under the quotient identification and with matching initial block laws,
		the marked reversible models have identical finite-population block
		path laws. Their stationary block distributions and the corresponding
		large-deviation rate functions also agree. At the same positive $\mu,\lambda$
		one has stationary selection of ordered phases while the other selects
		the uniform phase alone. This also separates their stationary pressures'
		critical mutation parameters. Identical extra disjoint singleton supports may be added to both models to
		obtain this separation. The ordering is proved for the resulting sizes. The
		comparison for arbitrary pairs of small commutator orbits is left undecided.
	\end{theorem}
	\begin{proof}
		Use $t=m\theta$ and denote by $x_m(t)$ the upper-branch value at
		$\theta=t/m$, with $y_m=(1-x_m)/(m-1)$. For $t$ in a compact
		subinterval of $(0,1/4)$,
		$x_m(t)=x(t)+O(m^{-1})$ uniformly, where
		$x(t)=(1+\sqrt{1-4t})/2$. The antiderivative identity
		\[
		\int_0^u\log(\theta+v^2)\,dv
		=u\log(\theta+u^2)-2u+2\sqrt\theta\arctan(u/\sqrt\theta)
		\]
		shows that the ordered-uniform gap at $\theta=t/m$ is
		\begin{align*}
			\Delta_m(t/m)={}&\log\frac{x_m+y_m}{t+1/m}\\
			&+2\sqrt{t/m}\left[\arctan\frac{x_m}{\sqrt{t/m}}
			+(m-1)\arctan\frac{y_m}{\sqrt{t/m}}
			-m\arctan\frac{1/m}{\sqrt{t/m}}\right].
		\end{align*}
		Here $x_my_m=t/m$. The first term is $-\log(1-x(t))+O(m^{-1})$.
		The two small-argument arctangent terms together are $-2x(t)+O(m^{-1})$,
		by $\arctan z=z+O(z^3)$, while the high-coordinate term is
		$\pi\sqrt{t/m}+O(m^{-1})$. Thus the gap equals
		\[
		D(t)+\pi\sqrt t\,m^{-1/2}+O(m^{-1}),\qquad
		D(t)=-\log(1-x(t))-2x(t),
		\]
		uniformly on such intervals. The function of $x$ defining $x_\infty$
		is negative at $1/2$, strictly increasing thereafter and tends to
		infinity at $1$. Therefore $D$ has its unique zero at $t_\infty$ and
		$D'(t_\infty)=-1/(1-x_\infty)$, by differentiating $x(1-x)=t$.
		The unique finite-$m$ crossing of Theorem~\ref{rss:thm:transition}
		lies in a compact interval around this zero for sufficiently large $m$,
		by the opposite signs at its endpoints. The uniform expansion first
		implies $t_*(m)-t_\infty=O(m^{-1/2})$ by the mean value theorem; expanding
		$D$ and $\sqrt t$ there proves \eqref{rss:eq:asymptotic}.
		
		Take the two strictly upper triangular Lie-algebra architectures in
		Theorem~\ref{ccc:thm:separation}, where $d_h=1$ and $r_h$ differs by one.
		Adjoin $l$ fresh coordinates, each with its own singleton support and
		no old support, to both. Their update groups become direct products
		with $l$ copies of the same phase group. In every incidence order the
		rank increases by $l$, so the lower quotient groups remain isomorphic
		and the top commutator orders become $m$ and $p_0m$ with $m\to\infty$.
		Their common lower quotient size $k$ fixes the same $a=\lambda/k^2$.
		By \eqref{rss:eq:asymptotic},
		\[
		t_*(m)-t_*(p_0m)=\pi\sqrt{t_\infty}(1-x_\infty)
		(1-p_0^{-1/2})m^{-1/2}+O(m^{-1})>0
		\]
		for all sufficiently large $l$ at fixed $p_0$. Choose $\mu/a$ strictly
		between these crossings. Theorem~\ref{rss:thm:transition} gives ordered
		stationary selection for the smaller top commutator group and uniform
		selection for the larger. Both models have exactly the same lower
		block generator and stationary marginal by
		Theorem~\ref{rss:thm:stationary}, under the lower quotient identification.
		Take the population limit at fixed architecture. The separate large-$m$
		calculation establishes existence and ordering for suitable architectures.
	\end{proof}
	
	\begin{proposition}[Reversible switching exponent]
		\label{rss:prop:barrier}
		Fix an integer $m\ge3$, $\theta>0$ and the rate factor
		$a=\lambda/k^2>0$ in \eqref{rss:eq:rate}, so $\mu=am\theta$.
		Let $p^{(1)},p^{(2)}$ be distinct global maxima of
		$F_\theta$ from Theorem~\ref{rss:thm:transition}. Choose count types
		$n_N^{(i)}/N\to p^{(i)}$ and denote by $\tau_{n_N^{(2)}}$ the hitting
		time of the second count type from the first in the phase-count chain.
		Define the communication height using continuous simplex paths:
		\[
		H_{12}=\sup_{\gamma:p^{(1)}\leadsto p^{(2)}}\min_{0\le u\le1}
		F_\theta(\gamma(u)).
		\]
		Then the exponential switching time is exactly
		\begin{equation}\label{rss:eq:barrier}
			\lim_{N\to\infty}\frac1N\log
			\mathbb E_{n_N^{(1)}}\tau_{n_N^{(2)}}=F_*(\theta)-H_{12}>0.
		\end{equation}
		The variational formula gives the barrier for the reversible phase marginal.
		Determining an optimizing path in closed form or a transition-time prefactor
		would require a finer calculation. The nonreversible law of
		Section~\ref{ccc:sec:critical} has its own action.
	\end{proposition}
	\begin{proof}
		The count chain is reversible by Theorem~\ref{rss:thm:stationary}.
		For adjacent count types $n,n'$ (one particle moved), write
		$c_N(n,n')=\pi_N(n)q_N(n,n')$ for the symmetric conductance. Every
		positive count rate is between $\mu/m$ and $N(\mu/m+a)$. The uniform
		log-weight estimate therefore gives
		\[
		N^{-1}\log c_N(n,n')=F_\theta(n/N)-F_*+o(1)
		\]
		uniformly over edges. Adjacent normalized counts are at distance
		$O(N^{-1})$, so the same holds with $n'$ or the smaller of the two
		potentials. The number of vertices and edges grows only polynomially
		for fixed $m$. Let $H_N$ be the maximum, over discrete paths between
		the two types, of the minimum vertex potential. Then $H_N\to H_{12}$.
		For the upper bound, interpolate a discrete path linearly and append
		short segments at its ends: uniform continuity of $F_\theta$ changes
		its minimum by $o(1)$. For the lower bound, partition a continuous
		path into finitely many steps of diameter less than an arbitrary
		$\epsilon$ by uniform continuity, approximate the step endpoints by
		grid types, and join consecutive types by unit coordinate transfers.
		Such a path may be chosen coordinatewise between the two endpoint
		types, so it stays in an $O(\epsilon)$ neighborhood of the step.
		Uniform continuity and then $\epsilon\downarrow0$ give the bound.
		
		By the Dirichlet principle~\cite{BovierHollander2015}, the capacity between singleton count types $u,v$ is
		the minimum of the conductance Dirichlet energy
		$\sum_{\{n,n'\}}c_N(n,n')(h(n)-h(n'))^2$ over $h(u)=1,h(v)=0$.
		A maximizing bottleneck path may be taken simple, of polynomial length.
		For any admissible test function, Cauchy--Schwarz on this path
		bounds its energy below by the reciprocal of the sum of the edge
		resistances along the path. Taking the infimum gives the lower
		capacity bound. For the
		upper bound use a cut: take all vertices accessible from $u$ by paths
		whose every edge has minimum endpoint potential $>H_N$ (include $u$
		regardless of its potential). This set omits $v$ and every crossing
		edge has minimum potential at most $H_N$. Its indicator is a feasible
		test function. The uniform edge exponent and polynomial path and cut
		sizes give $N^{-1}\log\operatorname{cap}_N(u,v)\to H_{12}-F_*$.
		The minimizing function is the hitting probability $h(n)=\mathbb
		P_n(\tau_u<\tau_v)$ with the specified boundary values, by harmonicity
		and the Dirichlet principle. If $g(n)=\mathbb E_n\tau_v$, then
		$-\mathcal L_Ng=1$ off $v$ and $g(v)=0$. Reversibility gives
		$\sum_n\pi_N(n)h(n)=\langle h,-\mathcal L_Ng\rangle_{\pi_N}
		=\operatorname{cap}_N(u,v)g(u)$, since $-\mathcal L_Nh$ vanishes off
		the two endpoints. The numerator lies between $\pi_N(u)$ and one,
		and $\pi_N(u)$ is subexponential because its limiting type maximizes
		$F_\theta$. This proves \eqref{rss:eq:barrier}. The maximum set is
		finite, all maxima isolated. Choose disjoint small neighborhoods of
		all maxima; any path between distinct ones leaves their union and
		there encounters a fixed strict potential gap by compactness. This
		establishes positivity.
		If instead the rate factor is $a_N>0$ at fixed $\theta$, every
		rate is multiplied by $a_N/a$. Coupling the same jump sequence
		multiplies every holding time by $a/a_N$. The normalized logarithm
		of the mean hitting time then changes by $N^{-1}\log(a/a_N)$,
		which vanishes for $|\log a_N|=o(N)$.
	\end{proof}
	
	The switching formula concerns reversible phase counts. Criticality here
	depends on the highest commutator orbit and lower quotient sizes. For the
	original law with $k>1$, Section~\ref{nrs:sec:nonreversible} gives a
	variational rate and outer-regime selection. Inside the bistable interval, stationary selection requires a comparison of
	tree costs (Theorem~\ref{nrs:thm:ldp}\textup{(iii)}). The reversible
	barrier formula applies only to the modified law.
	
	\begin{remark}[Stationary weights and coexistence]
		\label{rem:selection-status}
		For the nonreversible chain on a fixed $H$-orbit,
		Theorem~\ref{nrs:thm:ldp} verifies the hypotheses of the stationary
		large-deviation and tree formulas
		\cite[Theorems~2.1--2.2]{BorkarSundaresan2012}. In the bistable
		region the comparison of actions~\cite{HeymannVandenEijnden2008}
		remains variational under the stated hyperbolicity assumption.
		For the separate reversible dynamics, counting and Laplace
		estimates~\cite{EllisWang1990} permit determination of a unique
		transition and of the coexistence weights
		(Theorem~\ref{rss:thm:transition}).
	\end{remark}
	
	\Needspace{12\baselineskip}
	\subsection{Forest estimates on growing state spaces}
	\label{subsec:growing-forests}
	The vertices of the transition network are states of a Markov system, which
	may themselves encode entire assemblies.
	The stationary selection argument of Theorem~\ref{thm:forest-rates} uses
	a finite transition network. As that network grows, many forests with nearly
	minimal cost can compete with a minimizing forest.
	Theorem~\ref{thm:uniform-trace} bounds the logarithmic error in the trace
	rates. Proposition~\ref{prop:phase-stability} transfers rate errors to
	stationary weights.
	
	For $s_N\to\infty$, $s_N>0$, write
	each positive edge rate of a finite generator $Q_N$ as
	\begin{equation}\label{eq:rate-log}
		Q_{N,e}=\exp(-s_N a_{N,e}+\xi_{N,e}),\qquad |\xi_{N,e}|\le b_N.
	\end{equation}
	Absent edges are omitted, and no positive lower bound independent of $N$
	is assumed. Negative $a_{N,e}$ are permitted. Let $C_N$ be a nonempty
	core set, $T_N$ its complement, and $t_N=|T_N|$. Assume that every state
	of $T_N$ hits $C_N$ almost surely. Write $D_N$ for the forest denominator in the
	trace hitting formula, now the sum of the weights of all forests with
	each transient having exactly one outgoing edge and paths ending in cores.
	Write $F_N$ for their number. Let $A_N$ be the minimum sum of exponents
	over these forests.
	
	\begin{theorem}[Uniform logarithmic error for trace rates]
		\label{thm:uniform-trace}
		Fix distinct core states $x,y$ with positive trace rate. To form the numerator
		$N_N(x,y)$, start with the direct edge rate $Q_{N,xy}$ times $D_N$, or zero if
		the edge is absent. For every transient $z$ with $Q_{N,xz}>0$, add $Q_{N,xz}$
		times the forest numerator for hitting $y$ from $z$. Let $G_N(x,y)$
		be the number of terms in this sum when expanded as products, counting
		multiplicity, and $A_N(x,y)$ the minimum exponent sum of these products.
		Then the exact trace rate $R_N(x,y)$ satisfies
		\begin{equation}\label{eq:uniform-trace}
			\left|-s_N^{-1}\log R_N(x,y)-(A_N(x,y)-A_N)\right|
			\le \frac{(2t_N+1)b_N+\max\{\log F_N,\log G_N(x,y)\}}{s_N}.
		\end{equation}
		In particular if the maximum right side tends to zero over all positive
		trace edges, the exponent approximation holds uniformly. If the maximum
		number of outgoing edges at a transient state is $D\ge1$ (allowed to
		depend on $N$), then $F_N\le D^{t_N}$ and
		$G_N(x,y)\le(t_N+1)F_N$. These give a sufficient explicit size condition
		\[
		\frac{(2t_N+1)b_N+t_N\log D+\log(t_N+1)}{s_N}\longrightarrow0.
		\]
		Sharper conditions can use the actual forest counts or their weighted
		near-minimal sums rather than the worst-case degree bound.
	\end{theorem}
	\begin{proof}
		For any nonempty finite sum $Z$ of products of $l$ rates, let $M$ be its
		number of terms and $A$ the minimum total exponent. From
		\eqref{eq:rate-log}, at least one term is at least
		$\exp(-s_N A-lb_N)$ and every term is at most $\exp(-s_N A+lb_N)$.
		Consequently
		\[
		-\frac{lb_N+\log M}{s_N}\le -s_N^{-1}\log Z-A
		\le \frac{lb_N}{s_N}.
		\]
		The trace formula gives $R_N=N_N/D_N$ exactly. The denominator has
		products of length $t_N$ and the numerator products of length $t_N+1$.
		For the signed difference
		$E=-s_N^{-1}\log R_N(x,y)-(A_N(x,y)-A_N)$, subtraction gives
		\[
		-(2t_N+1)b_N-\log G_N(x,y)\le s_N E
		\le (2t_N+1)b_N+\log F_N.
		\]
		Taking the larger absolute endpoint proves~\eqref{eq:uniform-trace}.
		There are at most $D^{t_N}$ choices of one outgoing edge per transient;
		only some are forests. The numerator has at most $t_N+1$ copies or
		subfamilies of these forests with an extra edge. This proves the counts
		and sufficient condition. When $t_N=0$ the empty forest has weight one,
		and the same argument applies. The trace formula is used only at edges
		whose numerator is nonzero.
	\end{proof}
	
	The finite forest identities express hitting probabilities as ratios of
	positive sums~\cite{PitmanTang2018}. Bounds by a largest term and the number of
	terms retain the prefactor and multiplicity errors when the transient set
	grows. This gives a sufficient uniform exponent estimate for the trace rates.
	The hitting probabilities do not determine the duration of excursions.
	Multiplying all rates out of transient states by the same factor $c>0$
	multiplies every forest weight by $c^{t_N}$. The hitting probabilities
	and trace rates are unchanged, while the expected time to reach the
	cores from any transient state is divided by $c$.
	A polynomial number of count states alone need not give $t_N\log D=o(N)$ for
	the outdegree bound above.
	
	\begin{proposition}[Stationary error from rate errors]
		\label{prop:phase-stability}
		Let $R,\widetilde R$ be finite irreducible phase generators with $k$ states,
		the same directed positive edge set, and
		$|\log(\widetilde R_{ij}/R_{ij})|\le\varepsilon$ at every positive edge.
		Let $w,\widetilde w$ be their stationary laws. Then
		\[
		e^{-2(k-1)\varepsilon}\le \frac{\widetilde w_i}{w_i}
		\le e^{2(k-1)\varepsilon},\qquad
		\|\widetilde w-w\|_{\rm TV}\le \tanh((k-1)\varepsilon).
		\]
		Thus for growing phase spaces, $(k_N-1)\varepsilon_N\to0$ suffices for
		stationary transfer without a uniform mixing bound. Alternatively, for a sequence of irreducible trace or phase generators
		on $k_N$ states, write positive off-diagonal rates as $R_{N,e}=\exp(-s_N a'_{N,e}+\xi'_{N,e})$
		with $|\xi'_{N,e}|\le b'_N$. Let $a_i$ be the minimum exponent sum of a
		directed spanning tree rooted at phase $i$, and $a_* = \min_i a_i$.
		If a declared good set of phases includes all minimizing roots, let
		$\Delta=\min_{i\text{ outside good}} a_i-a_*>0$ (the assertion is trivial
		when there are no outside phases). Let $M_{\rm out}$ count all trees
		rooted outside. Then
		\begin{equation}\label{eq:phase-gap}
			w_N(\text{outside})\le M_{\rm out}
			\exp[-s_N\Delta+2(k_N-1)b'_N].
		\end{equation}
		The condition $-s_N\Delta+2(k_N-1)b'_N+\log M_{\rm out}\to-\infty$
		is sufficient for phase concentration (with the outside-empty case
		understood separately). Neither criterion determines tied
		phase weights from exponents alone.
	\end{proposition}
	\begin{proof}
		By the Markov chain tree formula of Theorem~\ref{thm:phase-tree},
		each tree product contains $k-1$ rates. Hence the ratios of corresponding
		unnormalized stationary tree sums lie in
		$[e^{-c},e^c]$, $c=(k-1)\varepsilon$. Dividing by the ratio of normalizing
		sums yields the displayed pointwise ratio bounds. For a likelihood ratio
		$Z$ of mean one in $[a,b]$, $a<1<b$, convexity of $(Z-1)_+$ bounds its
		mean by $(1-a)(b-1)/(b-a)$ (use the chord joining the endpoints).
		With $a=e^{-2c}$, $b=e^{2c}$ this is $\tanh c$; the case $c=0$ is exact.
		For the exponent statement at least one good tree contributes
		$\exp(-s_Na_*-(k_N-1)b'_N)$, whereas each outside tree contributes at most
		$\exp(-s_N(a_*+\Delta)+(k_N-1)b'_N)$. Dividing their summed upper bound
		by the lower bound of the normalizing sum proves~\eqref{eq:phase-gap}.
	\end{proof}
	
	\begin{example}[Excursion multiplicity reverses phase selection]
		\label{ex:entropy-phase}
		Take cores $0,1$ and $L_N=\lfloor e^{\gamma s_N}\rfloor$ transient states
		$z_j$. From core $0$ each excursion starts with rate $e^{-a s_N}$, each
		$z_j$ returns to $0$ at rate one and hits $1$ at rate $e^{-b s_N}$; core
		$1$ returns directly to $0$ at rate $e^{-c s_N}$. Choose $\gamma>0$,
		$a>\gamma$, $b>0$ and $a+b-\gamma<c<a+b$. The exact core trace rates are
		\[
		R_{01}=L_N\frac{e^{-(a+b)s_N}}{1+e^{-bs_N}},\qquad
		R_{10}=e^{-cs_N}.
		\]
		Every individual excursion has exponent $a+b$, but the aggregate forward
		exponent is $a+b-\gamma$. The latter is strictly smaller than $c$, so the
		stationary conditional mass of core $1$ tends to one. A calculation using
		only the minimum single-excursion exponent would instead select core $0$.
		Moreover the stationary outside-to-core mass ratio is at most
		$L_N e^{-a s_N}/(1+e^{-b s_N})\to0$ by~\eqref{eq:outside}; this is
		also selection for the full microscopic stationary law. The growing
		multiplicity is a genuine obstruction to exchanging the fixed-network
		minimum-action formula with a growing-space limit.
	\end{example}
	
	\begin{remark}[Multiplicity of excursions]
		\label{rem:growing-forests-status}
		In a fixed state space, a finite multiplicity can disappear from
		the leading exponential cost~\cite{Young1993}. In
		Example~\ref{ex:entropy-phase} the number of excursions lowers the
		forward cost from $a+b$ to $a+b-\gamma$. This reverses the selected
		phase when $c$ lies strictly between the two costs. The uniform
		estimate in Theorem~\ref{thm:uniform-trace} keeps track of this error.
	\end{remark}

	\startpart{Packaged structure, symmetry and critical dynamics}{part:critical}

	\section{Incidence, symmetry and the visibility of critical modes}
	\label{sec:critical-response}

	Replacing each package by its contributions to pair counts can hide a
	change in a critical parameter. A second loss can occur when an
	observation hides a critical direction. We study both effects and ask
	which changes of coordinates preserve a specified reading.
	
	For the interactions studied here, symmetries preserve incidence,
	admission, supports, channel laws and coefficients. Normal forms,
	invariants and commuting maps describe features of the resulting flow
	\cite{LocalNormalForms,AlgabaEtAl2021,Schwarz1975,BakkerEtAl2021}.
	A change of network coordinates~\cite{GolubitskyStewart2017} may
	mix states distinguished by a readout~\cite{HermannKrener1977}.
	For a linear readout the relevant test is preservation of its
	kernel (Proposition~\ref{prop:observation-descent}).
	
	\subsection{What pair counts reveal about higher-order interactions}
	\label{sec:critical}
	For $u\ne v$ let $Q_{uv}=\#\{J:\{u,v\}\subseteq S_N(J)\}$ and set
	$Q_{uu}=0$. Two families of triples on six labels give the same $Q$.
	We use them here to compare phase boundaries, in
	Theorem~\ref{thm:locking-response} to test a locking response and
	in Theorem~\ref{thm:paschresilience} to compare repair costs. Each
	comparison specifies its own dynamics.
	
	\subsubsection{Pairwise projections and different critical boundaries}\label{subsec:pasch-bifurcation}
	
	\begin{example}[Triple systems with identical pair counts]
		\label{ex:pasch-energy}
		On six labelled units take
		\[
		\mathcal A=\{123,145,246,356\},\qquad
		\mathcal B=\{124,135,236,456\}.
		\]
		These families form a Pasch trade~\cite{KrotovEtAl2016}.
		Every pair occurs equally often in the two families.
		Cozzo~\cite[Example~2, Eqs.~(17)--(19)]{Cozzo2026} uses these
		same labelled triples to distinguish nonlinear update rates.
		Here the three-body observables
		$U_{\mathcal A}(\sigma)=\sum_{K\in\mathcal A}\prod_{i\in K}\sigma_i$
		and $U_{\mathcal B}$ differ. At
		$\sigma=(-1,-1,-1,1,1,1)$ they equal $-4$ and $4$,
		respectively.
	\end{example}
	
	\begin{proposition}[Replication preserves the Pasch contrast]
		\label{prop:pasch-collective}
		Compare two systems of $L$ independent six-unit blocks. Every block
		uses $\mathcal A$ in the first system and $\mathcal B$ in the second. Let each inactive unit $i$
		activate at rate
		\[
		\ell\left(\alpha+\beta\sum_{K\ni i}
		\prod_{j\in K\setminus\{i\}}x_j\right),
		\]
		with $\ell$ a bounded, continuous nonnegative rate function satisfying
		$\ell(\alpha)\ne\ell(\alpha+\beta)$. Deactivation occurs at a common nonnegative rate $\mu$.
		Initially each block has state $(0,1,1,0,0,0)$.
		Let $m_{1,L}(t)$ be the proportion of blocks for which unit 1 is
		active. Then at each fixed $t$, $m_{1,L}(t)$ converges in probability
		to a deterministic limit for either family. Writing $m_1^{\mathcal A}$ and $m_1^{\mathcal B}$ for these
		limits, their initial right derivatives are
		\[
		(m_1^{\mathcal A})^\prime(0+)
		=\ell(\alpha+\beta),\qquad
		(m_1^{\mathcal B})^\prime(0+)
		=\ell(\alpha).
		\]
		The pairwise co-incidence projections of the two interacting
		families remain identical for every $L$.
	\end{proposition}
	\begin{proof}
		The two triple families are a Pasch trade, so every pair occurs
		with the same multiplicity. In the prescribed state, unit 1 is
		inactive. For $\mathcal A$, the triple 123 contributes $x_2x_3=1$
		and 145 contributes zero. For $\mathcal B$, the triples 124 and
		135 each contribute zero. The initial activation rates therefore
		differ as stated. In each system the blocks are independent and
		identically distributed. At every fixed time the law of large
		numbers identifies the limiting fraction with the activation
		probability in a single block, which also equals the expected
		fraction for every $L$. The finite-state generator gives its right
		derivative at zero. The pairwise projection equality
		is unchanged by disjoint replication.
	\end{proof}
	\begin{remark}[Scope of the replicated contrast]
		The pair counts $Q$ agree, yet the limiting activation curves
		differ for all sufficiently small positive times because their
		initial derivatives differ. This transient comparison alone implies
		neither a stationary bifurcation nor a critical exponent.
	\end{remark}
	
	Placing the same triples on the exchange anchors of
	Section~\ref{subsec:conservative-order} tests the threshold in
	Theorem~\ref{thm:pitchfork} beyond transient activation.
	\begin{corollary}[Pasch trades shift pitchfork thresholds]
		\label{cor:pasch-critical}
		Use the two families $\mathcal A,\mathcal B$ of
		Example~\ref{ex:pasch-energy} on the six labelled anchors and set
		$z=(1,1,1,0,0,0)$. Both families have the same weighted pairwise
		co-incidence matrix $Q$, but
		\[
		C_{\mathcal A}(z)=1,\qquad C_{\mathcal B}(z)=0.
		\]
		For the conservative exchange model with $\vartheta>0$, their
		critical parameters are
		\begin{equation*}
			\lambda_c(\mathcal A,z,m_0)
			=\frac{\mu}{(1+\vartheta)(1-2m_0)m_0^2},
			\qquad
			\lambda_c(\mathcal B,z,m_0)
			=\frac{\mu}{(1-2m_0)m_0^2}.
		\end{equation*}
		Hence identical pairwise package incidence does not determine the
		critical boundary within this specified model class. The contrast
		observable $c$ distinguishes the dynamical symmetry breaking, while
		the total density $m$ does not.
	\end{corollary}
	\begin{proof}
		The Pasch trade preserves every pair multiplicity; checking the
		four triples in each family gives the same co-incidence matrix.
		At the stated anchor configuration only the triple $123$ in
		$\mathcal A$ has all three units active, while no triple in
		$\mathcal B$ does. Therefore~\eqref{eq:catalytic-factor} yields
		$\kappa_{\mathcal A}=1+\vartheta$ and
		$\kappa_{\mathcal B}=1$. Substitute these values into
		Theorem~\ref{thm:pitchfork}. The distinction between $m$ and
		$c$ follows from Proposition~\ref{prop:boundary-observation}.
	\end{proof}
	
	In their analysis of pattern formation on hypergraphs, Mouyebe
	and Bloch~\cite{MouyebeBloch2026} distinguish the structural
	information that governs linear onset from that which governs
	nonlinear saturation. In the exchange model, the choice of the
	triple family on six anchors changes the pitchfork threshold by the factor
	$1/(1+\vartheta)$ on the fixed-mass slice, while the mass
	readout remains constant.
	
	On this pair, a single additional observation $C(z)$ resolves the
	ambiguity in $Q$. The ratio $\lambda_c(\mathcal B)/\lambda_c(\mathcal A)
	=1+\vartheta$ measures its effect on the transition. A second choice
	remains even after the architecture is known. Observing only the
	conserved density conceals the bifurcation that the contrast reveals.
	
	\begin{example}[A threshold invisible to pair counts]
		\label{ex:numerical-transition}
		Choose $\mu=1$, $m_0=1/4$, $\vartheta=1$ and $\lambda=24$.
		Then $\lambda_c(\mathcal A)=16$ and
		$\lambda_c(\mathcal B)=32$. On the conserved leaf,
		\[
		\begin{array}{c|c|c}
			&\text{stable contrast equilibria}&\text{stability of }c=0\\\hline
			\mathcal A&c_\pm=\pm1/\sqrt{12}&\text{unstable}\\
			\mathcal B&c=0&\text{stable}
		\end{array}.
		\]
		The pair counts and $m(t)\equiv1/4$ agree, while the zero-contrast
		equilibrium is unstable in $\mathcal A$ and stable in $\mathcal B$.
	\end{example}
	
	\begin{remark}[Information in the threshold]
		\label{rem:scope-phase}
		The static anchor matrix $Q$ is the common observation. Measuring the
		effective exchange rates after observing the anchors may reveal
		$\kappa_{\mathcal A}$. The transition here is a symmetry-breaking
		bifurcation of the limiting dynamics. For related mechanisms of
		bistability in higher-order contagion see \cite{BattistonEtAl2026,IacopiniEtAl2019}.
	\end{remark}
	
	\subsubsection{Observability of critical modes}
	\label{subsec:critical-modes}
	We first ask when an observation preserves \emph{all} critical modes.
	Section~\ref{subsec:interaction-visibility} asks when it detects a
	single contrast. We use the linearization
	and center
	manifold~\cite{Kuznetsov1998,GandhiEtAl2020,NijholtEtAl2017}.
	
	Consider a $C^4$ finite-dimensional family $\dot u=F(u,\lambda)$ on
	an invariant finite-type state space.  For the package-supported law
	\begin{equation*}
		\begin{aligned}
			F_a(u,\lambda)&=(1-u_a)\ell_a(H_a(u,\lambda))
			-\mu_a u_a,\\
			H_a(u,\lambda)&=\alpha_a+\sum_{r\in\mathcal R}
			\sum_{b_2,\ldots,b_r}\kappa^{(r)}_{a;b_2\cdots b_r}(\lambda)
			\prod_{j=2}^r u_{b_j},
		\end{aligned}
	\end{equation*}
	its Jacobian at any equilibrium $u^*$ is explicitly
	\begin{equation*}
		A_{ab}=-\bigl[\ell_a(H_a(u^*))+\mu_a\bigr]\delta_{ab}
		+(1-u_a^*)\ell_a'(H_a(u^*))\,\partial_bH_a(u^*).
	\end{equation*}
	Thus the \emph{interaction coefficients} enter the critical spectral subspace
	along with the incidence cover.  Conservation
	laws, if present, are handled by restricting the system to a prescribed
	invariant leaf before calculating critical eigenvalues.
	
	\begin{definition}[Visibility of critical modes]
		\label{def:critical-visibility}
		At a reference equilibrium $u^*$ and parameter $\lambda_*$, let
		$E_c\subset\mathbb R^d$ be the real generalized spectral subspace
		of $A=D_uF(u^*,\lambda_*)$ belonging to eigenvalues with zero real part.
		Write $k=\dim E_c$ and let $V:\mathbb R^k\to E_c$ be a linear
		isomorphism.  A $C^1$ observation $M$ is \emph{instantaneously
			critical-faithful} when
		\begin{equation}\label{eq:rank-test}
			\operatorname{rank}\bigl[DM(u^*)V\bigr]=k.
		\end{equation}
		This is a first-order condition.  To test whether $M$ is an exact quotient on the full microscopic state space,
		use the fiber criterion of Section~\ref{sec:exact-prediction}.
	\end{definition}
	
	\begin{theorem}[Criterion for observing the center space]
		\label{thm:center-observation}
		Suppose $F$ is $C^4$, $u^*$ is an equilibrium, and $A$ has a
		$k$-dimensional critical subspace and a complementary stable spectral
		subspace (all remaining eigenvalues have strictly negative real part).
		Let $M$ be $C^4$ near $u^*$.  Suppose \eqref{eq:rank-test} holds. For every choice of local $C^4$ center
		manifold $W^c$, there is a neighborhood of $u^*$ in $W^c$ on which $M$ is a
		$C^1$ embedding. On its image the observed flow is \emph{exactly conjugate} to
		the center-manifold flow.  In particular, at the fixed parameter, the local equilibrium and phase-portrait information of the restricted flow is preserved.
		For a smooth parameter-dependent center reduction, retain the parameter as an observed coordinate and require the observation to give a local embedding of the reduced family (equivalently use the extended system $\dot\lambda=0$). Under these additional hypotheses, the bifurcation boundaries and equilibrium branch/stability information determined by that family are preserved.
		
		Conversely, if $\operatorname{rank}(DM(u^*)V)<k$, then $M|_{W^c}$
		possesses no $C^1$ local left inverse at $u^*$.  This converse does
		\emph{not} exclude nonlinear or time-history discrimination.
		Numerical normal-form coefficients depend on the chosen center
		coordinates and need not remain literally unchanged under $M$.
	\end{theorem}
	\begin{proof}
		By the center-manifold theorem, a chosen manifold has a local
		parameterization $u=u^*+Vz+h(z)$ with $h(0)=Dh(0)=0$ and $h(z)$ in
		the stable complement.  The derivative of the observed map
		$\Psi(z)=M(u^*+Vz+h(z))$ at zero is $D\Psi(0)=DM(u^*)V$.
		If this matrix has full column rank, choose $k$ linear combinations
		of the observed coordinates that form a nonsingular $k\times k$
		minor.  The inverse function theorem then makes those combinations
		a local coordinate chart on $W^c$, and the full $\Psi$ is a local
		embedding.  Its pushforward of the center-manifold vector field
		provides exact observed evolution on the embedded image; a smooth
		change of coordinates preserves the local phase portrait. For a parameter-dependent reduction satisfying the stated family-embedding hypothesis, the same pushforward is a parameter-preserving conjugacy of the restricted family.  If $D\Psi(0)$ has deficient rank, a $C^1$
		left inverse would imply the impossible identity
		$D\Psi^{-1}(\Psi(0))D\Psi(0)=I_k$.
	\end{proof}
	
	\subsubsection{Exchange with two critical modes}
	\label{subsec:two-modes}
	Two coupled contrasts with package-supported catalysts give independent
	critical modes and architecture-dependent bifurcation surfaces.
	
	Take two pairs of populations $(A_i,B_i)$, $i=1,2$, with $N$ binary
	units in each population, activation fractions $x_i,y_i$, and
	conserved masses $m_i=(x_i+y_i)/2\in(0,1/2)$.  Let
	$c_i=x_i-y_i$ and let $j\ne i$.  Put
	$\kappa_i=1+\vartheta_i C_{\mathcal H_i}(z_i)>0$, with the
	stationary higher-order anchor incidence specified independently
	as in~\eqref{eq:catalytic-factor}.
	
	For $\lambda_i\ge0$, $\mu_i>0$ and $\gamma\ge0$, define rates of
	conservative exchanges within pair $i$ by
	\begin{equation*}
		\begin{aligned}
			r^{(N)}_{i,+}&=(1-x_i)y_i
			\left[\mu_i+\lambda_i\kappa_i x_i(x_i-N^{-1})
			+\gamma\Xi_j^{(N)}\right],\\
			r^{(N)}_{i,-}&=x_i(1-y_i)
			\left[\mu_i+\lambda_i\kappa_i y_i(y_i-N^{-1})
			+\gamma\Xi_j^{(N)}\right],\\
			\Xi_j^{(N)}&=x_j(x_j-N^{-1})+y_j(y_j-N^{-1}).
		\end{aligned}
	\end{equation*}
	The total event rates are $Nr_{i,\pm}^{(N)}$, and an event changes
	$c_i$ by $\pm2/N$ without changing either $m_i$.  All factors
	are nonnegative on the discrete state space.  The self-reinforcing
	terms require two distinct active catalysts in the receiving
	population; the cross-pair term samples two distinct active units
	from either population of the other pair.  The selected catalyst
	families are typed interaction supports, not necessarily the same
	as Paper III's observation-chart cover.
	
	\begin{theorem}[Coupled cubic limit for two modes]
		\label{thm:two-mode-limit}
		Assume $m_i\in(0,1/2)$ are fixed with compatible integer initial
		counts and $(c_{1,N}(0),c_{2,N}(0))\to(c_1(0),c_2(0))$.  On every
		fixed $[0,T]$ the density process converges in mean uniform norm
		with error $O(N^{-1/2})+O(N^{-1})$ plus the initial error to
		\begin{equation}\label{eq:coupled-cubic}
			\begin{aligned}
				\dot c_i&=c_i\left(a_i-b_i c_i^2-\gamma c_j^2\right),\qquad b_i=\frac{\lambda_i\kappa_i}{2}(1-2m_i),\\
				a_i&=2\left[\lambda_i\kappa_i(1-2m_i)m_i^2
				-\mu_i-2\gamma m_j^2\right].
			\end{aligned}
		\end{equation}
		The invariant rectangle $|c_i|\le2m_i$ is preserved.  The symmetric
		equilibrium is transversely linearly stable when $a_1,a_2<0$;
		it has two simultaneous zero eigenvalues when $a_1=a_2=0$.
		Those codimension-two critical parameter values are
		\begin{equation}\label{eq:codim2-critical}
			\lambda_i^c=
			\frac{\mu_i+2\gamma m_j^2}
			{\kappa_i(1-2m_i)m_i^2},\qquad i\ne j.
		\end{equation}
		For $\mu_i>0$, the coefficients at the simultaneous critical point
		satisfy $b_1^cb_2^c>\gamma^2$.
	\end{theorem}
	\begin{proof}
		The generator drift in the $c_i$ coordinate is
		$2(r_{i,+}^{(N)}-r_{i,-}^{(N)})$.  The earlier one-pair identity
		for the self-catalytic term, together with
		$\Xi_j^{(N)}=2m_j^2+\tfrac12c_j^2-2m_j/N$, gives
		\begin{equation*}
			2(r_{i,+}^{(N)}-r_{i,-}^{(N)})
			=c_i(a_i-b_ic_i^2-\gamma c_j^2)
			+\frac{2\lambda_i\kappa_i}{N}x_iy_ic_i
			+\frac{4\gamma m_j}{N}c_i.
		\end{equation*}
		The correction is uniformly $O(N^{-1})$.  All jump intensities
		are bounded by a constant times $N$ and jump sizes are $2/N$,
		so the two compensated jump martingales have expected suprema
		$O_T(N^{-1/2})$.  A common Lipschitz bound for the cubic vector
		field on the invariant rectangle and Gronwall yield the stated
		finite-time convergence. The discrete exchange rates preserve the
		count rectangle. For the limiting vector field, at $c_i=\pm2m_i$,
		$\dot c_i=\mp4m_i[\mu_i+\gamma(2m_j^2+c_j^2/2)]$, so the limiting
		rectangle is forward invariant independently of the discrete argument.
		The Jacobian at $c=0$ is
		$\mathrm{diag}(a_1,a_2)$, giving~\eqref{eq:codim2-critical}.
		At the critical values,
		$b_i^c=(\mu_i+2\gamma m_j^2)/(2m_i^2)$, so
		$b_1^cb_2^c>\gamma^2$ because $\mu_1,\mu_2>0$.
	\end{proof}
	
	\Needspace{5\baselineskip}
	\begin{proposition}[Visibility of coupled branches]
		\label{prop:mixed-branches}
		For the coefficients of~\eqref{eq:coupled-cubic}, assume $b_1,b_2>0$ and $b_1b_2>\gamma^2$.  Besides the origin,
		there are pure-mode branches
		$c_1^2=a_1/b_1,c_2=0$ (if $a_1>0$) and
		$c_1=0,c_2^2=a_2/b_2$ (if $a_2>0$).
		There are four mixed-mode equilibria precisely when
		\begin{equation}\label{eq:mixed-branch}
			c_1^2=\frac{b_2a_1-\gamma a_2}{b_1b_2-\gamma^2}>0,
			\qquad
			c_2^2=\frac{b_1a_2-\gamma a_1}{b_1b_2-\gamma^2}>0.
		\end{equation}
		Whenever present in the admissible interior, all four mixed
		branches are linearly asymptotically stable on the mass leaf.
		The pure $c_1$ branch is transversely stable if
		$a_2<\gamma a_1/b_1$, and the analogous condition holds for
		the other pure branch.
		
		On the fixed mass leaf, the observation $M=(c_1,c_2)$ is an exact
		macroscopic coordinate map.  Every observation depending only on
		$(m_1,m_2)$ is constant and misses both critical modes.  At the
		simultaneous zero-mode point, one scalar smooth observation cannot
		have a $C^1$ inverse on the two-dimensional critical manifold;
		two independent contrasts meet Theorem~\ref{thm:center-observation}.
	\end{proposition}
	\begin{proof}
		The nonzero equilibrium equations are the linear system in
		$(c_1^2,c_2^2)$ given by
		$b_1c_1^2+\gamma c_2^2=a_1$ and
		$\gamma c_1^2+b_2c_2^2=a_2$.  Its determinant is positive and
		solving gives~\eqref{eq:mixed-branch}.  Any positive
		mixed-mode square satisfies $c_i^2\le a_i/b_i<4m_i^2$
		because $a_i=4m_i^2b_i-2(\mu_i+2\gamma m_j^2)$.
		Thus each branch lies in the admissible interior.  At a mixed branch,
		\[
		D F=-2\begin{pmatrix}
			b_1c_1^2&\gamma c_1c_2\\
			\gamma c_1c_2&b_2c_2^2
		\end{pmatrix},
		\]
		which is negative definite since $b_1b_2>\gamma^2$.
		At a pure $c_1$ branch the transverse eigenvalue is
		$a_2-\gamma a_1/b_1$.  Conservation makes $(m_1,m_2)$
		constant and the $(c_1,c_2)$ coordinates reconstruct
		$(x_1,y_1,x_2,y_2)$ on the mass leaf.  At the codimension-two
		point the center space is two-dimensional; the rank test from
		Theorem~\ref{thm:center-observation} gives the final assertion.
	\end{proof}
	
	\begin{corollary}[A two-mode threshold shift]
		\label{cor:pasch-two-mode}
		Take the Pasch anchors $\mathcal A,\mathcal B$ from
		Corollary~\ref{cor:pasch-critical}, with
		$z=(1,1,1,0,0,0)$, and let the architecture for pair 1 be either
		$\mathcal A$ or $\mathcal B$, while pair 2 has $\kappa_2=1$.
		Set $\vartheta_1=1$, $\mu_1=\mu_2=1$,
		$m_1=m_2=1/4$, and $\gamma=1/2$.  The corresponding
		codimension-two points are
		\begin{equation*}
			(\lambda_1^c,\lambda_2^c)=
			\begin{cases}(17,34),&\mathcal A,\\(34,34),&\mathcal B.
			\end{cases}
		\end{equation*}
		Thus the same static pairwise anchor co-incidence data can support
		different two-mode critical manifolds under the specified
		architecture-dependent catalyst law.  The distinction does not
		imply that measured effective rates are pairwise-indistinguishable.
	\end{corollary}
	\begin{proof}
		At $z$ the two anchors have cubic activities $1$ and $0$,
		so $\kappa_1=2$ or $1$.  Substitution into
		\eqref{eq:codim2-critical} gives
		$\lambda_i^c=34/\kappa_i$ with $\kappa_2=1$.
	\end{proof}
	
	\begin{example}[One or two active modes]
		\label{ex:mixed-mode-pasch}
		With the same parameters, choose $(\lambda_1,\lambda_2)=(24,40)$.
		For architecture $\mathcal A$ the coefficients are
		$(a_1,a_2)=(7/8,3/8)$,
		$(b_1,b_2)=(12,10)$; hence four stable mixed-mode
		branches exist with
		\[
		c_1^2=\frac{137}{1916},\qquad
		c_2^2=\frac{65}{1916}.
		\]
		For architecture $\mathcal B$ we have $a_1=-5/8$ and
		$b_1=6$, while $a_2=3/8$, $b_2=10$; the attracting
		nonzero branches are the two pure second-mode equilibria
		$(c_1,c_2)=(0,\pm\sqrt{3/80})$.
		The macroscopic masses remain $(1/4,1/4)$ in both systems.
		These are exact mathematical model regimes, not observed
		collective transitions.
	\end{example}
	
	\subsubsection{Incidence tensors and critical modes}
	\label{subsec:incidence-critical-geometry}
	How does incidence determine the linearization of
	Theorem~\ref{thm:center-observation} and the leading couplings? We
	project derivatives of a multilinear potential at a common homogeneous
	state. Related work on coupled cells and
	hypernetworks~\cite{StewartEtAl2003,AguiarEtAl2023} includes
	sharp degree bounds for robust synchrony~\cite[Theorems~4.1
	and~5.4]{VonDerGrachtEtAl2023} and the selection of interaction
	statistics by linearization and mode projection~\cite{MouyebeBloch2026}.
	
	\begin{definition}[Co-incidence tensors by order]
		\label{def:coincidence-tensors}
		For a finite weighted $r$-uniform package family $\mathcal K_r$ on $V$
		with weights $w_K\ge0$, write
		\[
		P_r(x)=\sum_{K\in\mathcal K_r}w_K\prod_{i\in K}x_i,
		\qquad
		\Theta^{(s,r)}_{i_1\cdots i_s}
		=\sum_{K\supseteq\{i_1,\ldots,i_s\}}w_K
		\quad(1\le s\le r),
		\]
		for \emph{distinct} indices, and set the tensor entry to zero when an
		index is repeated. The order-two tensor
		$Q^{(r)}=(\Theta^{(2,r)}_{ij})$ has zero diagonal.  We retain the
		interaction order $r$ in the notation: adding different orders before
		comparison can conceal the relevant derivative weights.
	\end{definition}
	
	\begin{theorem}[Incidence determines homogeneous derivatives]
		\label{thm:incidence-jets}
		Consider a $C^R$ finite-dimensional family
		\begin{equation*}
			\dot x_i=F_i(x,\lambda)
			=a_i(x_i,\lambda)+\sum_{r=2}^{R}\lambda_r\,\partial_iP_r(x),
		\end{equation*}
		where the $P_r$ are as above. At a common homogeneous reference
		state $x=t\mathbf1$, the linearization is
		\begin{equation}\label{eq:order-resolved-J}
			J(t,\lambda)=\operatorname{diag}(\partial_xa_i(t,\lambda))
			+\sum_{r=2}^{R}\lambda_rt^{r-2}Q^{(r)}.
		\end{equation}
		For $1\le k\le r-1$, the order-$r$ package derivative before
		multiplication by $\lambda_r$ is
		\begin{equation}\label{eq:jets}
			D^k(\partial_iP_r)(t\mathbf1)[h_1,\ldots,h_k]
			=t^{r-k-1}\!
			\sum_{\substack{j_1,\ldots,j_k\in V\setminus\{i\}\\
					j_\ell\ \mathrm{all\ distinct}}}
			\Theta^{(k+1,r)}_{i j_1\cdots j_k}
			\prod_{\ell=1}^k(h_\ell)_{j_\ell}.
		\end{equation}
		Thus order-two incidence controls the linear package contribution,
		order-three incidence controls its quadratic response, and higher
		co-incidence tensors control the successive nonlinear derivatives.
	\end{theorem}
	\begin{proof}
		Each monomial in $P_r$ is multilinear and contains each vertex of
		its support exactly once. Differentiating $\partial_iP_r$ in $k$
		directions selects $k$ distinct vertices besides $i$; each
		unselected factor equals $t$ at the reference state. Summing over
		packages containing the selected indices gives
		\eqref{eq:jets}. Repeated differentiation of a single coordinate
		vanishes. The $k=1$ case, with the diagonal derivative of the local
		term added, gives~\eqref{eq:order-resolved-J}.
	\end{proof}
	
	\begin{corollary}[Pair incidence fixes the linear spectrum]
		\label{cor:pair-spectrum}
		Suppose two families have the same $Q^{(r)}$ for every active
		interaction order, use the same local functions $a_i$ and
		coefficients $\lambda_r$, and share a homogeneous equilibrium branch
		$t=t(\lambda)$. Then their full Jacobians, spectra, generalized
		critical eigenspaces, and linear stability-loss parameters along that
		branch agree.  If in addition all local derivatives equal a scalar
		$d(t,\lambda)$ and the matrices $Q^{(r)}$ commute, their common
		critical eigenvalues are precisely the zero-real-part members of
		\[
		d(t,\lambda)+\sum_r\lambda_rt^{r-2}q_{r,j},
		\]
		where the $q_{r,j}$ are joint eigenvalues of the commuting symmetric
		matrices. Without commutativity, compute the spectrum of the matrix \emph{sum}
		in~\eqref{eq:order-resolved-J}. Adding independently chosen eigenvalues
		need not give that spectrum.
	\end{corollary}
	\begin{proof}
		Theorem~\ref{thm:incidence-jets} gives identical Jacobians.
		Matching $Q^{(r)}$ also matches the corresponding weighted package
		degrees since $\sum_{j\ne i}Q^{(r)}_{ij}=(r-1)\sum_{K\ni i}w_K$,
		consistent with the assumed common equilibrium branch. Real symmetric
		commuting matrices admit a common orthonormal eigenbasis, proving the
		last assertion.
	\end{proof}
	
	\begin{corollary}[Derivative formulas for continuous kernels]
		\label{cor:continuum-marginals}
		Let the continuum interaction field be
		\[
		\mathcal F(f)(u)=a(u,f(u))+
		\sum_{r=2}^R\lambda_r\int_{[0,1]^{r-1}}
		W_r(u,v_2,\ldots,v_r)\prod_{j=2}^{r}f(v_j)\,d\mathbf v,
		\]
		on $L^\infty([0,1])$, with bounded symmetric kernels. Assume the local term defines a Fr\'echet differentiable map near the constant profile, for example via uniformly bounded local derivatives and uniform differentiability in the second argument, with measurable coefficients and $a(\cdot,t)\in L^\infty$.
		At the constant profile $f=t$, its package-dependent linearization
		is the integral operator with kernel
		\[
		K_t(u,v)=\sum_{r=2}^R
		\lambda_r(r-1)t^{r-2}\overline W_r^{(2)}(u,v),
		\qquad
		\overline W_r^{(2)}(u,v)=
		\int_{[0,1]^{r-2}}W_r(u,v,\mathbf w)\,d\mathbf w.
		\]
		For $1\le k\le r-1$, the $k$th derivative of the order-$r$ package term similarly depends on the
		$(k+1)$-variable marginal $\overline W_r^{(k+1)}$, weighted by
		$(r-1)!/(r-1-k)!\,t^{r-1-k}$. Therefore equality of all
		order-resolved two-variable marginals implies equality of the package-dependent linear operators at the common constant equilibrium (for common $\lambda_r$). Equality of the full linearizations additionally requires equality of the local derivative operators. Higher-order nonlinear responses need not agree.
	\end{corollary}
	\begin{proof}
		Differentiate the finite multilinear integral using boundedness to
		exchange derivatives and integrals. There are
		$(r-1)!/(r-1-k)!$ ordered selections of $k$ factors. Integration
		of the remaining factors produces the corresponding marginal.
	\end{proof}
	
	\subsubsection{Nonlinear mode interactions and symmetry}
	\label{subsec:mode-tensors}
	The linear spectrum leaves the interaction between critical modes undetermined.
	We project the quadratic term onto the center space and examine which couplings
	the symmetries permit.
	
	\begin{proposition}[Quadratic coupling on the center space]
		\label{prop:critical-coupling}
		Let two $C^4$ collective vector fields $F^{A},F^{B}$ possess the
		same equilibrium $u^*$ and the same Jacobian $J$, with a semisimple
		zero eigenspace $E_c$ and a stable invariant complement. Let $k=\dim E_c$ and let
		$V:\mathbb R^k\to E_c$ and $W:\mathbb R^d\to\mathbb R^k$ satisfy
		$WV=I_k$, $JV=0$, and $WJ=0$. In the aligned center coordinates,
		the quadratic terms of the reduced flows differ by
		\begin{equation}\label{eq:projected-coupling}
			g_A^{[2]}(z)-g_B^{[2]}(z)
			=\frac12W\left(D^2F^A(u^*)-D^2F^B(u^*)\right)[Vz,Vz].
		\end{equation}
		For self-adjoint gradient vector fields with an orthonormal critical
		basis $V$ and equal pairwise triple-incidence matrices, the
		triple-interaction contribution is
		\begin{equation}\label{eq:pasch-center-projection}
			g_A^{[2]}(z)-g_B^{[2]}(z)
			=\lambda\nabla_z\bigl[(P_3^A-P_3^B)(Vz)\bigr],
		\end{equation}
		provided the local terms are the same and the only difference is in
		those triple-package potentials. For $\lambda\ne0$, a nonzero restricted cubic
		polynomial therefore distinguishes the \emph{quadratic reduced jets}
		in the fixed labelled mode coordinates. A difference between these jets alone leaves the bifurcation types, critical
		parameters and conjugacy of the flows undecided.
	\end{proposition}
	\begin{proof}
		On a center manifold write $u-u^*=Vz+h(z)$ with $h(z)=O(\|z\|^2)$
		in the stable complement. This complement is $\operatorname{ran}J$
		by semisimplicity and invertibility of the stable block. Thus
		$WJ=0$ gives $Wh=0$ and $z=W(u-u^*)$. The quadratic term in
		$W F(u^*+Vz+h(z))$ is $\frac12WD^2F(u^*)[Vz,Vz]$; the quadratic
		stable correction contributes only at higher order. Subtraction
		gives~\eqref{eq:projected-coupling}. In the gradient case,
		$W=V^\top$, and $V^\top\nabla_xP(Vz)=\nabla_zP(Vz)$. The common equilibrium and Jacobian cancel the constant and linear
		Taylor differences of the full fields. For $\lambda\ne0$ these are
		also the constant and linear differences of the triple gradients,
		since the local terms agree. The second derivative of a homogeneous
		quadratic gradient is constant, so its quadratic Taylor difference
		is $\nabla(P_3^A-P_3^B)(Vz)$. For $\lambda=0$ both sides vanish.
		This proves~\eqref{eq:pasch-center-projection}.
	\end{proof}
	
	\begin{proposition}[Symmetry restricts mode coupling]
		\label{prop:equivariant-selection}
		Let a finite permutation group $G$ preserve the weighted packages
		and their interaction law, $F(gx)=gF(x)$, and fix an equilibrium $u^*$.
		Then each existing $D^kF(u^*)$ intertwines the group actions,
		including the linearization at $k=1$. A coupling into $E_\sigma$
		requires
		$\operatorname{Hom}_G(E_{\rho_1}\otimes\cdots\otimes
		E_{\rho_k},E_\sigma)\ne0$.
		For an involution, inputs of parities $\epsilon_1,\ldots,\epsilon_k$
		have zero output in the parity opposite to $\prod_j\epsilon_j$.
	\end{proposition}
	\begin{proof}
		Differentiate the equivariance identity at the fixed point and
		project to the indicated invariant subspaces. For background on
		equivariant Taylor terms see~\cite{ArjevaniField2022}.
	\end{proof}
	
	\begin{example}[Equal spectra with different quadratic terms]
		\label{ex:pasch-critical-tensor}
		Take $\mathcal A,\mathcal B$ from Example~\ref{ex:pasch-energy},
		with unit weights. The common pairwise matrix $Q$ has spectrum
		\[
		\operatorname{spec}(Q)=\{4,-2,-2,0,0,0\},
		\]
		and its three-dimensional null space has orthonormal basis
		\[
		v_1=(e_1-e_6)/\sqrt2,\quad
		v_2=(e_2-e_5)/\sqrt2,\quad
		v_3=(e_3-e_4)/\sqrt2.
		\]
		Writing $V=(v_1,v_2,v_3)$ and $z=(z_1,z_2,z_3)$ gives the exact
		restrictions
		\begin{equation*}
			P_{\mathcal A}(Vz)=\sqrt2\,z_1z_2z_3,
			\qquad
			P_{\mathcal B}(Vz)=-\sqrt2\,z_1z_2z_3.
		\end{equation*}
		To realize this common critical subspace, consider the explicit
		local polynomial collective model
		\begin{equation}\label{eq:tuned-critical-model}
			\dot y=(-Q^2+\eta\Pi_0)y
			+\gamma\nabla P_{\mathcal H}(y)
			-\delta\|y\|^2y,
			\quad \mathcal H\in\{\mathcal A,\mathcal B\},
		\end{equation}
		where $\Pi_0=VV^\top$, $\gamma\ne0$, and $\delta>0$.
		The state $y=0$ is an equilibrium, with the same linearization
		for both architectures. At $\eta=0$ its center subspace is
		$\ker Q$ and all complementary eigenvalues are negative.
		The center-manifold equations begin
		\begin{equation}\label{eq:pasch-quadratic-modes}
			\begin{split}
				\dot z_1&=\phantom{\pm}\eta z_1\ \pm\sqrt2\gamma z_2z_3
				+O(\|z\|^3),\\
				\dot z_2&=\phantom{\pm}\eta z_2\ \pm\sqrt2\gamma z_1z_3
				+O(\|z\|^3),\\
				\dot z_3&=\phantom{\pm}\eta z_3\ \pm\sqrt2\gamma z_1z_2
				+O(\|z\|^3),
			\end{split}
		\end{equation}
		where $+$ corresponds to $\mathcal A$ and $-$ to $\mathcal B$,
		with the expansion evaluated at the critical parameter $\eta=0$
		(the $\eta z_i$ terms indicate the parameter-dependent linear part).
		This is a \emph{three-critical-mode} interaction invisible to the
		common pairwise linearization.
		
		Swapping vertices $3$ and
		$4$ sends $\mathcal A$ to $\mathcal B$, preserves $Q$ and $\Pi_0$,
		and conjugates the full vector fields in
		\eqref{eq:tuned-critical-model}. Accordingly, the opposite
		signs in~\eqref{eq:pasch-quadratic-modes} describe different
		\emph{labelled} critical-mode tensors, but do not by themselves
		establish inequivalent bifurcation types. The distinct critical
		thresholds in Corollary~\ref{cor:pasch-two-mode} arise instead
		from a fixed, inhomogeneous anchor and its specified catalyst law;
		the common-homogeneous-equilibrium hypothesis of
		Corollary~\ref{cor:pair-spectrum} does not apply there.
	\end{example}
	
	\subsubsection{Detection of higher-order interactions}
	\label{subsec:interaction-visibility}
	Can observations distinguish mechanisms with identical pairwise incidence?
	The answer depends on the dynamics and admissible states. For related
	visibility and reconstruction problems
	see~\cite{DelabaysEtAl2025,MouyebeBloch2026,IacopiniEtAl2019}.
	
	\begin{definition}[First-order structural visibility]
		\label{def:visibility}
		Let $F_{\mathcal A},F_{\mathcal B}$ be $C^1$ vector fields on the same
		admissible state space, arising from two interaction assignments with the
		same declared pairwise projection $Q$. For a $C^1$ observable
		$M:X\to\mathbb R^d$, define the \emph{instantaneous structural contrast}
		\[
		\Xi_M(x;\mathcal A,\mathcal B)
		:=DM(x)\bigl[F_{\mathcal A}(x)-F_{\mathcal B}(x)\bigr].
		\]
		We say that $M$ retains this interaction contrast at $x$ to first
		order when $\Xi_M(x;\mathcal A,\mathcal B)\ne0$. This test measures first-order sensitivity of $M$ to the interaction contrast
		in the \emph{specified model}. It leaves exact autonomy of $M$ and the
		occurrence of a bifurcation undecided.
	\end{definition}
	
	\begin{proposition}[Obstruction to first-order visibility]
		\label{prop:visibility-obstruction}
		At any common initial state $x$ where
		$\Xi_M(x;\mathcal A,\mathcal B)\ne0$, the trajectories of the
		observed systems differ for sufficiently small positive times.
		In particular, no single autonomous law
		$\dot m=G(m,Q)$ can reproduce the observed derivatives for
		both mechanisms at their common initial observation $M(x)$.
		If $\Xi_M(x;\mathcal A,\mathcal B)=0$, no conclusion about
		higher-order temporal distinguishability follows.
	\end{proposition}
	\begin{proof}
		By the chain rule, for the two flows $S_t^{\mathcal A}$ and
		$S_t^{\mathcal B}$,
		\[
		M(S_t^{\mathcal A}x)-M(S_t^{\mathcal B}x)
		=t\,\Xi_M(x;\mathcal A,\mathcal B)+o(t).
		\]
		If a common $G$ existed, both derivatives at $t=0$ would equal
		$G(M(x),Q)$, a contradiction. For smooth examples with zero first-order contrast, take
		$M(x,y)=x$ at $(0,0)$ and two laws $(\dot x,\dot y)=(y,b)$
		with $b=0,1$ on the same single pair. Their observations are
		$0$ and $t^2/2$. Replacing $\dot x$ by zero in both laws makes
		the observations identical for all time.
	\end{proof}
	
	\begin{proposition}[Aggregate flux by interaction order]
		\label{prop:order-hierarchy}
		Let $\mathcal H_r$ be a weighted $r$-uniform package family with $w_K\ge0$ for every package, for each
		$r$ in a finite set $\mathcal R\subset\{2,3,\ldots\}$, and write
		$C_r(x)=\sum_{K\in\mathcal H_r}w_K\prod_{i\in K}x_i$ and
		$D_{\mathbf 1}C_r=\sum_i\partial_i C_r$.
		For the polynomial activation law
		\[
		\dot x_i=(1-x_i)\Bigl(\alpha+
		\sum_{r\in\mathcal R}\gamma_r\partial_i C_r(x)\Bigr)
		-\mu x_i,\qquad\alpha,\gamma_r,\mu\ge0,
		\]
		the cube $[0,1]^n$ is forward invariant and the aggregate density $m(x)=n^{-1}\sum_{i=1}^n x_i$ obeys
		\begin{equation*}
			\dot m=\alpha(1-m)-\mu m+
			\frac1n\sum_{r\in\mathcal R}\gamma_r
			\left[D_{\mathbf1}C_r(x)-rC_r(x)\right].
		\end{equation*}
		Thus the density $m$, the order-specific package activities $C_r$ and
		their contractions $D_{\mathbf1}C_r$ together determine the
		\emph{instantaneous} aggregate drift, though in general these
		observables do not form an autonomous dynamical quotient.
	\end{proposition}
	\begin{proof}
		The coordinate-boundary signs prove invariance of the cube.
		Summing the vector field yields
		$\sum_i(1-x_i)\partial_i C_r
		=D_{\mathbf1}C_r-\sum_i x_i\partial_i C_r$.
		Euler's identity gives $\sum_i x_i\partial_i C_r=rC_r$
		for each homogeneous order-$r$ polynomial. Divide by $n$.
		To test autonomy, take unit edges $12,23$, an isolated vertex $4$,
		$\alpha=\mu=0$ and $\gamma_2=1$. With $s=x_2$, $b=x_1+x_3$,
		we have $C_2=sb$, $D_{\mathbf1}C_2=2s+b$ and
		$\frac{d}{dt}D_{\mathbf1}C_2=2(1-s)b+(2-b)s$.
		The states $(1/2,1/4,1/2,0)$ and $(1/4,1/2,1/4,1/4)$
		share $(m,C_2,D_{\mathbf1}C_2)=(5/16,1/4,3/2)$, yet the
		last derivative is $7/4$ and $5/4$, respectively.
	\end{proof}
	
	\paragraph{The cubic package-activity observable.}
	Let $\mathcal H$ be a weighted three-uniform interaction family on
	$V=\{1,\ldots,n\}$, where the nonnegative weight $w_K$ is declared
	from the original interaction assignment. Set $Q_{ii}=0$ and take
	$i\ne j$ in the formula for $Q_{ij}$ below. Define
	\begin{equation*}
		C_{\mathcal H}(x)=\sum_{K\in\mathcal H}w_K\prod_{i\in K}x_i,
		\quad
		Q_{ij}=\sum_{K\supseteq\{i,j\}}w_K,
		\quad
		P_Q(x)=\sum_{i<j}Q_{ij}x_ix_j.
	\end{equation*}
	We consider the polynomial mean-response specialization
	\begin{equation}\label{eq:triadic-drift}
		\dot x_i=(1-x_i)
		\left(\alpha+\gamma\sum_{K\ni i}w_K
		\prod_{j\in K\setminus\{i\}}x_j\right)-\mu x_i,
		\quad \alpha,\gamma,\mu\ge0.
	\end{equation}
	The cube $[0,1]^n$ is forward invariant: on $x_i=0$ the right-hand
	side is nonnegative, and on $x_i=1$ it is nonpositive. We study this smooth finite-population equation as a deterministic law.
	Identifying it with the evolution of expectations in a finite Markov chain
	would require a closure argument.
	
	\begin{theorem}[Triadic drift detects triple incidence]
		\label{thm:activity-drift}
		\textup{(i)}~For \eqref{eq:triadic-drift} the aggregate density satisfies
		\begin{equation}\label{eq:exact-drift}
			\boxed{\displaystyle
				\dot m=\alpha(1-m)-\mu m+
				\frac\gamma n\bigl(P_Q(x)-3C_{\mathcal H}(x)\bigr)}.
		\end{equation}
		\par\noindent\textup{(ii)}~Suppose two weighted triple-package systems
		share $Q$ and the parameters $\alpha,\mu,\gamma$, with $\gamma>0$.
		At the same state $x$ their aggregate drifts differ by
		\begin{equation}\label{eq:density-contrast}
			\dot m_{\mathcal A}-\dot m_{\mathcal B}
			=-\frac{3\gamma}{n}
			\bigl(C_{\mathcal A}(x)-C_{\mathcal B}(x)\bigr).
		\end{equation}
		For unequal weighted triple-incidence tensors the polynomial
		$C_{\mathcal A}-C_{\mathcal B}$ is not identically zero; hence
		this difference is nonzero on an open dense subset of $(0,1)^n$.
		The formula gives the instantaneous drift at a specified state. A closed
		evolution for $(m,P_Q,C_{\mathcal H})$ would require a further closure
		argument.
	\end{theorem}
	\begin{proof}
		\textit{(i)}~Differentiating the cubic polynomial gives
		$\partial_i C_{\mathcal H}=\sum_{K\ni i}w_K\prod_{j\in K\setminus\{i\}}x_j$.
		Summing derivatives, every weighted pair appears once per triple
		containing it, so
		\[
		\sum_i\partial_i C_{\mathcal H}=P_Q(x).
		\]
		Substitute this contraction into Proposition~\ref{prop:order-hierarchy}
		with $\mathcal R=\{3\}$ and $\gamma_3=\gamma$ to obtain
		\eqref{eq:exact-drift}.
		
		\noindent\textit{(ii)}~Subtract the two instances of
		\eqref{eq:exact-drift}. The common terms cancel, giving
		\eqref{eq:density-contrast}. Distinct weighted triple
		incidences give distinct cubic polynomials, because their square-free
		monomials are linearly independent. A nonzero real polynomial has
		zero set with empty interior, completing the generic assertion.
	\end{proof}
	
	\begin{corollary}[Mixed derivatives identify triples]
		\label{cor:fingerprint}
		Writing $w_{\{i,j,k\}}=0$ for absent triples, for distinct $i,j,k$, the vector field of
		\eqref{eq:triadic-drift} satisfies
		\[
		\frac{\partial^2 F_i}{\partial x_j\,\partial x_k}(x)
		=\gamma(1-x_i)w_{\{i,j,k\}}.
		\]
		Consequently, the weighted triadic incidence is structurally
		identifiable from the full vector field if $\gamma>0$ is known and
		$x_i<1$ can be probed. The identification uses access to the vector field. A single aggregate
		trajectory and noisy passive measurements pose different inverse problems.
	\end{corollary}
	\begin{proof}
		Each distinct triple contributes one square-free quadratic
		monomial to $\partial_i C_{\mathcal H}$. Differentiating in its
		two other coordinates extracts exactly its weight; the prefactor
		$1-x_i$ is constant with respect to those coordinates.
	\end{proof}
	
	\begin{proposition}[A Pasch contrast invisible to density]
		\label{prop:pasch-modes}
		For the two triple families $\mathcal A,\mathcal B$ of
		Example~\ref{ex:pasch-energy}, with unit weights,
		\begin{equation}\label{eq:pasch-factor}
			C_{\mathcal A}(x)-C_{\mathcal B}(x)
			=(x_1-x_6)(x_2-x_5)(x_3-x_4).
		\end{equation}
		In particular, for $x=(p,u,u,v,v,q)$,
		\[
		\dot m_{\mathcal A}-\dot m_{\mathcal B}
		=-\frac\gamma2(p-q)(u-v)^2.
		\]
		On the submanifold $p=q=t$, the aggregate density cannot distinguish
		the mechanisms at first order. However the contrast
		$c=x_1-x_6$ satisfies
		\begin{equation}\label{eq:antisym-mode}
			\dot c_{\mathcal A}-\dot c_{\mathcal B}
			=2\gamma(1-t)(u-v)^2.
		\end{equation}
		For a fixed family $\mathcal A$, swapping $p$ and $q$ in the above
		state preserves $m$ and $P_Q$ but changes $C_{\mathcal A}$ by
		$(p-q)(u-v)^2$. Thus $(m,P_Q)$ does not provide an all-profile
		autonomous description of the aggregate density even with the
		incidence family fixed, when $\gamma>0$, $p\ne q$ and $u\ne v$.
		At $\gamma=0$ the aggregate drift is instead autonomous in $m$.
	\end{proposition}
	\begin{proof}
		Direct polynomial expansion gives \eqref{eq:pasch-factor}.
		The two families have the same pairwise co-incidence matrix and
		\eqref{eq:density-contrast} gives the aggregate statement.
		At $p=q=t$ the only potentially nonzero components of
		$F_{\mathcal A}(x)-F_{\mathcal B}(x)$ are
		$\gamma(1-t)(u-v)^2$ at unit 1 and
		$-\gamma(1-t)(u-v)^2$ at unit 6. Subtracting proves
		\eqref{eq:antisym-mode}.
		Finally, units 1 and 6 have identical pairwise neighborhoods under
		$Q$, so swapping their states preserves $P_Q$ as well as $m$;
		the cubic polynomial difference within family $\mathcal A$ is
		$(p-q)(u-v)^2$. Formula \eqref{eq:exact-drift} then proves
		the failure of an all-profile factorization through $(m,P_Q)$ when
		$\gamma>0$; at $\gamma=0$ it gives $\dot m=\alpha(1-m)-\mu m$.
	\end{proof}
	
	\begin{corollary}[Visibility survives disjoint replication]
		\label{cor:replicated-visibility}
		Take $L$ disjoint six-unit copies of either Pasch interaction family,
		evolving under the deterministic polynomial law
		\eqref{eq:triadic-drift}, and initialize every block at
		$x=(p,u,u,v,v,q)$. Define the population density $m_{6L}$ and
		the block-averaged contrast
		$\bar c_L=L^{-1}\sum_{\ell=1}^L(x_{1,\ell}-x_{6,\ell})$.
		The two population-level initial derivatives satisfy
		\[
		\dot m_{6L}^{\mathcal A}-\dot m_{6L}^{\mathcal B}
		=-\frac\gamma2(p-q)(u-v)^2,
		\]
		and, at $p=q=t$,
		\[
		\dot{\bar c}_{L}^{\mathcal A}
		-\dot{\bar c}_{L}^{\mathcal B}
		=2\gamma(1-t)(u-v)^2.
		\]
		Both contrasts are independent of $L$. Their persistence as the system grows
		concerns the disjoint copies of deterministic blocks used here.
	\end{corollary}
	\begin{proof}
		The deterministic equations of the disjoint blocks are uncoupled. Average the identical single-block identities of
		Proposition~\ref{prop:pasch-modes} over the $L$ blocks.
	\end{proof}
	
	A contrast between package positions can recover an interaction mode
	that aggregate density loses. For a finite collection of matched
	comparisons $(x^{(s)},\mathcal A_s,\mathcal B_s)$, define their
	vector-field differences $d_s=F_{\mathcal A_s}(x^{(s)})-
	F_{\mathcal B_s}(x^{(s)})$ and choose weights $\omega_s\ge0$.
	Set
	\[
	\mathsf S=\sum_s\omega_s d_sd_s^{\mathsf T}.
	\]
	
	\begin{proposition}[Optimal linear contrast measurements]
		\label{prop:contrast-gramian}
		For $1\le d\le n$, among matrices $C\in\mathbb R^{d\times n}$ with $CC^{\mathsf T}=I_d$,
		the score
		\[
		\mathcal V(C)=\sum_s\omega_s\|Cd_s\|_2^2
		=\operatorname{tr}(C\mathsf S C^{\mathsf T})
		\]
		is maximized by choosing the row space of $C$ to be a span of
		leading $d$ eigenvectors of $\mathsf S$, and the maximum equals
		the sum of its largest $d$ eigenvalues.
	\end{proposition}
	\begin{proof}
		Diagonalize the positive semidefinite matrix $\mathsf S$.
		The projection $C^{\mathsf T}C$ has rank $d$ and orthogonal
		projector eigenvalues zero or one. The trace variational
		principle gives the stated Ky Fan optimum~\cite{Fan1949}.
	\end{proof}
	
	\begin{example}[Density misses the optimal contrast]
		\label{ex:best-contrast}
		Assume $\gamma>0$ and choose $p=q=1/2$, $u=4/5$, $v=1/5$ in
		Proposition~\ref{prop:pasch-modes}. For one matched pair of
		structures with positive comparison weight,
		\[
		d=\frac{9\gamma}{50}(e_1-e_6),\qquad
		\frac{\mathbf1^{\mathsf T}d}{\sqrt6}=0,
		\quad
		\frac{(e_1-e_6)^{\mathsf T}d}{\sqrt2}
		=\frac{9\sqrt2\gamma}{50}.
		\]
		Thus the unique optimal one-dimensional linear contrast direction
		(up to sign) is $(e_1-e_6)/\sqrt2$, while the normalized global
		density direction $\mathbf1/\sqrt6$ loses the structural response
		entirely at this initial state. The test measures first-order sensitivity to the chosen probe. A closed scalar
		equation for the contrast requires more information.
	\end{example}
	
	\paragraph{Screening a candidate critical mode.}
	For a differentiable observation $M$ at equilibrium $x_*$, a critical
	eigenvector $v$ is visible to first order exactly when $DM(x_*)v\ne0$.
	Higher orders can retain a lost signal. For \eqref{eq:triadic-drift} at
	$\alpha=0$, $\partial_\gamma DF(0)=0$, yet $D^2F(0)$ generally depends on
	the triple weights.
	
	\begin{example}[Homogeneous triadic activation]
		\label{ex:triadic-fold}
		For homogeneous complete triples the mean-field law of
		\cite{IacopiniEtAl2019} with the pair infection rate set to zero is $\dot m=m[\gamma m(1-m)-\mu]$,
		$\mu,\gamma>0$. Zero attracts. The two positive roots
		$m_\pm=(1\pm\sqrt{1-4\mu/\gamma})/2$ coalesce at $\gamma=4\mu$.
		Above this fold $m_-$ repels and $m_+$ attracts. The scalar density
		retains the reinforcement term in this specialization.
	\end{example}
	
	\paragraph{Non-affine response laws.}
	For nonlinear $\ell$, the mean response
	$\sum_i(1-x_i)\ell(\alpha+\gamma\partial_i C_{\mathcal H})$ may require the
	field distribution. In the Pasch state $(p,u,u,v,v,q)$ the field gap at unit
	1 is $\gamma(u-v)^2$, giving distinct derivatives for strictly increasing
	$\ell$, $p<1$, $u\ne v$ and $\gamma>0$.
	
	\begin{remark}[Scope of the Gramian test]
		\label{rem:transition-scope}
		The Gramian calculation applies the linear measurement principle
		of Theorem~\ref{thm:svd-optimal} to first-order responses to
		finitely many probes. Restricting observations to available packages
		can exclude the maximizing directions. A transition threshold for
		heterogeneous incidence would additionally require a closed evolution
		or a stability analysis for the specified family.
	\end{remark}
	
	\subsubsection{Continuum, temporal and nonlinear observations}
	The rank test in Theorem~\ref{thm:center-observation} concerns an
	instantaneous observation of a finite-dimensional system. We consider a
	continuum of types, observations over time and the contribution of stable modes
	to the nonlinear coefficients.
	
	\begin{corollary}[Critical visibility for continuous kernels]
		\label{cor:continuum-critical}
		Consider the continuum collective equation~\eqref{eq:continuum-packaged-ode}
		on $X=C([0,1])$, with a finite collection of jointly continuous
		bounded incidence kernels, continuous death and focal coefficients, and a continuous equilibrium $f^*$. Assume the activation rates and their derivatives through order four in the field variables are jointly continuous on the relevant neighborhoods, and that the vector field extends as a $C^4$ map to an open neighborhood of $f^*$ in $X$.  Its linearization has the form
		\[
		A=-d(u)\operatorname{Id}+K,\qquad
		d(u)=\ell(u,\mathcal H_W(f^*)(u))+\mu(u),
		\]
		where $K$ is a compact integral operator.  Suppose
		$\inf_ud(u)>0$ and the spectrum at the parameter of interest
		consists of a finite-dimensional isolated critical subspace $E_c$
		and a uniformly stable complement.  If continuous linear
		functionals $\phi_1,\ldots,\phi_s\in X^*$ separate $E_c$, then the
		macroscopic observation $M(f)=(\phi_1(f),\ldots,\phi_s(f))$
		is a local coordinate embedding on a chosen finite-dimensional
		center manifold.  It preserves the local reduced flow up to smooth coordinate change. Preservation of a parameter-dependent bifurcation family requires the additional family hypotheses of Theorem~\ref{thm:center-observation}.
	\end{corollary}
	\begin{proof}
		Differentiating the finite polynomial kernel field in
		\eqref{eq:continuum-incidence-field} produces integral kernels
		continuous in their arguments.  Arzel\`a--Ascoli makes the resulting
		operator $K:C([0,1])\to C([0,1])$ compact. For the general center-manifold construction in infinite dimensions, see~\cite{HaragusIooss2011}.
		Translate $f^*$ to zero and write the equation as
		$\dot u=Au+N(u)$, with $N(0)=DN(0)=0$. Choose a bounded smooth
		scalar function $\psi$ equal to the identity near zero and constant
		outside a compact interval. Apply it pointwise and put
		$N_\delta(u)=N(\delta\psi(u/\delta))$. This agrees with $N$ near
		zero. Its first four derivatives are bounded for each sufficiently
		small fixed $\delta$, and $\sup\|DN_\delta\|=O(\delta)$.
		Indeed the arguments stay in a small ball where the derivatives of
		$N$ are bounded, and the scalar substitution has uniformly bounded
		first derivative.
		
		Let $P$ be the center spectral projection. For some $b>0$,
		$\|e^{At}(I-P)\|\le C e^{-bt}$ for $t\ge0$, by spectral mapping
		and the spectral radius formula for the time-one operator on the
		stable complement. Choose $0<5a<b$. On the finite center,
		$\|e^{At}P\|\le C_a e^{a|t|/2}$ by the Jordan form. For $t\le0$
		define
		\[
		(\mathcal K g)(t)=\int_0^t e^{A(t-v)}P g(v)\,dv+
		\int_{-\infty}^t e^{A(t-v)}(I-P)g(v)\,dv.
		\]
		In the spaces of continuous paths with finite norm
		$\|u\|_s=\sup_{t\le0}e^{st}\|u(t)\|_X$, the two integrals
		have operator bounds $C_a/(s-a/2)$ and $C/(b-s)$ for
		$a\le s\le5a$. Hence, for $\delta$ small and $z\in E_c$,
		\[
		u_z=e^{A\cdot}z+\mathcal K N_\delta(u_z)
		\]
		is a contraction equation in each such norm. The fixed point in
		the $a$-norm belongs to all these spaces. Its values at time zero
		form a graph over $Pu_z(0)=z$. Translating a backward solution in
		time, continuing it forward for any finite shift, preserves the
		weighted growth bound. Variation of constants recovers the same
		integral equation since the stable initial term vanishes at
		$-\infty$. Uniqueness therefore gives local invariance of the
		graph for the original field.
		
		For regularity, iterate the equation starting at zero. For
		$1\le j\le4$ the $j$th derivatives in $z$ of the iterates are
		uniformly bounded in the $ja$-norm on compact sets of $z$.
		Differentiation under the integrals at each finite iteration
		is justified by the exponential bounds above with $ja<b$.
		The term containing the highest derivative is multiplied
		by $\mathcal K DN_\delta$ with norm strictly below one. Each
		remaining product of lower derivatives has orders summing to $j$,
		so the weights multiply to $e^{jat}$, giving the bound by induction.
		These derivatives converge in the $(j+1)a$-norm. To see this,
		compare their recursions with the linear contraction obtained by
		inserting the limiting path and lower derivatives. The resulting
		forcing errors tend uniformly to zero on compact time intervals,
		by induction and continuity of the derivatives of $N_\delta$.
		On $t<-T$ the extra weight bounds the errors before applying
		$\mathcal K$ by $O(e^{-aT})$, using the same $ja$-bound for the
		linear fixed point. Boundedness of $\mathcal K$ and contraction
		give convergence, locally uniformly in $z$. Evaluation at zero
		thus gives a $C^4$ graph tangent to $E_c$, since $DN_\delta(0)=0$.
		
		On any chosen such graph the derivative of the observed
		parameterization at zero is $(\phi_1,\ldots,\phi_s)|_{E_c}$.
		It is injective, so the finite-dimensional inverse-function
		argument of Theorem~\ref{thm:center-observation} applies.
	\end{proof}
	
	\begin{example}[A kernel with two critical modes]
		\label{ex:continuum-two-modes}
		Choose nonnegative, disjointly supported continuous functions
		$\psi_1,\psi_2$ on $[0,1]$ with
		$\int\psi_i^2=1$ and $\int\psi_1=\int\psi_2>0$.
		The nonnegative pairwise incidence kernel
		\[
		W(u,v)=\psi_1(u)\psi_1(v)+\psi_2(u)\psi_2(v)
		\]
		induces the compact operator $Kf=\int W(\cdot,v)f(v)\,dv$.
		For the locally smooth collective law
		$\partial_t f=(1-f)Kf-f$, the equilibrium $f^*=0$
		has $A=-I+K$ with a two-dimensional zero spectral subspace
		spanned by $\psi_1,\psi_2$; the remainder of the spectrum is $-1$.
		The two observations $M_i(f)=\int\psi_i f$ separate both modes.
		Total density $\int f$ alone annihilates $\psi_1-\psi_2$.
		This is a statement about the local linearization; the equilibrium
		lies on the boundary of the physical density interval, so a
		full physical bifurcation classification would need additional care.
	\end{example}
	
	For the linearized center flow we use the Kalman observability
	criterion and its Gramian formulation~\cite[Sections~6.2--6.3]{Sontag1998}.
	The last assertion transfers this rank test to finitely many samples
	of the nonlinear flow.
	
	\begin{proposition}[Observability from a time record]
		\label{prop:kalman-center}
		In a fixed critical spectral basis let $A_c$ be the $k\times k$
		critical block and put $L_c=DM(u^*)V$.  For the linearized center
		flow, the time history of $y(t)=L_c e^{A_ct}z_0$ on any interval
		$[0,T]$, $T>0$, determines $z_0$ uniquely if and only if
		\begin{equation*}
			\operatorname{rank}\begin{pmatrix}
				L_c\\ L_cA_c\\ \vdots\\L_cA_c^{k-1}
			\end{pmatrix}=k,
		\end{equation*}
		equivalently, the finite-window Gramian
		$\int_0^T e^{A_c^\top t}L_c^\top L_c e^{A_ct}\,dt$
		is positive definite.  For a semisimple simultaneous zero-mode
		point, $A_c=0$ and the test reduces to~\eqref{eq:rank-test};
		for an oscillatory critical pair, one scalar time series can
		sometimes distinguish both modes.  This history criterion need not give an instantaneous embedding.
		Under the smoothness and center-manifold hypotheses of
		Theorem~\ref{thm:center-observation}, full history rank does give
		a local embedding of the nonlinear center manifold by finitely many
		time samples.
	\end{proposition}
	\begin{proof}
		The Gramian quadratic form is the integral of
		$\|L_ce^{A_ct}z_0\|^2$.  Its vanishing means that the analytic
		function $L_ce^{A_ct}z_0$ vanishes identically.  Differentiation
		at $t=0$ and Cayley--Hamilton show this is equivalent to
		$L_cA_c^jz_0=0$ for $0\le j<k$. This proves the rank test.
		For example, the first coordinate of a planar rotation with
		nonzero angular speed has history rank two and instantaneous
		rank one. With full history rank, the rows of $L_c e^{A_ct}$
		over $0\le t\le T$ span the dual space. Choose $k$ independent
		rows at their respective times. On a sufficiently small center
		neighborhood the nonlinear trajectories exist through $T$.
		The derivative at equilibrium of the corresponding scalar samples
		is precisely this invertible row matrix, by the variational
		equation. The inverse function theorem gives the embedding.
	\end{proof}
	
	\begin{proposition}[Center coefficients from incidence]
		\label{prop:center-coefficients}
		In the $C^4$ finite-dimensional setting of
		Theorem~\ref{thm:center-observation}, with no observation rank
		assumption, suppose the $k$ critical eigenvalues are
		\emph{semisimple and zero}.  Choose matrices $V\in\mathbb R^{d\times k}$
		and $W\in\mathbb R^{k\times d}$ with $WV=I_k$, $AV=0$,
		$WA=0$, and write $Q=I-VW$.  Let $A_s=A|_{\operatorname{ran}Q}$,
		$B=D^2F(u^*)$, and $C=D^3F(u^*)$, with multilinear derivatives.
		The center flow in coordinates $z=W(u-u^*)$ has the expansion
		\begin{equation}\label{eq:general-cubic}
			\begin{split}
				\dot z={}&\tfrac12WB(Vz,Vz)+\tfrac16WC(Vz,Vz,Vz)\\
				&-\tfrac12WB\!\left(Vz,A_s^{-1}Q B(Vz,Vz)\right)
				+O(\|z\|^4).
			\end{split}
		\end{equation}
		The formula gives center-manifold coefficients at the \emph{fixed critical
			parameter}. A pitchfork or Hopf normal form requires the corresponding
		bifurcation hypotheses.  The derivatives $B,C$ are computed from the actual
		incidence-supported interaction laws.
	\end{proposition}
	\begin{proof}
		Write the center manifold as $u-u^*=Vz+h_2(z)+O(\|z\|^3)$,
		where $h_2(z)\in\operatorname{ran}Q$ is homogeneous quadratic.
		The stable component of its invariance equation at quadratic order is
		$A_sh_2+\tfrac12QB(Vz,Vz)=0$, since $Dh_2\dot z$ starts at cubic
		order.  Therefore
		$h_2=-\tfrac12A_s^{-1}QB(Vz,Vz)$.  Substitute into the
		Taylor expansion of $WF(u)$, use $WA=0$, and collect terms through
		cubic order to obtain~\eqref{eq:general-cubic}.
	\end{proof}
	
	\begin{remark}[Limits of the visibility test]
		The rank condition is a sufficient condition for preservation of the
		\emph{chosen local center-manifold dynamics}.  Complete output histories can distinguish modes even when the rank test fails.
		Thermodynamic singularities and finite-population phase transitions require
		separate criteria.  Singularities of infinite-dimensional incidence
		kernels require additional spectral-gap and regularity assumptions
		before a center manifold can be invoked.
	\end{remark}
	
	\subsubsection{Structural and smooth equivalence of critical modes}
	\label{subsec:structural-equivalence}
	A coefficient sign may depend on the critical basis
	(Example~\ref{ex:pasch-critical-tensor}). To distinguish germs, we
	compare leading tensors under admissible relabelings and smooth coordinate
	changes~\cite{Kuznetsov1998,NijholtEtAl2017,VonDerGrachtEtAl2023}.
	
	\begin{definition}[Decorated architectures and relabeling]
		\label{def:decorated-architecture}
		\textup{(i)}~A \emph{decorated interaction architecture} consists of a weighted
		package family $(V,\mathcal K,w)$ together with a vertex-type map
		$\chi:V\to\mathsf T$, a declared local response law and its
		parameters, and, where needed, distinguished observation supports.
		\par
		\noindent\textup{(ii)}~An \emph{admissible vertex relabelling} is a permutation of $V$ that
		preserves package supports and weights, the vertex-type map, and
		all distinguished dynamic and observation data. For vector-field models
		constructed equivariantly from these data, such a relabelling induces a
		smooth conjugacy. The undecorated weighted hypergraph may have more
		isomorphisms than the decorated dynamical architecture.
	\end{definition}
	
	\begin{definition}[Local orbital equivalence]
		\label{def:orbital-equivalence}
		Two smooth germs $G_A,G_B:(\mathbb R^d,0)\to\mathbb R^d$ with
		$G_A(0)=G_B(0)=0$ are \emph{smoothly orbitally equivalent} if there
		exist a smooth local diffeomorphism $h$ with $h(0)=0$ and a positive
		smooth function $a$ such that
		\begin{equation}\label{eq:orbital-equivalence}
			Dh(z)G_A(z)=a(z)G_B(h(z)).
		\end{equation}
		This permits changes of center-manifold coordinates and positive
		reparametrizations of time. For equivalence of smooth families we also require a local
		diffeomorphism of parameter spaces carrying one designated critical
		parameter to the other, with the orbital identities holding on
		corresponding fibers. We compare the critical fibers first.
	\end{definition}
	
	\begin{proposition}[Orbital invariance of the leading jet]
		\label{prop:leading-jet}
		Let $G_A,G_B$ have zero linearizations and leading nonzero homogeneous
		terms $G_{A,k_A}$ and $G_{B,k_B}$ of degrees $k_A,k_B\ge2$.
		If they are smoothly orbitally equivalent in the sense of
		\eqref{eq:orbital-equivalence}, then $k_A=k_B=k$, and with
		$S=Dh(0)\in\operatorname{GL}(d,\mathbb R)$ and $a_0=a(0)>0$,
		\begin{equation}\label{eq:leading-jet-condition}
			S G_{A,k}(z)=a_0 G_{B,k}(Sz).
		\end{equation}
		In particular, the degree of the first nonzero jet is invariant.
		When $k=2$, let $B_j$ be the symmetric bilinear polarization
		$G_{j,2}(z)=B_j(z,z)$. Then the dimensions of
		$\operatorname{rad}B_j=\{v:B_j(v,w)=0\ \forall w\}$ and of
		$\operatorname{span}\{B_j(v,w):v,w\in\mathbb R^d\}$ are also invariant.
		Equality of these invariants is \emph{necessary}, not sufficient, for
		smooth orbital equivalence.
	\end{proposition}
	\begin{proof}
		Expand $h(z)=Sz+O(\|z\|^2)$ and
		$a(z)=a_0+O(\|z\|)$. Since $DG_A(0)=DG_B(0)=0$, the first
		nonzero term on the left of~\eqref{eq:orbital-equivalence}
		is $S G_{A,k_A}(z)$, while the first term on the right is
		$a_0G_{B,k_B}(Sz)$. Invertibility of $S$ rules out cancellation of
		nonzero leading homogeneous terms, so the degrees agree and the
		identity~\eqref{eq:leading-jet-condition} follows. For quadratic
		terms, polarization gives
		$S B_A(v,w)=a_0B_B(Sv,Sw)$. Therefore $S$ maps the radical of
		$B_A$ isomorphically onto that of $B_B$ and maps their image spans
		isomorphically, proving the two dimension assertions.
		For insufficiency, the germs $(x^2,0)$ and $(x^2,y^3)$ have
		the same quadratic jet. Their equilibrium sets are a line
		and an isolated point, which a local diffeomorphism cannot identify.
	\end{proof}
	
	\begin{theorem}[Critical supports distinguish triadic germs]
		\label{thm:colored-critical-support}
		Let $\mathcal K_A,\mathcal K_B$ be weighted $3$-uniform package
		families on the same vertex set $V$, with strictly positive edge
		weights, and choose a nonempty proper critical-type support
		$C\subset V$. For $H\in\{A,B\}$ consider the same local polynomial
		response mechanism, with only its package potential changed:
		\begin{equation}\label{eq:colored-triadic-model}
			\dot y_i=
			\begin{cases}
				\eta y_i,&i\in C,\\
				-\kappa y_i,&i\notin C
			\end{cases}
			+\gamma\partial_iP_H(y)
			-\delta\|y\|^2y_i,
			\quad \kappa,\gamma,\delta>0,
		\end{equation}
		where $P_H(y)=\sum_{K\in\mathcal K_H}w_K\prod_{i\in K}y_i$.
		At $\eta=0$ the origin has semisimple zero critical subspace
		$E_c=\mathbb R^C$ and an exponentially stable complement.
		If $\mathcal K_A$ contains no package wholly contained in $C$,
		while $\mathcal K_B$ contains at least one, then their reduced
		critical vector fields are \emph{not smoothly orbitally equivalent}.
		This conclusion holds whether or not the two package families have
		identical pairwise co-incidence matrices.
	\end{theorem}
	\begin{proof}
		Write $y=(z,w)$, $z\in\mathbb R^C$, $w\in\mathbb R^{V\setminus C}$.
		For any local $C^1$ center graph $w=h_H(z)$, tangency gives
		$h_H(z)=o(\|z\|)$ and $Dh_H(z)=o(1)$. Since
		$\dot z=O(\|z\|^2)$, invariance gives
		$\kappa h_H(z)=\gamma\nabla_w P_H(z,0)+o(\|z\|^2)$.
		In particular $h_H(z)=O(\|z\|^2)$. Its reduced quadratic term
		is exactly
		\begin{equation*}
			G_{H,2}(z)=\gamma\nabla_z P_H(z,0),
		\end{equation*}
		because substituting $h_H(z)=O(\|z\|^2)$ into a quadratic vector
		field cannot contribute to the projected quadratic jet, and the
		radial damping is cubic. A triadic package contributes a monomial to
		$P_H(z,0)$ exactly when all three of its vertices belong to $C$.
		Thus the hypothesis gives $G_{A,2}\equiv0$ and
		$G_{B,2}\not\equiv0$; strict positivity of the weights prevents
		cancellation of the distinct monomials. Moreover $G_A$ has a nonzero
		cubic term: on any coordinate axis of $E_c$ the quadratic stable
		forcing vanishes, and the damping contributes $-\delta z_i^3$.
		Therefore the leading orders are $3$ and $2$, respectively, and
		Proposition~\ref{prop:leading-jet} rules out smooth orbital
		equivalence. The result is independent of the
		choice of center graph because the projected quadratic
		term and the leading graph correction are fixed by the
		displayed equations. Even with just the stated graph asymptotics,
		a smooth orbital identity must match the lowest homogeneous
		terms by the same substitution.
	\end{proof}
	
	\begin{example}[Inequivalent germs with equal pair geometry]
		\label{ex:anchored-Pasch-inequivalence}
		Take the Pasch families $\mathcal A,\mathcal B$ from
		Example~\ref{ex:pasch-critical-tensor}, with unit weights, and
		\emph{fix the same critical/stable vertex types} in both models:
		\[
		C=\{1,2,4\},\qquad V\setminus C=\{3,5,6\}.
		\]
		The complete weighted pairwise co-incidence matrices agree:
		$Q_{\mathcal A}=Q_{\mathcal B}$.
		But $\mathcal A$ has no all-critical triple, whereas $\mathcal B$
		contains $\{1,2,4\}$. A vertex permutation intertwining the two
		\emph{undecorated} Pasch families need not preserve this fixed type
		assignment. In fact, no type-preserving permutation carries
		$\mathcal A$ to $\mathcal B$, because the number of all-critical
		triples is invariant and differs (zero versus one).
		
		With $z=(y_1,y_2,y_4)$ and $w=(y_3,y_5,y_6)$, the two potentials are
		\begin{align*}
			P_{\mathcal A}(z,w)
			&=z_1z_2w_1+z_1z_3w_2+z_2z_3w_3+w_1w_2w_3,\\
			P_{\mathcal B}(z,w)
			&=z_1z_2z_3+z_1w_1w_2+z_2w_1w_3+z_3w_2w_3.
		\end{align*}
		Both systems have the same Jacobian
		$\operatorname{diag}(\eta,\eta,\eta,-\kappa,-\kappa,-\kappa)$
		in the $(z,w)$ coordinates. At the critical parameter $\eta=0$,
		for $\mathcal A$ the center-manifold graph begins
		\[
		h_{\mathcal A}(z)=\frac\gamma\kappa
		(z_1z_2,z_1z_3,z_2z_3)+O(\|z\|^3),
		\]
		and its reduced vector field has components
		\begin{equation*}
			\dot z_i=
			\left[\frac{\gamma^2}{\kappa}
			(\|z\|^2-z_i^2)-\delta\|z\|^2\right]z_i
			+O(\|z\|^4).
		\end{equation*}
		For $\delta=\gamma^2/\kappa$ this simplifies to
		\[
		\dot z_i=-\frac{\gamma^2}{\kappa}z_i^3+O(\|z\|^4),
		\]
		so the first nonzero reduced jet is \emph{cubic}.
		
		For $\mathcal B$, the subspace $w=0$ is exactly invariant, and its
		exact restricted equations are
		\begin{equation*}
			\dot z_i=\eta z_i+
			\gamma\prod_{j\in\{1,2,3\}\setminus\{i\}}z_j
			-\delta\|z\|^2z_i.
		\end{equation*}
		At $\eta=0$ the first nonzero jet is \emph{quadratic}. Its
		polarization has zero-dimensional radical and three-dimensional
		image span, whereas the quadratic jet of $\mathcal A$ vanishes.
		Therefore the critical dynamics are not smoothly orbitally
		equivalent, even after arbitrary smooth changes of center coordinates
		and positive time rescalings. The distinction does not require
		preserving the original vertex labels at the \emph{center-manifold}
		level.
	\end{example}
	
	\begin{remark}[Tests for structural equivalence]
		\label{rem:staged-equivalence}
		\textup{(i)}~For a proposed pair of packaged models one may first test weighted
		incidence isomorphism under the \emph{admissible} type and observation
		labels. A failed incidence-isomorphism test excludes the declared decorated relabelling, not necessarily an unrestricted smooth equivalence. \par
		\noindent\textup{(ii)}~One then compares the equilibrium and critical linearization modulo the admissible similarity and positive time scaling, followed by the order and admissible linear-orbit invariants of the first nonzero critical-mode jet. \par
		\noindent\textup{(iii)}~A mismatch is an inequivalence certificate only for a property necessary in the chosen comparison category. A match is \emph{inconclusive}: nonlinear
		near-identity transformations, resonances, higher jets, and possible
		parameter changes may still have to be analyzed by normal-form or
		singularity-theoretic methods.
	\end{remark}
	
	\begin{remark}[Role of Pasch decorations]
		\label{rem:equivalence-scope}
		The undecorated Pasch families are isomorphic. The local smooth
		orbital obstruction requires fixed critical and stable roles and the
		same response mechanism. Permuting those roles changes the comparison.
		Equation~\eqref{eq:colored-triadic-model} describes real amplitudes
		near the origin. It entails neither a nonnegative-rate microscopic
		generator nor a thermodynamic interpretation of the equilibrium.
	\end{remark}
	
	\begin{remark}[Scope of jet comparisons]
		\label{rem:critical-geometry-scope}
		The hierarchy classifies the linear critical modes and first nonlinear
		channels for the specified gradient laws. At zero critical eigenvalue,
		stable-mode slaving contributes to the cubic term
		(Proposition~\ref{prop:center-coefficients}). For a nonzero
		critical linear part, one must first take the quotient by the relevant
		homological coordinate changes. Incidence tensors alone then give no
		general conjugacy criterion. Full bifurcation equivalence for arbitrary
		families lies beyond this comparison. For a fixed class of gradient
		laws and readouts, which further incidence and kinetic data decide
		equivalence beyond the quadratic terms? For related synchrony and symmetry selection,
		see~\cite{AguiarEtAl2023,VonDerGrachtEtAl2023}.
	\end{remark}
	
	\subsection{Equivalence of critical dynamics under fixed observations}\label{sec:pasch-classification}
	We now keep the observations fixed when comparing critical equations. A change of critical
	coordinates can preserve a reduced equation while mixing visible and
	hidden variables. For instance, $T=I+J$ in Example~\ref{ex:nonlift-centralizer} sends
	the first readout to $2z_1+z_2+z_3$. Two states agreeing in $z_1$
	can then give different transformed readings. Proposition~\ref{prop:observation-descent}
	tests precisely when an invertible linear change preserves the fibers
	of each named linear observation. This distinction matters when
	attributing an observed symmetry to the collective dynamics.
	
	\subsubsection{Equivariant centralizers and quadratic invariants}
	\label{subsec:centralizer-resonance}
	
	Sections~\ref{subsec:resonant-orbits}--\ref{subsec:nongeneric-S3}
	derive the three-mode orbits, the restrictions imposed by the
	architecture and the nongeneric strata.
	Equivariance alone need not preserve the mode lines of
	Definition~\ref{def:architecture-monomial}. The centralizer may mix
	equivalent modes. We separate field equivariance, commutation of coordinate
	changes with the group, and preservation of named observations or
	calibrations~\cite{StewartEtAl2003,GolubitskyStewart2017,Kuznetsov1998}.
	
	\begin{definition}[Equivariant jets and centralizers]
		\label{def:centralizer-category}
		\textup{(i)}~Let a finite type-preserving automorphism group $\Gamma$ act linearly
		on a real critical space $E$ by a representation $\rho$, and suppose
		the critical linearization is the semisimple zero operator.  Write
		\[
		\mathcal Q_2(E)^\Gamma
		=\operatorname{Hom}_\Gamma(\operatorname{Sym}^2E,E)
		\]
		for the space of quadratic \emph{equivariant} vector fields,
		identified with symmetric bilinear maps by polarization.  \par
		\noindent\textup{(ii)}~Its \emph{linear centralizer} is
		\[
		\mathcal Z_\Gamma
		=\{T\in\operatorname{GL}(E):T\rho(g)=\rho(g)T
		\text{ for every }g\in\Gamma\}.
		\]
		The \emph{full centralizer category at quadratic order} permits
		$T\in\mathcal Z_\Gamma$ and a positive constant time factor
		$\tau>0$.  It acts on $Q\in\mathcal Q_2(E)^\Gamma$ by
		\begin{equation}\label{eq:centralizer-action}
			(T,\tau)\cdot Q(w)=\tau TQ(T^{-1}w).
		\end{equation}
		An application with specified measurements or critical/stable
		coordinate restrictions must instead declare its actual group
		$\mathcal G_{\rm adm}\subseteq\mathcal Z_\Gamma$, often
		$\mathcal Z_\Gamma\cap\mathcal G_{\rm obs}$, where
		$\mathcal G_{\rm obs}$ preserves the designated observation category.
		This intersection is \emph{additional model data}: an automorphism of
		packaging incidence alone does not determine it.
	\end{definition}
	
	\begin{lemma}[Equivariance preserves the leading jet orbit]
		\label{lem:first-jet-centralizer}
		Let a $C^3$ $\Gamma$-equivariant germ satisfy $F(z)=Q(z)+O(\|z\|^3)$ and
		$DF(0)=0$. Take an equivariant $C^2$ change of coordinates $w=\phi(z)$ fixing
		the origin and a smooth positive orbital time change. Then $T=D\phi(0)$ belongs
		to $\mathcal Z_\Gamma$, and \eqref{eq:centralizer-action} gives the
		transformation of the first nonzero quadratic field.
		Conversely, any such $(T,\tau)$ gives an exact orbital equivalence
		of the \emph{pure homogeneous quadratic} flows in the declared
		centralizer category, with a constant time rescaling.  Equality of quadratic orbits is not sufficient for smooth
		orbital equivalence of the full higher-order germs.
	\end{lemma}
	\begin{proof}
		Differentiating the equivariance identity
		$\phi(\rho(g)z)=\rho(g)\phi(z)$ at the origin shows
		$T\rho(g)=\rho(g)T$.  Since the linearization vanishes, the
		quadratic part of $D\phi(z)F(z)$ is exactly $TQ(z)$;
		nonlinear terms in $\phi$ and the nonconstant part of the time factor
		enter only at cubic order or higher.  Substitute
		$z=T^{-1}w+O(\|w\|^2)$ to obtain~\eqref{eq:centralizer-action}.
		For pure quadratics the linear map $w=Tz$ realizes the identity
		$TQ(z)=\tau^{-1}Q'(Tz)$ for $Q'=(T,\tau)\cdot Q$ without remainder.
		Thus the orbital multiplier in the convention $D\phi F=aF'\circ\phi$
		is $a=\tau^{-1}$. The two germs at the end of the proof of
		Proposition~\ref{prop:leading-jet}, with the trivial group,
		show why agreement of the quadratic orbits need not suffice.
	\end{proof}
	
	\begin{proposition}[Centralizers of Pasch symmetries]
		\label{prop:centralizers}
		For the natural permutation representation on the three critical
		coordinates, let $J=\mathbf1\mathbf1^{\mathsf T}$.
		\begin{enumerate}[label=\textup{(\roman*)}]
			\item For the full type-preserving $S_3$ acting by all permutations,
			\[
			\mathcal Z_{S_3}=\{aI+bJ:a(a+3b)\ne0\}
			=\{pP_0+qP_1:pq\ne0\},\qquad
			P_0=J/3,\quad P_1=I-J/3,
			\]
			where $p=a+3b$ and $q=a$.
			\item For the transposition group $C_2=\langle(12)\rangle$,
			\begin{equation}\label{eq:C2-centralizer}
				\mathcal Z_{C_2}=\left\{
				\begin{pmatrix}a&b&c\\b&a&c\\d&d&e\end{pmatrix}:
				(a-b)\big((a+b)e-2cd\big)\ne0\right\}.
			\end{equation}
			In coordinates $u=z_1+z_2$, $v=z_1-z_2$, $w=z_3$,
			its group is $\operatorname{GL}(\operatorname{span}\{u,w\})
			\times\operatorname{GL}(\operatorname{span}\{v\})
			\cong\operatorname{GL}_2(\mathbb R)\times\mathbb R^\times$.
			\item For the trivial group the centralizer is all of
			$\operatorname{GL}_3(\mathbb R)$.
		\end{enumerate}
		The respective general linear centralizers are not the restricted
		monomial transformation groups used for the class counts in
		Corollary~\ref{cor:decorated-orbit-counts}.
	\end{proposition}
	\begin{proof}
		\textit{(i)}~A matrix commuting with every permutation matrix has constant
		diagonal entries and constant off-diagonal entries, giving $aI+bJ$
		with eigenvalues $a+3b$ on the fixed line and $a$ on the sum-zero
		plane.  \par
		\noindent\textit{(ii)}~Commuting with the single transposition forces exactly the
		matrix equalities in~\eqref{eq:C2-centralizer}; its determinant
		is $(a-b)((a+b)e-2cd)$.  In the displayed $u,v,w$ coordinates,
		the transposition acts by $(u,v,w)\mapsto(u,-v,w)$, so a commuting
		invertible map is an arbitrary $2\times2$ map on $(u,w)$ and a
		nonzero scalar on $v$.  \par\noindent\textit{(iii)}~Every invertible map commutes with the identity.
	\end{proof}
	
	\begin{theorem}[Invariants of generic $S_3$ jets]
		\label{thm:S3-invariants}
		Assume $\Gamma=S_3$ acts by permutations on the three-dimensional
		zero critical space, and compare the \emph{pure homogeneous} quadratic
		vector fields by the full centralizer category of
		Definition~\ref{def:centralizer-category}.  Put
		\[
		m=\frac{z_1+z_2+z_3}{3},\qquad
		y_i=z_i-m,\qquad R=\sum_{i=1}^3y_i^2.
		\]
		Every $S_3$-equivariant quadratic field has a \emph{unique} form
		\begin{equation}\label{eq:S3-tensor}
			Q_i(z)=A m^2+B R+C m y_i
			+D\left(y_i^2-\frac R3\right),\qquad i=1,2,3.
		\end{equation}
		For $T=pP_0+qP_1$ and positive $\tau$, the induced action is
		\begin{equation}\label{eq:S3-coeff-action}
			(A,B,C,D)\longmapsto
			\left(\frac{\tau A}{p},\frac{\tau p B}{q^2},
			\frac{\tau C}{p},\frac{\tau D}{q}\right),
			\qquad pq\ne0.
		\end{equation}
		On the open stratum $ABD\ne0$, two pure equivariant quadratic
		fields are equivalent under this group \emph{if and only if}
		\begin{equation}\label{eq:S3-complete-invariants}
			\frac{C}{A}=\frac{C'}{A'},\qquad
			\frac{D^2}{AB}=\frac{(D')^2}{A'B'}.
		\end{equation}
		These are two continuous orbit invariants: their values are not
		restricted to a finite set.  The second invariant also fixes the
		sign of $AB$.  Section~\ref{subsec:nongeneric-S3} treats the strata $ABD=0$ for the specified
		equivariant tensors. General quadratic tensors without equivariance lie outside
		this classification.
	\end{theorem}
	\begin{proof}
		In a quadratic $S_3$-equivariant field, the $i$th component is
		invariant under interchange of the other two coordinates.  It is
		therefore a linear combination of
		$z_i^2$, $z_i(z_j+z_k)$, $z_j^2+z_k^2$, and $z_jz_k$.
		These four independent terms transform invertibly to the four
		independent vector fields displayed in~\eqref{eq:S3-tensor},
		which proves existence and uniqueness.
		The centralizer $T$ maps $m\mapsto pm$ and $y\mapsto qy$.
		Substituting the inverse map into~\eqref{eq:centralizer-action}
		yields~\eqref{eq:S3-coeff-action}.  Hence both displayed
		ratios are invariant.
		Conversely, assume the invariants agree for two coefficient tuples
		with $ABD\ne0$.  Take any $\tau>0$ and set
		$p=\tau A/A'$ and $q=\tau D/D'$.  Both are nonzero.
		The first invariant ensures that the transformed $C$ equals $C'$;
		the second ensures that the transformed $B$ equals $B'$.  The
		transformed $A,D$ agree by construction.  Thus the explicit
		centralizer transformation realizes equivalence.  Since the
		coefficient stratum has dimension four and the effective scaling
		action has dimension two, its generic quotient has the displayed
		two continuous parameters; the explicit if-and-only-if proof gives
		the stronger statement.
	\end{proof}
	
	\begin{example}[Nontriadic terms under equivariant changes]
		\label{ex:S3-nonmonomial}
		Take the fully symmetric triad
		$Q_+(z)=(z_2z_3,z_1z_3,z_1z_2)$.  In the coordinates
		of Theorem~\ref{thm:S3-invariants} its coefficients are
		\[
		(A,B,C,D)=(1,-1/6,-1,1),\qquad
		(C/A,D^2/(AB))=(-1,-6).
		\]
		The nonmonomial centralizer $T=I+J$ has $p=4,q=1$.
		With $\tau=1$, its transformed coefficients are
		$(1/4,-2/3,-1/4,1)$, but its first component now contains
		\emph{the square monomial} $-w_1^2/4$.
		Thus the original cross-mode-only polynomial support does not
		survive full equivariant coordinate mixing.  Its ordinary
		coefficient magnitude ratios change, while the two
		representation-adapted invariants remain exactly $(-1,-6)$.
		Conversely, $(A,B,C,D)=(1,-1/6,-2,1)$ has the same four
		nonzero isotypic terms as $Q_+$ but invariant $C/A=-2$;
		these two $S_3$-equivariant pure quadratics are inequivalent in
		the declared category, even though their adapted term supports
		and their coefficient signs agree.
	\end{example}
	
	\subsubsection{Which critical transformations preserve observations?}
	\label{subsec:observation-preserving-transformations}
	A change of coordinates can commute with every symmetry and still mix a
	measured coordinate with an unobserved one. We now test whether each named
	chart admits its own induced change of coordinates.
	\begin{definition}[Descent through linear charts]
		\label{def:observation-descent}
		\textup{(i)}~Let $E$ be a finite-dimensional critical space with linear
		observations $r_I:E\to Y_I$, and suppose $T:E\to E$ is invertible.
		Call $T$ \emph{chart-descending} if there are invertible maps
		$h_I$ on the observed images such that
		\begin{equation}\label{eq:observation-square}
			r_I\circ T=h_I\circ r_I\qquad\text{for every named chart }I.
		\end{equation}
		\par
		\noindent\textup{(ii)}~If each $h_I$ is required to be the identity, call $T$
		\emph{pointwise observation-fixing}.  \par
		\noindent\textup{(iii)}~On the full packaged state
		space, an admissible orbital conjugacy must additionally preserve
		its actual state constraints, observe the specified overlap coherence,
		and intertwine the full microscopic evolution under the chosen time
		convention.  These additional requirements are \emph{not} implied by
		membership in the critical centralizer.
	\end{definition}
	
	\begin{proposition}[Criterion for linear observation descent]
		\label{prop:observation-descent}
		For surjective linear observations $r_I:E\to Y_I$, an invertible
		linear critical transformation $T$ satisfies
		\eqref{eq:observation-square} with invertible linear $h_I$
		if and only if
		\begin{equation*}
			T(\ker r_I)=\ker r_I\qquad\text{for every named chart }I.
		\end{equation*}
		For $E=\mathbb R^3$ with the natural $S_3$ representation and
		$T=pP_0+qP_1$, the following hold.
		\begin{enumerate}[label=\textup{(\roman*)}]
			\item If even one named chart is a proper nonempty
			\emph{coordinate projection} $r_I(z)=z|_I$, chart descent forces
			$p=q$, hence $T=qI$.  If that observation is pointwise fixed, then
			$p=q=1$.
			\item For the symmetric mean observation
			$r_m(z)=(z_1+z_2+z_3)/3$, every full-centralizer element descends,
			with $h_m(m)=pm$.  If that mean must be pointwise fixed, then
			$p=1$, while $q$ remains any nonzero real number.
		\end{enumerate}
		The observations here act \emph{on the critical space}. For an observation of
		the original units, first restrict it along the actual embedding of the center
		space. Apply the same kernel test to the resulting observation.
	\end{proposition}
	\begin{proof}
		If~\eqref{eq:observation-square} holds with $h_I$ linear,
		$T$ maps the zero fiber $\ker r_I$ into itself; invertibility
		of $T$ and finite dimensionality give equality.  Conversely, kernel preservation makes
		$h_I(r_Iz):=r_I(Tz)$ well defined.  The induced map is a linear
		bijection of the quotient $E/\ker r_I\cong Y_I$, and gives the
		required square.  \par
		\noindent\textit{(i)}~For the permutation representation,
		\[
		T_{ij}=q\delta_{ij}+\frac{p-q}{3}.
		\]
		Any proper nonempty coordinate chart has an observed index
		$i\in I$ and an unobserved index $j\notin I$; the descent
		condition forces $T_{ij}=0$, hence $p=q$.  A pointwise fixed
		coordinate then gives $q=1$.  \par
		\noindent\textit{(ii)}~The mean formula follows from
		$P_0T=pP_0$; its kernel is the sum-zero subspace $P_1E$.
	\end{proof}
	
	\begin{proposition}[A positive-cone obstruction]
		\label{prop:cone-centralizer}
		Assume the three critical coordinates represent a fixed nonnegative
		state cone $K=\mathbb R_{\ge0}^3$, and an admissible linear coordinate
		change must be a \emph{bijection of that cone onto itself}.
		Then
		\begin{equation*}
			\mathcal Z_{S_3}\cap\operatorname{Aut}(K)
			=\{cI:c>0\}.
		\end{equation*}
		Accordingly, the coefficient action reduces to multiplication by a
		single \emph{positive} scalar $\tau/c$; every nonzero tensor is
		classified by its positive projective ray, which retains its full
		coefficient ratios and orientations.  The restriction applies when the critical coordinates represent the stated
		physical cone and admissible changes preserve it bijectively.
	\end{proposition}
	\begin{proof}
		A linear automorphism of the nonnegative orthant permutes its
		extreme rays, so is a monomial matrix with positive nonzero entries.
		The matrix $T=pP_0+qP_1$ has a common off-diagonal entry
		$(p-q)/3$.  In dimension three a monomial matrix cannot have a
		nonzero common off-diagonal entry in all three rows; hence $p=q$
		and $T=qI$.  Cone preservation in both directions forces $q>0$.
		The transformed quadratic field then has coefficients
		$(\tau/q)(A,B,C,D)$, with positive factor $\tau/q$.
	\end{proof}
	
	\begin{proposition}[Gradient constraints on the centralizer]
		\label{prop:gradient-preservation}
		On $E=\mathbb R^3$ with its fixed Euclidean metric, an
		$S_3$-equivariant quadratic field of the form
		\eqref{eq:S3-tensor} is the gradient of a homogeneous cubic
		polynomial if and only if
		\begin{equation}\label{eq:gradient-condition}
			C=6B.
		\end{equation}
		For a gradient quadratic field with $B\ne0$ (and thus $C\ne0$),
		its image under the full critical centralizer is again a Euclidean
		gradient field if and only if $q^2=p^2$.  If $B=C=0$, every
		centralizer transformation preserves gradient form at quadratic
		order.  The criterion tests the quadratic jet in the \emph{chosen Euclidean metric}.
		Preserving the entire constrained gradient field would require checking the
		remaining terms and constraints.
	\end{proposition}
	\begin{proof}
		For distinct $i,j$, direct differentiation gives
		\[
		\partial_{z_j}Q_i-\partial_{z_i}Q_j
		=\frac{C-6B}{3}(y_i-y_j).
		\]
		A polynomial vector field on $\mathbb R^3$ is a gradient if and
		only if its Jacobian is symmetric, proving~\eqref{eq:gradient-condition}.
		Alternatively, the $A$ and $D$ fields are separately gradients
		of cubic invariant potentials, and the gradient of $mR$ has
		coefficients $B=1/3$, $C=2$.
		By~\eqref{eq:S3-coeff-action}, transformed coefficients
		satisfy $B'=\tau pB/q^2$ and $C'=\tau C/p$.  If $C=6B\ne0$,
		the equality $C'=6B'$ is equivalent to $q^2=p^2$.
		If $B=C=0$, both remain zero under every transformation.
	\end{proof}
	
	\begin{example}[A symmetry without an observation lift]
		\label{ex:nonlift-centralizer}
		The invertible nonmonomial matrix $T=I+J$ from
		Example~\ref{ex:S3-nonmonomial} satisfies $p=4$, $q=1$.
		It commutes with $S_3$ and correctly conjugates the pure critical
		quadratic law, but cannot descend to the singleton observation
		$r_1(z)=z_1$ because $r_1(Tz)=2z_1+z_2+z_3$ depends on
		unobserved coordinates.  It is not an automorphism of
		$\mathbb R^3_{\ge0}$ either: $T^{-1}=I-J/4$ sends
		$(1,0,0)$ to $(3/4,-1/4,-1/4)$.  For the gradient triad
		$Q_+$ of Example~\ref{ex:S3-nonmonomial}, the transformed
		coefficients satisfy $C'-6B'=15/4\ne0$, so this particular
		coordinate change also fails to preserve its fixed Euclidean
		\emph{gradient} structure.  Thus centralizer conjugacy,
		named-observation admissibility, state-cone preservation, and
		gradient-class admissibility are distinct properties.
	\end{example}
	
	\begin{remark}[Stable observations for decorated Pasch systems]
		\label{rem:Pasch-stable-obs}
		In Example~\ref{ex:anchored-Pasch-inequivalence}, the
		critical subspace is $E_c=\{(z,w):w=0\}$ and the stable-unit
		coordinates are the components of $w$.  Their \emph{linear}
		restrictions to $E_c$ vanish.  Consequently, naming stable
		coordinates does not by itself force $p=q$ through
		Proposition~\ref{prop:observation-descent}.  On the
		chosen invariant $\mathcal B$ graph, $w=0$ holds exactly. On the
		$\mathcal A$ center manifold the leading stable observations are
		quadratic functions of $z$.  Determining whether a centralizer
		extends while preserving these named stable outputs requires
		the actual nonlinear observation and state-space conditions.
		The filtration describes \emph{relabelling} groups. The full
		observation-admissible centralizers also depend on these nonlinear conditions.
	\end{remark}
	
	\begin{remark}[Product lifts and coupled systems]
		\label{rem:product-lift}
		\textup{(i)}~Consider a separately specified product system on $E\times S$ with microscopic
		law $F(z,s)=(Q(z),G(s))$. Suppose the chart observations split into $r_I^E(z)$
		and $r_I^S(s)$. Any critical centralizer $T$ satisfying the kernel condition
		for every $r_I^E$ extends to the chart-descending coordinate transformation
		$\Psi(z,s)=(Tz,s)$.  It carries $F$ to
		$F'(w,s)=(\tau TQ(T^{-1}w),\tau G(s))$ for a constant positive
		time factor $\tau$, assuming the target admissible class contains
		this transformed law and any state constraints are transported.
		\par
		\noindent\textup{(ii)}~For coupled stable/critical modes, nonlinear center manifolds,
		network-admissible nonlinear vector fields, or fixed constrained
		state spaces, an extension theorem requires additional hypotheses.  In particular, a named \emph{stable-unit}
		observation is not automatically a critical-mode coordinate
		projection, and must be evaluated through its actual restriction
		to the critical space.
	\end{remark}
	
	\paragraph{Admissible observations in the Pasch example.}
	Example~\ref{ex:anchored-Pasch-inequivalence} separates the two
	critical germs by leading nonlinear order. A more restrictive observed
	orbital comparison fixes paired $S_3$
	equivariance, positive smooth orbital time and invertible stable-block
	descent $\Psi_w(z,w)=\beta(w)$. In $\mathcal B$ this block is an
	auxiliary observation. Requiring its descent changes the class of
	admissible coordinate transformations.
	
	\begin{remark}[Two losses of information]
		\label{rem:critical-status}
		A rank deficiency in the observation can hide a critical mode even
		when the full law is known. Theorem~\ref{thm:center-observation}
		tests the observation on the center manifold~\cite{Kuznetsov1998}.
		If only pair counts are known, the ambiguity can arise earlier,
		in the law itself. Theorems~\ref{thm:activity-drift}
		and~\ref{thm:incidence-jets} locate terms in the drift and its
		derivatives that can distinguish such interactions.
	\end{remark}
	
	\Needspace{12\baselineskip}
	\subsection{Resonant normal forms for three modes}
	\label{subsec:resonant-orbits}
	Which differences between the equations for critical modes
	survive a change of coordinates? We first consider three modes,
	then impose restrictions from the architecture and the symmetry
	of the observations. Theorem~\ref{thm:S3-all-strata} extends the
	generic comparison of Theorem~\ref{thm:S3-invariants} to the
	boundary strata of the quadratic $S_3$ problem.
	
	When both tensors are nonzero,
	Theorem~\ref{thm:colored-critical-support} leaves open their equivalence
	under coordinate changes and positive time rescaling. The classical
	homological calculation~\cite{Kuznetsov1998,PetekRomanovski2026} leads to an
	orbit classification for triadic cross-couplings.
	
	\begin{definition}[Critical jets and admissible changes]
		\label{def:critical-normalform-action}
		\textup{(i)}~For a real critical-mode space $E$ put
		$\mathcal Q_k(E)=\operatorname{Hom}(\operatorname{Sym}^kE,E)$,
		identified with homogeneous polynomial vector fields of degree $k$.
		For a linearization $L:E\to E$, define the degree-$k$ homological
		operator
		\begin{equation}\label{eq:homological}
			\mathscr L_L H(z)=DH(z)Lz-LH(z),\qquad H\in\mathcal Q_k(E).
		\end{equation}
		\par
		\noindent\textup{(ii)}~The allowed critical-mode transformations are local smooth
		coordinate diffeomorphisms with invertible derivative at the critical
		state and \emph{positive} smooth time rescalings, as in
		Definition~\ref{def:orbital-equivalence}.  If a prescribed group
		of package, type, or observation relabelings must also be respected,
		the allowed transformation group is a \emph{subgroup} of this maximal
		smooth orbital group.
	\end{definition}
	
	\begin{proposition}[Orbital changes of the leading nonlinearity]
		\label{prop:homological-ambiguity}
		For a $C^{k+1}$ germ $\dot z=Lz+F_k(z)+O(\|z\|^{k+1})$,
		$F_k\in\mathcal Q_k$, $k\ge2$, take a smooth change
		$z=w+H_k(w)+O(\|w\|^{k+1})$, $H_k\in\mathcal Q_k$, and multiply
		the transformed field by $1+\theta_{k-1}(w)+O(\|w\|^k)$ with
		$\theta_{k-1}$ real homogeneous of degree $k-1$. Then
		\begin{equation*}
			\widetilde F_k=F_k-\mathscr L_LH_k+\theta_{k-1}(w)Lw.
		\end{equation*}
		For diagonalizable $L$ over $\mathbb C$, $z^\alpha e_i$ in an
		eigenbasis is resonant exactly if $\sum_j\alpha_j\lambda_j=\lambda_i$.
		For $L=0$ both corrections vanish. In this zero-linearization
		case, under unrestricted orbital equivalence only the linear
		change and constant time factor remain
		at this order, giving
		\begin{equation}\label{eq:linear-orbit-action}
			S F_k(z)=a_0\,\widetilde F_k(Sz),
			\qquad S\in\operatorname{GL}(E),\ a_0>0.
		\end{equation}
	\end{proposition}
	\begin{proof}
		At degree $k$ the change adds $LH_k-DH_kLw$ and time rescaling
		adds $\theta_{k-1}Lw$ (cf.~\cite{AlgabaEtAl2021}).
		On $z^\alpha e_i$ the operator \eqref{eq:homological}
		acts by $\sum_j\alpha_j\lambda_j-\lambda_i$. Setting $L=0$ leaves
		\eqref{eq:linear-orbit-action} after the linear and constant
		parts are restored. Lower nonlinear terms, if present, would also
		enter the calculation.
	\end{proof}
	
	\begin{theorem}[Five real orbits of quadratic triads]
		\label{thm:five-orbit-triads}
		On the three-dimensional semisimple zero critical space, consider
		\begin{equation}\label{eq:triad-class}
			Q_c(z_1,z_2,z_3)=
			\bigl(c_1z_2z_3,\ c_2z_1z_3,\ c_3z_1z_2\bigr),
			\qquad c=(c_1,c_2,c_3)\in\mathbb R^3\setminus\{0\}.
		\end{equation}
		Two such \emph{pure homogeneous quadratic flows} are smoothly
		orbitally equivalent near the origin if and only if their leading
		quadratic tensors lie in the same row of the following table under
		$\operatorname{GL}(3,\mathbb R)$ coordinate changes and positive time
		rescalings:
		\begin{center}\small
			\begin{tabular}{@{}p{0.30\linewidth}p{0.32\linewidth}p{0.29\linewidth}@{}}
				\toprule
				Condition on $c$ & Representative $Q_c$ & Distinguishing invariant\\
				\midrule
				Exactly one nonzero entry & $(z_2z_3,0,0)$ & image-span dimension $1$\\
				Exactly two, with $c_ic_j>0$ & $(z_2z_3,z_1z_3,0)$ & image dimension $2$; hyperbolic transverse pair\\
				Exactly two, with $c_ic_j<0$ & $(z_2z_3,-z_1z_3,0)$ & image dim. $2$; elliptic pair\\
				All three nonzero, same sign & $(z_2z_3,z_1z_3,z_1z_2)$ & image dimension $3$; same-sign class\\
				All three nonzero, mixed signs & $(z_2z_3,z_1z_3,-z_1z_2)$ & image dimension $3$; mixed-sign class\\
				\bottomrule
			\end{tabular}
		\end{center}
		For general smooth germs $G(z)=Q_c(z)+O(\|z\|^3)$, belonging to
		the same row is \emph{necessary}, not sufficient, for smooth orbital
		equivalence.  Conversely, a mismatch between rows is a rigorous
		inequivalence certificate, even when \emph{both} quadratic tensors
		are nonzero and resonant.  The classification concerns precisely the
		family~\eqref{eq:triad-class}, not all quadratic vector fields,
		gradient tensors, or arbitrary higher-order incidence polynomials.
	\end{theorem}
	\begin{proof}
		Let $B_c$ be the symmetric bilinear polarization of $Q_c$.
		Its image span is the span of precisely those coordinate basis
		vectors $e_i$ for which $c_i\ne0$, so its dimension is the number
		of nonzero coefficients.  By
		Proposition~\ref{prop:leading-jet}, this dimension is an
		orbital invariant.
		
		If only one coefficient is nonzero, a coordinate permutation and a
		nonzero diagonal scaling normalize it to the first representative.
		If exactly two are nonzero, permute to $c_1c_2\ne0$, $c_3=0$.
		The zero set of $Q_c$ is the union of the plane $z_3=0$ and its
		transverse $z_3$-axis.  Any invertible linear equivalence preserves
		these uniquely distinguished linear components.  At a nonzero point
		$t e_3$ of the axis, the transverse linearization is
		\[
		t\begin{pmatrix}0&c_1\\c_2&0\end{pmatrix},
		\]
		whose determinant is $-t^2c_1c_2$.  Hence the sign of $c_1c_2$
		is invariant under linear conjugacy and positive time rescaling.
		Conversely, if the signs agree for two coefficient pairs $c,d$,
		one can take a diagonal map $S=\operatorname{diag}(s_1,s_2,s_3)$
		with $s_2=1$, $s_3^2=c_1c_2/(d_1d_2)>0$, and
		$s_1=d_1s_3/c_1$, giving $SQ_c(z)=Q_d(Sz)$.
		
		If all coefficients are nonzero, the zero set of $Q_c$ is the union
		of the three coordinate axes.  Consequently, every invertible linear
		map satisfying~\eqref{eq:linear-orbit-action} must permute these
		three axes; it is a product of a permutation and a nonsingular
		diagonal map.  After a permutation, write
		$S=\operatorname{diag}(s_1,s_2,s_3)$.
		The equivalence equations are
		\[
		s_ic_i=a_0d_i s_js_k\qquad(\{i,j,k\}=\{1,2,3\}).
		\]
		They imply that all three ratios $d_i/c_i$ have the same sign,
		since $d_i/c_i=s_i^2/(a_0s_1s_2s_3)$.  Thus the sign pattern is
		preserved up to one common reversal and permutation.  There are
		exactly two resulting patterns: all signs equal, and mixed signs.
		Conversely, when the ratio signs agree, choose
		$|s_i|=\sqrt{|d_i/c_i|}$, choose the sign of $s_1s_2s_3$
		accordingly, and put
		$a_0=(\prod_i|s_i|)^{-1}>0$.  The displayed equivalence equations
		then hold.  Hence each listed row is one orbit and the rows are
		distinct. An orbital equivalence of smooth germs must
		identify their leading homogeneous jets. To see why a match
		need not suffice, compare $(z_2z_3,0,0)$ with
		$(z_2z_3+z_1^3,z_2^3,z_3^3)$. The first has two planes of
		equilibria, while the second has only the origin.
	\end{proof}
	
	\begin{remark}[Spectra of the full-support orbits]
		\label{rem:transverse-triad-spectrum}
		Every coordinate axis of $Q_c$ consists of equilibria.  At a
		nonzero point $t e_i$ of the $i$th axis, the transverse eigenvalues
		are $\pm t\sqrt{c_jc_k}$ if $c_jc_k>0$, and
		$\pm i t\sqrt{|c_jc_k|}$ if $c_jc_k<0$, where
		$\{i,j,k\}=\{1,2,3\}$.  Thus the all-same-sign class has
		three transversely saddle-type equilibrium axes, whereas the
		mixed-sign class has one saddle-type axis and two axes with purely
		imaginary transverse linearizations.  The spectral types agree with the algebraic orbit calculation. A stable
		periodic orbit would require information beyond the imaginary pair.
	\end{remark}
	
	\begin{corollary}[Inequivalent resonant triads]
		\label{cor:nonzero-resonant-inequivalence}
		Consider the two zero-linearization packaged amplitude laws on one
		triadic interaction support
		\[
		\dot z=Q_+(z)-\delta\|z\|^2z,
		\qquad
		\dot z=Q_-(z)-\delta\|z\|^2z,\qquad \delta>0,
		\]
		where $Q_+(z)=(z_2z_3,z_1z_3,z_1z_2)$ and
		$Q_-(z)=(z_2z_3,z_1z_3,-z_1z_2)$.
		They have the same zero linearization and both have nonvanishing,
		fully supported, resonant quadratic critical tensors, but are
		\emph{not} smoothly orbitally equivalent near the origin.
		The second law uses a signed, non-gradient local response. Realization by
		positive package weights with a common Euclidean gradient mobility is a
		separate constraint.
	\end{corollary}
	\begin{proof}
		The two leading quadratic fields belong to different three-nonzero
		rows of Theorem~\ref{thm:five-orbit-triads}.  Their cubic damping
		terms do not change the leading-jet obstruction.
	\end{proof}
	
	\begin{remark}[Orbits in the decorated Pasch example]
		\label{rem:pasch-refinement}
		Suppose the critical support consists of one all-critical triple with positive
		package weight and common positive gradient coupling. Its nonzero projected
		quadratic field lies in the \emph{same-sign} row of
		Theorem~\ref{thm:five-orbit-triads}. Varying the magnitude of the nonzero
		coupling preserves the quadratic orbital class.
		The zero-versus-nonzero distinction in
		Theorem~\ref{thm:colored-critical-support} remains rigorous.
		The latter theorem does not require that two nonzero projected tensors
		be inequivalent.  With multiple overlapping triads, signed response
		mechanisms, a nonzero semisimple critical linearization, or additional
		symmetry-preserving restrictions on admissible coordinates, the
		present five-orbit classification no longer applies automatically.
	\end{remark}
	
	\begin{remark}[Scope beyond zero resonance]
		\label{rem:resonance-scope}
		For a nonzero semisimple critical operator $L$, even at one fixed
		homogeneous degree the meaningful object is a class modulo
		$\operatorname{im}\mathscr L_L$, orbital time-rescaling directions,
		and the appropriate linear centralizer or package-symmetry group.
		Later normal-form orders involve further compatibility constraints
		and possible higher-jet moduli.  Theorem~\ref{thm:five-orbit-triads}
		classifies only a particular three-mode, zero-linearization quadratic
		family.
	\end{remark}
	
	\subsection{Restrictions on resonant interactions from packaged structure}
	\label{subsec:decorated-resonant-orbits}
	Mode types, observed supports, oriented rays or calibration may forbid
	permutations and rescalings allowed in
	Theorem~\ref{thm:five-orbit-triads}. We impose monomial changes
	explicitly. Admissibility alone can allow more general
	transformations~\cite{StewartEtAl2003,GolubitskyStewart2017}.
	
	\begin{definition}[Monomial changes of decorated modes]
		\label{def:architecture-monomial}
		\textup{(i)}~Let a packaged dynamical model have a semisimple zero critical space
		$E_c=L_1\oplus L_2\oplus L_3$, with specified one-dimensional
		\emph{mode lines} $L_i$, and a separately typed stable complement.
		Its decorated architecture records selected package carriers, incidence,
		critical/stable types, and named or exchangeable observation supports.
		Let $\Gamma\le S_3$ be the group of \emph{permitted} permutations
		of critical-mode lines induced by automorphisms that preserve these
		decorations and extend to the typed full state space. It need not be
		the full automorphism group of the undecorated hypergraph.
		
		\noindent\textup{(ii)}~Choose a $\Gamma$-invariant additive linear subspace
		$\mathfrak t\le\mathbb R^3$ of permitted \emph{logarithmic positive}
		axis rescalings, and a $\Gamma$-invariant group
		$\mathscr S\le\{\pm1\}^3$ of permitted sign changes. We compare
		germs whose critical coordinate changes have tangent
		\begin{equation}\label{eq:monomial-tangent}
			w_{\pi(i)}=\sigma_i e^{u_i}z_i+O(\|z\|^2),\qquad
			\pi\in\Gamma,\quad u\in\mathfrak t,\quad\sigma\in\mathscr S,
		\end{equation}
		where time changes have a strictly positive leading factor.
		The change on stable coordinates must preserve the declared stable
		types and observation-incidence category; the admissibility of the
		critical tangent~\eqref{eq:monomial-tangent} is part of the
		chosen comparison category. In particular, a mode line can be
		preserved while its orientation is reversed, but a \emph{named
			positive mode ray} excludes such a reversal. Monomial derivatives are an additional restriction on the decoration-preserving
		or $\Gamma$-equivariant diffeomorphisms under consideration.
	\end{definition}
	
	\begin{proposition}[Orbit test under restricted relabeling]
		\label{prop:restricted-orbit-test}
		Consider the nonzero triadic quadratic critical jets
		$Q_c=(c_1z_2z_3,c_2z_1z_3,c_3z_1z_2)$ of
		Theorem~\ref{thm:five-orbit-triads}, in the monomial category of
		Definition~\ref{def:architecture-monomial}. Here we compare
		the critical flows themselves and allow every combination
		of the declared permutation, sign, scaling and positive time
		factors. A lift to a coupled full system would require a
		separate argument. For $S=\{i:c_i\ne0\}$, define the linear map
		\begin{equation}\label{eq:log-action}
			B_S:\mathbb R\oplus\mathfrak t\longrightarrow\mathbb R^S,
			\qquad B_S(t,u)_i=t+2u_i-(u_1+u_2+u_3).
		\end{equation}
		Write $\chi(\mathscr S)=\{\sigma_1\sigma_2\sigma_3:
		\sigma\in\mathscr S\}\subseteq\{\pm1\}$. Then the \emph{pure
			homogeneous quadratic flows} $Q_c$ and $Q_d$ are orbitally equivalent
		under this category if and only if there are a $\pi\in\Gamma$ and an
		$\varepsilon\in\chi(\mathscr S)$ such that
		\begin{equation}\label{eq:orbit-test}
			\begin{gathered}
				\operatorname{supp}(d)=\pi S,\qquad
				\operatorname{sgn}(d_{\pi(i)})
				=\varepsilon\operatorname{sgn}(c_i)\quad(i\in S),\\
				\bigl(\log|d_{\pi(i)}|-\log|c_i|\bigr)_{i\in S}
				\in\operatorname{im}B_S.
			\end{gathered}
		\end{equation}
		For germs with $Q_c$ and $Q_d$ as first nonvanishing jets,
		failure of~\eqref{eq:orbit-test} proves their inequivalence in
		the \emph{specified restricted category}. Passing the test is
		necessary, but does not classify the higher-order germs.
	\end{proposition}
	\begin{proof}
		Let the leading critical coordinate map be
		$w_{\pi(i)}=s_i z_i$, where $s_i=\sigma_i e^{u_i}$.
		Writing the positive multiplier of the pushed-forward vector field
		as $a=e^t$ (the reciprocal of the factor in the defining
		orbital-equivalence identity), the coefficient action is
		\begin{equation}\label{eq:coefficient-action}
			d_{\pi(i)}=a\frac{s_i}{s_js_k}c_i
			=\frac{a s_i^2}{s_1s_2s_3}c_i,
			\qquad \{i,j,k\}=\{1,2,3\}.
		\end{equation}
		It preserves the support up to $\pi$ and changes all nonzero
		coefficient signs by the common factor
		$\varepsilon=\sigma_1\sigma_2\sigma_3$. Taking absolute-value
		logarithms yields precisely~\eqref{eq:log-action}. Hence the
		test is necessary. Conversely, a witness
		$(\pi,\varepsilon,(t,u))$ for~\eqref{eq:orbit-test} supplies
		$\sigma\in\mathscr S$ with product $\varepsilon$; the linear
		coordinate change with entries $s_i=\sigma_i e^{u_i}$ and time
		multiplier $e^t$ realizes~\eqref{eq:coefficient-action}
		for all three coordinates, including zeros. Therefore it is
		sufficient for equivalence of the homogeneous quadratic flows.
		For smooth germs with vanishing linearization, the leading-jet result of
		Proposition~\ref{prop:leading-jet} applies to their allowed
		tangents and positive time factors, giving the stated obstruction.
	\end{proof}
	
	\begin{corollary}[Orbit counts under independent rescaling]\label{cor:decorated-orbit-counts}
		If $\mathfrak t=\mathbb R^3$, every coefficient magnitude can be
		normalized independently on its nonzero support. In this case the
		classes are exactly the orbits of the nonzero signed-support vectors
		$\{-1,0,1\}^3\setminus\{0\}$ under the line permutation group
		$\Gamma$ and the common sign-reversal group $\chi(\mathscr S)$.
		For the following fully specified admissible groups the numbers
		of nonzero classes are:
		\begin{center}\small
			\begin{tabular}{@{}lccccc@{}}
				\toprule
				Allowed line permutations & Allowed sign flips
				& one nonzero & two nonzero & three nonzero & total\\
				\midrule
				$\Gamma=\{1\}$ & all signed axes & 3 & 6 & 4 & \textbf{13}\\
				$\Gamma=\langle(12)\rangle$ & all signed axes & 2 & 4 & 3 & \textbf{9}\\
				$\Gamma=S_3$ & all signed axes & 1 & 2 & 2 & \textbf{5}\\
				$\Gamma=\{1\}$ & positive axes only & 6 & 12 & 8 & \textbf{26}\\
				$\Gamma=\langle(12)\rangle$ & positive axes only & 4 & 7 & 6 & \textbf{17}\\
				$\Gamma=S_3$ & positive axes only & 2 & 3 & 4 & \textbf{9}\\
				\bottomrule
			\end{tabular}
		\end{center}
		Here ``all signed axes'' means
		$\mathscr S=\{\pm1\}^3$, whereas ``positive axes only'' means
		$\mathscr S=\{(1,1,1)\}$. The $S_3$ signed row recovers exactly
		the five classes of Theorem~\ref{thm:five-orbit-triads}.
	\end{corollary}
	\begin{proof}
		For $\mathfrak t=\mathbb R^3$, the map
		$u\mapsto(2u_i-\sum_j u_j)_{i=1}^3$ is invertible: its eigenvalue
		on the all-ones line is $-1$, and its eigenvalue on the
		sum-zero plane is $2$. Thus~\eqref{eq:log-action} is
		surjective on every support $S$. Only support locations and signs
		survive. The full signed-axis group acts on the coefficient signs
		by one simultaneous reversal, not by three independent reversals;
		permutations act by relabelling entries. Enumerating the orbits of
		the $26=3^3-1$ nonzero signed-support patterns gives the table.
		For example, with named axes and common sign reversal, there are
		$3$ one-support orbits, $3\cdot2=6$ two-support orbits, and
		$2^3/2=4$ full-support orbits. For an explicit check, weight each fixed pattern by $z^m$
		where $m$ counts its nonzeros. A permutation cycle of length
		$j$ gives $1+2z^j$ choices by weight. With simultaneous
		sign reversal it gives $1+2z^j$ for even $j$ and $1$ for odd
		$j$, since a nonzero sign must alternate. Multiply over cycles,
		average over the allowed group, and discard the constant term.
		Each orbit contributes once by orbit--stabilizer. For the
		transposition group the respective polynomials with and without
		reversal are $2z+4z^2+3z^3$ and $4z+7z^2+6z^3$.
		Using one identity, three transpositions and two three-cycles
		for $S_3$ gives $z+2z^2+2z^3$ and $2z+3z^2+4z^3$.
	\end{proof}
	
	\begin{example}[Labels split a quadratic orbit]
		\label{ex:anchored-inequivalence}
		Let an all-critical selected triad have mode lines $L_1,L_2,L_3$.
		If every critical-mode observation is individually named, so that
		$\Gamma=\{1\}$ and independent signed axis scalings are allowed,
		then
		\[
		Q_{(1,1,0)}=(z_2z_3,z_1z_3,0),\qquad
		Q_{(1,0,1)}=(z_2z_3,0,z_1z_2)
		\]
		are \emph{not} equivalent: the labelled active output supports
		$\{1,2\}$ and $\{1,3\}$ differ. Under the maximal uncolored
		$S_3$ action they do belong to the same two-active, same-sign
		class of Theorem~\ref{thm:five-orbit-triads}.
		If modes $1,2$ are exchangeable but mode $3$ is distinguished by
		a distinct mode color, stable-mode incidence anchor, or named observation decoration, the
		permutation group is $\langle(12)\rangle$, giving the intermediate
		nine-class row of Corollary~\ref{cor:decorated-orbit-counts}.
		These fields are output-selective triadic response laws, not the
		common-positive-mobility gradient of one triple.  The comparison uses
		declared observation-preserving maps; if all mode labels may be
		forgotten, the stronger inequivalence conclusion no longer applies.
	\end{example}
	
	\begin{proposition}[Automorphisms of decorated Pasch systems]
		\label{prop:pasch-automorphisms}
		Use the package family $\mathcal B$ of
		Example~\ref{ex:anchored-Pasch-inequivalence}, namely
		\[
		\mathcal B=\{\{1,2,4\},\{1,3,5\},\{2,3,6\},\{4,5,6\}\},
		\qquad C=\{1,2,4\},\quad S=\{3,5,6\},
		\]
		with $C$ critical and $S$ stable.  Under type-preserving
		package-incidence automorphisms, the induced permutation group on
		$(L_1,L_2,L_4)$ is $S_3$.  If the stable coordinate $3$ has an
		individually \emph{named auxiliary observation} while the remaining
		stable labels may be permuted, the induced group is
		$\langle(12)\rangle$.  If both stable coordinates $3$ and $5$ are
		individually named, the induced group is trivial.
		Consequently, in the independently rescalable signed-line
		comparison category, the associated \emph{full triadic coefficient
			family} has respectively $5$, $9$, and $13$ restricted quadratic
		orbital classes.  These counts refer to the comparison category,
		not to the much smaller one-parameter common-gradient model.
	\end{proposition}
	\begin{proof}
		The all-critical edge $\{1,2,4\}$ is uniquely characterized
		by its types. The three mixed edges contain one critical and two stable vertices: critical vertices $1,2,4$ index the stable pairs $\{3,5\}$, $\{3,6\}$, $\{5,6\}$, respectively. Every permutation of the stable triangle induces its edge permutation, and this action on the three edges is faithful and realizes every permutation of the critical vertices. Conversely the mixed triples uniquely determine the stable extension. Thus the induced group is $S_3$. Fixing stable vertex $3$ leaves identity and the critical transposition $(12)$. Fixing stable vertex $5$ as well fixes all stable vertices and hence all critical vertices; only the identity remains.  The class counts now follow from
		Corollary~\ref{cor:decorated-orbit-counts}.  The named single-unit observations are \emph{auxiliary} measurements. The
		original triple-package interiors stay fixed.
	\end{proof}
	
	\begin{proposition}[Continuous invariants under calibration]
		\label{prop:calibrated-moduli}
		Suppose the named or exchangeable mode lines admit only a common
		positive rescaling, so
		$\mathfrak t=\operatorname{span}\{(1,1,1)\}$, together with a
		fixed sign group $\mathscr S$ and a permutation group $\Gamma$.
		Then the orbit of a nonzero $c$ is determined by its support and
		sign data modulo the allowed finite actions, and by its \emph{positive
			relative coefficient magnitudes}
		\begin{equation}\label{eq:normalized-ratios}
			\left(\frac{|c_i|}{\sum_{j\in S}|c_j|}\right)_{i\in S}
		\end{equation}
		with the \emph{same} permitted permutation matching the support,
		signs up to one allowed reversal, and normalized magnitudes.
		On a stratum with $|S|=m$
		there are $m-1$ continuous magnitude parameters prior to finite
		group identifications. In particular,
		$Q_{(1,1,1)}$ and $Q_{(1,1,2)}$ belong to the same maximal
		five-orbit class, but are \emph{inequivalent} under common calibration
		even if all coordinate permutations and sign flips are permitted.
	\end{proposition}
	\begin{proof}
		Putting $u_1=u_2=u_3=v$ into~\eqref{eq:log-action}
		gives $B_S(t,u)_i=t-v$ for every active $i$. Hence an allowed
		transformation changes all active coefficient magnitudes by one
		common positive multiplier, followed by a permutation. This
		preserves the normalized relative magnitudes
		\eqref{eq:normalized-ratios} under the permutation matching
		the signs. Conversely, for such a simultaneous match, the ratio
		of the two sums of absolute values supplies the common scaling
		and Proposition~\ref{prop:restricted-orbit-test} applies.
		Matching separately would, for example, identify $(1,2,-3)$
		and $(-1,2,3)$ under unrestricted permutations and axis signs.
		Their distinct magnitudes force the identity permutation, which
		cannot match these sign patterns even with a common reversal.
		The normalization places the positive magnitudes in an open simplex
		of dimension $m-1$; a finite permutation group does not change
		that local dimension. The normalized magnitude triples of the
		stated examples are $(1/3,1/3,1/3)$ and
		$(1/4,1/4,1/2)$; no permutation identifies them.
	\end{proof}
	
	\begin{remark}[Invariant dimension under partial calibration]
		\label{rem:general-log-moduli}
		For an arbitrary allowed logarithmic scaling space
		$\mathfrak t$, the continuous magnitude moduli on a fixed
		nonzero support $S$ form the quotient
		$\mathbb R^S/\operatorname{im}B_S$ of dimension
		$|S|-\operatorname{rank}B_S$. This is a \emph{complete local
			magnitude-orbit description in the stated monomial category}.
		Finite sign and permutation actions may identify points in this
		quotient. They cannot, however, remove a genuinely positive
		continuous quotient dimension. Changing which observation units
		are declared calibratable changes the allowed group and hence
		changes the invariant itself.
	\end{remark}
	
	\begin{remark}[Three symmetry requirements]
		\label{rem:group-vs-equivariance}
		\textup{(i)}~A decorated architecture can admit a permutation $\pi$ as an
		\emph{allowed relabelling} even when a particular weighted dynamical
		law $Q_c$ is not invariant under $\pi$. \par
		\noindent\textup{(ii)}~If one separately imposes
		\emph{equivariance} of the law under $\Gamma$, the coefficient
		vector must satisfy $c_{\pi(i)}=c_i$, which restricts the families
		being classified. \par
		\noindent\textup{(iii)}~Requiring the \emph{coordinate transformations}
		themselves to commute with $\Gamma$ imposes an additional
		centralizer condition; a general centralizer need not preserve
		the chosen mode lines and may be nonmonomial. The classification concerns the stated mode-line restrictions. Larger
		equivariant groups and general decoration-preserving diffeomorphisms lead to
		different orbit problems.
		The symmetries or admissible maps of network dynamics need not be
		recoverable from the automorphism group alone, in agreement with
		classical coupled-cell network theory~\cite{StewartEtAl2003,GolubitskyStewart2017}.
	\end{remark}
	
	\begin{remark}[Gradient constraints without calibration]\label{rem:gradient-limitation}
		The one-triad common-positive-gradient response used in
		Example~\ref{ex:anchored-Pasch-inequivalence} has, in the
		all-critical model, $c_1=c_2=c_3=\gamma w>0$ when the common
		mobility is normalized and the triad weight is $w>0$.
		Consequently, independent positive rescalings (and positive time
		changes) normalize every such nonzero response to one quadratic
		orbit, even when the three critical-mode lines are named.
		Additional coefficient classes in the present theorem require
		actual distinctions in active output support, response signs,
		restrictions on measurement units, or a broader interaction law.
		No different criticality threshold follows from this algebraic
		orbit splitting alone; realizability by a specific finite-state
		Markov or positive-gradient model must be checked independently.
	\end{remark}
	
	\subsection{Quadratic jets and symmetry restrictions}
	\label{subsec:quadratic-jets}
	
	The preceding classification fixes additional structure on the mode lines.
	We now retain a transposition symmetry and ask what follows from that symmetry
	alone.
	
	\begin{proposition}[$C_2$ jets and triadic orbits]
		\label{prop:C2-quad}
		For the permutation $(12)$ on the critical space, use
		$u=z_1+z_2$, $v=z_1-z_2$, $w=z_3$.  The general
		$C_2$-equivariant homogeneous quadratic field has the form
		\begin{equation}\label{eq:C2-quad}
			\begin{aligned}
				\dot u&=f_2(u,w)+r v^2,\\
				\dot w&=g_2(u,w)+s v^2,\\
				\dot v&=v(h u+k w),
			\end{aligned}
		\end{equation}
		where $f_2,g_2$ are arbitrary binary quadratic forms.
		This equivariant tensor space has dimension ten and is acted on by
		$\operatorname{GL}_2(\mathbb R)\times\mathbb R^\times$,
		with a possible additional positive time factor.
		Within it, the \emph{nonzero genuinely equivariant} triadic family
		from Theorem~\ref{thm:five-orbit-triads} is precisely
		\begin{equation}\label{eq:C2-triad}
			Q_{a,b}(z)=(a z_2z_3,a z_1z_3,b z_1z_2),
			\qquad (a,b)\ne(0,0).
		\end{equation}
		The pure homogeneous fields in~\eqref{eq:C2-triad} have exactly four orbits under the full $C_2$ centralizer:
		\begin{center}\small
			\begin{tabular}{@{}ll@{}}\toprule
				Coefficient condition & Representative $(c_1,c_2,c_3)$\\\midrule
				$a=0$, $b\ne0$ & $(0,0,1)$\\
				$a\ne0$, $b=0$ & $(1,1,0)$\\
				$ab>0$ & $(1,1,1)$\\
				$ab<0$ & $(1,1,-1)$\\\bottomrule
			\end{tabular}
		\end{center}
		This is a classification \emph{inside the equivariant triadic subfamily}, not of all ten-parameter fields~\eqref{eq:C2-quad}.
	\end{proposition}
	
	\begin{proof}
		Equivariance under $v\mapsto-v$ forces the $u,w$ components to
		be even in $v$, and the $v$ component to be odd in $v$; homogeneity
		of degree two gives precisely~\eqref{eq:C2-quad}.
		There are $3+1+3+1+2=10$ independent coefficients.
		For the triad, commuting with $(12)$ requires $c_1=c_2=a$;
		then $\dot u=a u w$, $\dot v=-a v w$ and
		$\dot w=b(u^2-v^2)/4$.
		Each of the four displayed cases lies in a different one of the maximal five classes of Theorem~\ref{thm:five-orbit-triads} (respectively one active,
		two same-sign, three same-sign, three mixed-sign coefficients).
		They therefore cannot be merged by the smaller $C_2$ centralizer.
		Conversely a commuting diagonal map
		$\operatorname{diag}(s,s,t)$, with arbitrary nonzero $s,t$,
		acts on the coefficients, up to a positive time factor $\tau$, by
		\[
		a\longmapsto\frac{\tau a}{t},\qquad
		b\longmapsto\frac{\tau b t}{s^2}.
		\]
		These two rescalings normalize each of the four cases to the
		listed representative, because the sign of $ab$ is the only
		remaining nonzero-pair constraint.  Thus the stated four
		orbits are complete within the triadic subfamily.
	\end{proof}
	
	\begin{remark}[Three Pasch classifications]
		\label{rem:obs-vs-centralizer}
		In the decorated Pasch example of
		Proposition~\ref{prop:pasch-automorphisms}, the abstract
		symmetry filtration is $S_3\supset C_2\supset\{1\}$.
		\par
		\noindent\textup{(i)}~If one imposes genuine $S_3$-equivariance of a \emph{triadic law},
		its three coefficients must be equal, giving one nonzero
		triadic orbit; genuine $C_2$-equivariance gives the four orbits
		of Proposition~\ref{prop:C2-quad}.  \par
		\noindent\textup{(ii)}~The earlier counts
		$5\to9\to13$ instead concerned arbitrary triadic laws under
		\emph{allowed monomial relabelings}, not laws required to have
		those symmetries.  \par
		\noindent\textup{(iii)}~Under full centralizers the groups enlarge
		when fewer symmetries are imposed; for $\Gamma=\{1\}$ one has
		$\operatorname{GL}_3$, and the triadic family again has five
		maximal orbits from Theorem~\ref{thm:five-orbit-triads}.
		These are different classification problems and the orbit counts
		need not vary monotonically with decoration.
		
		Naming a stable-mode measurement may restrict permitted package
		relabelings without determining which critical-mode \emph{mixings}
		are legal.  Requiring all three critical coordinates to be fixed
		pointwise would eliminate nontrivial linear critical changes;
		allowing only common calibrated scaling recovers a different
		restricted category.  The observation rule must therefore specify the admissible tangent group.
		The	group $\Gamma$ alone leaves that choice undetermined.
		Positivity,	gradient structure, conservation and kinetic constraints, when imposed,
		further restrict the realizable tensors within the orbit classification.
	\end{remark}
	
	\begin{remark}[Limits of the normal form]
		\label{rem:centralizer-scope}
		\textup{(i)}~The $S_3$ invariant pair~\eqref{eq:S3-complete-invariants}
		classifies the generic $ABD\ne0$ stratum of its
		four-parameter equivariant quadratic field space; the nongeneric
		strata are treated in Theorem~\ref{thm:S3-all-strata} below.
		\par
		\noindent\textup{(ii)}~The $C_2$ classification covers the two-parameter triadic subfamily. The four orbits in Proposition~\ref{prop:C2-quad}
		do not classify the full ten-parameter family. \par
		\noindent\textup{(iii)}~These results concern homogeneous quadratic
		terms at vanishing linearization. A classification of their orbits
		alone determines neither a critical parameter nor a phase boundary.
	\end{remark}
	
	\subsection{Nongeneric \texorpdfstring{$S_3$}{S3}-equivariant quadratic strata}
	\label{subsec:nongeneric-S3}
	
	We complete the $S_3$ classification in
	Remark~\ref{rem:centralizer-scope}\textup{(i)} by including tensors with $ABD=0$.
	The action consists of the full real centralizer and positive time rescaling.
	For the action of coordinate changes on admissible network maps, see~\cite{GolubitskyStewart2017}.
	Requiring the changes to preserve the specified observations can further restrict
	the group.
	Orbit strata alone imply no phase boundary.
	
	\begin{lemma}[Two effective centralizer parameters]
		\label{lem:effective-action}
		With the coefficient convention of~\eqref{eq:S3-tensor}, the full $S_3$ centralizer and positive constant time rescaling have exactly	the same orbits as the action of $(\mathbb R^\times)^2$ given by
		\begin{equation}\label{eq:weighted-action}
			(x,y)\cdot(A,B,C,D)
			=\left(xA,\frac{y^2}{x}B,xC,yD\right),\qquad xy\ne0.
		\end{equation}
		The corresponding weights are $w_A=w_C=(1,0)$,
		$w_B=(-1,2)$, and $w_D=(0,1)$.
	\end{lemma}
	\begin{proof}
		In~\eqref{eq:S3-coeff-action}, set $x=\tau/p$ and
		$y=\tau/q$.  Then $\tau p/q^2=y^2/x$.  Conversely every
		$x,y\in\mathbb R^\times$ arises by taking
		$\tau=1$, $p=1/x$, $q=1/y$.  The weight description is
		immediate.  In particular, positive time rescaling imposes no
		additional hidden coefficient-sign restriction after the unrestricted
		real centralizer is allowed.
	\end{proof}
	
	For a coefficient vector $c=(A,B,C,D)$, write
	$S(c)=\{U\in\{A,B,C,D\}:U\ne0\}$ for its \emph{coefficient
		support}.  Since every transformation~\eqref{eq:weighted-action}
	multiplies each coefficient by a nonzero factor, the exact support is
	an orbit invariant.  Different supports are never equivalent, although
	their orbit closures may meet.
	
	\begin{theorem}[Nongeneric $S_3$ orbits]
		\label{thm:S3-all-strata}
		Consider the homogeneous $S_3$-equivariant quadratic fields of
		Theorem~\ref{thm:S3-invariants}. Allow the \emph{full real critical
			centralizer} and positive time rescaling. Two coefficient vectors are orbitally
		equivalent if and only if their supports agree and their invariants in the
		following table agree.  A dash means that
		every coefficient vector in that exact support is equivalent.
		\begin{center}
			\small
			\renewcommand{\arraystretch}{1.13}
			\begin{tabular}{@{}llc@{}}
				\toprule
				Exact nonzero support & Complete invariant(s) & Orbit dimension\\
				\midrule
				$A$, $B$, $C$, $D$ (four supports) & --- & $1$\\
				$AB$ & $\operatorname{sgn}(AB)\in\{\pm1\}$ & $2$\\
				$AC$ & $C/A\in\mathbb R^\times$ & $1$\\
				$AD$ & --- & $2$\\
				$BC$ & $\operatorname{sgn}(BC)\in\{\pm1\}$ & $2$\\
				$BD$ & --- & $2$\\
				$CD$ & --- & $2$\\
				$ABC$ & $\big(C/A,\operatorname{sgn}(AB)\big)$ & $2$\\
				$ABD$ & $D^2/(AB)\in\mathbb R^\times$ & $2$\\
				$ACD$ & $C/A\in\mathbb R^\times$ & $2$\\
				$BCD$ & $BC/D^2\in\mathbb R^\times$ & $2$\\
				$ABCD$ & $\big(C/A,D^2/(AB)\big)\in(\mathbb R^\times)^2$ & $2$\\
				\bottomrule
			\end{tabular}
		\end{center}
		The zero tensor forms one additional orbit.  Thus the four-parameter
		equivariant quadratic space has exactly the fifteen nonempty support
		strata and the zero stratum; the table describes \emph{all} orbits,
		including the nongeneric sets $ABD=0$.  Nonzero invariant parameters
		are signed real numbers unless explicitly designated as sign labels.
	\end{theorem}
	
	\begin{proof}
		Equation~\eqref{eq:weighted-action} shows directly that the
		listed ratios and sign products are invariant.  Conversely, consider
		two vectors with identical support and the listed invariant values.
		Whenever $A$ (respectively $C$) is active, choose $x=A'/A$
		(respectively $x=C'/C$); if both are active, equality of $C/A$
		ensures the choices agree.  Whenever $D$ is active, choose $y=D'/D$.
		If $B$ and $D$ are active but neither $A$ nor $C$ is active,
		set $x=y^2B/B'$.  If $B$ is active, $D$ is absent, and either $A$
		or $C$ is active, choose a nonzero $y$ satisfying
		$y^2=xB'/B$; this is possible exactly when
		$\operatorname{sgn}(AB)$ or $\operatorname{sgn}(BC)$ agrees,
		as appropriate.  If only $B$ is active, take $y=1$ and $x=B/B'$.
		Any unspecified parameter can be chosen to be $1$.
		For supports containing $B,D$ and at least one of $A,C$,
		the stated signed ratio $D^2/(AB)$ or $BC/D^2$ ensures that
		the chosen $x,y$ also send $B$ to $B'$.
		The $ABC$ case uses the pair of invariants displayed in the table;
		the all-nonzero case is exactly
		Theorem~\ref{thm:S3-invariants}.  These constructions realize
		every stated equivalence with $x,y\in\mathbb R^\times$, proving
		sufficiency.  The orbit dimensions follow from the ranks of the
		active weights $w_U$ over $\mathbb R$; they are $1$ precisely for
		a singleton support or the two-coefficient support $AC$, and $2$
		for all remaining nonzero supports.  The zero vector is fixed by
		the whole group.
	\end{proof}
	
	Arjevani and Field study quadratic equivariants and symmetry breaking
	on the standard representation of the symmetric
	group~\cite{ArjevaniField2022}. We study the permutation
	representation, which also has a trivial line. The full critical
	centralizer acts on four coefficients. We give complete invariants for
	each of the fifteen nonempty supports. A specified readout may further
	restrict the allowed transformations.
	
	\begin{proposition}[Stabilizers and orbit closures]
		\label{prop:stabilizers-closures}
		The stabilizer of a tensor with support $S$ is precisely
		\begin{equation*}
			\operatorname{Stab}(S)=\left\{(x,y)\in(\mathbb R^\times)^2:
			x=1\ \text{if }A\text{ or }C\in S,\quad
			y^2=x\ \text{if }B\in S,\quad
			y=1\ \text{if }D\in S\right\}.
		\end{equation*}
		For $S=AB$, $BC$, or $ABC$ the stabilizer is
		$\{(1,1),(1,-1)\}$, whereas it is trivial for the other
		rank-two exact supports.  For $S=A,B,C,D$ singly or $S=AC$,
		the stabilizer has one real dimension, and the zero tensor has
		the entire two-dimensional group as stabilizer.
		
		Every nonzero affine orbit has the \emph{zero tensor} in its
		closure.  More specifically, an orbit with all four coefficients
		nonzero has closure equal to the union of: (i) that orbit,
		(ii) the unique $AC$-support orbit with the same ratio $C/A$,
		(iii) the unique $B$-only orbit, and (iv) the zero tensor.
		Consequently the naive affine orbit space is not $T_1$, and the
		ordinary polynomial invariant ring is constant.  The lower-support loci and changes of stabilizer describe degeneration of orbit
		types. With this quotient topology the orbit space cannot be a
		Hausdorff manifold with boundary.
	\end{proposition}
	
	\begin{proof}
		The stabilizer formula follows by setting the multiplier of every
		active coefficient in~\eqref{eq:weighted-action} equal to $1$.
		Its dimension and the asserted two-element cases are immediate.
		The one-parameter subgroup $(x,y)=(t,t)$ multiplies the entire
		quadratic coefficient vector by $t$; letting $t\downarrow0$ puts
		$0$ in every nonzero orbit closure.  If all four coefficients are
		nonzero, the two exact identities
		\[
		C=(C_0/A_0)A,\qquad
		D^2=(D_0^2/(A_0B_0))AB
		\]
		hold along its orbit, where the subscript $0$ denotes the starting
		coefficients.  At any finite boundary limit with $A\ne0$ and
		$B\ne0$, these identities force $C,D\ne0$, and the complete
		invariant theorem places the limit on the original orbit.  If
		$A\ne0$ but $B=0$, the identities force $D=0$ while
		$C/A=C_0/A_0$, giving the displayed $AC$ orbit.  If $A=0$,
		they force $C=D=0$, leaving the $B$-only orbit or zero.
		All these possibilities occur: $x=1,y\to0$ yields the $AC$
		limit, and $x=t,y=\sqrt t$ with $t\downarrow0$ yields a
		nonzero $B$-only limit.  Finally every polynomial invariant is
		constant because invariance under $(t,t)$ forces
		$f(tc)=f(c)$ for all $t>0$, and continuity at $t=0$ gives
		$f(c)=f(0)$.  The nonclosed orbit statement implies the naive
		affine orbit quotient is not $T_1$.
	\end{proof}
	
	\begin{corollary}[Boundary incidences by support]
		\label{cor:all-orbit-boundaries}
		The nonzero \emph{proper} boundary supports in the closure of an
		orbit with exact support $S$ are exactly those in the table below;
		the zero tensor belongs to every closure.  Whenever a boundary
		has support $AC$, its ratio $C/A$ is inherited from the original
		orbit.  A boundary support designation means the corresponding
		orbit, not the entire set of tensors having that support.
		\begin{center}\small
			\begin{tabular}{@{}ll@{}}
				\toprule
				Original exact support $S$ & Proper nonzero boundary supports\\
				\midrule
				$ABCD$ & $AC,\ B$\\
				$ABC$ & $AC,\ B$\\
				$ABD$ & $A,\ B$\\
				$ACD$ & $AC,\ D$\\
				$BCD$ & $B,\ C$\\
				$AB$ & $A,\ B$\\
				$AC$ & none\\
				$AD$ & $A,\ D$\\
				$BC$ & $B,\ C$\\
				$BD$ & $B,\ D$\\
				$CD$ & $C,\ D$\\
				$A,B,C,D$ singly & none\\
				\bottomrule
			\end{tabular}
		\end{center}
	\end{corollary}
	
	\begin{proof}
		Group the active $A,C$ coordinates into one block $U$,
		ignoring it if neither is present. They scale by the same
		factor $x$, so a nonempty block survives intact or disappears,
		and any surviving ratio $C/A$ is fixed. The other two blocks
		are $B,D$ with multipliers $y^2/x,y$. Limits retaining every
		active block are in the original orbit by continuity of its
		invariants on that support and Theorem~\ref{thm:S3-all-strata}.
		If all three blocks are present, the identity
		$D^2=\kappa U_i B$ for any active entry $U_i$ of $U$ and some
		fixed nonzero $\kappa$ leaves only $U$ or $B$ as proper nonzero
		limits. With two blocks only a single surviving block is possible,
		and one block has no proper nonzero limit.
		For $t\downarrow0$, $(x,y)=(1,t)$ keeps $U$ alone and
		$(t,\sqrt t)$ keeps $B$ alone whenever the indicated block
		was present. To keep $D$ alone use $(t,1)$ when $B$ is absent
		and $(t^{-1},1)$ when $U$ is absent. Each resulting limit
		brings its entire orbit into the closure by group invariance.
	\end{proof}
	
	\begin{remark}[Invariant ratios at the boundary]
		\label{rem:boundary-ratios}
		The rational pair $(C/A,D^2/(AB))$ is defined and complete on the stratum
		$ABD\ne0$; for example the ratio $C/A$ still makes sense on
		$AC$ and $ACD$, while the signed ratio $BC/D^2$ is appropriate
		on $BCD$.  The affine orbit closures above show why no continuous
		extension of the generic pair can separate \emph{all} lower orbits.
		Projectivizing or imposing physical normalization requires a newly
		specified quotient construction; it does not turn these orbit-closure
		relations into a thermodynamic critical boundary.
	\end{remark}
	
	\begin{remark}[Restrictions on changes of coordinates]
		\label{rem:orbit-status}
		The homological equation of normal-form theory
		\cite{AlgabaEtAl2021,Kuznetsov1998} leaves a choice of coordinates.
		Restricting that choice to admissible network maps
		\cite{GolubitskyStewart2017} changes which coefficients can be
		identified. Theorem~\ref{thm:five-orbit-triads} gives the five real
		orbits of quadratic triads. Proposition~\ref{prop:restricted-orbit-test}
		tests restricted relabellings. For $S_3$, the classification includes
		nongeneric strata, their stabilizers and boundaries
		(Theorem~\ref{thm:S3-all-strata}, compare~\cite{ArjevaniField2022}).
	\end{remark}
	
	\Needspace{14\baselineskip}
	\section{Admission constraints, equilibrium and switching}\label{sec:equilibrium}
	The selected states of a package can restrict the configurations
	contributing to a given collective reading. We apply the counting
	argument of Section~\ref{sec:stationary-selection} to synchronized
	carriers and compare Gibbs fluctuations with switching times.
	For models with channel coefficients $a_{J,N,\lambda}$ and local
	energies $\Phi_{J,N,\lambda}$ we use the Hamiltonian
	\begin{equation*}
		H_{N,\lambda}(x)
		=\sum_{J\in\cJ_N}a_{J,N,\lambda}
		\Phi_{J,N,\lambda}(x|_{S_N(J)}),
	\end{equation*}
	with specified normalization. A jump law instead specifies
	\begin{equation*}
		(\calL_{N,\lambda}f)(x)
		=\sum_{J\in\cJ_N}(\calL_{J,N,\lambda}f)(x).
	\end{equation*}
	Each jump channel has nonnegative off-diagonal rates, zero row sums and
	specified read and write supports. The Hamiltonian fixes no kinetics, and a
	generator need not determine its channel decomposition. A retained admission
	constraint requires zero rate from each admitted state to its complement.
	Suppressing positive exit rates changes the law.
	
	\subsection{Phase criteria and the Curie--Weiss model}
	Recall from Definition~\ref{def:collective-phase} that
	$Z_N(\lambda)=\sum_{x\in X_N}e^{-H_{N,\lambda}(x)}$ and
	$p_N(\lambda)=|V_N|^{-1}\log Z_N(\lambda)$.
	
	\begin{proposition}[Finite-volume analyticity]
		\label{prop:finite-analytic}
		For a fixed finite nonempty $X_N$ and energies real analytic in
		$\lambda$ on an open real domain, the pressure and Gibbs expectations
		of fixed observables are real analytic.
	\end{proposition}
	\begin{proof}
		The partition function is positive and analytic. Take its logarithm
		or divide the observable's finite weighted sum by it.
	\end{proof}
	
	\begin{example}[Curie--Weiss benchmark]
		\label{ex:curie-weiss}
		For unconstrained spins $\sigma_i=\pm1$ with energy
		$-\lambda(\sum_i\sigma_i)^2/(2N)$, binomial counting gives
		\[
		p(\lambda)=\max_{|m|\le1}
		\left\{-\sum_{\pm}\frac{1\pm m}{2}\log\frac{1\pm m}{2}
		+\frac{\lambda m^2}{2}\right\}.
		\]
		The maximizer is zero for $\lambda\le1$ and the two maximizers for
		$\lambda>1$ are $\pm m_\lambda$, where $m_\lambda$ is the positive
		solution of $m=\tanh(\lambda m)$
		\cite[Chapter~2]{FriedliVelenik2017}. The entropy here counts every spin
		configuration. Restricting the selected states of a carrier changes
		that count even at fixed energy (Example~\ref{ex:entropy}).
	\end{example}
	
	\subsection{Entropy, pressure and equilibrium phases}
	\label{sec:pressure}
	Admission determines which configurations enter the Gibbs sum.
	To use the Gibbs law as a stationary distribution, we assume or
	prove that the dynamics preserve it.
	
	\begin{theorem}[Pressure from collective counting]
		\label{thm:pressure}
		Let $X_N$ be finite nonempty admitted configurations, $M_N:X_N\to K$
		where $K$ is a compact metric space, and $D_N=M_N(X_N)$. Assume
		$N^{-1}\log |D_N|\to0$ and $D_N$ converges in Hausdorff distance to a
		nonempty compact $D\subseteq K$. Write
		$g_N(z)=|\{x\in X_N:M_N(x)=z\}|$. Suppose there are continuous real
		functions $s,E$ on $K$ with
		\[
		\sup_{z\in D_N}|N^{-1}\log g_N(z)-s(z)|\to0,\qquad
		\sup_{x\in X_N}|N^{-1}H_N(x)-E(M_N(x))|\to0.
		\]
		For $Z_N=\sum_{x\in X_N}e^{-H_N(x)}$ and $\mu_N(x)=e^{-H_N(x)}/Z_N$,
		\[
		\lim_{N\to\infty}N^{-1}\log Z_N=p=\max_{z\in D}(s(z)-E(z)).
		\]
		The observed Gibbs laws satisfy a large-deviation principle on $K$
		at speed $N$ with good rate function
		\[
		I(z)=\begin{cases}p-s(z)+E(z),&z\in D,\\+\infty,&z\notin D.\end{cases}
		\]
		In particular every weak subsequential limit is supported on the
		maximizers, and a unique maximizer gives convergence to its point mass.
		The theorem determines neither coexistence weights at multiple maxima
		nor dynamical accessibility between them.
	\end{theorem}
	\begin{proof}
		Uniformly on $D_N$, the unnormalized weight of a fiber at $z$ is
		$\exp\{N(s(z)-E(z)+o(1))\}$. Summing any nonempty subcollection
		changes its largest normalized log weight by at most
		$N^{-1}\log|D_N|=o(1)$. Continuity and Hausdorff convergence give the
		pressure formula. For a closed set, every limit of maximizing points
		in its intersection with $D_N$ belongs to its intersection with $D$,
		by compactness. For an open set, each point in its intersection
		with $D$ is approximated by points of $D_N$ eventually in that set.
		These give the upper and lower bounds after subtracting the pressure.
		Compactness gives a good rate and exponential decay of the probability
		of every closed set disjoint from the maximizers.
	\end{proof}
	
	\begin{corollary}[Pressure for finite-type product states]
		\label{cor:product-pressure}
		Suppose the units have finitely many types $a$, each with a finite
		nonempty alphabet $A_a$; $N_a/N\to p_a>0$ and $\sum_a N_a=N$.
		Admission is the full product. Retain empirical type distributions
		$\nu=(\nu_a)_a\in K=\prod_a\Delta(A_a)$. If the declared normalized
		package potential is uniformly approximated by $E(\nu)$, with
		$E$ continuous on $K$, then Theorem~\ref{thm:pressure} holds with
		$D=K$ and $s(\nu)=\sum_a p_a\mathsf H(\nu_a)$.
	\end{corollary}
	\begin{proof}
		The empirical grids approximate the product simplex by rounding counts,
		and their cardinality is bounded by $\prod_a(N_a+1)^{|A_a|}$.
		Each fiber has size
		$\prod_a\bigl(N_a!/\prod_{i\in A_a}(N_a\nu_a(i))!\bigr)$.
		Stirling estimates with error $O(\log(N+1))$ per factorial, including
		$0!=1$, yield the required uniform logarithmic count estimate since the
		number of types and alphabet sizes are fixed and $N_a/N\to p_a$.
		The other hypothesis is precisely the declared energy approximation.
	\end{proof}
	
	\begin{proposition}[Pressure singularity under linear forcing]
		\label{prop:pressurephase}
		Under Theorem~\ref{thm:pressure}, replace the energy at fixed field
		$h\in\mathbb R$ by $H_{N,h}(x)=H_N(x)-NhB(M_N(x))$ for continuous
		$B:K\to\mathbb R$. Write
		$p(h)=\max_{z\in D}(s(z)-E(z)+hB(z))$ and $D_h$ for its maximizers.
		Then $p$ is convex and Lipschitz, and its one-sided derivatives are
		\[
		p'_-(h)=\min_{z\in D_h}B(z),\qquad p'_+(h)=\max_{z\in D_h}B(z).
		\]
		Hence coexistence of maximizers with distinct values of the field
		readout gives a first-derivative singularity of pressure. Multiple
		maximizers with equal field readout alone do not imply this singularity.
	\end{proposition}
	\begin{proof}
		The supremum of affine functions is convex, and the slope bound is
		$\|B\|_\infty$. For $\epsilon>0$, testing a maximizer at $h$ with greatest
		$B$ bounds the difference quotient from below by that greatest value.
		Testing a maximizer $z_\epsilon$ at $h+\epsilon$ bounds it from above by
		$B(z_\epsilon)$. Along every convergent subsequence as $\epsilon\downarrow0$,
		continuity and Lipschitz continuity of $p$ show its limit belongs to
		$D_h$. This gives the upper bound and hence the right derivative.
		The left derivative follows by the same argument with $-B$.
	\end{proof}
	
	This is the affine-field case of Danskin's directional derivative
	rule~\cite{Danskin1966}. The extreme field readouts of the active maximizers give
	the right and left slopes.
	
	\begin{example}[Admission changes equilibrium]
		\label{ex:entropy}
		Take an even number $N$ of binary units and retain their active fraction.
		Use zero energy in both systems. In the first admit every binary state;
		in the second use disjoint paired carriers and require the two bits
		within each pair to agree. The feasible fraction grids both converge
		to $[0,1]$. Their respective fiber counts at accessible fractions $m$
		are $\binom{N}{Nm}$ and $\binom{N/2}{Nm/2}$. Hence their entropy
		densities are $\mathsf H(m,1-m)$ and $\tfrac12\mathsf H(m,1-m)$, and
		zero-field pressures are $\log2$ and $\tfrac12\log2$. Under a linear
		field their pressures become $\log(1+e^h)$ and
		$\tfrac12\log(1+e^{2h})$, respectively, either by the variational formula
		or direct factorization of the partition sums. This compares systems
		with equal zero-energy function and limiting feasible fractions, not
		with identical structural admission. It quantifies why structural
		admission can be indispensable for equilibrium predictions. These
		Gibbs laws also admit reversible carrier-supported reset or flip laws
		with the appropriate field-dependent rates, but their equilibrium
		comparison does not require any particular clock.
	\end{example}
	Constraints can remove types or obstruct uniform entropy convergence.
	Pressure determines the exponential scale. Resolving competing phase weights
	may require the rate estimates of Section~\ref{sec:stationary-selection}.
	
	\subsection{Entropy of constrained carrier configurations}
	\label{sec:entropy}
	We verify the counting hypothesis of Theorem~\ref{thm:pressure} by
	block independence and, for overlapping constraints, by a transfer matrix.
	
	\begin{theorem}[Constrained entropy and contraction]
		\label{thm:blockentropy}
		Let a population of $N$ units be partitioned into disjoint carriers of
		finitely many types $a$, each of size $b_a\ge1$. Type $a$ admits a fixed
		finite nonempty set $B_a$ of complete carrier patterns, not necessarily
		a product of unit alphabets. There are $n_{a,N}$ labelled carriers of
		that type, with $\sum_a b_a n_{a,N}=N$ and $n_{a,N}/N\to\alpha_a>0$.
		Admission is independent between carriers. Retain the empirical pattern
		distributions $\nu=(\nu_a)_a$ in $K=\prod_a\Delta(B_a)$ and suppose
		$H_N/N$ is uniformly approximated by a continuous $E(\nu)$ on $K$.
		Then the counting and pressure theorem holds with
		\[
		s(\nu)=\sum_a\alpha_a\mathsf H(\nu_a),\qquad
		p=\max_{\nu\in K}\{s(\nu)-E(\nu)\}.
		\]
		For any continuous coarse readout $q:K\to Y$ into a metric space, the
		observed Gibbs laws of $q(\nu)$ have rate function
		\[
		I_q(z)=p-\max_{\nu:q(\nu)=z}\{s(\nu)-E(\nu)\}
		\]
		for $z\in q(K)$ and $+\infty$ otherwise. The same holds for readouts
		$q_N$ uniformly approaching $q$ on the empirical grids. If $E=E_0\circ q$,
		the effective coarse entropy is the constrained maximum
		$s_q(z)=\max_{q(\nu)=z}s(\nu)$, and
		$p=\max_{z\in q(K)}[s_q(z)-E_0(z)]$. The entropy is defined by coarse optimization. Uniform convergence of the
		counts on every coarse lattice fiber is a stronger requirement.
	\end{theorem}
	\begin{proof}
		By independent admission and labelling, the exact fine fiber count is
		\[
		g_N(\nu)=\prod_a\frac{n_{a,N}!}{\prod_{w\in B_a}(n_{a,N}\nu_a(w))!}.
		\]
		Uniform Stirling errors are $O(\log(N+1))$
		for fixed alphabets and types, and the empirical grid is polynomial in
		size and converges to $K$ by rounding counts. The limiting coefficients
		are $\alpha_a$ (per unit, not per carrier). Theorem~\ref{thm:pressure}
		now gives pressure and the fine LDP. The continuous contraction principle
		follows here directly: the preimage of a closed set under $q$ is closed
		and of an open set is open; applying the fine LDP bounds yields the rate
		$\inf_{q(\nu)=z} I(\nu)$, which is good by compactness. For uniformly
		perturbed readouts, use closed enlargements and open inner neighborhoods
		with positive distance to the complement; compactness of $K$ and lower
		semicontinuity of the fine rate give the same bounds as the perturbation
		vanishes. Separating $E_0(z)$ from the maximization on each compact
		fiber gives the stated entropy and pressure identity.
	\end{proof}
	
	\begin{proposition}[Transfer pressure for overlapping chains]
		\label{prop:transferentropy}
		Let $B$ be a finite alphabet and $C$ a primitive zero-one matrix indexed
		by $B$ (some power has all entries positive). On an $N$-cycle admit
		precisely the states with $C_{x_i x_{i+1}}=1$ for all cyclic edges. For a
		real edge potential $e(a,b)$ and edge test $g(a,b)$ define
		\[
		T_h(a,b)=C_{ab}\exp[-e(a,b)+h g(a,b)].
		\]
		The partition function of the admitted cyclic system is
		$Z_N(h)=\operatorname{tr}(T_h^N)$, and for all sufficiently large $N$ it
		is positive. The limiting pressure is $p(h)=\log r(T_h)$, with $r$ the
		Perron eigenvalue. In particular the zero-energy, zero-field admission
		entropy per unit is $\log r(C)$. For finite real $h$ the pressure is real
		analytic; this primitive fixed finite-range chain class has no pressure
		singularity in such a field. The conclusion need not extend to nonprimitive,
		growing-memory or long-range interactions.
	\end{proposition}
	\begin{proof}
		Expanding the trace enumerates exactly the admissible closed walks with
		specified starting coordinate, weighted by the product of edge weights.
		The positive weights preserve primitivity. The Perron--Frobenius theorem
		gives a positive simple eigenvalue $r$ strictly larger in modulus than
		the others. The trace of a matrix power is the sum of eigenvalue powers
		with algebraic multiplicities, so $Z_N/r^N\to1$. The simple root of the
		characteristic polynomial depends locally real analytically on $h$ by
		the implicit function theorem, and positivity and uniqueness identify
		these local branches everywhere on the real line. Taking logarithms
		proves the analytic pressure statement.
	\end{proof}
	
	\begin{example}[Overlap changes intrinsic entropy]
		\label{ex:fibonacci}
		On a binary cycle forbid adjacent active units. The local admission matrix
		is $C=\left(\begin{smallmatrix}1&1\\1&0\end{smallmatrix}\right)$, which
		is primitive. At zero energy the pressure is
		$\log((1+\sqrt5)/2)$ instead of $\log2$ for unrestricted admission. The
		constraint is imposed by overlapping two-unit carriers, not disjoint
		synchronized blocks. A field favoring active units yields the same
		analyticity conclusion by Proposition~\ref{prop:transferentropy}.
	\end{example}
	
	\subsection{Critical fluctuations and switching in synchronized carriers}\label{sec:windows}
	Near a transition the size of the fluctuations depends on the
	first nonzero term in the expansion of the equilibrium cost along
	a critical direction. We compute that term and the corresponding
	time scale for several carrier families.
	
	\subsubsection{Critical windows for synchronized carriers}
	\label{sec:criticalwindow}
	Classical Curie--Weiss theory relates equilibrium fluctuations to the
	free energy~\cite{EllisNewman1978}. We derive the stationary and
	dynamical limits together under the constraint that spins on each
	carrier agree.
	
	\begin{theorem}[Critical window for synchronized carriers]
		\label{thm:criticalgibbs}
		Fix an integer $b\ge1$. Let $N$ be divisible by $b$, $n=N/b$, and let
		$N$ spin units be grouped into $n$ disjoint $b$-unit carriers. Admission
		requires all spins in a carrier to agree, so there are $n$ spins
		$\sigma_i\in\{-1,1\}$. The unit magnetization is
		$m=n^{-1}\sum_i\sigma_i$. Give the admitted states Gibbs weight
		$\exp(N\beta m^2/2)$. The pressure is
		\[
		p_b(\beta)=\max_{-1\le m\le1}
		\left\{b^{-1}\mathsf H\left(\tfrac{1+m}2,\tfrac{1-m}2\right)
		+\tfrac\beta2m^2\right\}.
		\]
		For $\beta\le 1/b$ the unique maximizer is $0$; for $\beta>1/b$ there
		are precisely two maximizers $\pm m_\beta$, where $m_\beta>0$ solves
		$m_\beta=\tanh(b\beta m_\beta)$. Fix real $\gamma$, and use the critical
		window $\beta_N=1/b+\gamma N^{-1/2}$. The random variable
		$Z_N=N^{1/4}m$ under this Gibbs law converges weakly to a probability law
		on $\mathbb R$ with density proportional to
		\[
		\exp\left(\tfrac\gamma2 z^2-\tfrac{z^4}{12b}\right).
		\]
		In particular the quartic critical exponent in unit normalization is
		$1/4$, but its coefficient and the critical parameter depend on the
		carrier size. The inverse-noise scaling uses the number of units, not
		just the number of independent carriers.
	\end{theorem}
	\begin{proof}
		Theorem~\ref{thm:blockentropy} gives the pressure. For interior
		$m$, the derivative of the maximand is $\beta m-b^{-1}\operatorname{arctanh}m$.
		On $(0,1)$, $\operatorname{arctanh}m/m$ increases strictly from $1$ to
		infinity (from its positive power series); the derivative is negative
		near $1$ and the objective is even. This proves the maximizer claims,
		including the boundary and critical cases.
		For the critical limit let $H(m)=\mathsf H((1+m)/2,(1-m)/2)$. Its
		expansion at zero is $\log2-m^2/2-m^4/12+O(m^6)$, and on all of $[-1,1]$
		$H(m)\le\log2-m^2/2-m^4/12$, by the power series with nonnegative
		subtracted coefficients and continuity at the endpoints. The weight of
		magnetization $m$ is $\binom n{n(1+m)/2}\exp(N\beta_N m^2/2)$.
		Uniform Stirling asymptotics on $|m|\le1/2$ give
		\[
		\binom n{n(1+m)/2}
		=(1+O(n^{-1}))\sqrt{\frac{2}{\pi n(1-m^2)}}\exp(n H(m)).
		\]
		Writing $z=N^{1/4}m$, after division by $2^n\sqrt{2/(\pi n)}$ the
		weight tends uniformly on bounded $z$ to the displayed density kernel.
		On $|m|\le1/2$ it is bounded by a fixed constant times
		$\exp(|\gamma|z^2/2-z^4/(12b))$. The mesh in $z$ is $2bN^{-3/4}$;
		Riemann sums and this integrable, eventually decreasing tail envelope
		control the normalized sums. On $|m|>1/2$ use the elementary bound
		$\binom n{n(1+m)/2}\le e^{nH(m)}$ to see that the total divided and
		mesh-weighted contribution is exponentially small in $N$: the negative
		quartic term is bounded above by $-N/(192b)$ while the window correction
		is $O(\sqrt N)$. The same argument bounds the omitted endpoint weights.
		The mesh-weighted normalization converges to the positive integral of
		the kernel, and testing against bounded continuous functions proves weak
		convergence. This computation also explains why the ordinary $\sqrt N$
		central limit theorem at a noncritical fixed time cannot be used as a
		stationary critical approximation.
	\end{proof}
	
	With $n=N/b$ carrier spins the Curie--Weiss inverse temperature is
	$b\beta_N=1+\gamma\sqrt b/\sqrt n$. For $\gamma\ne0$, the moving-temperature law of Eichelsbacher
	and L\"owe~\cite{EichelsbacherLowe2010} uses the scale $n^{1/4}m$
	(see Theorem~1.4(1) in arXiv:0908.1909v1). The zero shift gives the critical law of Ellis and
	Newman~\cite{EllisNewman1978}. Multiplying the scaled magnetization by
	$b^{1/4}$ gives exactly the density above. The dependence on carrier size comes
	from measuring population in units.
	
	\begin{theorem}[Critical heat-bath diffusion]
		\label{thm:criticaldiff}
		In the preceding class, update each carrier at rate one by resampling
		its common spin from the conditional Gibbs law given the other carriers.
		At magnetization $m$, a carrier with spin $s$ flips at rate
		\[
		\tfrac12\left[1-s\tanh\left(b\beta_N(m-s/n)\right)\right].
		\]
		For $Z_N(t)=N^{1/4}m_N(N^{1/2}t)$ suppose $Z_N(0)\Rightarrow Z_0$.
		Then on every finite time horizon, in $J_1$, $Z_N$ converges to the unique
		nonexplosive diffusion
		\[
		dZ_t=(b\gamma Z_t-Z_t^3/3)\,dt+\sqrt{2b}\,dW_t.
		\]
		The Gibbs law above is reversible for the microscopic heat-bath chain.
		The limiting diffusion has invariant density proportional to
		$\exp(\gamma z^2/2-z^4/(12b))$, in agreement with
		Theorem~\ref{thm:criticalgibbs}. The result is for a single critical
		mode and the declared heat-bath clock, not general nonhyperbolic dynamics.
	\end{theorem}
	\begin{proof}
		The conditional Gibbs probability has mean $\tanh(b\beta_N(m-s/n))$,
		by taking the ratio of the two possible carrier weights; heat-bath
		updates satisfy detailed balance on each single-carrier update. The
		magnetization is itself a finite Markov chain. Its drift in microscopic
		time is
		\[
		F_N(m)=-m+\frac1n\sum_{i=1}^n\tanh(a_N(m-\sigma_i/n)),\qquad
		a_N=b\beta_N=1+b\gamma N^{-1/2}.
		\]
		The sum depends only on $m$. Its difference from $\tanh(a_Nm)$ is bounded
		by $|a_N|/n$. With $m=N^{-1/4}z$ the rescaled drift
		$N^{3/4}F_N(N^{-1/4}z)$ tends locally uniformly to
		$b\gamma z-z^3/3$, by the Taylor expansion of $\tanh$. The rescaled
		jump magnitude is $2bN^{-3/4}$. The two factors $N^{1/2}$ from time and squared space
		scaling give rescaled quadratic intensity
		\[
		\frac{2N}{n^2}\sum_i[1-\sigma_i\tanh(a_N(m-\sigma_i/n))]
		=2b\bigl(1-m\tanh(a_Nm)+O(n^{-1})\bigr).
		\]
		The error uses the same Lipschitz estimate as for the drift.
		This intensity tends locally uniformly to $2b$ and is bounded
		globally by $4b$. Taylor's formula for smooth compactly supported tests gives local
		uniform convergence of the generators to the indicated diffusion
		operator, since the third-order remainder is bounded by jump magnitude
		times quadratic intensity times a test-dependent constant.
		
		For compact containment use the Lyapunov function $z^2$. For large $N$,
		$a_N>0$. The inequality $m\tanh(a_Nm)\le a_Nm^2$ then implies that
		the rescaled drift $B_N$ satisfies
		\[
		zB_N(z)\le b\gamma z^2+C N^{-1/4}|z|\le C'(1+z^2)
		\]
		uniformly on the admitted grid (using a positive upper bound for the
		possibly negative $\gamma$ term). With the bounded quadratic intensity,
		the rescaled generator of $1+z^2$ is at most $C''(1+z^2)$. For initial
		$|Z_N(0)|\le R_0$, the stopped Dynkin formula and Gronwall give a bound
		on $\mathbb E(1+Z_N(t\wedge\tau_R)^2)$ uniform in $N$ and $R$, where
		$\tau_R$ is exit from $(-R,R)$. Thus the exit probability by $T$ is
		$O((1+R_0^2)e^{C''T}/R^2)$. Tightness of the initial laws removes the
		restriction on $R_0$. On stopped compact sets drift and quadratic
		intensity are bounded and jumps vanish, so the usual stopping-time
		increment estimates for the drift and martingale give path tightness
		(Aldous' criterion~\cite{Aldous1978}). Every subsequential limit is continuous and solves
		the limiting martingale problem by the generator convergence and
		localization. The limiting coefficients are locally Lipschitz and the
		same Lyapunov bound proves nonexplosion; thus the martingale problem is
		unique in law. The tightness and identification argument is the standard
		Markov-process convergence method of \cite{EthierKurtz1986}. Finally
		$b\gamma z-z^3/3=b\,\frac{d}{dz}(\gamma z^2/2-z^4/(12b))$.
		The integrable density therefore has zero stationary probability current
		for this nonexplosive diffusion (equivalently its generator is in
		symmetric divergence form against this density). Alternatively,
		starting the chains in their stationary Gibbs laws, the preceding
		critical equilibrium limit and path convergence directly imply that
		the displayed density is invariant. This latter argument does not
		require any assertion of convergence to stationarity from arbitrary
		initial data.
	\end{proof}
	
	\subsubsection{Metastability and switching times}\label{sec:escape-consolidated}
	\label{sec:switching}
	For the synchronized spins of Theorem~\ref{thm:criticalgibbs},
	stationary weights describe occupancy. To calculate escape times at fixed
	temperature, we use detailed balance on counts. The nonreversible law of
	Section~\ref{nrs:sec:nonreversible} requires path costs, and hysteresis
	requires a driving protocol.
	
	Let $b$ be fixed, $n=N/b$ and $m=2k/n-1$ for the number $k$ of
	positive carrier spins. Write $H(m)$ for the entropy of a Bernoulli
	variable of parameter $(1+m)/2$. The pressure exponent per unit is
	$\phi_b(m)=b^{-1}H(m)+\beta m^2/2$.
	For fixed $\beta>1/b$, write $m_\beta>0$ for the positive ordered
	maximizer ($m_\beta=\tanh(b\beta m_\beta)$), and
	$\Delta_b=\phi_b(m_\beta)-\phi_b(0)>0$.
	
	\begin{theorem}[Mean and typical switching exponents]
		\label{thm:switching}
		Each synchronized carrier resamples its spin at rate one from its
		conditional Gibbs law. Start at deterministic counts with magnetization
		tending to $m_\beta$. Let $\tau_N$ be the hitting time of a lower count
		whose magnetization tends to $0$ (for example the count immediately
		at or below zero), or of a lower count whose magnetization tends to
		$-m_\beta$. Then in both cases
		\[
		\lim_{N\to\infty}\frac1N\log\Ex\tau_N=\Delta_b,\qquad
		\frac1N\log\tau_N\xrightarrow{P}\Delta_b.
		\]
		The assertion also holds uniformly for deterministic starting counts
		in any shrinking neighborhood of the positive phase, and therefore
		for initial distributions supported there. No assertion about a
		sharp prefactor, a normalized exponential law or nonreversible
		switching follows from this logarithmic estimate.
	\end{theorem}
	\begin{proof}
		The count birth--death chain has unnormalized reversible weights
		$w_k=\binom nk e^{N\beta (2k/n-1)^2/2}$, birth rate
		$\lambda_k=(n-k)[1+\tanh(b\beta(m+1/n))]/2$ and death rate
		$\mu_k=k[1-\tanh(b\beta(m-1/n))]/2$. Detailed balance follows
		from conditional resampling. Every positive rate is bounded above
		by $n$ and below by a positive constant times the number of eligible
		spins, since the field is bounded for fixed $\beta,b$. In particular
		its normalized logarithm vanishes uniformly over positive rates.
		Uniform Stirling (including endpoints via the entropy bounds) gives
		$\log w_k/N=\phi_b(m_k)+O(\log N/N)$.
		For lower target $a$ and start $i>a$, the exact hitting identity is
		\[
		\Ex_i\tau_a=\sum_{k=a+1}^i\frac{\sum_{l=k}^n w_l}{\mu_k w_k}.
		\]
		To prove it, put $d_k=\Ex_k\tau_a-\Ex_{k-1}\tau_a$. The backward
		recurrence is $\mu_k d_k-\lambda_k d_{k+1}=1$, with terminal birth rate
		zero. Multiplying by $w_k$ and telescoping from $n$ backwards gives
		$\mu_k w_k d_k=\sum_{l=k}^n w_l$, then sum differences. The normalized
		logarithm of the hitting identity tends to the maximum of
		$\max_{v\in[m,1]}\phi_b(v)-\phi_b(m)$ on the interval between the
		limiting target and start. This follows from uniform entropy bounds,
		polynomially many summands and vanishing lattice mesh. On either
		interval $[0,m_\beta]$ or $[-m_\beta,m_\beta]$, the maximum is precisely
		$\Delta_b$: the upper-tail maximum is the positive global maximum,
		and the minimum on these intervals is at zero. The last claim follows
		from $\phi_b'(m)=\beta m-b^{-1}\operatorname{arctanh}m$ and the unique
		positive fixed point of Theorem~\ref{thm:criticalgibbs}. Small
		endpoint deviations do not change the limit. This proves the mean
		exponent.
		
		For the early-switching bound fix $\varepsilon>0$. Choose a count edge
		$(j,j-1)$ between start and target with $m_j\to0$; if the target tends
		to zero from above take the edge entering that target. If it tends to
		the negative phase use the edge through zero. For stationary weights
		$\pi_k=w_k/\sum_l w_l$, reversibility gives
		$P_i(X_s=j)=\pi_j P_j(X_s=i)/\pi_i\le\pi_j/\pi_i$.
		The expected number of downward crossings of this edge before $t$ is
		therefore at most $t\mu_j\pi_j/\pi_i$. To hit the target requires one
		such crossing. Uniformly for the stated starts, the logarithm per unit
		of $\mu_j\pi_j/\pi_i$ tends to $-\Delta_b$. With
		$t=e^{N(\Delta_b-\varepsilon)}$ the early probability tends to zero.
		For the late probability use the just-proved mean estimate and Markov's
		inequality with $t=e^{N(\Delta_b+\varepsilon)}$. These two bounds prove
		the probability limit; uniformity in shrinking starting windows follows
		from the same uniform weight estimates. A mean exponent alone would
		not prove the probability assertion. The argument is the elementary
		one-dimensional reversible barrier method, with the carrier normalization
		fixed here.
	\end{proof}
	
	The magnetization is a reversible birth--death chain. The ratio of the mass in
	a well to the conductance near the saddle gives the exponential time scale.
	Reversible mean-field metastability theory also treats disordered systems and
	finer transition-time laws~\cite{BovierEtAl2001}.
	
	\paragraph{An observation horizon for switching and collapse.}
	Let $T_N>0$ be deterministic with $N^{-1}\log T_N\to h$.
	For either target of Theorem~\ref{thm:switching} the probability
	of observing the first passage satisfies
	\[
	\lim_{N\to\infty}\Prob(\tau_N\le T_N)=
	\begin{cases}
		0,& h<\Delta_b,\\
		1,& h>\Delta_b.
	\end{cases}
	\]
	Indeed, if $h<\Delta_b$, choose $r$ strictly between them. Eventually
	$T_N<e^{Nr}$ and the probability is bounded above by
	$\Prob(N^{-1}\log\tau_N\le r)$, which tends to zero. For $h>\Delta_b$
	the same comparison bounds the complementary event. The logarithmic
	limit leaves the case $h=\Delta_b$ open.
	
	Equilibrium alone cannot set this observation horizon. For example,
	change the physical rates in Theorem~\ref{thm:switching} by multiplying every
	rate by $e^{-aN}$ for a fixed $a>0$. The Gibbs law is unchanged and
	the jump sequence is the same under a common construction. Each
	holding time is multiplied by $e^{aN}$, so the modified hitting time
	is $e^{aN}\tau_N$. Both logarithmic exponents and the dividing value
	of $h$ increase from $\Delta_b$ to $\Delta_b+a$. The equilibrium
	barrier itself is unchanged.
	
	In the reversible chain the opposite phase can be left again. Zero is
	absorbing in Theorem~\ref{thm:repairbarrier}, where the same
	first-visit test uses \eqref{eq:repairbarrier}.
	
	\subsubsection{Heterogeneous carriers and the critical direction}
	\label{sec:heterocritical}
	The synchronized model used a single carrier size. With several sizes, the
	threshold and the fluctuations along the critical direction can depend on
	different moments of the size distribution.
	
	Use finitely many fixed carrier sizes $b_a\ge1$, with $n_{a,N}$ carriers
	of size $b_a$ and $\sum_a b_a n_{a,N}=N$. Suppose
	$\alpha_{a,N}=n_{a,N}/N\to\alpha_a>0$. The carrier spins are $\pm1$,
	synchronized within each carrier. The type magnetizations are $m_a$,
	$M_N=\sum_a\alpha_{a,N}b_am_a$, and the unnormalized Gibbs weight on
	carrier-spin configurations is $\exp(N\beta M_N^2/2)$, $\beta\ge0$.
	This is a bounded-weight rank-one Curie--Weiss realization; compare
	inhomogeneous critical theory~\cite{DommersEtAl2016}.
	Put $S_{j,N}=\sum_a\alpha_{a,N}b_a^j$, $S_j=\sum_a\alpha_ab_a^j$;
	$S_1=1$. Write $H(m)$ for the binary entropy of probabilities
	$(1+m)/2,(1-m)/2$ and $H(0)=\log2$.
	
	\begin{theorem}[Heterogeneous threshold and pressure expansion]
		\label{thm:heterothresh}
		The limiting pressure is the maximum of
		$\sum_a\alpha_a H(m_a)+\beta M^2/2$ where $M=\sum_a\alpha_ab_am_a$.
		The unique maximizer is the zero vector for $\beta\le\beta_c=1/S_2$.
		For $\beta>\beta_c$ there are exactly two opposite maximizers with
		$m_a=\tanh(\beta b_a M)$ and positive magnitude $M_\beta$ determined by
		\[
		M_\beta=\sum_a\alpha_ab_a\tanh(\beta b_aM_\beta).
		\]
		As $\beta\downarrow\beta_c$ from above,
		\[
		M_\beta^2=\frac{3S_2^4}{S_4}(\beta-\beta_c)+o(\beta-\beta_c),\qquad
		p(\beta)-p(\beta_c)=\frac{3S_2^4}{4S_4}(\beta-\beta_c)^2
		+o((\beta-\beta_c)^2).
		\]
	\end{theorem}
	\begin{proof}
		The pressure formula is the constrained block counting principle of
		Theorem~\ref{thm:blockentropy}. A maximizer cannot have a saturated
		type magnetization $\pm1$, since an arbitrarily small inward entropy
		gain has unbounded one-sided slope and the energy is Lipschitz. The
		interior derivative equations give the displayed self-consistency law.
		At $\beta=0$ this law forces every $m_a=0$. For $\beta>0$ the
		right side as a function of $M>0$ is strictly concave,
		zero at zero, has derivative $\beta S_2$ there, and is less than one
		at $M=1$ for finite $\beta$. It has exactly one positive fixed point if
		$\beta S_2>1$ and none otherwise. At zero the quadratic variation in
		the direction $m_a=b_a u$ has positive sign for $\beta S_2>1$;
		zero is then not a maximizer. Symmetry identifies both nonzero maxima.
		As $\beta\downarrow\beta_c$, compactness and uniqueness at threshold
		imply $M_\beta\to0$. Expanding the fixed point and dividing by $M_\beta$
		gives $0=\beta S_2-1-\beta^3 S_4 M_\beta^2/3+O(M_\beta^4)$, which yields
		the first asymptotic. For $\beta>\beta_c$, the two maximizers have the
		same $M^2$, so the pressure derivative is $M_\beta^2/2$ by the
		maximizer derivative principle (Proposition~\ref{prop:pressurephase},
		or directly by comparing maximizing values at two parameters).
		Integrating this continuous right derivative proves the second formula.
	\end{proof}
	
	\begin{theorem}[Critical law for heterogeneous carriers]
		\label{thm:heterowindow}
		For $\beta_N=1/S_{2,N}+\gamma N^{-1/2}$ with fixed real $\gamma$,
		under the Gibbs law just defined,
		\[
		N^{1/4}M_N\Rightarrow Z,\qquad
		\rho(z)\propto\exp\left(\frac\gamma2z^2-
		\frac{S_4}{12S_2^4}z^4\right),
		\]
		and jointly $N^{1/4}m_a\Rightarrow (b_a/S_2)Z$. There is no required
		rate of convergence of the carrier proportions because the centering
		uses $S_{2,N}$. If instead $\beta_N=1/S_2+\gamma/\sqrt N$ and
		$\sqrt N(S_{2,N}-S_2)\to\eta$, the same conclusions hold with
		$\gamma$ replaced by $\gamma+\eta/S_2^2$.
	\end{theorem}
	\begin{proof}
		For large $N$, $\beta_N>0$. Introduce the scalar Gaussian integral
		\[
		e^{N\beta_N M^2/2}=\sqrt{\frac{N}{2\pi\beta_N}}
		\int_{\mathbb R}e^{-N u^2/(2\beta_N)+NuM}\,du.
		\]
		Conditionally on $u$, the carrier spins are independent with type
		means $\tanh(b_a u)$. The auxiliary variable has density proportional
		to $\exp(N\phi_N(u))$, where
		$\phi_N(u)=-u^2/(2\beta_N)+\sum_a\alpha_{a,N}\log\cosh(b_a u)$.
		For $w=N^{1/4}u$,
		\[
		N\phi_N(N^{-1/4}w)\longrightarrow
		\frac{\gamma S_2^2}{2}w^2-\frac{S_4}{12}w^4.
		\]
		Indeed $\sqrt N(S_{2,N}-1/\beta_N)\to\gamma S_2^2$, and the Taylor
		coefficients of $\log\cosh$ are $1/2,-1/12$. To justify integration,
		choose a small fixed $\delta>0$; for $|u|\le\delta$ the remainder is
		absorbed into a negative quartic, yielding a bound $C w^2-c w^4$.
		Away from zero on any compact annulus the limiting exponent is
		strictly negative, since $\log\cosh x<x^2/2$ for $x\ne0$. For large
		$|u|$, $\sum_a\alpha_{a,N}\log\cosh(b_a u)\le |u|$ gives a negative
		quadratic bound uniform in $N$. These estimates show the normalized
		scaled auxiliary densities converge in $L^1$. Conditional variance
		of each $m_a$ is at most $1/n_{a,N}=O(1/N)$, so scaled deviations from
		$\tanh(b_au)$ vanish in probability. Tightness of $w$ and Taylor
		expansion give joint limits $b_aw$ and $S_2 w$ for the type and unit
		magnetizations. Change variables $z=S_2 w$ to obtain the density.
		The alternate centering follows by expanding $1/S_{2,N}$, giving the
		stated shift; the proof also permits a bounded sequence of window
		parameters converging to its stated limit.
	\end{proof}
	
	\begin{example}[Equal thresholds with different fluctuations]
		\label{ex:heterosep}
		All size-two carriers have $\alpha_2=1/2$ and moments $S_2=2,S_4=8$.
		A population with $N/2$ singleton and $N/6$ size-three carriers has
		$S_2=2,S_4=14$. Both thresholds are $1/2$, but at $\gamma=0$ their
		unit-normalized critical density kernels are respectively
		$e^{-z^4/24}$ and $e^{-7z^4/96}$. The critical densities therefore distinguish the two populations even at the
		same threshold and exponent in the stated normalization.
	\end{example}
	
	\begin{remark}[Admission, entropy and critical fluctuations]
		\label{rem:equilibrium-status}
		The pressure calculation uses the Laplace principle
		\cite[Chapter~2]{FriedliVelenik2017} and Danskin's rule~\cite{Danskin1966}.
		Admission enters through the constrained entropy in
		Theorem~\ref{thm:blockentropy}. For synchronized carriers this gives
		a critical window of Ellis--Newman type~\cite{EllisNewman1978} and
		the corresponding diffusion~\cite{EthierKurtz1986,EichelsbacherLowe2010}.
		The rank-one model~\cite{DommersEtAl2016} shows that equal thresholds
		can coexist with different critical fluctuations (Example~\ref{ex:heterosep}).
		Switching times depend on the reversible barrier~\cite{BovierEtAl2001}.
	\end{remark}
	
	\Needspace{14\baselineskip}
	\section{Critical dynamics of fixed and adaptive carriers}
	\label{sec:stationary-critical}
	In a synchronized carrier the units share one spin. Each carrier also
	has a direction, and we observe the vector sum of the directed spins
	after normalization. We then let singleton carriers appear and
	disappear. At fixed Gibbs law, varying their update rate changes the
	radial mobility. On a longer clock the microscopic law also selects the
	boundary condition at zero.
	
	The estimates use jump-process methods~\cite{Kurtz1970,DarlingNorris2008}.
	For related incidence limits see~\cite{AyiEtAl2026}, and for discrete
	anisotropy and the separation of fast and slow critical fluctuations
	see~\cite{LouEtAl2007,DaiPraTovazzi2019}.
	\subsection{Planar fluctuations and the phase boundary for adaptive carriers}\label{sec:planar-adaptive}
	We first fix the carrier directions. We then let structural marks
	respond to the spins and locate the parameter at which the quartic
	term vanishes.
	\subsubsection{Emergent rotational symmetry in a planar critical diffusion}
	\label{sec:planar}
	Take $N$ a multiple of $3b$, $n=N/b$ synchronized carriers of fixed size
	$b$, $n/3$ of each planar type. With spins $\sigma_i\in\{-1,1\}$ and
	\[
	v_1=(1,0),\quad v_2=(-1/2,\sqrt3/2),\quad
	v_3=(-1/2,-\sqrt3/2),\quad M=n^{-1}\sum_i v_{a_i}\sigma_i,
	\]
	use Gibbs weights $\exp(N\beta |M|^2/2)$. The type mean spins are $m_a$,
	and write $t=(m_1+m_2+m_3)/3$. The following identities fix the
	normalization. Here $t$ denotes the type coordinate whenever it occurs
	in the decomposition of the spin means.
	\begin{align*}
		M&=\tfrac13\sum_a v_am_a,\qquad m_a=t+2v_a\cdot M,\\
		\tfrac13\sum_a v_a v_a^{\mathsf T}&=I_2/2,\qquad
		\tfrac13\sum_a m_a^2=t^2+2|M|^2,\\
		\tfrac13\sum_a(v_a\cdot z)^4&=\tfrac38 |z|^4,\qquad
		\tfrac13\sum_a v_a(v_a\cdot z)^3=\tfrac38 |z|^2z.
	\end{align*}
	The first line follows from $\sum v_a=0$ and $v_a\cdot v_{a'}=-1/2$
	for $a\ne a'$. Direct expansion gives the fourth-power identity and
	its derivative gives the last identity. The types and observation are
	retained data, not consequences of bare carrier incidence.
	
	\begin{theorem}[Planar critical equilibrium law]
		\label{thm:planar_eq}
		The critical threshold of this model is $\beta_c=2/b$. At threshold the
		entropy--energy Hessian has two zero directions, spanned by the planar
		observation, and one strictly stable type direction. At and below
		threshold the unique maximizer is zero; above threshold it is not a
		maximizer. For $\beta_N=2/b+\gamma N^{-1/2}$, fixed $\gamma\in\mathbb R$,
		\[
		N^{1/4}M_N\Rightarrow Z,\qquad
		\rho_{\gamma,b}(z)\propto
		\exp(\gamma|z|^2/2-|z|^4/(2b)),\quad z\in\mathbb R^2.
		\]
		Jointly the stable type coordinate $\sqrt N\,t_N$ converges to an
		independent centered normal of variance $b$.
	\end{theorem}
	\begin{proof}
		In the exact count weight the multiplicity is the product of three
		binomial coefficients, with type sample sizes $n/3$. The pressure
		maximizes $\beta|M|^2/2+(3b)^{-1}\sum_a H(m_a)$. Use the entropy series
		$H(u)=\log2-u^2/2-u^4/12-\cdots$ with nonnegative further coefficients
		(also the resulting inequality at the endpoints by continuity). Thus
		at $2/b$ the quadratic exponent relative to its zero value is
		$-t^2/(2b)$. Since $\frac13\sum m_a^4\ge(\frac13\sum m_a^2)^2$,
		the remaining entropy cost is at least $|M|^4/(3b)$. This establishes
		uniqueness at and below threshold and the Hessian assertion; for
		$\beta>2/b$, along small nonzero $M$ with $t=0$ the positive quadratic
		term dominates the quartic. Thus at threshold the origin is still the unique maximizer,
		with vanishing planar curvature. It ceases to maximize for every
		$\beta>2/b$.
		
		Set $z=N^{1/4}M$, $w=\sqrt N\,t$. On every compact set of scaled variables
		the entropy--energy exponent, after subtracting the constant
		$N\log2/b$, converges uniformly to
		\[
		\gamma|z|^2/2-|z|^4/(2b)-w^2/(2b).
		\]
		Indeed the quartic contribution from $m_a=2N^{-1/4}v_a\cdot z+N^{-1/2}w$
		is $-(16/(12b))(3/8)|z|^4$. The entropy bound above dominates the exponent
		by $C|z|^2-c|z|^4-w^2/(2b)$ uniformly. To justify the scaled count sums,
		fix a small unscaled neighborhood of $m=0$ contained in $(-1,1)^3$.
		Uniform Stirling estimates there give the binomial product, after
		factoring its common power of $N$, a positive prefactor bounded above
		and below and converging to a constant on scaled compact sets. The
		scaled count grid is an affine lattice under the invertible linear
		map $m\mapsto(M,t)$ and the displayed scalings; its fundamental-cell
		diameter tends to zero. Riemann sums on compact sets converge, and the
		integrable polynomial-exponential bound gives uniform tail control of
		these sums: on each small lattice cell the bound can be dominated by
		$C'\exp(-c'|z|^4-c'w^2)$ with adjusted constants, uniformly in the cell
		size for large $N$. Outside the unscaled neighborhood the entropy gap
		is uniformly strictly positive at threshold, even at saturated means;
		the elementary entropy upper bound on binomial counts and the
		polynomial number of counts make this contribution exponentially small
		relative to the central Riemann sum. These facts prove convergence of
		normalized count distributions, not just a formal expansion. The
		limiting density factorizes in $(z,w)$ as claimed.
	\end{proof}
	
	\begin{theorem}[Planar critical heat-bath diffusion]
		\label{thm:planar_dyn}
		In the same critical window give each carrier a rate-one clock at which
		its spin is resampled from its exact conditional Gibbs law. If
		$N^{1/4}M_N(0)\Rightarrow Z_0$, then with time accelerated by $N^{1/2}$,
		\[
		Z_N(s)=N^{1/4}M_N(N^{1/2}s)\Rightarrow Z_s,\qquad
		dZ_s=(b\gamma Z_s/2-|Z_s|^2Z_s)\,ds+\sqrt b\,dW_s^{(2)}.
		\]
		Convergence is on finite time horizons in the Skorohod topology; the
		noise is independent of the initial limit. No preparation of the hidden
		type direction is necessary. The diffusion is nonexplosive and has
		invariant density $\rho_{\gamma,b}$ from
		Theorem~\ref{thm:planar_eq}.
	\end{theorem}
	\begin{proof}
		The exact conditional mean of spin $i$ at a resampling is
		$\tanh(b\beta_N v_{a_i}\cdot(M-v_{a_i}\sigma_i/n))$ (the self-term of
		the square energy cancels in the conditional ratio). Write this as
		$\tau_i$. The drift of $M$ is $n^{-1}\sum_i v_{a_i}(\tau_i-\sigma_i)$,
		and its bracket matrix is $n^{-2}\sum_i 2(1-\sigma_i\tau_i)v_{a_i}v_{a_i}^{\mathsf T}$.
		Self-corrections are uniformly $O(N^{-1})$ in the drift, independently
		of the hidden type means. On bounded sets of scaled $z=N^{1/4}M$,
		Taylor expand $\tanh$ with the planar identities to obtain, after
		multiplication by $N^{3/4}$, the drift $b\gamma z/2-|z|^2z+o(1)$.
		Multiplication of the bracket by $N$ gives $bI_2+o(1)$, since
		$\sup_i|\tau_i|=O(N^{-1/4})$ there. The scaled jumps have size
		$O(N^{-3/4})$. All convergence is uniform over fine configurations with
		bounded scaled observation. Hence Taylor expansion for any smooth
		compactly supported test gives the limiting local diffusion generator.
		
		We use the stopped martingale problem to localize the convergence
		argument. For the localization method,
		see~\cite[Chapter~4, Section~6]{EthierKurtz1986}. On bounded observed sets the limiting coefficients
		and the prelimit drift and bracket are bounded. Together with vanishing jumps,
		these bounds give stopped path tightness by the martingale increment criterion.
		The sum of cubed jump sizes per unit time is at most the maximal jump size
		times the trace bracket, so the Taylor remainders vanish. Any limit obeys the
		local martingale problem on interior balls. Compact containment permits
		these balls to exhaust the space. In this case $V(z)=1+|z|^2$ has limiting
		generator bounded by $C V$ (the quartic radial term is negative).
		For each radius $R$, uniform convergence of the drift of $V$ on the
		stopped set gives the bound $(C+1)V$ there for all sufficiently large
		$N$ depending on $R$. Stop at the first exit from the radius-$R$ ball;
		Dynkin and Gronwall bound the stopped expected $V$ by its initial
		bound times $e^{(C+1)T}$. For initial data merely tight, first restrict
		to a fixed bounded-initial-observation event and condition on that
		initial event. The exit probability on this event is at most
		$C_T(1+R_0^2)/(1+R^2)$. Let $N\to\infty$, then $R\to\infty$, then
		$R_0\to\infty$. This is compact containment. The same Lyapunov estimate
		and local Lipschitz coefficients give a unique nonexplosive SDE,
		so all subsequences have the stated law. This proves convergence
		without a fast hidden-mode averaging assumption.
		Starting the microscopic chains in their stationary Gibbs law (each
		heat-bath channel satisfies detailed balance), the preceding equilibrium
		limit and path convergence imply invariance of $\rho_{\gamma,b}$.
		Equivalently its logarithmic gradient multiplied by $b/2$ is the
		displayed drift. This checks the stationary and kinetic coefficients
		under the same declared clock.
	\end{proof}
	
	Collet and Dai Pra obtain two critical modes in the mean-field
	Kuramoto problem. For the homogeneous case, see Theorem~3.3 in the
	preprint version of~\cite{ColletDaiPra2012}. We study heat-bath spins
	along finitely many directions. From the fourth moments of these
	directions we obtain an isotropic cubic drift, with linear term
	$b\gamma z/2$ and noise intensity $bI_2$, without initial preparation
	of the hidden mode.
	
	\begin{proposition}[Two critical directions and rotational symmetry]
		\label{prop:planar_rigidity}
		The full planar diffusion of Theorem~\ref{thm:planar_dyn} cannot
		be realized as a smooth deterministic current-state image of a scalar
		It\^o diffusion. No nonzero scalar linear projection is autonomous for
		all fine initial states, and no invertible linear coordinate change
		factorizes its invariant density. Its radial observation $|Z|^2$ is
		nevertheless an autonomous factor, losing angular information. The
		limiting generator and invariant law are equivariant under the full
		orthogonal group, while the finite planar mark set has only finite
		rotational symmetries.
	\end{proposition}
	\begin{proof}
		Under the planar path law the matrix of quadratic covariations
		is $bt I_2$. This is a property of the law since sums of products
		of increments on refining deterministic partitions converge to
		these covariations in probability. For a $C^2$ map $h$ of a scalar
		diffusion $X$, It\^o's formula instead gives
		$d[h(X)]_t=h'(X_t)h'(X_t)^{\mathsf T}d[X]_t$.
		Its time density has rank at most one almost everywhere, whereas
		$bI_2$ has rank two. A nonzero linear functional
		$\ell$ has projected drift $(b\gamma/2-|z|^2)\ell(z)$, differing on a
		fiber with fixed nonzero $\ell(z)$ when the orthogonal coordinate varies.
		Thus exact autonomous descent for all initial states fails. For an
		invertible change of coordinates $z=u x+v y$, the coefficient of
		$x^2y^2$ in $|u x+v y|^4$ is
		$2|u|^2|v|^2+4(u\cdot v)^2>0$. The logarithm of a product density would
		be a sum of one-variable functions, with zero mixed derivatives;
		the nonzero mixed quartic prohibits this. Rotational equivariance of
		the SDE implies that transition laws of the squared radius depend only
		on the initial squared radius. Thus $s=|z|^2$ is a Markov factor.
		Its It\^o drift is $b\gamma s-2s^2+2b$ and its scalar bracket
		intensity is $4bs$. This factor is not injective. The drift, covariance and
		quartic law depend only on rotationally covariant expressions, proving
		the emergent continuous symmetry in the stated scaling limit. Each obstruction uses its specified comparison class. General measurable
		codings and other packaging quotients allow different comparisons.
	\end{proof}
	
	\paragraph{How many carrier directions can produce rotational symmetry?}
	The fourth moment in the planar model is isotropic even though its
	three carrier lines admit only finitely many rotations. The following
	calculation locates the first order at which a directional dependence
	must return. Let $L$ distinct unoriented lines have angles $\theta_a$
	modulo $\pi$ and positive weights $w_a$ summing to one. Put
	$v_a=(\cos\theta_a,\sin\theta_a)$ and define, for $d\ge1$,
	\[
	P_{2d}(z)=\sum_{a=1}^L w_a(v_a\cdot z)^{2d},\qquad
	c_j=\sum_{a=1}^L w_a e^{2{\rm i}j\theta_a}.
	\]
	Then $P_{2d}$ is radial exactly when $c_1=\cdots=c_d=0$.
	Indeed, at $z=r(\cos\varphi,\sin\varphi)$ the coefficient of
	$e^{-2{\rm i}j\varphi}$ for $1\le j\le d$ in the binomial expansion
	is $r^{2d}2^{-2d}\binom{2d}{d-j}c_j$. The coefficients at the opposite frequencies are
	their conjugates. Thus isotropy at degree $2d$ implies isotropy at
	all smaller even degrees.
	
	In particular $L\ge d+1$. To see this, form the matrix with entries
	$\sqrt{w_a}e^{2{\rm i}j\theta_a}$ for $1\le a\le L$ and $0\le j\le d$.
	The moment conditions make its columns orthonormal. At equality
	the matrix is unitary, so its row norms force $w_a=1/L$.
	Orthogonality of different rows implies that
	$e^{2{\rm i}(\theta_a-\theta_b)}$ is a nontrivial $L$th root of unity
	by the geometric sum formula. Hence the lines are equally spaced
	modulo $\pi$. Conversely these lines with equal weights make the
	required sums vanish.
	
	The three lines of Theorem~\ref{thm:planar_dyn} attain equality for $d=2$.
	Here $c_3=1$, and
	\[
	P_4(z)=\tfrac38 r^4,\qquad
	P_6(z)=\tfrac1{32}(10+\cos 6\varphi)r^6 .
	\]
	The cubic drift contribution is proportional to $\nabla P_4$.
	The diffusion matrix is scalar, so the limiting generator commutes
	with $O(2)$. Invariance of the entire path law also requires an
	invariant initial law. The moment calculation identifies an available
	sixth-order angular term. Its coefficient in the adaptive model
	requires the full equilibrium expansion below.
	
	\subsubsection{Adaptive carriers in a two-dimensional critical window}
	\label{sec:adaptivecritical}
	In the fixed model the carrier directions determine the quartic cost. We now
	couple the spin observation to structural bits that update in response to it.
	Their feedback changes both the equilibrium cost and the limiting dynamics.
	
	\begin{definition}[Structural heat-bath dynamics]
		\label{def:slowcritical}
		\textup{(i)}~Retain the planar synchronized spin carriers of
		Section~\ref{sec:planar}. In addition, give each persistent unit a
		potential singleton structural carrier with binary mark $\tau_j=\pm1$,
		selected when $\tau_j=1$, and let $h_N=N^{-1}\sum_j\tau_j$. The two
		carrier families may overlap: spin synchronization is retained while
		selection of singleton structural carriers changes independently as
		an admitted mark. \par
		\noindent\textup{(ii)}~With $c\in\mathbb R$, $\theta>0$, the joint Gibbs
		weight is
		\[
		\exp\{N(\beta_N+c h_N)|M_N|^2/2\},\qquad
		\beta_N=2/b+\gamma/\sqrt N.
		\]
		\par
		\noindent\textup{(iii)}~Every spin carrier resamples its spin at rate one from its joint
		conditional Gibbs law, and every structural mark resamples at rate
		$\theta N^{-1/2}$ from its joint conditional Gibbs law. All clocks and
		resampling innovations are independent before their state-dependent
		conditional probabilities are evaluated. Their read supports include
		the current global readouts $M_N,h_N$ (and the resampled spin itself
		for removal of its self-term). Each event writes only its carrier
		spin or its structural mark. No event changes an immutable unit or
		violates spin synchronization; the selected architecture is endogenous.
		These channels use mean-field information beyond a bounded sparse neighborhood. Separate clocks make the two sorts of updates disjoint.
	\end{definition}
	
	\Needspace{4\baselineskip}
	\begin{theorem}[Adaptive equilibrium and quartic renormalization]
		\label{thm:adaptive_eq}
		Assume $bc^2<8/3$. With the fixed-$\beta$ version of the preceding
		Gibbs weight, the disordered pressure maximizer is unique up to and
		including $\beta_c=2/b$, and is not a maximizer for $\beta>2/b$.
		At $\beta_c$ the Hessian has two critical planar directions, with
		the remaining type and structural directions strictly stable. In the
		specified critical window the observed pair
		$(N^{1/4}M_N,\sqrt N h_N)$ converges in distribution to the joint law
		\[
		\pi(z,y)\propto\exp\left\{\frac\gamma2|z|^2-\frac{|z|^4}{2b}
		+\frac c2 y|z|^2-\frac{y^2}{2}\right\}.
		\]
		The independent limiting stable type coordinate $\sqrt N\,t_N$ is
		normal with variance $b$ (jointly independent of this pair). The
		conditional structural law is $Y\mid Z=z\sim\mathcal N(c|z|^2/2,1)$,
		and the marginal state density is
		\[
		\pi_Z(z)\propto\exp\left\{\frac\gamma2|z|^2-
		\left(\frac1{2b}-\frac{c^2}{8}\right)|z|^4\right\}.
		\]
		The bound $bc^2<8/3$ suffices for global coercivity.
		Theorem~\ref{thm:phase} locates the phase boundary.
	\end{theorem}
	\begin{proof}
		The exact count weights multiply the three spin-type binomials by
		the structural binomial of size $N$, and the interaction factor. Thus
		the limiting entropy relative to its disordered value is
		$(3b)^{-1}\sum_a(H(m_a)-\log2)+H(h)-\log2$. At $\beta=2/b$ the
		entropy inequalities in Theorem~\ref{thm:planar_eq} give the
		uniform upper bound for the entropy--energy exponent per unit
		\[
		-\frac{t^2}{2b}-\frac{|M|^4}{3b}-\frac{h^2}{2}
		+\frac c2 h|M|^2.
		\]
		The quadratic form in $(|M|^2,h)$ with negative sign is strictly
		positive definite after changing sign: its determinant is
		$1/(6b)-c^2/16>0$ under the assumed bound. Hence the exponent is at most
		$-C(t^2+|M|^4+h^2)$ for some $C>0$, proving global uniqueness (also at
		lower $\beta$). At higher $\beta$, set $h=t=0$ and vary small $M$ to
		obtain a positive quadratic gain. The interaction $ch|M|^2/2$ is cubic
		in unscaled variables and does not affect the Hessian. The additional
		quadratic entropy cost of $h$ is strictly negative, giving the stated
		critical and stable dimensions.
		
		For the scaled variables $z=N^{1/4}M$, $y=\sqrt N h$, $w=\sqrt N t$,
		the relative exponent on bounded sets converges uniformly to
		\[
		\gamma|z|^2/2-|z|^4/(2b)+(c/2)y|z|^2-y^2/2-w^2/(2b).
		\]
		The global coercivity estimate dominates by
		$C'|z|^2-C(|z|^4+y^2+w^2)$. In a fixed small unscaled neighborhood of
		zero, all four binomials have uniform interior Stirling prefactors.
		The joint scaled count lattice has vanishing cell diameter (for the
		structural coordinate the mesh is $2/\sqrt N$). The same compact
		Riemann-sum, integrable tail and exterior exponential-gap argument as
		in Theorem~\ref{thm:planar_eq} applies in four dimensions. It
		proves normalized joint convergence and factorization of the stable
		coordinate, including uniform tail control. Completing the square in
		$y$ gives the two claimed marginal statements. In particular a local
		positive quartic ($bc^2<4$) alone would not be a substitute for the
		global exclusion of remote maximizing states. At the zero of the local quartic, the tricritical analysis below uses the
		stronger global estimate of Lemma~\ref{lem:entropy6}.
	\end{proof}
	
	\begin{theorem}[Joint limit on the critical clock]
		\label{thm:adaptive_dyn}
		Under Definition~\ref{def:slowcritical} and $bc^2<8/3$, suppose
		the initial observed pair $(N^{1/4}M_N(0),\sqrt N h_N(0))$ converges
		weakly. On the common accelerated clock $N^{1/2}s$, this pair converges
		as a process on every fixed finite horizon to the unique nonexplosive
		solution
		\begin{align*}
			dZ_s&=\left[\tfrac b2(\gamma+cY_s)Z_s-|Z_s|^2Z_s\right]ds
			+\sqrt b\,dW_s^{(2)},\\
			dY_s&=\theta\left[-Y_s+\tfrac c2|Z_s|^2\right]ds+\sqrt{2\theta}\,dB_s,
		\end{align*}
		where the two Brownian drivers are independent and independent of the
		initial limit. The stable hidden spin-type coordinate needs no separate
		initial preparation. The structural variable is thermodynamically
		stable but kinetically slow on this clock. The diffusion is stationary
		and reversible when initialized by the limiting density $\pi$ of
		Theorem~\ref{thm:adaptive_eq}.
	\end{theorem}
	\begin{proof}
		The spin conditional mean has the same formula as in
		Theorem~\ref{thm:planar_dyn}, with $\beta_N$ replaced by
		$\beta_N+c h_N$. On bounded sets of scaled $(z,y)$ the effective
		parameter is $2/b+(\gamma+cy)/\sqrt N$. Hence uniformly over hidden
		fine spin configurations the rescaled drift and covariance of the
		state observation converge to the displayed first drift and $bI_2$.
		This uses the same exact self-term correction $O(N^{-1})$ in the
		unscaled spin drift. For the structural bit the exact conditional
		resampled mean is $u_N=\tanh(c|M_N|^2/2)$, since removing that bit
		changes the exponent linearly by its own contribution. After the
		accelerated clock, each bit resamples at rate $\theta$. The drift of
		the scaled structural mean is $\theta(\sqrt N u_N-y)$ and its
		bracket intensity is $2\theta(1-h_Nu_N)$, yielding the second drift
		and $2\theta$. Cross bracket is exactly zero because no single event
		changes both readouts. The largest scaled jumps are $O(N^{-1/2})$;
		the local generator convergence is thus uniform on compact observed
		sets, with no fast-type averaging invoked.
		
		For compact containment use
		$V(z,y)=1+|z|^2+(b/\theta)y^2$. Its limiting generator is
		\[
		\mathcal L V=b\gamma|z|^2-2|z|^4-2b y^2
		+2bc y|z|^2+4b.
		\]
		The negative quadratic form in $(|z|^2,y)$ is strictly definite when
		$bc^2<4$, hence under the stated condition $\mathcal L V\le C V$.
		Uniform convergence of the prelimit generator of this quadratic test
		on bounded observed sets gives the same bound with an added constant
		for sufficiently large $N$ at each stopping radius. The stopped
		Dynkin, Gronwall and tight-initial truncation argument in
		Theorem~\ref{thm:planar_dyn} proves compact containment. Bounded
		stopped drift and bracket, vanishing jumps, and the Taylor test
		calculation identify every limiting local martingale problem; local
		Lipschitz coefficients and the Lyapunov estimate give uniqueness and
		nonexplosion. This proves the joint convergence. Each finite heat-bath
		channel satisfies detailed balance for the joint Gibbs law on
		full configurations, since resampling uses the conditional law
		given the unchanged coordinates. Constant clock factors preserve
		this identity. Starting the chains in this Gibbs law and
		using Theorem~\ref{thm:adaptive_eq} identifies $\pi$ as invariant
		and transfers time reversibility of every finite set of stationary
		observation times to the limiting continuous process. Directly,
		its two drift blocks equal $(b/2)\nabla_z\log\pi$ and
		$\theta\partial_y\log\pi$, respectively, in agreement with the two
		noise intensities.
	\end{proof}
	
	\begin{proposition}[Nonlinear memory from structural feedback]
		\label{prop:criticalmemory}
		In the joint critical diffusion, elimination of the structural
		coordinate gives
		\[
		Y_s=e^{-\theta s}Y_0+\frac{\theta c}{2}\int_0^s
		e^{-\theta(s-u)}|Z_u|^2\,du+\sqrt{2\theta}\int_0^s e^{-\theta(s-u)}dB_u.
		\]
		When $c\ne0$, substitution into the state drift gives a term
		depending on $Y_0$, colored multiplicative noise, and the memory coefficient
		\[
		\frac{bc^2\theta}{4}\int_0^s e^{-\theta(s-u)}|Z_u|^2\,du
		\]
		multiplying $Z_s$. For $c\ne0$ no common autonomous state law works for
		all deterministic initial pairs with the same nonzero $z$.
	\end{proposition}
	\begin{proof}
		Variation of constants in the scalar structural SDE gives the formula.
		Multiplication by $bcZ_s/2$ in the state drift yields the stated memory
		term and the other two contributions. These three terms vanish for $c=0$. For fixed $z\ne0$ take
		$f\in C_c^\infty(\mathbb R^2)$ with $z\cdot\nabla f(z)\ne0$.
		For initial pairs $(z,y_1)$ and $(z,y_2)$ the difference of the
		right derivatives of $\Ex_{z,y_i}f(Z_s)$ at $s=0$ is
		$(bc/2)(y_1-y_2)z\cdot\nabla f(z)$. Indeed one may cut the test
		off in the structural coordinate outside neighborhoods of both
		starts. The probability of leaving a fixed neighborhood by time
		$s$ is $o(s)$ by bounded stopped drift and the Brownian maximal
		estimate, so the cutoff leaves these derivatives unchanged.
		For $c\ne0$ and $y_1\ne y_2$ the state laws therefore differ.
		At fixed positive $\theta$ the memory time is $1/\theta$. This is an
		identity at the joint limiting scale; it asserts no fast-clock or
		frozen-clock interchange of limits.
	\end{proof}
	
	\subsubsection{Stationary projections and memory}
	\label{sec:projection}
	The preceding argument eliminates a structural variable from the limiting
	equations. Could stationarity alone restore the Markov property of the observed
	process? We test this by comparing two successive projected transitions with a
	single longer transition.
	
	\begin{proposition}[Semigroup defect of reversible projections]
		\label{prop:projection}
		Let a stationary Markov process have strongly continuous reversible
		semigroup $S_s$ on $L^2(\pi)$. Let $P$ be conditional expectation onto a
		retained observation and let $T_s$ be the restriction of $P S_s P$
		to $\operatorname{Ran}P$. For
		$f\in\operatorname{Ran}P$,
		\[
		\langle f,(T_{2s}-T_s^2)f\rangle=\|(I-P)S_s f\|_{L^2(\pi)}^2.
		\]
		If also $f$ lies in the $L^2$ generator domain with generator $\mathcal L$,
		then the limit after dividing by $s^2$ as $s\downarrow0$ is
		$\|(I-P)\mathcal L f\|^2$. In particular a nonzero defect forbids a
		stationary time-homogeneous Markov observation process. The semigroup
		identity for every $s$ holds exactly when every $S_s$ preserves
		$\operatorname{Ran}P$.
	\end{proposition}
	\begin{proof}
		Orthogonality of $P$ and self-adjointness of $S_s$ give
		$P S_{2s}P-P S_sP S_sP=P S_s(I-P)S_sP$. Taking the quadratic form
		proves the identity, and strong differentiability on the generator
		domain gives the scaled limit since $(I-P)f=0$. If the stationary
		observation is Markov, its conditional transition operators satisfy
		Chapman--Kolmogorov, so the defect vanishes. Conversely vanishing of
		the displayed forms for every $f,s$ says precisely that $S_s$ maps
		the retained function subspace to itself; this implies the semigroup
		identity there. In that case conditional transition expectations from
		the full process depend only on the current observation almost surely,
		and the observation is Markov under the stationary law by iterated
		conditioning. This argument uses reversibility essentially in the
		quadratic defect formula.
	\end{proof}
	
	\begin{corollary}[Feedback prevents stationary Markov closure]
		\label{cor:nonmarkov}
		For the stationary process of Theorem~\ref{thm:adaptive_dyn}, let
		$T_s f(z)=\Ex[f(Z_s)\mid Z_0=z]$. For every smooth compactly supported
		$f$ on the state plane,
		\[
		\lim_{s\downarrow0}s^{-2}\langle f,(T_{2s}-T_s^2)f\rangle_{\pi_Z}
		=\frac{b^2c^2}{4}\int (z\cdot\nabla f(z))^2\,\pi_Z(dz).
		\]
		Consequently the stationary planar state projection is Markov if and
		only if $c=0$. Conditional averaging of the full generator gives the
		operator
		\begin{align*}
			\overline{\mathcal L}f={}&
			\left[\tfrac{b\gamma}{2}z-\left(1-\tfrac{bc^2}{4}\right)|z|^2z\right]
			\cdot\nabla f+\tfrac b2\Delta f.
		\end{align*}
		It defines an autonomous diffusion with the correct invariant marginal
		$\pi_Z$, but for $c\ne0$ not the actual projected kinetic law at fixed
		$\theta$.
	\end{corollary}
	\begin{proof}
		The stationary diffusion is reversible by the preceding theorem.
		Its semigroup is strongly continuous in $L^2(\pi)$: bounded continuous
		functions converge under the continuous paths and stationarity, and
		are dense, while conditional expectation is contractive. A test $f(z)$
		with compact state support has $\mathcal L f\in L^2(\pi)$, since the
		joint density has finite polynomial moments. Stationary It\^o's formula,
		localized and then integrated using these moment bounds, gives in
		$L^2$ the identity $S_s f-f=\int_0^s S_u\mathcal L f\,du$, so $f$ is in
		the generator domain. With $P=\Ex[\cdot\mid z]$, the only hidden
		generator term is $(bc/2)y z\cdot\nabla f$. The conditional normal
		law from Theorem~\ref{thm:adaptive_eq} has mean $c|z|^2/2$ and
		variance one. Thus
		$(I-P)\mathcal L f=(bc/2)(y-c|z|^2/2)z\cdot\nabla f$. Apply
		Proposition~\ref{prop:projection} to its norm. For $c\ne0$, a
		test with nonzero radial derivative on an open annulus gives a positive
		integral (the density is strictly positive), contradicting the Markov
		semigroup law. When $c=0$ the state equation is autonomous. The averaged
		generator follows by inserting the conditional mean. Its drift is
		$(b/2)\nabla\log\pi_Z$; the quartic coefficient is positive under the
		stated condition. For a direct check of invariance, set $\alpha=1-bc^2/4>0$ and
		take the stationary planar diffusion $X$ of
		Theorem~\ref{thm:planar_dyn} with window parameter
		$\gamma/\sqrt{\alpha}$. Brownian scaling gives
		$\alpha^{-1/4}X_{\sqrt{\alpha}\,s}$ the displayed averaged generator.
		Its stationary density is $\pi_Z$ by the same spatial change of
		variables, and nonexplosion follows from that of $X$. If it represented the projected stationary
		process, its semigroup would satisfy the identity already disproved.
		This is a kinetic distinction despite matching the equilibrium marginal
		and the initial conditional generator. Justification of this operator
		as an actual fast-architecture averaging limit is a separate problem.
	\end{proof}
	
	\subsubsection{The adaptive phase boundary and sixfold tricritical symmetry}
	\label{sec:sharp}
	To sharpen Theorem~\ref{thm:adaptive_eq}, put $r=|M|$,
	$P(M)=M_1^3-3M_1M_2^2$, $I(u)=\log2-H(u)$, and
	$J(m)=\frac13\sum_a I(m_a)$ for $m_a=t+2v_a\cdot M$ on $[-1,1]^3$.
	
	\begin{lemma}[Global sixth-order entropy bound]
		\label{lem:entropy6}
		For every admitted spin-type mean vector,
		\[
		J(m)\ \ge\ r^2+\frac{r^4}{2}+\frac{t^2}{16}+\frac{4r^6}{315}.
		\]
		In particular the optimized spin entropy has a strictly positive
		sixth-order excess over $r^2+r^4/2$. This is stronger than the
		fourth-order Jensen bound used previously.
	\end{lemma}
	\begin{proof}
		Put $a_i=2v_i\cdot M$ and denote uniform type averaging by brackets.
		Direct expansion (or the third and sixth cosine harmonics) gives
		\[
		\langle a\rangle=0,\quad \langle a^2\rangle=2r^2,\quad
		\langle a^3\rangle=2P(M),\quad \langle a^4\rangle=6r^4.
		\]
		Also $|P(M)|\le r^3$ because it is the real part of $(M_1+iM_2)^3$.
		The entropy series implies $I(u)\ge u^2/2+u^4/12+u^6/30$, including
		$u=\pm1$ by continuity. Jensen's inequality gives
		$\langle (t+a)^6\rangle\ge(t^2+2r^2)^3\ge8r^6$. Therefore
		\begin{align*}
			J(m)&\ge r^2+\frac{r^4}{2}+\frac{t^2}{2}
			+\frac23 tP(M)+t^2r^2+\frac{t^4}{12}+\frac{4r^6}{15}\\
			&\ge r^2+\frac{r^4}{2}+\frac{t^2}{16}
			+\left(\frac4{15}-\frac{16}{63}\right)r^6.
		\end{align*}
		For the last inequality, complete the square in
		$(7/16)t^2+(2/3)tP$: its minimum is $-16P^2/63$. The remaining terms
		are nonnegative and $4/15-16/63=4/315$. The estimate allows any admissible value of the stable type coordinate,
		including values away from its optimizer.
	\end{proof}
	
	\begin{theorem}[Boundary between continuous onset and coexistence]
		\label{thm:phase}
		Consider the fixed-$\beta,c$ Gibbs law of
		Definition~\ref{def:slowcritical}, with $\beta\in\mathbb R$ and
		$b$ fixed. Its pressure relative to the disordered entropy value
		$(1+1/b)\log2$ is
		\[
		p(\beta,c)-(1+1/b)\log2=
		\max_{m\in[-1,1]^3}
		\left\{\frac\beta2 r^2-\frac1b J(m)+\log\cosh(c r^2/2)\right\}.
		\]
		The following statements hold.
		\begin{enumerate}[label=\textup{(\roman*)}]
			\item If $bc^2\le4$, the disordered maximizer is unique for
			$\beta\le2/b$ and is not a maximizer for $\beta>2/b$. Ordered
			maximizers tend to zero as $\beta\downarrow2/b$ from above. The pressure
			is differentiable at onset, with derivative zero in $\beta$ there.
			\item If $bc^2>4$, set
			\[
			\beta_*(c)=\min_{m:\,r>0}\frac{2}{r^2}
			\left(\frac{J(m)}b-\log\cosh(c r^2/2)\right).
			\]
			The minimum is attained at $r>0$ and $\beta_*(c)<2/b$.
			For $\beta<\beta_*(c)$ the zero state is the unique maximizer; at
			$\beta_*(c)$ it coexists with nonzero maximizers; for $\beta>\beta_*(c)$
			it is not a maximizer. The pressure has left derivative zero and
			strictly positive right derivative at $\beta_*(c)$.
			\item In the strict range $bc^2<4$, all equilibrium conclusions of
			Theorem~\ref{thm:adaptive_eq}, including its joint quartic critical
			window, hold with this larger parameter range. For any fixed
			$\theta>0$, the critical diffusion of
			Theorem~\ref{thm:adaptive_dyn} and the equilibrium projection
			conclusions of Corollary~\ref{cor:nonmarkov} also hold in this
			range (with the same coefficients).
		\end{enumerate}
		The statement concerns the loss of the disordered global pressure
		maximizer and its order of onset. It does not classify all ordered
		maximizers or all subsequent transitions.
	\end{theorem}
	\begin{proof}
		Conditional on $M$, each structural mark has field $c r^2/2$. Summing
		its two weights gives $2\cosh(c r^2/2)$, independently for all $N$ marks.
		The remaining type count weights are multinomial products as in
		Theorem~\ref{thm:planar_eq}; the entropy maximum gives the exact
		limiting pressure formula. The maximizing structural mean at a fixed
		$M$ is uniquely $\tanh(c r^2/2)$, also by strict concavity of the
		binary entropy. \par
		\noindent\textit{(i)}~Since $\log\cosh u\le u^2/2$, the relative objective
		at $\beta=2/b$ is at most
		\[
		-\left(\frac1{2b}-\frac{c^2}{8}\right)r^4
		-\frac{t^2}{16b}-\frac{4r^6}{315b}.
		\]
		This is strictly negative away from zero when $bc^2\le4$, excluding
		remote maxima even at the quartic cancellation. Smaller $\beta$ adds a
		nonpositive term. Larger $\beta$ has positive quadratic gain on small
		nonzero $M$, with $t=0$ and optimized structural mean. Compactness and
		uniform convergence of the objective as $\beta\downarrow2/b$ force all
		maximizers to zero. The pressure one-sided slope formula in
		Proposition~\ref{prop:pressurephase} (or the maximum-of-affine
		slope argument there) gives both derivatives zero at onset.
		
		\noindent\textit{(ii)}~For $bc^2>4$, along small $M\ne0$, $t=0$, the relative objective at
		$2/b$ equals $(c^2/8-1/(2b))r^4+O(r^6)>0$. Thus the infimum of the
		stated quotient is strictly smaller than $2/b$. By the global entropy
		bound and $\log\cosh u\le u^2/2$, the liminf of that quotient as
		$r\to0$ is at least $2/b$, uniformly in $t$. Hence a minimizing
		sequence stays away from $r=0$ and compactness gives a nonzero
		minimizer. The relative objective for $r>0$ is $r^2/2$ times
		$\beta$ minus the quotient times $r^2/2$. At $r=0$ it is zero only for
		$t=0$. These facts give all three regimes and coexistence. At coexistence
		the set of maximizing slopes $r^2/2$ contains both zero and a positive
		number, giving the claimed one-sided derivatives. The threshold formula
		is over real $\beta$; for very strong feedback it need not be positive.
		
		\noindent\textit{(iii)}~In the strict range $bc^2<4$, before integrating the structural variable,
		$I(h)\ge h^2/2$ and the entropy lemma bound the relative exponent at
		threshold by
		\[
		-\frac{t^2}{16b}-\frac{4r^6}{315b}-\frac{r^4}{2b}
		-\frac{h^2}{2}+\frac c2hr^2.
		\]
		The quadratic form in $(r^2,h)$ after reversing sign is positive
		definite precisely for $bc^2<4$. Thus the previous joint compact
		Stirling expansion, lattice Riemann sums and exterior entropy gap
		apply, now with this sharper bound. In particular all polynomial
		moments of $(N^{1/4}M_N,\sqrt N h_N,\sqrt N t_N)$ are bounded uniformly
		in the quartic window and converge to those of the stated limit. For
		moment convergence, multiply the central integrable bounds by the
		corresponding polynomial and use the exponentially small exterior
		mass, whose scaled coordinates grow only polynomially in $N$.
		The dynamical proof for fixed $\theta$ already has a positive definite
		Lyapunov form for $bc^2<4$; its local coefficients are unchanged. The
		projection defect proof uses the same conditional normal and the finite
		moments just established. Hence those assertions extend exactly as
		claimed. The extension of the quartic diffusion result uses the strict inequality.
	\end{proof}
	
	\begin{theorem}[Two-parameter tricritical equilibrium]
		\label{thm:tricritical}
		For fixed real $\gamma,\zeta$, let $c_N\to c_*$ with $bc_*^2=4$ and
		$bc_N^2=4+\zeta N^{-1/3}$ for all sufficiently large $N$, and set
		$\beta_N=2/b+\gamma N^{-2/3}$. In the adaptive Gibbs law define
		$z=N^{1/6}M_N$, $w=\sqrt N\,t_N$, and
		\[
		u=\sqrt N\{h_N-\tanh(c_N|M_N|^2/2)\}.
		\]
		Then $(z,w,u)$ converges jointly in distribution. The state marginal
		has density on $\mathbb R^2$
		\[
		\rho_{\gamma,\zeta}(z)\propto
		\exp\left\{\frac\gamma2|z|^2+\frac{\zeta}{8b}|z|^4
		-\frac1b\left(\frac35|z|^6-\frac4{45}P(z)^2\right)\right\}.
		\]
		Conditional on the limiting $z$, $w$ is normal with mean
		$-2P(z)/3$ and variance $b$, and $u$ is an independent standard normal
		(independent also of $z$). Moreover $N^{1/3}h_N\Rightarrow c_*|z|^2/2$
		jointly with the state. At $\gamma=\zeta=0$ the homogeneous sextic
		cost is strictly positive and is not rotationally invariant:
		\[
		\frac35|z|^6-\frac4{45}P(z)^2
		=\frac{25-2\cos(6\varphi)}{45}|z|^6
		\quad(z=|z|(\cos\varphi,\sin\varphi)).
		\]
		Thus a tricritical equilibrium window is established at the sharp
		boundary, with $N^{-1/6}$ state scale, not the earlier quartic
		$N^{-1/4}$ scale. The path limits require the clock assumptions introduced below.
	\end{theorem}
	\begin{proof}
		Integrate the structural spins exactly as in
		Theorem~\ref{thm:phase}. The spin-type count exponent relative to
		its disordered value is $N\{\beta_N r^2/2-J(m)/b+
		\log\cosh(c_Nr^2/2)\}$. By Lemma~\ref{lem:entropy6} this is at
		most
		\[
		\frac\gamma2|z|^2+\frac{\zeta}{8b}|z|^4
		-\frac{w^2}{16b}-\frac{4|z|^6}{315b}.
		\]
		In particular there is a uniform exterior entropy gap at every fixed
		positive distance from the disordered spin vector, for large $N$.
		This bound also supplies integrable tails in the scaled variables.
		
		On scaled compact sets expand $I(m_a)$ through degree six, with
		$m_a=2N^{-1/6}v_a\cdot z+N^{-1/2}w$. In addition to the identities of
		the lemma, direct expansion gives
		$\langle a^6\rangle=18r^6+4P(M)^2$. For example, putting $x=z_1$, $y=z_2$, the three projections
		$2v_j\cdot z$ are $2x,-x+\sqrt3y,-x-\sqrt3y$. Their sixth powers
		average to $22x^6+30x^4y^2+90x^2y^4+18y^6$, which is
		$18|z|^6+4P(z)^2$. To see the remainder uniformly, write
		$m_j=\epsilon(2v_j\cdot z)+\epsilon^3w$, $\epsilon=N^{-1/6}$.
		After multiplication by $N$, the terms of degree eight and above in
		the entropy are $O_R(\epsilon^2)$ on each fixed scaled box. In the
		quartic term only the pure state power and the term linear in $w$
		survive, since $N\epsilon^8=\epsilon^2$. The same estimate discards
		all terms involving $w$ in the sixth power. The quadratic state term cancels,
		and the leading quartic cancels against $c_*^2r^4/8$ and its parameter
		correction is $\zeta |z|^4/(8b)$. The mixed quartic term survives as
		$-(2/(3b))wP(z)$. The higher structural term from $\log\cosh$ is
		$O(Nr^8)=o(1)$ on these compacts. Thus the remaining exponent tends
		uniformly to
		\[
		\frac\gamma2|z|^2+\frac{\zeta}{8b}|z|^4-\frac{w^2}{2b}
		-\frac{2wP(z)}{3b}-\frac{18|z|^6+4P(z)^2}{30b}.
		\]
		Uniform interior Stirling estimates, the vanishing mesh of the
		invertible scaled three-dimensional type-count lattice and the above
		integrable bound give convergence of the normalized count sums, exactly
		as in the planar equilibrium proof. For the exterior cube portion use
		the uniform gap and polynomial count of lattice points; on interior
		lattice cells the integrable bound remains valid with slightly reduced
		negative sixth and quadratic coefficients. Completing the square in
		$w$ yields the displayed state cost and conditional normal law. The
		sixth cost is at least $(23/45)|z|^6$, so normalization is finite for
		all fixed $\gamma,\zeta$.
		
		Given the spin configuration, the structural bits are independent with
		mean $\tanh(c_N r^2/2)$. The conditional characteristic function of their centered scaled sum tends to
		that of a standard normal, uniformly on bounded scaled state sets. To see this,
		expand the logarithm of the centered single-bit characteristic function at
		frequency $N^{-1/2}\xi$. The variance tends to one. Before multiplication by
		$N$, the third-order remainder is $O(N^{-3/2})$. Tightness of $z$ extends convergence to the full
		joint law and gives independence. The scaled structural mean has the
		stated deterministic-in-$z$ limit by the Taylor expansion of $\tanh$
		and $N^{1/3}N^{-1/2}u=o_P(1)$. Finally
		$P(z)=|z|^3\cos(3\varphi)$ gives the angular expression. The sixth
		cost after optimizing the stable type direction differs from the cost
		obtained by setting $w=0$; retaining its coupling is essential.
	\end{proof}
	
	Costeniuc, Ellis and Otto study scalar tricritical windows with
	competing quadratic, quartic and sextic
	terms~\cite{CosteniucEtAl2007}. We consider two parameter offsets
	acting on a planar state. The sextic cost retains $\cos(6\varphi)$,
	and we obtain the conditional Gaussian fluctuations of the remaining
	coordinates.
	
	\paragraph{Uniform moments and normalization.}
	
	The tail estimate in Theorem~\ref{thm:tricritical} also gives
	uniform polynomial moments of its three scaled variables. To make the
	normalization step explicit, write $n=N/b$ and $m_a$ for the three
	spin-type means. Remove the disordered factor from the spin count
	weight. On a fixed interior cube $|m_a|\le a_0<1$, Stirling's
	inequalities bound the remaining weight above and below by fixed
	multiples of $n^{-3/2}$ times the exponential of the relative exponent
	in the proof. The scaled lattice $(z,w)$ has a fundamental cell of
	volume $v_N$ of order $N^{-13/6}$: the original mean lattice has
	three spacings of order $N^{-1}$ and the scaling determinant is
	$N^{1/6+1/6+1/2}$. On a fixed scaled cube the exponent is uniformly
	bounded, the lattice mesh tends to zero, and at least a constant times
	$v_N^{-1}$ sites lie in the cube for sufficiently large $N$.
	Thus the normalizing count sum is bounded below by a constant times
	$n^{-3/2}v_N^{-1}$.
	
	For each fixed nonnegative power $j$, the interior weighted sum with
	factor $(1+|z|+|w|)^j$, divided by this lower bound, is at most a
	constant times a lattice Riemann sum with cell weights $v_N$ and envelope
	\[
	(1+|z|+|w|)^j
	\exp\{C(|z|^2+|z|^4)-c|z|^6-c' w^2\},\qquad c,c'>0.
	\]
	The envelope is uniformly integrable over the lattice cells: moving
	within a cell of bounded diameter is absorbed by a constant and a
	reduction of the negative sixth and quadratic coefficients. The same
	argument bounds its tails uniformly as the scaled cutoff increases.
	Outside the interior cube, invertibility of the unscaled type-coordinate
	map and Lemma~\ref{lem:entropy6} give a strictly negative
	order-$N$ entropy gap, uniformly for large $N$; the parameter window
	terms are $o(N)$ there. The crude binomial entropy upper bound,
	polynomial lattice count and polynomial bound on the scaled variables
	then make the exterior contribution vanish even with the extra moment
	factor. This proves uniform moments of every fixed order in $(z,w)$.
	Conditionally on the spin configuration, $u$ is the centered normalized
	sum of $N$ independent variables in $[-1,1]$. The bounded-summand
	exponential moment inequality gives
	$\Pr(|u|>x\mid\text{spins})\le2e^{-x^2/2}$, hence the same conclusion
	for $u$ and all joint polynomial moment bounds. This supplies the
	normalization and uniform-integrability details without changing the
	limiting law or its hypotheses.
	
	\begin{corollary}[Tricritical onset exponent]
		\label{cor:tricriticalonset}
		At fixed $bc^2=4$, let $\delta=\beta-2/b\downarrow0$ with $\delta>0$.
		Every global maximizing state satisfies
		\[
		r^4\sim\frac{15b}{46}\delta,
		\qquad \cos(6\varphi)\longrightarrow1,
		\]
		and the excess pressure over its disordered value is asymptotic to
		$\frac13\sqrt{15b/46}\,\delta^{3/2}$.
	\end{corollary}
	\begin{proof}
		The global entropy bound and nonnegative maximal excess imply
		$r=O(\delta^{1/4})$ and $t=O(\delta^{3/4})$. Indeed the bound is
		$\delta r^2/2-t^2/(16b)-4r^6/(315b)$; first bound $r^4$, then $t^2$.
		Set $z=M/\delta^{1/4}$ and $w=t/\delta^{3/4}$, a bounded family for
		all maximizing states. Divide the relative objective by $\delta^{3/2}$.
		The same uniform Taylor calculation as in
		Theorem~\ref{thm:tricritical}, now with $\gamma=1,\zeta=0$ in the
		scaled expression, gives after optimizing $w$ the objective
		$|z|^2/2-(25-2\cos6\varphi)|z|^6/(45b)$. All fixed scaled vectors are
		admissible for sufficiently small $\delta$, so every cluster point of
		maximizers maximizes this limiting expression. Its positive maximum
		is at $\cos6\varphi=1$ and $|z|^4=15b/46$ by differentiation in the
		radius. The value is $|z|^2/3$. Compactness proves the claimed
		asymptotics for every maximizing sequence and the pressure.
	\end{proof}
	
	\paragraph{A test for the loss of continuous symmetry.}
	At a fixed scaled radius $r>0$, compare the state density on a carrier
	line with its value halfway to the next line. For the quartic limit of
	Theorem~\ref{thm:planar_dyn} the log ratio is zero. In the adaptive window
	$bc_*^2=4$, Theorem~\ref{thm:tricritical} gives
	\[
	\log\frac{\rho_{\gamma,\zeta}(r,0)}
	{\rho_{\gamma,\zeta}(r,\pi/6)}
	=\frac{4r^6}{45b}.
	\]
	Here the arguments are polar coordinates. The radial terms cancel
	for all $\gamma,\zeta$. The remaining angular dependence is through
	$\cos(6\varphi)$, so the orthogonal symmetries are exactly rotations
	by multiples of $\pi/3$ and reflections about axes at multiples of
	$\pi/6$. The comparison uses the $N^{1/4}$ state scaling for the
	quartic law and $N^{1/6}$ for the tricritical law. Section~\ref{sec:clocks}
	examines how this angular dependence enters the motion.
	
	\subsection{Carrier update rates and tricritical dynamics}\label{sec:clocks}
	The quartic regime provides a comparison for the slower radial motion
	at tricriticality.
	
	\subsubsection{Fast, finite and frozen structural clocks}
	\label{sec:clocklimits}
	We work in the strict quartic range $bc^2<4$, established in
	Theorem~\ref{thm:phase}. Write $h(z)=c|z|^2/2$,
	$g(z)=bc z/2$, $f(z)=b\gamma z/2-|z|^2z$ and
	$\overline f=f+gh$. The joint critical law with structural speed
	$\theta$ is the SDE of Theorem~\ref{thm:adaptive_dyn}. The next
	statement concerns a limit of that SDE, after the population limit
	has been taken. It also specifies the frozen case.
	
	\begin{theorem}[Sequential averaging and frozen structure]
		\label{thm:sequential}
		Let the initial joint laws converge weakly as $\theta\to\infty$ (or
		as $\theta\downarrow0$). All noise drivers have the independence
		contract of Theorem~\ref{thm:adaptive_dyn}. For $\theta\to\infty$,
		the state paths converge in law on every finite horizon to
		\[
		d\overline Z_s=\left[\frac{b\gamma}2\overline Z_s
		-\left(1-\frac{bc^2}4\right)|\overline Z_s|^2\overline Z_s\right]ds
		+\sqrt b\,dW_s^{(2)},
		\]
		with the limiting initial state marginal. In this fast regime, path convergence concerns the state coordinate alone. For $\theta\downarrow0$, the joint path limit
		is $(Z,Y_0)$ with
		\[
		dZ_s=\left[\frac b2(\gamma+cY_0)Z_s-|Z_s|^2Z_s\right]ds
		+\sqrt b\,dW_s^{(2)}.
		\]
		Here $Y_0$ retains its joint initial law with $Z_0$. These are sequential
		clock limits of the already established population diffusion, not a
		formal substitution into its invariant measure.
	\end{theorem}
	\begin{proof}
		For the fast case, first replace $f,g,h$ by smooth bounded functions
		$f_R,g_R,h_R$ agreeing on $|z|\le R$ and with bounded derivatives of
		all orders needed below. Use the same Brownian drivers in the truncated
		joint and averaged equations. For bounded initial pairs, the variation
		of constants formula for $Y$ gives, uniformly for $\theta\ge1$,
		$\sup_{s\le T}\Ex |Y_s|^2\le C_R$ and
		$\Ex\sup_{s\le T}|Y_s|^2\le C_{R,T}(1+\theta)$.
		The second estimate follows, for the stochastic convolution, by
		integration by parts against Brownian motion:
		$\sup_{s\le T}|\int_0^s e^{-\theta(s-v)}dB_v|\le2\sup_{s\le T}|B_s|$.
		Here and below constants may depend on the initial bound. For a component
		$g_{R,j}$, It\^o's formula for $Yg_{R,j}(Z)$ has no cross term because
		the two noises are independent. Rearranging it gives
		\begin{align*}
			\int_0^s g_{R,j}(Z_v)(Y_v-h_R(Z_v))dv
			={}&-\frac{Y_sg_{R,j}(Z_s)-Y_0g_{R,j}(Z_0)}{\theta}\\
			&+\frac1\theta\int_0^s Y_v\left[(f_R+Y_vg_R)\cdot\nabla g_{R,j}
			+\frac b2\Delta g_{R,j}\right](Z_v)dv\\
			&+\frac{\sqrt b}{\theta}\int_0^sY_v\nabla g_{R,j}(Z_v)\cdot dW_v
			+\sqrt{\frac2\theta}\int_0^s g_{R,j}(Z_v)dB_v.
		\end{align*}
		The supremum of the first term tends to zero in $L^2$, the second in
		$L^1$ by the fixed-time second moment bound, and both martingales in
		$L^2$ by Doob's inequality. This explicit corrector identity gives
		averaging of the integrated hidden drift. The truncated state equation
		now differs from the averaged equation driven by the same $W$ only
		by a uniform $o_P(1)$ additive integral. Gronwall with the bounded
		Lipschitz averaged drift gives uniform path convergence in probability
		for coupled initial values. For weakly converging initial laws, couple
		these values with convergence in probability and independent Brownian
		motions (or apply the estimates uniformly on bounded initial sets and
		the continuous averaged solution map). Initial truncation handles
		mere tightness.
		
		The untruncated averaged diffusion is nonexplosive, since the positive
		coefficient $1-bc^2/4$ gives a negative quartic radial Lyapunov term.
		On a fixed finite horizon its path supremum is tight. The truncated
		solutions coincide with the untruncated ones until exiting the ball.
		For any desired probability choose $R$ with the averaged path below
		$R-1$ with that probability; the truncated convergence then bounds the
		joint state's exit probability, and $R\to\infty$ removes truncation.
		The fast variable itself need not be tight in a path topology as its
		clock diverges.
		
		For $\theta\downarrow0$, the local drift and bracket of the joint
		SDE converge uniformly on compact sets to those of the frozen law.
		For $\theta\le1$ the quadratic test $V=1+|z|^2+y^2$ satisfies
		$\mathcal LV\le C V$ uniformly: the cross term
		$(bc+\theta c)y|z|^2$ is bounded by $|z|^4+C'y^2$, using the negative
		$-2|z|^4$ term. The remaining linear and constant terms are bounded by
		$CV$. This gives compact containment and nonexplosion; stopped
		martingale convergence and local uniqueness identify the frozen
		limit, or use the same coefficients in a stopped common-noise coupling.
		The frozen state diffusion conditional on $Y_0$ has cubic confining
		drift. Its unconditional law can retain a random parameter, which is
		not averaged away.
	\end{proof}
	
	\begin{proposition}[Joint limits for bounded structural clocks]
		\label{prop:boundedclock}
		In the finite adaptive model replace the structural rate
		$\theta N^{-1/2}$ by $\theta_N N^{-1/2}$, where $\theta_N\ge0$ and
		$\theta_N\to\theta_0<\infty$. For weakly converging initial observed
		pairs, the joint population critical limit is the joint diffusion
		with speed $\theta_0$ if $\theta_0>0$, and the frozen limit of
		Theorem~\ref{thm:sequential} if $\theta_0=0$.
	\end{proposition}
	\begin{proof}
		The exact finite conditional means and bracket formulas in
		Theorem~\ref{thm:adaptive_dyn} give uniform local convergence of
		the observed generator also for varying bounded $\theta_N$. The
		quadratic test $V=1+|z|^2+y^2$ used in the frozen proof has a limiting
		bound $CV$ uniform for bounded clock speeds (use the same Young
		inequality with a larger constant). Uniform convergence on each
		fixed observed ball transfers the bound with an added constant to
		the stopped prelimit chains. The stopped Dynkin estimate and initial
		tightness give compact containment. Local martingale identification
		with vanishing jumps gives the stated unique SDE, including the
		zero-speed case. This does not require convergence of the hidden type
		coordinate.
	\end{proof}
	
	\begin{theorem}[Averaging for arbitrarily fast clocks]
		\label{thm:fastN}
		In the strict quartic range $bc^2<4$, use $\beta_N=2/b+\gamma N^{-1/2}$
		and structural rate $\theta_N N^{-1/2}$ with \emph{any} deterministic
		$\theta_N\to\infty$. Suppose the initial observed pairs
		$(N^{1/4}M_N(0),\sqrt N h_N(0))$ converge weakly. On the common
		accelerated state clock $N^{1/2}s$, the state path $Z_N$ converges to
		the averaged diffusion of Theorem~\ref{thm:sequential} with the
		limiting initial state marginal. No restriction on the relative growth
		of $\theta_N$ and $N$ is necessary; in particular neither stationarity
		nor an initial equilibrium law for the structural mean is required.
		If initialized at the joint Gibbs law, the limiting state process is
		stationary with invariant density $\pi_Z$ from
		Theorem~\ref{thm:phase}. The path limit concerns the state coordinate and uses tightness of the initial
		scaled structural means.
	\end{theorem}
	\begin{proof}
		Write $(z,y)=(N^{1/4}M_N,\sqrt N h_N)$ and let $L_N^s$ denote the
		spin part of the accelerated generator. The exact structural drift
		on the accelerated clock is
		$\theta_N(H_N(z)-y)$ where
		$H_N(z)=\sqrt N\tanh(c|z|^2/(2\sqrt N))$.
		Separate events change $z$ and $y$, with structural bracket at most
		$4\theta_N$. For the state drift $B_N^s$ and bracket $A_N^s$, the exact
		conditional spin mean and global Taylor estimates for $\tanh$ imply
		\begin{align*}
			|B_N^s-f(z)-yg(z)|&\le C\bigl[N^{-1/4}+N^{-1/2}
			((1+|y|)|z|^3+|z|^5)\bigr],\\
			\|A_N^s-bI_2\|&\le C(N^{-1/4}|z|+N^{-1}),\qquad \|A_N^s\|\le C,\\
			|H_N(z)-h(z)|&\le C N^{-1}|z|^6.
		\end{align*}
		For the first estimate expand the mean about zero to cubic order;
		$\beta_N+ch_N$ is uniformly bounded, its difference from $2/b$ is
		$(\gamma+cy)/\sqrt N$, and the self-removal error is $O(N^{-1/4})$
		after drift scaling. The planar fourth-power identities give cubic
		coefficient one at $2/b$. Boundedness of the exact mean and
		$|\tanh x|\le|x|$ give the bracket estimates. The last follows from
		the global cubic remainder estimate for $\tanh$. All errors are
		uniform over the unobserved fine type states.
		
		\emph{Localization only of the state dynamics.} First suppose the
		initial observed pairs are uniformly bounded by $R_0$. For $R>R_0+1$,
		choose a smooth $0\le\phi_R\le1$ equal to one on $|z|\le R$ and zero
		on $|z|\ge R+1$. Set $\chi=\phi_R^2$ and multiply the spin event rates
		by $\chi(z)$, leaving the structural rates unchanged. We use this auxiliary construction only up to exit from the region.
		It preserves admissibility and agrees with the original process until
		state exit from $|z|\le R$. In the auxiliary process $|z|\le R+2$
		for all sufficiently large $N$: a jump that crosses the zero-cutoff
		boundary has size $O(N^{-3/4})$, after which spins cease jumping.
		Thus $|H_N(z)|\le C_R$ throughout its paths.
		
		In the auxiliary process, Dynkin's formula for $y^2$ gives
		$L_N(y^2)\le\theta_N(-y^2+C_R)$ by the drift and bracket formulas.
		Solving the resulting scalar expectation inequality yields
		$\sup_{N,s\le T}\Ex y_s^2\le C_{R,R_0}$. For the path maximum let $M^y_N$
		be the structural martingale. Variation of constants yields
		\[
		y_s=e^{-\theta_Ns}y_0+\theta_N\int_0^s e^{-\theta_N(s-v)}H_N(z_v)dv
		+\int_0^s e^{-\theta_N(s-v)}dM^y_N(v).
		\]
		Integration by parts bounds the last convolution in supremum by
		$2\sup_{v\le T}|M^y_N(v)|$. Doob's inequality and the structural bracket
		bound therefore give $\Ex\sup_{s\le T}|y_s|^2\le C_{R,T,R_0}(1+\theta_N)$.
		This weaker maximum bound suffices after division by $\theta_N$; it
		does not require tightness of the fast path itself. All these estimates
		hold conditional on any bounded-initial-pair event, with future rates
		unchanged.
		
		\emph{Exact finite-generator corrector.} For a smooth compactly supported
		state test $F$, let $G(z)=\chi(z)g(z)\cdot\nabla F(z)$. In the auxiliary
		chain the exact product identity is
		\[
		L_N(yG(z))=y\chi(z)L_N^sG(z)+\theta_N(H_N(z)-y)G(z).
		\]
		Its martingale has predictable bracket intensity bounded by
		$C_R y^2+C_R\theta_N$: spin jumps change only $G$, whose increments
		are Lipschitz in the bounded-bracket state jumps, and structural jumps
		change only $y$. Dividing the Dynkin equation by $\theta_N$ gives
		\begin{align*}
			\int_0^t(y_s-H_N(z_s))G(z_s)ds
			={}&-\frac{y_tG(z_t)-y_0G(z_0)}{\theta_N}\\
			&+\frac1{\theta_N}\int_0^t y_s\chi(z_s)L_N^sG(z_s)ds
			+\frac{M_N^{yG}(t)}{\theta_N}.
		\end{align*}
		The endpoint supremum vanishes in $L^2$ by the preceding maximum
		bound. The drift integral supremum vanishes in $L^1$ since on the
		bounded state domain $|\chi L_N^sG|\le C_R(1+|y|)$, by Taylor's formula
		and the drift and bracket estimates. The martingale supremum vanishes
		in $L^2$ by Doob's inequality, since the expected divided bracket is
		at most $C_{R,T}(\theta_N^{-2}+\theta_N^{-1})$. Replacing $H_N$ by $h$
		costs $o(1)$ uniformly on the bounded state domain. Furthermore the
		state-test generator differs from
		$\chi[(f+yg)\cdot\nabla F+(b/2)\Delta F]$ by an error tending to zero
		in time-integrated $L^1$, by the displayed drift and bracket estimates
		and the fixed-time second moment bound. The third Taylor remainder
		is bounded by the maximal state jump times the state bracket bound.
		Consequently the integrated auxiliary generator differs from the
		integral of $\chi[\overline f\cdot\nabla F+(b/2)\Delta F]$ by a uniform
		$o_P(1)$ (in fact in $L^1$). No rate comparison of $N$ with $\theta_N$
		occurs in these estimates.
		
		\emph{Identification and removal of the cutoff.} State tightness follows
		from the bounded state bracket, vanishing jumps, and the uniform
		bound on $\Ex\int_0^T|\chi B_N^s|^2ds$. Indeed the drift increment on
		any interval of length $\delta$ is bounded by $\sqrt\delta$ times the
		$L^2$-time norm of the drift. In the state-test martingale equations,
		replace the integrated generator by the averaged expression. Testing
		increments against bounded continuous functions of past state values
		is valid by the $L^1$ bounds; path tightness with continuous limits
		identifies the averaged local martingale problem. Its auxiliary
		coefficients $\chi\overline f$ and $\sqrt b\,\phi_R I_2$ are globally
		Lipschitz, hence its law is unique. Thus the entire auxiliary sequence
		converges to this cutoff averaged diffusion with the limiting state
		initial law. Both the finite auxiliary and original chains can be
		coupled to agree up to exit from $|z|\le R$, by accepting spin proposals
		with the indicated cutoff and using identical structural proposals.
		The cutoff averaged SDE likewise agrees with the full averaged SDE
		up to its exit from that ball. The full averaged SDE is nonexplosive
		by the radial Lyapunov bound. The probability that the auxiliary
		finite path reaches radius $R$ has limsup at most the probability
		that the cutoff averaged path reaches radius $R$ (closed maximum
		event for a continuous limit), which is the corresponding full
		averaged exit probability. That probability tends to zero as
		$R\to\infty$. This transfers convergence to the original chains.
		To pass from bounded initial pairs to weakly convergent ones, restrict the
		initial laws to balls whose radii are continuity points of the limiting radial
		distribution.
		The complement has uniformly arbitrarily small probability; the
		conditional weak limits on these sets and the preceding estimates
		apply. Removing this restriction gives the stated initial marginal
		and convergence for the original laws.
		
		For joint Gibbs initialization the initial tightness and marginal
		convergence follow from Theorem~\ref{thm:phase}. Each finite
		heat-bath channel preserves that law regardless of its constant clock,
		so the limiting state is stationary. Its invariant marginal agrees
		with the gradient identity for $\pi_Z$ in
		Corollary~\ref{cor:nonmarkov}. The finite-population estimates
		control the kinetic limit and the averaging error simultaneously.
	\end{proof}
	
	\subsubsection{Fast adaptation at tricriticality}
	\label{sec:tricriticaldyn}
	Use precisely the planar state carriers and structural bits of
	Definition~\ref{def:slowcritical}, now in the two-parameter window
	of Theorem~\ref{thm:tricritical}. The structural bits have a common
	physical resampling rate $a_N>0$; state carriers retain rate one. The
	architecture is endogenous, since each structural resampling uses the
	current state. Put $\epsilon=N^{-1/6}$, so the observation clock is
	$\epsilon^{-4}s=N^{2/3}s$, and set
	\[
	z=N^{1/6}M_N,\qquad u=N^{1/3}h_N,\qquad
	H_N(z)=\epsilon^{-2}\tanh(c_N\epsilon^2|z|^2/2),\qquad d=u-H_N(z).
	\]
	The structural relaxation rate on the observation clock is
	$\lambda_N=a_N\epsilon^{-4}$. In contrast to the quartic window, the
	structural mean at equilibrium is of order $N^{-1/3}$, whereas its
	centered noise is of order $N^{-1/2}$. Thus a tight $u$ alone does not
	make the structural contribution to the rescaled spin drift small.
	
	\begin{theorem}[Tricritical diffusion with fast structure]
		\label{thm:tricriticaldyn}
		Assume the parameter window of Theorem~\ref{thm:tricritical}, i.e.,
		$\beta_N=2/b+\gamma\epsilon^4$, $bc_N^2=4+\zeta\epsilon^2$, and
		$c_N\to c_*$ with $bc_*^2=4$. Suppose
		\[
		\lambda_N\epsilon^2=a_N N^{1/3}\longrightarrow\infty.
		\]
		Assume $N^{1/6}M_N(0)\Rightarrow Z_0$ and tightness of the initial
		$N^{1/3}h_N(0)$. No preparation of the hidden spin-type direction,
		stationarity, or upper bound on $a_N$ is required. Then on every fixed
		finite time horizon, in the Skorohod topology,
		\[
		Z_N(s)=N^{1/6}M_N(N^{2/3}s)\Rightarrow Z_s,
		\]
		where $Z$ is the unique nonexplosive solution (with Brownian innovations
		independent of the initial law) of
		\begin{align*}
			dZ_s&=F(Z_s)\,ds+\sqrt b\,dW_s^{(2)},\\
			F(z)&=\tfrac{b\gamma}{2}z+\tfrac\zeta4|z|^2z
			-\tfrac95|z|^4z+\tfrac4{45}P(z)\nabla P(z),\qquad
			P(z)=z_1^3-3z_1z_2^2.
		\end{align*}
		In particular the condition includes the rate-one structural heat bath.
		The limiting mobility is $b/2$ and $F=-\tfrac b2\nabla V$, where
		\[
		V(z)=-\tfrac\gamma2|z|^2-\tfrac\zeta{8b}|z|^4
		+\tfrac1b\left(\tfrac35|z|^6-\tfrac4{45}P(z)^2\right).
		\]
		From joint Gibbs initialization the limit is stationary and reversible
		with density proportional to $e^{-V}$, the tricritical state marginal of
		Theorem~\ref{thm:tricritical}. The speed condition suffices for path convergence of the state coordinate
		alone. The path behavior of the fast structural coordinate and the necessity of
		the condition remain undecided by this theorem.
	\end{theorem}
	\begin{proof}
		\emph{Finite spin coefficients.} Write $q=b(\beta_N+c_N h_N)$ and let
		$\langle\cdot\rangle$ denote the uniform average over the three spin
		types. The exact conditional resampled spin mean is
		$\tanh(q(v_{a_i}\cdot M_N-\sigma_i/n))$, with $n=N/b$. Denote the spin
		part of the generator on the accelerated clock by $L_N^s$. Its drift
		$B_N$ for $z$ differs uniformly by $O(\epsilon)$ from
		\[
		\widetilde B_N(z,u)=\epsilon^{-5}
		\{\langle v\tanh(q\epsilon v\cdot z)\rangle-\epsilon z\}.
		\]
		Indeed the conditional self-removal costs $O(N^{-1})$ before drift
		rescaling, since $q$ is bounded on the admitted microscopic states.
		Its predictable bracket intensity $A_N$ satisfies, on each bounded
		$z$ domain,
		\[
		\|A_N-bI_2\|\le C_R\epsilon,\qquad \|A_N\|\le C,
		\qquad |\Delta z|\le 2b\epsilon^5.
		\]
		These follow from the exact spin bracket in
		Theorem~\ref{thm:planar_dyn}, since the bracket rescaling is
		$\epsilon^{-6}=N$ and the conditional spin means are $O_R(\epsilon)$
		regardless of the hidden type mean or structural state. All estimates
		below are uniform over such fine configurations.
		
		At $u=H_N(z)$ the effective parameter satisfies, on bounded $z$ sets,
		\[
		q=2+2\epsilon^2|z|^2+\epsilon^4
		(b\gamma+\zeta|z|^2/2)+O_R(\epsilon^6).
		\]
		Taylor expansion of $\tanh$ through degree five and the planar identities
		in Section~\ref{sec:planar} give
		\begin{align*}
			\widetilde B_N(z,H_N(z))={}&\tfrac{b\gamma}{2}z+
			\tfrac\zeta4|z|^2z-3|z|^4z
			+\tfrac{64}{15}\langle v(v\cdot z)^5\rangle+O_R(\epsilon^2),\\
			\langle(v\cdot z)^6\rangle={}&(9|z|^6+2P(z)^2)/32.
		\end{align*}
		Differentiating the second identity identifies the fifth-order term as
		$\tfrac65|z|^4z+\tfrac4{45}P(z)\nabla P(z)$. Thus the averaged drift is
		$F$, without appealing to stationarity to determine mobility. Furthermore,
		by differentiating the exact hyperbolic tangent expression in $u$,
		\[
		\partial_u\widetilde B_N=\epsilon^{-2}g_N(z)+O_R(1),\qquad
		g_N(z)=bc_Nz/2.
		\]
		The error estimate is uniform on the line between the actual $u$ and
		$H_N(z)$: the effective parameter remains bounded there, and
		$\operatorname{sech}^2(q\epsilon v\cdot z)=1+O_R(\epsilon^2)$.
		Consequently
		\begin{equation*}
			B_N=F(z)+\epsilon^{-2}d g_N(z)+E_N,
			\qquad |E_N|\le C_R(\epsilon+|d|).
		\end{equation*}
		This calculation needs no averaging or convergence of the stable
		spin-type coordinate; its effect on the drift is contained in the
		uniform self-removal estimate.
		
		\emph{Residual estimates without stopping the fast architecture.}
		First restrict the initial observed pair to bounded sets. Fix a radius
		$R$ larger than the initial bound. Multiply spin proposal rates by
		$\chi(z)=\phi_R(z)^2$, where the smooth cutoff $0\le\phi_R\le1$ is one
		on $|z|\le R$ and zero for $|z|\ge R+1$. Leave every structural rate
		unchanged. The auxiliary chain agrees with the original until exit
		from $|z|\le R$ and satisfies $|z|\le R+2$ for large $N$, by the jump
		bound. Write $L^\chi=\chi L_N^s$ and $L=L^\chi+L_N^a$ for its spin
		and total generators. Constants in the proof may now depend on $R,T$
		and the initial bound, but not on $N$ or $\lambda_N$.
		
		The exact structural conditional mean gives
		\[
		Lu=-\lambda_N d,\qquad
		\Gamma_a(u,u)=2\lambda_N\epsilon^2(1-h_N\tanh(c_N|M_N|^2/2))
		\le4\lambda_N\epsilon^2,
		\]
		where $\Gamma(f,g)=L(fg)-fLg-gLf$ and the subscript denotes its
		structural part. Spin and structural events are distinct.
		On the bounded state domain, $H_N$ and its first three derivatives
		are uniformly bounded. Taylor's formula for the spin generator gives
		\begin{align*}
			Ld&=-(\lambda_N+\epsilon^{-2}D_N(z))d-R_N,\\
			D_N(z)&=\chi(z)\nabla H_N(z)\cdot g_N(z)\ge0,\qquad
			|R_N|\le C_R(1+|d|).
		\end{align*}
		The sign follows from $\nabla H_N=c_N z\operatorname{sech}^2
		(c_N\epsilon^2|z|^2/2)$. Spin jumps of $d$ are $-\Delta H_N$ and
		have bounded bracket. Hence for large $N$, using
		$\lambda_N\to\infty$ and the elementary square inequality,
		\[
		L(d^2)\le-\lambda_N d^2+C_R(1+\lambda_N\epsilon^2).
		\]
		Dynkin's formula and the scalar differential inequality imply
		\begin{align*}
			\Ex d_s^2&\le C_R e^{-\lambda_N s}+C_R(\epsilon^2+\lambda_N^{-1}),\\
			\Ex\int_0^T d_s^2\,ds&\le C_{R,T}(\epsilon^2+\lambda_N^{-1}),\qquad
			\sup_{s\le T}\Ex u_s^2\le C_{R,T}.
		\end{align*}
		In particular $\Ex\int|d_s|ds\to0$. Also the relaxation equation for
		$u$ gives the variation-of-constants formula
		\[
		u_s=e^{-\lambda_Ns}u_0+\lambda_N\int_0^s e^{-\lambda_N(s-v)}H_N(z_v)dv
		+\int_0^s e^{-\lambda_N(s-v)}dM_v^u.
		\]
		The integration by parts estimate in the proof of Theorem~\ref{thm:fastN} bounds the supremum of this convolution by
		$2\sup_{v\le T}|M_v^u|$. Doob's inequality therefore gives
		$\Ex\sup_{s\le T}d_s^2\le C_{R,T}(1+\lambda_N\epsilon^2)$, which we use for the endpoint terms below. The argument needs no tightness
		estimate for the fast paths at this step.
		
		\emph{Corrected martingale tests at the stronger tricritical scale.}
		For a smooth state test $f$ define $G_N=\chi g_N\cdot\nabla f$ and
		$\kappa_N=\epsilon^{-2}/\lambda_N$. Thus $\kappa_N=1/(a_NN^{1/3})$ is the reciprocal of the
		structural clock parameter used below. By assumption $\kappa_N\to0$. Define the
		corrector coefficient
		\[
		Q_N(z)=\frac{\epsilon^{-2}G_N(z)}{\lambda_N+\epsilon^{-2}D_N(z)}
		=\frac{\kappa_NG_N(z)}{1+\kappa_ND_N(z)}.
		\]
		Its $C^2$ norm on the bounded state domain is $O_R(\kappa_N)$, since the
		denominator is at least one and all fixed-order derivatives needed
		here are bounded. The exact generator product identity is
		\[
		L(dQ_N)=-\epsilon^{-2}dG_N-Q_NR_N+dL^\chi Q_N+\Gamma(d,Q_N).
		\]
		For the final three terms their absolute time integral has expected
		value at most
		\[
		C_{R,T}\kappa_N\left(1+\Ex\int_0^T |d_s|ds+
		\epsilon^{-2}\Ex\int_0^T d_s^2ds\right)=o(1).
		\]
		Indeed $|L^\chi Q_N|\le C_R \kappa_N(1+\epsilon^{-2}|d|)$ by Taylor's
		formula; $|\Gamma(d,Q_N)|\le C_R \kappa_N$ since only spin jumps contribute
		and $\Delta d=-\Delta H_N$. The integrated second moment bound makes
		$\epsilon^{-2}\Ex\int d^2$ bounded. The endpoint supremum of $dQ_N$
		has second moment at most $C_{R,T}(\kappa_N^2+\kappa_N)$ because
		$\kappa_N^2\lambda_N\epsilon^2=\kappa_N$. Its martingale has bracket intensity
		at most $C_R \kappa_N^2(1+d^2+\lambda_N\epsilon^2)$: a spin increment is
		bounded by $C_R \kappa_N(1+|d|)|\Delta z|$ and a structural increment by
		$C_R \kappa_N|\Delta u|$. Doob's inequality again gives a vanishing
		martingale supremum in $L^2$. Thus the exact Dynkin equation proves
		\[
		\sup_{t\le T}\left|\int_0^t\epsilon^{-2}d_sG_N(z_s)ds\right|
		\longrightarrow0\quad\text{in }L^1.
		\]
		The denominator in $Q_N$ incorporates the change of the structural
		target when spins jump. Omitting it and bounding all terms absolutely
		would require a stronger clock-rate estimate. The preceding bounds
		use only $\lambda_N\epsilon^2\to\infty$.
		
		\emph{Identification of the kinetic limit.} For the state test $f$ the
		integrated generator now differs, uniformly in time in $L^1$, from
		\[
		\int_0^t \chi(z_s)\{F(z_s)\cdot\nabla f(z_s)+(b/2)\Delta f(z_s)\}\,ds.
		\]
		This follows from the corrected-test estimate, the $L^1$-time residual
		bound, the spin bracket estimate and the third Taylor remainder
		bounded by maximal jump times the trace bracket. Use smooth test functions that agree with the coordinates throughout the
		bounded auxiliary domain. They decompose the state process into a bounded
		integrated averaged drift, a martingale with bounded bracket and vanishing
		jumps, and a uniform error tending to zero in probability. Hence it is tight
		with continuous limits by the martingale increment criterion. Passing
		to the state-test martingale equations, the uniform $L^1$ error and
		bounded state tests justify testing against bounded continuous functions
		of earlier state values. Every limit solves the cutoff martingale
		problem with drift $\chi F$ and diffusion $\sqrt b\phi_R I_2$. Its
		coefficients are globally Lipschitz, so uniqueness identifies the
		auxiliary limit.
		
		Euler's homogeneous polynomial identity gives $z\cdot\nabla P=3P$,
		and $|P|\le|z|^3$. Thus
		\[
		z\cdot F(z)\le\tfrac{b\gamma}{2}|z|^2+\tfrac\zeta4|z|^4
		-\tfrac{23}{15}|z|^6.
		\]
		The quadratic Lyapunov test $1+|z|^2$ proves nonexplosion of the full
		locally Lipschitz SDE. Couple original and auxiliary processes up to
		exit, and likewise the full and cutoff limiting SDEs. As in
		Theorem~\ref{thm:fastN}, the limsup probability of reaching radius
		$R$ in the auxiliary chains is bounded by the closed maximum event
		for the cutoff diffusion, hence by the exit probability for the full
		SDE. It tends to zero as $R\to\infty$. This transfers convergence to
		the original chain. For general initial pairs under the hypotheses,
		any subsequence admits a further subsequence on which the initial
		pairs converge jointly, by tightness; restrict to bounded continuity
		sets of that joint limit and apply the previous estimates conditional
		on the initial event. The limiting state law depends only on its
		initial marginal, so removal of the restriction identifies all
		subsequences. This completes the path-space argument by localization of the
		martingale problem~\cite[Chapter~4, Section~6]{EthierKurtz1986}.
		
		Finally the displayed polynomial drift is precisely $-b\nabla V/2$.
		With Gibbs initialization, Theorem~\ref{thm:tricritical} supplies
		the required initial tightness and the state marginal. Each finite
		heat-bath channel is reversible for that law even with its declared
		$N$-dependent positive clock. Convergence of stationary state paths
		transfers their stationary finite-dimensional reversibility to the
		limiting diffusion. Its density is $e^{-V}$ after normalization, which
		also agrees with the gradient identity. The kinetic calculation yields this agreement without assuming constant
		mobility.
	\end{proof}
	
	\begin{corollary}[Integrated tracking of fast structure]
		\label{cor:tritracking}
		Under Theorem~\ref{thm:tricriticaldyn}, on each fixed finite
		observation horizon,
		\[
		\int_0^T |N^{1/3}h_N(N^{2/3}s)-c_*|Z_N(s)|^2/2|^2ds
		\xrightarrow{\Prob}0.
		\]
		The estimate controls the tracking error after integration in time. A uniform
		path estimate would have to control its supremum.
	\end{corollary}
	\begin{proof}
		On the cutoff chains and bounded initial pairs the integrated residual
		estimate tends to zero in mean. On bounded $z$ sets, $H_N(z)$ converges
		uniformly to $c_*|z|^2/2$ by Taylor expansion and $c_N\to c_*$. The
		exit and initial-tightness argument of the theorem removes both
		restrictions in probability. In particular this proof does not require
		a rate for $c_N\to c_*$ beyond that of the parameter window.
	\end{proof}
	
	\begin{proposition}[Sixfold equilibria, barriers and radial dynamics]
		\label{prop:angular}
		\textup{(i)}~For $\gamma>0$ and any real $\zeta$, the deterministic drift $F$ of
		Theorem~\ref{thm:tricriticaldyn} has six attracting nonzero
		equilibria and six nonzero saddles, besides the repelling origin. In
		polar coordinates $z=r(\cos\varphi,\sin\varphi)$, the attracting angles
		are $\varphi=j\pi/3$ and the saddles have angles $\varphi=(2j+1)\pi/6$,
		$j=0,\ldots,5$. Put
		\[
		k(\varphi)=\frac{25-2\cos(6\varphi)}{15},\qquad
		x(k)=\frac{\zeta/4+\sqrt{(\zeta/4)^2+2kb\gamma}}{2k}.
		\]
		The corresponding squared radii are $x(23/15)$ and $x(27/15)$.
		\par
		\noindent\textup{(ii)}~Let $V_+$ and $V_-$ be the values of $V$ at an attracting point and a saddle,
		respectively. Then $V_+<V_-<0$. Among continuous paths between adjacent
		attracting points, the minimum of the maximal potential along the path is
		exactly $V_-$. The limiting barrier is
		therefore $V_--V_+>0$. The barrier measures the height of the sextic landscape. Estimating switching
		times for the fixed-noise diffusion requires a dynamical argument. \par
		\noindent\textup{(iii)}~Finally, unlike the quartic diffusion
		of Theorem~\ref{thm:planar_dyn}, the squared radius of the
		tricritical diffusion is not an autonomous Markov factor for all
		fine initial states.
	\end{proposition}
	\begin{proof}
		\textit{(i)}~For $r>0$ the drift equation gives
		\[
		\dot r=r(b\gamma/2+\zeta r^2/4-k(\varphi)r^4),\qquad
		\dot\varphi=-\tfrac2{15}r^4\sin(6\varphi).
		\]
		The angular equation vanishes exactly at the displayed twelve angles;
		for each such angle the radial equation has exactly one positive root
		of the stated form, since the product of the roots of the quadratic
		in $r^2$ is negative. The mixed derivatives of the polar equations
		vanish at these points. The radial eigenvalue is
		$-2x(k)\sqrt{(\zeta/4)^2+2kb\gamma}<0$ and the angular eigenvalue is
		$-4r^4\cos(6\varphi)/5$. These prove stability and the saddle claims;
		$DF(0)=b\gamma I_2/2$ proves repulsion at the origin.
		\par
		\noindent\textit{(ii)}~For each angle $V$ decreases initially from zero and its unique
		positive radial minimizer has squared radius $x(k(\varphi))$.
		The minimum is strictly increasing as a function of $k$: the potential
		at fixed positive radius increases strictly with $k$, and both radial
		minimizers are positive. Consequently $V_+<V_-<0$.
		A path through zero has maximal value at least zero. Any path avoiding
		zero has a continuous lifted angle, and a path connecting adjacent
		attracting rays must cross a saddle ray (also if it travels in the
		opposite angular direction). Its maximum is at least the radial
		minimum $V_-$ on that ray. Conversely the continuous curve along the
		positive minimizing radius for intermediate angles has maximum $V_-$.
		This proves the stated minimax identity.
		\par
		\noindent\textit{(iii)}~For the observation $r^2=|z|^2$, the limiting generator gives drift
		$b\gamma r^2+\zeta r^4/2-2k(\varphi)r^6+2b$ and bracket $4br^2$.
		The drift differs on a nonzero radius fiber at the attracting and
		saddle angles. The exact factor criterion for all initial states
		therefore fails. The argument tests the squared radius. Any other nonlinear scalar observation
		or native quotient has its own fiber test.
	\end{proof}
	
	Despite rank-two noise in both regimes, the sixth-order angular term
	destroys the radial closure of the quartic limit. We next turn from
	fast structural clocks to intermediate and slow ones.
	
	\subsubsection{Intermediate and slow structural clocks}
	\label{sec:clock}
	The equilibrium in Theorem~\ref{thm:tricritical} leaves the structural
	clock free. For bounded $a_N N^{1/3}$ we complement
	Theorem~\ref{thm:tricriticaldyn} by considering initial laws $\mu_N$
	prepared relative to the full microscopic Gibbs law $\Pi_N$, namely
	\[
	\mu_N\ll\Pi_N,\qquad d\mu_N/d\Pi_N\le C_0
	\]
	with a uniform constant. This allows Gibbs starts and bounded continuous
	reweightings with uniformly positive normalizers, while tightness alone is
	insufficient. Keep the channels and parameter window of
	Section~\ref{sec:tricriticaldyn}.
	
	Set $\epsilon=N^{-1/6}$ and use the $N^{2/3}$ clock. Keep
	$z=N^{1/6}M_N$, $u=N^{1/3}h_N$, $H_N(z)$ and $d=u-H_N(z)$
	from that section. The centered variable called $u$ in the
	equilibrium Theorem~\ref{thm:tricritical} equals $d/\epsilon$
	in this notation. Put
	\[
	k_N=a_N N^{1/3},\quad \lambda_N=\epsilon^{-2}k_N,
	\quad g_N(z)=bc_Nz/2,\quad D_N(z)=\nabla H_N(z)\cdot g_N(z).
	\]
	Here $D_N\ge0$, and locally with all fixed orders of derivatives,
	$H_N\to H=c_*|z|^2/2$, $g_N\to g=bc_*z/2$, and
	$D_N\to D=2|z|^2$. The sign of $c_*$ is immaterial to the limiting
	mobility but is retained in $H$. Write $V$ for the sextic potential and
	$F=-b\nabla V/2$ for the spin drift evaluated at its structural target,
	as specified in Theorem~\ref{thm:tricriticaldyn}.
	
	\paragraph{Microscopic coefficients for both coupling signs.}
	Use $n=N/b$ equal-sized spin carriers,
	$N$ structural bits, and three equally numerous spin types. If the
	$i$th spin has mark $v_i$ and sign $\sigma_i$, put
	$\xi_i=\tanh(q(v_i\cdot M_N-\sigma_i/n))$, $q=b(\beta_N+c_N h_N)$,
	and $m_h=\tanh(c_N|M_N|^2/2)$. Removing the $i$th spin from the
	magnetization and taking the ratio of its two Gibbs weights gives
	conditional odds $\exp(2q(v_i\cdot M_N-\sigma_i/n))$; taking the
	ratio for a structural bit gives $\exp(c_N|M_N|^2)$. Thus on physical
	time the exact drifts and brackets are
	\begin{align*}
		L^{\rm phys}M_N&=n^{-1}\sum_i v_i(\xi_i-\sigma_i),&
		\Gamma^{\rm phys}(M_N,M_N)&=2n^{-2}\sum_i(1-\sigma_i\xi_i)v_iv_i^{\mathsf T},\\
		L^{\rm phys}h_N&=a_N(m_h-h_N),&
		\Gamma^{\rm phys}(h_N,h_N)&=2a_NN^{-1}(1-h_Nm_h).
	\end{align*}
	The cross bracket vanishes since no event changes both coordinates.
	These are rates for the actual heat baths, including null resamplings
	which contribute zero increments. Detailed balance follows for every
	single-coordinate flip from the same conditional odds. Conditional on
	the spins, the structural bits in the finite Gibbs law are independent
	with mean $m_h$. None of these calculations needs $c_N>0$.
	
	For the tricritical scaling $\epsilon=N^{-1/6}$ use $z=M_N/\epsilon$,
	$u=h_N/\epsilon^2$, $s=|z|^2$ and $k=a_N/\epsilon^2$, with generator
	$L_N=\epsilon^{-4}L^{\rm phys}$. Since $n^{-1}=b\epsilon^6$,
	self-removal in the spin conditional mean costs at most
	$C\epsilon^{-5}/n=C b\epsilon$ in the drift of $z$, uniformly in the
	hidden spin-type coordinate. On $|z|\le R$ its bracket is
	$(2b/n)\sum_i(1-\sigma_i\xi_i)v_iv_i^{\mathsf T}=bI+O_R(\epsilon)$;
	this uses $\langle vv^{\mathsf T}\rangle=I/2$ and bounded $q$, not
	stationary averaging. The spin jump size is $2b\epsilon^5$ or less.
	The structural identities are $L_Nu=-\epsilon^{-2}kd$,
	$\Gamma_{L_N}(u,u)=2k(1-h_Nm_h)$ and $|\Delta u|\le2\epsilon^4$.
	The cubic tensor identity
	$\langle v(v\cdot z)^3\rangle=3sz/8$ and the sixth-moment identity in
	the proof of Theorem~\ref{thm:tricriticaldyn} now give, at $u=H_N$,
	\[
	\epsilon^{-5}\left[\frac{q\epsilon}{2}z
	-\frac{q^3\epsilon^3}{8}sz
	+\frac{2q^5\epsilon^5}{15}\langle v(v\cdot z)^5\rangle
	-\epsilon z\right]=F(z)+O_R(\epsilon^2).
	\]
	Here $q=2+2\epsilon^2s+\epsilon^4(b\gamma+\zeta s/2)+O_R(\epsilon^6)$.
	The derivative in $u$ of the unexpanded expression is
	$\epsilon^{-2}g_N+O_R(1)$ with $g_N=bc_Nz/2$, uniformly on the segment
	between $u$ and $H_N$ (the effective $q$ stays bounded). In particular
	\[
	D_N=\nabla H_N\cdot g_N
	=\frac{bc_N^2}{2}s\operatorname{sech}^2(c_N\epsilon^2s/2)\ge0.
	\]
	On bounded balls $D_N\ge c_Rs$ for large $N$ and $c_R>0$.
	Taylor's formula for $H_N$ with bounded third derivatives, the spin
	bracket and the absence of cross jumps yield
	\[
	L_Nd=-\epsilon^{-2}(k+D_N)d-R_N,
	\quad R_N=\nabla H_N\cdot F+\tfrac b2\Delta H_N+O_R(\epsilon+|d|).
	\]
	For bounded $k$, $\Gamma_{L_N}(d,d)=2(k+D_N)+O_R(\epsilon)$:
	indeed $b|\nabla H_N|^2=2D_N+O_R(\epsilon^2)$ and the structural
	factor differs from one by $O_R(\epsilon^2)$ even without an $u$ bound.
	For unbounded $k$ retain instead the exact structural bracket and the
	bound $C_R+4k$. Multiplying only the spin rates by $\chi$ multiplies
	$D_N$ and the spin terms in this calculation by $\chi$, leaving the
	structural relaxation intact. This supplies the cutoff input without
	assuming convergence of the hidden stable type coordinate.
	
	For the quartic variables $X=N^{1/4}M_N$, $Y=\sqrt N h_N$ on the
	$N^{1/2}$ clock, put $\gamma_N^{\rm q}=\sqrt N(\beta_N-2/b)$.
	This equals $\gamma$ in the quartic window and $\gamma\epsilon$ in
	the tricritical window. Use $q=2+N^{-1/2}b(\gamma_N^{\rm q}+c_NY)$
	in the exact spin formulas. On bounded $(X,Y)$ sets the drift is
	$b(\gamma_N^{\rm q}+c_NY)X/2-|X|^2X+o(1)$ and the bracket is $bI+o(1)$.
	The structural drift and bracket are
	$\theta_N(-Y+c_N|X|^2/2+o(1))$ and $2\theta_N(1+o(1))$,
	where $\theta_N=a_NN^{1/2}$. At the tricritical origin the quartic
	linear detuning is $\gamma N^{-1/6}\to0$. The equality $bc_*^2=4$
	then gives, for $\theta>0$, the generator of the test
	$1+|X|^2+(b/\theta)Y^2$ as
	$4b-2(|X|^2-bc_*Y/2)^2$. This Lyapunov estimate gives finite-time control at equality, where the quartic
	weight cannot be normalized. On the finer initial-layer
	noise scale the variable $X=z/\epsilon$ uses the clock $\epsilon^2 L_N$;
	its drift at bounded $X,u$ is $bc_*u X/2+o(1)$ and its bracket
	$bI+o(1)$, while the $u$ drift is $-kd$ and its bracket is $O(k\epsilon^2)$.
	These computations explain why the origin seed, quartic and radial
	limits cannot be identified by interchanging their clocks.
	
	\begin{lemma}[Residual and reversible increment bounds]
		\label{lem:residual}
		Suppose $k_N$ is bounded. For every fixed $p\ge1$ and $T<\infty$,
		under the preparation contract,
		\[
		\sup_{s\le T}\Ex|d_s|^p\le C_p\epsilon^p,\qquad
		\Ex\sup_{s\le T}|d_s|^2
		=O_T\bigl(\epsilon^2(1+|\log\epsilon|)\bigr).
		\]
		The state paths have compact containment on each fixed horizon. If
		$k_N\to0$, then $\sup_{s\le T}|u_s-u_0|\to0$ in probability.
	\end{lemma}
	\begin{proof}
		First work under $\Pi_N$. The chain is stationary and reversible:
		each single-channel heat bath satisfies detailed balance and multiplying
		its clock by a constant preserves this identity. Conditional on all
		spin carriers, the structural bits are independent, with mean
		$\tanh(c_N|M_N|^2/2)$. The residual is exactly their centered mean
		multiplied by $\epsilon^{-2}$. The exponential Markov inequality for
		sums of independent bounded variables gives
		\[
		\Pi_N(|d|>x)\le 2\exp(-x^2/(2\epsilon^2)),\qquad x\ge0.
		\]
		For example the centered single-bit moment generating function is at
		most $\exp(t^2/2)$, since the second derivative of its log is a
		variance at most one. Integration proves all stated single-time
		moment bounds. The total proposal intensity on the accelerated clock
		is at most $C(\epsilon^{-10}+\epsilon^{-8})$ when $k_N$ is bounded.
		For a set $A$ of fine states the probability of visiting it by time
		$T$ is at most its stationary initial probability plus the expected
		number of jumps into it. Stationary balance bounds the latter by
		$T\Pi_N(A)$ times the maximum total exit rate. Apply this to
		$A=\{|d|>x\}$ and integrate the minimum of one and the resulting
		exponential tail bound for the supremum. This proves the logarithmic
		supremum estimate; no temporal independence of the residual is used.
		
		For the reversible chain we use the forward and backward martingale
		decomposition of Lyons and Zheng~\cite{LyonsZheng1988}.
		On $[0,T]$ let $M^f$ be the forward
		martingale of a real fine-state function $f$, and $\widehat M^f$ its
		martingale for the time-reversed stationary chain, which has the same
		generator. At deterministic times,
		\[
		2(f(X_s)-f(X_0))=M_s^f-(\widehat M_T^f-\widehat M_{T-s}^f).
		\]
		The drift integrals cancel. Reversed paths are taken with the usual
		left-limit convention; the equality on a countable dense set suffices
		for the supremum bound. Doob's inequality and the bracket identity give
		$\Ex\sup_{s\le T}|f(X_s)-f(X_0)|^2\le C T\sup\Gamma(f,f)$.
		For the spin coordinates $z$ the bracket is uniformly bounded globally
		by the jump sizes and the number of spin proposals (as in
		Theorem~\ref{thm:tricriticaldyn}). The initial state observation
		is tight by Theorem~\ref{thm:tricritical}, giving compact
		containment. For $u$ the exact bracket is
		$2k_N(1-h_N\tanh(c_N|M_N|^2/2))\le4k_N$, so its displacement
		supremum vanishes in mean square when $k_N\to0$.
		All nonnegative path expectations under $\mu_N$ are bounded by $C_0$
		times the corresponding stationary expectations, since their conditional
		future laws given the initial fine state coincide. All bounds thus
		transfer to prepared initial laws.
	\end{proof}
	
	\begin{lemma}[Replacement of the residual square]
		\label{lem:replace}
		Let $k_N\to k\in[0,\infty)$. If $k>0$, let $w$ be a smooth
		compactly supported state test; if $k=0$, take its support in the
		punctured plane. Under the preparation contract,
		\[
		\sup_{t\le T}\left|\int_0^t w(z_s)
		(\epsilon^{-2}d_s^2-1)\,ds\right|\longrightarrow0
		\quad\text{in }L^1.
		\]
		The same conclusion holds for tests $w_N$ with common compact support
		in the respective domain, uniformly bounded smooth derivatives through
		order three, and uniform convergence to $w$.
	\end{lemma}
	\begin{proof}
		We give the generator estimates because equilibrium convergence of the
		residual alone does not justify this time replacement. Denote the
		accelerated spin generator by $L_N^s$ and the total generator by $L_N$.
		Let $A_N$ be the spin bracket matrix. The exact self-removal and Taylor
		calculations in Theorem~\ref{thm:tricriticaldyn} give, on bounded
		state sets, uniformly over the hidden fine spin configuration and $u$,
		\begin{align*}
			L_N z &= F(z)+\epsilon^{-2}d g_N(z)+E_N,
			& |E_N|&\le C_R(\epsilon+|d|),\\
			A_N &= bI_2+O_R(\epsilon),
			&|\Delta z|&\le2b\epsilon^5,\\
			L_Nd&=-\epsilon^{-2}(k_N+D_N)d-R_N,
			&R_N&=\nabla H_N\cdot F+(b/2)\Delta H_N
			+O_R(\epsilon+|d|).
		\end{align*}
		The last equality uses $L_Nu=-\lambda_N d$ and Taylor's formula
		for $L_N^sH_N$. The spin bracket of $d$ is
		$\nabla H_N^{\mathsf T}A_N\nabla H_N+O_R(\epsilon^5)$; its structural
		bracket is $2k_N(1-h_N\tanh(c_N|M_N|^2/2))$. The two contributions
		add, because the event types are disjoint. On bounded state sets
		$\nabla H_N=c_Nz\operatorname{sech}^2(c_N\epsilon^2|z|^2/2)$, so
		$b|\nabla H_N|^2=2D_N+O_R(\epsilon^4)$, and $|h_N|\le1$. Hence
		\[
		L_N(d^2)=-2\epsilon^{-2}(k_N+D_N)d^2-2dR_N
		+2(k_N+D_N)+O_R(\epsilon).
		\]
		On the support of the test, $k_N+D_N$ is bounded below by a positive
		constant for large $N$. Set $q_N=w_N/[2(k_N+D_N)]$ there and extend
		by zero away from the support, using the smooth quotient on an open
		neighborhood. Its derivatives are uniformly bounded. The exact jump
		product identity yields
		\begin{align*}
			L_N(d^2q_N)&=w_N(1-\epsilon^{-2}d^2)+e_N,\\
			e_N&=-2q_NdR_N+O_R(\epsilon)+d^2 L_N^s q_N
			+\Gamma(d^2,q_N).
		\end{align*}
		All terms involving $q_N$ are supported in a fixed slightly enlarged
		compact set (allowing jumps into the support). The drift estimate
		implies $|L_N^s q_N|\le C_R(1+\epsilon^{-2}|d|)$ there. In the
		cross bracket only spin events occur, and $\Delta d=-\Delta H_N$;
		thus $|\Gamma(d^2,q_N)|\le C_R(|d|+\epsilon^5)$ by the jump bound
		and the uniform trace bracket. Lemma~\ref{lem:residual} gives
		$\Ex\int_0^T|e_N|\,ds=O_T(\epsilon)$, including the term
		$\epsilon^{-2}\Ex|d|^3=O(\epsilon)$.
		The martingale of $d^2q_N$ has expected bracket $O_T(\epsilon^2)$:
		spin increments are bounded by
		$C_R(|d|+d^2+\epsilon^5)|\Delta z|$, and structural increments by
		$C_R(|d|+\epsilon^4)|\Delta u|$, with $|\Delta u|\le2\epsilon^4$.
		Use the bounded spin and structural brackets and the residual moments.
		The endpoint supremum is $o(1)$ in $L^1$ by the preceding lemma.
		Dynkin's equation and Doob's inequality prove the uniform time
		replacement. The same calculation applies to $w_N$; alternatively the
		uniform error in replacing $w_N$ by $w$ is bounded in expectation by
		$C_T\|w_N-w\|_\infty$, using the single-time second moment.
	\end{proof}
	
	\begin{theorem}[Tricritical mobility across clock scales]
		\label{thm:mobility}
		Assume the tricritical parameter window and prepared initialization
		above, and let $z(0)\Rightarrow Z_0$. Suppose
		$a_N N^{1/3}=k_N\to k$ with $0\le k<\infty$. On the clock $N^{2/3}$,
		the joint pair $(z,u)$ converges in path space on every fixed horizon
		to $(Z,H(Z))$, where $H(z)=c_*|z|^2/2$.
		
		\noindent\textup{(i)}~For $k>0$, $Z$ is the unique nonexplosive diffusion with generator
		\[
		\mathcal L_k f=e^V\operatorname{div}(e^{-V}K_k\nabla f),\qquad
		K_k(z)=\frac b2\left(I_2-\frac{2zz^{\mathsf T}}{k+2|z|^2}\right).
		\]
		Its noise covariance intensity is $A_k=2K_k$. In particular, the
		radial and tangential eigenvalues of $A_k$ at $z\ne0$ are
		\[
		a_k(r)=\frac{bk}{k+2r^2},\qquad b,
		\qquad r=|z|.
		\]
		The drift is $\operatorname{div}K_k-K_k\nabla V$, where divergence
		of a matrix means row divergence (the matrix is symmetric).
		The Gibbs initial law yields the same invariant density proportional to
		$e^{-V}$ as in the fast-clock theorem.
		
		\noindent\textup{(ii)}~For $k=0$, $R=|Z_0|>0$ almost surely and $|Z_s|=R$ for all $s$.
		Conditional on the initial polar coordinates, the angle modulo $2\pi$
		follows the unique circle diffusion
		\[
		d\varphi_s=-\frac2{15}R^4\sin(6\varphi_s)\,ds
		+\frac{\sqrt b}{R}\,dB_s.
		\]
		Here $B$ has independent future increments relative to the initial law.
		The structural limit is constant $c_*R^2/2$. The finite-chain radial limit on the longer clock is treated under the
		hypotheses of Theorem~\ref{thm:globalmicro} and
		Theorem~\ref{thm:globalnoneq} below. Both cases concern the actual
		finite heat-bath dynamics with the specified simultaneous clock scaling.
	\end{theorem}
	\begin{proof}
		\textit{Common argument for (i) and (ii).}~Use the notation in Lemma~\ref{lem:replace}. For a smooth compactly
		supported state test $f$ (away from zero when $k=0$), put
		\[
		G_N=g_N\cdot\nabla f,\qquad Q_N=G_N/(k_N+D_N),\qquad
		f_N=f+dQ_N.
		\]
		Again extend the quotient smoothly by zero away from its support.
		Its derivatives are uniformly bounded on a fixed enlarged compact set
		and converge there to those of $Q=g\cdot\nabla f/(k+D)$. For $k=0$
		take the enlarged support inside the punctured plane and extend $Q$
		by zero across the omitted neighborhood. In contrast to the
		fast-clock proof, $Q_N$ need not tend to zero. Nevertheless $f_N-f$
		tends to zero in supremum in $L^2$ by Lemma~\ref{lem:residual}.
		
		The generator expansion of $f$ and the exact jump product formula give
		\begin{align*}
			L_N f_N={}& F\cdot\nabla f+(b/2)\Delta f-Q_N R_N
			+d L_N^s Q_N+\Gamma(d,Q_N)+e_N^f,\\
			|e_N^f|&\le C_R(\epsilon+|d|).
		\end{align*}
		The amplified term $\epsilon^{-2}dG_N$ has canceled identically.
		For the two remaining fast terms, Taylor's formula gives
		\begin{align*}
			dL_N^s Q_N&=\epsilon^{-2}d^2 g_N\cdot\nabla Q_N
			+O_R(|d|+d^2),\\
			\Gamma(d,Q_N)&=-b\nabla H_N\cdot\nabla Q_N+O_R(\epsilon).
		\end{align*}
		For the latter identity only spin jumps contribute, with
		$\Delta d=-\Delta H_N$. By the replacement lemma, the time integral
		of the first right-hand side differs uniformly in probability (indeed
		in $L^1$) from that of $g_N\cdot\nabla Q_N$ by a vanishing error.
		Since $g=(b/2)\nabla H$, the integrated generator converges to the
		integral of
		\[
		F\cdot(\nabla f-Q\nabla H)+(b/2)\Delta f
		-(b/2)Q\Delta H-g\cdot\nabla Q.
		\]
		This is $\operatorname{div}(K_k\nabla f)-\nabla V\cdot K_k\nabla f$:
		indeed $K_k\nabla f=(b/2)\nabla f-gQ$ and
		$\operatorname{div}g=(b/2)\Delta H$. The replacement of the residual
		square is essential to the divergence term. Simply setting $d=0$
		in the corrected generator would give an incorrect drift.
		
		For an independent check of the mobility, the exact jump bracket of
		$f_N$ has, to leading order in integrated $L^1$, the spin contribution
		$b|\nabla f-Q\nabla H|^2$ and the structural contribution $2kQ^2$.
		Indeed a spin increment is
		$(\nabla f-Q_N\nabla H_N+d\nabla Q_N)\cdot\Delta z$
		plus $O_R((1+|d|)|\Delta z|^2)$; a structural increment is exactly
		$Q_N\Delta u$. The residual moments and the uniform bracket estimates
		control all the omitted terms. Thus the limiting bracket is
		\[
		b|\nabla f|^2-\frac{2(g\cdot\nabla f)^2}{k+D}
		=2\nabla f^{\mathsf T}K_k\nabla f.
		\]
		Polarization yields the cross brackets. Using $bc_*^2=4$ gives the
		matrix in the statement, also for $k=0$ off the origin. The structural
		noise contributes at this intermediate scale despite the vanishing
		unscaled structural residual.
		
		One can check the divergence term in Cartesian coordinates. With
		$s=|z|^2$ and $C=k+2s$, on $C>0$,
		\[
		\operatorname{div} K_k=-b(3k+2s)z/C^2,\qquad
		K_k z=bkz/(2C).
		\]
		Indeed $\sum_j\partial_j(z_i z_j/C)=3z_i/C-4s z_i/C^2$.
		Consequently $\mathcal L_k s=2bk^2/C^2-2bksV_s/C$ and
		$\Gamma_{\mathcal L_k}(s,s)=4bks/C$. At $k=0$ both vanish off zero.
		For $k>0$ division by $k$ gives the radial drift $p'_k-p_kV_s$
		and bracket $2p_k$ with $p_k=2bs/C$. In particular the term $p'_k$
		cannot be dropped near zero even though it vanishes in the limit at
		each fixed $s>0$.
		
		We detail tightness and identification. The martingale of $f_N$ has
		bracket intensity at most $C_R(1+d^2)$, from the same increment bounds
		and bounded $k_N$. Its expected bracket over any interval of length
		$\delta$ starting at a bounded stopping time is bounded by
		$C_R(\delta+\Ex\int_0^{T+1}d^2 ds)$, which tends to zero when first
		$N\to\infty$ and then $\delta\to0$. Its jumps vanish in probability
		by the jump bounds and residual supremum estimate. The integrated
		corrected drift differs uniformly in $L^1$ from the integral of a
		bounded continuous function of $z$. Together with the endpoint
		estimate this proves tightness with continuous limits for these
		state tests by the martingale increment criterion. For $k>0$, take
		cutoff coordinate tests and use the compact containment from
		Lemma~\ref{lem:residual} to conclude tightness of $z$ itself.
		For $k=0$, that lemma also gives $\sup|u_s-u_0|\to0$ in probability;
		using $\sup|d|\to0$, compact containment and the local uniform limit
		$H_N\to H$ gives
		\[
		\sup_{s\le T}\bigl||z_s|^2-|z_0|^2\bigr|\xrightarrow{\Prob}0.
		\]
		The limiting initial state law is dominated by $C_0$ times the
		absolutely continuous limiting Gibbs marginal: pass the original
		measure inequality to the limit against bounded nonnegative
		continuous tests. In particular it gives no mass to zero. With
		arbitrarily high probability the paths therefore stay within an
		annulus bounded away from zero. Annular cutoff coordinate tests and
		compact containment prove tightness also in the slow regime.
		In both cases the pair is tight and $u-H(z)$ tends to zero uniformly
		in probability. For the state-test martingale equations, the
		$L^1$-uniform error just proved, bounded limiting test drift, and
		uniform $L^2$ bounds of the corrected martingales permit passage to
		continuous subsequential limits against bounded continuous functions
		of finitely many earlier state observations. A monotone-class argument
		extends the identities to the natural past. Use rational times first
		and then continuity. For a random positive initial radius in the
		zero-clock case, one may disintegrate these identities on a countable
		dense set of tests on compact annuli before conditioning on the
		radius. This identifies the stated martingale problem
		(on the punctured plane for $k=0$); the argument uses no Markov
		assumption for the finite state observation alone.
		
		\noindent\textit{(i)}~When $k>0$, $K_k$ is smooth and positive definite at every finite
		point. Its positive square root is locally Lipschitz. The resulting
		SDE has local uniqueness and is nonexplosive: writing
		$a=a_k(r)$, the generator on $r^2$ for $r>0$ is
		$2a+ra'-ra\partial_r V$. The sextic term of $V$ is uniformly positive
		in angle and $\partial_r V$ is positive for large $r$, while $a'\le0$
		and $a\le b$. Thus the generator of $1+r^2$ is bounded above by a
		constant times $1+r^2$, also at the origin by smoothness. Stopped
		Dynkin and Gronwall estimates give nonexplosion. \par
		\noindent\textit{(ii)}~When $k=0$, the
		radius is fixed by the preceding path estimate and the generator on
		each positive circle is
		\[
		\frac b{2R^2}(\partial_\varphi^2-V_\varphi\partial_\varphi).
		\]
		Since $V_\varphi=4R^6\sin(6\varphi)/(15b)$, this gives the angle
		SDE in the statement. Its periodic smooth coefficients give a unique
		law for each positive radius and initial angle; conditioning on the
		initial radius yields uniqueness of the mixture martingale problem.
		This proves convergence of every subsequence. \par
		\noindent\textit{Stationarity in both cases.}~With $\Pi_N$
		initialization the finite chains are stationary reversible and the
		state marginals converge to $e^{-V}$ by
		Theorem~\ref{thm:tricritical}. Both properties transfer through
		continuous path convergence. In the slow regime stationarity is a
		mixture of circle stationary laws, not radial ergodicity.
	\end{proof}
	
	Large-drift reduction and averaging provide precedents for eliminating fast
	variables~\cite{Katzenberger1991,FreidlinWentzell1993}. For these microscopic chains the structural
	clock sets the radial noise intensity to $bk/(k+2r^2)$ at positive radius,
	leaving the tangential intensity $b$. At $k=0$ the stated preparation gives a
	random fixed radius on this clock.
	
	\begin{proposition}[Clock recovery from radial variation]
		\label{prop:clockrecovery}
		In the prepared tricritical limits with Gibbs initialization, the
		same state equilibrium law $e^{-V}$ admits all the intermediate,
		slow and fast kinetic laws of Theorems~\ref{thm:mobility}
		and~\ref{thm:tricriticaldyn}. For a retained nonzero state of
		radius $r$, the quadratic-variation intensity of $|Z|^2$ is
		\[
		4br^2\frac{k}{k+2r^2},\qquad 0\le k\le\infty,
		\]
		with the fraction interpreted as one at infinity. The tangential
		state noise has intensity $b$ for every such clock. Thus the
		intermediate parameter is recoverable from the local radial noise
		fraction $q$ by $k=2r^2q/(1-q)$ when $0<q<1$; the cases $q=0,1$
		identify the slow and fast limits. Distinct clock limits are not
		related by a common scalar time multiplication fixing the state
		coordinates. The slow stationary state law is not ergodic.
	\end{proposition}
	\begin{proof}
		Apply the bracket matrix to the gradient $2z$ of $r^2$.
		The tangential eigenvalue, shared with the fast model, forces any
		scalar clock multiplier relating two such generators to be one.
		The radial eigenvalues then agree at a nonzero state only when the
		clock parameter agrees. The stationary path laws also differ. Their common initial marginal has
		strictly positive density at every finite state. On each fixed
		interval the sums of squared increments of $|Z|^2$ on dyadic
		meshes converge in probability to its quadratic variation,
		so its joint law with the initial state is determined by the path law.
		The right derivative at time zero recovers the displayed intensity
		almost surely by continuity at each nonzero initial state. In the slow case its
		radius is invariant along every trajectory and has a nondegenerate
		distribution under $e^{-V}$, so a radius sublevel event of probability
		strictly between zero and one is time-shift invariant. This proves
		failure of ergodicity. This experiment recovers the clock within the declared class, with the state,
		unit normalization and carrier size $b$ fixed.
	\end{proof}
	
	\paragraph{Time resolution of the observation.}
	Proposition~\ref{prop:clockrecovery} takes the population
	limit first and then refines the time mesh of the limiting path.
	Recording every microscopic jump gives a different quantity.
	Put $s_N=|z|^2$ on the $N^{2/3}$ clock. A spin jump $\xi$ changes
	$s_N$ by $2z\cdot\xi+|\xi|^2$, and a structural jump leaves $z$
	unchanged. On $|z|\le R$, Lemma~\ref{lem:replace} gives
	$A_N=bI_2+O_R(\epsilon)$ and $|\xi|\le2b\epsilon^5$. Hence the
	conditional rate of the raw sum of squared jumps is
	\[
	\sum_\xi \operatorname{rate}(\xi)(2z\cdot\xi+|\xi|^2)^2
	=4z^{\mathsf T}A_Nz+O_R(\epsilon^5)
	=4bs_N+O_R(\epsilon).
	\]
	The cross and fourth-order terms are bounded by a constant times
	$\max|\xi|\operatorname{tr} A_N$. At $k=0$ this rate can stay
	positive while the limiting radius is constant. Weak path convergence
	alone therefore gives no estimator based on a simultaneous choice
	of population size and sampling mesh.
	
	\paragraph{Which part of the motion does the equilibrium symmetry fix?}
	For the heat baths considered here, let $f$ be a smooth periodic test
	of the angle and take $r>0$. On any annulus the limiting generators
	of Theorems~\ref{thm:tricriticaldyn} and~\ref{thm:mobility} satisfy
	\[
	\begin{aligned}
		\mathcal L_k f(\varphi)
		&=\frac{b}{2r^2}\left(f''(\varphi)+
		\partial_\varphi\log\rho_{\gamma,\zeta}(r,\varphi)\,f'(\varphi)\right)\\
		&=\frac{b}{2r^2}f''(\varphi)-\frac{2r^4}{15}\sin(6\varphi)f'(\varphi).
	\end{aligned}
	\]
	Indeed the gradient is tangential, where the mobility is $b/2$ for
	every $k$. Taking its weighted divergence gives the first equality
	for $0<k\le\infty$, with $k=\infty$ denoting the fast limit.
	The circle equation gives the same expression at $k=0$. Thus the
	angular drift at a given state is independent of the structural
	clock. The angle alone can still depend on how the radius evolves.
	
	At fixed $r>0$ the radial noise fraction
	$q_k=k/(k+2r^2)$ ranges over $[0,1]$ at this same equilibrium.
	The smallest worst-case error in predicting it from the invariant
	state density alone is $1/2$, by the two endpoints and the constant
	estimate $1/2$. The path supplies the missing quadratic variation.
	
	\begin{proposition}[Sequential radial averaging on annuli]
		\label{prop:radialaverage}
		Consider the intermediate diffusions of Theorem~\ref{thm:mobility}
		with $k>0$, after taking the population limit at each fixed $k$.
		Write $s=|Z|^2$, and use $V(s,\varphi)$ to denote $V$ in these
		polar coordinates. For $0<l<L<\infty$ define
		\[
		W(s)=-\log\int_0^{2\pi}e^{-V(s,\varphi)}\,d\varphi.
		\]
		Assume the initial $s$ laws converge to a law supported in $(l,L)$;
		initial \emph{squared} radii lie in $(l,L)$ and initial angles are arbitrary. On
		the additional clock $t/k$ the squared-radius process, stopped at
		its first exit from $(l,L)$, converges as $k\downarrow0$ to the
		correspondingly stopped diffusion
		\[
		dS_t=-bW'(S_t)\,dt+\sqrt{2b}\,dB_t.
		\]
		Here $k$ tends to zero in the limiting diffusions.
		Theorem~\ref{thm:radialN} treats the simultaneous limit of the finite
		chains.
		No boundary behavior at $s=0$ is specified by this result.
	\end{proposition}
	\begin{proof}
		In the $(s,\varphi)$ coordinates the generator on the clock $1/k$
		is exactly
		\begin{align*}
			\mathscr A_k&=p_k(s)\partial_s^2+
			(p_k'(s)-p_k(s)V_s)\partial_s+k^{-1}\mathscr H_s,\\
			p_k(s)&=\frac{2bs}{k+2s},\qquad
			\mathscr H_s=\frac b{2s}(\partial_\varphi^2
			-V_\varphi\partial_\varphi).
		\end{align*}
		This follows from the divergence form, using the constant polar
		Jacobian $dz=ds\,d\varphi/2$. There are no mixed bracket terms in
		these coordinates. On a positive compact annulus, $p_k\to b$,
		$p_k'\to0$ uniformly. The angular generator at each $s$ has invariant
		law proportional to $e^{-V(s,\varphi)}d\varphi$, and its average of
		$V_s$ is $W'(s)$ by differentiation of the integral.
		
		For the averaging step, on a slightly enlarged annulus
		solve the periodic Poisson equation
		\[
		\mathscr H_s\psi(s,\varphi)=V_s(s,\varphi)-W'(s).
		\]
		The right-hand side has zero conditional mean. Multiplication by
		$(2s/b)e^{-V}$ reduces the equation to a derivative of
		$e^{-V}\partial_\varphi\psi$. Integrate once in $\varphi$, choose the
		integration constant so the resulting derivative has zero unweighted
		integral over the circle, then integrate again and choose the mean
		of $\psi$ to be zero. This constructs a smooth periodic solution
		with bounded derivatives on compact annuli, since all denominators
		are positive integrals of smooth strictly positive functions.
		For test functions of $s$, multiplying $\psi$ by any smooth bounded
		radial derivative preserves the analogous Poisson equation. Applying
		Dynkin's formula to $k\psi$ shows that the time integral of the
		centered angular force tends uniformly to zero in probability:
		the endpoint terms are $O(k)$, the radial generator term is $O(k)$,
		and the martingale bracket is $O(k)$ over a fixed horizon. The
		last bound uses bounded angular derivatives, the angular intensity
		of order $1/k$, and bounded radial coefficients. The averaging argument justifies replacing $V_s$ by $W'$ with the test
		multiplier included, without assuming immediate conditional equilibration.
		
		For a precise stopping argument, one may first smoothly extend the
		coefficients off the enlarged annulus by composing their positive
		$s$ argument with a smooth map from the real line into a compact
		positive interval, equal to the identity near $[l,L]$. For the
		radial drift use the extended $p_k'$ and $V_s$ as coefficient
		functions, with the displayed identity on the annulus; the angular
		operator is extended by the same map. These smooth bounded extensions
		have uniformly positive radial diffusion coefficients for small $k$.
		The Poisson solution and all derivative bounds extend by composition,
		and its centered angular force identity is unchanged. For the
		extended processes, bounded radial drift and brackets give tightness
		with continuous limits, and the Poisson estimate identifies the
		unique scalar limiting diffusion with bounded smooth extended drift
		and constant covariance $2b$. The original and extended processes
		can be coupled until exit by local uniqueness of the SDEs.
		The scalar limit, which has nonzero constant noise and locally bounded
		drift, crosses either boundary immediately on hitting it almost
		surely (equivalently by local absolute continuity to Brownian motion).
		Thus stopping at the first exit from the open interval is a continuous
		path operation at almost every limiting path on finite horizons.
		This transfers convergence to the stopped original processes and
		gives exactly the stated radial law. These estimates are uniform on the stopped annulus and fixed horizons. A global
		boundary law requires control as the lower radius tends to zero.
	\end{proof}
	
	The vanishing radial mobility on the $N^{2/3}$ clock motivates the
	longer time scale studied next, on which the behavior at the origin
	determines the radial boundary condition.
	
	\subsection{Initial layers and global radial limits}\label{sec:radial}
	Slow structural updates can leave the limiting radius fixed on the first clock.
	We return to the finite chains and accelerate time further. The annular limit
	describes motion away from zero. To determine the boundary behavior we must
	also control the initial layer and the time spent near zero.
	
	\subsubsection{Nonequilibrium preparation and the longer radial clock}
	\label{sec:layer}
	Keep the heat baths, normalization and parameter window of
	Sections~\ref{sec:tricriticaldyn}--\ref{sec:clock}. On the
	$N^{2/3}$ clock write $\epsilon=N^{-1/6}$, $k_N=a_NN^{1/3}$, $z=N^{1/6}M_N$,
	$u=N^{1/3}h_N$, $s=|z|^2$, $d=u-H_N(z)$ and $H(z)=c_*s/2$ with $bc_*^2=4$.
	Initial mismatch can move the state by order one in vanishing time.
	
	\begin{theorem}[Initial-layer dynamics and recovery]
		\label{thm:layer}
		\textup{(i)}~Suppose $k_N\to k\in[0,\infty)$ and $(z(0),u(0))\Rightarrow (z_0,u_0)$,
		with no domination by the Gibbs law and no condition on the hidden
		spin-type direction. On each fixed initial-layer horizon $[0,T]$,
		$(z(\epsilon^2\tau),u(\epsilon^2\tau))$ converges in path law to
		$(x(\tau),v(\tau))$, the solution of
		\begin{equation*}
			x'=\tfrac{bc_*}{2}x(v-H(x)),\qquad v'=-k(v-H(x)),
			\qquad (x(0),v(0))=(z_0,u_0).
		\end{equation*}
		Thus the physical initial-layer time is $N^{1/3}\tau$.
		\par
		\noindent\textup{(ii)}~For every initial pair this solution is global and has a limit as
		$\tau\to\infty$. If $k>0$, the limit is $(x_*,H(x_*))$.
		For $s_0=|z_0|^2>0$, write $x_*=\sqrt{s_*/s_0}\,z_0$, where $s_*>0$
		is the unique solution of
		\begin{equation*}
			k\log(s_*/s_0)+2s_*=bc_*u_0.
		\end{equation*}
		If $s_0=0$, then $x_*=0$. For $k=0$, $v=u_0$ throughout the layer.
		When $s_0>0$ the limiting squared radius is
		$s_*=(bc_*u_0/2)_+$, in the initial direction if $s_*>0$;
		when $s_0=0$ the layer has $x\equiv0$.
		If the radius vanishes, this finite-layer limit leaves the subsequent motion
		undetermined.
	\end{theorem}
	\begin{proof}
		\textit{(i)}~On compact sets of the observed pair the finite spin coefficients of
		Theorem~\ref{thm:tricriticaldyn} give
		$\epsilon^2 L_N z=d g_N(z)+O(\epsilon^2(1+|d|))$,
		where $g_N=bc_Nz/2$. Also $\epsilon^2L_Nu=-k_Nd$ exactly.
		Both coordinate brackets on the layer clock are bounded by
		$C\epsilon^2(1+k_N)$, and jumps tend to zero. The drift converges
		locally uniformly to the displayed locally Lipschitz vector field.
		Stopping in compact sets, the martingale decomposition, Doob's
		inequality and Gronwall's inequality give uniform approximation by
		the corresponding limiting ordinary differential equation with the
		same initial pair. Weak convergence of initial pairs transfers to
		path convergence by continuous dependence. Localization can be removed
		once global boundedness on finite horizons is established below:
		for bounded initial pairs the deterministic paths stay in a common
		compact set, and the stopped estimates then make premature exits
		unlikely. Tightness permits removal of the initial bound. The
		coefficient estimates used here are uniform in the fine spin state.
		
		\noindent\textit{(ii)}~For a positive initial radius the angle is constant. The equations
		for $s=|x|^2$ and the residual $e=v-H(x)$ are
		\begin{equation*}
			s'=bc_*se,\qquad e'=-(k+2s)e.
		\end{equation*}
		Hence $e$ preserves its sign and $s$ is monotone. If $k>0$, the
		first integral $k\log s+bc_*v$ is constant. The sign of $s'$
		is the sign of $bc_*e$, not necessarily the sign of $e$:
		$s$ is nondecreasing when $bc_*e\ge0$ and nonincreasing when
		$bc_*e\le0$. This distinction is necessary because $c_*$ can be
		negative. In fact $e(\tau)=e(0)\exp(-k\tau-2\int_0^\tau s(v)\,dv)$,
		so its absolute value is nonincreasing. The invariant gives the autonomous scalar equation
		\[
		s'=s\{bc_*u_0-k\log(s/s_0)-2s\}.
		\]
		The expression in braces is strictly decreasing on $(0,\infty)$,
		with limits $+\infty$ and $-\infty$. It has exactly one zero, and the
		solution stays between its starting value and that zero and converges
		to the zero. In particular $v$ is bounded and $e\to0$. For $s_0=0$,
		$x$ is identically zero and $v=u_0e^{-k\tau}$.
		If $k=0$ the scalar equation is $s'=s(bc_*u_0-2s)$, giving the
		stated logistic or decaying solution, including the constant-zero
		solution. These bounds also give uniform boundedness on compact sets
		of initial pairs (for bounded $k$, the sign of $e$ and the equation for
		$v$ bound $s$ by the larger of $s_0$ and $(bc_*u_0/2)_+$).
		This completes the finite-horizon layer proof.
	\end{proof}
	
	For $k>0$, $s_*\exp(2s_*/k)=s_0\exp(bc_*u_0/k)$ determines $s_*$
	continuously down to zero by monotonicity. Only compatible pairs avoid joint
	motion. For $k=0$ and $s_0>0$, an architecture of compatible sign selects
	the new radius independently of $s_0$.
	
	\begin{lemma}[Error of the second residual corrector]
		\label{lem:second}
		Use $D_N=\nabla H_N\cdot g_N$, and let $C_N=k_N+D_N$. On any fixed
		compact state region with a common positive lower bound on $C_N$,
		let $f$ be a smooth state test with bounded derivatives through order
		five on a neighborhood of that region. Define
		\begin{equation*}
			Q_N=\frac{g_N\cdot\nabla f}{C_N},\qquad
			T_N=\frac{g_N\cdot\nabla Q_N}{2C_N},\qquad
			\widehat f_N=f+dQ_N+d^2T_N.
		\end{equation*}
		The formulas may be extended by cutoff outside the region. If $k_N$
		is bounded, the exact fine generator and bracket satisfy there
		\begin{align*}
			L_N\widehat f_N &=\mathcal L_{k_N}f+e_N^f,\\
			|e_N^f|&\le C(\epsilon+|d|+d^2+\epsilon^{-2}|d|^3),\\
			\left|\Gamma_N(\widehat f_N,\widehat f_N)
			-2\nabla f^{\mathsf T}K_{k_N}\nabla f\right|
			&\le C(\epsilon+|d|+|d|^4).
		\end{align*}
		Here $\mathcal L_k$ and $K_k$ are those in
		Theorem~\ref{thm:mobility}, including their expressions away from
		zero at $k=0$. All constants are uniform for such regions and bounded
		families of tests with the stated derivative bounds. The estimates do
		not require stationarity. The correction itself is bounded by
		$C(|d|+d^2)$.
	\end{lemma}
	\begin{proof}
		On a slightly enlarged region use the uniform spin and residual
		coefficients in Lemma~\ref{lem:replace}. The calculation in
		Theorem~\ref{thm:mobility}, before its time replacement, gives
		\begin{align*}
			L_N(f+dQ_N)={}&F\cdot(\nabla f-Q_N\nabla H_N)+(b/2)\Delta f\\
			&-(b/2)Q_N\Delta H_N-b\nabla H_N\cdot\nabla Q_N\\
			&+\epsilon^{-2}d^2g_N\cdot\nabla Q_N+O(\epsilon+|d|+d^2).
		\end{align*}
		The exact jump product identity and $L_N(d^2)$ from that lemma give
		\[
		L_N(d^2T_N)=(g_N\cdot\nabla Q_N)(1-\epsilon^{-2}d^2)
		+O(\epsilon+|d|+d^2+\epsilon^{-2}|d|^3).
		\]
		Indeed $|L_N^sT_N|\le C(1+\epsilon^{-2}|d|)$,
		$|\Gamma_N(d^2,T_N)|\le C(|d|+\epsilon^5)$, and the additional
		term $dR_N$ is $O(|d|+d^2)$. The derivatives of the rational
		coefficients are bounded by the positive denominator hypothesis.
		Adding the displays cancels the entire scaled residual square.
		On the compact region $g_N-g=O(\epsilon^2)$,
		$H_N-H=O(\epsilon^2)$ with the required derivatives, since
		$bc_N^2=4+\zeta\epsilon^2$. Using $g=(b/2)\nabla H$ and
		$F=-b\nabla V/2$ identifies the remaining drift with
		$\mathcal L_{k_N}f$ to $O(\epsilon^2)$ uniformly, without replacing
		$k_N$ by its limit.
		
		For the bracket, a spin increment of $\widehat f_N$ has linear part
		\[
		(\nabla f-Q_N\nabla H_N+d\nabla Q_N
		-2dT_N\nabla H_N+d^2\nabla T_N)\cdot\Delta z,
		\]
		and remainder bounded by $C(1+d^2)|\Delta z|^2$. A structural increment
		is $(Q_N+2dT_N)\Delta u+T_N(\Delta u)^2$. Use the exact spin bracket
		$A_N=bI+O(\epsilon)$, structural bracket
		$2k_N(1-h_N\tanh(c_N|M_N|^2/2))$, and maximal jump sizes
		$2b\epsilon^5,2\epsilon^4$. The leading sum is
		$b|\nabla f-Q\nabla H|^2+2k_N Q^2$, with
		$Q=g\cdot\nabla f/(k_N+2|z|^2)$, which equals
		$2\nabla f^{\mathsf T}K_{k_N}\nabla f$. All remaining terms are
		bounded by $C(\epsilon+|d|+|d|^4)$ using $k_N=O(1)$;
		intermediate powers are bounded by $|d|+|d|^4$. This proves the
		claimed local identities and the correction bound. The test
		extensions may be chosen on a slightly larger region to account for
		jumps across its boundary.
	\end{proof}
	
	\begin{theorem}[Post-layer limit without Gibbs domination]
		\label{thm:postlayer}
		Suppose $k_N\to k\in[0,\infty)$ and the initial observed pair converges
		weakly to $(z_0,u_0)$. For $k>0$ let $x_*$ be the layer projection of
		Theorem~\ref{thm:layer}. For $k=0$ assume
		$|z_0|>0$ and $bc_*u_0>0$ almost surely, and use that theorem's
		positive-radius projection. There exist deterministic delays
		$t_N\to0$ on the $N^{2/3}$ observation clock such that the
		shifted pair $(z(t_N+\cdot),u(t_N+\cdot))$ converges on every fixed
		horizon to $(Z,H(Z))$. For $k>0$ the generator is $\mathcal L_k$ of
		Theorem~\ref{thm:mobility} with initial law $x_*$; for $k=0$
		the same theorem's circle diffusion holds with initial point $x_*$.
		The unshifted paths have these limits on every fixed interval
		$[\delta,T]$, $0<\delta<T$. If initially $u_0=H(z_0)$ almost surely
		(with $|z_0|>0$ at zero clock), no delay is needed. The conclusion
		allows deterministic fine initial configurations satisfying the
		stated observation convergence. It makes no slow-clock assertion
		for the zero-radius layer limits of Theorem~\ref{thm:layer}.
	\end{theorem}
	\begin{proof}
		First take a diagonal sequence of layer horizons $j\to\infty$ through
		positive integers. For each fixed $j$ the finite-layer result gives
		convergence in law at time $j\epsilon^2$. The limiting layer has
		$(x(j),v(j))\to(x_*,H(x_*))$ almost surely under the stated conditions.
		Choose increasing population cutoffs so the bounded Lipschitz
		metric error for the $j$th endpoint is at most $1/j$ and
		$j\epsilon^2\le 1/j$ beyond its cutoff. This yields delays tending to
		zero with shifted initial observation converging to the projected
		pair. Within each cutoff interval use $t_N=j\epsilon^2$; no
		monotonicity of this sequence is needed.
		By the deterministic-time Markov property the shifted full fine
		chain has its original generator and this new initial law. It
		therefore suffices to prove the kinetic convergence when $z(0)$
		is tight with a weak limit and $d(0)\to0$ in probability.
		
		We supply the needed nonequilibrium replacement estimates. Stop on
		leaving a bounded state region, on an annulus if $k=0$, and also on
		first reaching $|d|\ge1$. Restrict initially to compact state sets
		in its interior and $|d(0)|\le1/2$ (remove the restriction by tightness
		and the assumed residual convergence). Write $\tau$ for the stopping
		time. On the enlarged region $k_N+D_N$ has a common positive lower
		bound, and the exact residual drift is
		$L_Nd=-\epsilon^{-2}(k_N+D_N)d-R_N$,
		$|R_N|\le C(1+|d|)$. Its bracket is bounded and its jumps have size at
		most $C\epsilon^4$. For $p=1,3/2,2$, Taylor expansion of $|d|^{2p}$ at
		these jumps gives, for all sufficiently large $N$,
		\[
		L_N |d|^{2p}\le -c_p\epsilon^{-2}|d|^{2p}+C_p\epsilon^{2p-2}.
		\]
		To verify this, the linear term contributes the displayed negative
		term and $O(|d|^{2p-1}(1+|d|))$; all higher jump terms are bounded by
		$C_p(|d|^{2p-2}+\epsilon^{8p-8})$ times the bounded bracket.
		Young's inequality absorbs these terms into the negative term with
		remainder $C_p\epsilon^{2p-2}$ (for $p=1$ the bracket remainder is
		bounded). For $p=3/2$ the function $|d|^3$ is twice continuously
		differentiable and the Taylor remainder has the same bound, since
		its second derivative is $6|d|$. Dynkin's formula up to $T\wedge\tau$ implies
		\begin{equation*}
			\Ex\int_0^{T\wedge\tau}\epsilon^{-2}|d|^{2p}dt
			\le C_p(\Ex |d(0)|^{2p}+T\epsilon^{2p-2}).
		\end{equation*}
		Stopping also at a residual level $0<\eta<1$, and dropping the
		negative term for $p=2$, bounds the probability of reaching that
		level before the spatial exit and time $T$ by
		$\eta^{-4}(\Ex |d(0)|^4+C T\epsilon^2)$, including a level crossing
		at the exit. In particular the stopped residual supremum tends to
		zero in probability and in $L^2$ by its bounded overshoot; the
		residual stop itself is asymptotically unnecessary. The integrated
		second moment divided by $\epsilon^2$ stays bounded, and the
		corresponding fourth moment tends to zero. Cauchy--Schwarz yields
		\[
		\Ex\int_0^{T\wedge\tau}\epsilon^{-2}|d|^3dt\longrightarrow0.
		\]
		These estimates use only the initial small residual, not a
		stationary distribution or an initial equilibrium-scale moment rate.
		They also hold for any finite deterministic horizon, with the
		displayed linear dependence on that horizon; the constants come from
		the local generator inequality, not from stationarity.
		
		Apply Lemma~\ref{lem:second} to cutoff state tests. The integrated
		error is $o(1)$ in $L^1$, their correction is uniformly $o(1)$ in
		probability, and the stopped martingale brackets are bounded and
		converge to the integrals of the stated mobility, by the same
		lemma. Jumps vanish. Cutoff coordinate tests give continuous-limit
		tightness by the martingale increment criterion, and we retain the stopped clock $A_N(t)=t\wedge\tau$
		along each convergent subsequence. Its limit has the form
		$A(t)=t\wedge\tau_*$ since the possible truncated times lie in
		$[0,T]$. Test martingale increments against bounded continuous
		functions of earlier values of the stopped state and clock.
		The bounded continuous limiting drift integrates against $dA_N$
		with convergence by step approximation. The integrated error
		bounds and bounded endpoint corrections tending to zero allow
		passage to the limiting martingale identities. Thus the limit
		solves the $\mathcal L_k$ problem up to $\tau_*$ in the joint
		filtration. This is a stopping time in its right-continuous
		augmentation since $\{\tau_*<t\}=\{A(t)<t\}$ for $t\le T$.
		An exit before $T$ has endpoint on the spatial boundary by vanishing
		jumps and the negligible probability of a residual stop. For $k>0$
		the diffusion is locally uniformly elliptic. At the boundary of a
		positive-radius ball its radial noise is nonzero, so it crosses the
		boundary immediately on hitting it, by the one-dimensional martingale
		time change (bounded drift and a bracket bounded above and below near
		the boundary). To apply this crossing property, continue the limiting path
		from $\tau_*$ by the unique diffusion driven by fresh Brownian
		increments. Conditioning at $\tau_*$ and adding the martingale
		identities on the two intervals yields the full martingale problem.
		A hit strictly before $\tau_*$ would now contradict confinement
		of the continued path to the closed ball up to $\tau_*$. Hence
		$\tau_*$ is the first boundary hit truncated at $T$.
		Nonexplosion proved in Theorem~\ref{thm:mobility} makes the
		probability of these exits arbitrarily small as the radius grows.
		For $k=0$ the annular limit has exactly constant radius. An initial
		radius strictly inside the annulus cannot hit its boundary, so the
		localization is removed by exhausting the positive radii. Restriction
		to compact continuity sets of the initial law and removal of that
		restriction handle arbitrary tight initial pairs as above. In both
		cases uniqueness of the limiting martingale problem gives convergence,
		and the small residual supremum and $H_N\to H$ give joint convergence
		of the architectural coordinate. The shifted finite-time results
		imply the unshifted results away from zero by continuity of the
		limiting paths and $t_N\to0$. If the initial residual already tends
		to zero, the proof applies with $t_N=0$.
	\end{proof}
	
	\begin{corollary}[Initial layers obstruct time-zero convergence]
		\label{cor:initial-recovery}
		\textup{(i)}~Fix $k>0$ and $z_0\ne0$, and put $s_0=|z_0|^2$. In
		Definition~\ref{def:recovery} take the realization classes to be
		the initial scaled architectures $u_0\in\mathbb R$ and the retained
		datum to be the projected squared radius $s_*$ of
		Theorem~\ref{thm:layer}\textup{(ii)}. Every $s_*>0$ is realizable,
		and its recovery fiber is the singleton
		\[
		u_0=\frac{k\log(s_*/s_0)+2s_*}{bc_*}.
		\]
		Thus $s_*$ determines $u_0$ in the sense of
		Definition~\ref{def:determination}, and this class has no
		$u_0$-separation witness for $s_*$. Here $c_*\ne0$ because
		$bc_*^2=4$.
		\par
		\noindent\textup{(ii)}~The state trajectories with mismatched
		deterministic initial pairs $z_0\ne0$, $u_0\ne H(z_0)$ are not tight
		in the ordinary Skorohod $J_1$ topology on intervals including time
		zero, for any finite clock limit $k$ covered by
		Theorem~\ref{thm:layer}. Their finite-layer displacements remain
		nonzero over vanishing observation intervals. This obstruction is
		relative to the retained normalization and initial clock; it does
		not rule out the shifted limit.
	\end{corollary}
	\begin{proof}
		\textit{(i)}~The map $s\mapsto k\log(s/s_0)+2s$ is a strictly
		increasing bijection of $(0,\infty)$ onto $\mathbb R$, and
		$u_0\mapsto bc_*u_0$ is a bijection of $\mathbb R$. By
		Theorem~\ref{thm:layer}\textup{(ii)} this gives realizability of
		every $s_*>0$, the singleton fibers and the recovery equation.
		\par
		\noindent\textit{(ii)}~If $u_0\ne H(z_0)$ and $z_0\ne0$,
		the initial-layer derivative $bc_*z_0(u_0-H(z_0))/2$ is nonzero.
		At some fixed small layer time $\tau>0$ its deterministic displacement
		is nonzero. Finite-layer convergence implies a displacement bounded
		away from zero in probability at time $\epsilon^2\tau\to0$.
		Tightness in $D([0,T])$ with the $J_1$ topology requires the modulus of
		right continuity at zero to vanish in probability uniformly as the
		interval shrinks, since compact sets of c\`adl\`ag paths have this
		property. This contradiction proves the claim.
	\end{proof}
	
	\begin{theorem}[Microscopic radial averaging on annuli]
		\label{thm:radialN}
		Assume the same tricritical window and
		\begin{equation*}
			k_N>0,\qquad k_N\to0,\qquad \epsilon/k_N\to0.
		\end{equation*}
		Fix $0<l<L<\infty$ and suppose the initial squared radii lie in
		$(l,L)$ and converge weakly to a law supported in that open interval,
		and $d(0)=u(0)-H_N(z(0))\to0$ in probability. No Gibbs domination or
		stationary initialization is required. On the physical clock
		$N^{2/3}/k_N=N^{1/3}/a_N$, the observed
		squared-radius processes, stopped at first exit from $(l,L)$,
		converge in path law to the correspondingly stopped scalar diffusion
		\begin{equation*}
			dS_t=-bW'(S_t)dt+\sqrt{2b}\,dB_t,\qquad
			W(s)=-\log\int_0^{2\pi}e^{-V(s,\varphi)}d\varphi.
		\end{equation*}
		The initial law is the declared limiting squared-radius law. The
		conditions are sufficient, not necessary. In particular the theorem
		covers physical structural clocks $a_N=N^{-1/3-\alpha}$ with
		$0<\alpha<1/6$. It takes the two microscopic scaling limits
		simultaneously, in contrast to Proposition~\ref{prop:radialaverage}.
		It does not describe the boundary at zero. For mismatched tight initial
		pairs on the positive-radius slow branch of
		Theorem~\ref{thm:postlayer}, the same result holds after its
		vanishing delay, provided the projected squared-radius law is supported
		in $(l,L)$. The exit time in this case is measured from the shifted
		initial state.
	\end{theorem}
	\begin{proof}
		Work on the clock $1/k_N$ relative to the tricritical clock, whose
		generator is $L_N/k_N$. Write $S_N=|z|^2$ on this new clock and
		$\tau_N$ for its annular exit, temporarily also stopped when $|d|$
		first reaches one. By restricting to the initial event $|d(0)|\le1/2$
		we may assume bounded residuals with $\Ex |d(0)|^p\to0$ for every
		fixed $p>0$; the discarded probability tends to zero. The residual
		inequality in the proof of Theorem~\ref{thm:postlayer} applies
		on this annulus on the original tricritical clock, for arbitrary
		horizon $T/k_N$. After the change of variables its precise integrated
		bounds are, for $p=2,3,4$,
		\begin{equation*}
			\Ex\int_0^{T\wedge\tau_N}\frac{|d|^p}{k_N\epsilon^2}\,dt
			\le C_p\bigl(\Ex |d(0)|^p+T\epsilon^{p-2}/k_N\bigr).
		\end{equation*}
		The same level-stopping estimate for $|d|^4$ gives probability at
		most $\eta^{-4}(\Ex |d(0)|^4+C T\epsilon^2/k_N)$ of reaching any
		fixed residual level $\eta\in(0,1)$ before spatial exit and time $T$.
		This tends to zero, so the stopped residual supremum vanishes in
		probability and the extra residual stop may be removed. All these
		bounds have been obtained from local generator dissipation; there
		is no need for an estimate of stationary occupation probabilities
		or a rate of equilibration of the full fine chain.
		
		For a fixed smooth test $f$ on an enlarged annulus, choose the
		second corrected test of Lemma~\ref{lem:second}. Its endpoint
		corrections vanish uniformly in probability. The displayed bounds
		for $p=2,4$ control the time integrals of $d^2,d^4$ divided by $k_N$;
		Cauchy--Schwarz gives
		\[
		\Ex\int_0^{T\wedge\tau_N}|d|/k_N\,dt
		\le C_T\epsilon(k_N^{-1/2}+k_N^{-1}).
		\]
		The bound for $p=3$ directly controls the amplified cubic residual,
		including the contribution of the possibly nonequilibrium initial
		residual. Thus the lemma yields
		\begin{align*}
			\Ex\int_0^{T\wedge\tau_N}|e_N^f|/k_N\,dt
			&\le C_T(\epsilon/k_N+\Ex|d(0)|^3),\\
			\Ex\int_0^{T\wedge\tau_N}\left|
			\Gamma_N(\widehat f_N,\widehat f_N)
			-2\nabla f^{\mathsf T}K_{k_N}\nabla f\right|/k_N\,dt
			&\le C_T\epsilon/k_N.
		\end{align*}
		Both vanish on the longer clock, including for random stopping
		intervals. Retaining the second corrector in the test gives the quantitative control
		needed on the longer clock. The estimates are based on prelimit fine generators and do
		not use convergence at fixed positive $k$.
		
		\noindent\textit{Radial tests.}~For a radial test $f(z)=j(s)$, use the exact polar expression of
		Proposition~\ref{prop:radialaverage}. On the annulus the corrected
		longer-clock drift and bracket are, up to the integrated errors,
		\begin{align*}
			p_{k_N}j''+(p_{k_N}'-p_{k_N}V_s)j',\\
			2p_{k_N}(j')^2,\qquad p_k(s)=2bs/(k+2s).
		\end{align*}
		Both are bounded uniformly there. In particular $p_{k_N}\to b$ and
		$p'_{k_N}\to0$ uniformly. For $j(s)=s$ with a cutoff extension,
		the corrected martingale decomposition has bounded integrated drift,
		martingale bracket bounded on short stopping intervals up to a
		vanishing integrated error, and vanishing jumps in probability.
		The last assertion follows from the polynomial correction formula,
		vanishing residual supremum, and microscopic jump bounds. The
		martingale increment criterion therefore gives tightness of stopped
		$S_N$ with continuous subsequential limits.
		
		\noindent\textit{Angular averaging.}~It remains to remove the angular dependence of the radial drift.
		On a slightly enlarged positive annulus solve the periodic Poisson
		problem
		\begin{equation*}
			\mathscr H_s\psi=(V_s-W')j',\qquad
			\mathscr H_s=\frac b{2s}(\partial_\varphi^2
			-V_\varphi\partial_\varphi).
		\end{equation*}
		The solution construction in Proposition~\ref{prop:radialaverage}
		is smooth with uniformly bounded derivatives of every required order:
		the forcing has zero invariant angular mean, and integration of the
		one-dimensional divergence equation gives the periodic solution.
		Extend the test smoothly outside the enlarged annulus. Use its
		second corrected test $\widehat\psi_N$ multiplied by $k_N$ in the
		longer-clock Dynkin formula. The drift of that test is
		$\mathcal L_{k_N}\psi+e_N^\psi$; in polar coordinates it equals
		$\mathscr H_s\psi+O(k_N)+e_N^\psi$ on the annulus.
		The error integral tends to zero in $L^1$, by the same integrated error bounds (which are stronger than
		needed here). The endpoint terms are $o(1)$,
		and the expected bracket of the multiplied test is $O_T(k_N)$:
		its bracket is $k_N\Gamma_N(\widehat\psi_N,\widehat\psi_N)$, and the
		latter unscaled bracket has bounded mean by the local estimate.
		Doob's inequality thus proves uniformly on $[0,T]$
		\[
		\int_0^{t\wedge\tau_N}(V_s-W')j'(S_N)\,dv
		\longrightarrow0\quad\text{in probability and in }L^1,
		\]
		where the radial multiplier means $j'(S_N(v))$ and both potential
		derivatives are evaluated at the current polar coordinates.
		This is an actual prelimit angular averaging estimate.
		
		\noindent\textit{Exit times.}~For the passage with exit times, retain the stopped clock path
		$A_N(t)=t\wedge\tau_N$ as an additional coordinate. Its increments are
		bounded by the time increments. Test the stopped martingale identities
		against functions of the past of \emph{both} coordinates, never the
		future exit time. On a joint convergent subsequence with continuous
		limits, the integrals against $dA_N$ converge for bounded continuous
		state integrands by uniform approximation by step functions. The limit
		clock has the form $A(t)=t\wedge\tau$, and $\{\tau<t\}=\{A(t)<t\}$.
		Thus $\tau$ is a stopping time in the right-continuous joint filtration.
		The same justification applies to the localized martingale problem
		in Theorem~\ref{thm:postlayer}.
		
		The limiting stopped radial martingale equations now have drift
		$b j''-b W'j'$ and bracket $2b(j')^2$. Pass along joint subsequences
		of the continuous-limit stopped paths and their exit times truncated
		at a fixed horizon. The martingale equations up to the limiting
		exit time follow from the integrated $L^1$ errors and uniform
		martingale second moment bounds. The limiting path lies in $[l,L]$
		up to that time and has endpoint on its boundary if the exit time
		is strictly before the horizon, by the microscopic jump bound. The
		scalar equation has constant nonzero noise and smooth local drift.
		Extend its drift smoothly with compact support beyond the interval
		and continue the limit from $\tau$ with this equation and independent
		Brownian increments, as in Theorem~\ref{thm:postlayer}. The continued
		path has the unique extended diffusion law. It crosses either
		boundary immediately upon first hitting it by local absolute
		continuity with respect to Brownian motion. Thus the limiting exit time must be its
		first hit, since a hit strictly before that time would contradict
		confinement to $[l,L]$. This identifies the stopped limit uniquely
		and transfers convergence of every subsequence. The estimates apply directly to the finite chains and use no stationary mixing
		rate. For the delayed version,
		apply the deterministic layer-horizon diagonal selection of
		Theorem~\ref{thm:postlayer}; the new initial residual tends to
		zero and the squared-radius law tends to the stated projection. The
		probability of starting outside the annulus tends to zero, by its
		open-interval support; discard those starts and use the Markov property
		at the deterministic delay. This completes the simultaneous
		nonequilibrium annular result.
	\end{proof}
	
	\begin{proposition}[Boundary ambiguity of the annular limit]
		\label{prop:radialboundary}
		Define $I_0(x)=(2\pi)^{-1}\int_0^{2\pi}e^{x\cos\theta}d\theta$.
		The effective potential in Theorem~\ref{thm:radialN} has the
		explicit expression
		\begin{align*}
			W(s)={}&-\log(2\pi)-\gamma s/2-\zeta s^2/(8b)
			+25s^3/(45b)\\
			&-\log I_0(2s^3/(45b)),\qquad s\ge0.
		\end{align*}
		In particular $W'(0)=-\gamma/2$, and the scalar interior diffusion
		has a regular accessible boundary at zero: for $0<s<L$, its
		probability of hitting zero before $L$ is
		\[
		\frac{\int_s^L e^{W(v)}dv}{\int_0^L e^{W(v)}dv}>0.
		\]
		There is a conservative reflecting extension at zero, with zero
		probability flux there and invariant density proportional to
		$e^{-W(s)}ds$ on $[0,\infty)$. Determining which extension the microscopic chains select requires estimates at
		zero.
	\end{proposition}
	\begin{proof}
		Insert the polar sextic expression of Theorem~\ref{thm:tricritical}
		into the angular integral; periodicity and substitution $6\varphi$
		give the displayed $I_0$ formula. Its logarithm is smooth at zero.
		Differentiation under the integral gives
		$|I_0'(x)|\le I_0(x)$, and $1\le I_0(x)\le e^{|x|}$ for real $x$.
		Consequently $W(s)\ge 23s^3/(45b)-\gamma s/2-\zeta s^2/(8b)-\log(2\pi)$,
		and $W'(s)$ is positive for large $s$. On a finite interval containing
		zero the drift is smooth bounded and the noise intensity is $2b>0$.
		The scale function $\int_0^s e^{W(v)}dv$ has zero interior generator,
		so stopped Dynkin gives the displayed exit probability (exit occurs
		almost surely by bounded drift and nondegenerate noise on a compact
		interval). Scale and speed densities $e^W$ and $b^{-1}e^{-W}$ are
		bounded above and below near zero, the regular-boundary criterion.
		Alternatively, local extension to an open interval around zero
		establishes accessibility directly. The reflected SDE on the half-line
		with drift $-bW'$ and constant noise exists uniquely by localization
		of the one-dimensional Skorohod reflection map~\cite{Kruk2007} and locally
		Lipschitz coefficients. Its quadratic Lyapunov function $1+s^2$
		has bounded-above generator by a constant times itself, with zero
		reflection term at zero; hence no explosion. Its generator on
		Neumann tests is $\mathscr A=b e^W\partial_s(e^{-W}\partial_s)$.
		The flux of $m=e^{-W}$ vanishes since $m'=-W'm$.
		
		To verify reversibility for the transition operators, fix
		$\alpha>0$ and bounded continuous $f$. On $[0,R]$ solve
		$(\alpha-\mathscr A)v_R=f$ with $v_R'(0)=v_R'(R)=0$.
		The maximum principle gives $\|v_R\|_\infty\le\|f\|_\infty/\alpha$,
		including endpoint extrema by the Neumann conditions. Uniqueness
		for the homogeneous problem thus gives existence by linear ODE
		theory with two boundary conditions. Integration by parts shows
		that $f\mapsto v_R$ is symmetric in $L^2(m\,ds)$ on $[0,R]$.
		For $x<R$, discounted It\^o up to the first hit of $R$ identifies
		$v_R(x)$ with the expected discounted integral of $f$ up to that
		time plus the discounted terminal value $v_R(R)$. As $R\to\infty$,
		nonexplosion and the uniform bound give
		\[
		v_R(x)\longrightarrow
		\int_0^\infty e^{-\alpha t}\Ex_x f(S_t)\,dt.
		\]
		Since $m$ is integrable, dominated convergence gives symmetry
		of this limiting resolvent. Uniqueness of Laplace transforms and
		path continuity then give symmetry of the transition operators
		on bounded continuous tests for every $t$. Taking one test equal
		to one gives invariance after normalizing $m$, and symmetry gives
		reversibility. Absorption or other boundary
		contracts would instead require separate choices. Nothing in the
		annular convergence identifies the microscopic boundary extension.
	\end{proof}
	
	\subsubsection{Global radial limits and boundary selection}
	\label{sec:globalradial}
	The annular result of Theorem~\ref{thm:radialN} uses $\epsilon/k_N\to0$
	without Gibbs domination. To select reflection at zero we strengthen
	preparation and weaken the clock restriction. The sequential limit needs no
	Gibbs preparation. Retain the tricritical window, potential $V$ and notation
	of Sections~\ref{sec:clock}--\ref{sec:layer}. For simultaneous
	limits take $k_N>0$ and $\mathscr G_N=L_N/k_N$ on the $N^{2/3}/k_N$ clock.
	
	\begin{lemma}[Criterion for radial reflection]
		\label{lem:recognition}
		Let $S$ be a continuous nonnegative process, finite on compact time
		intervals, with $\int_0^T\one_{\{S_t=0\}}dt=0$ almost surely for each
		$T<\infty$. Suppose its martingale equations hold for all smooth
		bounded tests $j$ constant on a neighborhood of zero and constant
		outside a compact interval (the two constants may differ), with
		interior operator
		\[
		\mathscr A j=bj''-bW'j',\qquad b>0,
		\]
		where $W$ is the potential in Proposition~\ref{prop:radialboundary}.
		Then $S$ has the law of the unique nonexplosive reflecting diffusion
		\[
		dS_t=-bW'(S_t)dt+\sqrt{2b}\,dB_t+dL_t,\quad S_t\ge0,
		\qquad \int_0^T\one_{\{S_t>0\}}dL_t=0.
		\]
		Here $L$ is continuous, nondecreasing with $L_0=0$, and $B$ is a
		standard Brownian motion relative to the limiting filtration. In
		particular the limit is specified by its initial law.
	\end{lemma}
	\begin{proof}
		First consider a smooth bounded $j$ with $j'(0)=0$ and compactly
		supported derivative. Choose a smooth nondecreasing function $\chi$
		with $0\le\chi\le1$, zero near zero and one for arguments at least one.
		Replace $j'$ by $\chi(s/\delta)j'(s)$ and integrate from $j(0)$ to
		obtain a permitted test $j_\delta$. These tests converge uniformly to
		$j$, and their second derivatives are uniformly bounded since
		$|j'(s)|\le C s$ near zero. Their generators converge pointwise for
		$s>0$ and are uniformly bounded, so the zero occupation hypothesis
		and bounded convergence give the martingale equations for $j$.
		For such tests, applying the equations also to their products gives
		quadratic covariations $2b\int j'(S)q'(S)dt$. The martingales can
		be stopped in compact intervals, where these formulas also hold
		for local smooth Neumann tests.
		
		To recover the boundary term explicitly, stop at an upper level $R$
		and use tests which on $[0,R+1]$ equal
		$f_\delta(s)=\int_0^s\chi(v/\delta)dv$, with smooth constant extensions
		at infinity. The initial localization can first restrict to $S_0<R$.
		The stopped martingale parts are Cauchy in the supremum $L^2$ norm,
		by the covariation formula, Doob's inequality and zero occupation
		at zero: their bracket differences are bounded by $2b$ times the
		time spent at $S\le\max(\delta,\delta')$. They converge to a continuous
		martingale of bracket $2b(t\wedge\tau_R)$. The ordinary drift terms
		converge uniformly in time to $-b\int_0^{t\wedge\tau_R}W'(S_v)dv$.
		The remaining terms are
		$b\int_0^{t\wedge\tau_R} f_\delta''(S_v)dv$; they are nondecreasing,
		start at zero and increase only at $S\le\delta$. The martingale
		equations give their uniform convergence in probability to a continuous
		nondecreasing process. Along a uniformly converging subsequence it
		increases only at zero, by continuity of $S$ on every compact interval
		where $S$ is strictly positive. Thus the stopped decomposition is
		exactly the Skorohod reflection equation. Localizing at increasing
		$R$ gives the stated global decomposition, and the continuous martingale
		with bracket $2bt$ is a scaled Brownian motion. Local Lipschitz
		uniqueness for the reflected equation follows from the Lipschitz
		Skorohod map and Gronwall's inequality; nonexplosion and existence
		were established in Proposition~\ref{prop:radialboundary}.
		This proves uniqueness in law as well. No boundary rule was assumed
		in the original interior tests.
	\end{proof}
	
	A structural-coordinate test avoids amplifying the error of the
	state-coordinate corrector by $1/k_N$. In particular the rate condition
	$\epsilon=o(k_N)$ of the annular theorem is not needed for the following
	stationary error estimates. Let $\Pi_N$ denote the full finite Gibbs
	law, and in estimates with a Gibbs subscript use stationary paths.
	In this calculation $q_N=1-h_N\tanh(c_N|M_N|^2/2)$ denotes a scalar
	coefficient. Exactly,
	\[
	\mathscr G_Nu=-\epsilon^{-2}d,
	\qquad \Gamma_{\mathscr G_N}(u,u)=2q_N\le4,
	\qquad |\Delta u|\le2\epsilon^4.
	\]
	There are no structural--spin simultaneous jumps in this heat bath.
	
	\begin{lemma}[Structural corrector on the longer clock]
		\label{lem:structuralcorrector}
		Suppose $k_N\to0$ through positive values. For each smooth bounded
		radial test $j$ constant near zero and at infinity, there is a fine
		state test $\Phi_N$ such that, under $\Pi_N$,
		\begin{align*}
			\Ex_{\Pi_N}|\Phi_N-j(s)|&=O_j(\epsilon+k_N),\\
			\Ex_{\Pi_N}|\mathscr G_N\Phi_N
			-b j''(s)+b V_s(s,\varphi)j'(s)|&=O_j(\epsilon+k_N),\\
			\sup_{N,x}\Gamma_{\mathscr G_N}(\Phi_N,\Phi_N)(x)&<\infty.
		\end{align*}
		The potential derivative is multiplied by a test vanishing near zero,
		so no angle at zero is required. All constants are independent of
		$1/k_N$ for sufficiently large $N$. The same estimates of expected
		errors, multiplied by $C_0$, hold for initial laws dominated by
		$C_0\Pi_N$ at every time. The estimates do not provide pathwise
		control over arbitrarily long horizons.
	\end{lemma}
	\begin{proof}
		We keep the physical normalization of Section~\ref{sec:tricriticaldyn}.
		In this proof write $k=k_N$, $C_N=k+D_N$, and
		$R_N^0=\nabla H_N\cdot F+(b/2)\Delta H_N$. All estimates below are
		for sufficiently large $N$, with $0<k\le1$. On bounded $(z,u)$
		sets, enlarged by the maximum jumps, the exact coefficients give
		\begin{align*}
			L_N z&=F+\epsilon^{-2}d g_N+E_N,
			&|E_N|&\le C(\epsilon+|d|),\\
			L_Nu&=-\epsilon^{-2}kd,&
			\Gamma_{L_N}(u,u)&=2kq_N,\\
			L_Nd&=-\epsilon^{-2}C_Nd-R_N,&
			|R_N-R_N^0|&\le C(\epsilon+|d|),\\
			\Gamma_{L_N}(d,d)&=2C_N+O(\epsilon),&
			A_N&=bI+O(\epsilon).
		\end{align*}
		Here $A_N$ is the spin bracket matrix. In particular $q_N=1+O(\epsilon^4)$
		on bounded $(z,u)$ sets, because $h_N=\epsilon^2u$ and
		$\tanh(c_N\epsilon^2s/2)=O(\epsilon^2)$ there. The spin jumps have
		$|\Delta z|\le2b\epsilon^5$, $\Delta u=0$ and
		$\Delta d=-\Delta H_N$; structural jumps have $\Delta z=0$,
		$|\Delta u|\le2\epsilon^4$ and $\Delta d=\Delta u$.
		For a smooth two-coordinate test $U(z,u)$ write
		$\mathscr B_NU=g_N\cdot\nabla_zU-k\partial_u U$. Taylor expansion
		in the two disjoint jump types gives
		\begin{align*}
			L_NU={}&\epsilon^{-2}d\mathscr B_NU+(F+E_N)\cdot\nabla_z U
			+\tfrac12 A_N:\nabla_z^2U+kq_N\partial_u^2U+e_U,\\
			|e_U|\le{}& C(\epsilon^5\|U\|_{C^3_z}
			+k\epsilon^4\|U\|_{C^3_u}),\\
			\Gamma_{L_N}(d,U)={}&-\nabla H_N^{\mathsf T}A_N\nabla_zU
			+2kq_N\partial_u U+e_{d,U},\\
			|e_{d,U}|\le{}&C(\epsilon^5\|U\|_{C^2_z}
			+k\epsilon^4\|U\|_{C^2_u}).
		\end{align*}
		In these estimates the norms include the appropriate jump segments.
		For instance, a cubic spin remainder summed over rates is at most
		$C\epsilon^5$ times the trace spin bracket; the structural cubic
		remainder has the analogous factor $C\epsilon^4 k$. In the mixed
		bracket use $\Delta H_N=\nabla H_N\cdot\Delta z+O(|\Delta z|^2)$.
		The exact product rule for jumps gives
		\begin{align*}
			L_N(d^2)&=-2\epsilon^{-2}C_Nd^2-2dR_N+2C_N+O(\epsilon),\\
			\Gamma_{L_N}(d^2,U)&=2d\Gamma_{L_N}(d,U)+\mathcal R_U,\\
			|\mathcal R_U|&\le C(\epsilon^5\|U\|_{C^1_z}
			+k\epsilon^4\|U\|_{C^1_u}).
		\end{align*}
		Indeed the last remainder is the rate sum of $(\Delta d)^2\Delta U$.
		These bounds use Lemma~\ref{lem:replace} only for its pointwise
		coefficients, not its time-replacement conclusion.
		
		Extend $j$ to negative arguments by its constant value near zero and
		put $J(u)=j(2u/c_*)$. The supports of its nonzero derivatives lie in
		one compact interval of the compatible-sign structural half-line.
		Choose two positive compact radial annuli, the outer strictly larger
		than the inner, and a fixed $0<\eta<1$ such that on $|d|\le\eta$ the
		support of each nonzero $J$ derivative and each nonzero $j$ derivative
		lies strictly within the inner annulus in $z$. This is possible by
		monotonicity in $s$ of $H_N$ up to its sign and local uniform convergence
		$H_N\to H=c_*s/2$. Choose a smooth radial cutoff $\chi_0$ equal to one on
		a neighborhood of the inner annulus and supported in the outer one.
		For large $N$ the jump segments stay within the buffers whenever a
		derivative is active on the good set. Set
		\[
		Q_N=-\frac{\chi_0 J'}{C_N},\qquad
		T_N=\frac{\mathscr B_N Q_N}{2C_N},\qquad
		U_N=dQ_N+d^2T_N,\qquad \Phi_N=J+kU_N.
		\]
		The two rational coefficients extend by zero, since their state support
		is away from zero. They have common compact $(z,u)$ support; all needed
		derivatives of $Q_N,T_N,U_N$ are bounded independently of $k$. To see
		this for $U_N$ note that $H_N$ and $d$ are bounded on that support and
		that $C_N$ has a positive lower bound there. On the good set, wherever
		$J'$ or a derivative of the coefficients is nonzero, $\chi_0=1$; in
		the cutoff transition band the $J$ derivatives vanish there. Derivatives
		may be evaluated on a slightly enlarged good set by using $2\eta$ in
		the choice of annuli. Thus no derivative of the cutoff occurs in the
		leading cancellation on the good set.
		
		In the product expansion, the first term
		on the longer clock is
		\[
		\mathscr G_NJ=-\epsilon^{-2}dJ'+q_NJ''+O(\epsilon^4).
		\]
		For $L_N(dQ_N)$ the contributions $Q_N L_Nd$, $dL_NQ_N$ and the
		mixed bracket are, respectively,
		\begin{align*}
			&-\epsilon^{-2}C_NdQ_N-Q_NR_N^0+O(\epsilon+|d|),\\
			&\epsilon^{-2}d^2\mathscr B_NQ_N+O(|d|+d^2),\\
			&-b\nabla H_N\cdot\nabla_zQ_N+2k\partial_uQ_N+O(\epsilon).
		\end{align*}
		For $L_N(d^2T_N)$ the contributions $T_N L_N(d^2)$,
		$d^2 L_NT_N$, and the mixed bracket are, respectively,
		\begin{align*}
			&-2\epsilon^{-2}C_Nd^2T_N+2C_NT_N
			+O(\epsilon+|d|+d^2),\\
			&\epsilon^{-2}d^3\mathscr B_NT_N+O(d^2),\\
			&O(|d|+\epsilon^4).
		\end{align*}
		The linear term cancels since $C_N Q_N=-J'$ on the good set;
		the quadratic term cancels since $2C_N T_N=\mathscr B_N Q_N$.
		Consequently the remaining expression for $\mathscr G_N\Phi_N$ is
		\begin{align*}
			q_NJ''-Q_NR_N^0-b\nabla H_N\cdot\nabla_zQ_N
			+2k\partial_uQ_N+\mathscr B_NQ_N+e_N,\\
			|e_N|\le C(\epsilon+|d|+d^2+\epsilon^{-2}|d|^3).
		\end{align*}
		On good states outside the buffered support the derivatives vanish
		and the same error bound follows from the Taylor remainders.
		Replace $H_N,g_N,D_N$ by $H,g,D$ and $k$ by zero in this remaining
		bounded-coefficient expression. These replacements cost $O(\epsilon^2+k)$
		on the annulus, with the first derivatives of the rational coefficients
		included, because $bc_N^2=4+\zeta\epsilon^2$ and $D=2s$ is bounded
		below there. At $k=0$ let $Q=-J'(u)/(2s)$. Then
		$R^0=bc_*(1-sV_s)$ and $g=b\nabla H/2$. In the $z$ derivative, $u$
		is held fixed, so $g\cdot\nabla_zQ=bc_*J'(u)/(2s)$. The remaining
		expression simplifies exactly to
		\[
		J''-QR^0-g\cdot\nabla_zQ=J''-(bc_*/2)V_sJ'.
		\]
		Putting $u=H(z)$ costs $O(|d|+\epsilon^2)$ on the annulus and yields
		$b j''-bV_sj'$, using $bc_*^2=4$. Beyond the buffered annulus both
		tests are constant with the corresponding matching values. This proves
		the good-set drift bound with error
		$C(\epsilon+k+|d|+d^2+\epsilon^{-2}|d|^3)$.
		
		For the complementary set $|d|>\eta$, the global bound on the error is
		polynomial in $\epsilon^{-1}$ \emph{independently of} $k$. In fact
		$\mathscr G_N\Phi_N=\mathscr G_NJ+L_N U_N$ exactly. The first generator
		acts only through structural proposals, of total intensity $\epsilon^{-8}$
		on this longer clock, and $J$ is bounded. The second uses total proposal
		intensity at most $C(\epsilon^{-10}+k\epsilon^{-8})$ and a uniformly
		bounded $U_N$. The target operator applied to $j$ is bounded as well.
		Thus the error is at most $C(1+\epsilon^{-10}+\epsilon^{-8})$, with no
		factor $1/k$. The stationary binomial tail
		$\Pi_N(|d|>\eta)\le2\exp(-\eta^2/(2\epsilon^2))$ and moments
		$\Ex_{\Pi_N}|d|^p\le C_p\epsilon^p$ give an expected error
		$O(\epsilon+k)$, in particular
		$\epsilon^{-2}\Ex_{\Pi_N}|d|^3=O(\epsilon)$.
		For the endpoint use $|J(u)-j(s)|\le C(|d|+\epsilon^2)$ on the
		bounded good region and equality outside it. Both tests and $U_N$
		are uniformly bounded, so the bad-set contribution is exponentially
		small and the stated endpoint estimate follows.
		
		Finally, the bracket of $J$ on the longer clock is bounded by
		$4\|J'\|_\infty^2$. The uniformly Lipschitz compact $U_N$ has bounded
		$L_N$ bracket by the global spin bracket bound and $2kq_N\le4k$.
		Consequently $\Gamma_{\mathscr G_N}(kU_N,kU_N)=k\Gamma_{L_N}(U_N,U_N)$
		is $O(k)$. The cross term is bounded by the Cauchy--Schwarz inequality
		for the rate sum defining the jump bracket. This proves the required
		uniform full-state bound. Stationary expected errors transfer to all
		stated dominated path laws by the unchanged conditional future law.
	\end{proof}
	
	\Needspace{5\baselineskip}
	\begin{theorem}[Microscopic reflection from prepared starts]
		\label{thm:globalmicro}
		Suppose the tricritical window of Theorem~\ref{thm:tricritical}
		holds, and let the initial fine-state laws satisfy
		$d\mu_N/d\Pi_N\le C_0$. Write $S_N=N^{1/3}|M_N|^2$ for the squared radius.
		Assume $S_N(0)\Rightarrow S_0$ and
		\[
		0<k_N\to0,\qquad \epsilon^2\log(1/k_N)\to0.
		\]
		On the physical clock $N^{2/3}/k_N=N^{1/3}/a_N$ the squared-radius
		paths $S_N$ converge globally in path law on each
		finite horizon to the reflected diffusion of
		Lemma~\ref{lem:recognition}, with initial law $S_0$.
		Also $u_N\Rightarrow c_* S/2$ jointly on this clock. In particular
		there is no killing, absorption or positive boundary holding time.
		For Gibbs initialization the limit is stationary and reversible with
		radial density proportional to $e^{-W(s)}$ on $[0,\infty)$.
		The stated rate condition admits every positive polynomially slow
		clock with $k_N\to0$, and some subexponential clocks; it replaces
		$\epsilon=o(k_N)$ in this prepared-law global theorem. This rate condition is sufficient. For microscopic point masses at zero we turn to the aligned starts in
		Theorem~\ref{thm:globalnoneq}.
	\end{theorem}
	\begin{proof}
		\textit{Compact containment.}~First we prove compact containment and tightness without using a
		singular state corrector at zero. Under $\Pi_N$, the longer-clock
		chain is stationary and reversible. Its total proposal intensity is
		bounded by $C(\epsilon^{-10}/k_N+\epsilon^{-8})$. The visit bound
		in Lemma~\ref{lem:residual}, now on the longer clock, yields
		\[
		\Prob_{\Pi_N}(\sup_{t\le T}|d_t|>x)
		\le \min\{1,2[1+CT(\epsilon^{-10}/k_N+\epsilon^{-8})]
		e^{-x^2/(2\epsilon^2)}\}.
		\]
		Consequently $\sup_{t\le T}|d_t|\to0$ in probability (indeed in
		$L^2$ by integrating the bound), under the logarithmic condition.
		This extends the stationary residual bound to the longer horizon;
		it does not require independence at different times.
		
		For $u$, the exact longer-clock bracket is bounded by four and the
		jumps are at most $2\epsilon^4$. The forward and reversed Dynkin
		martingales of $u$ are tight with continuous limits: their brackets
		on any stopping interval of length $h$ are bounded in expectation
		by $4h$, their initial values are zero, and their jump sizes vanish.
		The reversible increment identity in Lemma~\ref{lem:residual}
		expresses $u_t-u_0$ as half the difference of the forward martingale
		and a time-reversed martingale increment. Its deterministic-time
		identity extends to the path modulus using left limits at jumps.
		Both martingales have vanishing-in-probability small-time moduli,
		by their continuous-limit tightness. Thus $u-u_0$ is tight with
		continuous limits; Doob's inequality also gives a uniform bound on
		its expected squared supremum. The initial $u$ is tight by the
		tricritical Gibbs limit and the residual estimate. Hence $u$ has
		compact containment and continuous-limit tightness. Write $u=H_N(z)+d$. Up to its fixed sign, $H_N$ is monotone in $s$. For any
		sufficiently large fixed $R$, the absolute value of $H_N$ at $s=R$ tends to
		$|c_*|R/2$ and bounds $|H_N|$ from below for $s\ge R$. Compact containment of
		$u$ and the bound on the residual supremum therefore give compact containment
		of $s$. On compact sets $H_N(z)-c_*s/2\to0$ uniformly.
		It follows that $\sup_{t\le T}|s_t-2u_t/c_*|\to0$ in probability,
		and $(s,u)$ is tight with continuous limits. All these path probability
		bounds transfer by bounded initial domination.
		
		\noindent\textit{Occupation at zero.}~Next, at every deterministic time the law of $S_N(t)$ is dominated
		by $C_0$ times its Gibbs marginal. By Theorem~\ref{thm:tricritical}, that marginal
		converges weakly to the probability law with density proportional
		to $e^{-W(s)}$, since $dz=ds\,d\varphi/2$.
		For any subsequential continuous limit $S$, the limiting time
		marginals obey the same domination inequality (test first against
		bounded continuous functions). In particular
		\[
		\Ex\int_0^T\one_{\{S_t=0\}}dt=0.
		\]
		More quantitatively, the prelimit expected occupation of $s\le\delta$
		has limsup at most
		\[
		C_0T\,\frac{\int_0^\delta e^{-W(v)}dv}{\int_0^\infty e^{-W(v)}dv},
		\]
		which tends to zero. This controls shrinking boundary neighborhoods
		without a uniform inverse power of $C_N$ near the origin.
		
		These uses of domination concern different quantities. For an event
		depending on the whole path use the initial Radon--Nikodym derivative
		evaluated at the starting fine state. For a residual generator error
		$E_N$ in Lemma~\ref{lem:structuralcorrector}, stationarity and
		that same path bound yield
		\[
		\Ex_{\mu_N}\sup_{t\le T}
		\left|\int_0^t E_N(X_v)\,dv\right|
		\le C_0 T\,\Ex_{\Pi_N}|E_N| .
		\]
		The endpoint error is required only at deterministic times in the
		martingale identities. No path supremum estimate for this error is
		being inferred from one-time convergence.
		
		\noindent\textit{Identification of the limit.}~We now identify the martingale equations for tests flat near zero
		and infinity. By Lemma~\ref{lem:structuralcorrector}, the integrated
		longer-clock drift error for $\Phi_N$ tends to zero in $L^1$, uniformly
		in the terminal time in $[0,T]$. The endpoint difference between
		$\Phi_N$ and $j(s)$ tends to zero in $L^1$ at deterministic times.
		The martingales have bounded expected brackets, so their use in
		finite-time martingale identities is justified.
		To average the remaining angle dependence choose the smooth periodic
		solution with compact radial support away from zero of
		\[
		\mathscr H_s\psi=(V_s-W'(s))j'(s),\qquad
		\mathscr H_s=\frac b{2s}(\partial_\varphi^2-V_\varphi\partial_\varphi).
		\]
		Its construction is exactly the periodic integration in
		Proposition~\ref{prop:radialaverage}; the forcing vanishes off
		the annulus and the solution can be chosen zero there. Use the
		second corrected test $\widehat\psi_N$ of Lemma~\ref{lem:second}
		on that annulus. Extend the coefficients smoothly by zero. Use
		a smooth cutoff $\chi(d)$ equal to one for $|d|\le1/2$ and zero
		for $|d|\ge1$. Put
		\[
		\Psi_N=\psi+\chi(d)(\widehat\psi_N-\psi),\quad
		\frac{L_N}{k_N}(k_N\Psi_N)=L_N\Psi_N,\quad
		\Gamma_{L_N/k_N}(k_N\Psi_N,k_N\Psi_N)
		=k_N\Gamma_{L_N}(\Psi_N,\Psi_N).
		\]
		Thus the residual cutoff applies only to the correction, while the
		clock factor multiplies the whole test. On $|d|\le1/4$ the cutoff is
		one along all relevant jump segments for large $N$. The correction has compact support in $(z,u)$ and the uncorrected
		part depends only on $z$. Both have uniformly bounded derivatives
		independently of $k_N$, since the supports in $z$ avoid the origin.
		On $|d|>1/4$ the generator error has global polynomial bound
		$C(1+\epsilon^{-10}+\epsilon^{-8})$ on the $L_N$ clock; its stationary
		expectation is smaller than every power of $\epsilon$ by the binomial
		tail. The longer-clock drift of $k_N\Psi_N$ is
		$L_N\Psi_N=\mathscr H_s\psi+O(k_N)+e_N^\psi$ (including the
		cutoff error), with expected integrated absolute error
		$O_T(\epsilon+k_N)$ by Lemma~\ref{lem:second} and stationary
		residual moments. The bracket intensity is bounded by $Ck_N$
		by the Lipschitz and coordinate-bracket bounds. Also
		$\sup |k_N\Psi_N|=O(k_N)$ since $\Psi_N$ is uniformly bounded. Dynkin's equation
		and Doob's inequality prove the uniform angular replacement in
		probability and $L^1$. This step also avoids dividing a local
		corrector error by $k_N$.
		
		It follows that for bounded continuous functionals of finitely many
		past radial observations, the expected martingale increments for
		$j(S_N)-\int(bj''(S_N)-bW'(S_N)j'(S_N))dt$ tend to zero. The tests
		and averaged drift are bounded continuous on the closed half-line,
		so passage along a continuous-limit subsequence proves the martingale
		problem in Lemma~\ref{lem:recognition}. Its zero occupation
		hypothesis was established above, and it uniquely selects reflection.
		This identifies all subsequences and proves global convergence,
		without any radial stopping. Under stationary fine initialization,
		all radial marginals converge to the Gibbs radial law. The unique
		reflected diffusion with that initial law is reversible by the
		speed-measure identity of Proposition~\ref{prop:radialboundary}.
	\end{proof}
	
	Averaging on graphs explains why a reduced process may require a
	boundary condition~\cite{FreidlinWentzell1993}. Dai Pra and Tovazzi
	average fast angular dynamics in a critical spin
	system~\cite{DaiPraTovazzi2019}. In the simultaneous limit we derive
	reflection without boundary holding from the microscopic squared
	radius. The stationary density alone leaves this behavior
	undetermined. The result assumes a bounded initial density relative to
	the Gibbs law and the stated logarithmic rate condition.
	
	Theorem~\ref{thm:tricriticaldyn} concerns the state coordinate on
	the fast-adaptation branch. Which initial preparations and rates give
	joint path tightness of the state and the fast structural coordinate
	on that clock? The following examples concern a different comparison,
	in which the structural rate is small and the observation time changes.
	
	\paragraph{One family, two limiting laws of motion.}
	With Gibbs initial data in the tricritical window, take $a_N=N^{-2/3}$.
	Then $k_N=N^{-1/3}$ and the longer time scale is $N^{2/3}/k_N=N$.
	Alternatively, take $k_N=N^{-1}$ in the same window, giving a longer
	time scale of $N^{5/3}$. In both cases the logarithmic condition holds,
	since $\epsilon^2\log(1/k_N)\le N^{-1/3}\log N\to0$.
	
	For each family observe $N^{1/3}|M_N|^2$. On the $N^{2/3}$ clock its
	limit is a random constant by Theorem~\ref{thm:mobility}. On the
	corresponding longer clock its limit is the reflected diffusion of
	Theorem~\ref{thm:globalmicro}. The respective limiting quadratic
	variations on $[0,t]$ are $0$ and $2bt$, since the drift and regulator
	in Lemma~\ref{lem:recognition} have finite variation. Both processes have the same
	one-time law. The longer limit requires a separate argument,
	since accelerating an already constant path leaves it constant.
	Here $d\mu_N/d\Pi_N\le C_0$ and $\epsilon^2\log(1/k_N)\to0$
	suffice under the initial convergence and clock assumptions
	in Theorem~\ref{thm:globalmicro}. The aligned starts of
	Theorem~\ref{thm:globalnoneq} can include point masses but
	require $\epsilon/k_N^{20}\to0$. The choice $k_N=N^{-1}$ above
	does not satisfy this second rate condition.
	
	\begin{corollary}[Reflection under uniform integrability]
		\label{cor:reflection-integrability}
		The simultaneous global theorem remains true if $\mu_N\ll\Pi_N$ and
		$r_N=d\mu_N/d\Pi_N$ are uniformly integrable under $\Pi_N$ in place
		of bounded density, that is,
		$\lim_{K\to\infty}\sup_N\int_{r_N>K}r_N\,d\Pi_N=0$.
		In particular a uniform bound on relative entropy
		$\int r_N\log r_N\,d\Pi_N$ suffices. The same clock and initial radial
		convergence assumptions are required.
	\end{corollary}
	\begin{proof}
		Replace the initial measure by the subprobability density
		$\min(r_N,K)$; the path-law mass omitted is at most
		$\int_{r_N>K}r_Nd\Pi_N$, since the future dynamics are unchanged.
		For each path event $E$ the probability under the original
		initial law is bounded by
		\[
		K\Prob_{\Pi_N}(E)+\int_{\{r_N>K\}}r_N\,d\Pi_N.
		\]
		Apply this bound to complements of compact sets and to
		$\{\sup_{t\le T}|d_t|>\eta\}$ for each fixed $\eta>0$.
		Choosing $K$ large and then using the stationary estimates gives
		tightness with continuous limits and residual convergence in
		probability. The same truncation for occupation times costs at
		most $T$ times the omitted mass, yielding zero limiting occupation
		at the boundary. No moment transfer for the unbounded residual
		supremum is needed. For the martingale
		identities use the same subprobability measure; the drift and
		endpoint error bounds at fixed $K$ tend to zero. The averaged test
		increments and their bounded past multipliers are bounded, so the
		omitted mass changes the expected identity by at most a fixed
		constant times the tail integral. This proves the limiting
		martingale equations and zero occupation without a uniform
		pointwise density bound. Apply the recognition lemma. Finally,
		$r\log r\ge-1/e$ for $r\ge0$, so the tail integral is at most
		$(\int r_N\log r_Nd\Pi_N+1/e)/\log K$ for $K>1$.
	\end{proof}
	
	\begin{theorem}[Sequential reflection from tight radii]
		\label{thm:globalseq}
		Consider the already-derived planar diffusions with $K_k$ of
		Theorem~\ref{thm:mobility}, for $k>0$. Suppose their initial
		squared radii converge weakly to $S_0\in[0,\infty)$; initial angles
		are arbitrary. On the additional clock $1/k$, as $k\downarrow0$
		the squared-radius process converges globally to the reflected
		diffusion of Lemma~\ref{lem:recognition}. This includes a point
		mass at zero in $S_0$, with no Gibbs preparation. Here we pass to the limit in the continuum diffusions. For a simultaneous
		microscopic limit one must also control the fine initial states.
	\end{theorem}
	\begin{proof}
		Use the exact polar generator in Proposition~\ref{prop:radialaverage},
		with $p_k(s)=2bs/(k+2s)$ and $p_k'(s)=2bk/(k+2s)^2$.
		For smooth radial tests the formula
		$p_k j''+(p_k'-p_kV_s)j'$ also holds at the origin by continuity,
		as follows from the smooth Cartesian generator for each $k>0$.
		In particular the squared radius has decomposition
		\[
		S_t=S_0+M_t-\int_0^t p_k(S_v)V_s(S_v,\varphi_v)dv
		+\int_0^t p_k'(S_v)dv,
		\qquad \langle M\rangle_t=\int_0^t2p_k(S_v)dv.
		\]
		At zero the term multiplied by $p_k$ is zero. The bracket is bounded
		by $2bt$. The derivative $V_s$ is uniformly positive at sufficiently
		large $s$ and bounded on compact sets, including at zero. Also
		$s p_k'(s)\le b/4$. The generator of $s^2$ is therefore bounded
		above by a common constant, for $0<k\le1$. Stopping at an upper
		level $R$ gives compact containment from tight initial radii:
		on $S_0\le R_0<R$ the exit probability by $T$ is at most
		$(R_0^2+CT)/R^2$, and the discarded initial tail can be made small.
		
		For tightness stop at $R$ and split the positive drift integral
		of $p_k'$ into $L^{\rm near}$ on $S\le\delta$ and $L^{\rm far}$
		on $S>\delta$. The latter is bounded uniformly by $bTk/(2\delta^2)$.
		Put $Y=S_0+M-\int p_kV_s+L^{\rm far}$, with all terms stopped.
		For the nonnegative continuous path $S=Y+L^{\rm near}$, the
		monotone $L^{\rm near}$ starts at zero and increases only at
		$S\le\delta$. Pathwise it satisfies
		\[
		0\le L^{\rm near}_t-\sup_{v\le t}(-Y_v)_+\le\delta.
		\]
		The lower bound follows from nonnegativity and monotonicity; the
		upper bound follows by taking times of increase with $S\le\delta$,
		where $L^{\rm near}\le\delta-Y$, and then using continuity. The
		stopped martingales $M$ are tight with continuous limits by their
		bounded brackets. The stopped drift $-p_kV_s$ is uniformly bounded.
		Thus the stopped $Y$ has tight small-time moduli in the limit
		$k\to0$ at each fixed $\delta$, and the Lipschitz running-supremum
		map gives the same for its Skorohod reflection. The displayed
		inequality bounds the distance of $S$ from that reflection by
		$\delta$; letting $\delta\downarrow0$ proves continuous-limit
		tightness of $S$. Removing $R$ uses compact containment.
		
		For a boundary occupation estimate choose a smooth function
		$0\le \chi_\delta\le1$ equal to one on $[0,\delta]$ and zero for
		$s\ge2\delta$. Define $f_{k,\delta}(0)=0$ and
		\[
		f_{k,\delta}'(s)=\frac{\int_0^s\chi_\delta(v)dv}{p_k(s)}.
		\]
		At zero the derivative extends smoothly with value $k/(2b)$.
		The exact longer-clock generator on this radial test is
		$\chi_\delta-p_k V_s f_{k,\delta}'$; in particular
		$0\le p_k f_{k,\delta}'\le2\delta$ everywhere. On $[0,R]$ the test $f_{k,\delta}$ has
		supremum bounded by $C_R\delta(1+|\log\delta|)$ uniformly for
		$0<k\le1$: integrate the bound
		$\min(s,2\delta)(k+2s)/(2bs)$ separately below and above $\delta$.
		A smooth cutoff extension past $R$ permits stopped Dynkin's formula.
		Hence the expected occupation of $S\le\delta$ before $T\wedge\tau_R$
		is at most $C_{R,T}\delta(1+|\log\delta|)$. This proves zero
		occupation at the origin for every subsequential continuous limit,
		using compact containment and continuous cutoff approximations.
		
		For tests constant near zero and at infinity, all nonzero radial
		derivatives lie on positive annuli. There $p_k\to b$, $p'_k\to0$,
		and the periodic Poisson test $k\psi$ from
		Proposition~\ref{prop:radialaverage}, extended with compact
		radial support, averages the angle uniformly on fixed horizons.
		Its endpoint bound is $O(k)$ and its bracket bound $O(k)$; the
		remaining drift error is $O(k)$ since the support avoids zero.
		The test martingales have uniformly bounded brackets. Passing to
		the continuous limits gives the interior martingale equations for
		all flat tests. The recognition lemma now proves global convergence
		and identifies the boundary even when $S_0=0$.
	\end{proof}
	
	\subsubsection{Nonequilibrium preparation and uniform correctors}
	\label{sec:noneq}
	The sequential diffusion limit leaves a separate question about the finite
	chains. Can we obtain reflection without bounding the initial density relative
	to the Gibbs law? We impose a stronger power condition on $k_N$ and retain the
	heat baths, tricritical window and generators $L_N,\mathscr G_N$ of
	Sections~\ref{sec:tricriticaldyn}--\ref{sec:globalradial}. Two finer
	noise scales enter at zero.
	
	\begin{lemma}[Residual preparation without Gibbs domination]
		\label{lem:burn}
		Suppose $k=k_N\to0$ through positive values and
		$\epsilon/k^{20}\to0$. Let $\sigma=\operatorname{sgn}(c_*)$.
		Suppose the initial observed pairs are tight, and either
		\begin{enumerate}[label=\textup{(\roman*)}]
			\item $d(0)\to0$ in probability; or
			\item $s(0)\to0$ and $(\sigma d(0))_+\to0$ in probability.
		\end{enumerate}
		On the $L_N$ clock put $t_b=4\epsilon^2\log(1/\epsilon)/k$.
		Then $\sup_{t\le t_b}|s(t)-s(0)|\to0$ in probability, and
		$d(t_b)\to0$ in probability. In case (i) also
		$\sup_{t\le t_b}|d(t)|\to0$ in probability.
		For the subsequent estimates the law at $t_b$ can be approximated,
		with arbitrarily small probability error from initial truncation
		and an error tending to zero for each truncation, by laws with
		bounded $z$ and
		\[
		\Ex |d|^p\le C_p(\epsilon/\sqrt{k})^p,\qquad p=2,3,4.
		\]
		Constants may depend on the fixed initial truncation. No fine-state
		moment or hidden-type assumption is made beyond tightness of the
		observed pair.
	\end{lemma}
	\begin{proof}
		\textit{Common estimates for (i) and (ii).}~First restrict to bounded initial pairs and multiply spin rates by a
		smooth state cutoff $\chi$ equal to one on a ball containing the initial
		states with a fixed buffer, and zero outside a larger ball. Leave the
		structural rates unchanged. As in Theorem~\ref{thm:tricriticaldyn},
		the auxiliary chain has bounded $z$, agrees with the original up to
		exit from the smaller ball, and its residual satisfies
		\[
		Ld=-\epsilon^{-2}(k+\chi D_N)d-R_N,
		\quad |R_N|\le C(1+|d|),\quad \Gamma(d,d)\le C.
		\]
		Here $D_N=\nabla H_N\cdot g_N$ and $D_N\ge c_R|z|^2$ on bounded
		state sets for all large $N$, with $c_R>0$; residual jumps are at most
		$C\epsilon^4$. These estimates follow from the exact structural
		relaxation equation and the spin estimates of
		Lemma~\ref{lem:replace}, with the spin multiplier $\chi$.
		
		Write
		\[
		A_t=\epsilon^{-2}\int_0^t(k+\chi D_N)(z_v)dv,\quad
		q_t=d(0)e^{-A_t},\quad w_t=d(t)-q_t.
		\]
		The continuous finite-variation process $q$ has $|q_t|\le |d(0)|$.
		The semimartingale $w$, starting at zero, has drift
		$-\epsilon^{-2}(k+\chi D_N)w-R_N$ and the residual martingale's
		bracket and jumps. With $\lambda=k/\epsilon^2\to\infty$, the jump
		formula for $|w|^p$, $p=2,3,4$, bounds its expected drift by
		\[
		-c_p\lambda |w|^p+C_p\lambda^{-(p-2)/2}.
		\]
		Indeed the remainder from $R_N$ is bounded by
		$C(|w|^{p-1}+|w|^p)$, and the second-order jump remainder by
		$C(|w|^{p-2}+\epsilon^{4(p-2)})$ times the bounded bracket.
		Young's inequality absorbs the indicated powers, and
		$\epsilon^4\le\lambda^{-1/2}$ for large $N$. The estimate holds
		also for $p=3$ by the continuous second derivative of $|w|^3$.
		Integration of the scalar differential inequality gives
		$\sup_t\Ex |w_t|^p\le C_p\lambda^{-p/2}$. Stopping the fourth
		moment formula at $|w|\ge\eta$ and dropping its negative term gives
		$\Prob(\sup_{t\le t_b}|w_t|\ge\eta)\le C t_b/(\lambda\eta^4)$.
		In particular the supremum of $w$ tends to zero. The bounds are
		uniform on the fixed initial truncation.
		
		\noindent\textit{Radial displacement.}~The exact drift of $s$ has the form
		$bc_N\epsilon^{-2}\chi s d+O_R(1+|d|)$ and its martingale has
		bounded bracket intensity. For the contribution of $q$, the inequality
		\[
		\int_0^{t_b}\epsilon^{-2}\chi s |q_t|dt\le C|d(0)|
		\]
		follows by integrating $-d(e^{-A_t})$ and using $D_N\ge c_Rs$.
		For an upper bound on the displacement of $s$, only the positive
		part $(\sigma d(0))_+$ is needed, since $c_N$ has sign $\sigma$.
		The expected absolute contribution of $w$ is at most
		$C\epsilon^{-2}t_b\lambda^{-1/2}
		=O(\epsilon k^{-3/2}\log(1/\epsilon))=o(1)$.
		The other drift is $O(t_b)$ in expectation and the martingale
		supremum is $O(\sqrt{t_b})$ in mean. Consequently in case (i) the
		radial displacement supremum tends to zero; in case (ii) its upper
		bound tends to zero because $s(0)\to0$ and $s\ge0$. The auxiliary
		cutoff is reached with probability tending to zero (choose the
		smaller ball with a fixed buffer beyond the initial bound).
		Finally $|q(t_b)|\le\epsilon^4|d(0)|$, and the moment estimates of
		$w(t_b)$ give the asserted preparation bounds. The residual supremum
		in case (i) follows from $|q|\le |d(0)|$ and the bound for $w$.
		
		\noindent\textit{Approximation of the law.}~Use the law of the auxiliary chain at $t_b$ for the prepared
		approximation; coupling with the original chain fails only on the
		vanishing cutoff-exit event. The future chains have the original
		generator, so their path probability discrepancy is no larger.
		Tightness permits removal of the initial bounded-set restriction
		by first fixing the truncation, taking $N\to\infty$, then increasing
		it. This proves the lemma and explains its approximation formulation.
	\end{proof}
	
	\Needspace{6\baselineskip}
	\begin{lemma}[Corrector bounds uniform at zero]
		\label{lem:uniform}
		On each compact state ball, for $0<k=k_N\le1$ and $|d|\le1$, use
		$Q_N,T_N,\widehat f_N$ of Lemma~\ref{lem:second}, without an
		annular restriction. For tests $f=f_N(z)$ with uniformly bounded
		spatial derivatives through order five on a slightly larger ball,
		there is a constant $C$ independent of $k$ such that
		\begin{align*}
			|\widehat f_N-f|&\le C(k^{-1}|d|+k^{-3}d^2),\\
			|L_N\widehat f_N-\mathcal L_k f|
			&\le C k^{-12}(\epsilon+|d|+d^2+\epsilon^{-2}|d|^3),\\
			|\Gamma_{L_N}(\widehat f_N,\widehat f_N)
			-2\nabla f^{\mathsf T}K_k\nabla f|
			&\le C k^{-12}(\epsilon+|d|+|d|^4).
		\end{align*}
		The estimates hold also at $z=0$. They are deliberately crude
		bounds, not optimal powers of the clock. Tests can be extended outside
		the ball for stopped generator arguments.
	\end{lemma}
	\begin{proof}
		Work on a fixed slightly enlarged state ball, and write $k=k_N$.
		The derivatives of $H_N,g_N,D_N$ of every fixed needed order are
		uniformly bounded there; their differences from $H,g,D$ are
		$O(\epsilon^2)$ in those norms. Since $C_N\ge k$, repeated
		differentiation of its reciprocal gives
		$\|C_N^{-1}\|_{C^j}\le C_j k^{-j-1}$. More explicitly, every derivative
		of order $j$ is a sum of products of bounded derivatives of $C_N$
		divided by powers at most $j+1$ of $C_N$. Therefore
		\[
		\|Q_N\|_{C^j}\le C_j k^{-j-1}\ (0\le j\le4),\qquad
		\|T_N\|_{C^j}\le C_j k^{-j-3}\ (0\le j\le3).
		\]
		The second estimate uses one derivative of $Q_N$ and one extra
		reciprocal factor. These require only five derivatives of $f$.
		The endpoint bound follows immediately. The estimates are local in
		$z$ and hold throughout the ball, including zero.
		
		\noindent\textit{Drift estimate.}~For the drift put $R_N^0=\nabla H_N\cdot F+(b/2)\Delta H_N$.
		The Taylor and exact product identities in the proof of
		Lemma~\ref{lem:structuralcorrector} apply to state-only $Q_N,T_N$
		(without its annular cutoff). In particular, for such a test $U$,
		\begin{align*}
			L_N U&=\epsilon^{-2}d\,g_N\cdot\nabla U+\mathcal D_NU,\\
			|\mathcal D_NU|&\le C\big((1+|d|)\|U\|_{C^1}
			+\|U\|_{C^2}+\epsilon^5\|U\|_{C^3}\big),\\
			|\Gamma_{L_N}(d,U)+b\nabla H_N\cdot\nabla U|
			&\le C(\epsilon\|U\|_{C^1}+\epsilon^5\|U\|_{C^2}),\\
			|\Gamma_{L_N}(d^2,U)|&\le C(|d|+\epsilon^5)\|U\|_{C^1}.
		\end{align*}
		The last bound uses only spin jumps, the exact identity for
		$\Delta(d^2)$, and the bounded spin bracket. The structural events
		have $\Delta U=0$. All derivative norms are taken on the enlarged
		ball. The terms of $L_N(f+dQ_N)$, after using
		$C_NQ_N=g_N\cdot\nabla f$, are
		\begin{align*}
			L_N(f+dQ_N)={}&F\cdot\nabla f+(b/2)\Delta f-Q_NR_N^0
			-b\nabla H_N\cdot\nabla Q_N
			+\epsilon^{-2}d^2g_N\cdot\nabla Q_N+E_1.
		\end{align*}
		Termwise estimation gives, with constants independent of $k$,
		\begin{align*}
			|E_1|\le C\big[&\epsilon+|d|
			+k^{-1}(\epsilon+|d|)
			+|d|\{(1+|d|)k^{-2}+k^{-3}+\epsilon^5 k^{-4}\}\\
			&+\epsilon k^{-2}+\epsilon^5 k^{-3}\big]
			\le Ck^{-4}(\epsilon+|d|+d^2).
		\end{align*}
		The displayed contributions come from $L_N f$ after its leading
		terms, the residual $R_N-R_N^0$, $d\mathcal D_N Q_N$, and the mixed
		bracket, respectively. Similarly,
		\begin{align*}
			L_N(d^2T_N)={}&-2\epsilon^{-2}C_Nd^2T_N+2C_NT_N+E_2,\\
			|E_2|\le C\big[& k^{-3}(\epsilon+|d|+d^2)
			+\epsilon^{-2}|d|^3 k^{-4}\\
			&+d^2\{(1+|d|)k^{-4}+k^{-5}+\epsilon^5 k^{-6}\}
			+ (|d|+\epsilon^5)k^{-4}\big]\\
			\le{}&Ck^{-6}(\epsilon+|d|+d^2+\epsilon^{-2}|d|^3).
		\end{align*}
		These are the contributions of $T_NL_N(d^2)$, the singular and bounded
		parts of $d^2L_NT_N$, and the exact mixed bracket. We used $|d|\le1$
		and $0<k,\epsilon\le1$. Since $2C_NT_N=g_N\cdot\nabla Q_N$, the
		singular quadratic term cancels and the remaining drift is
		\[
		F\cdot\nabla f+(b/2)\Delta f-Q_NR_N^0
		+(g_N-b\nabla H_N)\cdot\nabla Q_N+E_1+E_2.
		\]
		Let $Q=g\cdot\nabla f/(k+D)$, with the \emph{same} $k$. Subtraction
		of the reciprocal formulas and of their derivatives gives
		$\|Q_N-Q\|_{C^0}\le C\epsilon^2 k^{-2}$ and
		$\|\nabla(Q_N-Q)\|\le C\epsilon^2 k^{-3}$; for example the
		reciprocal difference is $-(D_N-D)/[(k+D_N)(k+D)]$.
		Replacing the other bounded coefficients and $Q_N$ in the last drift
		therefore costs at most $C\epsilon^2 k^{-3}$. The resulting expression
		is $F\cdot(\nabla f-Q\nabla H)+(b/2)\Delta f
		-(b/2)Q\Delta H-g\cdot\nabla Q=\mathcal L_k f$, by the divergence
		identity $K_k\nabla f=b\nabla f/2-gQ$. This proves the stated drift
		bound, with ample room in its conservative $k^{-12}$ factor.
		
		\noindent\textit{Bracket estimate.}~For the bracket, set $A_0=\nabla f-Q_N\nabla H_N$,
		$A_1=d\nabla Q_N-2dT_N\nabla H_N+d^2\nabla T_N$,
		$B_0=Q_N$, and $B_1=2dT_N$. The linear spin and structural increments
		are $(A_0+A_1)\cdot\Delta z$ and $(B_0+B_1)\Delta u$, respectively.
		The bounds just proved give
		\[
		|A_0|+|B_0|\le Ck^{-1},\qquad
		|A_1|+|B_1|\le Ck^{-4}(|d|+d^2).
		\]
		The spin Taylor remainder has size at most $Ck^{-5}|\Delta z|^2$
		(second derivatives of $T_N$ suffice), and the structural remainder
		is exactly $T_N(\Delta u)^2$, of size at most $Ck^{-3}|\Delta u|^2$.
		Along jump segments $|d|\le1+C\epsilon^4$, which preserves these
		bounds with a larger constant. Rate-summed products of the linear
		terms with the remainders, and squared remainders, are bounded by
		\[
		C\big(\epsilon^5 k^{-9}+\epsilon^{10}k^{-10}
		+k\epsilon^4 k^{-7}+k\epsilon^8 k^{-6}\big).
		\]
		This follows by factoring one or two maximal jump sizes out of the
		bounded coordinate bracket, using $2kq_N\le4k$ for structural jumps.
		The contribution of $A_1,B_1$ to the squared linear terms is at most
		$Ck^{-8}(|d|+|d|^4)$, by Cauchy--Schwarz and
		$|d|^j\le |d|+|d|^4$ for $1\le j\le4$. The error from replacing
		$A_N$ by $bI$ and $q_N$ by one in the leading bracket is at most
		$C\epsilon k^{-2}$. Replacing $Q_N,\nabla H_N$ by $Q,\nabla H$
		costs at most $C\epsilon^2 k^{-3}$. Finally,
		\[
		b|\nabla f-Q\nabla H|^2+2kQ^2
		=b|\nabla f|^2-\frac{2(g\cdot\nabla f)^2}{k+D}
		=2\nabla f^{\mathsf T}K_k\nabla f,
		\]
		using $g=b\nabla H/2$ and $b|\nabla H|^2=2D$.
		Every preceding bracket error is bounded by
		$C k^{-12}(\epsilon+|d|+|d|^4)$. This establishes the last inequality
		and the claimed uniformity through the origin. Neither the local
		expansion nor its bracket uses a Gibbs law or divides by $|z|$.
	\end{proof}
	
	\subsubsection{Reflection on the longer clock}
	The preceding estimates apply all the way to zero. We use them to identify the
	reflected limit for aligned starts and then consider initial conditions that
	reach alignment after a short delay.
	
	\begin{theorem}[Microscopic reflection from aligned starts]
		\label{thm:globalnoneq}
		Assume $k_N>0$, $k_N\to0$ and $\epsilon/k_N^{20}\to0$ in the
		same tricritical window. Suppose the initial fine laws have tight
		observed pairs, $d(0)\to0$ in probability, and $s(0)\Rightarrow S_0$
		on $[0,\infty)$. There is no Gibbs-relative preparation or separate
		condition on the hidden spin-type direction. On the physical clock
		$N^{2/3}/k_N$, the pair $(s,u)$ converges in path law to
		$(S,c_*S/2)$, where
		\[
		dS_t=-bW'(S_t)dt+\sqrt{2b}\,dB_t+dL_t,\qquad S_t\ge0,
		\qquad \int_0^T\one_{\{S_t>0\}}dL_t=0,
		\]
		with the continuous nondecreasing regulator and initial law of
		Lemma~\ref{lem:recognition}. In particular an initially aligned
		microscopic point mass converging to $(z,u)=(0,0)$ is admitted.
		The sufficient clock range includes $a_N=N^{-p}$ with
		$1/3<p<1/3+1/120$. This range is sufficient. For initial
		laws with uniformly bounded densities relative to the Gibbs law,
		Theorem~\ref{thm:globalmicro} allows a wider range of clocks.
	\end{theorem}
	\begin{proof}
		Use Lemma~\ref{lem:burn} to reduce first to bounded initial
		$z$ and $\Ex|d(0)|^p\le C_p(\epsilon/\sqrt k)^p$, $p=2,3,4$,
		where $k=k_N$. The initial delay on the longer clock is
		$kt_b=4\epsilon^2\log(1/\epsilon)\to0$, and the radial and structural
		suprema of the displacement during this delay tend to zero by
		alignment and that lemma. We will prove continuous-limit tightness,
		so restoring the vanishing delay will not change the pair's limit.
		Initial truncation may be removed at the end using the path-law
		probability comparison in the lemma.
		
		\noindent\textit{Stopping and error bounds.}~Stop at $s\ge R$ or $|d|\ge k^2$, calling the first stop $\tau_N$,
		where $R$ is fixed and exceeds the initial bound. Initially outside
		the residual threshold has vanishing probability; conditioning on
		$|d(0)|<k^2$ preserves the moment bounds up to a factor tending to one.
		The local residual drift and jump estimates from the preceding lemma
		and Lemma~\ref{lem:replace}, now with $C_N\ge k$, give for
		$p=2,3,4$ on this region
		\[
		L_N |d|^p\le -c_p k\epsilon^{-2}|d|^p
		+C_p(\epsilon^2/k)^{(p-2)/2}.
		\]
		The Young inequality calculation is the one in
		Lemma~\ref{lem:burn} with $q=0$; no state annulus is required.
		On the longer clock, stopped Dynkin's formula therefore gives
		\[
		\Ex\int_0^{T\wedge\tau_N}|d_t|^pdt
		\le C_{R,T}\epsilon^p k^{-p/2}.
		\]
		Indeed the initial term is $C\epsilon^2\Ex |d(0)|^p$, and the
		source term is $C T\epsilon^p k^{-p/2}$. Dropping the negative
		drift in the fourth moment equation bounds the probability of a
		residual exit before the radial exit and $T$ by
		\[
		k^{-8}\bigl(\Ex|d(0)|^4+C T\epsilon^2/k^2\bigr)=o(1).
		\]
		Overshoots of the residual are $O_R(\epsilon^4)$ and those of $s$
		are $O_R(\epsilon^5)$. In particular both corrector terms in
		Lemma~\ref{lem:uniform} are $O_R(k)$ uniformly up to the
		stop, including the endpoint. The integrated expected drift and
		bracket errors on this clock tend to zero. For example the cubic
		term in the drift is bounded by $C_{R,T} k^{-13}\epsilon k^{-3/2}$;
		the first moment term follows by Cauchy--Schwarz from the second
		moment bound, and the other powers are smaller. All vanish under
		$\epsilon/k^{20}\to0$. This estimate is uniform for bounded
		families of tests in the indicated smooth norm.
		
		For any smooth radial test $f(z)=j(s)$, the corrected longer-clock
		drift and bracket, up to these errors, are
		\begin{align*}
			p_k(s)j''(s)+(p'_k(s)-p_k(s)V_s(s,\varphi))j'(s),\\
			2p_k(s)(j'(s))^2,\qquad p_k(s)=2bs/(k+2s).
		\end{align*}
		The formula at zero is the continuous Cartesian extension;
		$p_kV_s$ vanishes there. For $j(s)=s^2$ the drift is bounded above
		by a constant independent of $R$ and $k\le1$, since $p_k\le b$,
		$s p'_k\le b/4$, and $V_s$ is uniformly positive at sufficiently
		large $s$, bounded on compact sets. Use a smooth extension of the
		test outside $[0,R+1]$. The expected corrected endpoint differs
		by $O_R(k)$ from the squared radial endpoint. The probability of
		radial exit before $T$ and the residual exit is thus bounded in
		limsup by $(\sup_N\Ex s(0)^2+CT)/R^2$. Let $R$ grow after the
		population limit; the residual exit probability already vanishes
		for each $R$. This establishes compact containment on the longer
		clock, first for bounded initial radii, then by tightness.
		
		\noindent\textit{Tightness at zero.}~We prove tightness at zero, not just on annuli. On the stopped
		interval the identity test $j(s)=s$ yields a decomposition with
		martingale $M_N$, ordinary drift $-p_k V_s$, nonnegative drift
		$p'_k$ and a remainder tending to zero uniformly in probability.
		The martingale has bracket $\int_0^{\cdot\wedge\tau_N}2p_k(s)dt$
		up to a vanishing integrated $L^1$ error and vanishing jumps:
		the corrected test jumps vanish by the endpoint estimate and the
		fine jump sizes. Hence these stopped martingales are tight with
		continuous limits by the martingale increment criterion. For fixed
		$\delta>0$, the part of the integral of $p'_k$ on $s>\delta$ is
		at most $bTk/(2\delta^2)$; the rest is continuous nondecreasing,
		starting at zero and increasing only at $s\le\delta$ before the
		stop. Subtract this latter part from the nonnegative stopped
		radial path and call the remainder $Y_N$. The running-supremum
		reflection estimate from Theorem~\ref{thm:globalseq} gives
		\[
		\sup_{t\le T}|s(t\wedge\tau_N)-Y_N(t)
		-\sup_{v\le t}(-Y_N(v))_+|\le\delta.
		\]
		For these c\`adl\`ag paths let $A$ denote the continuous
		nondecreasing part added to $Y_N$. Nonnegativity bounds $A_t$
		below by the running supremum. The stopped path is at most
		$\delta$ for $dA$-almost every time. When $A_t>0$ choose such
		times $v\le t$ with $A_v$ approaching $A_t$ by continuity of $A$.
		Then $A_v\le\delta-Y_N(v)$, giving the upper bound even if the
		state jumps out of the strip.
		The bounded stopped ordinary drift, the martingale tightness, and
		the uniformly vanishing far part and remainder make $Y_N$ tight
		with continuous limits. The reflection map is Lipschitz in the
		supremum norm; send $\delta\downarrow0$ to get the continuous-limit
		modulus criterion for the stopped radii. Compact containment removes
		the stops in the limit.
		
		\noindent\textit{Boundary occupation.}~To control occupation use the same smooth cutoff $\chi_\delta$ as
		in Theorem~\ref{thm:globalseq}, write
		$I_\delta(s)=\int_0^s\chi_\delta(v)dv$, and choose
		\[
		j_{k,\delta}(0)=0,\qquad
		j_{k,\delta}'(s)=I_\delta(s)/p_k(s)
		=I_\delta(s)/b+\frac{k I_\delta(s)}{2bs}.
		\]
		The last ratio extends smoothly to zero, with $I_\delta(s)=s$
		near zero. For fixed $R,\delta$ these tests and all the required
		spatial derivatives of $j_{k,\delta}(|z|^2)$ are bounded independently
		of $k$ on the stopped ball. Use a smooth extension beyond the
		larger ball. Their supremum on $[0,R+1]$ is bounded by
		$C_R\delta(1+|\log\delta|)$, by the integral estimate in that theorem.
		The corrected generator is $\chi_\delta-V_s I_\delta$ up to the
		already controlled integrated error, and $I_\delta\le2\delta$.
		Stopped Dynkin's formula and the endpoint correction estimate imply
		\[
		\limsup_N\Ex\int_0^{T\wedge\tau_N}\one_{\{s(t)\le\delta\}}dt
		\le C_{R,T}\delta(1+|\log\delta|).
		\]
		The constants here need not be uniform in $R$; for each fixed $R$
		we send $N\to\infty$ before $\delta\downarrow0$. Using continuous
		boundary cutoffs and then compact containment proves zero occupation
		of zero in every subsequential limit. This estimate has no
		stationary-domination input and allows starting at zero.
		
		\noindent\textit{Reflected martingale problem.}~Finally let $j$ be a bounded smooth radial test constant near zero
		and infinity. Its derivatives lie on a positive annulus. There
		$p_k\to b$, $p'_k\to0$ uniformly. Solve the periodic Poisson equation
		$\mathscr H_s\psi=(V_s-W')j'$ from
		Theorem~\ref{thm:radialN}, with compact support in a positive
		annulus. Apply the corrected test $k\widehat\psi_N$ directly on
		the longer clock. Its drift is $\mathcal L_k\psi+e_N^\psi$, with
		integrated error tending to zero by the bounds above; the main
		term equals $\mathscr H_s\psi+O(k)$ on its support. Its endpoints
		are $O_R(k)$ and its expected martingale bracket is $O_R(k)$ by
		Lemma~\ref{lem:uniform} and the moment estimates. Thus the
		angular replacement holds uniformly in probability and in stopped
		$L^1$. The corrected radial-test martingale identities, multiplied
		by bounded continuous functions of finitely many past observations,
		now converge to those with operator $bj''-bW'j'$.
		To remove stopping in these identities, their averaged test
		increments and averaged drift integrals are bounded; the difference
		between stopped and full expressions is bounded by a constant times
		the exit probability. Let $R$ grow using compact containment.
		Continuous-limit tightness and zero boundary occupation allow
		application of Lemma~\ref{lem:recognition}, proving global
		reflection and uniqueness of all subsequential limits.
		
		For precision about initial truncation, choose the initial radial
		bound $R_0$ at a continuity point of the law of $S_0$. The event
		$s(0)\le R_0,\ |d(0)|\le1$ has probability tending to
		$\Prob(S_0\le R_0)$, and on it $|u(0)|$ is bounded. Conditional on
		this event, when its limiting probability is positive, the initial
		radial laws converge to the corresponding conditional law. The auxiliary
		preparation of Lemma~\ref{lem:burn} changes these starting radii
		by $o_P(1)$. The prelimit probability omitted, and the mass omitted
		from the initial mixture of limiting reflected laws, both vanish as
		$R_0\uparrow\infty$. This proves the truncation step even when the
		initial angle has no weak limit.
		
		The residual stopping estimate and compact containment also imply
		$\sup_{t\le T}|u-H_N(z)|\to0$ in probability after the burn-in.
		Local uniform convergence $H_N\to H$ yields joint radial--structural
		convergence. Restore the vanishing burn-in and discard the initial
		truncations as described at the start of the proof. This proves the
		assertion without a stationary probability estimate. The path convergence on this longer clock concerns the radius and structural
		coordinate. The angular variable enters through averages.
	\end{proof}
	
	\paragraph{Integrated long-clock errors and angular averaging.}
	
	For the stopped, prepared process used in the preceding proof, let
	$k=k_N\le1$. The integrated bounds there for powers $p=2,3,4$
	and Cauchy--Schwarz imply an integrated first moment of order
	$\epsilon k^{-1/2}$ on a fixed longer-clock horizon. Dividing the drift
	bound in Lemma~\ref{lem:uniform} by $k$ therefore gives a total
	expected error bounded by a constant times
	\[
	k^{-13}(\epsilon+\epsilon k^{-1/2}+\epsilon^2 k^{-1}
	+\epsilon k^{-3/2})=O(\epsilon k^{-29/2}).
	\]
	The divided bracket error is at most a constant times
	$k^{-13}(\epsilon+\epsilon k^{-1/2}+\epsilon^4k^{-2})$,
	which is $O(\epsilon k^{-15})$ for $0<\epsilon,k\le1$.
	Both bounds vanish under the declared sufficient condition
	$\epsilon=o(k^{20})$. The residual-exit bound is
	$O(\epsilon^4k^{-10}+\epsilon^2k^{-10})$, and the two corrector
	terms at the stopping threshold $|d|\le k^2+O_R(\epsilon^4)$ are
	$O_R(k)$ under the same condition. These estimates apply only after
	the bounded-start preparation and at the stopped radius used in the
	proof.
	
	The angular averaging step on a positive compact annulus can be
	made explicit. For a smooth forcing $f(s,\varphi)$ of zero
	$e^{-V(s,\varphi)}d\varphi$ mean, define
	\[
	g_s(\varphi)=\frac{2s}{b}\int_0^\varphi
	e^{-V(s,v)}f(s,v)\,dv,
	\qquad
	c_s=-\frac{\int_0^{2\pi}e^{V(s,v)}g_s(v)\,dv}
	{\int_0^{2\pi}e^{V(s,v)}\,dv}.
	\]
	Integrate $\partial_\varphi\psi=e^{V}(g_s+c_s)$ and subtract its
	weighted mean. This produces a periodic smooth solution of
	$\mathscr H_s\psi=f$ with bounded derivatives on any such annulus.
	For smooth radially compactly supported forcing in that annulus the
	solution can be extended by zero outside its support. There is no
	uniform-to-origin assertion about this angular inverse: the separate
	occupation estimate and boundary-recognition lemma handle the origin.
	
	\paragraph{Uniform bounds used in the stopped limit.}
	The bracket in Theorem~\ref{thm:globalnoneq} has
	expected increments at most $2bh+o(1)$ on stopped intervals of length
	$h$ because $p_k\le b$ and the error tends to zero in integrated
	absolute mean. A continuous cutoff supported in $[0,2\delta]$, bounded
	by one and equal to one at zero changes its expected time integral by
	at most $T\Prob(\tau_N\le T)$ upon stopping. Take $N\to\infty$ for
	fixed $R$, then $\delta\downarrow0$ and $R\uparrow\infty$. This
	avoids imposing continuity of a first-hitting functional.
	
	\paragraph{Prepared versus unprepared estimates.} Conditional Hoeffding
	applied to the $N$ structural signs gives
	$\Pi_N(|d|>x)\le2\exp(-x^2/(2\epsilon^2))$, using $N\epsilon^4=\epsilon^{-2}$.
	For stationary paths with maximum total jump rate $q_{\max}$,
	reversibility bounds the expected number of entrances to any set $E$
	by $Tq_{\max}\Pi_N(E)$, so the probability of a visit is at most
	$(1+Tq_{\max})\Pi_N(E)$. Integration in $x^2$ gives
	\[
	\Ex_{\Pi_N}\sup_{t\le T}|d_t|^2
	\le 2\epsilon^2\{1+\log[2(1+Tq_{\max})]\}.
	\]
	On $L_N/k$ one may use $q_{\max}\le C\epsilon^{-10}/k+C\epsilon^{-8}$.
	Thus $\epsilon^2\log(1/k)\to0$ suffices for uniform tracking in
	Theorem~\ref{thm:globalmicro}.
	For nonequilibrium preparation use Lemma~\ref{lem:burn}. With
	$\lambda=k/\epsilon^2$, $A'_t=\epsilon^{-2}(k+\chi D_N)\ge\lambda$,
	$q_t=d_0e^{-A_t}$ and $w=d-q_t$, the jump remainder of $|w|^p$ is
	bounded per jump by
	$C_p(|w|^{p-2}+|\Delta w|^{p-2})|\Delta w|^2$, $p=2,3,4$.
	For $j<p$, maximizing $Cx^j-\eta\lambda x^p$ gives an upper bound
	$C_{p,j,\eta}\lambda^{-j/(p-j)}$ (constant if $j=0$). With $j=p-1,p-2$
	and $\epsilon^4\le\lambda^{-1/2}$ this is the Young estimate in that
	lemma. Its scalar integration gives the moment and stopped-supremum
	bounds without a stationary union bound. The radial contribution of
	$q$ is controlled by $\epsilon^{-2}\chi s\le A'_t/c_R$ and
	$\int_0^{t_b}A'_te^{-A_t}dt\le1$; only its amplifying sign is needed
	for the collapsing branch. At the end of the burn-in the cutoff-law
	coupling and moment bounds of the lemma allow bounded-start preparation.
	Initial truncations are removed only after compact containment.
	
	For the stopped test $j(s)=s^2$ in Theorem~\ref{thm:globalnoneq},
	$V_s\ge-\gamma/2-\zeta s/(4b)+23s^2/(15b)$ and $sp'_k\le b/4$.
	Hence $2p_k+2sp'_k-2sp_kV_s$ is bounded above independently of
	the stopping radius. This uniformity permits removal of the radius
	stop after the population limit.
	More explicitly, for bounded starts and the radial exit time $\tau_R$,
	the stopped second-moment bound gives
	$\limsup_{N\to\infty}\Prob(\tau_R\le T)
	\le(\sup_N\Ex s_0^2+CT)/R^2$.
	The limit in $N$ is taken at fixed $R$.
	
	To control approximate reflection, write $S=Y+A\ge0$, where $A$ is
	continuous and nondecreasing, $A_0=0$ and $S\le\delta$
	for $dA$-almost every time. Then $K_t=\sup_{v\le t}(-Y_v)_+$ satisfies
	$K_t\le A_t\le K_t+\delta$. The first inequality follows by
	monotonicity. For the second, take increase times $v\le t$ with
	$A_v$ approaching $A_t>0$ and use $A_v\le\delta-Y_v$.
	The map $Y\mapsto K$ is one-Lipschitz in the uniform norm. The
	part of the boundary drift outside this strip contributes at most
	$bTk/(2\delta^2)$, which vanishes at fixed $\delta$ as $k\to0$.
	
	The occupation test $j'_{k,\delta}=I_\delta/p_k$ extends at zero
	with derivative $j'_{k,\delta}(0)=k/(2b)$. Its generator equals
	$\chi_\delta-V_s I_\delta$. The zero-occupation criterion of
	Lemma~\ref{lem:recognition} then fixes the reflecting boundary.
	
	\begin{corollary}[Departure after initial-layer collapse]
		\label{cor:collapse}
		Under the clock condition of Theorem~\ref{thm:globalnoneq},
		assume $(z(0),u(0))\Rightarrow(z_0,u_0)$.
		If $bc_*u_0\le0$ almost surely, there are deterministic delays on
		the $L_N$ clock tending to zero after which the global radial and
		structural limit is that theorem's reflecting process from $S_0=0$.
		If, on this same branch $bc_*u_0\le0$ almost surely, one also has
		$z_0=0$ almost surely, the unshifted squared-radius paths on the
		longer clock have the same limit. When $u_0\ne0$, convergence of the structural paths to $c_*S/2$ concerns the
		delayed paths only. The time-zero statement for unshifted paths concerns the
		squared radius.
		For initial pairs with $|z_0|>0$ and $bc_*u_0>0$ almost surely,
		the corresponding delayed global limit has
		$S_0=bc_*u_0/2$ as the law of the projected squared radius.
	\end{corollary}
	\begin{proof}
		For the nonpositive-sign branch use the deterministic initial-layer
		limit of Theorem~\ref{thm:layer} at $k=0$. Its squared radius
		converges to zero for every initial radius, and its architecture
		stays $u_0$. The same deterministic-horizon diagonal selection as
		in Theorem~\ref{thm:postlayer} produces delays tending to zero
		on the $L_N$ clock, with shifted initial squared radius tending to
		zero and structural observation converging to $u_0$. Thus the shifted
		pairs satisfy case (ii) of Lemma~\ref{lem:burn}. The burn-in
		makes them aligned, without a nonvanishing radial displacement.
		Apply Theorem~\ref{thm:globalnoneq} and the deterministic-time
		Markov property. If $z_0=0$ on the stated nonpositive-sign branch, case (ii)
		already applies to the original
		initial pairs and its burn-in has uniformly vanishing radial
		supremum. Consequently no additional delay is required for the
		unshifted radial limit (the initial structural coordinate can still
		move by order one). For $|z_0|>0$ and positive sign, the deterministic
		projection instead gives $s_*=bc_*u_0/2>0$ and alignment. Apply
		the same diagonal delay and the aligned global theorem. In all
		cases the longer-clock delay is $k_N$ times the corresponding
		$L_N$-clock delay, hence tends to zero. For collapse from nonzero
		radius, a time-zero displacement precludes an unshifted continuous
		path limit of the same kind. This comparison concerns the longer radial clock.
		Theorem~\ref{thm:escapeorigin} treats the first noise-driven passage under
		its own clock assumptions.
	\end{proof}
	
	The sign restriction on the unshifted conclusion is essential.
	For example, let $k_N=\epsilon^{1/40}$, take balanced spins along
	an admissible even type-size sequence, and choose structural counts
	so that $u(0)\to 2/(bc_*)$. Then $s(0)=0$ and
	$\epsilon/k_N^{20}=\epsilon^{1/2}\to0$, but
	$k_N\log(1/\epsilon)\to0$ as well. Theorem~\ref{thm:escapeorigin}
	below gives an order-one radial displacement in vanishing time on
	this branch. In particular $z_0=0$ alone cannot justify dropping the
	delay.
	
	\subsubsection{Noise and departure from zero}
	The collapse result treats one sign of the initial structural displacement. For
	the opposite sign, a vanishing state can grow from microscopic noise. We
	distinguish the first fluctuation from the later passage to a positive radius.
	
	\begin{theorem}[Noise at the zero-radius start]
		\label{thm:seed}
		In the same tricritical window, assume $k_N\to0$ (no additional
		power condition) and
		$(N^{1/3}M_N(0),N^{1/3}h_N(0))\Rightarrow(X_0,U_0)$.
		On the physical clock $N^{1/3}\tau$ the pair
		$(N^{1/3}M_N,N^{1/3}h_N)$ converges on each fixed horizon to
		\[
		dX_\tau=\tfrac{bc_*U_0}{2}X_\tau d\tau+\sqrt b\,dW_\tau^{(2)},
		\qquad U_\tau=U_0.
		\]
		Brownian innovations are independent of the limiting initial law.
		Conditional on $(X_0,U_0)=(x,u)$, put $\ell=bc_*u/2$.
		Then $X_\tau$ has mean $e^{\ell\tau}x$ and covariance
		$b(e^{2\ell\tau}-1)/(2\ell)\,I_2$ for $\ell\ne0$, and
		$b\tau I_2$ for $\ell=0$. In particular the deterministic zero
		initial layer hides a nondegenerate stochastic seed. On the
		positive-sign branch, in the order of limits $N\to\infty$ first,
		then $\tau\to\infty$, $e^{-\ell\tau}X_\tau$ has the limiting
		conditional law $\mathcal N(x,b I_2/(2\ell))$. From $x=0$ the
		seed direction is uniform on the circle. The seed calculation takes the two limits in order.
		Theorem~\ref{thm:escapeorigin} studies passage to a positive tricritical
		radius under an additional condition on the clock.
	\end{theorem}
	\begin{proof}
		Set $X=z/\epsilon$ and retain $u$ on the clock $\epsilon^2 L_N$.
		The exact generator estimates in Lemma~\ref{lem:replace}
		give on bounded $(X,u)$ sets
		\[
		\epsilon L_N z=\epsilon F(\epsilon X)+
		(bc_N/2)X(u-H_N(\epsilon X))+\epsilon E_N.
		\]
		Here $H_N(\epsilon X)=O_R(\epsilon^2)$ and
		$E_N=O_R(\epsilon+|d|)$. Thus the drift converges to
		$(bc_*/2)uX$. Its bracket is exactly the spin bracket $A_N$, which
		converges to $bI_2$. The structural drift is $-k_N d$, its bracket
		is at most $4\epsilon^2 k_N$, and the cross bracket is zero.
		Jumps vanish (the $X$ jump is at most $2b\epsilon^4$).
		Local generator convergence is uniform over the hidden spin state.
		The limiting martingale problem has a unique nonexplosive solution:
		$U$ is constant and the equation for $X$ is linear with finite
		random initial coefficient. For compact containment first restrict to
		$|X(0)|+|u(0)|\le R_0$, then stop when $|u|\ge R_0+1$ or
		$|X|\ge R>R_0$. For fixed $R$ the stopped structural drift and
		bracket tend uniformly to zero. Doob's inequality therefore makes
		the probability of a structural exit before the state exit and
		the horizon tend to zero. On this structural region the limiting generator of $1+|X|^2$
		is bounded by $C_{R_0}(1+|X|^2)$, with the same bound plus one for
		the prelimit at each fixed state stop for large $N$. Stopped Dynkin
		and Gronwall, then increasing the state bound and removing the
		initial truncation, give compact containment. Bounded local
		coefficients and vanishing jumps identify the diffusion by the
		usual stopped martingale convergence argument. Solving its linear
		equation gives the stated mean and covariance. For $\ell>0$,
		$e^{-\ell\tau}X_\tau=x+\sqrt b\int_0^\tau e^{-\ell v}dW_v$,
		which converges in conditional $L^2$ with the indicated Gaussian
		law. Rotation invariance of a centered isotropic normal gives the
		direction statement. These finer-scale limits cannot be substituted
		for a uniform-in-$N$ bound over divergent $\tau$.
	\end{proof}
	
	\begin{theorem}[Noise-driven escape from zero]
		\label{thm:escapeorigin}
		Assume $k_N>0$, $k_N\to0$, and $k_N\log(1/\epsilon)\to0$ in the
		tricritical parameter window. Suppose $z(0)\to0$ in probability and
		$u(0)\Rightarrow U_0$ with $bc_*U_0>0$ almost surely. No finer-scale
		rate for the initial state is required. On the initial-layer clock
		$\tau$ (physical time $N^{1/3}\tau$), use the first hitting time of
		\[
		s\ge bc_Nu(0)/8
		\]
		when the right side is positive. Set the time to zero for a nonpositive
		threshold and use $+\infty$ if a positive threshold is never hit.
		Use the finite observation time obtained by capping this passage at
		$C_N\log(1/\epsilon)$, where $C_N\to\infty$ is chosen in the proof.
		The probability of capping tends to zero. For every $\eta>0$
		there is a finite $C_\eta$ such that the limsup probability of
		a first passage later than $C_\eta\log(1/\epsilon)$ is at most
		$\eta$. The capped time is $o_P(\epsilon^{-2})$. At this time
		$u-u(0)\to0$ in probability and $s-bc_Nu(0)/8\to0$ in probability.
		There exist subsequent stopping delays tending to zero in probability
		on the $L_N$ clock, at which
		\[
		(s,u,d)\Rightarrow (bc_*U_0/2,U_0,0).
		\]
		The delay may include a deterministic post-hit adjustment horizon.
		If also $\epsilon/k_N^{20}\to0$, the longer-clock radial--structural
		paths shifted to these delays converge to the global reflecting
		realization in Theorem~\ref{thm:globalnoneq} with initial squared
		radius $S_0=bc_*U_0/2$. The unshifted radial paths cannot be tight in
		$J_1$ on intervals containing zero. This identifies radial departure,
		not the limiting angular seed at the positive-radius endpoint or a
		sharp logarithmic escape-time distribution.
	\end{theorem}
	\begin{proof}
		Write $\ell_N=\log(1/\epsilon)$ and work in the initial-layer time
		with generator $\epsilon^2 L_N$. First localize $bc_*u(0)$ in an
		arbitrary compact interval $[a,A]\subset(0,\infty)$; eventually
		$bc_Nu(0)$ is bounded away from zero and infinity there. Restrict also
		to starts below the positive threshold; discarded starts have
		vanishing probability under this truncation. For a sufficiently small
		fixed structural tolerance $\eta>0$ depending on $a,A$, stop at the
		first time the threshold is hit or $|u-u(0)|\ge\eta$. On this stopped
		region $z,u,d$ are bounded, and $bc_Nd\ge m_0>0$ uniformly for all
		large $N$. Indeed $bc_NH_N(z)\le (bc_N^2/2)s$ since
		$x\tanh x\ge0$ and $|\tanh x|\le |x|$, with the inequality obtained
		by multiplying $H_N$ by $bc_N$; below the threshold
		$(bc_N^2/2)s\le (bc_N^2/16)bc_Nu(0)$ and $bc_N^2\to4$.
		Choose $\eta$ small enough to preserve the remaining positive margin.
		On this region the structural drift on the layer clock has size at
		most $C k_N$ and its bracket intensity at most $4k_N\epsilon^2$.
		Over $C_1\ell_N$ units of layer time the stopped structural displacement
		therefore tends uniformly to zero in probability for every fixed
		$C_1$. This follows from $k_N\ell_N\to0$ and Doob's inequality. Hence
		structural exit before the radial hit or the time horizon is unlikely.
		
		To prove the hit is not delayed indefinitely by the zero initial
		state, use the smooth $N$-dependent test
		\[
		f_\epsilon(z)=\log(|z|^2+\epsilon^2).
		\]
		The first, second and third spatial derivatives have bounds
		$C_j\epsilon^{-j}$ for $j=1,2,3$. In two dimensions
		$\Delta f_\epsilon=4\epsilon^2/(s+\epsilon^2)^2$.
		Using the drift and bracket of Lemma~\ref{lem:replace}, Taylor's
		formula on the layer clock gives, on the stopped region,
		\begin{equation*}
			\epsilon^2 L_N f_\epsilon
			=bc_N d\frac{s}{s+\epsilon^2}
			+\frac{2b\epsilon^4}{(s+\epsilon^2)^2}+O(\epsilon).
		\end{equation*}
		For the drift error, $\epsilon^2\nabla f_\epsilon\cdot(F+E_N)$
		is $O(\epsilon)$. The bracket matrix error $O(\epsilon)$ gives
		$O(\epsilon)$ after multiplication by $\epsilon^2$ and the Hessian.
		The cubic jump remainder is bounded by $C\epsilon^{-3}\epsilon^5$
		times the layer-clock trace bracket $O(\epsilon^2)$, hence is
		$O(\epsilon^4)$. Structural events leave this test unchanged.
		The first nonnegative leading term is at least $m_0/2$ for
		$s\ge\epsilon^2$; the second is at least $b/2$ for
		$s\le\epsilon^2$. For large $N$ the drift is therefore bounded
		below by a fixed $m>0$ everywhere up to the stop, including at zero.
		The bracket intensity of the test is bounded by a constant independent
		of $N$: its Lipschitz bound is $C/\epsilon$ and the layer-clock
		state trace bracket is $O(\epsilon^2)$.
		
		Before the hit the total possible increase of $f_\epsilon$ from its
		initial value is at most $2\ell_N+C$ on the truncation. Choose a fixed
		$C_1$ with $m C_1>3$. On the event of no hit and no structural exit
		by $T_N=C_1\ell_N$, the stopped martingale of $f_\epsilon$ must
		therefore be at most $2\ell_N+C-m T_N$. Its second moment is at
		most $C T_N$. Chebyshev's inequality bounds this event by
		$O(1/\ell_N)$. Together with the structural exit estimate, this proves
		that the radial hit occurs by $C_1\ell_N$ with probability tending to
		one under the truncation. Overshoots of $s$ at the hit tend uniformly
		to zero by the spin jump bound on the compact region. The structural
		coordinate there differs from its initial value by $o_P(1)$.
		Removing the truncation by tightness and strict positivity of $bc_*U_0$
		gives the claimed $O_P$ bound and convergence of the two hit readouts.
		For a bounded stopping time version, cap the hitting time at
		$C_N\ell_N$ with $C_N\to\infty$ so slowly that
		$k_N C_N\ell_N\to0$ and $\epsilon^2 C_N\ell_N\to0$; the probability
		of truncating a hit tends to zero. This minimum of the first passage time and a deterministic
		cap is a bounded stopping time. It defines the readouts even for
		a positive threshold beyond the finite state space. In the remainder
		of the proof the hit denotes this capped time.
		
		At the hit the pair of radial and structural observations converges
		to $(bc_*U_0/8,U_0)$. The finite-layer theorem
		\ref{thm:layer} applies after the bounded stopping time by the
		strong Markov property. Its proof is uniform on compact initial sets;
		for the radial and structural coordinates it depends only on the
		initial $s,u$, since their limiting scalar equations are independent
		of angle. Equivalently one can use compactness of the hit state vectors
		and apply that theorem to each subsequential initial-vector law.
		The limiting zero-clock logistic equation starts at a positive
		radius and converges to $bc_*U_0/2$ with $u=U_0$. Choose a deterministic
		additional layer horizon tending to infinity by the endpoint
		diagonal argument of Theorem~\ref{thm:postlayer}, so slowly
		that its product with $\epsilon^2$ vanishes. The resulting shifted
		pair has the stated convergence, with residual tending to zero.
		The total delay is a bounded stopping time for each $N$ and is
		$o_P(1)$ on the $L_N$ clock. Under the further power condition the
		aligned global theorem applies to its law, again by the strong
		Markov property. Multiplication by $k_N$ converts this delay to
		vanishing longer-clock time. Since the initial radii tend to zero
		but the radii at the vanishing delayed times tend to a strictly
		positive law, the necessary right-continuity tightness condition at
		time zero fails for the unshifted paths.
	\end{proof}
	
	\Needspace{51\baselineskip}
	\subsubsection{The quartic scale at the tricritical origin}
	If both initial observations vanish, the first visible fluctuations can occur
	on a finer scale. We return to the quartic scaling at the degenerate parameter
	value and track both coordinates over finite time.
	
	\begin{theorem}[Quartic scaling at the degenerate origin]
		\label{thm:quarticorigin}
		In the tricritical window let $a_N N^{1/2}=k_N/\epsilon\to\theta$
		with $0\le\theta<\infty$. Suppose
		$(N^{1/4}M_N(0),\sqrt N h_N(0))\Rightarrow(X_0,Y_0)$.
		On the physical clock $N^{1/2}t$ these two observations converge
		on each fixed horizon to the unique nonexplosive diffusion
		\begin{align*}
			dX_t&=[(bc_*/2)Y_t X_t-|X_t|^2X_t]dt+\sqrt b\,dW_t^{(2)},\\
			dY_t&=\theta[-Y_t+(c_*/2)|X_t|^2]dt+\sqrt{2\theta}\,dB_t,
		\end{align*}
		with independent Brownian drivers independent of the limiting initial
		law. At $\theta=0$, $Y$ is frozen. The state noise does not vanish
		even from $X_0=Y_0=0$. The result concerns finite mesoscopic horizons at $bc_*^2=4$. The longer clock
		gives the sextic radial limit under its own assumptions.
	\end{theorem}
	\begin{proof}
		Use the exact spin conditional mean in
		Theorem~\ref{thm:tricriticaldyn}, now with observation
		$X=N^{1/4}M_N$ and $Y=\sqrt N h_N$. The scaled parameter deviation
		is $\sqrt N(\beta_N-2/b)=\gamma\epsilon\to0$, and $c_N\to c_*$.
		The cubic Taylor computation in
		Theorem~\ref{thm:adaptive_dyn}, which is local and does not
		require its global coercivity assumption, gives spin drift
		$(bc_*/2)Y X-|X|^2X$ and bracket $bI_2$. The finite self-removal
		error is $O(N^{-1/4})$ on this clock, uniformly in the fine spin
		state. For each structural bit the exact resampled mean is
		$\tanh(c_N|M_N|^2/2)$. Thus the structural drift is
		$a_NN^{1/2}[\sqrt N\tanh(c_N|M_N|^2/2)-Y]$, and its bracket is
		$2a_NN^{1/2}[1-h_N\tanh(c_N|M_N|^2/2)]$. These converge to the
		claimed coefficients uniformly on compact observed sets. Distinct
		update types have zero cross bracket, and both maximal jump sizes
		tend to zero. This proves local generator convergence.
		
		The missing global coercivity at equality is handled dynamically.
		For $\theta>0$ let $s_X=|X|^2$ and
		$\mathcal U=1+s_X+(b/\theta)Y^2$. The limiting generator gives
		\[
		\mathcal L\mathcal U=-2(s_X-bc_*Y/2)^2+4b\le4b,
		\]
		using $bc_*^2=4$. The function is proper and the coefficients are
		locally Lipschitz. For $\theta=0$ use $\mathcal U=1+s_X+Y^2$;
		its drift is $bc_*Y s_X-2s_X^2+2b\le (b/2)Y^2+2b$.
		At fixed stopping levels the prelimit generator on the respective
		quadratic test converges uniformly, so the same upper bound with
		an added constant holds for large $N$ at each level. The stopped
		Dynkin--Gronwall and initial-truncation argument proves compact
		containment and nonexplosion. The local martingale problems converge
		and the limiting one is unique, proving path convergence. The
		state's quadratic variation is $bI_2dt$, hence a path starting at
		the origin cannot be identically zero on any nontrivial interval.
		At positive $\theta$, the formal quartic potential after integration
		of $Y$ has no confining state term at equality: the local density
		$\exp(-(|X|^4/(2b))+(c_*/2)Y|X|^2-Y^2/2)$ integrates to a constant
		in $X$, since $bc_*^2=4$. We use this expression only as a local density. The finite-horizon Lyapunov estimate justifies the limit.
	\end{proof}
	
	\begin{remark}[From equilibrium to boundary behavior]
		\label{rem:criticaldyn-status}
		The sextic angular term affects equilibrium at tricriticality.
		The speed of structural updates can vary at fixed
		equilibrium. Averaging over the fast variables
		\cite{DaiPraTovazzi2019,Katzenberger1991,FreidlinWentzell1993}
		identifies the interior motion. At zero, Theorem~\ref{thm:globalmicro}
		uses the microscopic chain, localization
		\cite[Chapter~4, Section~6]{EthierKurtz1986} and the reflection
		argument of Lemma~\ref{lem:recognition} to rule out boundary holding.
	\end{remark}
	
	\startpart{Transport and phase response in packaging systems}{part:transport}
	
	\section{Marked interactions and transport in package assemblies}
	\label{sec:marked-transport}
	
	The marked channels in CD2 can carry opposite currents even when their
	sum gives a reversible state process. We quantify the irreversibility
	hidden by omitting the marks (Theorem~\ref{thm:entropy}) and show how a
	selective change in rates distinguishes mechanisms with the same
	passive occupation law (Theorem~\ref{thm:driventransport}).
	
	\subsection{Response to perturbations of marked rates}
	\label{sec:marked-response}
	Fix the clock and allowed perturbations. We use marked versions of the
	likelihood-score and semigroup identities~\cite{BaiesiEtAl2009} to determine when
	the response passes to a collective limit.
	
	\begin{theorem}[Marked response at finite times]
		\label{thm:marked-response}
		Let $X$ be a finite admitted state space and $q_e(x,y)$, $x\ne y$,
		nonnegative rates with a finite retained channel set. Write
		$L f(x)=\sum_{e,y\ne x}q_e(x,y)(f(y)-f(x))$ and $P_t=e^{tL}$.
		For a bounded measurable deterministic input $w(t)$ and bounded channel field
		$a_e(x,y)$, perturb the rates on the given observation clock by
		$q_e^h(t,x,y)=q_e(x,y)e^{h w(t)a_e(x,y)}$. Put
		\[
		B f(x)=\sum_{e,y\ne x}q_e(x,y)a_e(x,y)(f(y)-f(x)).
		\]
		Keep the initial law $\mu$ fixed. For a terminal state test $f$, the
		response is
		\begin{equation}\label{eq:response}
			\left.\partial_h\Ex^h_\mu f(X_t)\right|_{0}
			=\int_0^t w(s)\mu P_s B P_{t-s}f\,ds
			=\Ex_\mu[f(X_t)\mathcal S_t],
		\end{equation}
		where the marked score martingale is
		\[
		\mathcal S_t=\sum_{s\le t:\,\mathrm{jump}}w(s)a_{e_s}(X_{s-},X_s)
		-\int_0^t w(s)\sum_{e,y\ne X_s}q_e(X_s,y)a_e(X_s,y)\,ds.
		\]
		In particular the squared response is bounded by
		$\Var_\mu(f(X_t))\Ex_\mu\langle\mathcal S\rangle_t$, with
		\[
		\langle\mathcal S\rangle_t=
		\int_0^t w(s)^2\sum_{e,y\ne X_s}q_e(X_s,y)a_e(X_s,y)^2\,ds.
		\]
		If $\pi>0$ is a stationary law, define $L^*$ as the adjoint in
		$L^2(\pi)$. For the potential perturbation
		$a_e(x,y)=(V(y)-V(x))/2$ on \emph{all} marks, the stationary response
		kernel is
		\[
		R_{V,f}(t)=\pi BP_tf
		=-\tfrac12\langle(L+L^*)V,P_tf\rangle_\pi.
		\]
		For a reversible aggregate generator this is exactly
		$-\frac{d}{dt}\langle V,P_tf\rangle_\pi$. In the nonreversible case
		one cannot generally replace $(L+L^*)/2$ by $L^*$ in this identity.
	\end{theorem}
	\begin{proof}
		Bounded finite rates and fields allow differentiation of the
		finite-dimensional evolution operator by variation of constants,
		giving the first equality in \eqref{eq:response}. On marked jump
		paths the likelihood relative to the unperturbed path law is
		\[
		\exp\left(h\sum_{s\le t}w(s)a_{e_s}(X_{s-},X_s)
		-\int_0^t\sum_{e,y}q_e(X_s,y)(e^{hw(s)a_e(X_s,y)}-1)ds\right),
		\]
		where the time sum is over jumps and the rate sum excludes the
		current state. The jump count is bounded in law by a Poisson variable
		of finite mean in a bounded parameter interval. Thus differentiation
		under expectation is justified, giving the second equality and the
		score martingale. The bracket follows by compensating its squared
		jumps. Centering the terminal test and applying Cauchy--Schwarz proves
		the response bound. Under stationarity the aggregate reversed rates
		are $q^*(x,y)=\pi(y)q(y,x)/\pi(x)$, with equal outgoing totals for
		$L$ and $L^*$. Expanding the incoming and outgoing terms of $B^*1$
		for the potential field gives $-(L+L^*)V/2$. Finally differentiation
		of the correlation gives $\langle L^* V,P_tf\rangle_\pi$, proving
		the reversible identity. Reversibility of each mark is not required
		for that aggregate potential-perturbation identity.
	\end{proof}
	
	\begin{proposition}[Response recovery by selective pulses]
		\label{prop:pulserigidity}
		Let $m:X\twoheadrightarrow Y$ be an exact Markov factor of $L$ in
		the sense of the finite lumpability criterion, with pullback $m^*$.
		Fix a field $a$ as above. A common coarse derivative operator $\bar B$
		represents the first-order responses of all coarse terminal tests for every
		fine starting state and every input pulse if and only if $B m^*=m^*\bar B$.
		Equivalently, $B$ preserves the pullback space. This tests first-order compatibility, not exact descent at
		nonzero $h$.
		If $\pi>0$ is stationary, define the directed marked flux
		$F_e(x,y)=\pi(x)q_e(x,y)$. Fix one mark and one unordered pair
		$\{x,y\}$. An infinitesimal symmetric rate pulse (field one on both
		orientations, zero elsewhere) has initial kernel on $1_{\{y\}}$
		equal to $F_e(x,y)-F_e(y,x)$. An antisymmetric pulse (fields $+1,-1$
		on $x\to y,y\to x$) has kernel $F_e(x,y)+F_e(y,x)$. Thus with full
		labelled state readout, known stationary probabilities, and selective
		fields on each marked pair, the zero-lag response kernels recover all
		marked rates, even when the aggregate generator is reversible.
	\end{proposition}
	\begin{proof}
		Intertwine the semigroups and insert the assumed derivative
		intertwining into \eqref{eq:response} for sufficiency. Necessity
		follows using constant input and taking $t^{-1}$ times the response
		as $t\downarrow0$: the limit is $Bm^*f$ at each fine initial point.
		It must be constant on each observation fiber, and surjectivity
		then gives a unique derivative operator on the coarse functions.
		For the recovery claim, $P_0=I$; expand $\pi B1_{\{y\}}$ with each
		of the two specified fields. Taking the half-sum and half-difference
		recovers both oriented fluxes; dividing by the corresponding positive
		stationary probabilities recovers the rates. No conclusion about
		recovery from coarse passive correlations is implied.
	\end{proof}
	For instance take $X=\{a,b,c\}$ with unit aggregate rates on
	all distinct pairs, and split the aggregate by marking the pair
	$\{a,c\}$ separately from the other pairs. The quotient with
	blocks $\{a,b\},\{c\}$ is exact for the aggregate. A selective
	symmetric pulse on the marked $\{a,c\}$ pair gives distinct
	initial response kernels at $a$ and $b$ for the indicator of
	$\{c\}$. The response need not descend even when the passive law
	does.
	
	\begin{theorem}[Collective response from score fluctuations]
		\label{thm:tangent}
		Consider a finite-channel density-dependent realization with observed
		nonzero jumps $\nu_e/N$ at rates $N\beta_{e,N}(y)$, including its retained
		marks as in the adaptive inventory theorem. All observed states lie
		in a common compact set, and the nonnegative rates obey
		$\sup_y|\beta_{e,N}(y)-\beta_e(y)|\le C/N$ on that set. Assume $\beta_e$
		extend as $C^2$ functions on a neighborhood of the compact convex hull,
		and the limiting equation $\dot y=F(y)=\sum_e\nu_e\beta_e(y)$ is
		well posed there on $[0,T]$. Assume deterministic initial observations
		with $\sqrt N(Y_N(0)-y(0))\to z_0$. Multiply each admitted intensity
		by $e^{h w(t)a_e(Y_N)}$, with continuous bounded input $w$ and smooth
		bounded fields $a_e$. Keep the initial observations fixed as $h$ varies.
		For a $C^2$ terminal function $f$ on a neighborhood of the compact
		convex hull, one has
		\begin{equation}\label{eq:tangent}
			\lim_N\left.\partial_h\Ex^h f(Y_N(t))\right|_0
			=Df(y(t))r(t),\qquad
			\dot r=DF(y)r+w(t)\sum_e\nu_e\beta_e(y)a_e(y),\quad r(0)=0.
		\end{equation}
		The right side is also the derivative of the limiting perturbed ODE
		with vector field
		\[
		F_h(t,y)=\sum_e\nu_e\beta_e(y)e^{hw(t)a_e(y)},
		\]
		on a well-posed neighborhood for small $h$. This conclusion does not
		follow from convergence of unperturbed state observations alone.
	\end{theorem}
	\begin{proof}
		On the unperturbed observation clock let $Z_N=\sqrt N(Y_N-y)$ and
		$U_N=N^{-1/2}\mathcal S$ with the marked score in Theorem~\ref{thm:marked-response}
		(using the bounded state-dependent fields there). The joint martingale
		innovations have bracket density
		\[
		\sum_e\beta_{e,N}(Y_N)
		\begin{pmatrix}\nu_e\\ w a_e(Y_N)\end{pmatrix}
		\begin{pmatrix}\nu_e\\ w a_e(Y_N)\end{pmatrix}^{\!\mathsf T}.
		\]
		All entries are bounded and jumps are $O(N^{-1/2})$. The master
		finite-time estimate gives $Y_N\to y$ uniformly in probability.
		Lipschitz drift comparison, Gronwall and the martingale fourth-moment
		inequality give $\sup_N\Ex\sup_{s\le T}(|Z_N(s)|^4+|U_N(s)|^4)<\infty$:
		the martingale fourth moments are bounded by a constant times the
		expected squared integrated bracket plus the expected sum of fourth
		powers of jumps, the latter $O(N^{-1})$ (rates $O(N)$). The finite
		rate bias contributes only $O(N^{-1/2})$ to the fluctuation drift.
		Taylor's formula gives an integrated linearization remainder bounded
		in expectation by $C N^{-1/2}\int_0^T(1+\Ex |Z_N|^2)ds$.
		The joint martingale FCLT, using the convergent deterministic bracket
		and vanishing jumps, and the linear integral equation yield the joint
		limit
		\begin{align*}
			dZ&=DF(y)Z\,dt+\sum_e\nu_e\sqrt{\beta_e(y)}\,dW^e,\\
			dU&=w(t)\sum_e a_e(y)\sqrt{\beta_e(y)}\,dW^e,\\
			(Z(0),U(0))&=(z_0,0).
		\end{align*}
		The Brownian drivers are the same for both equations. Their cross
		bracket is precisely the forcing term in \eqref{eq:tangent}.
		It\^o's product formula shows $\Ex[Z(t)U(t)]=r(t)$. By the score
		identity the microscopic derivative is
		$\Ex[\sqrt N(f(Y_N)-f(y))U_N]$ since $\Ex U_N=0$.
		The Taylor remainder tends to zero by the fourth-moment bounds and
		the leading product is uniformly integrable by those bounds.
		Joint weak convergence now yields \eqref{eq:tangent}.
		Differentiation of the finite-dimensional perturbed integral equation
		by the usual difference-quotient and Gronwall argument gives the
		same tangent equation. This proves the interchange in this particular
		class, without a uniform differentiability assertion about all limits.
	\end{proof}
	
	Wang and Rathinam study likelihood-ratio sensitivity under system-size
	scaling in chemical kinetics~\cite{WangRathinam2016}. We allow each
	retained intensity to have its own state-dependent weight under a
	common time signal. The joint state and score limit identifies the
	derivative for a smooth terminal test with the forced linearized
	equation. The argument assumes compactness and finitely many channels.
	Unbounded reaction networks and comparisons of estimator efficiency
	require separate analyses.
	
	\subsection{Irreversibility lost by hiding interaction marks}
	\label{sec:irreversibility}
	For each state-changing jump keep its channel and use the same label on
	reversal. We exclude null updates. Coarse graining can hide entropy production~\cite{Esposito2012}.
	Path relative entropy~\cite{LebowitzSpohn1999,FalascoEsposito2025}
	measures the time asymmetry lost under reduction. Interpreting it
	thermodynamically requires physical marks and rates.
	
	\begin{theorem}[Irreversibility lost under projection]
		\label{thm:entropy}
		\textup{(i)}~On a finite admitted state space with finitely many marks,
		let $\pi>0$ be stationary for the aggregate generator $L=\sum_e L_e$. Assume each mark has symmetric
		support: $q_e(x,y)>0$ if and only if $q_e(y,x)>0$, for $x\ne y$.
		Set $F_e(x,y)=\pi(x)q_e(x,y)$, $F=\sum_e F_e$ and define
		\[
		\sigma_{\rm m}=\sum_{e,x\ne y} F_e(x,y)\log\frac{F_e(x,y)}{F_e(y,x)},
		\qquad
		\sigma_{\rm a}=\sum_{x\ne y} F(x,y)\log\frac{F(x,y)}{F(y,x)}.
		\]
		Terms with both fluxes zero are omitted throughout. These are
		nonnegative and are the stationary path relative entropies per unit
		time for the marked and aggregate observations, respectively.
		For $F(x,y)>0$, define the conditional channel distribution
		$p_e^{xy}=F_e(x,y)/F(x,y)$. The exact loss is
		\begin{equation}\label{eq:markloss}
			\sigma_{\rm m}-\sigma_{\rm a}
			=\sum_{x\ne y}F(x,y)D_{\rm KL}(p^{xy}\Vert p^{yx}).
		\end{equation}
		It vanishes precisely when each active ordered pair has the same
		conditional mark distribution in both directions.
		
		\noindent\textup{(ii)}~For a surjective observation $m:X\to Y$, put $X_i=m^{-1}(i)$ and
		$G_{ij}=\sum_{x\in X_i,y\in X_j} F(x,y)$, $i\ne j$.
		The flux irreversibility $\sigma_{\rm f}=\sum_{i\ne j}G_{ij}\log(G_{ij}/G_{ji})$
		satisfies $0\le\sigma_{\rm f}\le\sigma_{\rm a}\le\sigma_{\rm m}$.
		More precisely the loss $\sigma_{\rm a}-\sigma_{\rm f}$ equals the
		sum of internal-fiber irreversibilities and
		\[
		\sum_{i\ne j}G_{ij}D_{\rm KL}(r^{ij}\Vert\widetilde r^{ij}),\quad
		r^{ij}_{xy}=F(x,y)/G_{ij},\quad
		\widetilde r^{ij}_{xy}=F(y,x)/G_{ji},
		\]
		where the distributions are indexed by $x\in X_i,y\in X_j$.
		Equality $\sigma_{\rm f}=\sigma_{\rm a}$ holds precisely when all
		internal aggregate fluxes balance and all the displayed conditional
		distributions agree for pairs of positive flux. When $m$ is
		an exact Markov factor, $G_{ij}=\bar\pi_i\bar q(i,j)$ and
		$\sigma_{\rm f}$ is the stationary path relative entropy per unit time
		of that coarse process. Without exact autonomy, the coarse path
		relative entropy on $[0,T]$ is bounded above by $T\sigma_{\rm a}$
		by data processing, but is not identified here with $T\sigma_{\rm f}$.
	\end{theorem}
	\begin{proof}
		\textit{(i)}~Under stationary initialization, the reversed marked process has
		rates $q_e^*(x,y)=F_e(y,x)/\pi(x)$. The total escape rate agrees with
		that of the forward process at every state by aggregate stationarity.
		The stationary marked path log likelihood relative to its reversal
		is therefore the sum of $\log(F_e(x,y)/F_e(y,x))$ over the marked
		jumps. Taking expectations over $[0,T]$ gives $T\sigma_{\rm m}$.
		The identical argument for the aggregate gives $T\sigma_{\rm a}$.
		Nonnegativity also follows directly by grouping opposite directed
		fluxes into $(a-b)\log(a/b)\ge0$.
		Write $F_e(x,y)=F(x,y)p_e^{xy}$ and expand the logarithm to obtain
		\eqref{eq:markloss}. Relative entropy is zero exactly for equal
		probability distributions. \par
		\noindent\textit{(ii)}~Apply the same expansion to the groups of
		ordered cross-fiber pairs; the internal-fiber terms are paired to show
		nonnegativity and the claimed equality criterion. Strong lumpability
		makes $\sum_{y\in X_j}q(x,y)=\bar q(i,j)$ for every $x\in X_i$,
		so the quotient is stationary and Markov with the stated fluxes.
		For a general $m$, the full path observation commutes with reversal;
		the finite-horizon data-processing inequality gives the asserted bound.
		This argument does not impose Markovian holding times on the observed
		nonautonomous process.
	\end{proof}
	
	The relative-entropy chain rule~\cite[Theorem~2.5.3]{CoverThomas2006}
	gives both flux decompositions. Conditioning
	stationary directed flux on its endpoints isolates the mark law. Grouping by
	distinct observed endpoint blocks instead leaves the internal currents and a
	conditional edge law. The latter calculation has a coarse Markov path
	interpretation only after exact Markov descent. This separates equality tests
	within the established theory of coarse-grained entropy
	production~\cite{Esposito2012,LebowitzSpohn1999}.
	
	\begin{proposition}[Fluctuation symmetry and hidden marks]
		\label{prop:fluctsym}
		Assume the hypotheses of Theorem~\ref{thm:entropy} and aggregate
		irreducibility. Let $A_T$ denote the marked path log likelihood against
		reversal on $[0,T]$, with initial law $\pi$. Then
		$\Ex_\pi e^{-kA_T}=\Ex_\pi e^{-(1-k)A_T}$ for every real $k$ and
		$T\ge0$. Its long-time scaled log moment-generating function equals
		the principal eigenvalue of the finite tilted operator
		\[
		(L_k f)(x)=\sum_{e,y\ne x}q_e(x,y)e^{-k\ell_e(x,y)}f(y)
		-\sum_{e,y\ne x}q_e(x,y) f(x),
		\quad \ell_e(x,y)=\log\frac{F_e(x,y)}{F_e(y,x)}.
		\]
		In particular the entire unperturbed aggregate path law need not
		identify even this symmetry-compatible fluctuation spectrum.
	\end{proposition}
	\begin{proof}
		The finite-horizon marked path likelihood satisfies
		$A_T(\mathrm{rev}\,\omega)=-A_T(\omega)$. The finitely many
		active increments are bounded and the jump count is dominated by
		a Poisson variable, so all real exponential moments are finite.
		Changing variables by the reversal involution gives the finite-time
		moment identity. Conditioning
		on the first jump gives $\Ex_\pi e^{-kA_T}=\pi e^{TL_k}1$.
		$L_k$ is an irreducible Metzler matrix; shifting its diagonal by a
		sufficient constant and applying Perron--Frobenius identifies the
		long-time growth with its principal eigenvalue. The finite-time
		symmetry transfers to this eigenvalue. To see non-determination,
		use the parallel two-state channels of the next example, which have
		identical aggregate laws and different derivatives at $k=0$ of the
		principal eigenvalue (explicitly computed there).
	\end{proof}
	
	\begin{example}[Unbounded hidden irreversibility]
		\label{ex:hidden-irreversibility}
		Give a binary carrier state two distinct native channel labels $+$ and
		$-$ (both have the same write support). For a constant $a>0$ and
		$|\delta|<a$ the $+$ rates $0\to1,1\to0$ are $a+\delta,a-\delta$;
		the $-$ rates are $a-\delta,a+\delta$. All admitted states, aggregate
		rates $2a$, and stationary probabilities $(1/2,1/2)$ are independent
		of $\delta$. The entire unmarked path law is identical for every
		initial law. The aggregate irreversibility is zero while
		\[
		J_+(0,1)=\delta=-J_-(0,1),\qquad
		\sigma_{\rm m}=2\delta\log\frac{a+\delta}{a-\delta}.
		\]
		This tends to infinity as $\delta\uparrow a$ while the aggregate
		rates stay fixed. Selectively multiply the $+$ channel by $e^h$.
		Starting in the unperturbed stationary law, the derivative of the
		probability of state $1$ at time $t$ is
		$\delta(1-e^{-4at})/(4a)$, since its tangent equation is
		$r'=\delta-4ar$ and $r(0)=0$. Even passive equality of complete
		state paths does not determine selective response.
		
		For $N$ independent copies with unit normalization the empirical
		state process has the same aggregate law for all $\delta$ at every
		$N$, and its deterministic collective response equals this formula.
		Marked entropy production is $N\sigma_{\rm m}$. Also, with
		$\ell=\log((a+\delta)/(a-\delta))$, the tilted generator of a single
		copy has diagonal $-2a$ and equal off-diagonal entries
		$(a+\delta)e^{-k\ell}+(a-\delta)e^{k\ell}$. Its principal eigenvalue is
		\[
		\Lambda(k)=(a+\delta)e^{-k\ell}+(a-\delta)e^{k\ell}-2a.
		\]
		The constant vector is an eigenvector, so the same formula gives
		$T^{-1}\log\Ex e^{-kA_T}$ for stationary initialization at every
		$T>0$. This verifies $\Lambda(k)=\Lambda(1-k)$ and
		$-\Lambda'(0)=\sigma_{\rm m}$ directly. These witnesses concern the
		retained marked temporal law, not non-determination by bare incidence
		alone; the channel field and time-reversal convention are fixed.
	\end{example}
	
	\subsection{Retained outputs and selective probes}\label{sec:selective-response}
	Hiding marks can change the measured irreversibility. We ask which outputs
	preserve it and how many selective probes recover the missing fluxes.
	
	\begin{corollary}[Retaining resilience and irreversibility]
		\label{cor:retention}
		\textup{(i)}~Augment a finite controlled experiment contract with the functional
		readout and admitted shock and repair kernels of a finite resilience
		comparison. Push the initial law forward to the quotient of
		Theorem~\ref{thm:instrument}. Every bounded measurable payoff of the
		retained transcript then has the same law on the quotient and on the fine
		process. For a finite continuous-time horizon with the full piecewise-constant
		readout recorded, examples include a survival indicator and a bounded
		dwell-time recovery cost. Its optimal value over common retained-history
		policies and the corresponding minimax values over common declared
		shock menus are also unchanged.
		
		\noindent\textup{(ii)}~Consider a stationary jump law on a finite state space, with
		finitely many marks, positive stationary distribution $\pi$ and
		symmetric support for each mark. There is an augmented
		finite experiment contract whose universal quotient retains the full marked
		path irreversibility, its additive fluctuations and its finite-horizon relative
		entropy to reversal.
		In addition to the mark of every actual jump record the value
		\[
		a_e(x,y)=\log\frac{\pi(x)q_e(x,y)}{\pi(y)q_e(y,x)}.
		\]
		Keep such events even if the coarse state is unchanged, distinguish
		null proposals, and reverse the recorded increment by sign change
		with the same original mark. For several selectable generators one
		may include their separately declared reference increment labels.
		The stationary reversal assertion applies to each fixed stationary
		law under its own reversal contract; it does not assert a stationary
		entropy formula for arbitrary nonstationary switching protocols.
	\end{corollary}
	\begin{proof}
		\textit{(i)}~Equation~\eqref{eq:instrument} gives, conditional on the fine
		history, exactly the required law of the next coarse state and outcome
		for each selected action. Induction under common policies gives equality
		of the complete retained transcript laws. For continuous time the
		common Poisson clock and finite shock kernels give the same argument
		including actual jump times and dwell intervals. Equality for each
		policy and shock choice gives equality of the stipulated extrema.
		\par
		\noindent\textit{(ii)}~For entropy, use the common proposal clock of
		Definition~\ref{def:experiment}\textup{(ii)} for the stationary
		generator. Split each actual-jump matrix $q_e/\Lambda$ into the
		finitely many matrices indexed by the increment on active pairs,
		placing each entry in its own increment class. Retain the diagonal
		null matrix separately. The new row-sum tests therefore fit the same theorem. For the
		fixed stationary law, the log Radon--Nikodym derivative of the marked
		path law relative to its reversal is the sum of the displayed increments,
		by Theorem~\ref{thm:entropy}. Recording the common independent
		proposal clock and its null steps does not change this derivative:
		its waiting-time factors are the same in both directions, and each
		null-step probability is unchanged by reversal at its state. The
		coarse transcript (including its coarse states and all event labels)
		commutes with the declared reversal. The fine likelihood ratio is
		measurable with respect to it, since the increments are recorded even
		for within-fiber events. If a likelihood ratio $dP/dQ$ is measurable
		under a map $T$, then $d(T_*P)/d(T_*Q)$ is that same function on the
		image, by integration over preimages. Thus finite-horizon path KL
		is exactly preserved, as is the complete law of the additive log
		likelihood. This quantity measures stationary irreversibility under the specified reversal.
		A physical interpretation in terms of heat or entropy requires additional data.
	\end{proof}
	Retaining entropy increments is stronger than retaining the mean. Hidden
	jumps within a class may carry entropy even under exact state reduction.
	
	\begin{proposition}[Linear recovery and conditioning]
		\label{prop:joint-recovery}
		Let $\vartheta$ range over a subset of $\mathbb R^p$ with nonempty
		interior. Suppose a common parameterization of several admitted
		experiments gives signatures $A_i\vartheta$ with known real matrices
		$A_i$. Write $A$ for their vertical concatenation and $B$ for another
		known linear target. The joint signatures determine $B\vartheta$ on
		the class if and only if
		\[
		\bigcap_i\ker A_i=\ker A\subseteq\ker B.
		\]
		In particular, full parameter recovery holds exactly when $A$ has
		column rank $p$. Under the target condition, from a report
		$v=A\vartheta+e$ with Euclidean error $\|e\|\le\eta$ the linear
		reconstruction $BA^\dagger v$ satisfies
		\begin{equation}\label{eq:joint}
			\|BA^\dagger v-B\vartheta\|
			\le\|BA^\dagger\|\,\eta,
		\end{equation}
		where $A^\dagger$ is the Moore--Penrose inverse. This is a locally
		sharp worst-case bound as $\eta\downarrow0$, even among arbitrary
		(not necessarily linear) decoders. Adding further signature blocks
		cannot increase the exact fiber ambiguity or the optimal error at
		the same joint Euclidean tolerance. If the full parameter is recovered,
		the coefficient in \eqref{eq:joint} with $B=I$ is the inverse
		smallest singular value of $A$.
	\end{proposition}
	\begin{proof}
		If the kernel inclusion holds, $BA^\dagger A=B$ because $A^\dagger A$
		is the orthogonal projection onto $(\ker A)^\perp$. Conversely, any
		$v_0\in\ker A$ with $Bv_0\ne0$ yields two distinct interior perturbations
		of a common interior parameter with the same signatures and distinct
		targets. This proves necessity on the declared class. The formula
		and norm inequality then follow. For sharpness, $BA^\dagger$ vanishes
		on the perpendicular complement of $\operatorname{im} A$, so, when
		its norm is nonzero, a unit norm-maximizing direction $u$ may be chosen
		in $\operatorname{im} A$. Take an interior parameter $\vartheta_0$ and
		$\vartheta_\pm=\vartheta_0\pm\eta A^\dagger u$. For all sufficiently
		small $\eta$ both are admitted; the report $A\vartheta_0$ is within
		error $\eta$ of both. The target separation is $2\eta\|BA^\dagger u\|$,
		so every decoder incurs at least half by the triangle inequality.
		The zero-norm case is immediate. Extra signatures retain the old
		ones by coordinate projection; the projected Euclidean error is no
		larger than the joint error, proving monotonicity. The singular-value
		claim follows by diagonalizing $A^{\mathsf T}A$.
	\end{proof}
	
	\begin{proposition}[Minimal probes for marked fluxes]
		\label{prop:probes}
		\textup{(i)}~Consider a finite irreducible aggregate Markov generator with known
		positive stationary law and directed stationary aggregate fluxes
		$F(x,y)$. Fix a finite library of allowed marks. On each unordered
		aggregate pair $\{x,y\}$ with both orientations positive, suppose
		there are $r_{xy}\ge1$ known possible marks, each with unknown strictly
		positive flux in both orientations. The only constraints on these
		unknown directed marked fluxes are their two prescribed sums, equal
		to the known positive aggregate fluxes. Marks on all other pairs
		are fixed; no independent stationarity requirement for an individual
		mark is imposed. A scalar probe means one stationary zero-lag
		linear-response kernel $\pi Bf$ for a fixed declared perturbation
		field and terminal scalar readout, as in
		Proposition~\ref{prop:pulserigidity}. Permit individually selectable
		symmetric and antisymmetric pulses on every marked pair and labelled
		endpoint readouts. The exact minimum number of scalar probes for
		recovering all the unknown directed marked fluxes, using a fixed
		(nonadaptive) library of scalar probes, is
		\begin{equation}\label{eq:probes}
			2\sum_{\{x,y\}}(r_{xy}-1).
		\end{equation}
		For recovery of just the marked net currents, with the same known
		aggregate information, the minimum number is
		$\sum_{\{x,y\}}(r_{xy}-1)$. These minima refer to scalar kernel
		values, not to the number of samples, full vector experiments or
		nonlinear time-dependent responses.
		
		\noindent\textup{(ii)}~An explicit optimal library for the flux problem selects every mark
		except one reference mark per pair, and measures both its symmetric
		and antisymmetric pulse responses. The current-only library needs
		only the symmetric pulses. If each scalar measurement has absolute
		error at most $\eta$ and the aggregate fluxes are exact, each recovered
		nonreference oriented flux has error at most $\eta$, and the reference
		flux has error at most $(r_{xy}-1)\eta$. For the current-only library
		the same bounds hold for the currents. The reference bound is sharp
		for these particular coordinates and independent box errors, locally
		at any strictly positive splitting. For rates divide the flux errors
		by the corresponding stationary probability.
	\end{proposition}
	\begin{proof}
		\textit{(i)}~The unknown splitting space is the product of two open simplex
		interiors for each pair, one in each orientation. Its affine tangent
		dimension is precisely \eqref{eq:probes}. The fixed aggregate
		law guarantees the original stationarity for every splitting. Every
		stationary zero-lag scalar kernel is a linear functional of the
		unknown fluxes (with the stationary law, field and readout fixed).
		Fewer scalars leave a nonzero tangent kernel direction; adding and
		subtracting a sufficiently small multiple of it at an interior
		splitting leaves two admissible indistinguishable splittings. This
		proves the lower bound by ordinary rank. The current projection on
		this tangent space has rank $\sum(r_{xy}-1)$: currents have fixed sum
		on each pair, and every zero-sum perturbation of the currents is
		realized by a zero-sum perturbation in the forward fluxes alone.
		Therefore any linear measurement map determining all currents must
		have rank at least that number by the common-kernel condition of
		Proposition~\ref{prop:joint-recovery}.
		
		\noindent\textit{(ii)}~For the upper bounds take the readout $\one_{\{y\}}$ for an oriented
		pair $x\to y$. The symmetric response on mark $e$ is
		$F_e(x,y)-F_e(y,x)$ and the antisymmetric response is
		$F_e(x,y)+F_e(y,x)$, by the cited selective pulse identity. Half-sum
		and half-difference recover each selected orientation. Subtraction
		from the known aggregate sums recovers the omitted mark in each
		orientation. For currents subtraction uses the known aggregate
		current; no activity measurement is needed. The stated error bounds
		follow by triangle inequalities. The reference amplification is
		attained by equal-sign errors on all the nonreference reconstructed
		fluxes in the given orientation (take both pulse errors with suitable
		signs), or on all the nonreference currents. For sufficiently small
		errors interior positivity is retained. The bound is sharp for this library. Comparing the conditioning of different
		measurement families is a separate optimization problem.
	\end{proof}
	The probe count assumes known supports and totals and full labelled access.
	Additional constraints may change the tangent space.
	
	\subsection{Spatial transport and hidden channel currents}\label{sec:spatial}
	Spatial transport requires a notion of displacement in addition to
	the state changes. In the following models, positions, boundary
	conditions and a spatial scale specify how much of a conserved
	quantity moves and where it goes. Opposing marked
	currents can cancel in the aggregate and reappear under a selective drive.
	
	\subsubsection{Spatial diffusion from carrier permutations}
	\label{sec:transport}
	Conservation alone does not specify transport. We equip carrier permutations
	with an embedding in $\mathbb T=\mathbb R/\mathbb Z$ and a diffusive clock.
	
	\begin{theorem}[Diffusion from conservative permutations]
		\label{thm:transport}
		Let the persistent units be the sites of $\mathbb Z/N\mathbb Z$, with
		occupancies $\eta_i\in\{0,1\}$ and embedded coordinates $i/N\in\mathbb T$.
		Fix finitely many marked carrier templates $S_a\subset\{0,\ldots,R\}$,
		nonnegative rates $\ell_a$, and permutations $\pi_a:S_a\to S_a$. At
		each translate $x+S_a$, an independent rate-$\ell_a$ clock sends the
		occupancy of $x+s$ to $x+\pi_a(s)$ simultaneously for all $s\in S_a$.
		All occupancies are admitted; the template carriers and their permutation
		marks are retained. For $N>2R$ these are well-defined channels of bounded
		support; distinct templates or translates retain their declared marks
		even if their supports coincide. The total occupancy is conserved
		pathwise, and every event admits an exact spatial cut-current balance.
		
		Define the collective observation and coefficient
		\[
		\mu_N(t)=\frac1N\sum_i\eta_i(N^2t)\delta_{i/N},\qquad
		D=\frac12\sum_a\ell_a\sum_{s\in S_a}(\pi_a(s)-s)^2.
		\]
		If $\mu_N(0)$ converges weakly in probability to the deterministic
		measure $\rho_0(x)dx$, then $0\le\rho_0\le1$ almost everywhere and
		$\mu_N$ converges uniformly in probability on bounded time intervals
		in the weak-measure topology to $\rho(t,x)dx$, with
		\[
		\partial_t\rho=D\partial_x^2\rho,\qquad \rho(0)=\rho_0.
		\]
		The equation is in the weak periodic sense, including $D=0$. No local
		equilibrium, independence of initial occupancies, or approximation of
		higher-order occupation correlations is assumed. The specified permutation action closes the drift. Conservation alone leaves
		the drift undetermined.
	\end{theorem}
	\begin{proof}
		At an event, each occupancy travels from $x+s$ to $x+\pi_a(s)$.
		Fix a cut between consecutive sites. Use the integer displacements in the
		template to sum the occupancies transported across the cut. Count motion in the
		increasing direction positively and motion in the decreasing direction
		negatively. This sum is the signed microscopic current. This is a specific current convention on the circle.
		The divergence of the resulting current of one transported occupancy
		is a loss at its source and a gain at its target, with zero change at
		intermediate sites. Summation proves the exact eventwise balance
		$\Delta\eta_i=J_{i-1/2}-J_{i+1/2}$, and total conservation follows by
		summing over $i$. The convention is defined also for carriers crossing
		the periodic seam by reducing the traversed integer cuts modulo $N$.
		
		For a smooth periodic test $f$, write $\mu_N(f)=N^{-1}\sum_i\eta_i f(i/N)$.
		A marked event has increment
		\[
		\frac1N\sum_{s\in S_a}\eta_{x+s}
		[f((x+\pi_a(s))/N)-f((x+s)/N)].
		\]
		Reindexing the translation sum, the generator on the diffusive clock
		is exactly $L_N\mu_N(f)=\mu_N(T_N f)$, where
		\[
		T_N f(y)=N^2\sum_a\ell_a\sum_{s\in S_a}
		[f(y+(\pi_a(s)-s)/N)-f(y)].
		\]
		Every permutation has $\sum_s(\pi_a(s)-s)=0$, so Taylor expansion
		shows $T_N f=D f''+O_f(N^{-1})$ uniformly for $C^3$ tests. This
		cancellation does not require each permutation to be paired with its
		inverse. An event changes $\mu_N(f)$ by at most $C_f N^{-2}$, and the
		total event intensity on the diffusive clock is $N^3\sum_a\ell_a$.
		The martingale bracket is therefore bounded by $C_f T/N$ on $[0,T]$;
		Doob's inequality makes its supremum tend to zero in $L^2$.
		
		On the unit circle with Lebesgue measure of mass one, use
		$f_k(y)=\exp(2\pi\mathrm{i}ky)$, $k\in\mathbb Z$, where $\mathrm{i}^2=-1$,
		with
		real and imaginary parts treated separately. They satisfy
		$T_N f_k=\kappa_{k,N}f_k$, where
		$\kappa_{k,N}=N^2\sum_{a,s}\ell_a(e^{2\pi\mathrm{i}k(\pi_a(s)-s)/N}-1)$
		converges to $-4\pi^2k^2D$ for each fixed integer $k$. The exact drift
		identity, the vanishing martingale and Gronwall's inequality give
		uniform convergence in probability of each test path to
		$e^{-4\pi^2k^2Dt}\int f_k\rho_0$. The initial measures are dominated
		by the full lattice empirical measure, which converges to Lebesgue
		measure, so their limiting density is between zero and one.
		The limiting test values are those of the periodic heat semigroup
		(or the identity semigroup if $D=0$). All measures have total mass
		at most one; a metric for the weak topology can be obtained by a
		summable weighted series of the absolute differences of Fourier tests
		including $k=0$, since trigonometric polynomials are uniformly dense in
		continuous periodic functions. Truncate this series and use the
		finite collection of uniform-in-time test limits; the tail is uniformly
		small. This proves uniform weak-measure convergence in probability.
		The heat semigroup solves the stated weak equation, and uniqueness
		also follows from the scalar equations for every Fourier test.
	\end{proof}
	
	\begin{example}[Equal supports with different transport]
		\label{ex:transport}
		Take $S=\{0,1,2,3\}$ with rate $\ell>0$ for each translate and compare
		permutation cycles $(0\,1\,2\,3)$ and $(0\,2\,1\,3)$. Both use the
		same carrier family, the same support co-incidences, the same total
		proposal rate and the same per-unit participation in proposals. All
		four template sites are moved by either permutation. Their displacements
		have squared sums $12$ and $18$ respectively (the second cycle has
		displacements $2,2,-1,-3$ in site order). Thus the transport coefficients
		are $6\ell$ and $9\ell$. For any admitted nonconstant initial density
		profile the resulting heat evolutions differ, since some nonzero
		Fourier mode is present. For example $\rho_0(x)=(1+\cos(2\pi x))/2$
		can be realized by deterministic occupancy arrays with weakly converging
		empirical profiles, by rounding the local cumulative mass to integers.
		A reduct that retains the incidence and proposal participation data but
		forgets the permutation marks fails to determine the spatial transport
		law. The architecture is fixed. The two marked temporal laws give different
		transport coefficients.
	\end{example}
	
	\paragraph{The spatial mean of the current.}
	The density equation alone leaves a spatially constant current
	undetermined. Let $\mathcal J_{i+1/2}(s)$ be the accumulated signed
	cut current up to microscopic time $s$ under the stated convention.
	For a smooth periodic $g$ define
	\[
	Q_N(t,g)=N^{-2}\sum_i g((i+1/2)/N)\mathcal J_{i+1/2}(N^2t).
	\]
	For a step $d=\pi_a(s)-s$ from position $y$, the signed sum of
	$g$ over the traversed cut midpoints is
	$d\,g(y)+d^2g'(y)/(2N)+O_g(N^{-2})$ in either direction.
	Summing over translates, the first term cancels by $\sum_s d=0$
	for each template. Thus the drift of $Q_N$ is
	$D\mu_N(g')+O_g(N^{-1})$. Its jumps are $O_g(N^{-2})$, so the
	martingale bracket on $[0,T]$ is $O_g(T/N)$. Theorem~\ref{thm:transport}
	and the maximal inequality give, uniformly in probability,
	\[
	Q_N(t,g)\longrightarrow D\int_0^t\int_{\mathbb T}\rho(s,x)g'(x)\,dx\,ds .
	\]
	This identifies the distributional current $J=-D\partial_x\rho$,
	including its zero spatial mean by taking $g=1$.
	
	\subsubsection{State-dependent exchange and nonlinear diffusion}
	\label{sec:nonlineartransport}
	For state-dependent rates the occupation drift of
	Section~\ref{sec:transport} need no longer close. Here the current is a
	discrete gradient of a local correlation. To replace it by its equilibrium mean, we use block estimates.
	For the replacement lemma and the one-block and two-block estimates,
	see~\cite[Sections~5.3--5.5]{KipnisLandim1999}. For a review,
	see~\cite{Funaki2018}. A positive pair channel makes the consecutive-window
	rates of~\cite{GoncalvesEtAl2009} uniformly elliptic.
	
	\begin{theorem}[Polynomial diffusion from window exchanges]
		\label{thm:gradienttransport}
		Let $\eta\in\{0,1\}^{\mathbb Z/N\mathbb Z}$, with the spatial embedding
		of Theorem~\ref{thm:transport}. Fix a finite integer $K\ge1$, a
		centering parameter $q\in[0,1]$, and write $\xi_i=\eta_i-q$. Include
		nearest-neighbor exchanges at rate $r_0>0$. For every $1\le k\le K$,
		every consecutive window of length $k+2$, and every adjacent pair in
		that window, include a marked channel swapping the pair and leaving all
		$k$ spectator values unchanged. Its rate is $r_k+a_k\prod\xi_j$, with
		the product over the spectators. Choose real coefficients $a_k$ and
		$r_k\ge0$ so that each such rate is nonnegative for every admitted
		configuration. Retain the window, exchanged bond, and spectator roles
		as channel data. Take $N>2K+4$. \par
		\noindent\textup{(i)}~With $r=r_0+\sum_{k=1}^K(k+1)r_k$, the
		aggregate exchange rate of bond $(i,i+1)$ is
		\begin{equation*}
			c_i(\eta)=r+\sum_{k=1}^Ka_k\sum_{l=0}^k
			\prod_{j\in\{-l,\ldots,k+1-l\}\setminus\{0,1\}}\xi_{i+j}.
		\end{equation*}
		Then the total occupation is conserved, all Bernoulli product measures
		$\nu_\rho$ are reversible, and the expected oriented instantaneous
		current is $c_i(\eta)(\eta_i-\eta_{i+1})=h_i-h_{i+1}$ for an explicit
		local $h_i$ given in the proof. The mean of the potential $h_0$ and the mean exchange rate are
		\begin{equation}\label{eq:phid}
			\Phi(\rho)=\Ex_{\nu_\rho}h_0
			=r\rho+\sum_{k=1}^K a_k(\rho-q)^{k+1},\qquad
			D(\rho)=\Phi'(\rho)=\Ex_{\nu_\rho}c_0\ge r_0.
		\end{equation}
		\par
		\noindent\textup{(ii)}~Suppose the initial empirical densities converge weakly in probability to
		$\rho_0(x)dx$, with $0\le\rho_0\le1$. On the $N^2$ clock, convergence in
		probability holds uniformly on each bounded time interval in the weak-measure
		topology. The limit is the unique $[0,1]$-valued weak solution of
		\[
		\partial_t\rho=\partial_x^2\Phi(\rho)
		=\partial_x(D(\rho)\partial_x\rho),\qquad \rho(0)=\rho_0.
		\]
		The divergence expression uses the weak parabolic interpretation. In
		particular, the deterministic initial configurations need not be sampled
		from local equilibrium. The gradient argument uses the strictly positive pair channel $r_0>0$.
	\end{theorem}
	\begin{proof}
		\textit{(i)}~All fine states are admitted and the channels exchange two occupations,
		so eventwise current balance and mass conservation are exact. Rates
		do not depend on the exchanged bits. Hence the forward and reverse
		exchanges have equal rates, and their Bernoulli product probabilities
		are equal. This proves detailed balance including the individual
		marked channels. The aggregate rates are uniformly bounded above and
		bounded below by $r_0$ independently of $N$.
		
		For the contribution with $k$ spectators, let
		$P_x=\prod_{j=0}^k\xi_{x+j}$ and
		$P_x^{(j)}=\prod_{0\le t\le k+1,\ t\ne j}\xi_{x+t}$.
		Multiplying its rate by $\eta_i-\eta_{i+1}=\xi_i-\xi_{i+1}$ gives
		\begin{align*}
			\sum_{l=0}^k(P_{i-l}^{(l+1)}-P_{i-l}^{(l)})
			&=P_{i-k}-P_{i+1}
			+\sum_{j=1}^k(P_{i-j+1}^{(j)}-P_{i-j}^{(j)})\\
			&=h_i^{(k)}-h_{i+1}^{(k)},\\
			h_i^{(k)}&=\sum_{l=0}^kP_{i-l}-\sum_{j=1}^k P_{i-j}^{(j)}.
		\end{align*}
		Thus $h_i=r\eta_i+\sum_k a_k h_i^{(k)}$ is the announced gradient
		observable. All monomials in $h_i^{(k)}$ use $k+1$ distinct sites;
		there are $k+1$ positive and $k$ negative terms. Taking product
		expectations proves both identities in \eqref{eq:phid}.
		
		\noindent\textit{(ii)}~\emph{Hydrodynamic limit.}
		For the empirical measure $\mu_N(f)=N^{-1}\sum_i\eta_i f(i/N)$ and
		$\Delta_N f(x)=N^2[f(x+1/N)+f(x-1/N)-2f(x)]$, the accelerated
		Dynkin drift is exactly $N^{-1}\sum_i h_i\Delta_N f(i/N)$ by
		summation by parts. The jumps for smooth $f$ are $O(N^{-2})$ and the
		total accelerated intensity is $O(N^3)$, giving an $O(N^{-1})$
		bracket bound on bounded time intervals. Boundedness of $h_i$ gives
		tightness against each smooth test; the martingales vanish uniformly
		in probability. Compactness of the state measures and a countable
		smooth determining family give continuous-limit weak-measure tightness.
		
		\emph{Replacement estimate.}
		Let $g_i$ be translates of a fixed bounded local function,
		$G(a)=\Ex_{\nu_a}g_0$, and $\eta_i^l$ the mean occupation in the $l$
		sites starting at $i$. Write $\bar g_i^l=l^{-1}\sum_{j=0}^{l-1}g_{i+j}$,
		$L=\lfloor\delta N\rfloor$, $0<\delta<1/4$, and
		\[
		V_{N,l,L}=N^{-1}\sum_i
		\left(\left|\bar g_i^l-G(\eta_i^l)\right|
		+\left|\eta_i^l-\eta_i^L\right|\right).
		\]
		Under the stationary reference law $P$ of the accelerated reversible
		chain at density $1/2$, for $T,a>0$ we claim
		\[
		\limsup_{l\to\infty}\limsup_{\delta\downarrow0}
		\limsup_{N\to\infty}\frac1N\log
		P\left(\int_0^T V_{N,l,L}(\eta_t)\,dt>a\right)=-\infty .
		\]
		Here $\eta_t$ denotes the accelerated process in the block argument.
		Write $\nu=\nu_{1/2}$ and let $\mathcal D(F)$ be its unaccelerated
		Dirichlet form. For any $A>0$ the finite matrix exponential for the
		tilted generator $N^2 L_{\rm mic}+ANV_{N,l,L}$ and its Rayleigh
		bound give the upper bound
		\[
		-Aa+T\sup_{\nu(F^2)=1}
		\{A\nu(V_{N,l,L}F^2)-N\mathcal D(F)\}
		\]
		on the scaled logarithm. The supremum may be restricted to $F\ge0$
		with $\mathcal D(F)\le C_A/N$, since $V_{N,l,L}$ is bounded and
		$F=1$ is available.
		
		Let $\bar P$ be the spatial average of the translates of $F^2\nu$.
		For an adjacent transposition $\tau$ the total variation distance
		from $\bar P$ to $\tau\bar P$ is bounded by
		\[
		N^{-1}\sum_i \|F-F\circ\tau_i\|_{L^2(\nu)}
		\le \left(2\mathcal D(F)/(r_0N)\right)^{1/2}\le C_A'/N .
		\]
		The first inequality follows by factoring a difference of squares.
		Thus on one block of fixed length $l$ symmetrizing its law costs
		$O_{A,l}(1/N)$ in total variation. On two disjoint blocks at offset
		$l\le j<L$, a transposition of any two sites in their union is a
		word of at most $2(L+l)$ adjacent transpositions, including travel
		back to restore the intermediate sites. Total variation is invariant
		under permutations. Symmetrizing the union therefore costs at most
		$C_{A,l}(\delta+1/N)$ by telescoping over at most $2l$ such exchanges.
		
		After symmetrization, conditional on the total number of particles,
		the occupations are sampled without replacement. On a single block
		discard $O_g(1)$ boundary translates of $g$ whose supports cross its
		ends. Any fixed number $d$ of distinct sites has law within
		$\binom d2/l$ in total variation of independent draws with the
		block density, by coupling until a repeated draw. Thus conditional
		on the count, the bias of the block average is $O_g(1/l)$ and its
		variance is $O_g(1/l)$. Only $O_g(l)$ pairs of terms overlap, and
		the disjoint covariances are $O_g(1/l)$. On the symmetrized pair
		of blocks, the mean difference of the block densities is zero with
		variance $O(1/l)$ by the hypergeometric variance formula. Finally
		$\eta_i^L$ differs from $L^{-1}\sum_{j=0}^{L-1}\eta_{i+j}^l$ by
		$O(l/L)$, and the offsets $j<l$ also cost $O(l/L)$. Averaging gives
		\[
		\nu(V_{N,l,L}F^2)\le C_g l^{-1/2}
		+C_{A,l}(\delta+N^{-1})+O_g(l/L).
		\]
		Take the limits in the displayed order, then let $A\to\infty$.
		This proves the estimate without a uniform spectral gap in $l$.
		
		Use uniformly bounded spatial weights $w_i$ with
		$|w_{i+1}-w_i|\le C/N$, as holds for $\Delta_N f(i/N)$ with
		$f$ smooth. Changing from $g_i$ to $\bar g_i^l$ in the weighted
		mean costs $O(l/N)$ by shifting each weight by at most $l$ sites.
		Since $G$ is a polynomial, the remaining integrated error is bounded
		by a constant times $\int_0^T V_{N,l,L}\,dt$, uniformly over terminal
		times up to $T$. For any path law $Q$ with $H(Q\mid P)=O_T(N)$ the
		event bound
		$Q(E)\log(1/P(E))\le H(Q\mid P)+\log2$ yields replacement in
		probability. For the unchanged dynamics the entropy is the initial
		entropy, at most $N\log2$ even for a deterministic start.
		
		Apply this to $g_i=h_i$ and weights $\Delta_N f(i/N)$.
		Every weak limit has density in $[0,1]$ by the lattice capacity bound.
		At fixed $\delta$, averaging over a forward interval of length $\delta$
		is continuous along weakly convergent measures with such a limit:
		approximate the endpoints by continuous cutoffs, using the uniform
		mass bound $|J|+2/N$ on each interval $J$. The same approximation
		on a finite spatial mesh gives uniformity in the starting point.
		Consequently the smoothed sums converge along any convergent path
		subsequence. As $\delta\downarrow0$ the spatial averages converge to
		the density in space--time $L^1$ by translation continuity. Boundedness
		and the Lipschitz property of $\Phi$ give the claimed weak equation.
		
		For uniqueness, if $\rho$ and $\tilde\rho$ have the same initial data,
		their difference $v$ has zero spatial mean and
		$\partial_t v=\partial_x^2(\Phi(\rho)-\Phi(\tilde\rho))$.
		On zero-mean functions set
		$\|v\|_{H^{-1}}^2=\langle v,(-\partial_x^2)^{-1}v\rangle$
		with periodic boundary conditions. Testing by
		$(-\partial_x^2)^{-1}v$ gives
		\[
		\frac{d}{dt}\|v\|_{H^{-1}}^2
		=-2\int v(\Phi(\rho)-\Phi(\tilde\rho))\,dx
		\le -2r_0\|v\|_{L^2}^2.
		\]
		The identity is justified by time smoothing or finite Fourier
		projections in the weak equation, since the bounded solutions and
		fluxes are in space--time $L^2$. This proves uniqueness for
		bounded initial data. The same estimate with different initial
		data of equal mass gives the spatial regularity needed for the
		divergence form. Indeed, take $\tilde\rho(t,x)=\rho(t,x+b)$.
		By duality against tests with derivative of $L^2$ norm at most one,
		$\|v(0)\|_{H^{-1}}\le |b|\,\|\rho_0\|_2$. Hence
		\[
		2r_0\int_0^T\|\rho(t,\cdot+b)-\rho(t,\cdot)\|_2^2\,dt
		\le b^2\|\rho_0\|_2^2 .
		\]
		The difference quotients are bounded in space--time $L^2$.
		Testing their weak limits against smooth functions identifies
		$\partial_x\rho\in L^2$, so the Sobolev chain rule gives
		$\partial_x\Phi(\rho)=D(\rho)\partial_x\rho$.
		The deterministic continuous limit turns subsequential convergence
		into the claimed convergence in probability.
	\end{proof}
	
	Gon\c{c}alves, Landim and Toninelli obtain porous-medium limits from
	constrained exchanges~\cite{GoncalvesEtAl2009}. Nahum develops gradient models using the
	Bernstein basis~\cite{Nahum2024} and treats hydrodynamic limits in a separate
	paper~\cite[Theorem~2.13]{Nahum2025}. With $j$ occupied spectators the rate in a
	single window is $r_k+a_k(1-q)^j(-q)^{k-j}$. Grouping the $k+1$ windows at a
	bond by this count gives a nonnegative combination of Nahum's normalized box
	rates, with the factor $k+1$ converting averages to sums. The pair channel
	supplies a uniform lower bound. The direct current calculation keeps each
	window and bond available for a later intervention.
	
	For example, take only $k=1$, $q=0$, $r_0=1$, $r_1=0$ and $a_1=a>0$.
	Then the rate is $1+a(\eta_{i-1}+\eta_{i+2})$, the potential is
	$\Phi(\rho)=\rho+a\rho^2$, and the transport coefficient is $1+2a\rho$.
	More generally $q=0$ and nonnegative $a_k$ with $r_k=0$ yield a
	polynomial porous-medium-type flux with a strictly positive linear
	part.
	
	\begin{theorem}[Equilibrium fluctuations and response]
		\label{thm:transportnoise}
		For the model of Theorem~\ref{thm:gradienttransport} initialized
		in the Bernoulli product law of density $\rho\in(0,1)$, put
		$\chi=\rho(1-\rho)$ and $D=D(\rho)$. For any fixed finite family
		of real orthonormal Fourier modes $f_j$ on the unit circle, including
		the constant mode if desired, set $-f_j''=\lambda_j f_j$ and
		\[
		X_N^j(t)=N^{-1/2}\sum_i(\eta_i(N^2t)-\rho) f_j(i/N).
		\]
		The vector converges in path law on bounded intervals to independent
		stationary Gaussian coordinates
		\begin{equation}\label{eq:transportOU}
			dX^j=-D\lambda_jX^j\,dt+\sqrt{2\chi D\lambda_j}\,dB^j_t,
			\qquad X^j(0)\sim\mathcal N(0,\chi).
		\end{equation}
		For the constant mode the noise and drift are zero, retaining its
		random conserved mass. The initial Gaussians and Brownian drivers
		are independent. The limit describes finitely many equilibrium modes on the diffusive clock. A
		nonequilibrium stochastic partial differential equation would concern a
		different fluctuation regime.
		
		For a smooth strictly interior solution of the scalar hydrodynamics,
		the ideal mixing functional
		$\mathcal F(\rho)=\int[\rho\log\rho+(1-\rho)\log(1-\rho)]dx$
		satisfies
		\[
		\begin{aligned}
			\partial_t\rho&=\partial_x\bigl(M(\rho)\partial_x
			\log(\rho/(1-\rho))\bigr),\quad
			M(\rho)=\rho(1-\rho)D(\rho),\\
			\frac{d\mathcal F}{dt}&=-\int\frac{D(\rho)}{\rho(1-\rho)}
			|\partial_x\rho|^2 dx.
		\end{aligned}
		\]
		Thus the transport current variance at equilibrium is $2M(\rho)$
		in the tested bracket normalization. This is a mathematical
		constitutive and fluctuation--response identity; interpreting it as
		physical entropy production requires further thermodynamic data.
	\end{theorem}
	\begin{proof}
		We use equilibrium Boltzmann--Gibbs replacement for gradient
		exclusion~\cite{Funaki2018}. The bound for the additive functional
		uses the reversible negative-norm method of Kipnis and
		Varadhan~\cite{KipnisVaradhan1986}. For the fixed-density estimate write
		$h_i=\Phi(\rho)+D(\eta_i-\rho)+g_i$. Then $\Ex_{\nu_\rho}g_i=0$
		and $\partial_\rho\Ex_{\nu_\rho}g_i=0$ at the fixed density, where
		the constants in $g_i$ are held fixed for this derivative.
		For any uniformly bounded deterministic spatial weights $w_i$, we
		claim
		\begin{equation}\label{eq:bg}
			\Ex_{\nu_\rho}\sup_{t\le T}\left|
			\int_0^t N^{-1/2}\sum_i w_i g_i(\eta(N^2s))\,ds\right|^2\to0.
		\end{equation}
		Fix a block length $l$ containing the support of $g_i$ and condition
		on its total occupation $K_i$. Decompose $g_i$ into its conditional
		mean $\tilde g_i$ and a remainder. Conditional on the exterior and
		$K_i$, the block law is uniform in that mass sector. The finite
		nearest-neighbor exclusion form in this block has a positive
		sectorwise spectral gap (irreducibility and finitely many sectors;
		singleton sectors contribute zero). For the remainder $v_i=g_i-\tilde
		g_i$, Cauchy--Schwarz and the block Poincar\'e inequality give
		$|\Ex(v_iF)|\le C_l\mathcal D_i(F)^{1/2}$ for all test functions $F$,
		where $\mathcal D_i$ is the unaccelerated simple-exclusion form on
		internal bonds. Summation and Cauchy--Schwarz, counting each bond at
		most $l$ times, bound the pairing of $N^{-1/2}\sum_iw_iv_i$ with
		$F$ by $C_l\mathcal D(F)^{1/2}$, with $\mathcal D$ the actual
		unaccelerated form (using $r_0>0$). Hence its negative generator
		norm squared on the accelerated clock is $O_l(N^{-2})$.
		To bound the maximal additive functional, solve the finite Poisson equation on
		each mass sector and add the forward and time-reversed Dynkin martingales. For
		$V$ with mean zero on each sector, $\int_0^t V$ equals half the sum of the
		forward martingale and the backward increment over $[T-t,T]$ for $(-L_N)^{-1}V$. Doob's inequality and stationarity bound its expected
		squared maximum by a constant times $T\langle V,(-L_N)^{-1}V\rangle$.
		The block-centered remainder is orthogonal to every total-mass
		function, so this applies.
		
		For $\tilde g_i$, expand the fixed local function in occupation
		monomials. Their conditional means are ratios of falling factorials
		$(K_i)_{\underline j}/(l)_{\underline j}$, uniformly within $O(l^{-1})$
		of $(K_i/l)^j$ at fixed degree. Consequently
		$\tilde g_i=O(l^{-1}+(K_i/l-\rho)^2)$ uniformly, by the two vanishing
		mean conditions. The binomial fourth moment gives variance $O(l^{-2})$,
		and $\Ex\tilde g_i=0$. Disjoint blocks are independent at equilibrium,
		so the variance of $N^{-1/2}\sum w_i\tilde g_i$ is $O(l^{-1})$.
		Stationarity and Cauchy--Schwarz in time give the same order for
		the integrated squared maximum on $[0,T]$. First $N\to\infty$, then
		$l\to\infty$, proves \eqref{eq:bg}.
		
		The exact current drift now yields
		$X_N^j(t)=X_N^j(0)-D\lambda_{j,N}\int_0^t X_N^j(s)ds+M_N^j(t)+o_P(1)$
		uniformly on $[0,T]$, where $\lambda_{j,N}\to\lambda_j$ are the
		finite-difference Fourier eigenvalues. This uses \eqref{eq:bg}
		with weights $\Delta_N f_j$; the constant Fourier mode is conserved.
		The martingale bracket density for modes $f,g$ is exactly
		\[
		\frac1N\sum_i \bigl(N\nabla_N f(i/N)\bigr)
		\bigl(N\nabla_N g(i/N)\bigr)
		c_i(\eta)(\eta_i-\eta_{i+1})^2,
		\]
		where $\nabla_N f(x)=f(x+1/N)-f(x)$. The rate depends only on
		spectators, giving mean $2\chi D$ for the local rate-times-square.
		At each time its translates have bounded dependence range under the
		stationary product law, so the weighted average has variance $O(N^{-1})$.
		Its integrated bracket converges uniformly in probability to
		$2\chi D\,t\int f'g'$. The martingale jumps vanish uniformly.
		The independent-site initial CLT gives covariance $\chi I$.
		The martingale functional CLT~\cite[Theorem~2.1]{Whitt2007}
		gives the Brownian innovations. The argument in the proof of
		Theorem~\ref{thm:nonmarkov}, with the initial variables in
		the filtration, gives their independence of the initial limit. The integral equations and the
		vanishing uniform errors imply finite-mode path convergence and
		uniqueness, proving \eqref{eq:transportOU}.
		Finally $\partial_x\log(\rho/(1-\rho))=\partial_x\rho/\chi(\rho)$.
		Substitution in the PDE and periodic integration by parts prove the
		functional dissipation formula. Its mobility is exactly half the
		local bracket coefficient derived above.
	\end{proof}
	
	A single nonzero high-order coefficient cannot be identified
	from the support incidence alone. The next result specifies a
	stronger comparison retaining lower-order conditional activity tests.
	
	\begin{proposition}[Recovery of transport coefficients]
		\label{prop:transportvisibility}
		Fix $k\ge1$, set $q=1/2$, and use the same translated window supports,
		same marked exchanged bonds, positive pair rate $r_0$, and one window
		rate $r_k\pm a\prod\xi_j$, with $a>0$ and $r_k>a2^{-k}$. Both models
		have identical support incidence and the same Bernoulli equilibria.
		At half filling, the conditional mean of each marked window intensity
		is identical even after observing the two exchanged occupations and
		any strict subset of its spectator occupations. The same holds when
		conditioning on at most $k-1$ specified nonendpoint sites for the
		aggregate bond intensity. Nevertheless, writing $r=r_0+(k+1)r_k$,
		\begin{equation}\label{eq:diffvisibility}
			D_\pm(\rho)=r\pm(k+1)a(\rho-1/2)^k.
		\end{equation}
		Their transport-response jets at half filling agree through degree
		$k-1$ but differ at degree $k$. Their nonlinear hydrodynamic laws
		are distinct for suitable common initial density profiles.
		In the general polynomial class of Theorem~\ref{thm:gradienttransport},
		with known $q,K$, the derivatives of $D$ at $q$ recover the aggregate
		coefficients:
		\[
		r=D(q),\qquad a_k=\frac{D^{(k)}(q)}{(k+1)k!}.
		\]
		This does not recover the separate constant baseline rates, nor
		all support and formation data in a larger model class.
	\end{proposition}
	\begin{proof}
		Under $\nu_{1/2}$ each unobserved centered spectator has zero mean
		and is independent of the others. The conditional mean of the
		product therefore vanishes if at least one spectator is omitted.
		This remains true term by term for the aggregate rate. The
		positivity hypothesis ensures both window laws are admitted. Formula
		\eqref{eq:phid} proves \eqref{eq:diffvisibility} and the
		coefficient recovery. To distinguish the evolution, take a smooth
		small nonconstant perturbation of a constant $\rho_*$ in $(0,1)$,
		$\rho_*\ne1/2$. The difference of the two flux potentials is a
		nonconstant function of that profile, hence its periodic Laplacian
		is not identically zero. To see that this distinguishes even the weak solutions, let
		$\rho_0$ be this smooth profile and $v(t)=\rho(t)-\rho_0$.
		The negative-norm calculation in
		Theorem~\ref{thm:gradienttransport} gives, for either potential,
		\[
		\tfrac12\frac{d}{dt}\|v\|_{H^{-1}}^2+r_0\|v\|_2^2
		\le\|\partial_x\Phi(\rho_0)\|_2\|v\|_{H^{-1}} .
		\]
		Integrating first for $(\|v\|_{H^{-1}}^2+\epsilon)^{1/2}$
		and letting $\epsilon\downarrow0$ gives
		$\|v(t)\|_{H^{-1}}=O(t)$ and then
		$\int_0^t\|v(s)\|_2^2\,ds=O(t^2)$. The time average of
		$\Phi(\rho(s))$ thus converges in $L^2$ to $\Phi(\rho_0)$.
		The weak equation gives distinct initial right derivatives
		against a smooth test separating the two Laplacians. The statement
		is a comparison of specified conditional rate tests and transport
		responses, not equality of the full projected microscopic path laws. Their equilibrium finite-mode
		fluctuation laws at half filling also agree, by
		Theorem~\ref{thm:transportnoise}, since $D_+(1/2)=D_-(1/2)$.
	\end{proof}
	
	\subsubsection{Transport of several conserved fields}
	\label{sec:crossdiffusion}
	To study coupled transport, we let each cell carry nonnegative integer
	quantities of several types. Nearest-neighbor transfers conserve the
	total of each type. We vary spatial resolution and content scale
	separately to avoid a multicomponent local-equilibrium hypothesis.
	
	\begin{theorem}[Cross-diffusion at high cell contents]
		\label{thm:crossdiffusion}
		\textup{(i)}~Let $n$ be the number of periodic cells and $K=K_n\to\infty$ a
		content scale. Let $m_i\in\mathbb Z_+^d$ be cell contents and
		$u_i=m_i/K$. Fix a globally Lipschitz map $F:\mathbb R^d\to\mathbb R^d$
		which is strongly monotone, i.e.,
		\[
		(v-w)\cdot(F(v)-F(w))\ge\lambda|v-w|^2,\qquad\lambda>0.
		\]
		On the nonnegative orthant assume $F_a(v)\ge0$ and $F_a(v)=0$ when
		$v_a=0$. At each marked oriented nearest-neighbor carrier $(i,i\pm1)$,
		transfer one token of type $a$ from $i$ to $i\pm1$ at rate $KF_a(u_i)$.
		The admitted configurations have bounded total normalized content:
		$n^{-1}\sum_{i,a}u_{i,a}\le C_0$ initially. Each finite chain stays
		in a finite fixed-total sector. The exact drift on the $n^2$ clock is
		$\Delta_nF(u)$, with $\Delta_n$ the periodic discrete Laplacian.
		
		\noindent\textup{(ii)}~Suppose a nonnegative periodic classical solution $v$ of
		\begin{equation*}
			\partial_t v=\partial_x^2 F(v)
		\end{equation*}
		is given on $[0,T]$, with $F(v)$ uniformly $C^4$ in space. Let
		$v_i(t)=v(t,i/n)$ and use the discrete negative norm
		$\|e\|_{-1,n}^2=\langle e,(I-\Delta_n)^{-1}e\rangle_n$,
		$\langle e,f\rangle_n=n^{-1}\sum_i e_i\cdot f_i$. If
		$E_0=\Ex\|u(0)-v(0)_{\rm grid}\|_{-1,n}^2\to0$, then
		\begin{align*}
			\sup_{t\le T}\Ex\|u(t)-v(t)_{\rm grid}\|_{-1,n}^2
			+\Ex\int_0^T\|u(t)-v(t)_{\rm grid}\|_{2,n}^2\,dt
			&\le C_T(E_0+K^{-1}+n^{-4}),\\
			\Pr\left(\sup_{t\le T}\|u(t)-v(t)_{\rm grid}\|_{-1,n}>\delta\right)
			&\le C_T\delta^{-2}(E_0+K^{-1}+n^{-4}).
		\end{align*}
		Here $u(t)$ denotes the accelerated microscopic observations.
		In particular, no lower growth bound on $K$ relative to $n$ is
		required. The two limits are simultaneous on every interval where the assumed classical
		solution exists.
	\end{theorem}
	\begin{proof}
		\textit{(i)}~Every transfer conserves its type total and stays nonnegative because
		rates vanish at an empty source. All state spaces at finite indices
		are finite by conservation, and the drift follows from subtracting
		outgoing and adding incoming rates of each type. The initial mass
		bound and Lipschitz property (with $F(0)=0$) bound the sum of all
		accelerated intensities by $Cn^3K$.
		\par
		\noindent\textit{(ii)}~Let $A=I-\Delta_n$, $e=u-v_{\rm grid}$ and $E=\langle e,A^{-1}e\rangle_n$.
		The sampled equation differs from $\Delta_n F(v_{\rm grid})$ by a
		residual bounded by $Cn^{-2}$ in $\|\cdot\|_{2,n}$. The drift of the
		quadratic error from the first-order term is, up to this residual,
		\[
		2\langle A^{-1}e,\Delta_n(F(u)-F(v_{\rm grid}))\rangle_n
		=-2\langle e,F(u)-F(v_{\rm grid})\rangle_n
		+2\langle A^{-1}e,F(u)-F(v_{\rm grid})\rangle_n.
		\]
		Strong monotonicity and Lipschitz continuity, using
		$\|A^{-1}e\|_{2,n}\le\sqrt E$, bound this by
		$-\lambda\|e\|_{2,n}^2+CE$. The residual contributes at most
		$CE+Cn^{-4}$.
		
		For a single bond jump $\delta u$, duality in the $A$ norm gives
		\[
		|\langle \delta u,f\rangle_n|
		=\frac{|f_{i\pm1,a}-f_{i,a}|}{nK}
		\le\frac{\langle f,Af\rangle_n^{1/2}}{n^{3/2}K}.
		\]
		Indeed the gradient part of $\langle f,Af\rangle_n$ is
		$n\sum_i|f_{i+1}-f_i|^2$. Thus $\|\delta u\|_{-1,n}^2\le n^{-3}K^{-2}$.
		Summing this exact quadratic jump correction against the rates costs
		at most $C/K$. Dynkin's formula for the time-dependent error gives
		$LE\le CE-\lambda\|e\|_{2,n}^2+C(K^{-1}+n^{-4})$, with the time
		derivative included in $L$. Gr\"onwall and integration give the first
		bound. Stopping at the first crossing of $\delta^2$ by $E$ and applying
		the same Gr\"onwall inequality (or the exponentially weighted
		supermartingale) bounds the crossing probability by the displayed
		second bound. The estimates do not require relative entropy or
		independence assumptions. By duality against smooth spatial tests,
		they identify the weak spatial evolution, as well as the stated
		space--time quadratic error.
	\end{proof}
	
	\begin{example}[Transport of two conserved contents]
		\label{ex:crossclosure}
		For two types let $\varphi(t)=1-e^{-t^2/2}$ and take
		\[
		F=\nabla\left(\tfrac12(v_1^2+v_2^2)+\alpha\varphi(v_1)\varphi(v_2)\right),
		\qquad 0<\alpha<1/2.
		\]
		Then
		$F_1=v_1+\alpha\varphi'(v_1)\varphi(v_2)$ and
		$F_2=v_2+\alpha\varphi(v_1)\varphi'(v_2)$ are nonnegative on the
		orthant and vanish at the respective empty sources. Since
		$|\varphi|,|\varphi'|,|\varphi''|\le1$ on $\mathbb R$, the Hessian
		of the potential lies between $(1-2\alpha)I$ and $(1+2\alpha)I$.
		The off-diagonal entries of $DF$ are $\alpha\varphi'(v_1)\varphi'(v_2)$,
		strictly positive in the interior of the orthant. Theorem~\ref{thm:crossdiffusion}
		therefore gives a coupled uniformly parabolic flux system on its
		classical horizons. In particular the total content $v_1+v_2$ does
		not admit a common autonomous diffusion law for all profiles.
		To see this, fix a constant total density $r>0$ and compare the uniform
		composition $(r/2,r/2)$ with
		$(r/2+\delta\cos(2\pi x),r/2-\delta\cos(2\pi x))$.
		Both have the same total-density profile and the same two spatially
		integrated type totals. For $\delta=r/2$ the varying composition
		has total flux potential $r$ at $x=0$, and
		$r+2\alpha\varphi'(r/2)\varphi(r/2)>r$ at $x=1/4$.
		By continuity the flux remains nonconstant when $\delta<r/2$ is
		sufficiently close to $r/2$, giving strictly positive profiles.
		Its periodic Laplacian is nonzero, whereas the uniform composition
		has zero initial total-density derivative. Smooth interior initial
		profiles admit short-time classical solutions by uniform parabolicity.
		Thus even identical initial total-density profiles and identical
		individual conserved totals do not determine the subsequent total
		spatial law. The obstruction concerns closure of the total alone. Other nonlinear
		representations may still be possible.
	\end{example}
	
	\subsubsection{Selective driving and hidden irreversibility}
	\label{sec:driventransport}
	Split each channel of Theorem~\ref{thm:gradienttransport} by a binary
	mark, preserving supports, spectator roles and aggregate dynamics. The
	resulting response depends on the marked law. Incidence alone identifies no
	heat flow.
	
	\begin{theorem}[Hidden currents under selective driving]
		\label{thm:driventransport}
		\textup{(i)}~In the uniformly positive window class of Theorem~\ref{thm:gradienttransport},
		let $c_{i,e}(\eta)$ be the spectator-dependent rate of a marked exchange
		at bond $(i,i+1)$, with $c_i=\sum_e c_{i,e}$. Write
		$\sigma_i=\eta_i-\eta_{i+1}$. For a fixed $\delta\in(-1,1)$, replace
		each channel by two marked channels of rates
		\begin{equation}\label{eq:splitrates}
			c_{i,e}^{\pm}(\eta)=\tfrac12c_{i,e}(\eta)(1\pm\delta\sigma_i).
		\end{equation}
		Only state-changing exchanges are counted. For every $\delta$ the
		unperturbed aggregate path law is exactly that of the original
		window model at every $N$ and for every initial occupation law.
		In the stationary Bernoulli product law at density $0<\rho<1$, set
		$\chi=\rho(1-\rho)$ and $M(\rho)=\chi D(\rho)$. The mean signed
		particle currents of the two mark families across each bond are
		$\pm\delta M(\rho)$. Their combined stationary path irreversibility
		per bond per unit microscopic time is
		\begin{equation}\label{eq:spatialentropy}
			\sigma_{\rm m}/N=2\delta M(\rho)\log\frac{1+\delta}{1-\delta},
			\qquad \sigma_{\rm a}=0.
		\end{equation}
		In particular passive observations, even of complete fine occupation
		paths, do not determine the marked irreversibility.
		
		\noindent\textup{(ii)}~Now multiply only the $+$ channel rates by $e^h$, uniformly over
		all bonds and original marks. Write
		\[
		A(h)=\tfrac12(e^h+1),\qquad B(h)=\tfrac\delta2(e^h-1).
		\]
		The resulting aggregate rate is $c_i(A(h)+B(h)\sigma_i)$.
		All Bernoulli product measures remain stationary for each $h$;
		for constant $h$ the stationary mean net current per bond is
		$2B(h)M(\rho)$, and its derivative at zero equals $\delta M(\rho)$.
		For the weak selective field $h_N=E/N$ with fixed real $E$, the
		microscopic empirical density on the $N^2$ clock converges, from
		any initial laws having the initial empirical convergence of
		Theorem~\ref{thm:gradienttransport}, to the unique $[0,1]$-valued
		weak solution of
		\begin{equation}\label{eq:drivenPDE}
			\partial_t\rho=\partial_x^2\Phi(\rho)-\delta E\partial_x M(\rho).
		\end{equation}
		The coefficients $\Phi,D$ are unchanged from the passive model.
		In particular varying $\delta$ changes the driven hydrodynamic law
		for any common smooth profile with nonconstant $M(\rho(x))$ and
		$E\ne0$, even though the complete passive laws agree.
		Convergence is in probability in the weak-measure topology,
		uniformly in time on bounded intervals. For a common sequence
		of initial laws the convergence probabilities are uniform for
		$E$ in a fixed compact interval.
	\end{theorem}
	\begin{proof}
		\textit{(i)}~The rates in \eqref{eq:splitrates} are nonnegative and have
		symmetric support, because $|\delta|<1$ and the spectators are not
		changed by the exchange. They sum exactly to $c_{i,e}$. Bernoulli
		product probabilities of exchanged configurations are equal.
		For a fixed original mark at bond $i$, the forward and reverse
		orientation fluxes, summed over spectator states and the exterior,
		are $\chi\Ex c_{i,e}(1+\delta)/2$ and
		$\chi\Ex c_{i,e}(1-\delta)/2$ for $+$, interchanged for $-$. The
		flux ratio on each fine pair is constant on these orientations.
		Grouping opposite jumps as in Theorem~\ref{thm:entropy}
		gives the two currents and \eqref{eq:spatialentropy}, using
		$\Ex c_i=D(\rho)$. Zero-rate pairs contribute zero.
		
		\noindent\textit{(ii)}~For $0<\rho<1$, divide the aggregate incoming minus outgoing
		probability flux at a configuration by its product probability.
		This gives $-2B(h)\sum_i c_i\sigma_i=0$ by the telescoping
		gradient identity of Theorem~\ref{thm:gradienttransport}.
		The product law is stationary. At the two endpoint densities
		the configuration is constant and absorbing.
		The expected net current is
		$\Ex c_i(A\sigma_i+B\sigma_i^2)=2B M$, since $c_i$ is independent of
		the two exchanging bits. Differentiation proves the response formula.
		For reference, the aggregate stationary irreversibility per bond
		under this constant field is
		$2B M\log((A+B)/(A-B))$ (it is zero when $B=0$); the marked one
		is $(1+e^h)\delta M\log((1+\delta)/(1-\delta))$. In particular
		these distinct quantities do not become equal simply because
		stationary density remains a product law.
		
		On the diffusive clock the empirical test drift is
		\begin{align*}
			&\frac{A(h_N)}N\sum_i h_i(\eta)\Delta_N f(i/N)\\
			&\qquad +\frac{NB(h_N)}N\sum_i c_i(\eta)\sigma_i^2
			N\nabla_N f(i/N),
		\end{align*}
		where $h_i$ is the gradient potential, not the applied field, and
		$\nabla_N f=f(\cdot+1/N)-f$. This follows from the signed current
		$c_i(A\sigma_i+B\sigma_i^2)$ and summation by parts. The same
		$O(N^{-1})$ bracket estimate for smooth empirical tests as in the
		unperturbed model applies, since rates are uniformly bounded.
		Both displayed drift terms are uniformly bounded for smooth tests.
		Apply the replacement estimate proved in
		Theorem~\ref{thm:gradienttransport} to the two bounded local
		observables separately. Use the stationary \emph{unmarked} reversible
		process at density $1/2$ as reference. The weights are uniformly
		bounded and have uniformly bounded discrete Lipschitz constants for
		smooth tests. The law being compared records the occupation path only.
		
		The path relative entropy of the driven chain with respect to
		that reference is $O_T(N)$. The initial term is at most $N\log2$,
		and the dynamic term has integrand bounded by
		\[
		N^2\sum_i c_i\,[r_i\log r_i-r_i+1]\le C_E N,
		\qquad r_i=A(h_N)+B(h_N)\sigma_i=1+O(N^{-1}).
		\]
		This follows from the jump likelihood, with null exchanges omitted.
		The entropy inequality for an event transfers the superexponential
		estimate to convergence in probability under the driven chain.
		The comparison uses the aggregate rates after the marks have been
		summed. For $N>2K+4$ a state-changing transposition identifies the bond,
		so these are the rates in the occupation likelihood. Thus both $h_i$ and $c_i\sigma_i^2$
		may be replaced in the displayed drift. Their local means are
		$\Phi(\rho)$ and $2M(\rho)$, respectively. Tightness and passage to
		limits with smoothing blocks as in Theorem~\ref{thm:gradienttransport}
		now identify the weak equation, since $A(h_N)\to1$ and
		$NB(h_N)\to\delta E/2$.
		Uniqueness follows from the same negative-Sobolev estimate with an
		additional Lipschitz flux term. For the difference $v$ of two solutions
		of equal mass, testing against $(-\partial_x^2)^{-1}v$ gives
		\[
		\frac d{dt}\|v\|_{H^{-1}}^2
		\le-2r_0\|v\|_2^2+2|\delta E|\operatorname{Lip}(M)
		\|v\|_{H^{-1}}\|v\|_2.
		\]
		Young's inequality and Gronwall imply equality of solutions. The
		weak testing is justified by time smoothing as before. This proves
		convergence of the empirical paths in the weak-measure topology.
		The bounds on the entropy and drift are uniform on compact
		intervals of $E$. Along $E_N\to E$ the same limit argument gives
		the solution at $E$ since $NB(E_N/N)\to\delta E/2$. For the
		deterministic solutions at $E_N$ and $E$ with the same start,
		the difference estimate has the additional term
		$2|\delta||E_N-E|\|M\|_\infty\|v\|_{H^{-1}}$ on the right.
		Thus their distance in $H^{-1}$ tends to zero uniformly in time,
		which gives uniform weak convergence by smooth approximation.
		If for some tolerance the supremum of the error probabilities
		failed to vanish, a subsequence of fields in the compact interval
		would converge and contradict these two conclusions.
		For the last assertion take the common smooth initial profile
		$\rho_0$. To justify the right derivative at zero, now put
		$v=\rho-\rho_0$ and $y=\|v\|_{H^{-1}}^2$. The same projection
		calculation, with the fixed term $\partial_x^2\Phi(\rho_0)$ and
		the bounded flux $M(\rho)$ estimated in $H^{-1}$, yields
		\[
		\tfrac12 y'(t)+r_0\|v(t)\|_2^2\le C\sqrt{y(t)},\qquad y(0)=0 .
		\]
		Integrating the inequality for $\sqrt{y+\alpha}$ and letting
		$\alpha\downarrow0$ gives $\sqrt{y(t)}\le Ct$. Consequently
		$\int_0^t\|v\|_2^2\,ds=O(t^2)$. The time averages of both Lipschitz
		fluxes therefore converge in $L^2$ to their values at $\rho_0$.
		For each smooth test $f$ the initial right derivative is
		$\int [\Phi(\rho_0)f''+\delta E M(\rho_0)f']\,dx$.
		Choose $f$ with $f'=M(\rho_0)-\int M(\rho_0)\,dx$. The coefficient
		of $\delta E$ is then the strictly positive spatial variance whenever
		$M(\rho_0)$ is nonconstant, proving the asserted distinction.
	\end{proof}
	
	Weakly asymmetric lattice gases already yield driven nonlinear
	diffusion~\cite{BertiniEtAl2013}. The two marks in this construction sum to exactly the
	same passive rate at every size. The same hidden bias fixes the opposite
	stationary currents and the coefficient $\delta E$ of the macroscopic drive
	when only the positive family is tilted by $h_N=E/N$.
	
	\paragraph{From passive paths to a transport coefficient.}
	For the ring in Theorem~\ref{thm:driventransport}, fix $0<\rho<1$, $M=M(\rho)>0$ and
	$|\delta|\le d<1$. The possible slopes $J'(0)=\delta M$ of the
	stationary current fill $[-dM,dM]$ at one and the same passive path
	law. No passive prediction can have worst-case absolute error below
	$dM$, and zero attains it. With $M$ known, a selective measurement
	of the slope to accuracy $\eta$ recovers $\delta$ to accuracy
	$\eta/M$. The same slope enters the flux of
	\eqref{eq:drivenPDE}, so the intervention identifies a coefficient
	of macroscopic evolution.
	
	\begin{theorem}[Fluctuations under weak driving]
		\label{thm:drivenOU}
		Use Theorem~\ref{thm:driventransport} with $h_N=E/N$ and
		initialize in the Bernoulli product law of fixed density
		$\rho\in(0,1)$. For each fixed finite span of real Fourier modes
		closed under spatial differentiation, the centered $\sqrt N$ modes
		on the diffusive clock converge to a stationary Gaussian system
		whose action on tests is
		\begin{equation}\label{eq:drivenOU}
			dX_t(f)=X_t(D(\rho) f''+\delta E M'(\rho) f')\,dt+d\mathcal W_t(f),
			\qquad
			d\langle\mathcal W(f),\mathcal W(g)\rangle_t
			=2M(\rho)\int_{\mathbb T} f'g'\,dx\,dt.
		\end{equation}
		The centered Gaussian initial vector has covariance $\chi\int fg$
		and is independent of the Gaussian driving increments. In particular a normalized cosine
		and sine pair of wave number $k=2\pi j$, $j\ge1$, has drift matrix
		\[
		-D k^2 I_2+\delta E M'(\rho) k
		\begin{pmatrix}0&-1\\1&0\end{pmatrix},
		\]
		and noise covariance $2M k^2 I_2$. It is nonreversible when
		$\delta E M'(\rho)\ne0$ but has the same stationary covariance as
		its reversible counterpart. The random constant mode stays fixed.
		The fluctuation limit uses stationarity, finitely many modes and the stated
		weak drive.
	\end{theorem}
	\begin{proof}
		Product stationarity is exact by the preceding theorem. Its symmetric
		accelerated generator (half the sum with its adjoint) is $A(h_N)$
		times the original reversible accelerated generator. Indeed incoming
		rates for each active exchange reverse $\sigma_i$, while aggregate
		escape rates agree by stationarity. The bounded spatial weight
		Boltzmann--Gibbs estimate \eqref{eq:bg} continues to hold for
		this process. To adapt the proof, solve the
		finite Poisson equation for the block-centered part using the
		negative symmetric generator, on each mass sector. For the solution
		$v$ the sum of the forward martingale for $L_N$ and the corresponding
		backward martingale increment for $L_N^*$ cancels the endpoint terms
		and gives $-2\int L_{N,\rm sym}v$. Their expected bracket energies
		are those of the symmetric Dirichlet form. Doob's inequality gives
		the same maximal bound by the negative symmetric-generator norm
		as in the proof of \eqref{eq:bg}. The block Poincar\'e estimate
		is uniform because $A(h_N)$ stays bounded below. The conditional
		block-mean variance estimate uses only product stationarity, so it
		is unchanged. Apply the estimate to the centered local functions
		$h_i-\Phi(\rho)-D(\rho)(\eta_i-\rho)$ and
		$c_i\sigma_i^2-2M(\rho)-2M'(\rho)(\eta_i-\rho)$: each has zero
		product mean and zero first derivative of its product mean at $\rho$.
		The exact empirical drift computed above, multiplied by $\sqrt N$,
		therefore gives the integrated drift in \eqref{eq:drivenOU},
		with uniform-in-time vanishing remainders. Constant terms telescope;
		on each fixed finite span the discrete derivatives converge to the
		continuous derivatives. More precisely, on test functions the drift is
		$A(h_N)D\Delta_N+2NB(h_N)M'(\rho)N\nabla_N$.
		Write $X_N(f)=N^{-1/2}\sum_i(\eta_i-\rho)f(i/N)$. The coefficient
		error contributes $o(1)$ in integrated $L^2$ by the stationary
		identity $\Ex X_N(f)^2=\chi N^{-1}\sum_i f(i/N)^2$.
		In both applications the centered observable is defined by freezing
		the coefficients at $\rho$ before differentiating its product mean.
		The symmetric Poisson equation is solvable because conditioning on the
		block count and its exterior also centers the remainder conditional on
		the total count. For the two tests the jump bracket is the one in
		Theorem~\ref{thm:transportnoise} with
		rate-times-square replaced by $c_i(A+B\sigma_i)\sigma_i^2$. Its mean
		is $2A M$ (the odd orientation has zero product mean). Bounded local
		dependence under the time marginals gives variance $O(N^{-1})$,
		so integrated brackets converge uniformly; jumps tend uniformly to
		zero. The initial product CLT gives the initial covariance. As in
		Theorem~\ref{thm:transportnoise}, include the initial modes in
		the filtration when passing the martingale identities to the
		limit. The deterministic limiting bracket then gives Gaussian
		innovations independent of the initial modes. The finite linear
		integral equations have a unique solution, giving the claimed path
		convergence. For the sine/cosine pair the drift is the displayed
		matrix and the Lyapunov covariance equation is solved by $\chi I_2$.
		For a stationary Gaussian Markov pair, reversibility would require
		its lagged covariance to be symmetric at all times; differentiating
		at zero rules this out for nonzero rotation coefficient. This
		establishes stationary kinetic non-determination without inferring
		an inhomogeneous stochastic partial differential equation for the fluctuations.
	\end{proof}
	
	\begin{remark}[Information in a marked current]
		\label{rem:marked-status}
		The path-reversal symmetry~\cite{LebowitzSpohn1999} and the entropy
		chain rule~\cite[Theorem~2.5.3]{CoverThomas2006} isolate the loss
		from hiding channel marks (Theorem~\ref{thm:entropy},
		compare~\cite{Esposito2012}). The response calculation then retains
		the mark in the likelihood score~\cite{BaiesiEtAl2009}.
		
		For gradient exclusion, a positive pair channel permits the block
		estimates of~\cite[Sections~5.3--5.5]{KipnisLandim1999}
		(compare~\cite{Funaki2018,GoncalvesEtAl2009,Nahum2024,Nahum2025}).
		The equilibrium fluctuations use martingale convergence~\cite{Whitt2007}.
		Selective driving reveals currents and their fluctuations even when
		passive occupations coincide (Theorems~\ref{thm:driventransport}
		and~\ref{thm:drivenOU}).
	\end{remark}
	
	\Needspace{14\baselineskip}
	\section{Recovering carrier interactions from phase response}\label{sec:phase}
	Near synchrony, the linear response of a phase-locked assembly
	measures pairwise coupling. Pair matrices can lose information about
	higher-order interactions~\cite{BattistonEtAl2020,LaRockLambiotte2025}
	that graph update functions
	retain~\cite{PeixotoEtAl2026,RommensEtAl2026}.

	Cozzo~\cite[Theorem~5 and Example~2]{Cozzo2026} uses the Pasch trade
	to study inclusion moments for binary responses. We prove that the
	labelled locking response through degree five recovers all aggregate
	weights for a prescribed phase potential with known $\alpha\ne0$,
	connected pair projection and positively weighted pairs and triples
	(Theorem~\ref{thm:locking-response}). This measurement complements
	time-series reconstruction~\cite{MaliziaEtAl2024,DelabaysEtAl2025} and
	tests based on instability and amplitude
	coefficients~\cite{MouyebeBloch2026}.
	
	\subsection{Attraction and coherence under carrier interactions}
	\label{sec:coherence}
	All phase tuples are admitted. Each carrier specifies which phases
	enter a common potential term.
	
	\begin{theorem}[Attraction and coherence from carrier coupling]
		\label{thm:coherence}
		Let $I$ be a finite unit set, $|I|=n\ge2$, with a finite family of
		selected carrier supports $e\subset I$ of size at least two. Give each
		carrier a positive weight $\kappa_e$ and put
		\[
		S_e(\theta)=\sum_{i<j\in e}(1-\cos(\theta_i-\theta_j)).
		\]
		For fixed $\alpha\ge0$ and common intrinsic frequency $\omega$, take the
		admitted deterministic phase law
		\[
		\dot\theta_i=\omega+\sum_{e\ni i}\kappa_e(1+\alpha S_e(\theta))
		\sum_{j\in e}\sin(\theta_j-\theta_i).
		\]
		The read/write supports of the carrier interactions are their own
		units; no equal-phase admission is imposed. Suppose the weighted
		pairwise co-incidence graph with quadratic form
		$Q(f)=\sum_e\kappa_e\sum_{i<j\in e}(f_i-f_j)^2$ is connected.
		Let its gap be
		\[
		\lambda_2=\min\{Q(f)/\textstyle\sum_i f_i^2:\ \sum_i f_i=0,\ f\ne0\}.
		\]
		If initially all phases admit real representatives in an interval of
		width $d_0<\pi$ (and $d_0>0$), choose those representatives and evolve
		the corresponding real lifts. With $\bar\theta=n^{-1}\sum_i\theta_i$,
		let $V=n^{-1}\sum_i(\theta_i-\bar\theta)^2$ and
		$R=|n^{-1}\sum_i e^{\mathrm i\theta_i}|$. Then
		\[
		\bar\theta(t)=\bar\theta(0)+\omega t,\qquad
		V(t)\le V(0)e^{-2\lambda_2(\sin d_0/d_0)t},\qquad
		1-R(t)\le V(t)/2.
		\]
		In the zero-width case the phases remain identical. The result extends
		to families of increasing size as a uniform collective coherence bound
		whenever the gaps are uniformly positive and the initial widths are
		bounded above by a fixed $d_*<\pi$. The synchronization result uses the stated initial arc and a common intrinsic
		frequency.
	\end{theorem}
	\begin{proof}
		Subtract the common rotation $\omega t$; the interaction law is invariant
		under this translation. The field is smooth and bounded for each finite
		system, giving global unique lifted solutions. At a maximum lifted
		phase inside an arc of width less than $\pi$, every sine term in that
		unit's equation is nonpositive, while the corresponding terms at a
		minimum are nonnegative. All carrier multipliers are nonnegative.
		The maximum of finitely many differentiable functions has upper right
		Dini derivative the maximum of the derivatives over maximizers, and
		the analogous minimum has lower right Dini derivative the minimum
		of its minimizers. Therefore the extrema are nonincreasing and
		nondecreasing respectively as long as the width is less than $\pi$.
		Continuity and $d_0<\pi$ prevent exit to width $\pi$, and keep the
		initial interval invariant in the rotating frame. Pairwise antisymmetry
		within each carrier proves conservation of the lifted phase mean in
		that frame. This mean is lift-dependent, whereas $R$ is a circle
		observable.
		
		Writing $\delta_i=\theta_i-\bar\theta$ and summing each unordered pair
		inside a carrier once gives the exact identity
		\[
		\frac n2\dot V=-\sum_e\kappa_e(1+\alpha S_e)
		\sum_{i<j\in e}(\theta_i-\theta_j)\sin(\theta_i-\theta_j).
		\]
		For $|x|\le d_0$ one has $x\sin x\ge (\sin d_0/d_0)x^2$ by monotonicity
		of $\sin x/x$ on $(0,\pi)$. Since $S_e\ge0$ and $\alpha\ge0$, the gap
		inequality gives the claimed exponential bound on $V$ by Gronwall.
		Connectedness ensures positivity of the gap: the zero quadratic-form
		vectors are precisely constants, and the minimum over the mean-zero
		unit sphere is positive. Finally
		$R\ge\mathrm{Re}(n^{-1}\sum_i e^{\mathrm i\delta_i})\ge1-V/2$ by
		$1-\cos x\le x^2/2$. The uniform assertion follows by applying the
		same estimate at every size. No limiting law or exchange of long-time
		and size limits is required for that uniform dispersion bound.
	\end{proof}
	
	\begin{example}[Equal pair counts with different transients]
		\label{ex:coherence}
		Use the Pasch families in Corollary~\ref{cor:pasch-critical}, with
		unit carrier weights and $\alpha>0$. The quadratic form $Q$ and the
		linearization at synchronization are identical: $S_e$ is quadratic
		in the small phase differences, while the linearization of each sine
		is its argument. Nevertheless the nonlinear carrier multipliers retain
		the triple grouping. Set phases $(a,2a,0,0,0,0)$ for $0<a<\pi/4$. Put
		$u=1-\cos a$, $v=1-\cos(2a)$. For family $\mathcal A$ the third unit
		receives the two nonzero sine contributions in one carrier with
		$S_e=2u+v$; for $\mathcal B$ it receives them in separate carriers with
		$S_e=2u$ and $2v$. The difference of the third-unit velocities is
		\begin{align*}
			\dot\theta_3^{\mathcal A}-\dot\theta_3^{\mathcal B}
			&=\alpha\{v\sin a+(2u-v)\sin(2a)\}\\
			&=2\alpha\sin a(1-\cos a)^2(1+2\cos a)>0.
		\end{align*}
		The bare pairwise terms cancel, and both families are connected and
		satisfy Theorem~\ref{thm:coherence}. This establishes distinct
		transients under one common nonlinear carrier rule, despite identical
		linear synchronization stability and eventual coherence of the specified
		initial data. The two transients separate the laws without determining whether their
		synchronization thresholds differ.
	\end{example}
	
	\subsection{Heterogeneous frequencies and intermittent connectivity}
	\label{sec:locking}
	Frequency synchronization (equal asymptotic velocities) does not require
	identical phases. In particular, heterogeneous intrinsic frequencies need
	not permit an equal-phase solution. We retain the carrier disagreement
	$S_e$ of Theorem~\ref{thm:coherence} and the marked potential
	\[
	U(x)=\sum_e\kappa_e\left(S_e(x)+\frac{\alpha}{2}S_e(x)^2\right).
	\]
	Here $x$ denotes real phase lifts, the common law is a gradient interaction
	on each selected carrier, and neither the phase law nor its weights are
	inferred from bare incidence. Classical phase-cohesive locking and
	higher-order oscillator multistability have extensive antecedents
	\cite{DorflerBullo2014,SkardalArenas2019}. The following results use a
	specified native carrier energy and explicitly distinguish frequency
	locking, coherent observations, and recovery of the interaction grouping.
	
	\begin{theorem}[Locking with heterogeneous frequencies]
		\label{thm:locking}
		Use a fixed connected weighted pairwise co-incidence graph on $n\ge2$ units as in
		Theorem~\ref{thm:coherence}, with $\kappa_e>0$, $\alpha\ge0$ and
		arbitrary constant intrinsic frequencies $\omega_i$. Write
		$E=\{x\in\mathbb R^n:\sum_i x_i=0\}$,
		$\nu_i=\omega_i-\bar\omega$, $\bar\omega=n^{-1}\sum_i\omega_i$, and let
		$L$ be the weighted pairwise co-incidence Laplacian, with gap $\lambda_2$ on
		$E$. The mean-subtracted phase dynamics are
		$\dot x=\nu-\nabla U(x)$.
		Choose $r>0$ with $d=\sqrt2r<\pi/2$. If
		\begin{equation}\label{eq:locking}
			\|\nu\|_2<\lambda_2 r\frac{\sin d}{d},
		\end{equation}
		then the closed ball $B_E(r)$ is forward invariant and contains a unique
		locked state $x_\nu$ in its interior. It is the only solution of
		$\nabla U(x)=\nu$ in the entire convex cohesive region
		$\{x\in E:\max_i x_i-\min_i x_i\le d\}$. For initial states in the ball,
		\[
		\|x(t)-x_\nu\|_2\le e^{-\lambda_2\cos(d)t}\|x(0)-x_\nu\|_2,
		\qquad \dot\theta_i(t)\longrightarrow\bar\omega.
		\]
		Moreover $\|x_\nu\|_2\le\|\nu\|_2/(\lambda_2\sin(d)/d)$ and the locking
		map on the open frequency ball in \eqref{eq:locking} is analytic,
		with $\|x_\nu-x_{\tilde\nu}\|_2\le
		\|\nu-\tilde\nu\|_2/(\lambda_2\cos d)$. The asymptotic circular
		coherence obeys $1-R_\infty\le \|x_\nu\|_2^2/(2n)$.
		In the declared lift and Euclidean ball, these conditions suffice for locking.
		They are not necessary. The frequency bound controls the vector norm and gives
		no size-independent guarantee for arbitrary per-unit detuning.
	\end{theorem}
	\begin{proof}
		Carrier rotation invariance gives $\sum_i\partial_i U=0$, so the lifted
		mean rotates at $\bar\omega$ and $E$ is invariant in that frame. For any
		$h\in E$ and any $x$ of width at most $d$, direct differentiation gives
		\begin{align*}
			h^{\mathsf T}\nabla^2 U(x)h
			&=\sum_e\kappa_e\bigg[(1+\alpha S_e)
			\sum_{i<j\in e}\cos(x_i-x_j)(h_i-h_j)^2\\
			&\hspace{37mm}+\alpha(\nabla S_e\cdot h)^2\bigg]
			\ge\cos(d)\,h^{\mathsf T}Lh.
		\end{align*}
		All points in $B_E(r)$ have width at most $\sqrt2r$ by Cauchy--Schwarz.
		On its sphere the pairwise antisymmetry identity gives
		$x\cdot\nabla U(x)\ge (\sin d/d)x^{\mathsf T}Lx$, so
		$x\cdot(\nu-\nabla U(x))<0$ by \eqref{eq:locking}.
		Smoothness gives forward invariance. A minimizer of $U-\nu\cdot x$ on
		this compact ball cannot lie on the sphere: its inward radial derivative
		would be negative. It therefore solves the locked equation. Strong
		convexity on the convex width region gives uniqueness there, and
		integration of the Hessian along the segment between two trajectories
		in the ball gives the contraction estimate by differentiation of their
		squared distance. Apply this with the locked state; the velocity
		conclusion follows by continuity. The radial inequality applied at the
		lock gives its norm estimate, including the zero case. Strong
		monotonicity applied to two locked states gives the Lipschitz estimate.
		The analytic implicit function theorem on $E$, where the Hessian is
		invertible, gives analytic dependence. Finally use
		$R\ge n^{-1}\sum_i\cos x_i\ge1-\|x\|_2^2/(2n)$.
	\end{proof}
	
	\begin{corollary}[Uniform locking for dense projections]
		\label{cor:dense}
		In the same attractive model suppose the weighted pairwise co-incidence
		weights satisfy $w_{ij}=\sum_{e\supset\{i,j\}}\kappa_e\ge K/n$ for
		all distinct $i,j$, where $K>0$. Write
		$\Delta\omega=\max_i\omega_i-\min_i\omega_i$. If for some $d\in(0,\pi/2)$
		\[
		\Delta\omega<K\sin d,
		\]
		then the entire lifted mean-zero width region $D_d=\{x\in E:\max x-\min x\le d\}$
		is forward invariant and contains a unique frequency lock $x_\nu$.
		Every trajectory starting there converges exponentially to it with
		Euclidean distance rate at least $K\cos d$, and the locked width is at
		most $\arcsin(\Delta\omega/K)$. In particular, if $K,d$ and the detuning
		range are uniform over a size-indexed family, the estimate in
		normalized squared Euclidean distance is uniform in size. This does
		not require the unnormalized norm of the detuning vector to be bounded.
	\end{corollary}
	\begin{proof}
		Let $D=\max_i x_i-\min_i x_i$. At maximizers and minimizers of the
		phases, the interaction contributions point inward while $D\le d$.
		Dropping all excess attractive weights (and using $1+\alpha S_e\ge1$)
		gives the upper Dini derivative
		\[
		D^+D\le\Delta\omega-\frac K n\sum_j
		[\sin(\max x-x_j)+\sin(x_j-\min x)]
		\le\Delta\omega-K\sin D.
		\]
		The last inequality follows from $\sin u+\sin v\ge\sin(u+v)$ when
		$u,v\ge0$ and $u+v\le\pi$. The same bound holds at a zero width, using
		the extremal velocities. The strict inward inequality at $D=d$ proves
		invariance. On $E$, $D_d$ is convex and compact, and the complete-graph
		lower bound gives $L|_E\succeq K I$. As shown in the preceding theorem,
		$\nabla^2 U|_E\succeq K\cos(d) I$ on $D_d$. Existence can be proved
		without a boundary optimization condition: along an invariant
		trajectory the bounded-below tilted potential $U-\nu\cdot x$ has
		derivative $-\|\dot x\|_2^2$. Some sequence of times going to infinity
		therefore has vanishing velocity; compactness gives a locked point.
		Strong monotonicity gives uniqueness and the exponential estimate.
		At a lock the diameter derivative is zero, so the Dini bound and
		monotonicity of sine on $[0,d]$ give the stated diameter bound. Finally
		apply the exponential estimate to $n^{-1}\|x(t)-x_\nu\|_2^2$; its
		initial value is at most $4d^2$ because each of the two mean-zero
		vectors has coordinates bounded by $d$ in magnitude.
	\end{proof}
	
	\begin{proposition}[Necessary cut balance for locking]
		\label{prop:cut}
		Use the attractive dynamics of Theorem~\ref{thm:locking} with
		arbitrary detuning, without imposing \eqref{eq:locking}. A lock of
		width at most $d<\pi/2$ must satisfy, for every subset $A\subset I$,
		\[
		\left|\sum_{i\in A}\nu_i\right|
		\le \sin d\sum_e\kappa_e
		\left[1+\alpha\binom{|e|}{2}(1-\cos d)\right]
		|e\cap A|\,|e\setminus A|.
		\]
		Failure at one cut excludes every such cohesive lock, regardless of its
		initialization. Even strict inequalities on all nontrivial cuts
		do not suffice in general for this width bound.
	\end{proposition}
	\begin{proof}
		Sum the locked equations over $A$. The pairs internal to $A$ cancel
		exactly, and the remaining contribution of $e$ is its common multiplier
		times the sine sum over pairs crossing the cut. Each sine has magnitude
		at most $\sin d$; also $S_e\le\binom{|e|}{2}(1-\cos d)$. Taking absolute
		values gives the result. The multiplier retains the carrier sizes and marked weights.
		
		To disprove sufficiency take the path $1$--$2$--$3$ with unit edge
		weights, $\alpha=0$, $0<d<\pi/2$ and
		$\nu=(\sin a,0,-\sin a)$ with $d/2<a<d$.
		Each nontrivial cut has at least one crossing edge and imbalance
		at most $\sin a<\sin d$. In a lock of width at most $d$ the
		endpoint equations force $x_1-x_2=x_2-x_3=a$ by injectivity
		of sine on $[-d,d]$. This gives width $2a>d$, a contradiction.
	\end{proof}
	
	The path example separates bounds on individual cuts from a bound
	on the total spread of the lifts. Which conditions on the phase
	differences, together with cut balance, guarantee a lock of the
	prescribed width?
	
	\begin{theorem}[Coherence under intermittent connectivity]
		\label{thm:switch}
		Allow nonnegative time-dependent carrier weights $\kappa_e(t)$, for a
		finite potential support family of maximum arity $k$, with common
		intrinsic frequency and $\alpha\ge0$. Assume measurable weights and
		well-posed absolutely continuous phase paths (for example bounded
		piecewise-continuous prescribed weights). For a state-dependent selection
		rule the same result applies along solutions if all the following bounds
		hold along them. Write $L(t)$ for the weighted pairwise co-incidence Laplacian,
		and assume $\|L(t)\|_{2\to2}\le M_0$ almost everywhere. Suppose there exist
		$\tau>0$ and $\eta>0$ such that, for all $t\ge0$ and $h\in E$,
		\[
		\int_t^{t+\tau} h^{\mathsf T}L(v)h\,dv\ge\eta\|h\|_2^2.
		\]
		No instantaneous connectivity is required. For initial lifted width
		$d_0\in(0,\pi)$ put $c_0=\sin(d_0)/d_0$ and
		$M=(1+2\alpha\binom{k}{2})M_0$. Then the mean-subtracted state satisfies
		\[
		\|x(t)\|_2^2\le (1-q)^{\lfloor t/\tau\rfloor}\|x(0)\|_2^2,
		\qquad q=\frac{c_0\eta}{1+M^2\tau^2}>0.
		\]
		In particular coherence is uniform for growing families if $d_0$ is
		bounded strictly below $\pi$ and the window parameters and activity
		bounds are uniform. The assertion covers changes of selected carriers on
		a potential atlas; it does not establish existence of an arbitrary
		state-dependent discontinuous switching law.
	\end{theorem}
	\begin{proof}
		The extrema and mean argument of Theorem~\ref{thm:coherence} applies
		almost everywhere to the lifted paths, since all multipliers are
		nonnegative. Thus the initial interval is invariant in the common
		rotating frame. The zero-width case is invariant as well. Write the
		resulting equation as $\dot x=-A(t)x$, with the symmetric Laplacian
		$A(t)$ formed by multiplying each pair weight of a carrier by
		$(1+\alpha S_e)\operatorname{sinc}(x_i-x_j)$, where
		$\operatorname{sinc}(0)=1$. It satisfies $c_0L(t)\preceq A(t)$,
		$\|A(t)\|\le M$, and $A(t)\one=0$. Over any window $[t,t+\tau]$ set
		$J=\int_t^{t+\tau}x(v)^{\mathsf T}A(v)x(v)\,dv$. Energy decreases by
		$2J$. The inequality $A^2\preceq MA$ and Cauchy--Schwarz yield
		$\|x(v)-x(t)\|_2^2\le\tau M J$ throughout the window. Hence
		\begin{align*}
			c_0\eta\|x(t)\|_2^2
			&\le\int_t^{t+\tau}x(t)^{\mathsf T}A(v)x(t)\,dv\\
			&\le 2J+2M\int_t^{t+\tau}\|x(t)-x(v)\|_2^2\,dv\\
			&\le2(1+M^2\tau^2)J.
		\end{align*}
		Iteration proves the estimate (indeed $q\le M\tau/(1+M^2\tau^2)\le1/2$).
		For growing families use the same bound for $V=\|x\|_2^2/n$ and
		$1-R\le V/2$. For example, switching between the single edges $12$ and
		$23$ for one unit of time each in a two-periodic schedule on three
		vertices satisfies the window hypothesis with $\tau=2$, $\eta=1$ at unit
		weights, despite a disconnected graph at each individual time.
	\end{proof}
	
	\subsection{Recovering weighted triple supports from the locking response}
	\label{sec:locking-response}
	We observe the full labelled phase lock in the mean-zero lift and
	determine which Taylor coefficients identify the weighted triples.
	
	\begin{theorem}[Fifth-order response recovers weighted triples]
		\label{thm:locking-response}
		Work in the phase-locking specialization of
		Section~\ref{sec:locking}, with potential
		\[
		U(x)=\sum_e\kappa_e\Bigl(S_e(x)+\frac{\alpha}{2}S_e(x)^2\Bigr),
		\qquad S_e(x)=\sum_{i<j\in e}\bigl(1-\cos(x_i-x_j)\bigr),
		\]
		and observe the full labelled locking response. Suppose each selected
		carrier has size two or three, with positive weights (aggregated for
		identical supports), a connected weighted pair projection, and a
		common known $\alpha\ne0$. Negative
		$\alpha$ is permitted here only with the local locking conclusion near
		synchronization. \par
		\noindent\textup{(i)}~The local analytic map $\nu\mapsto x_\nu$ on $E$,
		$\nabla U(x_\nu)=\nu$, exists uniquely near zero and gives locally
		exponentially stable locked states for small detuning. \par
		\noindent\textup{(ii)}~Its Taylor jet
		through degree five determines all weighted two- and three-carrier
		supports. \par
		\noindent\textup{(iii)}~In the pure triple class, the response jet through degree three
		is determined by the pair projection and $\alpha$ alone; it need not
		recover the triple supports. In particular the two pure Pasch families
		of Example~\ref{ex:pasch-energy} have the same first- and
		third-order responses, but different fifth-order responses, under the
		same law and weights. Recovery uses the full labelled response and a known law. Changing the
		mechanism or observing only part of the response changes the inverse problem.
	\end{theorem}
	\begin{proof}
		\textit{(i)}~At zero, $\nabla^2U=L$, since $S_e$ has a quadratic zero and
		$\nabla S_e(0)=0$. The analytic implicit function theorem on $E$ gives
		the local response; continuity of the positive restricted Hessian gives
		local exponential stability, even if $\alpha<0$. The gradient is odd,
		so the inverse response is odd too. Its linear derivative is the inverse
		of $L|_E$. \par
		\noindent\textit{(ii)}~Given the degree-five jet of the response, formally compose its
		inverse: at each degree the unknown coefficient is determined uniquely
		by the invertible linear derivative and previously recovered coefficients.
		This recovers the gradient jet through degree five on $E$. Integrating
		along rays from zero recovers the Taylor polynomial of $U$ through
		degree six, with $U(0)=0$. Translation invariance recovers this polynomial
		on all of $\mathbb R^n$ by substituting $x-\bar x\one$ for $x$.
		
		Put $q_e=\sum_{i<j\in e}(x_i-x_j)^2$ and
		$r_{e,2h}=\sum_{i<j\in e}(x_i-x_j)^{2h}$. Taylor expansion gives the
		contribution of $e$ through degree six, divided by $\kappa_e$,
		\[
		\frac{q_e}{2}-\frac{r_{e,4}}{24}+\frac{\alpha q_e^2}{8}
		+\frac{r_{e,6}}{720}-\frac{\alpha q_e r_{e,4}}{48}.
		\]
		For a triple, the three cyclic differences sum to zero and
		$q_e^2=2r_{e,4}$, by expanding the square using the zero-sum relation.
		Consequently its quartic term is pair-additive and its only potentially
		three-variable sextic contribution is $-\alpha q_e^3/96$.
		For a triple, write $q_e=2(P-B)$ where
		$P=x_i^2+x_j^2+x_k^2$ and $B=x_ix_j+x_jx_k+x_kx_i$.
		The coefficient of $x_i^2x_j^2x_k^2$ in $q_e^3$ is
		$8(6-0+3\cdot3-6)=72$ by expanding $(P-B)^3$. No carrier of size at most three other than $\{i,j,k\}$ can
		contribute to this monomial. If $U_6$ is the recovered homogeneous
		sextic polynomial, it follows that the aggregated triple weight is
		\begin{equation}\label{eq:recovery}
			\kappa_{ijk}=-\frac{4}{3\alpha}
			[x_i^2x_j^2x_k^2]U_6.
		\end{equation}
		Subtracting these recovered triple weights from the off-diagonal
		pairwise co-incidence weights $-L_{ij}$ recovers the aggregated two-carrier
		weights. This proves recovery, including the absence of a support when
		its weight is zero. \par
		\noindent\textit{(iii)}~In the pure triple class both the quadratic and
		quartic potentials are pair-additive, hence the inverse jets through
		cubic order coincide whenever $L$ coincides. The Pasch families have
		identical $L$ and different triple weights. Equation~\eqref{eq:recovery}
		forces their quintic response jets to differ. At $\alpha=0$ the potential
		is exactly pair-additive, so full response no longer recovers triples;
		this explains the nonzero-law hypothesis.
	\end{proof}
	
	\paragraph{Resolution of the Pasch pair by a phase experiment.}
	The activation rule of Proposition~\ref{prop:pasch-collective} reads
	a triple directly. To distinguish the same two templates using only
	labelled locked states, choose $v\in E$ on which the difference
	of the two homogeneous terms of degree five is a nonzero vector $w$.
	Such a direction exists by Theorem~\ref{thm:locking-response}. Oddness and analyticity give
	\[
	x^{\mathcal A}_{\epsilon v}-x^{\mathcal B}_{\epsilon v}
	=\epsilon^5 w+O(\epsilon^7).
	\]
	For these known alternatives, closed error balls are disjoint precisely
	when their common radius is less than half the norm of this difference.
	Errors $o(|\epsilon|^5)$ therefore suffice. This order describes a
	local locking measurement. For translated triples on a ring the
	difference of strain diffusivities starts at order $q^4$
	(Proposition~\ref{prop:strainseparation}), with a different experimental parameter $q$.
	
	\subsection{Competing interactions and cluster stability}
	\label{sec:clusters}
	With $\alpha<0$ the multiplier $1+\alpha S_e$ can change sign even for
	positive incidence weights. This competition permits clustering.
	
	\begin{proposition}[Signed Hessian at binary patterns]
		\label{prop:cluster}
		Take common intrinsic frequency and any real $\alpha$, with positive
		carrier weights. For a declared binary pattern $\sigma_i\in\{+1,-1\}$,
		assign phases $0$ on the plus units and $\pi$ on the minus units, and
		subtract the lifted mean. This configuration $x^*$ is a relative
		equilibrium. Write $p_e$ and $q_e^-$ for the number of plus and minus
		units in $e$. Its Hessian quadratic form on $E$ is exactly
		\[
		h^{\mathsf T}\nabla^2U(x^*)h
		=\sum_e\kappa_e(1+2\alpha p_eq_e^-)
		\sum_{i<j\in e}\sigma_i\sigma_j(h_i-h_j)^2.
		\]
		Strict positivity on $E$ implies local exponential attraction modulo
		common rotation; a negative direction implies linear and nonlinear
		instability. A pattern with positive definite Hessian on $E$ persists as a locally unique,
		exponentially attracting frequency-locked state under sufficiently small
		heterogeneous detunings in $E$. No conclusion is drawn from a singular
		nonnegative Hessian alone. In particular, the ordinary first circular
		moment $R_1=|n^{-1}\sum_i e^{\mathrm i\theta_i}|$ can vanish at a
		stable balanced binary pattern, while the second moment
		$R_2=|n^{-1}\sum_i e^{2\mathrm i\theta_i}|$ equals one.
	\end{proposition}
	\begin{proof}
		Every sine of a pair difference vanishes, so $\nabla S_e(x^*)=0$.
		The disagreement is $S_e=2p_eq_e^-$ and the cosine of a difference
		is $\sigma_i\sigma_j$. The Hessian identity in the proof of
		Theorem~\ref{thm:locking} then gives the displayed signed form,
		without any assumption on the sign of its multipliers. On $E$, a
		positive Hessian remains uniformly positive on a small convex ball,
		where the gradient descent contracts to the equilibrium; a negative
		Hessian direction gives a positive eigenvalue of the linearized ODE and
		instability by the linearization instability theorem. The implicit
		function theorem and continuity of the Hessian prove persistence in the
		positive case. The moment statements follow by direct substitution.
		For example, a single two-unit carrier with opposite signs
		and $\alpha<-1/2$ gives the positive effective edge weight
		$-\kappa_e(1+2\alpha)$ and realizes the balanced attracting case.
	\end{proof}
	
	\begin{theorem}[Equal pair counts with different cluster stability]
		\label{thm:clustersep}
		Take the two Pasch triple families $\mathcal A,\mathcal B$ of
		Corollary~\ref{cor:pasch-critical}, and add to each the same three
		two-carriers $45,46,56$. Give all carriers unit weight, use common
		intrinsic frequency, and the same law $\alpha=-1/2$. All six phases are
		independently admitted. The weighted pairwise co-incidence matrix and the
		linearization at full synchronization agree. Full synchronization is
		locally exponentially attracting in both systems. But the balanced
		binary phase pattern with plus units $1,2,3$ and minus units $4,5,6$
		is locally exponentially attracting in $\mathcal A$ and unstable in
		$\mathcal B$. Thus $\mathcal A$ has two distinct stable coherent regimes
		with $(R_1,R_2)=(1,1)$ and $(0,1)$ respectively. The stable regimes
		persist under sufficiently small heterogeneous intrinsic frequencies;
		the continued binary equilibrium of $\mathcal B$ remains unstable.
		For frequencies constant within each type, these conclusions
		extend to a growing family by replacing
		each type by $m$ persistent copies, lifting each carrier to all tuples
		with one unit of each type in the carrier, and using weight
		$m^{1-|e|}$ per lifted carrier. In particular, the type-constant dynamics are exact at every size. The full
		linear stability distinction at the binary configuration persists, with a
		size-uniform positive gap for $\mathcal A$. The type-constant basin and
		sufficiently small \emph{type-dependent} frequency perturbations can be chosen
		independently of $m$. The attraction result is local in the specified phase coordinates.
	\end{theorem}
	\begin{proof}
		Each Pasch family uses the same pair list, once each; the added pairs
		are identical. At synchronization the Hessian is exactly the common
		positive pairwise co-incidence Laplacian on $E$. At the binary pattern, a
		pure triple has multiplier $1$ and a mixed triple has multiplier $-1$.
		The added pairs are pure minus and have multiplier $1$. Hence the
		signed Hessian is a Laplacian with the following effective weights:
		for $\mathcal A$, the plus triangle has weight $1$, the minus triangle
		has weight $0$ after cancellation, and the six cross edges have weight
		$1$. The nonnegative graph is connected. For $\mathcal B$, the plus
		triangle has weight $-1$, the minus triangle has weight $2$, and the
		same six cross edges have weight $1$. A nonzero vector supported on
		the plus triangle with plus entries summing to zero has quadratic form
		$(-3+2)\|h\|_2^2=-\|h\|_2^2$. The restricted Hessian of $\mathcal B$
		is also invertible: with the cross-incidence matrix $C$ having row and
		column sums two (a complement of a permutation matrix), the mean-zero
		within-group blocks are $-I$ and $8I$ and the off-diagonal is $-C$.
		On the two within-group mean-zero planes $C$ is an isometry, giving
		pairs of eigenvalues $(7\pm\sqrt{85})/2$; the intergroup contrast
		has eigenvalue $4$. All are nonzero. Proposition~\ref{prop:cluster}
		gives the stable continuations. In $\mathcal B$ the implicit
		function theorem on $E$ applies by invertibility, and a negative
		Hessian direction persists by continuity. Their
		coherence moments are continuous under these perturbations.
		
		For the growing family, a fixed copy of one type lies in exactly
		$m^{|e|-1}$ lifts of a carrier of that type. The declared weights cancel
		this multiplicity. With equal phase and frequency within a type, the
		ODE is exactly the six-type equation, by uniqueness and permutation
		symmetry. At a binary type-constant configuration, every pair of copies
		of distinct types $i,j$ has the effective base Hessian weight divided
		by $m$, because each such pair belongs to $m^{|e|-2}$ lifts of a base
		carrier $e$. For any variation write $h_{i,r}=\bar h_i+\widetilde h_{i,r}$
		with $\sum_r\widetilde h_{i,r}=0$. The lifted quadratic form for base
		signed weights $w_{ij}$ is exactly
		\[
		m\sum_{i<j}w_{ij}(\bar h_i-\bar h_j)^2
		+\sum_i\left(\sum_{j\ne i}w_{ij}\right)
		\sum_{r=1}^m\widetilde h_{i,r}^2.
		\]
		The two terms are on orthogonal subspaces. In $\mathcal A$ the minimum
		weighted degree is two and the base gap is positive, so the lifted
		mean-zero Hessian has a positive lower bound independent of $m$.
		In $\mathcal B$ the type-constant unstable direction persists.
		At full synchronization the same decomposition with the common
		positive pair weights gives a uniform positive gap. For nearby lifted configurations the operator norm of the Hessian perturbation
		is at most $C\max_{i,r}|x_{i,r}-x^*_{i,r}|$, with $C$ independent of $m$.
		Indeed, each local Hessian is Lipschitz on the small fixed neighborhood.
		Carrier sizes are bounded, and the total weight incident to any one copy equals
		the fixed base total. Summing the local quadratic-form bounds gives
		the claimed operator-norm bound. Thus small type-dependent detunings
		continue the two attracting type-constant states with a uniform full
		linear gap and local attraction; the unstable type-constant continuation
		also persists by the six-type construction. In $\mathcal B$
		the plus types have signed degree $-2+2=0$, so for $m>1$
		there are extra zero directions within these types. The unstable
		continuation here uses type-dependent frequencies and makes no
		claim of full-space uniqueness. The type-constant phase equations and their local basins
		are independent of $m$. A ball of fixed \emph{unnormalized} Euclidean
		radius about a lifted stable lock gives one full-space local basin by
		strong convexity. Uniformity in $m$ for the type-constant basin leaves open the size of a basin
		in normalized Euclidean norm for arbitrary non-type-constant perturbations. The lifted example
		is therefore a size-indexed realization with unchanged admitted law,
		per-unit activity and comparison, not only a fixed six-unit witness.
	\end{proof}
	
	Pairwise incidence and the linearization at synchrony can miss a stable
	cluster. Recovery from a labelled quintic response uses the specified
	nonlinear law.
	
	\subsection{Twisted states and their linear relaxation}
	\label{sec:twists}
	On a ring, coherent spatial order can coexist with a small synchronization
	moment even when the multiplier stays attractive.
	
	\begin{theorem}[Fourier stability of twisted states]
		\label{thm:twists}
		Let the unit set be $\mathbb Z/n\mathbb Z$. Fix a finite list of carrier
		support templates $S_a\subset\mathbb Z$ of size at least two, with
		positive weights $\ell_a$ and a common $\alpha\ge0$. Take $n$ large enough
		that distinct offsets in each template remain distinct modulo $n$.
		Include every translation of each template as a marked channel with
		weight $\ell_a$ (retain multiplicities of coincident supports). Assume
		the resulting pair graph is connected. Use the same phase-gradient
		law $U$ and a common intrinsic frequency. \par
		\noindent\textup{(i)}~For each integer $k$, the
		configuration of phases $\theta_i=q i$ modulo $2\pi$, with
		$q=2\pi k/n$, is a relative equilibrium. Put
		\[
		S_a(q)=\sum_{s<t\in S_a}(1-\cos(q(s-t))),\qquad
		v_{a,s}(q)=\sum_{t\in S_a}\sin(q(s-t)).
		\]
		The restricted Hessian eigenvalues, indexed by nonzero Fourier modes
		$p\in\{1,\ldots,n-1\}$ and $\xi=2\pi p/n$, are exactly
		\begin{align*}
			\Lambda_p={}&\sum_a\ell_a(1+\alpha S_a(q))
			\sum_{s<t\in S_a}\cos(q(s-t))|1-e^{\mathrm i\xi(s-t)}|^2\\
			&+\alpha\sum_a\ell_a
			\left|\sum_{s\in S_a}v_{a,s}(q)e^{\mathrm i\xi s}\right|^2.
		\end{align*}
		If all $\Lambda_p>0$, the twisted state is locally exponentially
		attracting modulo common phase rotation; if some $\Lambda_p<0$, it is
		unstable. In particular a sufficient stability condition is
		$|q(s-t)|<\pi/2$ for every native offset pair (using the displayed
		integer offsets). Zero eigenvalues require further analysis.
		For $k\not\equiv0\pmod n$ the first circular moment is zero, although
		the spatially demodulated moment
		$|n^{-1}\sum_i\exp(\mathrm i(\theta_i-qi))|$ equals one.
		\par
		\noindent\textup{(ii)}~For fixed templates and fixed integers $k,p$, $p\ne0$, as $n\to\infty$,
		\[
		n^2\Lambda_p\longrightarrow (2\pi p)^2D_{\rm coh},\qquad
		D_{\rm coh}=\sum_a\ell_a\sum_{s<t\in S_a}(s-t)^2.
		\]
		Thus the fixed-mode \emph{linearized} relaxation on the $n^2$ clock
		has a diffusive symbol derived from the native phase law. The next subsection relates this symbol to nonlinear transport.
	\end{theorem}
	\begin{proof}
		\textit{(i)}~Rotation invariance and translation invariance imply that the gradient
		components at the twist are all equal: translating the unit indices
		changes the configuration by a common rotation. Their sum is zero
		by rotation invariance, so the gradient vanishes. This argument uses
		circle phases; local lifted perturbations around the twist may be
		chosen freely on the mean-zero space. On every translated carrier the
		pair cosines and the disagreement gradient have the displayed values.
		The Hessian identity from the proof of Theorem~\ref{thm:locking}
		applies without a global short-arc assumption. It defines a real
		symmetric circulant matrix. For the normalized complex Fourier vector
		$h_i=n^{-1/2}e^{\mathrm i\xi i}$, each translated squared pair difference
		contributes $n^{-1}|1-e^{\mathrm i\xi(s-t)}|^2$, and the local squared
		Hermitian modulus of the disagreement derivative contributes
		$n^{-1}|\sum_s v_{a,s}e^{\mathrm i\xi s}|^2$. Summing all $n$
		translations proves the formula; complex Fourier diagonalization gives
		the same real Hessian eigenvalues. The zero Fourier mode is common
		rotation. The positivity and instability assertions follow from the
		local Hessian criterion of Proposition~\ref{prop:cluster} (the
		same gradient argument applies at any equilibrium). When all local
		cosines are strictly positive, the first term is bounded below by a
		positive multiple of the connected pair-graph form; the second term
		is nonnegative. The moment statements follow from the geometric sum
		of the $n$th roots of unity and direct demodulation.
		
		\noindent\textit{(ii)}~For fixed $k,p$, both $q$ and $\xi$ are $O(n^{-1})$. Then $S_a(q)$ is
		$O(n^{-2})$, the cosines tend to one, and
		$n^2|1-e^{\mathrm i\xi(s-t)}|^2\to (2\pi p)^2(s-t)^2$.
		Also $\sum_s v_{a,s}=0$ and $v_{a,s}=O(n^{-1})$, so
		$\sum_s v_{a,s}(e^{\mathrm i\xi s}-1)=O(n^{-2})$; the second term
		vanishes after multiplication by $n^2$. This proves the fixed-mode
		limit. For example $S=\{0,1,2\}$ at weight $\ell$ gives
		$D_{\rm coh}=6\ell$, and every integer $k$ with $|k|<n/8$ is stable
		modulo common rotation. These are distinct labelled relative equilibria
		for distinct $k$ in that range. Nonzero twists in this example are
		locally attracting organized states even with $R_1=0$. This observation
		distinguishes phase balancing from a disordered stochastic state; it
		makes no global basin or switching assertion.
	\end{proof}
	
	\subsection{Phase transport and recovery from strain}
	\label{sec:strain}
	In Theorem~\ref{thm:twists} the winding is fixed. Letting it grow with
	system size gives slowly varying increments of order one. We compare lifted
	phases under the same attractive potential.
	
	\begin{theorem}[Nonlinear strain limit for translated carriers]
		\label{thm:strain}
		Use the translated finite templates $S_a\subset\{0,\ldots,R\}$,
		weights $\ell_a>0$, common frequency and $\alpha\ge0$ of
		Theorem~\ref{thm:twists}, after translation of individual
		templates if necessary. Assume some template contains an adjacent
		pair. Let $m=\max_a |S_a|$ and choose $d>0$ such that
		\begin{equation}\label{eq:straincond}
			Rd<\pi/2,\qquad \alpha(m-1)^2\sin^2(Rd)<\cos(Rd).
		\end{equation}
		On the ring of $n$ units choose real phase lifts with
		$\theta_{i+n}=\theta_i+2\pi k_n$, where $k_n$ is an integer. Remove the
		common rotating frequency. Suppose the initial nearest-neighbor
		strains $r_i=\theta_{i+1}-\theta_i$ lie in $[-d,d]$; they remain there
		for all physical times, with their mean $q_n=2\pi k_n/n$ conserved.
		Define the energy density of a uniform strain by
		\begin{align*}
			S_a(q)&=\sum_{s<t\in S_a}(1-\cos((t-s)q)),\\
			\Psi(q)&=\sum_a\ell_a\left(S_a(q)+\tfrac\alpha2 S_a(q)^2\right).
		\end{align*}
		Let $q_n\to q$, and suppose the scaled initial lifted profiles
		$n^{-1}\theta_i(0)$ converge uniformly on the sampled grid to a
		smooth profile $H_0$ with $H_0(x+1)=H_0(x)+q$ and
		$|H_0'|\le d_0<d$. Let $H$ be the classical solution of
		\begin{equation}\label{eq:phasePDE}
			\partial_t H=\partial_x\Psi'(\partial_x H),\qquad
			H(0,x)=H_0(x),\qquad H(t,x+1)=H(t,x)+q
		\end{equation}
		on a fixed interval $[0,T]$, with bounded spatial derivatives through
		order four. The PDE is uniformly parabolic on the declared strain
		interval; its strain remains in $[-d_0,d_0]$. In particular smooth
		initial data give a classical local horizon. Put
		$H_i^n(t)=H(t,i/n)+(q_n-q)i/n$ and
		$h_i(t)=n^{-1}\theta_i(n^2t)$ in the rotating frame. \par
		\noindent\textup{(i)}~For all sufficiently
		large $n$,
		\begin{align*}
			\sup_{t\le T}\max_i|h_i(t)-H_i^n(t)|
			&\le \max_i|h_i(0)-H_i^n(0)|+C_T(n^{-1}+|q_n-q|),\\
			\int_0^T\frac1n\sum_i|r_i(n^2t)-n(H_{i+1}^n-H_i^n)(t)|^2dt
			&\longrightarrow0.
		\end{align*}
		Thus the periodic continuum strain $r=\partial_xH$ satisfies
		\begin{equation}\label{eq:strainPDE}
			\partial_t r=\partial_x^2\Psi'(r)
			=\partial_x\bigl(D_{\rm coh}(r)\partial_x r\bigr),\qquad
			D_{\rm coh}(r)=\Psi''(r)>0.
		\end{equation}
		\par
		\noindent\textup{(ii)}~The coefficient at zero is the linear relaxation coefficient in
		Theorem~\ref{thm:twists}. More generally its Fourier eigenvalues
		at twists of strain $q_n\to q$ satisfy
		$n^2\Lambda_p\to(2\pi p)^2\Psi''(q)$ for each fixed nonzero $p$.
		The result concerns small-strain lifted phase fields with a declared
		spatial embedding and winding, not arbitrary circle-phase profiles or
		phase slips. It is a deterministic nonlinear hydrodynamic theorem.
	\end{theorem}
	\begin{proof}
		\textit{(i)}~The microscopic rotating-frame equation is $\dot\theta_i=F_i(\theta)
		=-\partial_i U(\theta)$, with the native potential from
		Section~\ref{sec:locking}. On the convex set of lifts with all
		nearest-neighbor differences in $[-d,d]$ and fixed winding, use the
		quasiperiodic extension of the lifts on each translated carrier,
		also across the seam. All native pair differences then have
		absolute value at most $Rd$. Changing a representative by a
		multiple of $2\pi$ leaves the phase law and its derivatives unchanged. For distinct
		coordinates within a carrier, the off-diagonal Hessian entry of
		$\ell_a(S+\alpha S^2/2)$ is
		\[
		\ell_a[-(1+\alpha S)\cos(\theta_i-\theta_j)
		+\alpha(\partial_iS)(\partial_jS)].
		\]
		It is nonpositive because $|\partial_iS|\le(m-1)\sin(Rd)$ and
		\eqref{eq:straincond} holds. Hence $DF$ has nonnegative
		off-diagonal entries on this convex set. Common phase-shift invariance
		makes its row sums zero. At any maximum of $r_i$, the difference
		$F_{i+1}(\theta)-F_i(\theta)=F_i(\theta_{\cdot+1})-F_i(\theta)$
		is obtained by integrating $DF_i$ on the straight segment between
		the two lifts. Both satisfy the same winding and strain bounds.
		The row sum and off-diagonal signs make this difference nonpositive.
		The minimum has the reverse inequality. In the periodic strain
		coordinates this is an inward-pointing box condition; smoothness
		and the usual finite-dimensional invariant-region criterion prove
		invariance, including starts at its boundary. The telescope of all
		strains is $2\pi k_n$. The lift evolves by a bounded smooth vector
		field at each finite $n$, so existence is global.
		
		For an exact spatial flux, regard the energy $U$ as a function
		$E_n(r)$ of the periodic strains, replacing every lifted native
		phase difference from offset $s$ to $t$ by the sum of the intervening
		strains. Write $p_i(r)=\partial E_n/\partial r_i$, extending this
		smooth function to arbitrary strain vectors. The chain rule gives
		\[
		F_i=p_i-p_{i-1},\qquad
		\dot r_i=p_{i+1}-2p_i+p_{i-1}.
		\]
		Thus $p_i$ is a bounded-range local function of the strains. At a
		constant strain $a$, it equals $\Psi'(a)$: translation makes the
		components identical, and differentiating $E_n(a\mathbf1)=n\Psi(a)$
		gives the stated value. Uniform convexity in the strains on the box
		also follows from the local Hessian. For a variation $v$ of strains,
		its first contribution is
		\[
		\sum_{a,x}\ell_a(1+\alpha S_{a,x})
		\sum_{s<t\in S_a}\cos(\theta_{x+t}-\theta_{x+s})
		\left(\sum_{j=s}^{t-1}v_{x+j}\right)^2;
		\]
		the additional contribution is a sum of nonnegative squares since
		$\alpha\ge0$. A translated adjacent pair of positive weight yields
		a lower bound $c\sum_i v_i^2$ with $c>0$ independent of $n$.
		In particular $\Psi''\ge c$ on $[-d,d]$. The scalar strain equation preserves
		the interval of initial slopes by the maximum principle.
		
		Local classical existence follows by periodic
		Fourier approximation. Extend $D=\Psi''$ smoothly from the box,
		keeping $D\ge c/2$ everywhere. For the orthogonal projection
		$P_M$ onto frequencies $|j|\le M$, solve the finite system
		\[
		\partial_t u_M=P_M\partial_x(D(u_M)\partial_x u_M),
		\qquad u_M(0)=P_M H_0'.
		\]
		As long as $\|u_M\|_{H^5}\le B$, for $0\le j\le5$ the difference
		$\partial_x^j(D(u_M)\partial_x u_M)-D(u_M)\partial_x^{j+1}u_M$
		is bounded in $L^2$ by $C_B$. Each product in this difference
		has total derivative order at most six, with no factor above
		order five, so all but at most one factor are bounded in
		$L^\infty$ by one-dimensional Sobolev embedding.
		Testing the differentiated equations against $\partial_x^j u_M$,
		integrating by parts and absorbing the products gives
		\[
		\frac{d}{dt}\|u_M\|_{H^5}^2+
		(c/2)\|\partial_x u_M\|_{H^5}^2\le C_B.
		\]
		Here we use the sum of squared derivative norms and $P_M$
		commutes with differentiation. Choose $B>\|H_0'\|_{H^5}+1$.
		These bounds hold on a common positive interval, with
		$\partial_t u_M$ also bounded in $H^3$ by the equation.
		Interpolation and compactness give a subsequence converging
		in $C([0,T_0],H^4)$ on that interval. Passing to the integral
		equation in $H^2$ yields a classical periodic strain $r$ with
		initial slope $H_0'$. At its extrema the drift is $D(r)r_{xx}$,
		so $|r|\le d_0$ and the extension is immaterial. The lift
		$H=H_0+\int_0^t\partial_x\Psi'(r(s))\,ds$ has $H_x=r$ and
		bounded spatial derivatives through order four. For two such
		lifts the difference is periodic, and testing their equation
		by that difference gives uniqueness since $\Psi''\ge c$.
		
		Let $R_i^n=n(H_{i+1}^n-H_i^n)$ be the sampled strains, eventually
		within $[-d,d]$. With $a(x)=\partial_xH(t,x)+q_n-q$,
		$R_{i+j}^n=a(i/n)+n^{-1}(j+1/2)a'(i/n)+O(n^{-2})$ for fixed offsets.
		Taylor expansion of the bounded-range smooth function $p_i$ at a
		constant strain gives, uniformly in the grid and time,
		\[
		p_i(R^n)=\Psi'(a(i/n))+n^{-1}C(a(i/n))a'(i/n)+O(n^{-2}),
		\]
		where $C$ is a fixed smooth coefficient determined by the local
		function. Taking the backward difference and multiplying by $n$
		shows that $H_i^n$ solves the scaled grid phase equation up to a
		uniform residual $O(n^{-1}+|q_n-q|)$. The scaled microscopic
		phase equation is $\dot h_i=n(p_i(r)-p_{i-1}(r))$, with
		$r_i=n(h_{i+1}-h_i)$. Its Jacobian has the same off-diagonal signs
		and zero row sums as the phase law (the positive scaling changes
		neither). The sampled and actual lifts have the same winding.
		At a maximum or minimum of their periodic difference, integrate
		the Jacobian along their segment in the strain box. The Dini
		derivative of the maximum absolute difference is bounded by the
		residual. This proves the uniform estimate without accumulation
		of a Lipschitz factor growing as $n^2$.
		
		Finally let $e_i=h_i-H_i^n$ and use the normalized quadratic norm
		$n^{-1}\sum_i e_i^2$. Summation by parts gives
		\begin{align*}
			\tfrac12\frac{d}{dt}\|e\|_{2,n}^2
			&=-\frac1n\sum_i(r_i-R_i^n)(p_i(r)-p_i(R^n))
			+O(n^{-1}+|q_n-q|)\|e\|_{2,n}\\
			&\le -c\|r-R^n\|_{2,n}^2
			+O(n^{-1}+|q_n-q|)\|e\|_{2,n}.
		\end{align*}
		The convexity estimate just proved applies along the strain segment.
		Integration and the uniform estimate establish the strong
		space--time strain conclusion. Differentiating \eqref{eq:phasePDE}
		identifies \eqref{eq:strainPDE}.
		
		\noindent\textit{(ii)}~Differentiating the uniform-strain energy gives
		\[
		\Psi''(v)=\sum_a\ell_a[(1+\alpha S_a(v))S_a''(v)
		+\alpha S_a'(v)^2],
		\]
		where $v$ denotes strain. In the exact Fourier formula of
		Theorem~\ref{thm:twists}, the first term divided by the squared
		Fourier wavenumber tends to $(1+\alpha S_a(q))S_a''(q)$.
		In the second, $\sum_s v_{a,s}=0$ and
		$\sum_s s v_{a,s}=S_a'(q)$, so its quotient tends to
		$\alpha S_a'(q)^2$. Thus the nonlinear constitutive coefficient agrees with the local linear
		response at fixed macroscopic strain. At zero it reduces to the earlier formula.
	\end{proof}
	
	\begin{proposition}[Pair counts miss phase transport]
		\label{prop:strainseparation}
		On a ring of $n>6$ sites, place the two triple
		families of Example~\ref{ex:pasch-energy} at offsets
		$(0,1,2,3,4,6)$ in label order.
		Take all translations on the ring, unit
		weights, and the same $\alpha>0$. The two translated architectures
		have identical weighted pair projections, hence identical
		synchronization linearization and $D_{\rm coh}(0)$, but their
		nonlinear phase-strain coefficients differ:
		\begin{equation}\label{eq:straindifference}
			D_{\mathcal A}(q)-D_{\mathcal B}(q)
			=2160\alpha q^4+O(q^6),\qquad q\to0.
		\end{equation}
		In particular the strain hydrodynamic laws are different even
		within the common small-strain domain of
		Theorem~\ref{thm:strain}. The two systems use the same phase law and differ in how they group units into
		triples.
	\end{proposition}
	\begin{proof}
		The Pasch trade has equal pair incidence before translation;
		translation preserves this equality with multiplicities. Both
		families contain adjacent offsets. For each triple let
		$A_j(e)=\sum_{s<t\in e}(t-s)^j$ using the specified offsets.
		In the uniform-strain energy,
		$S_e(q)=A_2q^2/2-A_4q^4/24+A_6q^6/720+O(q^8)$.
		The linear-in-$S_e$ contribution to the two total energies is
		identical at every $q$. The order-four contribution from the
		square is also identical, since for three real numbers the
		identity $A_2^2=2A_4$ holds. The order-six coefficient in the
		square contribution is $-\alpha A_2 A_4/48$. Direct finite sums
		with the given offsets yield
		\[
		\sum_{e\in\mathcal A}A_2(e)A_4(e)=43244,\qquad
		\sum_{e\in\mathcal B}A_2(e)A_4(e)=46700.
		\]
		The energy difference is therefore $72\alpha q^6+O(q^8)$.
		Twice differentiating these analytic functions proves
		\eqref{eq:straindifference}. To distinguish the PDEs choose
		a smooth nonconstant small strain profile with values in a
		positive interval where the coefficients differ. Its mean is
		admitted by a sequence of integer windings $2\pi k_n/n$.
		The flux potential difference is strictly increasing on a
		sufficiently small positive interval by \eqref{eq:straindifference};
		its composition with the profile is nonconstant and has nonzero
		periodic Laplacian. The initial strain derivatives differ.
		The comparison uses the same interaction parameter and stays within the stated
		class of small-strain lifts.
	\end{proof}
	
	\subsection{Joint recovery from phase and transport experiments}
	\label{sec:joint}
	Proposition~\ref{prop:joint-recovery} gives the linear criterion for
	signatures obtained in separate experiments with shared parameters.
	Here the two experiments use the same weighted library.
	
	\begin{theorem}[Joint recovery from phase and transport data]
		\label{thm:paschjoint}
		On rings of $N>6$ sites, use the two Pasch libraries at offsets
		$(0,1,2,3,4,6)$ from Proposition~\ref{prop:strainseparation}:
		\[
		\begin{split}
			\mathcal A&=\{(0,1,2),(0,3,4),(1,3,6),(2,4,6)\},\\
			\mathcal B&=\{(0,1,3),(0,2,4),(1,2,6),(3,4,6)\}.
		\end{split}
		\]
		Take all translations with common weight $p>0$ per template of
		$\mathcal A$ and $q>0$ per template of $\mathcal B$, retaining template
		labels and multiplicities. Use the following \emph{two experiments}
		on this declared common library with the same unknown weights:
		\begin{enumerate}[label=\textup{(\roman*)}]
			\item the phase potential of Theorem~\ref{thm:twists}, with known
			$\alpha\ge0$ and observation of the linear diffusive relaxation
			coefficient $C=D_{\rm coh}(0)$ at synchronization;
			\item the conservative occupancy experiment of
			Theorem~\ref{thm:transport}, using the transposition of the two
			outermost sites of each template, leaving the third site fixed.
			Split each rate $w$ into marks $+$ and $-$ with intensities
			$w[1\pm\delta(\eta_i-\eta_{i+d})]/2$, where $d$ is the positive
			outer-endpoint displacement and $|\delta|<1$ is a common unknown bias.
			Retain the passive heat diffusivity $D$ and the derivative $J'(0)$ of
			the mean signed displacement current per site per microscopic unit
			time when only the $+$ marks are multiplied by $e^h$. Use the
			integer template displacement even across the seam. The current
			measurement uses the stationary Bernoulli product law of known
			density $\rho\in(0,1)$.
		\end{enumerate}
		The coefficients $C,D$ are the long-wavelength coefficients
		of the fixed templates, i.e. limits as $N\to\infty$. The
		stationary current formula is exact at every $N>6$.
		The three signatures recover $(p,q,\delta)$ exactly by
		\begin{equation*}
			\begin{gathered}
				C=94(p+q),\quad D=61p+59q,\quad
				J'(0)=15\delta\chi(\rho)(p+q),\\
				l=C/94,\qquad p=(D-59l)/2,\quad q=(61l-D)/2,\qquad
				\delta=\frac{J'(0)}{15\chi(\rho)l},
				\quad\chi(\rho)=\rho(1-\rho).
			\end{gathered}
		\end{equation*}
		As $N\to\infty$, the passive equilibrium occupancy fluctuations at every fixed nonzero
		normalized real Fourier mode $f$ with $-f''=\lambda f$ converge to the
		stationary Ornstein--Uhlenbeck (OU) law with drift $-D\lambda$ and noise variance intensity
		$2\chi(\rho)D\lambda$. Thus, at known density, either the passive heat
		coefficient or this noise intensity supplies the same transport
		signature. For a common initial law all passive occupancy path
		laws are independent of $\delta$. Under the stationary product law
		at $h=0$, the marked irreversibility per site is
		\begin{equation}\label{eq:paschentropy}
			\frac{\sigma_{\rm m}}N
			=8\delta\chi(\rho)l\log\frac{1+\delta}{1-\delta}.
		\end{equation}
		The joint inverse map and the recovered irreversibility are Lipschitz
		on compact parameter regions with $l\ge l_0>0$ and
		$|\delta|\le1-\varepsilon_0$ for $\varepsilon_0>0$, at fixed $\rho$.
		At fixed positive $l$, the phase coefficient alone cannot distinguish
		$p$ and $q$; even their joint passive phase and occupation signatures
		cannot distinguish $\delta$. The three measurements exploit the given labelled templates, common weights
		across translates and a specified interaction rule.
	\end{theorem}
	\begin{proof}
		\textit{Passive coefficients in (i) and (ii).}~For both libraries the sum over templates of their pairwise squared
		displacements is $94$. This can be checked from the four pair sums
		$6,26,38,24$ in $\mathcal A$ and $14,24,42,14$ in $\mathcal B$.
		Their labelled pair projections agree by the Pasch identity. Theorem
		\ref{thm:twists} therefore gives $C=94l$, also for their weighted
		union. The lists of positive outer-endpoint displacements are
		$(2,4,5,4)$ and $(3,4,5,3)$ respectively; their squared sums are $61$
		and $59$ and their sums are both $15$. Each outer transposition
		contributes $w(d^2+(-d)^2)/2=w d^2$ to the diffusivity by
		Theorem~\ref{thm:transport}, applied for $N>12$ along the
		limiting sequence. All endpoint pairs are already distinct
		within their templates for $N>6$, which suffices for the
		finite-ring rate and current calculations. Thus $D$ has the stated value. The
		split aggregate exchange rate is identically $w$, so passive occupancy
		laws coincide for every bias at fixed weights.
		
		\noindent\textit{Noise in (ii).}~For the noise claim, use the stationary Bernoulli product measure,
		which is invariant under every transposition. For the centered empirical
		fluctuation $N^{-1/2}\sum_i(\eta_i-\rho)f(i/N)$ on clock $N^2$, the
		exact linear drift is given by the Fourier multiplier of the symmetric
		translation exchange operator. It converges to $-D\lambda$. The
		martingale bracket rate between two real smooth tests $f,g$ is
		\[
		N\sum_{a,x}w_a(\eta_{x+s_a}-\eta_{x+t_a})^2
		[f((x+t_a)/N)-f((x+s_a)/N)]
		[g((x+t_a)/N)-g((x+s_a)/N)],
		\]
		where $s_a,t_a$ are the two endpoints. Its expectation tends to
		$2\chi D\int f'g'$ by a uniform Taylor expansion and Riemann sums.
		At each time its variance is $O(N^{-1})$: summands after Taylor
		bounding have size $O(N^{-1})$ and only boundedly many other summands
		share an endpoint, by the fixed finite template contract and product
		stationarity. Integration and Cauchy--Schwarz give uniform-in-time
		bracket convergence in probability. The maximum fluctuation jump is
		$O(N^{-3/2})$. Under the product law the initial mode converges
		to $\mathcal N(0,\chi)$ by the central limit theorem, since
		the largest summand is $O(N^{-1/2})$ and the real mode
		has unit $L^2$ norm. The
		martingale functional central limit theorem
		\cite[Theorem~2.1]{Whitt2007} gives a Brownian limit with the
		stated variance rate. To verify independence, tilt the initial
		law by any bounded continuous strictly positive function of the
		initial mode, normalized to have expectation one. This preserves
		the martingale and its predictable bracket since the density is
		measurable at time zero. Its normalizing constant has positive
		limit, so the bracket convergence and jump bounds persist.
		The Brownian limit is therefore unchanged by every such tilt,
		which gives joint convergence with independent initial limit.
		The linear integral equation depends continuously on the
		initial value, drift coefficient and driving path at continuous
		limits by Gronwall's inequality, giving the stationary OU law. These arguments also give joint fixed-mode limits, with
		the displayed bilinear bracket; no nonequilibrium replacement is used.
		
		\noindent\textit{Selective driving in (ii).}~For selective driving, after multiplying the $+$ rates by $e^h$ the
		aggregate rate at a template is
		$w[(e^h+1)/2+\delta(e^h-1)(\eta_i-\eta_{i+d})/2]$.
		Product Bernoulli stationarity for every constant $h$ follows directly:
		the incoming-minus-outgoing weight at a given state from swapping this
		pair is proportional to $\eta_{i+d}-\eta_i$, whose sum over all
		translations is zero. The signed displacement of the occupation in a
		swap is $d(\eta_i-\eta_{i+d})$. Its stationary mean rate is therefore
		$w d\delta(e^h-1)\chi$, since the first power has mean zero and the
		square mean $2\chi$. Summing and dividing by the number of sites gives
		the displayed derivative. The inversion is elementary linear algebra
		and division by $15\chi l>0$. For a positive state-changing marked
		jump the forward/reverse flux ratio is $(1+\delta)/(1-\delta)$ or its
		reciprocal. Bernoulli weights of exchanged states agree. For each
		translated template the sum of the two mark contributions to
		Theorem~\ref{thm:entropy} is
		$2\delta w\chi\log((1+\delta)/(1-\delta))$. There are four templates
		per library, hence \eqref{eq:paschentropy}. Smoothness of the
		formulas on the stated bounded-away-from-singularity regions, or direct
		subtraction using the lower bound on $l$, proves the stability claim.
		The non-determination assertions follow by varying the free parameters
		while fixing the specified signatures. The inversion assumes that the template labels are retained
		and that the same weights apply in both experiments.
	\end{proof}
	
	\paragraph{A reconstruction and its sensitivity.}
	For a numerical example, take density $\rho=1/2$ and measurements
	$(C,D,J'(0))=(282,181,15/4)$. The first two give $l=3$ and
	$(p,q)=(2,1)$. At these weights every bias gives the same
	passive occupation law. The slope gives $\delta=1/3$ and
	\eqref{eq:paschentropy} yields $2\log 2$ per site.
	The identity $J(h)=(e^h-1)J'(0)$ from the proof also permits one
	calibrated nonzero field in place of the derivative.
	
	At fixed density let $\Delta C,\Delta D,\Delta J'$ denote measurement
	errors and $\widehat l=l+\Delta C/94>0$. Direct substitution gives
	\[
	\widehat p-p=\tfrac12(\Delta D-59\Delta C/94),\qquad
	\widehat q-q=\tfrac12(61\Delta C/94-\Delta D),\qquad
	\widehat\delta-\delta=
	\frac{\Delta J'/(15\chi)-\delta\Delta C/94}{\widehat l}.
	\]
	Thus the weights can still be well conditioned near an empty or full
	ring while the bias becomes difficult to estimate. With exact $l$,
	an error at most $\eta$ in $D$ costs at most $\eta/2$ in $p$.
	For the phase measurement below, the sensitivity of the inverse
	grows as the strain tends to zero.
	
	\paragraph{A finite-ring inverse and its sharp error.}
	The fourth-order separation has an observable consequence even
	before taking the continuum limit. Use the two positive weights
	$p,q$ of Theorem~\ref{thm:paschjoint} and fix $\alpha>0$.
	Write $u=2\pi k/n$ for the imposed strain and $\xi=2\pi j/n$ for a
	nonzero probe wavenumber, taking $0<|j|\le n/2$. For $\mathcal F=\mathcal A,\mathcal B$,
	let $R_{\mathcal F}(u,\xi)$ be the eigenvalue in
	Theorem~\ref{thm:twists} for unit template weights in that
	family, divided by $\xi^2$. Put
	$\Delta=R_{\mathcal A}-R_{\mathcal B}$. Near the origin,
	\[
	\Delta(u,\xi)=u^4\{2160\alpha+O_\alpha(u^2+\xi^2)\}.
	\]
	In particular the separation persists for fixed nonzero integers
	$k,j$ and all sufficiently large $n$.
	
	For the expansion, extend the finite Fourier sum in the integer
	offsets to real $u,\xi$. It is analytic and even in each variable. Its constant term in $\xi$
	vanishes because $\sum_s v_{a,s}(u)=0$. Division by $\xi^2$ thus
	gives an analytic extension at zero. The Hessians at $u=0$ coincide
	by equality of the pair projections. Their coefficients of $u^2$
	also coincide for \emph{every} $\xi$. Indeed, a triple contributes a
	quartic Taylor polynomial proportional to the sum of fourth powers
	of its pair differences, by the identity $q_e^2=2r_{e,4}$ in
	Theorem~\ref{thm:locking-response}. Its Hessian evaluated along a uniform
	strain gives exactly the order-two term. This calculation uses local
	lifts on each translated template, including those crossing the seam.
	Summing the pair terms cancels the difference. Hence $\Delta$ has a
	factor $u^4$. At $\xi=0$ the coefficient of that factor is
	$2160\alpha$ by \eqref{eq:straindifference} and the symbol limit
	in Theorem~\ref{thm:strain}. Evenness gives the joint remainder.
	
	The restriction to small probe wavenumbers matters. To see this,
	substitute $\sin(du)=du-d^3u^3/6+O(u^5)$ and
	$\cos(du)=1-d^2u^2/2+d^4u^4/24+O(u^6)$ for each offset difference
	$d$ in the symbol. Collecting the terms of degree four before
	normalization gives
	\[
	[u^4](\xi^2\Delta)=2\alpha(1-\cos\xi)
	\left(342+684\cos\xi+556\cos(2\xi)+468\cos(3\xi)+110\cos(4\xi)\right).
	\]
	The factor in parentheses is $2160$ at zero and $-144$ at $\pi$.
	Hence on even rings the alternating mode reverses the ordering
	of the two responses at small nonzero strain.
	
	Suppose $l=p+q$ is known exactly, for instance from the zero-strain
	symbol, whose common unit-weight value is positive for small $\xi$.
	The second measured symbol is
	$R=lR_{\mathcal B}+p\Delta$. For deterministic error at most $\eta$
	in this measurement, the smallest worst-case absolute error over
	all estimators of $p$ is
	\[
	\inf_{\widehat p}\ \sup_{\substack{0<p<l\\ |e|\le\eta}}
	\left|\widehat p(R+e)-p\right|
	=\min\left\{\frac l2,\frac{\eta}{|\Delta(u,\xi)|}\right\},
	\qquad \Delta(u,\xi)\ne0 .
	\]
	For the upper bound use the better of the constant $l/2$ and affine
	inversion. For the lower bound take two weights symmetric about
	$l/2$, each at distance $a$ less than the displayed minimum.
	Their reports can coincide at $lR_{\mathcal B}+(l/2)\Delta$, forcing error at least
	$a$ for one weight. Let $a$ increase to the minimum. The zero-error
	case follows by inversion. At $\Delta=0$ the radius is $l/2$.
	For fixed $l,\alpha>0$ and fixed nonzero winding and mode, uniform
	recovery from this normalized symbol is therefore possible if and
	only if $\eta=o(n^{-4})$ as $n\to\infty$.
	
	\begin{remark}[From locking to identification]
		\label{rem:phase-status}
		The coherence estimates adapt coupled-oscillator arguments
		\cite{DorflerBullo2014,SkardalArenas2019} to the carrier multiplier
		$1+\alpha S_e$. That multiplier retains information about how pairs
		are grouped. It can separate cluster stability at equal pair counts
		(Theorem~\ref{thm:clustersep}). When phase and transport experiments
		share the same weights, their responses can also be inverted jointly
		(Theorem~\ref{thm:paschjoint}).
	\end{remark}
	
	\startpart{Viability and recovery of package assemblies}{part:recovery}
	
	\section{Intervention costs and recovery regions after shocks}\label{sec:models}
	A shock can disable a carrier by removing a single unit. Whether this
	destroys the function of the assembly depends on the required package
	state, formation witness or service level. An assembly can lose that
	function while remaining in the same phase.

	Near the viability boundary a small trajectory error can change the
	decision to intervene. If recovery depends only on the observation
	record, Theorem~\ref{thm:approx} lets us compare the laws of those
	records directly.
	
	\subsection{Viability on finite and extended time horizons}
	\label{sec:collapse}\label{sec:viability}
	Given viable sets $\mathcal V_N\subseteq X_N$, an observation $M_N$ and
	admitted interventions, compare survival with a closed viable set $K_{\rm
		v}$ in a metric space $Y$. Its finite-horizon viability kernel consists of
	starting points in $K_{\rm v}$ admitting a control that keeps the limiting
	trajectory there throughout the horizon. Infinite-horizon viability requires
	one control and trajectory for all time. The control class and its
	microscopic realization must be specified. At boundary contact even uniform
	convergence need not transfer survival probabilities.
	
	\begin{proposition}[Viability and failure under approximation]
		\label{prop:viability}
		Let $Y_N$ and a deterministic trajectory $y$ be compared on $[0,T]$,
		with measurable uniform path error $E_N=\sup_{t\le T}d(Y_N(t),y(t))$.
		If $\inf_{t\le T}\operatorname{dist}(y(t),Y\setminus K_{\rm v})\ge\eta>0$,
		then the probability of any exit on that horizon is at most
		$\Pr(E_N\ge\eta)\le \mathbb E E_N/\eta$ (for measurable exit events).
		If instead at some $t_0\le T$ the limiting trajectory satisfies
		$\operatorname{dist}(y(t_0),K_{\rm v})\ge\eta>0$, the probability of
		failure by $t_0$ is at least $1-\Pr(E_N\ge\eta)$.
		The conclusions apply in particular using the bound of
		Theorem~\ref{thm:master} for a fixed microscopic control realization
		whose observed drift and fluctuation estimates meet its hypotheses.
	\end{proposition}
	\begin{proof}
		On $\{E_N<\eta\}$, no state can be outside $K_{\rm v}$ in the first case,
		by the definition of distance to the complement. In the second case
		$Y_N(t_0)$ cannot belong to $K_{\rm v}$ on that event. The probability
		bounds and Markov's inequality follow. Uniform finite-horizon
		approximation need not control exits at a tangential contact with the
		boundary or on an unbounded horizon. Nor does this proposition give
		convergence of controlled viability kernels without uniformity over
		controls and appropriate compactness and robustness assumptions.
	\end{proof}
	
	\paragraph{Uniform control and longer horizons.}
	\label{sec:control}
	The finite-horizon comparison now ranges over a common family of
	controls. Uniform dissipativity allows the horizon to grow.
	
	\begin{proposition}[Uniform viability under open-loop control]
		\label{prop:viability-control}
		Fix a compact convex comparison set $K\subset\mathbb R^d$, a closed
		viable region $V\subset K$, a time horizon $T$, a compact set $K_0$ of
		nominal initial states and a nonempty class $\mathcal U$ of deterministic
		admissible controls. For each $y_0\in K_0$ and $u\in\mathcal U$, let
		$y^{y_0,u}$ be the unique absolutely continuous trajectory of
		$\dot y=F(t,y,u)$ in $K$, with $F$ uniformly Lipschitz in $y$ with constant $L$ and uniformly
		bounded on the time-control domain. For each such pair let the finite
		microscopic chain be nonexplosive with locally integrable time-dependent
		generator rates, a fixed $K$-valued state observable $Y_N$,
		initial mean observation error at most $\delta_N$, and uniformly bounded
		observable drift defect $\varepsilon_N$ relative to $F(t,Y_N,u)$ and
		trace quadratic intensity $v_N$. The drift and intensity bounds
		hold at every microscopic state for almost every time. Assume all
		these bounds are uniform in the pair and
		$\delta_N+\varepsilon_N+\sqrt{v_N}\to0$.
		\par
		\noindent\textup{(i)}~The uniform expected path error is at most
		\[
		e^{LT}(\delta_N+T\varepsilon_N+2\sqrt{T v_N})=:r_N(T).
		\]
		Fix $0<\alpha<1$ and define $V_N^\alpha$ as the nominal points for which
		there exists a control whose microscopic observation remains in $V$
		through $T$ with probability at least $1-\alpha$. Then any nominal point
		having a limiting trajectory at distance at least $\eta>0$ from $K\setminus V$
		through $T$ lies in $V_N^\alpha$ whenever $r_N(T)/\eta\le\alpha$.
		\par
		\noindent\textup{(ii)}~For the outer comparison assume the set of admitted pairs
		$(y_0,y^{y_0,u})$ is compact in $K_0\times C([0,T],K)$ (in particular
		uniform limits belong to admitted trajectories). Every limit point of
		$y_{0,N}\in V_N^\alpha$ then belongs to the deterministic finite-horizon
		viability kernel. \par
		\noindent\textup{(iii)}~If additionally every point of that kernel is a limit
		of nominal points with strictly positive-margin trajectories, the
		sets $V_N^\alpha$ converge in Hausdorff distance to that kernel when it
		is nonempty. The bounds and conclusion refer to the specified open-loop
		control class and microscopic initialization convention.
	\end{proposition}
	\begin{proof}
		\textit{(i)}~The time-inhomogeneous Dynkin decomposition gives the same martingale
		estimate as Theorem~\ref{thm:master}, with integrated bounds
		$T\varepsilon_N,Tv_N$ and uniform Lipschitz constant $L$. The positive
		margin conclusion follows from Proposition~\ref{prop:viability}.
		\par
		\noindent\textit{(ii)}~For the outer comparison select a witnessing control for each point of
		$V_N^\alpha$; by compactness a subsequence of its trajectories converges
		uniformly to an admitted trajectory from the limiting initial point.
		If that trajectory leaves $V$, closedness gives a strictly positive
		distance to $V$ at some time. For all sufficiently large indices the
		witnessing deterministic trajectories have at least half that distance.
		Uniform path approximation makes the probability of microscopic survival
		tend to zero, contradicting the fixed lower bound $1-\alpha$. The
		deterministic kernel is compact by the same compactness assumption and
		closedness of $V$. \par
		\noindent\textit{(iii)}~The outer limit-point property implies the uniform
		outer Hausdorff bound by compactness of $K_0$. For the inner bound cover
		the nonempty deterministic kernel by finitely many arbitrarily small
		neighborhoods of positive-margin nominal points, using the stipulated
		density; each of these points belongs to $V_N^\alpha$ eventually. This
		proves the Hausdorff conclusion without claiming that every boundary
		point itself has a robust realization. Compactness of the control
		trajectory set and the margin-density condition are substantial hypotheses,
		not consequences of the primitive collective axioms.
	\end{proof}
	
	\begin{theorem}[Tracking on growing horizons]
		\label{thm:longtime}
		In the finite-state controlled setting just described, suppose the
		estimates hold on all time horizons with the same constants and
		\[
		\langle x-y,F(t,x,u)-F(t,y,u)\rangle\le-\kappa\|x-y\|^2,
		\qquad \kappa>0,
		\]
		for all $x,y\in K$, uniformly in time and admitted controls. Suppose
		$\mathbb E\|Y_N(0)-y(0)\|^2\le d_N^2$. Then
		\[
		\mathbb E\|Y_N(t)-y(t)\|^2
		\le e^{-\kappa t}d_N^2+
		(1-e^{-\kappa t})(\varepsilon_N^2/\kappa^2+v_N/\kappa).
		\]
		There is a constant $C$ depending only on $L,\kappa$ such that for every
		$T\ge0$ and $\eta>0$,
		\[
		\Pr\left(\sup_{t\le T}\|Y_N(t)-y(t)\|\ge\eta\right)
		\le \frac{C(1+T)(d_N^2+\varepsilon_N^2+v_N)}{\eta^2}.
		\]
		In particular for $d_N^2,\varepsilon_N^2,v_N=O(N^{-1})$ the path error
		vanishes in probability on horizons $T_N=o(N)$. Positive-margin viability
		then transfers on those horizons. For an autonomous time-homogeneous
		chain satisfying the same contract with an equilibrium $y_*$ of $F$,
		every stationary microscopic law has mean squared observation distance
		from $y_*$ at most $\varepsilon_N^2/\kappa^2+v_N/\kappa$.
	\end{theorem}
	\begin{proof}
		Apply the time-dependent Dynkin formula to squared distance from $y(t)$.
		Writing $w(t)=\mathbb E\|Y_N(t)-y(t)\|^2$, the drift decomposition and
		trace quadratic intensity give almost everywhere
		\[
		w'(t)\le-2\kappa w(t)+2\varepsilon_N\sqrt{w(t)}+v_N
		\le-\kappa w(t)+\varepsilon_N^2/\kappa+v_N.
		\]
		Integrating yields the first bound. On any interval $[j,j+1]$ (or its
		truncated part), the integral equation, uniform Lipschitz constant and
		Gronwall give a pathwise bound on its supremum error by $e^L$ times the
		initial error on that interval plus $\varepsilon_N$ and the supremum
		increment of the observation martingale. The square of this bound has
		expectation at most $3e^{2L}(w(j)+\varepsilon_N^2+4v_N)$ by Doob's
		inequality. The first bound controls $w(j)$ uniformly. A union bound over
		at most $1+T$ intervals, increasing the constant if needed, proves the
		probability estimate. For $T=0$ apply Markov's inequality directly.
		Viability follows by a uniform margin. For the autonomous case,
		test stationarity directly against $\|Y_N-y_*\|^2$. With
		$w_*=\Ex_\pi\|Y_N-y_*\|^2$, the same generator inequality gives
		$0\le-\kappa w_*+\varepsilon_N^2/\kappa+v_N$ for any stationary
		law $\pi$. This uses the statewise bounds and requires no initial
		error estimate under $\pi$. Uniform dissipativity excludes competing macroscopic attractors on the
		comparison domain. The estimate covers the stated controls and time scales.
		Exponentially long metastable escape and general feedback would require
		separate arguments.
	\end{proof}
	
	\subsection{Observation feedback and viability at the boundary}
	\label{sec:viability-feedback}
	An open-loop control fixes its actions in advance. Under feedback the same
	observation error can also change the next action. We first identify the
	regularity needed to compare the two controlled trajectories.
	
	Use the finite-time comparison setting of
	Proposition~\ref{prop:viability-control}, with nominal initial set $K_0$,
	compact convex observation domain $K$, and closed viable region $V$.
	Let $\Pi$ be a nonempty class of admitted deterministic observation
	feedback functions $\pi(t,y)$, measurable in time and uniformly
	Lipschitz in $y$ with constant $L_\Pi$. The microscopic controller uses
	$u_t=\pi(t,Y_N(t-))$, evaluated at the actual observed state. Suppose
	closed-loop finite chains are nonexplosive with locally integrable
	rates, the limiting trajectories exist uniquely in $K$, and the
	uniform initial, drift-defect and trace-intensity bounds hold for the
	actual action, as in the open-loop theorem. Let $F$ be uniformly
	Lipschitz in state and action with constants $L_x,L_u$ in the declared
	action metric (Euclidean for the dissipative estimate below). The
	closed-loop limiting law uses $\dot y=F(t,y,\pi(t,y))$.
	
	\begin{theorem}[Uniform tracking under feedback]
		\label{thm:feedback}
		For $L=L_x+L_uL_\Pi$, uniformly over $z\in K_0$ and $\pi\in\Pi$,
		\[
		\Ex\sup_{t\le T}\|Y_N^{z,\pi}(t)-y^{z,\pi}(t)\|
		\le r_N(T):=e^{LT}(\delta_N+T\varepsilon_N+2\sqrt{Tv_N}).
		\]
		If the error terms vanish, the robust viability inclusion, outer
		limit-point property and conditional Hausdorff convergence of
		Proposition~\ref{prop:viability-control} hold with $\Pi$ in place of
		open-loop controls, under the same compactness and positive-margin
		trajectory-density assumptions for this closed-loop class. The
		probability of any exit is at most $r_N(T)/\eta$ if the limiting
		path stays at distance at least $\eta>0$ from $K\setminus V$.
	\end{theorem}
	\begin{proof}
		At actual action $\pi(t,Y_N(t-))$ the generator drift differs from
		$F(t,Y_N(t-),\pi(t,Y_N(t-)))$ by at most $\varepsilon_N$.
		The composed drift is $L$-Lipschitz by the triangle inequality. The
		path integral is unchanged by using left limits instead of values
		at jump times, and its martingale bracket is bounded by $Tv_N$.
		Subtract the closed-loop limiting equation and use Doob and Gronwall
		as in Theorem~\ref{thm:master}. Uniformity follows from the
		uniform hypotheses. A positive-margin limiting trajectory cannot
		fail microscopically without path error at least $\eta$. For the
		outer comparison choose witnessing feedbacks. Along any convergent
		sequence of nominal initial points, compactness gives a subsequence
		of trajectories converging uniformly to an admitted trajectory
		from the limiting point. If that trajectory leaves the closed viable
		set at any time, positive distance at that time contradicts the
		uniform positive lower survival probability. A finite cover by
		positive-margin nominal points, using the assumed density, proves the
		inner Hausdorff bound exactly as in the open-loop result. The bounds use the stated restrictions on feedback. They need not extend to
		arbitrary measurable history-dependent policies.
	\end{proof}
	
	Gast, Gaujal and Le Boudec relate population decision problems to deterministic
	optimization~\cite{GastEtAl2012}. In the feedback problem the generator
	estimate~\cite{DarlingNorris2008} is uniform over the prescribed Lipschitz feedback class.
	A positive path margin converts the expected tracking error into a survival
	bound. General value convergence supplies no boundary-survival estimate, and
	the present result gives no optimality theorem for unrestricted policies.
	
	\begin{proposition}[Feedback value transfer]
		\label{prop:value}
		Use a reward $J(z,\pi)$ consisting of a bounded terminal Lipschitz
		function of the limiting state and the integral of a bounded uniformly
		Lipschitz running reward of state and current action on $[0,T]$.
		Let $J_N(z,\pi)$ use the expected corresponding microscopic reward
		with the actual observation feedback. Then for a constant $C_T$
		independent of $N,z,\pi$,
		$|J_N-J|\le C_T r_N(T)$. Supremum values over the same policy class
		differ by at most this bound. Any deterministic-limit policy within
		$\zeta$ of the supremum is within $\zeta+2C_T r_N(T)$ of the microscopic
		supremum for the same $z$.
	\end{proposition}
	\begin{proof}
		Continuity of $y$ gives
		$\|Y_N(t-)-y(t)\|\le\sup_{s\le T}\|Y_N(s)-y(s)\|$ for $0<t\le T$.
		Thus the action error is at most $L_\Pi$ times the uniform path error,
		including at jumps. Apply the terminal and running Lipschitz
		bounds, integrate and take expectations using
		Theorem~\ref{thm:feedback}; one may take
		$C_T=L_{\rm terminal}+T(L_{\rm state}+L_{\rm action}L_\Pi)$.
		The supremum inequality and two applications of the policy error
		bound prove the conclusion, without requiring existence of optimal
		policies. The argument is not valid for an arbitrary discontinuous
		survival indicator.
	\end{proof}
	
	\begin{corollary}[Contraction margin under feedback]
		\label{cor:feedbackcontract}
		Suppose in addition that the open-loop drift is uniformly dissipative
		as in Theorem~\ref{thm:longtime} with constant $\kappa$, and the
		feedback hypotheses hold uniformly on growing horizons. Take a
		uniform bound $d_N^2$ on the initial mean squared error. If
		$\kappa_{\rm fb}=\kappa-L_uL_\Pi>0$, the mean-square and
		growing-horizon bounds of Theorem~\ref{thm:longtime} hold with
		$L_x+L_uL_\Pi$ and $\kappa_{\rm fb}$. Its stationary bound applies
		when the closed-loop dynamics are autonomous, the microscopic chain
		is time homogeneous and the limiting closed-loop drift has an
		equilibrium in $K$.
	\end{corollary}
	\begin{proof}
		Split $F(t,x,\pi(t,x))-F(t,y,\pi(t,y))$ into the state difference with
		fixed action $\pi(t,x)$ and the remaining action difference. The scalar
		product with $x-y$ is at most
		$(-\kappa+L_uL_\Pi)\|x-y\|^2$. The uniform drift and bracket bounds
		are those of the actual feedback chain. Compactness permits
		$d_N^2=\operatorname{diam}(K)\delta_N$ from the first moment alone.
		If this choice decays more slowly than $N^{-1}$, invoking the
		$O(N^{-1})$ sufficient criterion for $o(N)$ horizons requires a
		separate second-moment estimate.
		Apply the squared-error Dynkin
		argument and unit-interval martingale estimate of
		Theorem~\ref{thm:longtime} to this composed drift.
	\end{proof}
	
	\begin{example}[Uniform convergence without boundary survival]
		\label{ex:boundary}
		On the lattice $\{-1,-1+1/N,\ldots,1\}$ start at zero and jump by
		$\pm1/N$ at rates $N/2$ each in the interior, absorbing at both endpoints.
		This is a finite admitted Markov observation. The limiting trajectory
		is identically zero, since the chain is a martingale with quadratic
		intensity at most $1/N$ and
		$\Ex\sup_{t\le T}|Y_N(t)|\le 2\sqrt{T/N}$. But for fixed $T>0$ the
		survival probability in the viable region $[0,1]$ satisfies
		\[
		\Pr\{Y_N(t)\in[0,1]\ \forall t\le T\}
		\sim \sqrt{\frac{2}{\pi NT}}\longrightarrow0.
		\]
		Indeed couple the stopped chain with the unrestricted symmetric
		walk on step size $1/N$ driven by a Poisson clock of rate $N$.
		They can differ on the survival event only if the unrestricted walk
		hits the upper endpoint before $T$ without prior failure. Its
		probability is at most $4T/N$ by the martingale maximal bound, hence
		$o(N^{-1/2})$. Conditional on $k$ unrestricted jumps, the probability
		of nonnegative partial sums is $2^{-k}\binom{k}{\lfloor k/2\rfloor}$:
		reflection at the first visit to $-1$ subtracts the paths ending at
		each nonnegative height which have crossed that level, and the
		resulting differences telescope. Stirling gives asymptotic
		$\sqrt{2/(\pi k)}$. Averaging over the Poisson count of mean $NT$ gives
		the displayed equivalent: on counts within a relative $o(1)$ window
		about $NT$ (e.g. relative $N^{-1/4}$) the asymptotic is uniform, and
		Poisson exponential concentration makes the complement negligible
		on the $N^{-1/2}$ scale. Thus a viable boundary trajectory and
		uniform path convergence need not imply high-probability survival.
		This explains the positive-margin conditions in the viability results.
	\end{example}
	
	\subsection{Recovery of a specified assembly function}
	\label{sec:resilience}
	Here recovery means restoring a specified function of the assembly.
	The microscopic state may differ from its state before the shock. The
	recovery fibers of Definition~\ref{def:recovery} concern a separate
	problem, the inference of structure from retained data. We build the
	models below on monotone pruning in
	Paper~III~\cite[Section~12.4]{MaDynamical}, hypergraph
	pruning~\cite{BianconiDorogovtsev2024} and higher-order
	contagion~\cite{IacopiniEtAl2019}.
	
	\begin{definition}[Functional resilience]
		\label{def:resilience}
		\textup{(i)}~In addition to CD1--CD6, declare a functional readout $g:Y\to[0,1]$,
		a target $q\in(0,1)$, a shock class (including its fine-state realization),
		a repair or intervention class, a comparison horizon $T$, and a required
		recovery duration $\ell\in[0,T]$. For an observed path $y$, define
		\[
		D_T(y)=\sup_{0\le t\le T}(q-g(y_t))_+,\qquad
		A_T(y)=\int_0^T(q-g(y_t))_+\,dt .
		\]
		\par
		\noindent\textup{(ii)}~Robustness at level $q$ means $g(y_t)\ge q$ throughout the specified
		horizon. The finite-horizon recovery time is
		\[
		\tau_{q,\ell}^T(y)=\inf\{t\in[0,T-\ell]:
		g(y_v)\ge q\ \text{for all }v\in[t,t+\ell]\},
		\]
		with $\inf\varnothing=+\infty$. Take the post-shock time as zero. When $\ell=0$ the test records first
		attainment, with no persistence requirement.
		\par
		\noindent\textup{(iii)}~For stochastic resilience, specify the probabilities or expected losses, the
		initial law and the clock. Collapse means failure of the declared functional test. A microscopic failure
		label or a thermodynamic singularity alone leaves that test unspecified. Other functionals and
		recovery protocols may be admitted by explicitly changing the contract.
		\par
		\noindent\textup{(iv)}~\emph{Recoverable initial states.}
		Let $D$ be a topological space of labels $z$ specifying post-shock
		initializations in every system compared. Fix the protocol and a
		nonempty class $\Pi$ of policies using only retained histories.
		For measurable $E=\{y:\tau_{q,\ell}^T(y)<\infty\}$ and $0<\alpha<1$ set
		\[
		V(z)=\sup_{\pi\in\Pi}\Pr_z^\pi(E),\qquad
		R_\alpha=\{z\in D:V(z)\ge\alpha\},\qquad
		B_\alpha=\partial_D R_\alpha .
		\]
		The policy is optimized separately at each $z$. A common policy for
		several possible initializations requires a separate uniform test.
		When $V(z)=\alpha$, the threshold is achievable if and only if the
		supremum is attained, as for unrestricted history policies on a finite
		decision tree. In discrete time use integer times and sum the deficit
		over $0\le t<T$ for $A_T$. A qualifying run includes both endpoints
		and consists of $\ell+1$ consecutive observations.
	\end{definition}
	
	For a pathwise guarantee use
	$\{z:\exists\pi\in\Pi\ \forall w\in\Omega,\ y^{z,\pi,w}\in E\}$,
	where $\Omega$ is the nonempty disturbance class and $y^{z,\pi,w}$
	the resulting path. For a finite fully observed system with a finite horizon, augment
	the state by the history needed to evaluate $E$. Suppose all
	history-dependent choices from the available nonempty action sets
	are allowed, and the disturbance can select any successor in the
	nonempty set $D_t(x,a)$ at each step. Starting with the terminal
	success set $W_T$, the winning sets satisfy
	\[
	W_t=\{x:\exists a\text{ available at }x,\ D_t(x,a)\subseteq W_{t+1}\}.
	\]
	Indeed the chosen action must succeed after every possible next
	state, and full observation permits a winning continuation from
	each such state. If the terminal test is constant on reduction
	fibers, available actions agree there, and each action has the same
	set of reduced successors throughout a fiber, backward induction
	shows that all winning sets descend exactly. A disturbance constraint
	coupling several times must be included in the state for this
	recursion to apply.
	
	If $V$ is nondecreasing on an ordered domain, $R_\alpha$ is an upper set.
	Its minimal elements need not exhaust $B_\alpha$. In $[0,2]^2$ the set
	$[1,2]^2$ has one minimal element and two relative boundary segments.
	On a discrete space the topological boundary is empty. One can instead
	record adjacent pairs of opposite status for a specified adjacency.
	
	\begin{proposition}[Transfer of resilience and recovery time]
		\label{prop:resiliencetransfer}
		Suppose $g$ is $L_g$-Lipschitz and $y,Y_N$ are compared on $[0,T]$ with
		$E_N=\sup_{t\le T}d(Y_N(t),y(t))$ measurable. Then
		\[
		|D_T(Y_N)-D_T(y)|\le L_g E_N,\qquad
		|A_T(Y_N)-A_T(y)|\le TL_g E_N.
		\]
		On $\{L_gE_N\le a\}$ the recovery-time comparisons are
		\[
		\tau_{q-a,\ell}^T(y)\le\tau_{q,\ell}^T(Y_N)
		\le\tau_{q+a,\ell}^T(y),
		\]
		where the level definition extends to real levels and the events and
		path functionals are assumed measurable. In particular if $E_N\to0$
		in probability, $y$ is deterministic and both bounding recovery times
		converge as $a\downarrow0$ to the same finite time, the microscopic
		recovery time converges in probability to that time. If the mean path
		error is bounded uniformly over a shock and policy class, the first two
		expected loss bounds are uniform; taking infima or suprema over the same
		nonempty classes preserves these error bounds. This includes the
		minimax loss over a common policy and shock class in either order.
	\end{proposition}
	\begin{proof}
		The positive part is $1$-Lipschitz, and taking a supremum or integrating
		preserves the displayed bounds. For a fixed path on the indicated event,
		every interval of duration $\ell$ on which the fine functional attains
		$q$ has the nominal functional at least $q-a$; every interval on which
		the nominal functional attains $q+a$ has fine functional at least $q$.
		The inclusions of qualifying starting times give the inequalities even
		if the infimum is not attained. The failure probability for the comparison
		is at most $\Pr(L_g E_N>a)$. Squeezing by two finite levels gives the
		claimed convergence. The uniform expectation estimates follow by taking
		expectations, and $|\inf F-\inf G|$ and $|\sup F-\sup G|$ are bounded by
		$\sup|F-G|$ for bounded functions on the same nonempty index set. Apply
		this successively for the minimax claim. At a tangency the survival or recovery indicator can be discontinuous, so its
		convergence needs an additional argument. See Example~\ref{ex:boundary}.
	\end{proof}
	
	\begin{theorem}[Coherence after carrier loss and restoration]
		\label{thm:carrierrecovery}
		Use the attractive lifted phase potential of
		Theorem~\ref{thm:locking}, with $\alpha\ge0$ and nonnegative,
		bounded measurable carrier weights $\kappa_e(t)$ on a fixed potential
		atlas. The detunings $\nu(t)$ are locally integrable and have
		mean zero. Assume a well-posed absolutely
		continuous trajectory in the convex mean-zero region of width at most
		$d<\pi/2$, and a nominal lock $x_*$ of the original weights and detuning
		in that region. Invariance may be established, for instance, by the
		uniform dense lower bound and frequency-width condition in
		Corollary~\ref{cor:dense}. Let $\lambda(t)$ be the gap on the
		mean-zero space of the current weighted pairwise co-incidence Laplacian
		(zero if disconnected). Put $U_t=\sum_e\kappa_e(t)(S_e+\alpha S_e^2/2)$,
		\[
		m(t)=\lambda(t)\cos d,\qquad
		B(t)=n^{-1/2}\|\nu(t)-\nabla U_t(x_*)\|_2,
		\qquad E(t)=n^{-1/2}\|x(t)-x_*\|_2.
		\]
		Then, for $t\ge t_0$,
		\begin{equation}\label{eq:recoverbound}
			E(t)\le e^{-\int_{t_0}^t m(v)dv}E(t_0)
			+\int_{t_0}^t e^{-\int_s^t m(v)dv}B(s)\,ds .
		\end{equation}
		If the original law is restored at time $T_f$ and has gap $\lambda_*>0$,
		then $E(t)\le E(T_f)e^{-\lambda_*\cos(d)(t-T_f)}$ thereafter.
		For $E(T_f)>\delta>0$ the time needed to enter and remain within distance
		$\delta$ of the nominal lock is at most
		$(\lambda_*\cos d)^{-1}\log(E(T_f)/\delta)$ after restoration; if the
		error is already at most $\delta$, no additional delay is required.
		The coherence functional $R(x)=|n^{-1}\sum_i e^{\mathrm i x_i}|$ satisfies
		$|R(x)-R(x_*)|\le E(t)$, so any strict nominal coherence margin transfers
		through the bound. If the law is only weakened by deleting or reducing
		carrier weights, then
		\[
		\lambda(t)\ge \max\{0,\lambda_*-\|L_*-L(t)\|_{2\to2}\}.
		\]
		The estimates are size-uniform when their normalized hypotheses are
		uniform. After a removal, the estimates apply subject to the stated cohesion and gap
		assumptions.
	\end{theorem}
	\begin{proof}
		For the indicated sufficient condition for invariance, suppose
		the pair weights are at least $K/n$ with $K>0$ and the detuning range is at most
		$K\sin d$ almost everywhere. The width $D$ is absolutely continuous.
		The extremal calculation of Corollary~\ref{cor:dense} gives
		$D'\le K(\sin d-\sin D)$ almost everywhere while $D<\pi/2$.
		Hence $(D-d)_+$ cannot increase there, proving invariance from
		$D(0)\le d$.
		
		For the estimate itself, the Hessian calculation in
		Theorem~\ref{thm:locking} gives
		$(x-x_*)\cdot(\nabla U_t(x)-\nabla U_t(x_*))\ge
		m(t)\|x-x_*\|_2^2$ on the declared convex region. The norm error $E$ is absolutely continuous.
		Where $E>0$, differentiation and Cauchy--Schwarz give
		$E'\le-mE+B$ almost everywhere. At each interior point with $E=0$
		where the derivative exists it is zero, since $E\ge0$.
		Thus the same inequality holds almost everywhere on the whole
		interval. Multiplying by the integrating factor
		$\exp(\int_{t_0}^t m(v)\,dv)$ and integrating gives
		\eqref{eq:recoverbound}. Under restoration $B=0$ and
		$m=\lambda_*\cos d$; the logarithmic bound follows. The reverse triangle
		inequality for the two circular means, $|e^{\mathrm ix}-e^{\mathrm iy}|
		\le|x-y|$, and Cauchy--Schwarz give the coherence inequality. The gap
		bound follows from the Rayleigh quotient on the common mean-zero space.
		The estimates quantify loss and repair of coherence through the observed
		trajectory and its reference lock. The carrier count alone leaves these
		quantities undetermined.
	\end{proof}
	
	\subsection{Carrier structure, failure cascades and restoration costs}
	\label{sec:cascades}
	A recovery criterion becomes concrete once the loss of a unit changes the
	capacity of its neighbors. We compare the terminal states of a finite
	chain and its limiting equation, then compute the smallest restorations
	for two families with equal pair counts. A carrier contributes only while all its members function.
	
	\begin{theorem}[Cascade limit and terminal survival]
		\label{thm:cascade}
		\textup{(i)}~Fix finitely many types $a=1,\ldots,d$, each with $n$ persistent units,
		so the total population is $N=dn$. A type template $e$ is a nonempty
		subset of types with weight $w_e>0$; every tuple choosing one unit of
		each type in $e$ is a potential carrier of weight $w_e n^{-(|e|-1)}$.
		A unit has a functioning bit and a carrier is selected exactly when all
		its units function. Let $x_a$ be the functioning fraction in type $a$.
		A functioning type-$a$ unit has exact selected-carrier capacity
		\begin{equation}\label{eq:capacity}
			C_a(x)=\sum_{e\ni a}w_e\prod_{b\in e\setminus\{a\}}x_b .
		\end{equation}
		An empty product equals one. Fix a threshold $\tau_a>0$ and rate
		constant $\gamma_a>0$ for each type. After an admitted initial shock,
		a functioning unit fails at rate $\gamma_a(\tau_a-C_a(x))_+$; failed
		units cannot repair in this cascade. There is no additional failure
		clock. The failure channel writes the unit's bit and can read it
		and the bits of all units sharing a carrier with it. Declare this
		support auxiliary under CD2 unless a carrier realization is given. The exact count process has jumps $x\mapsto x-e_a/n$ at rates
		$n x_a\gamma_a(\tau_a-C_a(x))_+$, with $e_a$ the coordinate vector.
		For $x_N(0)\to x^0$ in probability, it converges uniformly in probability
		on fixed finite horizons to the unique solution in $[0,1]^d$ of
		\begin{equation*}
			\dot x_a=-\gamma_a x_a(\tau_a-C_a(x))_+ .
		\end{equation*}
		In particular the expected uniform path error is bounded by
		$e^{LT}(\Ex\|x_N(0)-x^0\|+2\sqrt{BT/n})$ for a Lipschitz constant
		$L$ and a uniform bound $B/n$ on trace quadratic intensity.
		
		\noindent\textup{(ii)}~For any $x^0$ let $J_0=\{a:x_a^0>0\}$ and $x^J_a=x_a^0\one_{a\in J}$.
		Iterate
		\begin{equation}\label{eq:pruning}
			J_{r+1}=\{a\in J_r:C_a(x^{J_r})\ge\tau_a\}.
		\end{equation}
		After at most $d$ strict changes this gives $J_*$. Then the ODE has
		terminal state $x^{J_*}$. For any finite initial bit configuration the
		microscopic death chain also has terminal fractions given almost surely
		by \eqref{eq:pruning} applied to its actual initial fractions.
		This is the greatest stable subset of its initially functioning units,
		independent of the order of allowed failures. For $x_N(0)\to x^0$
		in probability, assume $\Pr\{\{a:x_{N,a}(0)>0\}=J_0\}\to1$. Assume every comparison in the
		limiting pruning has a strict margin, including those on the terminal set. Then
		the terminal microscopic fractions converge in probability to $x^{J_*}$. In this class a finite number of structural rounds determines the long-time
		collective limit. Threshold equality without a margin
		need not be continuous in the initial fractions.
	\end{theorem}
	\begin{proof}
		\textit{(i)}~For a specified functioning unit, choosing the other units of a template
		$e$ in functioning subsets gives exactly
		$\prod_{b\in e\setminus\{a\}}(nx_b)$ choices.
		Multiplication by the declared weight gives \eqref{eq:capacity}.
		A failure deactivates precisely the incident selected carriers; this is
		an admitted endogenous selection law. The normalized count rates are
		therefore exact. The drift is Lipschitz on the compact cube, inward on
		its boundary, and componentwise nonpositive. The squared jump sizes are
		$n^{-2}$ and the total intensity is bounded by $n\sum_a\gamma_a\tau_a$;
		apply Theorem~\ref{thm:master} with the size convention $n=N/d$.
		No product initialization is needed.
		
		\noindent\textit{(ii)}~At finite size let $V_0$ be the set of
		initially functioning units. For $K\subseteq V_0$ put
		$x_b(K)=|K\cap V_{b,N}|/n$, where $V_{b,N}$ is the set of type-$b$
		units. A unit $i\in K$ of type $a$ passes its retention test at $K$
		if $C_a(x(K))\ge\tau_a$, and $K$ is \emph{stable} if all its units
		pass. Nonnegative weights make each test increasing in $K$. Hence a
		union of stable sets is stable, and $V_0$ has a greatest stable
		subset $K_*$. Along any sequence of deletions of failing units the
		current set contains $K_*$: if it does before a deletion, every unit
		of $K_*$ passes its test at the current set and is not deleted. A
		terminal set has no failing unit, so it is stable and equals $K_*$.
		Thus every order of allowed failures ends at $K_*$. This is the
		greatest-fixed-point argument behind the greatest protective shield
		of Paper~III~\cite[Theorem~12.8]{MaDynamical}; there the test bounds
		the load from failed packages, here the capacity supplied by
		functioning ones. All remaining units of one type have the same
		test. Synchronous pruning therefore removes whole types in each
		round and reduces exactly to \eqref{eq:pruning} for the initial
		fractions at hand. In the chain the enabled deletions are precisely
		the failing tests. While one is enabled the total rate is positive,
		and at most $N$ deletions occur. The chain thus reaches $K_*$
		almost surely.
		
		For the ODE, freeze the coordinates of $J_*$ at their initial fractions
		and solve the remaining Lipschitz equations on the cube. The frozen
		coordinates have zero drift by monotonicity, so uniqueness shows they
		are also frozen in the full solution. The others decrease. In the first
		pruning round every deleted coordinate has a strictly positive deficit
		initially, and the deficit cannot decrease; such a coordinate tends
		exponentially to zero. Inductively, after all earlier deleted coordinates
		have tended to zero, $\limsup_{t\to\infty}C_a(x(t))\le C_a(x^{J_r})$
		for the next deleted coordinate, since retained fractions never exceed
		their initial values. Its strict deficit is eventually bounded below by
		a positive constant, so it too tends to zero. Finitely many rounds prove
		the terminal ODE assertion. Finally continuity of the finitely many
		capacity polynomials, support agreement and strict margins imply that
		all round decisions, including stabilization, agree with probability
		tending to one. This proves the terminal convergence separately from
		the fixed-time approximation. Interchanging limits in general sparse cascades requires further hypotheses.
	\end{proof}
	
	\begin{theorem}[Pasch cascades and minimal restoration]
		\label{thm:paschresilience}
		\textup{(i)}~Take the two six-type families of Example~\ref{ex:pasch-energy}
		with unit template weights in the preceding theorem. For each $n$ their
		fully functioning weighted pairwise co-incidence matrices agree, as do the
		entire passive phase vector fields of the attractive phase law with
		$\alpha=0$, the same intrinsic frequencies and the stated tuple weights.
		Use the same failure-rate constants $\gamma_a=1$ and thresholds
		\[
		(\tau_1,\ldots,\tau_6)=(1/2,1/2,1/2,3/2,3/2,1/2).
		\]
		Both fully functioning configurations are stable against spontaneous
		failure under this law (all capacities are two). Remove all type-one
		units, leaving the others functioning. In $\mathcal A$ the cascade
		ultimately loses the whole population, while in $\mathcal B$ exactly
		types $2,3,6$ survive, giving functioning fraction $1/2$ for every $n$.
		The same structural distinction holds in the collective limit when the
		other five fractions tend to a common $p>1/\sqrt2$, $p\le1$, with type
		one absent: the terminal functioning fractions are respectively zero and
		$p/2$. For each threshold $0<q<p/2$, a finite deterministic horizon
		exists by which $\mathcal A$ has crossed below $q$ with probability
		tending to one, whereas $\mathcal B$ remains above $q$ with probability
		tending to one throughout all times.
		
		\noindent\textup{(ii)}~For the original complete type-one shock, permit only instantaneous
		restoration of some of the initially removed type-one units before any
		cascade events. All restored units obey the original failure law without
		subsequent protection. The minimum number of restored units needed for a
		terminal functioning fraction at least $1/2$ is
		\[
		R_{\mathcal A}(n)=\lceil n/2\rceil,\qquad R_{\mathcal B}(n)=0.
		\]
		Thus $R_{\mathcal A}(n)/(6n)\to1/12$. The two systems share the
		healthy passive phase law, shock and failure and repair rules.
		Their post-shock marked laws differ.
	\end{theorem}
	\begin{proof}
		\textit{(i)}~Both type families contain exactly the same twelve pairs, once each.
		For units of two distinct types the summed weight in the complete
		triple lift is $n\cdot n^{-2}=1/n$ if that type pair occurs, and zero
		otherwise. There are no within-type pairs. When $\alpha=0$ the phase
		force is the weighted pair sine sum, so the fully functioning vector
		fields agree for all phase configurations. The functioning bits do not
		change in that healthy class without a shock, since all capacities are
		two. The full triple grouping has not been discarded in the failure law.
		
		With type one removed, each of types $4,5$ has capacity at most one;
		they are removed in the first round. For the exact complete shock the
		other three types have capacity at least one before this removal.
		The same is true with the lower bound $p^2>1/2$ for their capacities in
		the perturbed limit. With only $2,3,6$ left, $\mathcal A$ has no intact
		template and their capacities are zero. In $\mathcal B$ template $236$
		is intact and its capacities equal one (or $p^2$). The conclusions follow
		from Theorem~\ref{thm:cascade}, with strict margins in the perturbed
		case. The ODE for $\mathcal A$ tends to zero, hence at some finite time
		its functioning fraction is strictly below $q$. Fixed-time convergence
		and monotonicity give the crossing assertion. The stable core of
		$\mathcal B$ is retained pathwise and its initial functioning fraction
		converges to $p/2$, giving the survival assertion on every horizon.
		
		\noindent\textit{(ii)}~For restoration let $h=j/n$ be the restored type-one fraction, with all
		other fractions initially one. If $h\ge1/2$ each of types $4,5$ has
		capacity $1+h\ge3/2$ and all other functioning types have capacity at
		least their threshold. Both chains are then stationary in the functioning
		bits. If $h<1/2$, types $4,5$ are removed by the first pruning round;
		any earlier removals cannot improve capacities. In $\mathcal A$ the
		only potentially intact template among $1,2,3,6$ is $123$. Types $2,3$
		have capacity at most $h<1/2$ and type $6$ has zero capacity; after their
		removal no restored type-one unit can survive. In $\mathcal B$ the
		triple $236$ remains a stable core, and type one has no incident intact
		template after the removal of $4,5$. Thus below $1/2$ the terminal
		fractions are zero and $1/2$ respectively. At equality, which is allowed
		by the rate convention, all restored and other initially functioning
		units survive. Taking the smallest allowed integer $j$ proves the costs.
		The marked law and thresholds stay fixed across the two architectures.
	\end{proof}
	
	\paragraph{Predicting a cascade from a healthy system.}
	For complete removal of type one, retain the healthy pair projection
	and passive phase law at $\alpha=0$. On the two architectures the
	best worst-case absolute errors for the terminal fraction and the
	minimum restoration cost per unit of the original population are,
	respectively,
	\[
	\tfrac14,\qquad
	\frac{\lceil n/2\rceil}{12n}\longrightarrow \tfrac1{24}.
	\]
	The first is half the separation between $0$ and $1/2$, the second
	half the separation between $0$ and $\lceil n/2\rceil/(6n)$.
	The midpoints attain both bounds. In particular the ambiguity in
	repair cost persists at large size. If a separate calibrated locking
	experiment with known $\alpha\ne0$ is available on the same labelled
	six-type template, Theorem~\ref{thm:locking-response} identifies the template. With
	the failure law fixed, this also determines which intervention is
	required.
	
	\subsection{Cooperative repair, lifetime and intervention cost}
	\label{sec:repair}
	The cascade model asks which units must be restored. When functioning units can
	help repair others, the timing of an intervention also matters. We compare the
	threshold for recovery, the lifetime of the recovered population and the cost
	of direct repair.
	
	\begin{theorem}[Cooperative repair threshold]
		\label{thm:repair}
		\textup{(i)}~Use $N\ge3$ persistent units with binary functioning bits. Functioning
		units fail independently at rate $\mu>0$. For each ordered triple of
		pairwise distinct units, with the first unit failed and both helpers
		functioning, a marked repair channel restores that first unit at rate
		$\beta/N^2$, where $\beta>0$. This is a bounded-arity typed recipe on
		the complete potential triple family; the selected functioning carriers
		are again exactly the all-functioning tuples. The repair recipe acts
		on a potential carrier which is not yet fully functioning; its admission
		is distinct from admission of a functional carrier. A repair changes both
		internal health and the selected architecture. With $j$ functioning
		units the exact birth and death rates are
		\begin{equation}\label{eq:birthdeath}
			\lambda_j=\beta (N-j)j(j-1)/N^2,\qquad m_j=\mu j.
		\end{equation}
		If $j(0)/N\to x_0$, the functioning fraction converges uniformly in
		probability on every fixed horizon to
		\begin{equation*}
			\dot x=F(x)=\beta x^2(1-x)-\mu x,
			\qquad x(0)=x_0\in[0,1].
		\end{equation*}
		The trace quadratic intensity is at most $(\mu+\beta)/N$ and the uniform
		absolute drift defect is at most $\beta/N$.
		If $\beta<4\mu$ all solutions tend to zero. At $\beta=4\mu$, the
		nonzero equilibrium $1/2$ attracts initial values above it and initial
		values strictly below it tend to zero. For $\beta>4\mu$ put
		\[
		x_\pm=\tfrac12(1\pm\sqrt{1-4\mu/\beta}).
		\]
		Then $0$ and $x_+$ are attracting and $x_-$ is repelling; initial values
		below $x_-$ tend to zero, and those above $x_-$ tend to $x_+$.
		Initial values equal to an equilibrium stay there. At density $x$ the recovered fraction of the potential ordered triples tends to
		$x^3$. In the complete model the density therefore determines this
		architectural observation in the limit.
		
		\noindent\textup{(ii)}~For $\beta>4\mu$, an initial fraction in $[x_-+\eta,1]$ with $\eta>0$
		and $x_-+\eta\le1$ recovers into any prescribed neighborhood of $x_+$
		uniformly in a finite time. If $x_-<q<x_+$, every initial fraction in
		$[x_-+\eta,1]$ stays at least $\min(q,x_-+\eta)$ and exceeds $q$ after
		a uniform finite time; recovery to $q$ with any fixed finite dwell
		interval transfers with probability tending to one under convergent
		initial fractions in this class. Initial fractions in a compact subset
		of $[0,x_-)$ eventually cross below any fixed positive functional target.
		These are finite-horizon collective statements, not infinite-time
		survival of the finite repair chain.
	\end{theorem}
	\begin{proof}
		\textit{(i)}~Count the choices of a failed first unit and two ordered distinct live
		helpers to get \eqref{eq:birthdeath}. The health-state count is an
		exact Markov factor and the output bit configurations remain admitted.
		The normalized drift equals $F(x)-\beta x(1-x)/N$. The bracket bound
		follows from the sum of the two rates times $N^{-2}$. Theorem~\ref{thm:master}
		with a Lipschitz drift on $[0,1]$ gives the uniform convergence; initial
		bounded convergence in probability gives mean convergence as well.
		The count of selected potential ordered triples is $j(j-1)(j-2)$,
		so division by $N(N-1)(N-2)$ gives the claimed observation limit.
		
		The factorization $F(x)=x[\beta x(1-x)-\mu]$ gives the signs and all
		equilibria. Uniqueness prevents crossing an equilibrium, and a monotone
		bounded scalar trajectory must converge to a zero of $F$. \par
		\noindent\textit{(ii)}~For the upper
		basin, choose a closed interval $I\subset(x_-,1)$ containing
		$x_+$ in its interior and lying inside the prescribed neighborhood.
		The drift points inward at both ends of $I$. On the part of
		$[x_-+\eta,1]$ outside the interior of $I$, if nonempty,
		$|F|$ has a positive minimum. Every start outside $I$ moves toward
		it and reaches it in time at most the reciprocal of that minimum. The lower basin has the analogous
		uniform crossing estimate away from zero and $x_-$. For the recovery
		claim choose a strictly interior smaller neighborhood on which $x>q$;
		apply the fixed-time approximation to a horizon including the dwell
		interval, using its positive margin. This establishes the probability
		assertion without exchanging the finite population and infinite-time
		limits. At a threshold equilibrium no robustness conclusion follows from
		the fixed-time convergence alone.
	\end{proof}
	
	\begin{theorem}[Finite-population collapse after recovery]
		\label{thm:repairbarrier}
		In Theorem~\ref{thm:repair} let $\beta>4\mu$ and start at deterministic
		counts $i_N/N\to x_+$. Let $\tau_N$ be the first time the functioning
		count is zero, on the physical clock of \eqref{eq:birthdeath}.
		Every finite chain reaches zero almost surely. The positive barrier is
		\begin{equation}\label{eq:repairbarrier}
			\Delta=\int_{x_-}^{x_+}\log\frac{\beta x(1-x)}{\mu}\,dx>0.
		\end{equation}
		Then
		\[
		\lim_{N\to\infty}N^{-1}\log\Ex_{i_N}\tau_N=\Delta,
		\qquad N^{-1}\log\tau_N\xrightarrow{\Prob}\Delta .
		\]
		Writing $h=x_+-x_-=\sqrt{1-4\mu/\beta}$, the barrier also equals
		\[
		\Delta=\log\frac{1+h}{1-h}-2h
		=\tfrac23 h^3+O(h^5)\quad(h\downarrow0).
		\]
		For the specified cooperative repair law the rate gives the lifetime exponent.
		A prefactor or a limiting exponential law for the normalized time would require
		a finer estimate. In particular high collective resilience over finite horizons
		can coexist with eventual almost sure collapse at every finite size.
	\end{theorem}
	\begin{proof}
		From every nonzero count there is a strictly positive probability of
		successive deaths reaching zero in a fixed positive time. Since the
		chain has finitely many states, the minimum such probability for that
		fixed $N$ is positive; iteration gives finite mean absorption time and
		almost sure absorption. Write $T_i=\Ex_i\tau_N$, $T_0=0$. For
		$h_k=T_k-T_{k-1}$ the backward equation gives
		$m_k h_k=1+\lambda_k h_{k+1}$, with $h_N=1/m_N$.
		Backward iteration yields the exact positive sum
		\begin{equation}\label{eq:repairhitting}
			T_i=\sum_{k=1}^i\sum_{j=k}^N\frac1{m_j}
			\prod_{l=k}^{j-1}\frac{\lambda_l}{m_l} .
		\end{equation}
		The empty product is one; any nonempty product containing $l=1$ is
		zero. For $l\ge2$ the ratio is $(\beta/\mu)(1-l/N)((l-1)/N)$.
		The sum of the positive parts of its logarithms over $2\le l<N$,
		divided by $N$, converges to $\Delta$. Indeed the positive parts are
		zero outside a compact interior interval for all large $N$, converge
		uniformly there to the positive part of $\log(\beta x(1-x)/\mu)$, and
		ordinary Riemann sums apply. This gives the upper bound on all products
		in \eqref{eq:repairhitting}; their prefactors and the number of
		terms are bounded by powers of $N$ times constants. The term with
		$k/N\to x_-$ and $j/N\to x_+$ (and $k\le i_N$ for large $N$) gives the
		matching lower exponential bound, again by uniform interior convergence.
		This proves the mean exponent and the late-time probability bound by
		Markov's inequality.
		
		For the early-time bound choose $a_N=\lfloor Nx_-\rfloor$ and
		$b_N=\lfloor N(x_+-\delta)\rfloor$ with fixed small $\delta>0$ so that
		$x_-<x_+-\delta<x_+$. Eventually $i_N\ge b_N>a_N\ge2$.
		For a birth--death chain between $a_N$ and $b_N$, the probability
		$p_N$ from $b_N-1$ to hit $a_N$ before $b_N$ satisfies
		\[
		p_N=\frac{\prod_{l=a_N+1}^{b_N-1}(m_l/\lambda_l)}
		{\displaystyle\sum_{r=a_N+1}^{b_N}
			\prod_{l=a_N+1}^{r-1}(m_l/\lambda_l)}
		\le\prod_{l=a_N+1}^{b_N-1}(m_l/\lambda_l).
		\]
		This follows by solving the homogeneous backward equation for the
		probability of hitting $b_N$ before $a_N$, using its successive
		increments and the two boundary values. Thus $\limsup N^{-1}\log p_N$
		is at most $-\int_{x_-}^{x_+-\delta}\log(\beta x(1-x)/\mu)dx$.
		Every early visit to zero must contain a successful excursion begun
		by a downward jump $b_N\to b_N-1$ before that time. By the strong
		Markov property each such attempt has conditional probability $p_N$
		of success (even if the success occurs after the time horizon). The
		expected number of attempts begun by deterministic time $t$ is at most
		$\mu Nt$, by its bounded counting intensity. A union bound in expectation
		therefore gives $\Pr_{i_N}(\tau_N\le t)\le\mu Nt p_N$. For any
		$0<\xi<\Delta$, choose $\delta$ small enough that the truncated integral
		exceeds $\Delta-\xi/2$ and take $t=e^{N(\Delta-\xi)}$. This probability
		vanishes. Together with the late-time bound it proves the claimed
		convergence in probability (larger tolerances follow by monotonicity).
		Integrating by parts in \eqref{eq:repairbarrier}, the boundary
		term vanishes and the integral equals
		$-2(x_+-x_-)+\log((1-x_-)/(1-x_+))$. Since $1-x_-=x_+$,
		the stated formula and its small-$h$ expansion follow. This expansion concerns the barrier function. A lifetime estimate in a joint
		critical window requires control uniform in the window. The argument uses the chain with its absorbing state at zero throughout.
	\end{proof}
	
	\begin{proposition}[Minimum expenditure for direct repair]
		\label{prop:repaircontrol}
		In the bistable regime of Theorem~\ref{thm:repair}, allow a separate
		direct repair of each failed unit at controlled intensity $v(t)\in[0,U]$
		with $U>0$, in addition to the native cooperative channels. Declare the
		cost to be $\int v(t)dt$ (input intensity expenditure, not actual repair
		count) and the objective to attain a fixed $q\in(x_-,x_+)$ starting from
		$x_0\in[0,x_-)$ in finite time. The limiting controlled law is
		\[
		\dot x=F(x)+(1-x)v(t).
		\]
		If $F(x)+(1-x)U>0$ on $[x_0,x_-]$, the infimum cost over all measurable
		controls with finite attaining time is exactly
		\begin{equation}\label{eq:repaircost}
			C_*(x_0)=\int_{x_0}^{x_-}\frac{U}{F(x)+(1-x)U}\,dx .
		\end{equation}
		If the strict positivity condition fails there is no finite-time attaining
		control of this class. The infimum in the positive case can be approached
		by a maximal-intensity pulse until slightly above $x_-$ followed by zero
		input; the uncontrolled trajectory then tends to $x_+$. Any such fixed
		pulse can be followed to a strict margin above $q$ and a finite dwell
		time, with microscopic recovery probability tending to one for convergent
		initial fractions. Uniform recovery at the separating equilibrium and survival for infinite time
		fall outside this finite-horizon estimate.
	\end{proposition}
	\begin{proof}
		The direct repair channels add count birth rate $N(1-x)v$, so the
		controlled drift and the uniform quadratic bound follow as in the
		preceding realization, with $U$ added to the constant. For the limiting
		scalar ODE, invariance of $[0,1]$ follows from its boundary signs.
		The maximal control bounds all other trajectories from above by scalar
		comparison (apply the Lipschitz positive-part difference inequality).
		If its vector field is nonpositive at $x_0$, it cannot pass $x_0$;
		if it has a zero between $x_0$ and $x_-$, uniqueness prevents passage
		through that zero. Failure of strict positivity at any point of the
		interval implies one of these cases by continuity. Thus finite recovery
		is impossible in that case.
		
		In the positive case define a bounded Lipschitz function $G$ on $[0,1]$
		by integrating $U/[F(x)+(1-x)U]$ from $x_0$ to $x$ on $[x_0,x_-]$,
		and extend it constantly outside this interval. On its interior
		$F\le0$, and for every $0\le v\le U$,
		\[
		G'(x)(F(x)+(1-x)v)\le v
		\]
		is equivalent to $(U-v)F(x)\le0$. Outside it $G'=0$.
		The absolutely continuous chain rule (level-set derivative zero almost
		everywhere at a corner) and integration give $\int v\,dt\ge G(q)-G(x_0)$
		for every attaining path, even if it backtracks. Under maximal input the
		state increases strictly through $x_-$ in finite time, and positivity
		persists on a small interval above it. The input cost to reach $x_-+h$
		is the integral of the same integrand to $x_-+h$ and tends to
		\eqref{eq:repaircost} as $h\downarrow0$. Switch off input at that
		point; the natural drift is strictly positive before $q$ and reaches it
		in finite time. Continuing to a strict margin above $q$ and a finite
		dwell interval costs nothing further. This proves the infimum and the
		microscopic recovery assertion by the uniform controlled tracking bound
		and Proposition~\ref{prop:resiliencetransfer}. As $h\downarrow0$ the pulse duration tends to $C_*(x_0)/U$.
		The subsequent time to $q$ is $\int_{x_-+h}^q dx/F(x)$.
		Since $F'(x_-)=\beta x_-(1-2x_-)>0$, Taylor expansion gives
		$1/F(x)=1/[F'(x_-)(x-x_-)]+O(1)$ near $x_-$ from above.
		Thus the recovery time after the pulse grows as
		$\log(1/h)/F'(x_-)+O(1)$. The finite-horizon comparison fixes
		$h>0$ before taking the population limit.
	\end{proof}
	
	Almeida and coauthors study bounded intervention in bistable
	population replacement with cost and time
	objectives~\cite{AlmeidaEtAl2020}. We model direct repair at rate
	$(1-x)v$ and charge for input intensity. A small overshoot permits
	unforced recovery. The infimum uses the freedom to wait at zero input
	cost.
	
	\Needspace{16\baselineskip}
	\subsection{Transfer of recovery regions under observation}
	\label{sec:recovery-region-transfer}
	
	The transcript error controls recovery probabilities. The way the
	value crosses the chosen level determines the accuracy of a boundary.
	
	\begin{theorem}[Recovery regions and their boundaries]
		\label{thm:recovery-region-transfer}
		In Definition~\ref{def:resilience}\textup{(iv)}
		write $R_s(f)=\{z\in D:f(z)\ge s\}$ and
		$B_s(f)=\partial_D R_s(f)$ for $s\in\mathbb R$.
		
		\noindent\textup{(i)}~In Theorem~\ref{thm:approx} suppose the initial
		and one-step bounds $\delta_0,\delta$ hold uniformly over $z\in D$.
		For $E$ measurable from the common transcript of $n$ steps,
		let $V,\overline V$ be the optimal probabilities over the same
		retained-history policies. Then
		\[
		R_{\alpha+\epsilon}(\overline V)
		\subseteq R_\alpha(V)
		\subseteq R_{\alpha-\epsilon}(\overline V),
		\qquad \epsilon=1-(1-\delta_0)(1-\delta)^n .
		\]
		
		\noindent\textup{(ii)}~Let $D$ be a compact convex subset of a Euclidean space,
		$V:D\to[0,1]$ continuous and $V_N:D\to[0,1]$ such that
		$\|V_N-V\|_\infty\to0$. Suppose $L=\{z:V(z)=\alpha\}$ is nonempty.
		Assume every relative neighborhood of every point of $L$ contains
		points with $V<\alpha$ and points with $V>\alpha$. Then
		$B_\alpha(V)=L$, the sets $B_\alpha(V_N)$ are eventually nonempty,
		and their Hausdorff distance to $B_\alpha(V)$ tends to zero.
		Continuity of $V_N$ is unnecessary.
		
		\noindent\textup{(iii)}~For a quantitative version, retain the domain,
		continuity of $V$ and nonempty level set in \textup{(ii)}.
		Suppose there are constants $\kappa,s_0>0$ such that
		\[
		|V(z)-\alpha|\ge\kappa\,\operatorname{dist}(z,L)
		\quad(z\in D).
		\]
		For every $x\in L$ and $0<s\le s_0$ suppose the closed relative ball
		of radius $s$ about $x$ contains $z_+,z_-$ with
		$V(z_+)\ge\alpha+\kappa s$ and $V(z_-)\le\alpha-\kappa s$.
		For any $U:D\to[0,1]$ with $e=\|U-V\|_\infty<\kappa s_0$ one has
		\[
		d_{\rm H}\bigl(B_\alpha(U),B_\alpha(V)\bigr)\le e/\kappa .
		\]
		The constant is sharp even for one step with two possible outcomes.
	\end{theorem}
	\begin{proof}
		\textit{(i)}~For each label and common policy the transcript estimate
		bounds the difference of the two probabilities of $E$ by $\epsilon$.
		Taking suprema over the same policies in both directions gives
		$\|V-\overline V\|_\infty\le\epsilon$. The inclusions follow. The same proof
		works with any uniform total variation bound on the transcript laws.
		
		\textit{(ii)}~Continuity gives $B_\alpha(V)\subseteq L$ and the
		crossing assumption gives the reverse inclusion. Put
		$e_N=\|V_N-V\|_\infty$. Then
		\[
		B_\alpha(V_N)\subseteq\{z:|V(z)-\alpha|\le e_N\}.
		\]
		Outside this band, continuity fixes the sign of $V_N-\alpha$
		on a neighborhood. For any $\rho>0$, $|V-\alpha|$ has a positive
		minimum on the compact set $\{z\in D:\operatorname{dist}(z,L)\ge\rho\}$ if
		nonempty, giving the outer estimate.
		
		Cover $L$ by finitely many relative open balls of radius $\rho/2$
		centered on $L$. Choose two points in each ball with values strictly
		on opposite sides. Uniform convergence preserves these finitely many
		inequalities for large $N$. Each ball is convex and hence connected.
		Meeting both $R_\alpha(V_N)$ and its complement, it meets their relative
		boundary. This puts every point of $L$ within $\rho$ of $B_\alpha(V_N)$.
		
		\textit{(iii)}~The two strict witnesses imply the crossing hypothesis.
		The band inclusion with $U$ in place of $V_N$ puts every point of
		$B_\alpha(U)$ within $e/\kappa$ of $L$. For $e/\kappa<s\le s_0$
		the two witnesses in each closed ball still lie strictly on opposite
		sides for $U$. Connectedness gives a boundary point in that ball.
		Let $s$ decrease to $e/\kappa$.
		
		For equality take $D=[-1,1]$ and two initial states with probabilities
		$(1-z)/2$ and $(1+z)/2$. The initial readout is zero. A single action
		produces a binary readout with success probabilities $1/4$ and $3/4$,
		respectively. Reduce both probabilities by $e\in(0,1/4)$ in the
		comparison law. With $q=\alpha=1/2$, $T=1$ and $\ell=0$, the two values
		are $V(z)=1/2+z/4$ and $U(z)=V(z)-e$. The row error is $e$ and
		the margins hold with $\kappa=1/4$ and $s_0=1$. The boundaries are
		$\{0\}$ and $\{4e\}$.
	\end{proof}
	
	\paragraph{From local actions to a boundary estimate.}
	Under Corollary~\ref{cor:transfer} uniformly over $D$, let $\rho$
	be the largest optimal local row error from Theorem~\ref{thm:exterior-information}.
	For the resulting reduced actions and a retained recovery event,
	Theorem~\ref{thm:recovery-region-transfer}\textup{(i),(iii)} gives
	boundary error at most
	$[1-(1-\rho)^n]/\kappa$ under the stated margins if
	$1-(1-\rho)^n<\kappa s_0$.
	
	\paragraph{Tangency.}
	To illustrate tangency, choose $D=[-1,1]$, threshold $\alpha=1/2$,
	$V(z)=1/2-z^2/4$ and $V_N(z)=V(z)-1/(8N)$. Use the preceding experiment with
	initial probabilities $1-z^2,z^2$, row success probabilities $1/2,1/4$
	and a common decrement $1/(8N)$. The transcript
	error tends uniformly to zero. Yet $R_\alpha(V)=\{0\}$ and all
	$R_\alpha(V_N)$ are empty. Thus even uniform control of the event
	probability can leave a tangential boundary undetected.
	
	\begin{remark}[From path estimates to recovery thresholds]
		\label{rem:shock-status}
		Uniform control of a trajectory~\cite{Kurtz1970,DarlingNorris2008}
		predicts survival away from the viability boundary. For a cascade,
		the terminal state also requires a fixed-point calculation
		(Theorem~\ref{thm:cascade}\textup{(ii)}, compare
		\cite[Theorem~12.8]{MaDynamical}). The distinction matters for the
		cost of restoring function. Theorem~\ref{thm:paschresilience} counts
		the units that must be restored before the first failure, whereas
		Proposition~\ref{prop:repaircontrol} minimizes expenditure over time.
	\end{remark}
	
	\startpart{Prediction, inference and control in packaging systems}{part:inference}
	
	\section{Local information and the cost of predicting assembly dynamics}
	\label{sec:cost}
	
	In the experiments of Section~\ref{sec:experiments} we may record which
	carrier component responded or keep only a histogram. This choice in
	CD3 affects the information needed to predict the next response. We
	compare prediction of means with prediction of entire records as the
	population and observation horizon grow.
	
	For the anonymous product experiment of Theorem~\ref{thm:tensor},
	recall the compound probe. Each component independently selects a basis
	experiment $j$ with probability $\pi_j$ and reports $j$ and its success
	bit. The observer retains the histogram of these pairs.
	
	\begin{theorem}[Empirical compression and exact prediction]
		\label{thm:meancompression}
		\textup{(i)}~In the anonymous independent-copy contract of
		Theorem~\ref{thm:tensor}, let $v=(\one,v_2,\ldots,v_d)^{\mathsf T}$
		be the local word basis (entries in $[0,1]$) and let the empirical
		predictive mean be
		\[
		z_n(j)=\frac1n\sum_{i=1}^n v(x_i(j)).
		\]
		The finite local action library includes any compound probe just
		declared. For each action $a$, let $P_a=\sum_\ell K_{a\ell}$. There
		exist fixed matrices $A_a,B_a$ such that the conditional expected
		next mean and the conditional expected normalized vector of outcome
		histograms and next-readout histograms are respectively
		$A_a z_n(j)$ and $B_a z_n(j)$. The same holds for a histogram of joint
		outcome/next-readout labels if those labels are retained. For every
		fixed number $J$ of rounds, choose any common retained-history policy
		(possibly randomized) and run the deterministic recursion
		$\widetilde z(j+1)=A_{a_j}\widetilde z(j)$ using the \emph{realized}
		actions $a_j$ of that experiment, with
		$\widetilde z(0)=z_n(0)$. Write $O_n(j+1)$ for the corresponding
		normalized histogram vector. Uniformly over all policies in this
		contract and all initial configurations or initial laws,
		\begin{equation}\label{eq:empiricalcompression}
			\Ex\max_{0\le j\le J}\|z_n(j)-\widetilde z(j)\|
			+\Ex\max_{1\le j\le J}\|O_n(j)-B_{a_{j-1}}\widetilde z(j-1)\|
			\le \frac{C_J}{\sqrt n}.
		\end{equation}
		The number of nonconstant coordinates used is $d-1$, independent of
		population size. The initial empirical mean itself need not be
		observed from the anonymous readouts; it is a declared encoding of the
		initial configuration. If only its law is specified the recursion
		can be initialized with that random value, not necessarily its expectation.
		
		\noindent\textup{(ii)}~In addition, on the restricted class of identically and independently
		initialized component laws $\mu^{\otimes n}$, the \emph{entire} anonymous
		experiment law, including common adaptive policies, is determined by the
		$d-1$ nonconstant evaluations of $\mu$ on $V$. Conversely these
		evaluations are determined by that law. Thus the minimum continuous
		Euclidean encoding dimension on the parameter class of independent, identically distributed (i.i.d.) initial states
		is exactly $d-1$. For arbitrary correlated initial laws this conclusion
		is replaced by the larger exact law dimension in
		Theorem~\ref{thm:tensor} and Theorem~\ref{thm:spectral} below.
	\end{theorem}
	\begin{proof}
		\textit{(i)}~By invariance of $V$, $P_a v$ is the matrix combination $A_a v$.
		Similarly $K_{a\ell}\one$, $P_a\one_{\{o=c\}}$ and
		$K_{a\ell}M_c\one$ belong to $V$, so their coordinate expansions give
		$B_a$. Conditional on the full past configuration and the current
		chosen action, the component updates are independent. The conditional
		second moment of the error of a mean of any fixed bounded local
		vector from its conditional expectation is bounded by $C/n$.
		This applies both to $z_n(j+1)$ and to each histogram vector, even
		though the two errors may be correlated within a component. All
		matrix norms and vector bounds are uniform over the finite library.
		With $e_j=z_n(j)-\widetilde z(j)$ we have exactly
		$e_{j+1}=A_{a_j}e_j+\zeta_{j+1}$, where
		$\Ex(\|\zeta_{j+1}\|\mid\text{past},a_j)\le C/\sqrt n$.
		Iterating the norm inequality from $e_0=0$, then using the sum bound
		for the expected maximum over finitely many rounds, proves the first
		term of \eqref{eq:empiricalcompression}. The second follows by
		adding $\|B_{a_j}\|\|e_j\|$ to the analogous histogram error bound.
		The conditioning includes any randomized choice of the common action,
		so no policy regularity or independence of the initial configuration
		is used. The estimate tracks the realized actions. A discontinuous adaptive policy can
		choose a different action if it receives an approximate histogram. It controls normalized histogram errors,
		not total variation of their exact laws.
		
		\noindent\textit{(ii)}~For i.i.d. initial laws the evaluation of each tensor word factors
		into products of local expectations under $\mu$. By
		Theorem~\ref{thm:tensor} these determine all anonymous transcript
		probabilities, and the
		common-policy argument of Theorem~\ref{thm:predictive} retains
		adaptive experiments. From the expected proportion of successes in
		category $j$ of the compound probe one recovers $\pi_j\mu v_j$;
		this proves the converse. On the local probability simplex the
		expectation map for the $d-1$ nonconstant basis vectors has rank
		$d-1$ on the zero-sum tangent space. It is injective on a sufficiently
		small affine $(d-1)$-ball inside the strictly positive simplex (choose
		a complementary subspace to its kernel). Any continuous sufficient
		encoding into lower Euclidean dimension would inject that ball into
		lower dimension, contradicting invariance of domain as in
		Proposition~\ref{prop:rank}. The local expectation encoding
		attains the bound. For $d=1$ the assertion is the singleton case.
	\end{proof}
	For $n$ static bits and $0<k<n$, compare a fixed count $k$ with
	a count equal to $n$ with probability $k/n$ and zero otherwise.
	Both have mean $k$ but different laws at time zero. Predicting
	the count law requires more than its mean
	(Section~\ref{sec:randomlocal}).
	
	\subsection{Exact and approximate prediction as the population grows}
	\label{sec:compression}
	Prediction at the level of a mean and prediction of an entire transcript impose
	different accuracy requirements. We first compare exact dimension with the
	sample size needed to detect small differences in the observed laws.
	
	\begin{theorem}[Exponential cost of passive prediction]
		\label{thm:decaycomplex}
		Take $N$ labelled singleton carriers with independently admitted binary
		states. An active unit $i$ becomes inactive irreversibly at rate
		\[
		\lambda_{i,N}=1+\epsilon_N2^{-i},\qquad 0<\epsilon_N\le1,
		\qquad i=1,\ldots,N.
		\]
		There are no other transitions. Retain only the passive total active
		count, observed initially and after successive fixed time steps of
		length $\Delta>0$ (one stochastic instrument $P_\Delta$ with no
		additional outcome mark). Equivalently one can retain the whole
		continuous-time count path, which includes this sampled experiment.
		With all fine initial laws admitted, both contracts have
		\begin{equation}\label{eq:exponential}
			d_N=k_N=m_N=2^N.
		\end{equation}
		The minimum affine predictive dimension on the full initial-law simplex
		is therefore $2^N-1$. Nonetheless, the unit-normalized active fraction
		$Y_N(t)$ obeys the uniform finite-time mean approximation
		\begin{equation}\label{eq:decayerror}
			\Ex\sup_{t\le T}|Y_N(t)-Y_N(0)e^{-t}|
			\le e^T\left(\frac{T\epsilon_N}{N}+2\sqrt{2T/N}\right).
		\end{equation}
		This holds for arbitrary initial laws, without requiring the initial
		active fractions to concentrate. If they converge in law, the limit
		is the scalar decay trajectory with that random initial value.
	\end{theorem}
	\begin{proof}
		Identify each point configuration with its initially active set $A$.
		The probability of an empty population at time $t$, starting from $A$,
		is
		\[
		f_t(A)=\prod_{i\in A}(1-e^{-\lambda_{i,N}t})
		=\sum_{S\subseteq A}(-1)^{|S|}e^{-\lambda_N(S)t},
		\qquad \lambda_N(S)=\sum_{i\in S}\lambda_{i,N}.
		\]
		The subset sums are all distinct: different cardinalities have distinct
		integer parts, since the sum of the perturbations is strictly less
		than one; at fixed cardinality the finite dyadic sums are distinct.
		The functions $f_{j\Delta}$ for $j=0,\ldots,2^N-1$ are retained tests
		(the zeroth is the empty initial count). Their evaluation matrix factors
		as the subset incidence transform with entries $(-1)^{|S|}$ for
		$S\subseteq A$ and a Vandermonde matrix in
		$e^{-\lambda_N(S)\Delta}$. The first matrix is invertible by inclusion
		triangularity and the second by distinctness of its nodes. Consequently
		the word span contains every function on the $2^N$ fine states. No
		point-state equivalence or autonomous merger is possible. This proves
		\eqref{eq:exponential}, even under the sampled passive contract.
		
		The scalar observable drift is $-Y_N-\epsilon_N N^{-1}\sum_i2^{-i}x_i$;
		its error from $-Y_N$ is at most $\epsilon_N/N$. Each active loss has
		jump size $1/N$, and the aggregate jump covariance intensity is at most
		$2/N$. Conditional on the initial configuration apply the martingale
		and Gr\"onwall estimate in Theorem~\ref{thm:master} with the same
		initial observation in the reference trajectory. Integrating over the
		initial law gives \eqref{eq:decayerror}. Continuous dependence of
		the scalar trajectory on its initial value proves the last assertion.
	\end{proof}
	Here the target changes with the scale of observation. If two initial
	configurations have the same count, their normalized mean trajectories
	differ by at most twice the bound in \eqref{eq:decayerror}, by
	comparison with the same exponential curve. Thus the diameter of this
	set of trajectories tends to zero on every fixed time interval, even
	as the dimension needed to predict the exact count law grows exponentially.
	
	\begin{corollary}[Exponential cost of passive recovery]
		\label{cor:conditioning}
		For $N\ge2$ in Theorem~\ref{thm:decaycomplex}, compare the two
		initial configurations with only unit $N-1$, respectively only unit
		$N$, active. The scalar target is the indicator that it is unit $N$
		that was active. Even if the complete passive continuous count path is
		observed up to infinite time in each independent repetition, achieving
		maximal expected absolute error at most $1/4$ over these two models
		requires at least
		\[
		\frac{4^N}{\epsilon_N^2}
		\]
		repetitions (rounded up if necessary). Exact passive identifiability can coexist with poor conditioning and a high
		cost of recovery. Selective experiments are not included in this lower bound.
	\end{corollary}
	\begin{proof}
		The count path in either case is fully described by the lifetime of
		its sole active unit, with exponential densities $p_a,p_{b'}$, where
		$a=\lambda_{N-1,N}$ and $b'=\lambda_{N,N}$. Their Hellinger affinity, i.e. the integral of the square root
		of the product of the densities, is
		$A=2\sqrt{ab'}/(a+b')$. For $M$ independent repetitions the affinity is
		$A^M$. Cauchy--Schwarz applied to
		$|p-q|=|\sqrt p-\sqrt q|(\sqrt p+\sqrt q)$ gives
		$\|P-Q\|_{\rm TV}\le\sqrt{1-A^{2M}}$. Since
		$1-A^2=(a-b')^2/(a+b')^2$, this is at most
		$\sqrt M |a-b'|/(a+b')$. The two-point lower bound of
		Theorem~\ref{thm:radius} with unit target separation implies that
		risk at most $1/4$ requires total variation at least $1/2$. Thus
		$M\ge (a+b')^2/[4(a-b')^2]\ge 4^N/\epsilon_N^2$, since
		$a+b'\ge2$ and $a-b'=\epsilon_N2^{-N}$. Finite-horizon observation can
		only reduce the total variation. The sample-size lower bound applies independently of the efficiency of the
		estimator.
	\end{proof}
	
	\begin{theorem}[Optimal continuous predictive encoding]
		\label{thm:spectral}
		For a finite controlled experiment, choose any finite list of retained
		word probabilities $f_1,\ldots,f_l$ and a strictly positive initial law
		$\mu_0$. Give their vector of expectations any declared Euclidean
		norm after a fixed invertible linear weighting of the coordinates.
		On the zero-sum tangent space $H=\{h:\sum_x h(x)=0\}$ use its ordinary
		Euclidean norm. Let $A:H\to\mathbb R^l$ be the corresponding weighted
		expectation map $h\mapsto (\sum_x h(x)f_i(x))_i$ with the declared
		weighting included. Fix $R>0$ small enough that $\mu_0+h$ is a
		probability law for every $h\in H$ with $\|h\|\le R$ (for example
		$R\le\min_x\mu_0(x)$). Write $\sigma_1\ge\sigma_2\ge\cdots$ for the
		singular values of $A$, extended by zeros.
		
		Among all continuous encoders of that law ball into $\mathbb R^r$,
		followed by arbitrary decoders into the weighted target space, the
		exact worst-case error in the word-probability vector is
		\begin{equation}\label{eq:spectral}
			\inf_{\substack{\text{continuous encoder}\\\text{arbitrary decoder}}}
			\sup_{h\in H,\ \|h\|\le R}\|\widehat v(h)-v(\mu_0+h)\|
			=R\sigma_{r+1}.
		\end{equation}
		Here the decoder may be discontinuous. The error is measured in the specified
		Euclidean norm. Total variation over all transcript events is a different loss. The truncated singular-coordinate encoder and an affine
		decoder attain the bound. In particular if the list is a basis of the
		full predictive span, the minimum \emph{continuous} Euclidean encoding
		dimension of all initial probability laws for exact prediction is
		$d_N-1$. This strengthens the affine-only minimum in
		Theorem~\ref{thm:predictive}; discontinuous encodings are excluded.
		The formula measures approximation in the chosen norm. Autonomy of the
		projected law and native realizability require separate tests. It also applies
		to countably many fixed word tests with summable nonnegative squared
		weights, using the resulting Hilbert sequence norm (the map has finite
		rank for each finite $X_N$).
	\end{theorem}
	\begin{proof}
		Let $P_r$ project onto the first $r$ right singular directions
		(or all of $H$ if $r\ge\dim H$). Encode the coordinates of $P_rh$,
		padding by zeros if needed. Decode to $v(\mu_0)+AP_rh$. This gives
		error at most $R\sigma_{r+1}$, by orthogonality, as in the classical
		linear approximation principle~\cite{EckartYoung1936,Antoulas2005}.
		If $\sigma_{r+1}>0$, take the sphere of radius $R$ in the span of the
		first $r+1$ right singular vectors. Any continuous encoder into
		$\mathbb R^r$ has an antipodal pair with the same code by the
		Borsuk--Ulam theorem~\cite{Matousek2003}. This includes $r=0$, when the
		encoder is constant. The target difference between those two points
		is $2\|Ah\|\ge2R\sigma_{r+1}$. A single decoder value must have
		error at least $R\sigma_{r+1}$ on one of them by the triangle
		inequality. This proves sharpness even for nonlinear encoders and
		arbitrary decoders. If the singular value is zero the truncation is
		exact, and the zero bound is immediate. For the full predictive basis, the rank on $H$ is $d_N-1$ as in
		Theorem~\ref{thm:predictive}. The ball of positive laws gives the lower
		bound for any encoding on the whole simplex. The basis coordinates give an
		exact continuous encoding on that simplex. For the weighted sequence version the finite
		rank map is bounded (word probabilities lie in $[0,1]$) and the same
		singular decomposition and sphere argument apply.
	\end{proof}
	Unlike the linear benchmark of Theorem~\ref{thm:svd-optimal},
	\eqref{eq:spectral} covers continuous nonlinear encodings. Uniform tail
	bounds in a common norm give uniform truncation bounds on bounded law sets.
	Lower bounds require an admitted ball whose radius can shrink with the
	simplex. Weighted test errors need not control discontinuous events or all
	policy values.
	
	\subsection{Limits of prediction and sequential decisions}
	\label{sec:prediction-limits}
	Convergence of predictions requires a common comparison of experiments. The
	quotient state spaces themselves may vary.
	
	\begin{theorem}[Limits of predictive profiles]
		\label{thm:profile}
		Use a fixed finite alphabet of instrument/outcome and readout operators
		as in Definition~\ref{def:experiment}, with all finite words in the
		alphabet as tests. The empty word has probability one. Let $X_N$ be
		finite fine state spaces, and let $K$ be a compact metric limiting state
		space carrying an admitted instrument experiment with the same alphabet
		(e.g. stochastic transition kernels with labelled outcomes and declared
		readout tests). There are comparison maps $\iota_N:X_N\to K$ whose
		images become dense in Hausdorff distance. For each word $w$, suppose
		its point-state probability $f_w$ in the limiting experiment is continuous
		on $K$, and the finite word probability $f_{N,w}$ satisfies
		\begin{equation}\label{eq:profilehyp}
			\max_{x\in X_N}|f_{N,w}(x)-f_w(\iota_Nx)|\longrightarrow0.
		\end{equation}
		No uniformity in the word length is assumed. Write $\mathcal P_N(x)$ and
		$\mathcal P(x)$ for the vectors of all word probabilities. On profiles
		$u,v$ use the metric
		\[
		\mathbf d(u,v)=\sum_{j=0}^{\infty}2^{-j-1}
		\max_{|w|\le j}|u_w-v_w|.
		\]
		Then the canonical pure-state predictive images converge in Hausdorff
		distance in this metric. The same holds for the canonical predictive
		images of \emph{all} initial probability laws (on $K$ use Borel laws),
		with profiles defined by integrating the point-state word probabilities.
		Thus in this specified prediction topology taking the predictive image
		commutes with taking the collective limit. In addition, given a fixed
		observed prefix $w$ of positive probability, the posterior predictive
		update on the law-level images is $u\mapsto (u_{wv}/u_w)_v$. For any
		convergent sequence of profiles with limiting $u_w>0$, these updates
		converge to the limiting update. This compatibility holds for finite experiments along histories of positive
		limiting probability. Infinite-time total variation and convergence in a native structural quotient
		topology would require different arguments.
	\end{theorem}
	\begin{proof}
		Because all word probabilities lie in $[0,1]$, the tail of the metric
		is uniformly bounded by the corresponding geometric tail. For any fixed
		cutoff length $j$ only finitely many words occur; hence
		\eqref{eq:profilehyp} implies uniform convergence of the profile
		comparison distances by first fixing and then increasing $j$. The
		same tail argument and continuity of each $f_w$ give continuity,
		therefore uniform continuity, of the profile map on compact $K$.
		Every finite profile is close to the profile of its comparison point.
		Conversely Hausdorff density and this uniform continuity allow each
		limiting profile to be uniformly approximated by a finite one. This
		proves pure-state Hausdorff convergence. For laws, pushing any fine
		law forward by $\iota_N$ gives convergence bounds uniform over fine
		laws, by the same wordwise supremum estimate. Conversely, approximate
		any limiting law by selecting a closest point from the finite comparison
		image for each point of $K$, with a fixed tie-breaking order and one
		preimage chosen per image point. These selections are Borel because
		the finite distance functions are continuous. Uniform continuity of
		finitely many $f_w$ then gives the reverse distance bound uniformly
		over laws, with the same tail argument. The limiting law image is
		compact since the profile map on probability laws is continuous for
		weak convergence by these tests and compactness of $K$. The formula
		for a conditional continuation follows by concatenation and Bayes'
		rule. For positive limiting prefix probability, convergence in the
		metric implies convergence of each numerator and denominator;
		the updated coordinates still lie in $[0,1]$, so the same geometric
		tail proves convergence of the updated profiles. This proves precisely
		the stated profile compatibility, without assuming that predictive
		equivalence defines a fine-state Markov quotient.
	\end{proof}
	
	\begin{example}[Reduction and limits need not commute]
		\label{ex:noncommute}
		Take two immutable types of $n$ independent binary decay carriers each.
		Their rates are $1$ and $1+\delta_n$ with $\delta_n>0$ and
		$\delta_n\to0$. Retain only the total active fraction. If the type counts
		are $(i,j)$, its initial and later conditional expectations are
		\[
		m(0)=\frac{i+j}{2n},\qquad
		\Ex m(t)=\frac{e^{-t}i+e^{-(1+\delta_n)t}j}{2n}.
		\]
		These two values at any fixed $t>0$ determine both counts, since the
		coefficient matrix is invertible. Equal pairs of counts have identical
		passive laws by independence and exchangeability within types; their
		joint count chain is Markov, and its rate sums depend only on the two
		counts. Thus the greatest exact passive Markov quotient has $(n+1)^2$
		classes, represented in the retained type coordinates by the grid
		$\{0,1/n,\ldots,1\}^2$. This quotient is exact also for the continuously
		observed count law, and for deterministic-step sampled laws, as the
		same expectation test is available.
		
		The grid in its type coordinates tends to the square $[0,1]^2$.
		By the scalar martingale estimate applied to the two type observations,
		the type-resolved collective flow there is $(x_t,y_t)=(e^{-t}x_0,e^{-t}y_0)$;
		its observation $m_t=(x_t+y_t)/2$ is exactly autonomous. Its canonical
		deterministic quotient (Theorem~\ref{thm:detquot}) is the interval
		$[0,1]$, not the square in type coordinates. In particular distinct points
		of the square on the same total-fraction line are identified after taking
		the limit but are not identified by the exact finite quotient before
		it. One can approximate any two such points by distinct grid pairs;
		finite distinguishability persists but its observation signature may
		approach zero. This is a non-commutation of reduction with the
		size limit in the declared type-coordinate realization. Predictive signatures can still converge in a comparison that forgets the
		invisible type coordinate. The count alphabet here grows with $n$, whereas
		Theorem~\ref{thm:profile} fixes the alphabet.
		
		The loss is also scale dependent. For deterministic initial fractions
		$x_n=i/n\to x$, $y_n=j/n\to y$ and $\sqrt{2n}\,\delta_n\to\lambda<\infty$,
		\[
		\sqrt{2n}\left(\Ex m(t)-\frac{x_n+y_n}{2}e^{-t}\right)
		\longrightarrow-\frac{\lambda}{2}t e^{-t}y.
		\]
		The formula follows from the exact expectation by the first-order
		expansion of the exponential. Thus a type-composition-dependent mean
		correction can survive at the fluctuation scale even though the
		leading macroscopic laws agree. No fluctuation path-space assertion
		is needed for this exact first-order mean separation.
	\end{example}
	
	\begin{proposition}[Control values from predictive data]
		\label{prop:predictive-control}
		In the finite experiment contract of Definition~\ref{def:experiment},
		use the canonical predictive vector on initial and posterior laws.
		Consider a bounded payoff in $[0,1]$ depending on the complete retained
		history of at most $J$ action rounds and its readouts (with a fixed
		finite action and outcome library). For each fixed common policy,
		its expected payoff is determined by the finite word probabilities of
		those rounds. If two initial predictive profiles have the same values
		on all words of length at most $2J+1$ then the optimal expected payoff
		over common retained-history policies agrees for every such payoff.
		More quantitatively, let $L_J$ be the maximum number of terminal
		observational histories for any fixed deterministic $J$-step policy,
		counting all outcomes and initial/new readouts and using fixed
		padding if a policy stops. If the two profiles differ by at most
		$\eta$ on these word tests then their full transcript laws, for every
		common policy, differ in total variation by at most
		$\min(1,L_J\eta/2)$. The same bound holds for the absolute discrepancy
		of the optimal expected payoffs. A sufficiently long finite predictive prefix therefore gives a uniform control
		comparison at each fixed horizon. The required length can depend on the
		horizon. A deterministic finite-horizon Bellman recursion is
		available on the posterior predictive vector together with any
		additional retained history needed to evaluate the payoff. For
		additive stage payoffs depending only on the current retained readout,
		action and next retained outcome/readout (plus time), with a terminal
		readout payoff, the predictive vector and time suffice by themselves.
	\end{proposition}
	\begin{proof}
		The probability of a prescribed observational history under a
		deterministic policy is the expectation of the corresponding product
		of the initial readout operator and, at each step, the chosen outcome
		operator followed by a readout operator. There are at most $2J+1$
		factors. A stopped experiment can be regarded as ending at its stopping
		round or padded by declared deterministic no-operation symbols, which
		do not add relevant tests. Summing absolute probability differences
		over the terminal histories gives the TV bound. Randomized policies
		are mixtures of deterministic policies by conditioning on all their
		independent random seeds on the finite decision tree; convexity of
		TV retains the same bound, also if the seeds are themselves retained.
		A $[0,1]$ payoff has expectation difference at most TV. Taking suprema
		over the same policy set proves the value bound, including equality
		when $\eta=0$. For Bellman recursion, at a given posterior predictive
		vector the probabilities of all next outcomes/readouts are its
		evaluations on the corresponding one-step word functions; conditional
		posterior coordinates update by Theorem~\ref{thm:predictive}.
		The current readout is known from the posterior indicator expectations
		(it is certain after observing it). Backwards induction now selects the
		maximum over the finite action set of the expected stage payoff plus
		the continuation value computed at these updated vectors. Include the
		retained history as a separate payoff argument for a general transcript
		functional; for the stated stage-payoff class no such extra argument
		is needed. This proves exactly the sufficiency and approximation claims.
	\end{proof}
	
	\subsection{Interacting carriers and local approximation}
	\label{sec:localcomplexity}
	Even bounded local tables and separators allow exponential predictive
	dimension. For approximate prediction we use the localization of
	Section~\ref{sec:randomlocal}.
	
	\begin{theorem}[Exponential complexity on a carrier path]
		\label{thm:pathcomplexity}
		On $N\ge2$ binary units in a path, select each adjacent pair as a
		carrier. Its only channel exchanges the two occupancies at positive
		rate $c_i$ on edge $(i,i+1)$, independent of the states. All rates may
		be the same. Use the full product of binary states, or one fixed mass
		sector $\sum_i\eta_i=k$. Retain only the occupancy at the left endpoint,
		sampled at a fixed positive time interval $\Delta$ including time zero.
		Neither jump marks nor carrier identities nor interventions are recorded.
		For the full product the exact complexities are
		\begin{equation*}
			d_N=k_N=m_N=2^N,
		\end{equation*}
		and for the fixed mass sector they all equal $\binom Nk$. Thus a path
		with two-unit charts and one-bit separators need not have small exact
		passive predictive dimension. If the bridge after unit $j<N$ is instead
		removed and all other rates stay positive, the full-product complexities
		are $2^j$; the tail component is then invisible to this sensor.
	\end{theorem}
	\begin{proof}
		The single retained transition instrument is $P=e^{\Delta L}$, with
		$L$ the generator of the symmetric exchanges. Its word span $V_*$ is
		invariant under $P$ and multiplication by the endpoint occupancy
		$\eta_1$ by Theorem~\ref{thm:predictive}. The real symmetric matrix
		$L$ has real eigenvalues, and $e^{\Delta x}$ is injective on them.
		Polynomial interpolation on its finitely many distinct eigenvalues
		shows that $L$ is a polynomial in $P$. Hence $V_*$ is invariant under
		$L$ also. This argument uses the sampled passive contract, without
		access to individual channel actions.
		
		For $S\subseteq\{1,\ldots,N\}$ write $f_S(\eta)=\prod_{i\in S}\eta_i$.
		Let $\pi_i$ transpose labels $i,i+1$. The exact generator action is
		\[
		L f_S=\sum_i c_i(f_{\pi_iS}-f_S).
		\]
		We show that every monomial belongs to $V_*$. The empty monomial is
		one. Suppose all monomials of degree $r-1$ belong to $V_*$. Multiplying
		by $\eta_1$ puts every degree-$r$ monomial containing $1$ in $V_*$. Now
		induct on the minimum index of a degree-$r$ subset. For $\min S=j>1$
		put $T=(S\setminus\{j\})\cup\{j-1\}$. The monomial $f_T$ belongs to
		$V_*$. The term of $L f_T$ for edge $j-1$ is $c_{j-1}(f_S-f_T)$;
		all other terms have minimum index at most $j-1$. Since $c_{j-1}>0$,
		subtracting them gives $f_S\in V_*$. This completes both inductions.
		The Boolean monomials span all functions on the product, by expanding
		point indicators as products of occupancies and their complements.
		It follows that $d_N=|X|$ and the other two complexities agree by
		Definition~\ref{def:complexity}. The mass-sector span is the
		restriction of the full-product word span because the sector is
		invariant under both operators, so it consists of all functions on
		that sector as well. If the bridge is cut, the left prefix evolves
		independently of the tail and all retained word probabilities factor
		through the prefix configuration for any fine starting state. The
		same argument on the prefix attains dimension $2^j$. The exact
		complexity is therefore discontinuous at a zero bridge rate, even
		though the finite-time path law varies continuously with the rate.
	\end{proof}
	
	\begin{corollary}[Distance limits passive detection]
		\label{cor:distance}
		For the full-product path of Theorem~\ref{thm:pathcomplexity}, let
		$c_i\le c_{\max}$ and compare the empty state with a single initially
		occupied right endpoint. Their boundary mean difference first becomes
		visible at Taylor order $N-1$ in continuous time:
		\[
		\Ex_{\{N\}}\eta_1(t)-\Ex_{\varnothing}\eta_1(t)
		=\frac{\prod_{i=1}^{N-1}c_i}{(N-1)!}t^{N-1}+O(t^N)
		\quad(t\downarrow0,\ N\ \text{fixed}).
		\]
		Even allowing the complete continuous boundary path on a fixed time
		horizon $T>0$, any estimator of the binary initial-model indicator
		having maximal expected absolute error at most $1/4$ requires at least
		\begin{equation}\label{eq:distancesample}
			M\ge\frac{(N-1)!}{2(2c_{\max}T)^{N-1}}
		\end{equation}
		independent passive repetitions. This lower bound also applies to
		sampled boundary paths on that horizon. The experiment keeps the specified sensors fixed in number and position.
	\end{corollary}
	\begin{proof}
		In the one-particle sector the occupied label is a continuous-time
		nearest-neighbor random walk with symmetric edge rates $c_i$. Its
		transition matrix is the exponential of the tridiagonal random-walk
		generator. The first nonzero matrix-power entry from $N$ to $1$ has
		order $N-1$, with the unique shortest path giving the product of
		edge rates. This proves the Taylor coefficient. Under the empty
		state the sensor path is identically zero. Hence its total variation
		distance from the one-particle sensor law is the probability $p$ that
		the particle reaches unit $1$ by time $T$ (the sampled path has at
		most this distance). At least $N-1$ moves are necessary. The number
		of moves is dominated by a Poisson variable of mean $2c_{\max}T$,
		by uniformization. For a Poisson variable $Z$ of mean $a$,
		$\Pr(Z\ge r)\le\Ex\binom Zr=a^r/r!$. Consequently
		$p\le(2c_{\max}T)^{N-1}/(N-1)!$. For $M$ independent repetitions,
		total variation is at most $Mp$, by a product coupling or the union
		bound for hitting the sensor. The two-model statistical lower bound
		of Theorem~\ref{thm:radius} requires this distance to be at least
		$1/2$ for the stated error. Substitution proves
		\eqref{eq:distancesample}. Thus ideal exact observability on a
		bounded-degree connected carrier graph is compatible with extremely
		poor finite-horizon statistical recovery of remote information.
	\end{proof}
	
	\begin{theorem}[Local compression of finite transcripts]
		\label{thm:localtranscript}
		Consider a size-indexed family of the local graphical systems in
		Section~\ref{sec:randomlocal}, including endogenous selected
		carrier marks on the fixed potential scaffold. On the lifted graph
		assume bounded degree, finite alphabets and types, and a fixed finite
		action menu. Under every action, event read and write sets (including
		admission tests) lie within a uniformly bounded radius of an anchor;
		there are uniformly bounded numbers of common independent Poisson
		proposal clocks per anchor, with uniformly bounded rates and independent
		random update marks. A common action may be selected
		by a retained-history policy at declared observation times or
		nonexplosive retained-history decision times. Retain only a fixed
		bounded number of local sensors, with supports of bounded radius,
		and their paths and common action decisions; no other global jump
		counts, remote marks or outside readouts are retained. All initial
		laws on the admitted states are permitted.
		
		Let $B_R$ be the union of radius-$R$ neighborhoods of the sensor supports
		in the lifted graph. Initialize the truncation by projection onto
		$B_R$. Use fixed dominating read and write sets for each proposal,
		including every coordinate that could affect the choice of its update.
		Suppress any proposal whose declared sets extend outside $B_R$.
		Run the remaining proposals on the projected admitted
		space $X_{B_R}=\operatorname{pr}_{B_R}X$. For every fixed $T<\infty$
		there are constants $C,a,\ell,R_0$ independent of size and policy such
		that the truncated and fine retained transcript laws satisfy
		\begin{equation}\label{eq:localtv}
			\|P_{N,T}^{\pi}-P_{N,T,R}^{\pi}\|_{\rm TV}\le
			\varepsilon_R(T):=\min\left\{1,
			C\sum_{j\ge \max(0,\lfloor(R-R_0)/\ell\rfloor)}\frac{(aT)^j}{j!}\right\}.
		\end{equation}
		Use the projected initial law and the same retained-history policy in
		the truncation. In particular the prediction of all these transcripts
		within any fixed positive tolerance admits an initial-law encoding
		of dimension at most $|X_{B_R}|-1$, uniformly in population size for
		fixed tolerance, $T$, and bounded sensor number. On the binary path
		with one boundary sensor this bound is at most $2^{R+1}-1$ using the
		unit-graph radius, with $R$ chosen independently of $N$. This is an
		approximate comparison on a finite horizon, not exact autonomous
		lumpability or a native formation-preserving quotient of the full
		state space.
	\end{theorem}
	\begin{proof}
		A retained proposal has its full rule, including its admission test,
		inside $B_R$. For a projected admitted state choose any fine extension.
		Applying the same retained update to that fine state is admitted, so
		its projection is a valid updated state in $X_{B_R}$. The output law
		depends only on the projected state. Thus the truncated process is
		well-defined without requiring arbitrary boundary values to extend
		to an admitted fine state. For each fine starting configuration couple
		it with its projection and use the same proposals and auxiliary marks
		inside the ball. Use also the same private policy randomization.
		Before the first discrepancy of any sensor transcript, the policies
		choose the same common actions. If such a discrepancy occurs by $T$,
		trace the differing coordinate backward through proposals whose local
		inputs could have been different, until a suppressed proposal or an
		outside coordinate is reached. All intermediate differences inside
		$B_R$ require an earlier differing local input: if the complete inputs
		and chosen action coincide, the common random proposal gives identical
		outputs. Hence a time-ordered chain from the truncation boundary to a
		sensor is necessary, with length at least
		$\max(0,\lfloor(R-R_0)/\ell\rfloor)$ for fixed geometric constants.
		The number of predecessor anchors is uniformly bounded, and the ordered
		Poisson factorial moment estimate of Section~\ref{sec:randomlocal}
		bounds the probability of such a chain by the tail in
		\eqref{eq:localtv}. The bounded number of sensors only changes
		the constant. The same bound holds for every common action schedule
		and the pre-discrepancy part of any admitted policy, because all
		possible actions use the common dominating proposals. Coupling bounds
		transcript total variation by the first-discrepancy probability.
		Integrating over the initial fine law preserves the bound; no product
		or spatial mixing assumption is required. For a random retained graph the bound holds conditionally with the
		same constants, hence also for the common mixture of transcript laws.
		The dimension count below is conditional on the given architecture.
		It excludes the cost of specifying a graph law and a family of
		initial laws conditional on different graphs.
		
		The truncated law is determined by the distribution of its initial
		state and the retained local architecture, and this distribution
		can be encoded using $|X_{B_R}|-1$ probabilities. The degree and sensor
		bounds give a cardinality bound on $B_R$ independent of size for fixed
		$R$. On a path the graph ball has at most $R+1$ binary units. The
		Poisson tail tends to zero at fixed $T$ as $R\to\infty$, proving the
		approximate dimension assertion. The path laws are close even though the boundary laws differ. This gives an
		approximation to the observation, without establishing exact structural
		descent. A full population transcript records every carrier outcome and can
		reveal an omitted proposal immediately.
	\end{proof}
	
	Graphical localization bounds propagation from remote
	sites~\cite{Penrose2008,GangulyRamanan2024}. Here two coupled systems receive the same decisions
	until their retained transcripts diverge. A chain of ordered proposals is then
	necessary for a discrepancy to reach a sensor. This yields a policy-uniform
	total variation estimate for finitely many sensors at fixed time. Global
	feedback from extra observations or an unbounded observation horizon is outside
	the estimate.
	
	\begin{theorem}[Local correlations suffice for approximate control]
		\label{thm:empiricalcontrol}
		In the bounded-degree local model just specified, now average a fixed
		finite family $f$ of bounded local unit-root readouts over the $N$
		persistent units. Normalize their ranges to $[0,1]$. Include local
		carrier-mark correlations if desired. Allow a common action from a
		fixed finite menu $A$ on each of $J$ successive prescribed time
		intervals in $[0,T]$, chosen from the preceding retained history.
		Let $h_{N,R}$ be the histogram of actual initial typed state-marked
		rooted radius-$R$ neighborhoods, normalized by $N$. Use a common
		finite collection of local rules and immutable types. For fixed $R$
		the number $b_R$ of possible pattern categories is bounded independently
		of $N$. The graph and initial states may be arbitrary, subject to
		admission, and may be random with arbitrary dependence.
		
		\noindent\textup{(i)}~For every action word $w\in A^J$ and each declared output time $t_j$
		there is a deterministic table of finite-neighborhood expectations
		$\Psi^w_{R,j}$ such that the predicted average is linear in $h_{N,R}$.
		Let $Y_N^w(t_j)$ denote the fine average when the word is used. They
		can all be constructed with the same graphical innovations, with
		\begin{equation}\label{eq:empirical}
			\Ex\max_{w\in A^J,\,0\le j\le J}
			\|Y_N^w(t_j)-\Psi^w_{R,j}(h_{N,R})\|_\infty
			\le C_{A,J,f}\left(\varepsilon_R(T)+\sqrt{B_R'/N}\right),
		\end{equation}
		where $\varepsilon_R(T)$ is a graphical tail as in
		\eqref{eq:localtv}, and $B_R'$ bounds the number of unit roots
		whose enlarged radius-$R$ neighborhoods meet that of a fixed root.
		The constants and $B_R'$ do not depend on $N$ or the initial data.
		The estimate holds conditionally on those data, and for the actual
		action word chosen by any common nonanticipating policy. In particular
		$b_R-1$ initial histogram coordinates suffice for fixed-horizon
		approximate empirical prediction, with error tending to zero by first
		taking $N\to\infty$ then $R\to\infty$ (or by choosing a suitable slow
		increasing radius). The error bound concerns prediction of empirical observables. It provides
		neither exact Markov closure in finite dimensions nor a total variation bound
		for full histogram transcripts.
		
		\noindent\textup{(ii)}~Suppose a bounded reward of the sampled empirical readouts and action
		word is uniformly Lipschitz in the readouts, with constant $L_*$ in
		the maximum norm. If the controller knows the initial histogram, let it choose an open-loop word
		maximizing the predicted reward. Relative to the best nonanticipating
		common-action policy on the same horizon, the actual expected regret is at most
		twice $L_*$ times the right side of \eqref{eq:empirical}. This
		comparison may even allow the latter policy to see the full fine
		history. Actions must be common menu choices, not arbitrary
		independently addressable controls at each unit.
	\end{theorem}
	\begin{proof}
		\textit{(i)}~Condition on the graph and the entire actual initial configuration.
		For each word and output time, truncate separately in each rooted
		radius-$R$ ball. Choose a fixed radius $r$ covering the local type
		information, clock specification and possible read and write sets of
		each anchor under every action. Keep only anchors at distance at most
		$R-r$ from the root. The typed pattern then determines every retained
		rule and clock rate, even at an irregular boundary. This removes at
		most a fixed additional layer of anchors, absorbed by increasing $R_0$
		in the chain estimate. For radii too small to contain the readout,
		use a zero table and take the trivial tail bound one. Otherwise the
		truncated expectation depends only on the typed pattern and the word. Averaging these finite expectations gives the table
		$\Psi^w_{R,j}(h_{N,R})$. Bounded readouts and the local path coupling
		bound the expected absolute average difference between the fine and
		truncated values by $\varepsilon_R(T)$, with fixed enlargement of the
		readout supports accounted for in $R_0$. Two truncated root values
		whose innovation neighborhoods are disjoint are independent under
		this conditioning. Boundedness and the overlap count $B_R'$ imply
		that the variance of the average truncated value is at most $B_R'/N$.
		The conditional expected deviation from its conditional mean is
		therefore at most $\sqrt{B_R'/N}$. Sum the bounds over the finitely
		many readout coordinates, action words, and output times to bound
		the maximum. This proves \eqref{eq:empirical}. The number of
		possible finite patterns is finite because degrees, alphabets and
		immutable types are bounded; hence the histogram coordinate count.
		If the data are random, the same uniform conditional bound integrates
		without an independence assumption on them.
		
		All open-loop words can be evolved using the same dominating
		innovations for every interval, including different words with a
		common prefix. On any realization, the fine path under a selected
		policy agrees with the precomputed path for its actual action word,
		by induction on the intervals. Thus the same maximum bounds its
		error even if its chosen word is random or depends discontinuously
		on the previous observations. \par
		\noindent\textit{(ii)}~For rewards, the Lipschitz bound
		controls the difference between actual reward for any word and its
		deterministic predicted reward by $L_*$ times that maximum. Conditional
		on the initial data, even an adaptive policy cannot exceed the
		largest predicted reward plus this error in expectation. The
		maximizing word is selectable from the initial histogram (fix a tie
		rule) and attains that predicted maximum; its actual reward differs
		by at most the same error. Subtract the bounds to obtain the regret
		claim. If the controller does not have the initial histogram, the
		conditional tracking statement still holds but this decision rule
		need not be implementable. This approximation also does not require
		that a particular fine feedback policy makes the same decisions
		when run on a coarse approximate path. The contrast with the exact
		product and word-span theorems is between accuracy of finitely many
		normalized empirical outputs and preservation of complete experiment
		probabilities on arbitrary initial laws.
	\end{proof}
	
	\subsection{Learning interaction supports from activation experiments}
	\label{sec:library}
	We adapt hidden-hypergraph tests~\cite{AngluinChen2006} to recover
	weighted interaction supports. For a carrier-supported assignment
	(Definition~\ref{def:interaction-assignment}), these are carrier
	interiors.
	
	\begin{proposition}[Adaptive recovery of nonnegative carriers]
		\label{prop:library}
		Fix a target binary unit $v$ and a set $U$ of $M\ge1$ possible labelled
		helpers. Unknown marked channels activate $v$ from zero at rates
		$\alpha_S\prod_{i\in S}\eta_i$, where $S\subseteq U$, $|S|\le k$,
		$\alpha_S\ge0$, and at most $s$ coefficients are positive. Equal helper sets contribute a single aggregate weight. Their duplicate labels
		are outside the recovery target.
		The empty helper set is permitted. Assume every binary initial
		configuration can be prepared, and that the only updates activating
		the zero target are the displayed channels; other local laws may
		change the other states or deactivate the target. For each query
		$T\subseteq U$ prepare the target at zero and precisely the helpers in
		$T$ at one. Its instantaneous target-mean derivative is the rate oracle
		\begin{equation}\label{eq:oracle}
			R(T)=\sum_{S\subseteq T}\alpha_S.
		\end{equation}
		With exact oracle values all unknown supports and their aggregate
		weights can be recovered by an adaptive algorithm with at most
		\begin{equation}\label{eq:querybudget}
			1+s(3+2k\lceil\log_2 M\rceil)
		\end{equation}
		scalar queries. No known potential list of the nonzero supports is
		needed. For noisy oracle values of uniform absolute error at most
		$\eta$, assume a known lower bound $w_*>0$ for every positive weight
		and a known upper bound $s$ for their number. If
		\begin{equation}\label{eq:noisygap}
			(1+s2^k)\eta<w_*/2,
		\end{equation}
		all supports can still be recovered, with weight errors at most
		$2^k\eta$, using at most $1+s(3+2k\lceil\log_2 M\rceil+2^k)$ queries.
		These are bounds on admitted scalar derivative measurements with an
		exact or bounded-error oracle, not stochastic sample-complexity bounds.
		Signed rates, unprepared configurations, unknown readout calibration
		and channels with non-monomial unknown dependence are not covered.
	\end{proposition}
	\begin{proof}
		At the prepared state $\eta_v=0$, applying the generator to $\eta_v$
		sums the displayed activation rates. Other events either do not
		change the target or cannot deactivate it at zero. This proves
		\eqref{eq:oracle}. On subtracting the contributions from already
		recovered supports, the residual oracle is still a sum of unknown
		nonnegative weights. A set has strictly positive residual precisely
		when it contains at least one remaining support. Query the full set
		$U$; stop if its residual is zero. Otherwise start with $T=U$ and
		visit the root of a balanced binary splitting tree of subsets of $U$
		with singleton leaves and height at most $\lceil\log_2M\rceil$.
		At a visited block $B$, test the residual of $T\setminus B$. If it is
		positive, delete $B$ from $T$ and do not visit its children. Otherwise
		keep the block for the moment and, if nonsingleton, visit both of its
		children; if singleton, retain that element. The current set always
		has positive residual. At termination each remaining element could
		not be deleted when visited, hence cannot be deleted now by
		monotonicity as the set has only decreased. The final set is thus an
		inclusion-minimal positive set, which must be one remaining support.
		The empty set can be found by deleting the root. Write $S_*$ for the
		support found. The residual on $S_*$ equals $\alpha_{S_*}$, since no
		strict subset supports a remaining positive coefficient. Record it and
		subtract its contributions in subsequent residual tests.
		
		For the query count, each rejected deletion block must meet the final
		support: it was rejected because every remaining support contained
		in the then current set meets that block, and the final support is
		contained in that current set. Rejected blocks at each depth are
		disjoint, so at most $|S_*|\le k$ of them can be rejected per level.
		Only rejected internal blocks give rise to two child tests. There
		are therefore at most $1+2k\lceil\log_2 M\rceil$ deletion tests per
		support, including the root test. Add a residual weight query and
		a new full-set residual test to obtain \eqref{eq:querybudget}.
		This argument bounds the query number, not the computation cost of
		subtracting previously known contributions.
		
		For inexact queries, after finding a support $S_*$, estimate its
		original coefficient by the inclusion--exclusion formula
		\[
		\alpha_{S_*}=\sum_{T\subseteq S_*}(-1)^{|S_*|-|T|}R(T).
		\]
		Indeed interchanging the two finite sums in the right side cancels
		every strict-subset coefficient and retains precisely the desired
		one. At most $2^k$ original oracle queries are needed, and their
		error is at most $2^k\eta$. After subtracting the already recovered
		estimated coefficients, a residual test has error at most
		$(1+s2^k)\eta$. The true residual is either zero or at least $w_*$.
		Condition \eqref{eq:noisygap} therefore permits exact zero versus
		positive classification by threshold $w_*/2$, including the stop test.
		Induction proves that every support found is correct, so the same
		splitting-tree query count holds with the added inclusion--exclusion
		queries. The bound uses a nonnegative library; subtracting recovered
		weights in the true residual preserves this property, whereas arbitrary
		signed unknown coefficients could cancel and invalidate the tests.
	\end{proof}
	
	\subsection{Sensor locations and propagation of information}
	\label{sec:sensors}
	An activation experiment can select an entire set of units. With a fixed set of
	sensors, information must instead reach the observed sites through the
	dynamics. We use a graph rule to test whether this suffices for recovery.
	
	A colored vertex forces its sole uncolored neighbor to become colored. An
	initially colored set is zero-forcing if iteration colors the graph. We
	apply the classical criterion~\cite{BurgarthEtAl2013} to passive Boolean
	observation words without selectable channels.
	
	\begin{theorem}[Passive exclusion recovery by zero forcing]
		\label{thm:zeroforce}
		Let $G=(I,E)$ be a finite simple undirected graph with positive symmetric
		exchange rates $c_{ij}$ on its edges. Use binary occupations, and retain
		only the joint labelled occupations on a sensor set $S$ at a fixed
		positive sampling interval $\Delta$, including time zero. Denote by $F$
		the closure of $S$ under zero forcing. The predictive span contains every
		function of the occupations on $F$. In particular, if $S$ is zero forcing,
		\[
		d_N=k_N=m_N=2^{|I|}.
		\]
		The corresponding equality in a mass-$r$ sector is $\binom{|I|}{r}$.
		The assertion is uniform over all strictly positive choices of the edge
		rates, and does not require their distinctness. Conversely, every
		rate-preserving graph automorphism fixing the sensors pointwise identifies
		its state orbits in predictive information; in particular, if such an
		orbit contains distinct admitted states, full point-state observability
		fails on that admitted space. For a particular fixed choice of
		rates, full predictive span can hold without zero forcing.
	\end{theorem}
	\begin{proof}
		Work on functions on the full Boolean state space. Write $P_{ij}$ for
		pullback by the exchange of $i,j$ and $D_i$ for multiplication by $\eta_i$.
		The predictive word span $V_*$ contains $1$ and is invariant under $D_i$
		for $i\in S$, since the readout is jointly labelled. It is invariant
		under the sampled matrix $e^{\Delta L}$, where
		$L=\sum_{ij\in E}c_{ij}(P_{ij}-I)$. Symmetry of $L$ and polynomial
		interpolation as in Theorem~\ref{thm:pathcomplexity} imply invariance
		under $L$. Let $\mathcal A$ be the unital real operator algebra generated
		by $L$ and the observed $D_i$; every element maps $V_*$ into itself.
		For $[A,B]=AB-BA$, direct evaluation on a configuration gives
		\[
		[D_i,[D_i,L]]=\sum_{j\sim i}T_{ij},\qquad
		T_{ij}=c_{ij}(D_i-D_j)^2P_{ij}.
		\]
		If $D_j\in\mathcal A$, applying the double commutator with $D_j$ to the
		left member isolates $T_{ij}$, because all other exchange terms leave
		$\eta_j$ unchanged and $(\eta_i-\eta_j)^4=(\eta_i-\eta_j)^2$.
		When $i$ is colored and all its neighbors except $j$ have their
		multiplication operators in $\mathcal A$, subtract those isolated terms.
		Then $T_{ij}\in\mathcal A$ as well. The mismatch projector
		$M=(D_i-D_j)^2$ commutes with $P_{ij}$, and $P_{ij}$ is the identity on
		configurations where $M=0$. Thus
		\begin{equation*}
			(T_{ij}/c_{ij})^2=M,\qquad
			P_{ij}=I+T_{ij}/c_{ij}-(T_{ij}/c_{ij})^2,\qquad
			D_j=P_{ij}D_iP_{ij}.
		\end{equation*}
		These identities put $D_j$ in $\mathcal A$ without treating the edge
		exchange as an admitted control. Induction along the forcing sequence
		proves the same for every vertex of $F$. Products of the $D_i$ and
		$I-D_i$ applied to $1$ give all point indicators on these coordinates.
		This proves the span assertion, and full span when $F=I$. Restriction to
		an invariant mass sector commutes with the operators and preserves the
		span conclusion on that sector. The inequalities of
		Definition~\ref{def:complexity} give the other two equalities.
		
		A rate-preserving automorphism fixing each sensor commutes with $L$ and
		every readout multiplication, and fixes $1$. Hence it fixes every word
		function. Its orbits are predictively indistinguishable; they also form an
		admissible autonomous partition for these sampled instruments. The
		result concerns ideal probabilities at unrestricted experiment length.
		
		To see the distinction between fixed and arbitrary positive rates,
		observe only the center of a star with two leaves and rates $1,2$.
		The center cannot force either leaf. Write $P_z$ for multiplication
		by the indicator of center value $z\in\{0,1\}$. On that slice
		$P_z L P_z$ acts by multiplication by
		$-(\one_{\{\eta_1\ne z\}}+2\one_{\{\eta_2\ne z\}})$, since
		every actual jump leaves the slice. These four values are distinct.
		Applying interpolation polynomials in $P_z L P_z$ to $P_z\one$
		obtains each point indicator on the slice. Both slices together
		give full span. With equal rates the leaf exchange symmetry prevents
		this conclusion.
	\end{proof}
	
	Theorem~\ref{thm:zeroforce} gives a sufficient condition that is
	independent of the rates. Which sensor sets give full predictive
	span for \emph{every} assignment of strictly positive exchange
	rates? The following calculation isolates the obstruction caused
	by equal rates on a star.
	
	\begin{corollary}[Sensor count on a symmetric star]
		\label{cor:star}
		A star has one center and $b\ge2$ leaves, all edges of common positive
		rate. Retain the labelled occupancies of $s$ leaves and optionally the
		center, with at least one sensor in total. Put $h=b-s$. On the full
		Boolean state space,
		\begin{equation}\label{eq:starcomplexity}
			d_N=k_N=m_N=2^{s+1}(h+1).
		\end{equation}
		Thus the minimum number of passive vertex sensors for full predictive
		span is $b-1$, attained by observing $b-1$ leaves without observing the
		center. Fewer than $b-1$ sensors cannot distinguish all point states.
		The formula is specific to equal leaf-edge rates; labels of hidden
		leaves are not retained.
	\end{corollary}
	\begin{proof}
		A sensed leaf, having only one neighbor, forces the center in the operator
		sense of Theorem~\ref{thm:zeroforce}. Hence multiplication by the
		center occupation is available whether or not it is directly sensed.
		Write $S_L$ for the sensed leaves, $z$ for the center occupation,
		and $K$ for the number of occupied
		unobserved leaves. The center, the $s$ observed leaves, and $K$ form an
		exact quotient: permuting hidden leaves is a rate- and readout-preserving
		symmetry, and its orbits are precisely these count classes. Thus the
		right side of \eqref{eq:starcomplexity} is an upper bound for all
		three complexities.
		
		All powers $K^j$ for $0\le j\le h$ belong to $V_*$. Indeed, $1$ is present,
		and every known indicator of a center and sensed-leaf configuration is
		an available multiplication operator. Assuming all powers through $j$
		are present, at a state with $z=0$ the generator applied to $zK^j$ is
		\[
		cK(K-1)^j+c\sum_{i\in S_L}\eta_i K^j.
		\]
		For $j=0$ interpret the zero-th power as one, including at $K=0$.
		The coefficient $K$ eliminates the nonexistent transition at $K=0$.
		At $z=1$, applying $L$ to $(1-z)K^j$ gives
		$c(h-K)(K+1)^j+c\sum_{i\in S_L}(1-\eta_i)K^j$.
		Multiplication by $1-z$ or $z$ selects the respective equation.
		Subtract the known lower-degree polynomials, whose coefficients can be
		multiplied by sensed indicators, and use the leading coefficients $c$
		and $-c$ to obtain $(1-z)K^{j+1}$ and $zK^{j+1}$. Their sum gives the
		next power. Polynomial interpolation on $0,\ldots,h$ and multiplication
		by the known indicators now produce every indicator of a quotient state.
		This proves equality in the upper bound. If $h\ge2$ a transposition of
		two unsensed leaves also gives a direct obstruction to full observation.
		With at most $b-2$ sensors at least two leaves are unsensed. With $b-1$
		leaf sensors, $h=1$, so \eqref{eq:starcomplexity} is $2^{b+1}$.
	\end{proof}
	
	\subsection{Diffusive propagation and detection times}
	\label{sec:diffusiveinfo}
	On a path with independent rate-$c$ Poisson exchange clocks on its
	edges, $c>0$, each observed occupation has one ancestor. This
	stirring model~\cite{Faggionato2024} sharpens the bound of
	Theorem~\ref{thm:localtranscript}. For physical time $t>0$ and $r\ge0$ define
	\begin{equation}\label{eq:ratefn}
		I(r,t)=r\operatorname{arsinh}(r/(2ct))
		-2ct\bigl(\sqrt{1+(r/(2ct))^2}-1\bigr).
	\end{equation}
	This is the rate function for the difference of two independent Poisson
	counts of mean $ct$.
	
	\begin{theorem}[Diffusive prediction on a path]
		\label{thm:diffusivelocal}
		Use the passive homogeneous path of Theorem~\ref{thm:pathcomplexity}
		and retain the continuous occupation path at vertex $1$ through time $T$.
		For $2\le R<N$, retain the first $R$ sites and suppress the edge after
		$R$. For every fine initial law, the total variation distance between
		the full and truncated sensor transcripts, with projected initial law,
		is at most
		\begin{equation*}
			\min\{1,2cT\exp[-I(R-1,T)]\}.
		\end{equation*}
		For $J$ deterministic sampling times in $(0,T]$ and an optional
		time-zero sample, the sampled transcript satisfies both the preceding
		bound and $\min\{1,2J\exp[-I(R,T)]\}$. In particular
		\[
		I(r,T)\ge\min\{r^2/(8cT),r/2\}.
		\]
		For a target error $0<\eta<1$, set
		$L_T=\log(2(1+cT)/\eta)$. The continuous transcript admits an initial-law
		encoding of dimension at most $2^{\min(N,R_*)}-1$, where
		\begin{equation}\label{eq:diffdimension}
			R_*=1+\max\{1,\lceil\sqrt{8cTL_T}\rceil,\lceil2L_T\rceil\}.
		\end{equation}
		For fixed tolerance this is a sufficient radius of order
		$\sqrt{cT\log(2+cT)}+\log(2+cT)$ rather than order $cT$.
		The bound holds for growing horizons, capped by the actual system size.
		Conversely, on the full Boolean product, any predictor of the
		continuous transcript using only the initial law of the first $R<N$
		sites has worst-case total variation error at least
		\begin{equation}\label{eq:prefixlower}
			\tfrac12\bigl(\Pr(X_T\le -R)+\Pr(X_T\le -R-1)\bigr),
		\end{equation}
		where $X_T$ is the difference of independent Poisson variables of mean
		$cT$. In particular as $cT\to\infty$, $R=o(\sqrt{cT})$ cannot suffice
		for a fixed tolerance below $1/2$ unless the full system is retained.
		The lower bound concerns prefix-only information, not arbitrary
		continuous initial-law compression of the stochastic path. The prediction guarantee is approximate and concerns the stated initial
		information.
	\end{theorem}
	\begin{proof}
		Use common exchange clocks in the two chains on the retained prefix.
		Trace the value at an observed site backwards through the clocks. Each
		exchange is a permutation, so the value has a single ancestor label.
		If the backwards path never crosses the suppressed edge, its value
		agrees with that in the truncated process for every initial configuration.
		The backwards label has the law of a symmetric nearest-neighbor walk
		with edge rates $c$, by Poisson time reversal on a deterministic interval.
		Before reaching $R+1$ it behaves as the half-line walk reflecting at
		$1$. The latter is the image of a rate-$c$ walk in each direction on
		$\mathbb Z$ under the map $x\mapsto x+1$ for $x\ge0$ and
		$x\mapsto-x$ for $x<0$. Crossing from $0$ to $-1$ or back gives a null
		move in the image; the rate from site $1$ to site $2$ is exactly $c$.
		Starting at site $j\in\{1,2\}$, reaching $R+1$ requires a displacement
		of absolute value at least $R-j+1$ in the unfolded walk. The finite
		right boundary does not affect this stopped law.
		
		For the unfolded displacement $X_t$,
		$\exp(\theta X_t-2ct(\cosh\theta-1))$ is a positive martingale for any
		real $\theta$. The maximal inequality, applied to both signs, bounds
		$\Pr(\sup_{v\le T}|X_v|\ge r)$ by
		$2\exp[-\theta r+2cT(\cosh\theta-1)]$ for $\theta>0$. Optimizing gives
		$2e^{-I(r,T)}$. Using $\cosh\theta-1\le\theta^2$ for $0\le\theta\le1$
		and $\theta=\min\{r/(4cT),1\}$ proves the simpler bound stated above.
		A union bound over the deterministic sample times with $j=1$ proves
		the sampled result.
		
		For the continuous path, the initial sensor agrees, and every possible
		first discrepancy is immediately after a ring of edge $(1,2)$.
		At that time the post-exchange value is the pre-exchange value at site
		$2$. The backwards ancestor of this pre-exchange value depends only
		on the strict past of the ring. For a deterministic time $v$, its
		probability of crossing the truncation boundary before time zero is
		bounded by $2e^{-I(R-1,T)}$. The Poisson compensator formula (equivalently,
		inserting a ring at $v$ and using independence of the strict past)
		bounds the expected number of such bad rings by
		$2cT e^{-I(R-1,T)}$. This bounds the first-discrepancy probability.
		It is uniform in the starting pair with equal retained prefix, so it
		integrates over any fine initial law. The common-clock coupling proves
		the total variation estimate. When $R_*\ge N$ retain the full system;
		otherwise \eqref{eq:diffdimension} makes both terms of the elementary
		lower bound on $I$ at least $L_T$. The law on the binary prefix is encoded
		by all but one of its $2^{R_*}$ probabilities, a continuous affine
		encoding. This proves the dimension and order bounds, including when
		$T$ depends on $N$.
		
		For \eqref{eq:prefixlower} compare the empty state with one
		particle at $R+1$. Both have the same retained prefix law, hence the
		same prediction. Their actual sensor transcripts have total variation
		distance equal to the particle's hit probability by $T$. Before the
		hit, couple the particle with a free symmetric walk started at distance
		$R$ from the sensor, using common upward and downward rate-$c$ clocks.
		The finite particle suppresses upward moves at the remote reflecting
		endpoint, so it is never farther from the sensor than the free walk
		until the first hit. Its hit probability is therefore at least that
		of the free walk. Reflection of a free walk path after its first hit
		of $-R$, which preserves the symmetric jump law conditional on the
		number and times of jumps, gives
		$\Pr(\min_{v\le T}X_v\le-R)=\Pr(X_T\le-R)+\Pr(X_T\le-R-1)$.
		The two transcript distances to their common predicted law cannot both
		be less than half this separation. The Poisson central limit theorem
		gives the limit one of the sum of tails when $R=o(\sqrt{cT})$ and
		$cT\to\infty$. This proves the restricted lower bound.
	\end{proof}
	
	\begin{theorem}[Remote detection across time scales]
		\label{thm:remotehit}
		On the homogeneous path of $d+1$ sites compare the empty configuration
		with a single particle initially at the remote endpoint, observing the
		continuous opposite endpoint path. Let $p_d(T)$ be their transcript total
		variation distance. If $\tau_d$ is the first sensor hit by that particle,
		then $p_d(T)=\Pr(\tau_d\le T)$, and for $s\ge0$
		\begin{equation*}
			\Ex e^{-s\tau_d}=\frac{\cosh(\theta/2)}{\cosh((d+1/2)\theta)},
			\qquad \cosh\theta=1+s/(2c),\qquad
			\Ex\tau_d=\frac{d(d+1)}{2c}.
		\end{equation*}
		For $M$ independent complete sensor repetitions, the exact minimax
		expected absolute error for estimating the model indicator (estimates
		in $[0,1]$) is
		\begin{equation}\label{eq:exactrisk}
			\mathcal E_M=\frac{(1-p_d(T))^M}{1+(1-p_d(T))^M}.
		\end{equation}
		Thus for $0<p_d(T)<1$ the minimum number of repetitions for error at
		most $1/4$ is $\lceil\log 3/[-\log(1-p_d(T))]\rceil$.
		
		As $d\to\infty$, $c\tau_d/d^2$ converges in law to the first exit time
		of a Brownian motion of generator $\partial_x^2$ from $(-1,1)$ started
		at zero. Consequently if $cT_d/d^2\to t\in(0,\infty)$, $p_d(T_d)$
		converges to a number strictly between zero and one. In the regime
		\[
		cT_d\to\infty,\qquad d/\sqrt{cT_d}\to\infty,
		\qquad d/(cT_d)\to0,
		\]
		the sharper asymptotics are
		\begin{equation}\label{eq:moderatedetection}
			\log p_d(T_d)\sim-\frac{d^2}{4cT_d},\qquad
			\log M_{1/4}\sim\frac{d^2}{4cT_d}.
		\end{equation}
		In particular this gives a sharp logarithmic detection and repetition
		scale between linear and diffusive observation horizons. The comparison
		is between these two prescribed initial models, not reconstruction of
		arbitrary many-particle configurations. The very short-time regime of
		Corollary~\ref{cor:distance} remains a separate bound.
	\end{theorem}
	\begin{proof}
		The empty path is deterministically all zero, while any sensor hit by
		the particle is observed (its holding time is positive almost surely).
		This gives the stated total variation. Use coordinates $0,\ldots,d$
		with absorbing sensor $0$. The Laplace transform $u_j$ solves
		$c(u_{j-1}+u_{j+1}-2u_j)=s u_j$ in the interior, with $u_0=1$ and
		$c(u_{d-1}-u_d)=s u_d$. Equivalently the ghost value is $u_{d+1}=u_d$.
		The solution for $s>0$ is
		$u_j=\cosh((d+1/2-j)\theta)/\cosh((d+1/2)\theta)$.
		This proves the transform at $d$ and extends to $s=0$ by continuity.
		The mean follows by differentiating at zero, or by solving the same
		second-difference equation with right side $-1/c$ for the mean. For
		$M$ independent repetitions the only ambiguous transcript is all
		zero, of probability one under the empty model and $a=(1-p_d(T))^M$
		under the particle model. Any estimate can be replaced by one on
		nonzero transcripts and a constant $v\in[0,1]$ on the common transcript
		without increasing either risk. The risks are $v$ and $a(1-v)$;
		equalizing gives \eqref{eq:exactrisk}. Randomization does not
		improve this absolute-loss value by convexity. The sample count follows
		by solving $a\le1/3$.
		
		At $s=\lambda c/d^2$, $d\theta\to\sqrt\lambda$, so the transforms tend
		to $1/\cosh\sqrt\lambda$. The same transform for the exit time of the
		stated Brownian motion follows by solving $u''=\lambda u$ with
		$u(\pm1)=1$ and evaluating at zero. Uniqueness and the continuity
		theorem for Laplace transforms give weak convergence. This exit time
		is finite, has no atoms at positive times, and has positive probability
		both of exiting by any $t>0$ and of staying inside through $t$ (by the
		Gaussian transition and the usual Brownian interval survival property).
		The conclusion for the time-scaled probabilities follows.
		
		For the moderate regime unfold the walk at the remote endpoint as in
		Theorem~\ref{thm:diffusivelocal}. Started at zero, the unfolded
		walk hits $d$ or $-d-1$ at the sensor hit. Hence
		\[
		\Pr(X_{T_d}\ge d)\le p_d(T_d)\le2e^{-I(d,T_d)}.
		\]
		Put $u=cT_d$. Since $d/u\to0$, expansion of the exact expression
		\eqref{eq:ratefn} gives $I(d,T_d)\sim d^2/(4u)\to\infty$.
		For a lower bound exponentially tilt the endpoint law by
		$\exp(\theta X_{T_d}-2u(\cosh\theta-1))$, where
		$\theta=\operatorname{arsinh}((d+4\sqrt u)/(2u))$.
		Under this probability measure the two independent Poisson counts
		have means $ue^\theta$ and $ue^{-\theta}$; the displacement has mean
		$d+4\sqrt u$ and variance $2u\cosh\theta\sim2u$. Chebyshev's inequality
		gives tilted probability at least $1/2$ to the interval
		$[d,d+8\sqrt u]$ for all sufficiently large $d$. Undoing the tilt gives
		\[
		\Pr(X_{T_d}\ge d)\ge\tfrac12
		\exp[-\theta(d+8\sqrt u)+2u(\cosh\theta-1)].
		\]
		Here $\theta\sim d/(2u)$, $\sqrt u/d\to0$ and $d/u\to0$. The logarithm
		of the lower bound is $-d^2/(4u)(1+o(1))$. Combining upper and lower
		bounds proves the first asymptotic in \eqref{eq:moderatedetection}.
		The exact sample formula and $p_d(T_d)\to0$ give the second. These
		arguments do not exchange a fixed-size Taylor expansion with a growing
		observation horizon.
	\end{proof}
	
	\begin{proposition}[Placement of diffusion sensors]
		\label{prop:cover}
		On an $N$-site homogeneous path let $S$ be $k$ labelled passive sensors,
		$1\le k\le N$. Write $R=\max_i\operatorname{dist}(i,S)$ and $\tau_S$
		for the first sensor hit of a single particle. If $R>0$, then
		\[
		\max_i\Ex_i\tau_S\le\frac{R(R+1)}{2c},\qquad
		\min_i\Pr_i(\tau_S\le R(R+1)/c)\ge\tfrac12.
		\]
		For some starting site (any farthest site), at every $T>0$,
		$\Pr_i(\tau_S\le T)\le\min\{1,2e^{-I(R,T)}\}$.
		In particular a uniform probability of detection bounded away from zero
		requires a horizon of order at least $R^2/c$ along sequences with
		$R\to\infty$, and a horizon of that order suffices for probability at
		least $1/2$. With $k$ sensors the optimal covering radius is
		\begin{equation*}
			R_{N,k}=\left\lceil\frac{N-k}{2k}\right\rceil.
		\end{equation*}
		Thus optimal covering achieves the diffusive worst-start detection
		scale up to constants when $R_{N,k}\to\infty$. When $R=0$ all sites are
		observed at time zero. The exact optimum here concerns covering radius. The hitting-time
		guarantees determine the scale up to constants and leave exact
		finite-time optimization open.
	\end{proposition}
	\begin{proof}
		In a gap between successive sensors at distance $g$, the mean first
		hit from distance $j$ from the first sensor is $j(g-j)/(2c)$, by the
		absorbing second-difference equation. Since $g\le2R+1$, its maximum on
		the integer gap is at most $R(R+1)/(2c)$. In a terminal unsensed interval
		of length $l\le R$, the reflecting-endpoint formula of
		Theorem~\ref{thm:remotehit} bounds the mean by $l(l+1)/(2c)$.
		Markov's inequality gives the uniform probability bound. At a farthest
		site the walk must move at least $R$ before any hit. In an interior
		gap it is a stopped unrestricted symmetric walk; in a terminal gap
		use reflection at the physical endpoint and the unfolding already
		proved. In both cases the maximal inequality bounds the hit probability
		by $2e^{-I(R,T)}$. If $cT/R^2\to0$ and $R\to\infty$, the elementary
		lower bound on $I$ tends to infinity. More quantitatively, choosing a
		sufficiently small fixed multiple of $R^2/c$ gives hit probability
		less than any declared positive threshold for sufficiently large $R$.
		The cardinality of a radius-$R$ ball is at most $2R+1$, so covering
		requires $k(2R+1)\ge N$. Conversely partition the path into $k$ nonempty
		consecutive intervals of length at most $2R_{N,k}+1$ and place one
		sensor at an integer midpoint of each. Every site lies within distance
		$R_{N,k}$ of a sensor. This proves the exact geometric optimum and the
		claimed time-scale conclusion. Exact zero-forcing observation may use
		a different criterion; a single endpoint already suffices on the path
		for unlimited ideal experiment probabilities.
	\end{proof}
	
	\subsection{Observation time and loss of information in an assembly}
	\label{sec:growinginfo}
	The next scheduled system transmits information linearly in the number of
	rounds. Its lower bound allows continuous nonlinear encoders on the entire
	simplex.
	
	\begin{theorem}[Prediction complexity on a scheduled path]
		\label{thm:scheduled}
		On $N\ge2$ binary path units, declare a deterministic common schedule
		of two local exchange layers per round: first exchange simultaneously
		on $(1,2),(3,4),\ldots$, then on $(2,3),(4,5),\ldots$, omitting any
		incomplete pair. Each layer consists of disjoint native pair carriers;
		no hidden state determines the schedule. Retain only the left endpoint
		bit at time zero and at the end of each of $J$ rounds. Let
		$l=\min\{N,J+1\}$. The exact finite-horizon transcript probability
		span has dimension $2^l$. The transcript from an arbitrary initial
		probability law can be encoded with $2^l-1$ real affine coordinates.
		For any uniform error tolerance $0\le\eta<1/2$ in transcript total
		variation, even an arbitrary continuous encoder into a Euclidean space,
		followed by any probability-law decoder, requires at least $2^l-1$
		coordinates. Thus the exact and approximate continuous encoding
		requirements coincide in this contract. Neither the schedules nor their
		observations reveal the microscopic pair identities as event outcomes.
		The construction uses a discrete exchange schedule. Independent Poisson
		exchange clocks give a different temporal law.
	\end{theorem}
	\begin{proof}
		The composition of the two exchange layers is a permutation of sites.
		An initially odd site moves two steps to the right until the right
		endpoint is reached; thereafter the even sites move two steps to the
		left, with the endpoint transitions joining the two sequences. More
		explicitly, its cycle starting at $1$ consists of the odd sites in
		increasing order followed by the even sites in decreasing order.
		This also holds for $N=2$. The endpoint's successive ancestors under
		the repeated permutation are therefore distinct for the first $N$
		observations, and thereafter repeat with period $N$. The finite sensor
		transcript is in bijection with the bit string of these $l$ distinct
		initial sites. All $m=2^l$ strings are attainable, and their indicator
		functions are precisely the nonzero terminal word probabilities for
		this deterministic experiment. Shorter-word functions are sums of
		these indicators. Hence the span dimension is $m$, and the law of
		this string has $m-1$ free probability coordinates. The projection to
		these probabilities is the claimed exact encoder.
		
		For the lower bound, for each of the $m$ strings select one initial
		configuration giving that transcript. Restrict the initial-law
		simplex to mixtures of these representatives; the resulting transcript
		map is the identity on the $m$ probability weights. For a continuous
		encoder $e$ into $\mathbb R^r$ with $r\le m-2$, let $u$ run over the unit
		sphere of the $(m-1)$-dimensional space $\{\sum_i u_i=0\}$. The map
		$\mu(u)=u_+/\sum_i(u_i)_+$ is continuous on this sphere; $\mu(u)$ and
		$\mu(-u)$ are probability laws of disjoint support. By Borsuk--Ulam
		(as used in Theorem~\ref{thm:spectral}), the continuous map
		$u\mapsto e(\mu(u))$ identifies some antipodal pair. The decoded
		transcript law is then the same for these two initial mixtures. Their
		actual transcript laws have total variation distance one, so by the
		triangle inequality at least one decoded error is at least $1/2$.
		This contradicts the required tolerance. The argument includes $m=2$
		by the zero-dimensional sphere, and uses no regularity of the decoder.
		The lower bound concerns arbitrary initial laws; encoding individual
		point states alone is not subject to this continuous-simplex obstruction.
		For $J<N$ the dimension grows exponentially in the number of rounds
		until it reaches the full microscopic value. A short local interaction
		range alone cannot guarantee a uniform-in-horizon prediction dimension.
	\end{proof}
	
	\begin{theorem}[Compression on growing horizons]
		\label{thm:growing}
		\textup{(i)}~Use the fixed potential scaffold, uniformly bounded local geometry,
		finite alphabets, common proposal clocks and local rules of
		Theorems~\ref{thm:localtranscript} and~\ref{thm:empiricalcontrol}.
		In particular the proposal and geometry bounds are uniform in time;
		only the horizon and number of common action rounds may now grow.
		The graphical constants $C,a,\ell,R_0$ can be taken independent of
		$N,T,J$ and policy, and for
		$m_R=\max\{0,\lfloor(R-R_0)/\ell\rfloor\}$ the graphical tail satisfies
		\begin{equation}\label{eq:exptail}
			\varepsilon_R(T)\le\min\{1,C\exp(e aT-m_R)\}.
		\end{equation}
		Thus for a fixed bounded sensor collection and any target tolerance
		$0<\eta<1$, a sufficient truncation radius for total variation of its
		complete local transcript is obtained by requiring
		$m_R\ge eaT+\log(C/\eta)$ (or using the full system). Here $C$ can be
		increased to at least one. The encoding dimension remains at most
		$|X_{B_R}|-1$ at that radius. The required radius and hence the bound can depend on the growing horizon $T$.
		
		\noindent\textup{(ii)}~For empirical prediction retain $q$ fixed local readout coordinates in $[0,1]$
		and the initial rooted-pattern histogram $h_{N,R}$. As in the earlier empirical
		theorem, use $J$ common action rounds from a fixed finite menu $A$ and $J+1$
		prescribed output times in $[0,T]$.
		All fine action words and their local truncations can be coupled so that
		\begin{equation}\label{eq:growingerror}
			\begin{split}
				&\Ex\max_{w\in A^J,\,0\le j\le J}
				\|Y_N^w(t_j)-\Psi^w_{R,j}(h_{N,R})\|_\infty\\
				&\hspace{12mm}\le \varepsilon_R(T)+
				\sqrt{\frac{B_R'\log(2q(J+1)|A|^J)}{2N}}.
			\end{split}
		\end{equation}
		One may enlarge the constants in the first term for the fixed readout
		family and support radii. The overlap bound $B_R'$ includes the root
		itself. It can be bounded by a constant times an exponential in $R$
		on bounded-degree graphs, and by $C'(1+R)$ on paths with bounded local
		range. The estimate is conditional on the entire actual initial
		configuration and scaffold, hence uniform over their distributions.
		As before, the left side also bounds the actual selected-word error
		under common nonanticipating policies. Suppose the rewards are bounded and uniformly $L_*$-Lipschitz in these sampled
		outputs. Using $h_{N,R}$, maximize the predicted reward over open-loop words.
		The expected regret is at most twice $L_*$ times the right side, compared with
		all admitted nonanticipating common-action policies, including those with full
		fine observations.
		
		\noindent\textup{(iii)}~For example, on uniformly bounded-degree graphs one may take
		$T_N=o(\log N)$, $J_N\le N^{1-\alpha}$ for fixed $0<\alpha<1$, and choose
		$R_N=O(1+T_N+\log\log(N+3))$ with $\varepsilon_{R_N}(T_N)\to0$;
		then both errors in \eqref{eq:growingerror} vanish. On paths the
		same radius choice works whenever
		\[
		(1+T_N+\log\log(N+3))(1+J_N)=o(N).
		\]
		The number of histogram coordinates can grow with $R_N$. The result
		controls sampled empirical outputs, not total variation of a global
		population transcript or arbitrary discontinuous payoff values.
	\end{theorem}
	\begin{proof}
		\textit{(i)}~The constants in the graphical chain count arise from the maximum
		number of predecessor anchors, the uniform proposal rates, the local
		step radius and the fixed readout supports, not from $T$ or the action
		word. A dominating chain of $j$ proposals can be counted using the
		ordered Poisson factorial moment $T^j/j!$ (including repeated anchors
		at distinct times). The construction in the proof of
		Theorem~\ref{thm:localtranscript} therefore gives its tail for every
		finite $T$ with the same constants. In particular
		$\sum_{j\ge m}(aT)^j/j!\le e^{-m}\sum_{j\ge0}(eaT)^j/j!$,
		which gives \eqref{eq:exptail} and the stated radius choice.
		
		\noindent\textit{(ii)}~Condition on the scaffold and fine initial state. Use a common
		family of dominating proposals for all action words and for their
		root truncations. For each root declare a bad event if there exists a
		time-ordered chain of potential proposals, with enough predecessor steps
		to reach its boundary from one of the readout supports at some time
		through $T$. In this definition ignore the particular action and
		random update mark: the union of their possible read/write sets can
		be used, with still bounded local range. This event includes every
		possible discrepancy between its truncated and fine readouts, for any
		word and any output time; the backward first-discrepancy argument does
		not depend on the word. The same ordered-chain bound controls the
		probability of this event by $\varepsilon_R(T)$, with a fixed enlargement
		of constants if needed. There is no union cost in the number of action
		words or sampled times for this event. On any coupled realization the
		maximum average truncation discrepancy is bounded by the fraction of
		bad roots. Its conditional expectation is at most $\varepsilon_R(T)$.
		
		It remains to compare truncated empirical outputs with their conditional
		means, which are exactly the linear prediction tables of
		Theorem~\ref{thm:empiricalcontrol}. Fix one word, time and coordinate,
		and write the truncated root variables as $Z_i\in[0,1]$. Their dependency
		graph joins roots with overlapping innovation neighborhoods, and can be
		greedily colored with at most $B_R'$ colors. Variables within each color
		are independent under the stated conditioning. For the centered average
		$W=N^{-1}\sum_i(Z_i-\Ex Z_i)$, H\"older's inequality across the color
		classes, followed by the bounded-variable exponential moment bound
		$\Ex e^{t(Z-\Ex Z)}\le e^{t^2/8}$ for $Z\in[0,1]$, gives
		\[
		\Ex e^{tW}\le\exp(t^2 B_R'/(8N)).
		\]
		Indeed, in each color apply the independent moment bounds at parameter
		$B_R't/N$ and then take the $1/B_R'$ power (empty colors are allowed).
		The bounded-variable bound follows by bounding the second derivative
		of the log moment-generating function by $1/4$ under the tilted law,
		and integrating twice from zero. It applies to both signs. For
		$L=q(J+1)|A|^J$ such averages, the maximum of their absolute values has
		expected value at most $\log(2L)/t+tB_R'/(8N)$ for every $t>0$,
		by the exponential bound and Jensen's inequality for the logarithm.
		Optimizing in $t$ gives the square-root term of
		\eqref{eq:growingerror}. Add the bad-root fraction estimate and
		integrate over the initial data to obtain the assertion.
		
		A selected common action path coincides with the fine trajectory for
		its actual word on the common innovations. Taking a maximum over
		words therefore suffices even if the selected word is random and
		chosen by feedback. For the reward, compare every fine word to its
		predicted value by the uniform maximum error, as in
		Theorem~\ref{thm:empiricalcontrol}; subtract the bounds for a
		maximizing predicted word and an arbitrary policy. This gives the
		regret estimate without claiming feedback continuity. The dependency
		neighborhood size is bounded by the number of roots at distance at
		most $2R$ plus fixed enlargements, giving the stated geometric bounds.
		\par
		\noindent\textit{(iii)}~Choose $m_{R_N}\ge eaT_N+\log C+\log\log(N+3)$ so that the first term
		tends to zero. For $T_N=o(\log N)$, the radius is $o(\log N)$ and
		$B_{R_N}'=N^{o(1)}$, whereas $\log(2L)=O(1+J_N)$ for the fixed menu
		and $q$. On paths use $B_{R_N}'=O(1+R_N)$ instead. These estimates prove
		the two growing-horizon examples. The proof requires a fixed common
		local proposal domination, and does not allow the number of possible
		local actions per unit to increase without corresponding new bounds.
	\end{proof}
	
	\Needspace{4\baselineskip}
	\begin{proposition}[Information loss across separators]
		\label{prop:forgetting}
		Two distinct mechanisms can limit observable information. First, in a
		finite local graphical system split off a region containing the retained
		sensors. Suppose proposals whose write sets can affect that region and
		whose read/write region is not contained in it have total dominating
		Poisson rate $\Lambda_\partial$. Suppress all such cross-boundary
		proposals and keep the projected initial law. The full and restricted
		sensor transcript laws on $[0,T]$ differ in total variation by at most
		$1-e^{-\Lambda_\partial T}$. This holds also under common retained-history
		policies with the same dominating clocks. It is a bound from the rate
		bottleneck of the separator, regardless of its size or interior dynamics.
		
		Second, suppose every coordinate of a finite product-state graphical
		system is additionally refreshed at rate $\gamma>0$ to a fresh state
		from a fixed law on its alphabet, independent of the old state. These
		refreshes must be admitted. Other proposal clocks of rates $r_e$ have
		fixed dominating read sets $R_e$ and write sets $W_e$; include old
		written values in $R_e$ if needed by the update or rejection rule.
		Let $B_{ij}=\sum_{e:i\in W_e,\,j\in R_e}r_e$ and assume
		$\sup_i\sum_j B_{ij}\le a<\gamma$, uniformly in population size. Use the
		passive system or a common deterministic time-dependent action
		schedule with these same bounds. For any two initial laws, the total
		variation distance between the continuous state transcripts of a
		fixed sensor set $S$ on the future interval $[t,\infty)$ is bounded by
		\begin{equation}\label{eq:futureforget}
			\min\{1,|S|(1+a/(\gamma-a))e^{-(\gamma-a)t}\}.
		\end{equation}
		In particular a prediction of these future transcripts using a fixed
		admitted reference initial law, without encoding the actual initial
		law, has this uniform error. This is loss of initial-state information
		from late observations, not forgetting of a previously retained prefix
		or a comparison of policies carrying different earlier histories.
	\end{proposition}
	\begin{proof}
		Until the first dominating cross-boundary proposal, use common
		innovations on the retained region, with the initial projected states
		identical. Retained-history actions agree before any sensor discrepancy.
		The fine region and its restricted copy remain identical up to that
		proposal. The probability of at least one such ring by $T$ is exactly
		$1-e^{-\Lambda_\partial T}$ for the dominating independent clocks,
		which bounds the discrepancy. Local proposals are assumed to be
		admitted on all fine completions of their read states as in the
		truncation theorem; thus their projected updates are well-defined.
		
		For the second claim couple both fine processes with common clocks and
		random marks, using the same refreshed value at every refresh. Let
		$p_i(t)$ be the probability that their states disagree at coordinate
		$i$. A refresh erases disagreement there, and a different output of a
		common other proposal requires at least one differing input in its
		read set. Discarding all other decreases gives the differential
		inequality $p_i'\le-\gamma p_i+\sum_j B_{ij}p_j$ almost everywhere.
		The finite-state comparison inequality (or the upper derivative of the
		maximum) gives $\max_i p_i(t)\le e^{-(\gamma-a)t}$ since initially
		$p_i(0)\le1$. It holds for arbitrary jointly sampled initial states or
		laws. The probability of a discrepancy at a sensor at time $t$ is at
		most $|S|e^{-(\gamma-a)t}$. If the sensor transcripts first differ later,
		a non-refresh proposal writing some sensor must have a different input
		in the coupled pre-proposal states. Its expected count for $v\ge t$
		is bounded by
		\[
		\int_t^\infty\sum_{i\in S}\sum_j B_{ij}p_j(v)\,dv
		\le |S|\frac{a}{\gamma-a}e^{-(\gamma-a)t}.
		\]
		This uses the Poisson compensator and overcounts events writing
		multiple sensors, which is harmless. A union bound and the coupling
		inequality give \eqref{eq:futureforget} on the infinite-horizon
		sensor path space. Common refreshes cannot initiate a discrepancy.
		The same argument proves the bound on every finite subinterval.
		No uniform mixing of the complete population is needed; a union over
		all sensors would in general introduce a growing factor. Retained
		transition marks not determined by the sensor state paths would require
		additional read and write discrepancy tests.
	\end{proof}
	
	Equation~\eqref{eq:growingerror} gives no dimension lower bound for
	arbitrary encoders. Forgetting applies only to late observations. Recorded
	histories can still distinguish initial states.
	
	\Needspace{14\baselineskip}
	
	\section{Experiment design and inference in packaging systems}\label{sec:inference}
	The rates that can be inferred depend on which package states can occur
	together (CD1), which transitions the channels permit (CD2) and which
	preparations are available (CD5). Even exact aggregate rates can leave
	local rates undetermined.
	
	\subsection{Estimating rates from finite samples}
	\label{sec:rateexperiments}
	The ideal queries of Propositions~\ref{prop:library}
	and~\ref{prop:probes} use derivatives. We estimate rates under three
	readouts, initially assuming conditionally independent fresh preparations.
	
	\begin{theorem}[Three local rate experiments]
		\label{thm:rateoracle}
		Consider a finite admitted binary target system, prepared with target
		$v$ at zero, and a time-homogeneous graphical realization by independent
		Poisson proposal clocks of known constant rates with fixed dominating
		read and write sets. Rejected proposals may do nothing. Let $B$ contain
		$v$ and every read coordinate of every proposal writing $v$, including
		any inputs used to decide admission or rejection. Let $A>0$ bound the sum of rates of proposals writing $v$. Let $H\ge A$ be the
		known positive sum of rates of all proposals writing any coordinate in $B$.
		Additional null clocks may be used to make the bounds exact sums for this set. Assume that the inputs in $B$ determine the target drift
		$f=\eta_v\mapsto Lf$; this follows from the specified read sets.
		Write $R(T)=Lf(x^T)$ for the instantaneous activation rate at the
		prepared state $x^T$ with the chosen helper set $T$ active. In particular
		$0\le R(T)\le A$. For $0<\eta\le H$, the following experiments estimate
		$R(T)$ to absolute error at most $\eta$ with failure probability at most
		$\delta/Q$ for any $0<\delta<1$ and integer $Q\ge1$.
		
		\emph{(i) Endpoint-only readout.} Observe only $f(X_h)$, with
		\begin{equation}\label{eq:endtime}
			h=\min\{H^{-1},\eta/(2AH)\},\qquad
			n_{\rm end}=\left\lceil
			\frac{8A+4\eta/3}{h\eta^2}\log\frac{2Q}{\delta}
			\right\rceil .
		\end{equation}
		The sample mean divided by $h$ is the rate estimate from
		$n_{\rm end}$ independent preparations.
		
		\emph{(ii) First relevant proposal.} If the first ring of the clocks
		writing $B$ (including null or rejected rings) is observable, stop at
		that ring and record whether the target becomes active. Its indicator
		$Y$ is Bernoulli of mean $R(T)/H$. The estimate is $H\overline Y$, using
		\begin{equation}\label{eq:proposalbudget}
			n_{\rm prop}=\left\lceil\frac{H^2}{2\eta^2}
			\log\frac{2Q}{\delta}\right\rceil .
		\end{equation}
		The waiting time is exponential of rate $H$, independent of the
		indicator, and its mean is $H^{-1}$.
		
		\emph{(iii) First local change with a deadline.} Suppose only the actual
		state paths on $B$ can be monitored, not null proposal times. Set
		$h=H^{-1}$ and let $D$ be the smaller of $h$ and the first actual change
		of any coordinate in $B$. Let $Y$ indicate target activation at the
		stopping event. With $a_0=1-e^{-1}$, use
		\begin{equation}\label{eq:exposurebudget}
			\widehat R(T)=\frac{\sum_iY_i}{\sum_i D_i},\qquad
			n_{\rm exp}=\left\lceil\frac{8H^2}{a_0^2\eta^2}
			\log\frac{3Q}{\delta}\right\rceil .
		\end{equation}
		This is an exposure-based estimate, not in general an unbiased ratio.
		It requires no observation of rejected proposals or changes outside
		$B$. All its trials have duration at most $H^{-1}$.
		
		The estimates can be used at up to $Q$ adaptively chosen preparations
		with simultaneous success probability at least $1-\delta$, provided
		that the trial count and rate bounds are fixed before each batch and
		that the number of batches is capped at $Q$. If $A,H$ have uniform
		bounds for a local population family, the sample bounds do not contain
		its total microscopic update rate or state-space cardinality.
	\end{theorem}
	\begin{proof}
		Write $g=Lf$. Since the target is binary, $\|g\|_\infty\le A$.
		The function $g$ depends only on $B$; hence $\|Lg\|_\infty\le2AH$.
		The finite-state semigroup expansion with integral remainder gives
		\[
		\left|h^{-1}\Ex_{x^T} f(X_h)-R(T)\right|\le AHh.
		\]
		Indeed $f(x^T)=0$ and $P_hf=f+hLf+\int_0^h(h-u)P_uL^2f\,du$.
		Also $p_h=\Prob_{x^T}(f(X_h)=1)\le Ah$, by counting target-writing
		proposals. The variance of the endpoint indicator is at most $Ah$.
		The Bernstein bound~\cite[Chapter~2]{Boucheron2013} for the average of $n$ independent
		Bernoulli variables therefore gives
		\[
		\Prob\{|\overline f-p_h|>h\eta/2\}
		\le 2\exp\left(-\frac{nh\eta^2}{8A+4\eta/3}\right).
		\]
		Together with the bias estimate this proves (i).
		
		For (ii), until the first ring of the clocks writing $B$, the entire
		read tuple of the target drift remains fixed. All other clocks may
		ring, but cannot change this tuple. The first relevant ring has the
		known mixture of proposal types with weights equal to their rates
		divided by $H$, independent of its waiting time. From the prepared
		state, the probability of target activation at that ring is exactly
		$R(T)/H$. Independent resets yield independent Bernoulli trials.
		Hoeffding's bounded-variable estimate~\cite{Hoeffding1963} proves
		\eqref{eq:proposalbudget}. The readout must include the first
		relevant ring even when no state change occurs; this does not follow
		from an unmarked state trajectory. If a deterministic time budget
		is imposed, the sum of $n$ such independent waiting times has mean
		$n/H$ and its exponential moment at $H/2$ is $2^n$. A union bound
		or the exponential Markov inequality can therefore control the time
		budget separately from the number of preparations.
		
		For (iii), prior to $D$ the target is zero and the whole tuple on
		$B$ is unchanged. The target-activation counting process stopped
		at $D$ has at most one event, and its compensator up to $D$ is
		$R(T)D$. This follows by integrating the predictable activation
		intensity on the stochastic interval ending at the stopping time;
		the event at the stopping time itself is included in $Y$.
		It follows that
		\begin{equation*}
			\Ex Y=R(T)\Ex D.
		\end{equation*}
		This identity does not require the rate of the first other local
		state change to be constant. Since absence of every $B$-writing
		proposal up to time $t$ implies absence of a change, $\Prob(D>t)\ge
		e^{-Ht}$ for $0\le t<h$. Thus $\Ex D\ge a_0/H$. Almost surely
		$0\le HD\le1$ and $-1\le Y-R(T)D\le1$. Hoeffding gives
		\[
		\begin{split}
			\Prob(\overline D<a_0/(2H))&\le e^{-na_0^2/2},\\
			\Prob(|\overline Y-R(T)\overline D|>a_0\eta/(2H))
			&\le2e^{-na_0^2\eta^2/(8H^2)}.
		\end{split}
		\]
		On the complement of these two events the ratio error is at most
		$\eta$. The denominator is positive almost surely for positive
		holding times, and can be given any convention on a null event.
		The proposed budget suffices since $\eta\le H$.
		
		Finally, condition on the retained history before each batch. Its
		chosen preparation is now fixed and its fresh experiments obey the
		same conditional error bound. Summing the conditional probabilities
		of failure for at most $Q$ batches gives the simultaneous guarantee.
		For an algorithm which might overrun on bad measurements, enforce a
		hard cap and declare failure at the cap. If bounds $A,H$ can be
		chosen uniformly (in particular for uniformly bounded local proposal
		neighborhoods), none of the preceding estimates uses the overall
		population rate. The guarantee concerns local statistical error under the specified
		preparations. Their availability and total reset cost must be assessed
		separately.
	\end{proof}
	
	\begin{corollary}[Recovery of nonnegative supports]
		\label{cor:positive}
		Assume the unknown nonnegative monomial library of
		Proposition~\ref{prop:library}, with $M$ helpers, maximal arity $k$,
		at most $s$ positive coefficients and known minimum positive weight
		$w_*>0$. Assume also the local preparation and observation hypotheses
		of one of the three experiments in Theorem~\ref{thm:rateoracle}.
		Let
		\[
		Q=1+s(3+2k\lceil\log_2 M\rceil+2^k),\qquad
		\eta=\frac{w_*}{4(1+s2^k)}.
		\]
		When $s\ge1$ and $w_*\le A$ (otherwise the positive-support hypothesis
		is vacuous), with probability at least $1-\delta$ the capped adaptive
		procedure recovers exactly the aggregated nonzero support family and
		all its weights to maximum error $2^k\eta$. It uses at most
		$Qn_{\rm end}$, $Qn_{\rm prop}$ or $Qn_{\rm exp}$ fresh trajectories,
		respectively. The endpoint and first-change versions use total
		observed physical times at most $Qn_{\rm end}h$ and $Qn_{\rm exp}/H$,
		respectively, apart from resets. The first-proposal version uses
		expected observed time at most $Qn_{\rm prop}/H$.
		For fixed positive $A,H,s,k$ and $w_*\downarrow0$, the endpoint
		trial budget per query is of order $\eta^{-3}\log(Q/\delta)$,
		whereas the other two trial budgets are of order
		$\eta^{-2}\log(Q/\delta)$. These are sufficient budgets, not universal
		lower bounds for arbitrary trajectory readouts.
	\end{corollary}
	\begin{proof}
		On the simultaneous success event in Theorem~\ref{thm:rateoracle}
		all queries of the capped algorithm are within $\eta$ of their true
		rate. In particular $(1+s2^k)\eta=w_*/4<w_*/2$. The bounded-error
		proof of Proposition~\ref{prop:library} gives the stated support
		and weight conclusions and ensures that the cap does not prevent
		success. If a smaller coefficient error is required, decrease $\eta$
		accordingly. The number and duration bounds are the sums of the batch
		budgets. Conditional on the past, each fresh first-proposal experiment
		has mean duration $1/H$, so the expected total duration is bounded by
		the same capped count times this mean. Resetting a prepared fine state
		has not been included as observed physical time. The small-error
		orders follow by substitution into \eqref{eq:endtime},
		\eqref{eq:proposalbudget}, and \eqref{eq:exposurebudget}.
	\end{proof}
	
	\subsection{Signed interactions and statistical lower bounds}
	\label{sec:signedrecovery}
	Signed coefficients can cancel in support tests. We instead correlate
	randomized labelled preparations with observed activations. Only the
	aggregate is a nonnegative rate. Its realization by nonnegative marked
	channels requires additional data.
	
	\begin{theorem}[Signed recovery from random preparations]
		\label{thm:signed}
		Let the unknown activation polynomial on $M$ binary helpers be
		\[
		R(\eta)=\sum_{|S|\le k}\alpha_S\prod_{i\in S}\eta_i,
		\qquad 0\le R(\eta)\le A\le H,
		\]
		where $0\le k\le M$, at most $s\ge1$ real coefficients are nonzero
		(including the constant if unknown), and every nonzero coefficient
		has magnitude at least $w_*>0$. Let
		\[
		D_k=\sum_{j=0}^k\binom Mj,\qquad
		r=\min\{D_k,s2^k\},\qquad 0<\xi<\frac{w_*}{2^{k+2}r}.
		\]
		The rate bounds and the local readout contracts of
		Theorem~\ref{thm:rateoracle} are assumed uniformly over all
		labelled preparations. Prepare independently uniform signs
		$x_i=2\eta_i-1$. For each trial, let $Z=HY$ in the first-proposal
		experiment, or $Z=f(X_h)/h$ in the endpoint experiment. Define
		\begin{equation*}
			\widehat b_U=n^{-1}\sum_{i=1}^n Z_i\chi_U(x^{(i)}),\qquad
			\chi_U(x)=\prod_{j\in U}x_j,\quad |U|\le k.
		\end{equation*}
		With the first-proposal readout it suffices to take
		\begin{equation*}
			n\ge\left\lceil\frac{2H^2}{\xi^2}\log\frac{2D_k}{\delta}\right\rceil .
		\end{equation*}
		With the endpoint readout, it suffices to take
		\begin{equation*}
			\begin{split}
				h&=\min\{H^{-1},\xi/(2AH)\},\\
				n&\ge\left\lceil\frac{8A+8\xi/3}{h\xi^2}
				\log\frac{2D_k}{\delta}\right\rceil .
			\end{split}
		\end{equation*}
		With probability at least $1-\delta$, the following single-batch
		procedure recovers all the original monomial supports and estimates
		all nonzero coefficients with error at most $2^{k+1}r\xi$:
		set $\widetilde b_U=\widehat b_U$ if $|\widehat b_U|>\xi$, and zero
		otherwise, and form
		\begin{equation}\label{eq:signedinverse}
			\widetilde\alpha_S=2^{|S|}\sum_{U\supseteq S,\,|U|\le k}
			(-1)^{|U|-|S|}\widetilde b_U.
		\end{equation}
		Report the sets for which $|\widetilde\alpha_S|>w_*/2$.
		For fixed $s,k,w_*,A,H$, taking $\xi=w_*/(2^{k+3}r)$ makes both
		sufficient trajectory counts $O(\log(2D_k/\delta))$, since
		$r\le s2^k$. The procedure may evaluate all $D_k$ parity correlations. Its computational
		cost can therefore involve the full list. A known polynomial baseline can be subtracted from the
		parity estimates before thresholding, with $s$ referring to the
		unknown part. Recovery concerns the aggregate polynomial, not a
		nonidentifiable decomposition into distinct marked channels.
	\end{theorem}
	\begin{proof}
		Use the orthonormality of the parity basis for independent uniform
		signs~\cite{ODonnell2014}. Since $\eta_i=(1+x_i)/2$,
		\[
		R((1+x)/2)=\sum_{|U|\le k}b_U\chi_U(x),\qquad
		b_U=\sum_{S\supseteq U}2^{-|S|}\alpha_S.
		\]
		Every nonzero original coefficient produces at most $2^k$ parity
		coefficients. Thus the parity support has size at most $r$, although
		its signs or small coefficients need not reflect those of the original
		polynomial. For first proposals $\Ex(Z\mid x)=R((1+x)/2)$, so
		$\Ex(Z\chi_U)=b_U$. The summands lie in $[-H,H]$. Hoeffding and a
		union bound over the $D_k$ coordinates prove
		$\max_U|\widehat b_U-b_U|\le\xi$ with the indicated probability.
		
		For endpoints the conditional rate bias is bounded by $AHh$ from
		Theorem~\ref{thm:rateoracle}. In consequence the bias of each
		parity correlation is bounded by $AHh\le\xi/2$.
		The summands have variance at most $\Ex(f(X_h)/h^2)\le A/h$ and their
		centered absolute values are bounded by $2/h$. Bernstein at deviation
		$\xi/2$ gives the exponent $-nh\xi^2/(8A+8\xi/3)$, yielding the same
		uniform event. A known baseline changes neither the sampling variance
		nor the bias bound when its exact parity coefficients are subtracted.
		
		On this event the thresholded parity vector has no spurious nonzero
		entries, and every coordinate of its error is at most $2\xi$: if an
		entry is discarded, its true magnitude is at most $2\xi$. Expanding
		$\chi_U(2\eta-1)=\prod_{j\in U}(2\eta_j-1)$ gives
		\eqref{eq:signedinverse} with the true coefficients as well.
		The error in any original coefficient is at most
		$2^{|S|}(2r\xi)\le2^{k+1}r\xi<w_*/2$. This proves the exact support
		classification, even when cancellations make some nonzero parity
		coefficients very small. The union bound depends logarithmically on
		the potential library size, although evaluating the correlations
		and enumerating candidate subsets may be expensive.
	\end{proof}
	
	\begin{theorem}[Information bounds for adaptive recovery]
		\label{thm:statlower}
		Consider first-proposal Bernoulli experiments with a common known
		clock $H$ as in Theorem~\ref{thm:rateoracle}. A policy may choose
		the next preparation from the full retained history, but is the same
		rule under the compared models; resets are independent. Suppose that
		under two rate laws the success probabilities are $p_a$ and $q_a$
		for preparation $a$ in a finite menu, and $0<q_a<1$. For a fixed cap
		of $n$ trials (padding a stopped experiment with uninformative symbols),
		write $N_a$ for the number of times preparation $a$ is used. The
		relative entropy of the retained experiment histories satisfies
		\begin{equation}\label{eq:adaptivekl}
			D_{\rm KL}(P\Vert Q)=\sum_a\Ex_P N_a\,
			\operatorname{kl}(p_a,q_a)
			\le\sum_a\Ex_P N_a\frac{(p_a-q_a)^2}{q_a(1-q_a)},
		\end{equation}
		where $\operatorname{kl}$ is binary relative entropy. If an estimator
		separates the two declared targets with error probability at most
		$\delta<1/2$ under each law, the left side is at least
		$\operatorname{kl}(1-\delta,\delta)$. Including the independent
		first-proposal waiting times does not change this identity.
		
		In particular take a known baseline $H/2$ and one unknown support
		$S$ of size $k\ge1$ among $M\ge k$ helpers, with fixed weight
		$0<w\le H/4$:
		\[
		R_S(T)=H/2+w\one_{\{S\subseteq T\}},\qquad
		L=\binom Mk\ge2.
		\]
		Any policy that identifies $S$ with probability at least $1-\delta$
		uniformly in $S$ must satisfy
		\begin{equation}\label{eq:fanobound}
			n\ge\frac{H^2}{4w^2}
			[(1-\delta)\log L-\log2]_+.
		\end{equation}
		Moreover, for any two distinct supports the two-point bound gives
		$n\ge (3H^2/(16w^2))\operatorname{kl}(1-\delta,\delta)$.
		These bounds permit arbitrary adaptive preparations, not arbitrary
		additional microscopic readouts. For fixed $k$ and one unknown support,
		the first-proposal upper bound of Theorem~\ref{thm:signed} after
		subtracting the known baseline matches the logarithmic library-size
		and inverse squared weight orders (up to constants depending on $k$)
		when $\delta$ is fixed. The two-point bound gives the separate
		logarithmic confidence obstruction as $\delta\downarrow0$.
		
		There is also an observation-time obstruction without null-proposal
		readouts. In the subfamily with frozen helpers, an initially zero
		target that activates once and then stays at one, and rate $R_S(T)$,
		allow each preparation to retain the actual activation waiting time
		censored at a chosen deadline (possibly infinite). The deadline and
		preparation may depend on previous trials. Count observed exposure
		only until activation or censoring, not reset time. For any capped
		adaptive experiment with uniform expected total exposure at most $B$,
		identifying $S$ with confidence $1-\delta$ requires
		\begin{equation}\label{eq:timelower}
			B\ge \frac{H}{2w^2}[(1-\delta)\log L-\log2]_+.
		\end{equation}
		The two-model confidence bound also gives $B\ge
		(H/(2w^2))\operatorname{kl}(1-\delta,\delta)$. This is a lower bound
		in a specified actual state-path subfamily, including independently
		reset censored waiting-time experiments.
	\end{theorem}
	\begin{proof}
		For any retained history, the conditional preparation kernel is the
		same function of that history under $P$ and $Q$. The conditional
		outcome laws are Bernoulli with the corresponding parameters. The
		chain rule for relative entropy therefore gives the exact sum in
		\eqref{eq:adaptivekl}; padding terms have zero contribution.
		By $\log u\le u-1$, the Bernoulli relative entropy is bounded by its
		chi-square divergence $(p-q)^2/[q(1-q)]$. The data processing
		inequality applied to the reported two-model decision gives the
		lower bound $\operatorname{kl}(1-\delta,\delta)$: its success-event
		probabilities are respectively at least $1-\delta$ and at most
		$\delta$, and binary relative entropy is monotone in those directions.
		The waiting times have identical conditional laws under the models
		and are independent of the Bernoulli outcomes. Including them or
		using them to randomize subsequent decisions adds no relative
		entropy contribution beyond the chosen preparations.
		
		For the support family use the constant baseline as a reference
		experiment law $P_0$, not as a further possible true support. Every
		individual conditional outcome divergence to this reference is at
		most $4(w/H)^2$. Thus $D_{\rm KL}(P_S\Vert P_0)\le4n(w/H)^2$.
		Let the unknown support be uniformly distributed among the $L$
		possibilities and let $\overline P$ be the mixture of its histories.
		The average of these divergences equals the mutual information
		between $S$ and the history plus $D_{\rm KL}(\overline P\Vert P_0)$.
		It follows that the mutual information is at most $4n(w/H)^2$.
		On the other hand, if the estimator has average error at most $\delta$,
		conditioning on its error indicator bounds the conditional entropy
		of $S$ by $\log2+\delta\log L$. Subtracting from $\log L$ is the
		usual finite Fano bound~\cite{Yu1997}, proving
		\eqref{eq:fanobound}. For two distinct supports the Bernoulli
		parameters are in $[1/2,3/4]$, so each conditional divergence is at
		most $16(w/H)^2/3$. This and the decision bound give the second
		claim. For the upper comparison take $s=1$ for the unknown part in
		Theorem~\ref{thm:signed}; for fixed $k$, $D_k$ and $L$ have the
		same logarithmic order as $M\to\infty$. Set $\xi$ a fixed
		$k$-dependent multiple of $w$ small enough for the threshold condition.
		All the rate laws are admitted, for example by a target proposal
		clock of rate $H$ with the corresponding activation probability and
		fixed helpers during a trial. The lower bounds are experiment-class
		statements; a readout revealing the helper channel identity could
		supply more information and is not included here.
		
		For the last claim consider a single chosen preparation and deadline,
		with activation rates $r$ and $r_0>0$ under two models. The observed
		exposure is $D$ and the indicator of activation is $Y$. The log
		likelihood ratio is $Y\log(r/r_0)-(r-r_0)D$, including the survival
		probability at censoring. Since $\Ex_r Y=r\Ex_r D$, its expectation
		is $(r\log(r/r_0)-r+r_0)\Ex_r D\le (r-r_0)^2\Ex_r D/r_0$.
		The same identity holds for an infinite deadline, by the exponential
		waiting-time law. For the constant baseline and also for any two
		supports in the family, $r_0\ge H/2$ and $|r-r_0|\le w$.
		Summing conditional divergences over capped trials bounds their total
		by $(2w^2/H)$ times expected exposure under the numerator model.
		The preceding mixture and two-point arguments prove
		\eqref{eq:timelower} and the confidence bound. Since the target
		is absorbing at one, waiting beyond activation within a reset trial
		would reveal no additional state information. The comparison does
		not bound richer marked experiments or the time required to create
		a prepared fine configuration.
	\end{proof}
	
	\subsection{Optimal design for specified observations}
	\label{sec:design}
	For known supports, consider the Kiefer--Wolfowitz determinant and maximum
	standardized prediction-variance criteria~\cite{KieferWolfowitz1960} under
	the available rate experiments.
	
	\begin{theorem}[Optimal local designs for rate estimation]
		\label{thm:design}
		Let a finite menu of independent reset experiments have first-proposal
		Bernoulli readouts with success probabilities $R_a(\vartheta)/H$,
		where
		\[
		R_a(\vartheta)=b_a+\phi_a^{\mathsf T}\vartheta,
		\qquad \vartheta\in\mathbb R^p,
		\]
		$b_a,\phi_a,H$ are known, and $\vartheta_0$ is an interior nominal
		parameter at which $0<R_a^0=R_a(\vartheta_0)<H$ for every preparation.
		Suppose the feature vectors span $\mathbb R^p$. Define
		\[
		v_a=R_a^0(H-R_a^0),\qquad u_a=\phi_a/\sqrt{v_a},\qquad
		I(\lambda)=\sum_a\lambda_a u_a u_a^{\mathsf T},
		\]
		where $\lambda$ is a probability allocation over the menu. The
		Fisher information per trial at $\vartheta_0$ is $I(\lambda)$ for a
		fixed allocation (or randomized preparation with retained label).
		A positive definite design is determinant-optimal if and only if
		\begin{equation}\label{eq:designcriterion}
			\max_a u_a^{\mathsf T}I(\lambda)^{-1}u_a=p.
		\end{equation}
		It then also minimizes this maximum, and an optimal allocation exists
		with at most $p(p+1)/2$ positive weights. For a linear target
		$g^{\mathsf T}\vartheta$, a positive definite allocation minimizes
		$g^{\mathsf T}I(\lambda)^{-1}g$ among positive definite allocations
		if and only if
		\begin{equation}\label{eq:targetdesign}
			(g^{\mathsf T}I(\lambda)^{-1}u_a)^2
			\le g^{\mathsf T}I(\lambda)^{-1}g \quad\text{for all }a.
		\end{equation}
		If the infimum lies on a singular face, existence of a positive definite
		target-optimal design requires an additional argument.
		
		For any deterministic allocation of $n$ trials with counts $n_a$,
		$n\lambda_a=n_a$ and $I(\lambda)>0$, the estimator
		\begin{equation}\label{eq:attaining}
			\widehat\vartheta=\vartheta_0+
			(nI(\lambda))^{-1}\sum_{i=1}^n
			\frac{\phi_{a_i}}{v_{a_i}}(HY_i-R_{a_i}^0)
		\end{equation}
		is unbiased at every admitted parameter and has covariance
		$(nI(\lambda))^{-1}$ at $\vartheta_0$. In particular it attains the
		finite-sample local unbiased information bound exactly. The optimality criterion uses the nominal parameters. A change in those
		parameters can change the optimal design. Approximate allocations can be rounded to
		integer counts, with their information matrices converging to the
		chosen matrix as $n\to\infty$ for a fixed menu.
	\end{theorem}
	\begin{proof}
		At $\vartheta_0$, the score of one Bernoulli outcome at $a$ is
		$\phi_a(HY-R_a^0)/v_a$. Its mean is zero and its covariance is
		$u_a u_a^{\mathsf T}$ since $\Var(HY)=v_a$. Summing independent
		scores gives the information. The design matrices form a compact
		convex hull, with a positive definite element by the spanning
		assumption. A determinant maximizer exists and has positive
		determinant. On positive definite matrices the function $\log\det I$
		is concave; its derivative in the direction $u_a u_a^{\mathsf T}-I$
		is $u_a^{\mathsf T}I^{-1}u_a-p$. Hence nonpositivity of every such
		one-sided derivative is necessary and sufficient for a global
		maximum. The allocation average of the sensitivities is exactly $p$,
		so their maximum is at least $p$ for every positive definite design.
		This proves \eqref{eq:designcriterion} and the maximum-sensitivity
		optimality. At an optimum every positively weighted $u_a u_a^{\mathsf T}$
		lies in the affine hyperplane $\operatorname{tr}(I^{-1}M)=p$ in the
		space of symmetric matrices. That space has dimension $p(p+1)/2$;
		Carath\'eodory's theorem~\cite{Rockafellar1970} on this hyperplane gives the stated
		support bound for the same optimal matrix.
		
		The function $g^{\mathsf T}I^{-1}g$ is convex on positive definite
		matrices, for instance by writing it as
		$\sup_z(2g^{\mathsf T}z-z^{\mathsf T}Iz)$. Its directional derivative
		in the same direction is $g^{\mathsf T}I^{-1}g-
		(g^{\mathsf T}I^{-1}u_a)^2$. Nonnegativity gives precisely
		\eqref{eq:targetdesign}, with sufficiency again by convexity.
		
		Under any true admitted parameter, $\Ex(HY_i-R_{a_i}^0)=
		\phi_{a_i}^{\mathsf T}(\vartheta-\vartheta_0)$. This proves exact
		unbiasedness of \eqref{eq:attaining}. At the nominal parameter
		the covariance of the sum in that formula is $nI(\lambda)$.
		For any locally unbiased estimator with finite second moments the
		cross covariance with the total score is the identity, by
		differentiation of its mean at the interior parameter. Subtracting
		the score premultiplied by $(nI(\lambda))^{-1}$ gives a nonnegative
		residual covariance, which is the information bound. Our estimator
		has that residual identically zero at $\vartheta_0$. Rounding a
		finite allocation changes each proportion by $O(1/n)$; positive
		definiteness and the stated design criteria are continuous at the
		optimal positive definite matrix. The time cost of a first-proposal
		trial has the same mean $1/H$ for all preparations in this theorem,
		so optimizing information per trial also optimizes it per unit
		expected observed time at the nominal parameter. This does not
		include possibly differing preparation costs.
	\end{proof}
	
	Kiefer--Wolfowitz equivalence~\cite{KieferWolfowitz1960} applies to the
	standardized regressors $u_a$, while the one-target criterion is the
	directional test for linear estimation in the design theory of Elfving and
	Kiefer~\cite{Elfving1952,Kiefer1974}. Both use the same information matrix. Retaining
	the preparation label and checking the Bernoulli variance give that matrix
	here. Affine means make the nominal score estimator exactly unbiased and
	efficient at the design point.
	
	\begin{corollary}[Balanced designs from Boolean experiments]
		\label{cor:balanced}
		Consider the known degree-$k$ Boolean polynomial library in parity coordinates.
		Assume a constant nominal rate $H/2$ and admit every binary preparation. The
		unknown coordinates are the $D_k$ parity coefficients, including a variable
		constant term.
		Uniform randomized preparations are locally determinant-optimal,
		maximum-sensitivity-optimal and trace-of-covariance-optimal. Their
		information matrix is
		\begin{equation}\label{eq:balancedinfo}
			I_*=(4/H^2)I_{D_k}.
		\end{equation}
		In fact they maximize the smallest information eigenvalue as well.
		Any distribution of signs making every nonempty parity of degree at
		most $\min(2k,M)$ have mean zero gives the same information. A finite
		optimal preparation library can be chosen with at most
		$D_k(D_k+1)/2$ members. For $n$ exactly allocated balanced trials, the nominal covariance bound is $H^2
		I_{D_k}/(4n)$. Now take independent uniform preparations and retain their
		labels. For each coordinate, add the average of $(HY-H/2)\chi_U(x)$ to the
		corresponding entry of $\vartheta_0$. This estimator is unbiased at all
		admitted parameters and has the same covariance at the nominal parameter.
	\end{corollary}
	\begin{proof}
		At $H/2$ the feature vector is $(\chi_U(x))_{|U|\le k}$ and its squared
		length is identically $D_k$. The nominal variance of $HY$ is $H^2/4$.
		Every allocation thus has information trace $4D_k/H^2$. The
		arithmetic--geometric mean inequality on the information eigenvalues
		shows that the determinant is maximized by equality of all eigenvalues;
		the smallest eigenvalue is also maximized then. Among positive definite
		matrices with this fixed trace, the trace of the inverse is minimized
		by equality, by convexity of $u\mapsto1/u$. Uniform independent signs
		make the information exactly \eqref{eq:balancedinfo}, since
		$\chi_U\chi_V=\chi_{U\triangle V}$. The same identity proves the
		stated sufficient balance condition and the maximum-sensitivity
		criterion of Theorem~\ref{thm:design}. The finite support bound
		is that theorem's bound with $p=D_k$. For example one may also use
		finite-field polynomial sampling: take a binary field of cardinality
		at least $M$, distinct field points for the helpers and a uniform
		polynomial with $\min(2k,M)$ coefficients. At any set of at most
		$\min(2k,M)$ distinct points, Vandermonde rank gives independent
		uniform evaluations. A fixed nonzero binary linear functional on
		each value gives the required signs (for $k=0$ any preparation suffices).
		The direct randomized estimator has the asserted mean by parity
		orthogonality, and at the nominal rate its centered summands have
		covariance $H^2 I_{D_k}/4$, since conditional on every preparation
		$Y$ is Bernoulli of mean $1/2$. This proves the finite-sample statement
		without requiring exact empirical balance of the random preparation
		counts. The nominal constant is strictly interior to the finite set
		of rate inequalities, so local variation of every parity coefficient
		is admissible. The trace and determinant assertions are in these
		specified coordinates and do not optimize a nonlinear support loss.
	\end{proof}
	
	\begin{proposition}[Optimal waiting-time probes]
		\label{prop:hiddenprobe}
		Return to the two-state marked system of Example~\ref{ex:hidden-irreversibility}
		with rates $a+\delta,a-\delta$ in the positive mark and the reverse
		assignment in the negative mark, where $a>0$ is known and $|\delta|<a$.
		All unperturbed unmarked paths have the same law. In each fresh
		experiment prepare either state, labelled by $s=+1$ for state zero
		and $s=-1$ for state one, multiply only the positive mark by $e^h$,
		$|h|\le h_*$ with $h_*>0$, and retain the waiting time until the next
		unmarked state change. Write $t_*=\tanh(h_*/2)$. The maximal local
		Fisher information about $\delta$ per trial is
		\begin{equation}\label{eq:hiddenopt}
			\frac{t_*^2}{(a-|\delta|t_*)^2}.
		\end{equation}
		It is attained by either extreme field of magnitude $h_*$ and a
		preparation making $s\delta(e^h-1)\le0$. Among these experiments,
		maximum information divided by expected observation time is attained
		with $h=h_*$ and the same minimizing preparation, and equals
		\[
		(1+e^{h_*})\frac{t_*^2}{a-|\delta|t_*}.
		\]
		For an unknown sign of $\delta$ with an admitted symmetric interval
		$[-d,d]$, $0<d<a$, the maximin per-trial Fisher information over fixed
		randomized designs is $t_*^2/a^2$. It is attained by $h=h_*$ and equal
		probability preparations of the two states. For a fixed nonzero
		field and state, $n\ge3$ independent waiting times yield an unbiased
		estimator of $\delta$ of variance
		\[
		\frac{[a(1+e^h)+s\delta(e^h-1)]^2}{(n-2)(e^h-1)^2}.
		\]
		Thus selective intervention has a quantifiable information advantage
		although the passive Fisher information for $\delta$ is zero. On every
		closed interval strictly inside $(-a,a)$, these estimates also give
		consistent recovery of the marked irreversibility by the formula of
		Example~\ref{ex:hidden-irreversibility}, after projection onto that interval if
		it is known. More explicitly, on $[-d,d]$, a fixed extreme field
		and either preparation give, after projection, parameter error at
		most $\zeta>0$ and irreversibility error at most $L_d\zeta$ except
		with probability at most
		\[
		\min\left\{1,\frac{(a+dt_*)^2}{(n-2)t_*^2\zeta^2}\right\},
		\qquad L_d=2\log\frac{a+d}{a-d}+\frac{4ad}{a^2-d^2}.
		\]
		These are reset-experiment design results for the
		specified first waiting-time readout and cost convention.
	\end{proposition}
	\begin{proof}
		The waiting time $W$ has exponential rate
		$r=a(1+e^h)+s\delta(e^h-1)$. Its log-likelihood score in $\delta$ is
		$s(e^h-1)(1/r-W)$, with variance $(e^h-1)^2/r^2$. Set
		$t=\tanh(h/2)=(e^h-1)/(e^h+1)$. At fixed $|t|$, choosing the
		preparation with $s\delta t=-|\delta||t|$ gives information
		$|t|^2/(a-|\delta||t|)^2$, increasing in $|t|$. This proves
		\eqref{eq:hiddenopt}. Dividing by expected duration $1/r$
		gives $(1+e^h)|t|^2/(a-|\delta||t|)$ after optimization over the
		preparation. For equal $|h|$ the positive field has the larger
		factor $1+e^h$; on the positive half-axis both factors increase.
		This proves the expected-time criterion. A randomized design retains
		its preparation and field, so its information and expected duration
		are averages of the corresponding quantities; their ratio cannot
		exceed the largest individual ratio.
		
		For any fixed randomized design its worst-case information on
		$[-d,d]$ is at most its value at zero, which is at most $t_*^2/a^2$.
		The proposed balanced design has information
		\[
		\frac{t_*^2}{2}\left((a+\delta t_*)^{-2}+
		(a-\delta t_*)^{-2}\right).
		\]
		Convexity of $x\mapsto x^{-2}$ on positive arguments bounds this
		below by $t_*^2/a^2$, with equality at zero. For the estimator, the
		sum $V$ of $n$ independent exponential waiting times has gamma
		density $r^n v^{n-1}e^{-rv}/(n-1)!$. Direct integration gives
		$\Ex((n-1)/V)=r$ and $\Var((n-1)/V)=r^2/(n-2)$. Solve the affine
		formula for $r$ to obtain
		$s[(n-1)/V-a(1+e^h)]/(e^h-1)$ and the stated variance.
		The passive rate is $2a$, independent of $\delta$, so the passive
		information vanishes. The marked irreversibility
		$2\delta\log((a+\delta)/(a-\delta))$ is smooth with bounded derivative
		on any compact subinterval of $(-a,a)$. Projection onto an interval
		containing the truth cannot increase the parameter error; the mean
		square convergence and this Lipschitz bound imply consistency of
		irreversibility recovery there. Differentiation gives the displayed
		upper bound $L_d$ for the absolute derivative, and Chebyshev's
		inequality applied to the variance formula gives the stated
		confidence bound. The approach to the singular endpoints
		is not uniformly well-conditioned, and the optimality assertion does
		not include arbitrary field schedules or a fixed calendar-time budget
		with reset overhead.
	\end{proof}
	
	\subsection{Identification under conservation constraints}
	\label{sec:conservation-constraints}
	Even ideal observations cannot identify rate differences outside the
	admitted, reachable states. We separate these two restrictions from the
	choice of readout.
	
	\begin{theorem}[Polynomial information at fixed occupancy]
		\label{thm:slice}
		Let $M$ labelled binary helpers have conserved total $s(\eta)=\sum_i\eta_i$.
		Write $\mathcal B_k$ for the real multilinear polynomial functions of
		degree at most $k$ on the full Boolean cube, with multiplication reduced
		by $\eta_i^2=\eta_i$, and put $D_k=\sum_{j=0}^k\binom Mj$,
		$\mathcal B_{-1}=0$, $D_{-1}=0$. On the admitted sector
		$X_m=\{\eta:s(\eta)=m\}$, suppose $0\le k\le\min(m,M-m)$.
		The restriction $\mathcal B_k\to\mathbb R^{X_m}$ has rank
		$\binom Mk$ and kernel exactly
		\begin{equation}\label{eq:slicekernel}
			(s-m)\mathcal B_{k-1}.
		\end{equation}
		In particular the coefficients of the unrestricted native polynomial
		rate are not identifiable in general, even from exact rate queries on
		all of $X_m$. Its restriction, or its class modulo \eqref{eq:slicekernel},
		is identifiable under these queries. For a linear target of the
		coefficients the exact criterion is that it annihilate this kernel.
		These conditions are also necessary for statistical identification on an open
		admissible parameter set. A nonlinear or sparse restriction may change
		necessity.
		
		More generally, suppose $m_1,\ldots,m_q$ are distinct admitted totals,
		all satisfying $k\le\min(m_j,M-m_j)$, and the common polynomial rate is
		queried on their union. If $1\le q\le k+1$, the kernel is
		\begin{equation}\label{eq:multislice}
			\left(\prod_{j=1}^q(s-m_j)\right)\mathcal B_{k-q},
			\qquad \operatorname{rank}=D_k-D_{k-q}.
		\end{equation}
		For $q=k+1$ the kernel is zero. Thus $k+1$ such sectors suffice for
		complete polynomial recovery, whereas $q\le k$ do not suffice over
		an open coefficient class. The experiment prepares several sectors separately. Conservative dynamics
		preserve the total within each sector.
	\end{theorem}
	\begin{proof}
		For $S\subseteq[M]$, write $\eta_S=\prod_{i\in S}\eta_i$.
		For $|S|=j<k$, on $X_m$ we have
		\[
		\sum_{A\supseteq S,\ |A|=k}\eta_A=\binom{m-j}{k-j}\eta_S.
		\]
		Thus the degree-$k$ monomials span the restricted space. Their
		independence is the characteristic-zero inclusion-matrix rank
		phenomenon~\cite{Gottlieb1966}; we give the argument in this range.
		If $\sum_{|A|=k}c_A\eta_A=0$ on $X_m$, compare the evaluations on
		$B\cup\{i\}$ and $B\cup\{j\}$, where $B$ ranges over the $(m-1)$-sets
		avoiding distinct $i,j$. Terms not using $i,j$ cancel, and the
		result is the vanishing of the degree-$(k-1)$ inclusion sum with
		coefficients $c_{C\cup\{i\}}-c_{C\cup\{j\}}$ on the smaller slice.
		The inequalities $k-1\le m-1$ and $k-1\le M-m-1$ permit induction
		on $k$, starting with the constant function. Hence coefficients of
		$k$-sets differing by one replacement are equal. All $k$-sets are
		connected by such replacements, so the common coefficient is zero
		because $\binom mk>0$. The case $k=0$ is immediate. This proves the
		rank and the nullity $D_{k-1}$.
		
		Multiplication by $s-m$ maps $\mathcal B_{k-1}$ into the kernel. It
		is injective there: if $(s-m)g=0$ on the entire cube, then $g$ vanishes
		on all configurations with at most $k-1$ active helpers, since
		$k-1<m$. The coefficients of a multilinear polynomial of degree
		at most $k-1$ are determined by precisely these evaluations, by
		subset inversion. This gives \eqref{eq:slicekernel} by dimension.
		For additional sectors, factor successively: on $X_{m_j}$ each
		previous factor is a nonzero constant, so the remaining lower-degree
		polynomial vanishes there. The hypotheses also hold for each reduced
		degree. The product in \eqref{eq:multislice} is injective on
		$\mathcal B_{k-q}$ by the same low-weight evaluation argument, since
		$k-q<\min_j m_j$. The rank and full identification claims follow.
		A linear target is constant on restriction fibers precisely when
		it kills their difference space. An open parameter set allows a
		sufficiently small displacement along any nonzero kernel direction,
		so an unannihilated direction prevents identification there.
	\end{proof}
	
	Even nonnegative libraries can agree. With $m\ge2$ occupied helpers and
	$a,b>0$, the two target flip rates $b+a(m-1)\eta_1$ and
	$b+a\sum_{j\ne1}\eta_1\eta_j$ coincide. Using each rate in both directions
	with identical conservative helper exchanges yields identical unmarked
	generators on the sector. The second rate minus the first is
	$a\eta_1(s-m)$, an explicit element of \eqref{eq:slicekernel}.
	Increasing observation time on $X_m$ leaves this ambiguity intact.
	A single exact rate query with $s=m-1$ and $\eta_1=1$ separates the
	two rates by $a$, if this preparation is allowed.
	
	\begin{corollary}[Optimal design at fixed occupancy]
		\label{cor:slicedesign}
		In Theorem~\ref{thm:slice}, let $p=\binom Mk$ and choose an
		orthonormal basis $\phi_1,\ldots,\phi_p$ of the restricted space for
		the uniform law $\pi_m$ on $X_m$. Parametrize the identifiable rate
		as $R_\theta=H/2+\phi^{\mathsf T}\theta$, with known $H>0$ and an
		admissible neighborhood of $\theta=0$. With the Bernoulli first-proposal
		readout of mean $R_\theta/H$, the uniform preparation on $X_m$ has
		nominal information $4I_p/H^2$ per trial. It is determinant-,
		trace-inverse-, minimum-eigenvalue-, and maximum-sensitivity-optimal
		among all independently selectable sector preparations, in these
		orthonormal coordinates. An optimal discrete allocation supported on
		at most $p(p+1)/2$ sector states exists.
		
		For a linear contrast $\theta\in\mathbf1^\perp$ in the original
		coordinate features $\eta-m\mathbf1/M$, the corresponding information
		on $\mathbf1^\perp$ is
		\begin{equation}\label{eq:slicecontrast}
			\frac4{H^2}\frac{m(M-m)}{M(M-1)} I_{\mathbf1^\perp},
		\end{equation}
		for $M\ge2$, $0<m<M$. This gives the exact dependence of local
		contrast conditioning on the conserved occupancy. No design can
		recover the missing constant--mass coefficient direction on one sector.
	\end{corollary}
	\begin{proof}
		The restricted polynomial space is invariant under all permutations
		of the helpers, which act transitively on $X_m$ and orthogonally in
		$L^2(\pi_m)$. Thus $\sum_j\phi_j(x)^2$ is independent of $x$; its
		mean is $p$. Every allocation has nominal information trace
		$4p/H^2$, while the uniform allocation gives $4I_p/H^2$. The
		arithmetic--geometric mean inequality for eigenvalues, the harmonic
		mean inequality for their reciprocals, and the minimum-eigenvalue
		bound by their average prove the first three optimalities. The
		uniform allocation has all standardized sensitivities equal to $p$,
		so Theorem~\ref{thm:design} proves the fourth and the stated
		finite support bound. The variance of one occupancy is
		$m(M-m)/M^2$; by conservation the covariance of two different
		occupancies is its negative divided by $M-1$. Restriction of this
		matrix to $\mathbf1^\perp$ gives \eqref{eq:slicecontrast}.
		The centered feature space also has constant squared norm on the
		sector, so the same trace argument applies to contrasts. All these
		statements refer to the named nominal parameter and coordinates.
	\end{proof}
	
	\subsection{Overlapping charts and the identification of local rates}
	\label{sec:reachable}
	Adding a function of the shared state to one chart rate and subtracting
	it from another preserves their sum. We characterize this ambiguity and
	ask which rates are observable on reachable paths.
	
	\begin{theorem}[Separator ambiguity of additive rates]
		\label{thm:separatorgauge}
		Let $X=\Join_{I\in\mathcal T}X_I\ne\varnothing$ be a finite
		running-intersection join as in Theorem~\ref{thm:separatorcount}.
		Replace each chart by its actual projection $Y_I=\operatorname{pr}_I X$;
		write $Y_{B_I}=\operatorname{pr}_{B_I}X$ for its parent separator
		and $I_0$ for the root. Suppose the retained aggregate target rate
		is an additive function $R(x)=\sum_I r_I(x_I)$, with arbitrary real
		chart functions $r_I$ subject to the aggregate nonnegative rate
		contract. Then the exact kernel of the map $(r_I)_I\mapsto R$ consists
		of separator cancellations. Explicitly there are unique functions
		$g_I:Y_{B_I}\to\mathbb R$ for nonroot charts such that
		\begin{equation}\label{eq:separatorgauge}
			\begin{aligned}
				r_I(x_I)&=g_I(x_{B_I})-\sum_{J:\operatorname{parent}(J)=I}
				g_J(x_{B_J}),\\
				r_{I_0}(x_{I_0})&=-\sum_{J:\operatorname{parent}(J)=I_0}
				g_J(x_{B_J}).
			\end{aligned}
		\end{equation}
		Consequently the identifiable rate space under exact queries over
		$X$ has dimension
		\begin{equation}\label{eq:joinrank}
			p=\sum_I |Y_I|-\sum_{I\ne I_0}|Y_{B_I}|.
		\end{equation}
		For a prescribed subspace of allowed chart functions its ambiguity
		is the intersection of that subspace with \eqref{eq:separatorgauge}.
		If positive chart contributions are required and a parameter is
		interior to these restrictions, small separator cancellations remain
		admissible.
		
		Let $\pi$ be any positive separator-conditionally globalized law on
		$X$ (in particular the global uniform law). The identifiable function
		space has the orthogonal direct-sum realization in $L^2(\pi)$
		\begin{equation}\label{eq:chartinnov}
			\mathbb R^{Y_{I_0}}\ \oplus\!
			\bigoplus_{I\ne I_0}
			\{f_I(x_I):\Ex_\pi[f_I(X_I)\mid X_{B_I}]=0\}.
		\end{equation}
		The chart conditional laws and the root marginal determine these
		coordinates. Thus at a constant nominal aggregate rate $H/2$ the
		first-proposal information of $\pi$ in an orthonormal basis of
		\eqref{eq:chartinnov} is $4I_p/H^2$. The calculation gives isotropic information. Determinant optimality for
		nontransitive joins is a distinct criterion.
	\end{theorem}
	\begin{proof}
		Replacing chart spaces by actual projections does not change the
		join: every original global state is retained and any assignment
		in the new join belongs to the old one. For a leaf $I$, two states
		of $Y_I$ with the same separator can be exchanged in any compatible
		outside completion, by running intersection and the definition of
		the join. Every such leaf state has a completion. If the total
		function is zero, varying just this leaf therefore shows that its
		function is constant on separator fibers, hence equals a unique
		$g_I$. Delete the leaf and add $g_I$ to the parent function. The
		reduced join is precisely the projection after removing the exclusive
		leaf coordinates: every compatible reduced assignment can be extended
		because the separator belongs to the actual projection. Repeat to the
		root. At the root the remaining function must be zero. Undoing these
		operations gives \eqref{eq:separatorgauge}. Conversely the terms
		in that formula cancel edge by edge. Leaf removal also proves the
		injectivity of the map from the $g_I$'s, giving the nullity and
		\eqref{eq:joinrank}. A small perturbation about an interior
		parameter preserves strict inequalities in this finite setting.
		
		To obtain \eqref{eq:chartinnov}, process the leaves toward the
		root, subtracting the separator-conditional mean from each chart
		function and adding it to the parent. This represents the same
		aggregate function as a sum of centered nonroot terms and a root
		term. Under the globalized law the conditional distribution of a
		chart given the variables outside its subtree depends only on its
		parent separator. This follows directly from the conditional product
		construction on the join tree. For two different charts choose one
		which is not an ancestor of the other (or the descendant for an
		ancestor pair). The other chart's function is measurable outside
		that subtree; if they share coordinates, those coordinates belong
		to the separator by running intersection. The centered term is
		orthogonal to it by conditional expectation. The same holds against
		the root. Positivity gives dimension $|Y_I|-|Y_{B_I}|$ for each
		centered space. This proves the direct sum and its dimension.
		At the nominal rate the score covariance for the rate coordinates
		is $4\Ex_\pi(\phi\phi^{\mathsf T})/H^2=4I_p/H^2$ as in
		Theorem~\ref{thm:design}. Constant leverage need not hold on a
		nontransitive join, so the design conclusion of
		Corollary~\ref{cor:slicedesign} does not follow in general.
	\end{proof}
	
	\begin{theorem}[Reachable rates determine path laws]
		\label{thm:reachable}
		\textup{(i)}~Consider a finite admitted state space $X$, an observed initial law
		$\mu$ independent of the unknown parameter, and a finite library of
		state-dependent admitted actions. At $x$ an action $a$ selects marked
		rates $q_{a,e}^\theta(x,y)$ for $y\ne x$, with a finite mark
		alphabet. Actions are predictable from the recorded history and
		independent policy randomization. Suppose the support of each
		such library is common to all admitted parameters, with positive
		rates on that support. All rates are finite, and policies use the
		full retained state and mark history, including their selected
		actions. They can choose any admitted action at a state and can hold
		it for a positive interval or until the next jump. Let $\mathcal R$
		be the set reachable from $\operatorname{supp}\mu$ by a path of positive
		edges in the union of these admitted action supports. Then two
		parameters have the same marked trajectory laws under every common
		policy on any fixed horizon $T>0$ if and only if
		\begin{equation}\label{eq:reachable}
			q_{a,e}^\theta(x,y)=q_{a,e}^{\theta'}(x,y)
			\quad\text{on every admitted marked edge from }x\in\mathcal R.
		\end{equation}
		For affine rates $q_{a,e}^\theta=b_{a,e}+\phi_{a,e}^{\mathsf T}\theta$
		(the features can depend on $x,y$), the exact identifiable subspace
		is the span $E_{\mathcal R}$ of these reachable feature vectors:
		parameters are equivalent exactly when their difference belongs to
		$E_{\mathcal R}^\perp$. For an open admitted parameter domain a linear
		target is determined exactly when its rows belong to $E_{\mathcal R}$.
		With only unmarked state paths, the same result holds for aggregate
		rates under common policies using only that retained history, not for
		individual hidden mark rates.
		
		\noindent\textup{(ii)}~Let $P_\theta^\pi$ denote the full marked law on $[0,T]$ under a fixed
		common policy $\pi$ (with parameter-independent action randomization
		retained). Write $q,q'$ for the corresponding rates of the two parameters.
		Its exact relative entropy is
		\begin{equation}\label{eq:reachkl}
			D_{\rm KL}(P_\theta^\pi\Vert P_{\theta'}^\pi)
			=\Ex_\theta^\pi\int_0^T\sum_{e,y}
			[q\log(q/q')-q+q'](X_t,a_t,y,e)\,dt .
		\end{equation}
		Only common positive edges are summed. If the relevant rates of both
		parameters lie in $[r_*,r^*]$ with $r_*>0$, the integral of the squared
		rate differences bounds this entropy from below and above, with
		multipliers $1/(2r^*)$ and $1/(2r_*)$, respectively. At an interior
		nominal parameter with positive rates the affine model has information
		matrix
		\begin{equation}\label{eq:pathinformation}
			I_T^\pi(\theta)=\Ex_\theta^\pi\int_0^T\sum_{e,y}
			\frac{\phi_{a,e}\phi_{a,e}^{\mathsf T}}
			{q_{a,e}^\theta}(X_t,y)\,dt .
		\end{equation}
		Thus structural reachability and actual occupation times impose
		separate restrictions on statistical information. In particular any
		two parameters satisfying \eqref{eq:reachable} remain
		indistinguishable after arbitrary repetitions of these experiments.
	\end{theorem}
	\begin{proof}
		\textit{(i)}~Every state visited belongs to $\mathcal R$. Equal reachable rates
		give the same conditional jump law, including waiting times and
		marks, under a common policy. The usual construction with a common
		dominating proposal clock (and the same randomization) proves
		sufficiency. Conversely a reachable state has positive probability
		of being reached before $T/2$: choose an initial state of positive
		mass and a finite positive path, hold each required action until
		the next jump, and require the specified jump in a short subinterval.
		A common support guarantees this probability under both parameters.
		On that positive history event hold the proposed test action at the
		reached state. Its conditional marked first-jump law has density
		$q_{a,e}(x,y)e^{-t\sum_{e',z}q_{a,e'}(x,z)}$ for each edge (and a
		no-jump atom at the deadline). Equality of the trajectory laws gives
		equality of these conditional laws, hence equality of every rate by
		the limit as $t\downarrow0$. This proves necessity even for a fixed
		positive horizon; no uniform lower bound on the probability of the
		reaching history is implied. The same proof with aggregated edges
		applies when the policy and transcript forget marks. The affine
		criterion follows by subtracting rates, and openness permits small
		displacements in null directions as in Theorem~\ref{thm:slice}.
		
		\noindent\textit{(ii)}~For \eqref{eq:reachkl}, the log likelihood ratio is the sum of
		$\log(q/q')$ over marked jumps minus the integrated difference of
		exit rates; common action-selection factors cancel. Finite rates
		and common support justify taking expectations using the jump
		compensators, giving the formula. This argument permits predictable
		piecewise-constant actions (and their retained parameter-independent
		randomization); the state at an event is its pre-event value for
		purposes of the intensity. The function $u\mapsto u\log(u/v)-u+v$
		has value and derivative zero at $u=v$ and second derivative $1/u$.
		Taylor's integral formula gives the claimed two bounds on the compact
		rate interval. Differentiating the log likelihood of the affine
		model gives the vector score as the sum of compensated jump
		integrals with integrands $\phi/q$. Its predictable covariance is
		the integral in \eqref{eq:pathinformation}; boundedness at an
		interior parameter makes the score square integrable. This proves
		the information identity by the martingale isometry.
	\end{proof}
	
	Binary charts $(b,u)$ and $(b,v)$ admitting all pairs give eight joint
	states and additive rank $4+4-2=6$ by Theorem~\ref{thm:separatorgauge}.
	If moves flip $u,v$ separately but fix $b$, a single starting component
	gives four states and rank $2+2-1=3$. No observation time recovers the
	missing three coordinates without access to the other separator value.
	
	\subsection{Estimation from a single dependent trajectory}
	\label{sec:trajectory}
	We quantify observation time by predictable regression and excitation under
	conservative helper moves, without independent resets. First proposals and
	actual jumps convey different information.
	
	\begin{theorem}[Time-uniform recovery from proposals]
		\label{thm:dependent}
		Suppose along a single admitted experiment the features $\phi_i\in
		\mathbb R^p$ and offsets $b_i$ are recorded before observing a
		Bernoulli outcome $Y_i$ with conditional mean
		$(b_i+\phi_i^{\mathsf T}\theta)/H\in[0,1]$ given the past and these
		features, where $H>0$ is known. Features may be chosen adaptively,
		and observations need not be independent. Suppose
		$\|\phi_i\|\le K$, $\|\theta\|\le B$ and $\lambda>0$. Put
		\[
		G_n=\sum_{i=1}^n\phi_i\phi_i^{\mathsf T},\quad V_n=G_n+\lambda I,
		\quad
		\widehat\theta_n=V_n^{-1}\sum_{i=1}^n\phi_i(HY_i-b_i).
		\]
		For $0<\delta<1$, with probability at least $1-\delta$ simultaneously
		for all $n\ge0$,
		\begin{equation}\label{eq:selfnormalized}
			\|\widehat\theta_n-\theta\|_{V_n}
			\le \frac H2\sqrt{2\log\left(
				\frac{\det(V_n)^{1/2}}{\lambda^{p/2}\delta}\right)}
			+\sqrt\lambda B.
		\end{equation}
		Here $\|v\|_V^2=v^{\mathsf T}Vv$. Consequently a data-dependent
		stopping rule requiring the right-hand side divided by
		$\sqrt{\lambda_{\min}(V_n)}$ to be at most a prescribed error
		is valid whenever it stops. Its termination requires excitation.
		One can replace the determinant ratio by the upper bound
		$(1+nK^2/(p\lambda))^{p/2}$.
		If $\theta$ is an identifiable coefficient vector with minimum
		nonzero magnitude $w_*$ and the Euclidean error is less than $w_*/2$,
		thresholding at $w_*/2$ recovers its support. This applies only to
		those chosen coordinates, not to a nonidentifiable native library.
	\end{theorem}
	\begin{proof}
		Let $\xi_i=HY_i-b_i-\phi_i^{\mathsf T}\theta$, and $S_n=\sum_i\phi_i\xi_i$.
		Conditional on the past and the pre-outcome feature, $\xi_i$ is
		centered with range of length $H$. The conditional Hoeffding
		exponential bound with $\sigma=H/2$ makes
		\[
		\exp\{v^{\mathsf T}S_n/\sigma-\tfrac12v^{\mathsf T}G_nv\}
		\]
		a nonnegative supermartingale for each fixed $v$. If features are
		randomly observed after the previous outcome, insert the pre-outcome
		filtration and take conditional expectations twice. Integrate against
		the centered Gaussian density with precision $\lambda I$ and use
		Tonelli's theorem; completing the square gives a nonnegative
		supermartingale starting at one, equal to
		\[
		\frac{\lambda^{p/2}}{\det(V_n)^{1/2}}
		\exp\left\{\frac{\|S_n\|_{V_n^{-1}}^2}{2\sigma^2}\right\}.
		\]
		The maximal inequality for nonnegative supermartingales gives the
		simultaneous bound on $\|S_n\|_{V_n^{-1}}$ (stop at the first crossing
		of $1/\delta$, first on finite horizons and then increase the horizon).
		This is the Gaussian-mixture self-normalization argument of
		sequential regression~\cite{AbbasiYadkoriEtAl2011}. Since
		$V_n(\widehat\theta_n-\theta)=S_n-\lambda\theta$,
		$\lambda\|\theta\|_{V_n^{-1}}\le\sqrt\lambda B$, proving
		\eqref{eq:selfnormalized}. The determinant estimate follows
		from the trace and arithmetic--geometric mean inequalities.
		The Euclidean norm is bounded by the weighted norm divided by the
		smallest square root eigenvalue. The threshold conclusion follows
		coordinate by coordinate on the strict error event.
	\end{proof}
	
	\begin{theorem}[Recovery along recurrent trajectories]
		\label{thm:recurrent}
		Let an autonomous finite helper process have irreducible reversible
		generator $L$ on a reachable component $C$, invariant law $\pi>0$
		and spectral gap $g>0$. A binary target flips in either direction
		at rate $R_\theta(x)=b(x)+\phi(x)^{\mathsf T}\theta\in[0,H]$ when
		the helper configuration is $x$. Helper transitions are independent
		of the target and its proposal innovations, and preserve native
		admission. The recorded helpers determine the features, which are
		chosen in the identifiable space on $C$, with
		$\Ex_\pi\phi\phi^{\mathsf T}=I_p$ and $\|\phi\|\le K$.
		This permits a known offset and unknown coefficient vector of norm
		at most $B$. The initial helper and target states may be arbitrary.
		Choose
		\begin{equation}\label{eq:mixwait}
			u\ge g^{-1}\log(2/\pi_{\min}),\qquad \alpha=1/2,
			\qquad n\ge\left\lceil\frac{8K^4}{\alpha^2}
			\log\frac{2\cdot9^p}{\delta_1}\right\rceil .
		\end{equation}
		More generally use any $u,\alpha>0$ for which
		$P_u(x,y)\ge\alpha\pi(y)$ for all $x,y$.
		
		\emph{(i) Proposal observation.} The target has an independent
		rate-$H$ proposal clock and accepts a flip with probability
		$R_\theta(x)/H$. Wait $u$ after each recorded proposal and then
		record the next proposal, including rejection, with its pre-event
		helper state; ignore intervening target proposals without modifying
		the dynamics. Do the same after the initial time for the first
		observation. For the $n$ recorded observations,
		\begin{equation}\label{eq:excitation}
			\Prob\{G_n\succeq n\alpha I_p/2\}\ge1-\delta_1.
		\end{equation}
		Together with Theorem~\ref{thm:dependent} this gives, with
		probability at least $1-\delta_1-\delta_2$,
		\begin{equation}\label{eq:proposalgood}
			\|\widehat\theta_n-\theta\|
			\le\frac{(H/2)\sqrt{p\log(1+nK^2/(p\lambda))+
					2\log(1/\delta_2)}+\sqrt\lambda B}
			{\sqrt{\lambda+n\alpha/2}}.
		\end{equation}
		The total elapsed time has mean $n(u+H^{-1})$; its excess over
		$nu$ is a sum of $n$ independent exponentials of rate $H$.
		
		\emph{(ii) Actual-jump observation.} No rejected proposals are needed
		if the actual helper and target paths are retained. For any fixed
		$h>0$, take $T=n(u+h)$ and record the complete path. Define
		\[
		G_T^{\rm time}=\int_0^T\phi(X_t)\phi(X_t)^{\mathsf T}dt,
		\qquad Z_T=\int_0^T\phi(X_t)[dJ_t-b(X_t)dt],
		\]
		where $J_t$ counts the actual target flips, with the pre-jump
		helper value in the counting integral. On the event that $G_T^{\rm time}$
		is invertible set $\widehat\theta=(G_T^{\rm time})^{-1}Z_T$ (otherwise
		use any fixed value). With probability at least $1-\delta_1-\delta_2$,
		\begin{equation}\label{eq:actualgood}
			G_T^{\rm time}\succeq a_n I_p,\qquad
			\|\widehat\theta-\theta\|
			\le 2\sqrt{2H L_2/a_n}+\frac{2K L_2}{a_n},
			\quad a_n=n\alpha h/2,\quad L_2=\log(2\cdot5^p/\delta_2).
		\end{equation}
		Thus both procedures are consistent with explicit finite-confidence
		budgets for a fixed accessible component and library. The second
		uses a deterministic physical observation time and only actual
		jumps. The bounds can be very conservative when the accessible
		component grows, and neither procedure crosses a conserved sector.
	\end{theorem}
	\begin{proof}
		\textit{(i)}~Reversibility and the spectral gap give, for $t\ge0$,
		\[
		|P_t(x,y)/\pi(y)-1|\le e^{-gt}/\sqrt{\pi(x)\pi(y)}.
		\]
		Indeed apply the $L^2(\pi)$ contraction on mean-zero functions to
		centered point-density functions and take their inner product.
		This proves the minorization in \eqref{eq:mixwait}. It persists
		for every additional time by stationarity. The conditional
		helper transition kernel between recorded proposals is
		$P_u\int_0^\infty He^{-Hv}P_v\,dv$: the target's proposal clock
		is independent of the autonomous helper innovations, including
		at the recorded stopping times. The conditional helper law at the
		next proposal therefore dominates $\alpha\pi$. Conditioning on the
		pre-event helper state and past, the new acceptance uniform is fresh,
		so the Bernoulli hypothesis of Theorem~\ref{thm:dependent} holds.
		The intervening flips do not change this since the target flip rate
		is the same in both target states.
		
		For the Gram bound use the following elementary matrix estimate.
		If $A_i$ are adapted symmetric matrices with $0\preceq A_i\preceq
		K^2 I$ and $\Ex[A_i\mid\mathcal F_{i-1}]\succeq\alpha I$, let
		$B_n=\sum_i(A_i-\Ex[A_i\mid\mathcal F_{i-1}])$. A fixed unit
		vector $v$ has scalar centered conditional increments
		$v^{\mathsf T}(A_i-\Ex[A_i\mid\mathcal F_{i-1}])v$ with range
		length at most $K^2$. Iterating the conditional Hoeffding estimate
		gives tail $2\exp(-2t^2/(nK^4))$ for absolute deviation at least $t$.
		A Euclidean $1/4$-net of the unit sphere can be chosen with at most
		$9^p$ points by packing disjoint radius-$1/8$ balls. For a symmetric
		matrix its operator norm is at most twice the maximum absolute
		quadratic form on that net, by approximation of a maximizing unit
		vector. Hence
		\[
		\Prob\{\|B_n\|>n\alpha/2\}\le
		2\cdot9^p\exp(-n\alpha^2/(8K^4)).
		\]
		With $A_i=\phi_i\phi_i^{\mathsf T}$ this proves
		\eqref{eq:excitation}. Substitution in
		\eqref{eq:selfnormalized} gives \eqref{eq:proposalgood}.
		Independence and the memoryless property of the clock give the
		stated elapsed-time law.
		
		\noindent\textit{(ii)}~For actual jumps, in block $i$ integrate $\phi\phi^{\mathsf T}$ over
		the last $h$ units of the block of duration $u+h$, and divide by
		$h$. The resulting matrix lies between zero and $K^2 I$ and its
		conditional expectation given the past at block start is at least
		$\alpha I$. Apply the same estimate. The omitted time contributions
		are nonnegative, proving the first assertion of
		\eqref{eq:actualgood}.
		Conditional on the entire helper path, $J$ is an inhomogeneous
		Poisson count of intensity $R_\theta(X_t)$: independent target
		proposals are thinned with acceptance probability determined by that
		path, independently of the current target bit. The argument uses the symmetry of the flip rates. A one-direction activation
		law lacks this symmetry. The score-like residual is
		$S=Z_T-G_T^{\rm time}\theta=\int\phi(dJ-R_\theta dt)$.
		On a helper path with $G=G_T^{\rm time}\succeq a_n I$, each unit
		vector $v$ has $v^{\mathsf T}G^{-1/2}S$ a centered Poisson integral
		with integrand bounded by $K/\sqrt{a_n}$ and conditional variance
		at most $H$. Its conditional log moment-generating function is
		$\int R_\theta(e^{t w}-1-tw)\,dt'$ with
		$w=v^{\mathsf T}G^{-1/2}\phi(X_{t'})$. The elementary exponential
		series bound $e^z-1-z\le z^2/[2(1-|z|/3)]$ for $|z|<3$
		then gives a two-sided Bernstein tail at
		$\sqrt{2H L_2}+(K/\sqrt{a_n})L_2$ of at most $2e^{-L_2}$.
		This conservative threshold follows by
		Chernoff optimization for the bound $H t^2/(2(1-b|t|/3))$,
		$b=K/\sqrt{a_n}$; it is at least the sub-gamma threshold
		$\sqrt{2H L_2}+bL_2/3$.
		Use a $1/2$-net with at most $5^p$ points and the inequality
		$\|z\|\le2\max_v |v^{\mathsf T}z|$ on this net. The union bound
		is conditional on the helper path; the deterministic dimension and
		constants make it uniform over all paths with the Gram bound.
		Multiply the resulting norm bound for $G^{-1/2}S$ by
		$1/\sqrt{a_n}$ to obtain \eqref{eq:actualgood}. Combining the
		two failure probabilities proves the assertion. The argument is not
		conditioning on a helper process that itself reacts to the unknown
		target marks; such feedback would require a different estimate.
	\end{proof}
	
	\begin{corollary}[Conservative experiments on connected graphs]
		\label{cor:nativeexcitation}
		Take $M$ labelled helper units with exactly $m$ active, and native
		nearest-edge transpositions on any connected graph with strictly
		positive symmetric rates. Keep these helper dynamics autonomous.
		Use independent innovations for a binary target flipping in either
		direction at the same nonnegative degree-at-most-$k$ polynomial rate
		of the helper occupations, bounded by $H$, with known offset if desired.
		For $1\le k\le\min(m,M-m)$, its maximal identifiable polynomial
		space has $p=\binom Mk$ coordinates. All unmarked target and helper
		trajectory experiments in this component are blind to the kernel
		\eqref{eq:slicekernel}; the first-proposal and actual-jump
		experiments of Theorem~\ref{thm:recurrent} recover the restricted
		rate with the stated finite-confidence bounds and no resets.
		For the uniform-sector orthonormal basis one can use $K^2=p$,
		$\pi_{\min}=\binom Mm^{-1}$ and the spectral gap of this finite
		conservative generator in \eqref{eq:mixwait}. The uniform
		nominal design of Corollary~\ref{cor:slicedesign} is realized
		as the long-run empirical distribution of helpers at the recorded
		proposals (and in physical time), starting anywhere in the sector.
		No information about the nonidentifiable coefficient directions
		is supplied by this convergence. The same construction on an
		irreducible reversible native join component recovers its restricted
		additive chart-rate coordinates; if the full join is reachable and
		its invariant law is the global uniform law, the coordinates of
		\eqref{eq:chartinnov} may be used with
		$K^2=\max_x\|\phi(x)\|^2$.
	\end{corollary}
	\begin{proof}
		Connected-edge transpositions generate all permutations of the
		vertices (a transposition of two arbitrary vertices is a product
		of edge transpositions along a connecting path). Thus the sector
		is irreducible; the generator is symmetric, so the invariant law
		is uniform and the finite spectral gap is positive. The rank and
		constant squared basis norm follow from Theorem~\ref{thm:slice}
		and Corollary~\ref{cor:slicedesign}. Equal restricted aggregate
		rates give identical full unmarked laws since the target flip and
		helper laws agree. Conversely, at any positive time each helper state
		$x$ has positive probability. Condition on that state and no helper
		change for a further duration $t>0$. The probability of no target
		jump in this interval is $e^{-tR_\theta(x)}$, identifying the rate
		even at zero. This argument allows the target edge support to vary. The sampled kernel in the preceding
		proof is irreducible with stationary law $\pi_m$; its ergodic theorem
		and the continuous-time ergodic theorem give the long-run distribution
		claims. At the nominal parameter the expected information per
		recorded proposal is asymptotically $4I_p/H^2$, as is the empirical
		average of its conditional information matrices. This is per
		recorded proposal, not per unit elapsed time. For joins, restrict to
		actual reachable states first and choose an orthonormal basis there.
		On the full uniform join Theorem~\ref{thm:separatorgauge} gives
		the specified basis. The excitation proof only uses its bounded
		norm and stationarity of the reachable helper process.
	\end{proof}
	
	\begin{proposition}[Stable sparse recovery under reachability]
		\label{prop:restrictedsparse}
		\textup{(i)}~Let $C$ be a finite reachable component with a positive law $\pi$,
		and let $f_1,\ldots,f_D$ be a known candidate feature library restricted
		to $C$. Write $A\theta=\sum_{j=1}^D\theta_j f_j$ as an element of
		$L^2(\pi)$ and fix a known offset rate $b$. For an integer $s_0\ge1$ define
		\begin{equation}\label{eq:restrictedgain}
			\kappa_{2s_0}=\min_{\|v\|_2=1,\ |\operatorname{supp}v|\le2s_0}
			\|Av\|_{L^2(\pi)}.
		\end{equation}
		If $\kappa_{2s_0}>0$, every signed coefficient vector with at most
		$s_0$ nonzero entries is identified by the restricted rate function.
		If $\kappa_{2s_0}=0$, this fails in the class of all sufficiently small
		signed $s_0$-sparse coefficients about a strictly interior offset
		$0<b<H$ on $C$. In particular this necessity does not require the
		existence of arbitrary unconstrained resets. It need not apply to
		a further restricted sparse class with fixed lower magnitude or
		sign constraints.
		
		\noindent\textup{(ii)}~Suppose an experiment recovers the restricted rate to $L^2(\pi)$
		error at most $\varepsilon$ with probability $1-\delta$. This may be
		the actual-jump experiment of Theorem~\ref{thm:recurrent}, with
		its orthonormal identifiable basis and an autonomous helper chain.
		Assume $\kappa_{2s_0}>0$ and that the true coefficient vector has
		at most $s_0$ nonzero entries and satisfies $\|\theta\|_2\le B_0$.
		Minimize the squared rate discrepancy to this recovered rate over the union of
		$s_0$-sparse coefficient balls of radius $B_0$. The resulting estimate
		satisfies, with the same probability,
		\begin{equation}\label{eq:sparsebound}
			\|\widehat\theta-\theta\|_2\le 2\varepsilon/\kappa_{2s_0}.
		\end{equation}
		One may also enforce the admitted rate bounds in the minimization.
		If the true nonzero magnitudes are at least $w_*$ and
		$\varepsilon<\kappa_{2s_0}w_*/4$, thresholding at $w_*/2$ gives the
		exact support. The theorem establishes inversion on this finite restricted class. Its search
		cost remains unspecified.
		
		\noindent\textup{(iii)}~In particular for the degree-one library $(1,\eta_1,\ldots,\eta_M)$
		on $X_m$, $0<m<M$, $M\ge2$, the full library is not identifiable but
		the unrestricted signed sparse class is identifiable exactly when
		$2s_0<M+1$. For $1\le r\le M$ set
		\[
		c=\frac{m(M-m)}{M(M-1)},\qquad b_2=\frac{m(m-1)}{M(M-1)}.
		\]
		For the uniform sector law the restricted gain at order $r$ satisfies
		\begin{equation}\label{eq:lineargain}
			\kappa_r^2\ge
			\frac{c(1-(r-1)/M)}{1+c+(r-1)b_2}>0.
		\end{equation}
		Here $\kappa_r$ is defined as in \eqref{eq:restrictedgain} with
		support bound $r$. Combined with
		Corollary~\ref{cor:nativeexcitation}, this gives a constructive
		finite-confidence recovery bound from a single conservative helper
		trajectory in a nontrivial sparse, structurally constrained library.
	\end{proposition}
	\begin{proof}
		\textit{(i)}~The minimum in \eqref{eq:restrictedgain} exists since the union
		of the finitely many unit spheres in support subspaces is compact.
		Any difference between two $s_0$-sparse vectors has support at most
		$2s_0$, so positive gain yields injectivity and the inverse Lipschitz
		bound on this class. A zero-gain vector can be split as the difference
		of two vectors with support sizes at most $s_0$. A sufficiently small
		common scaling makes both rate functions admissible about the
		strictly interior offset (the component is finite). This proves
		necessity in the stated signed class. This class-level obstruction leaves open whether a specified parameter or a
		separated sign-restricted subfamily has an indistinguishable competitor.
		
		\noindent\textit{(ii)}~The finite union of closed coefficient balls is compact, so a
		minimizer exists, also with the closed rate bounds imposed.
		For measurability, order the finitely many feasible supports.
		On each support the gain condition makes the squared discrepancy
		strictly convex on the compact convex feasible set. Its unique
		minimizer varies continuously with the recovered rate, by compactness
		and uniqueness. Break ties between supports by the fixed order.
		The chosen minimizer's rate error to the recovered function is no greater than the true vector's
		error, at most $\varepsilon$. The triangle inequality gives
		$\|A(\widehat\theta-\theta)\|_{L^2(\pi)}\le2\varepsilon$; applying the
		restricted gain proves \eqref{eq:sparsebound}. Thresholding follows
		from the coordinatewise error bound. In the trajectory realization the
		Euclidean error of the orthonormal rate coordinates is exactly the
		$L^2(\pi)$ function error. No independent state preparations are
		required for that invocation.
		
		\noindent\textit{(iii)}~In the degree-one example the kernel is the one-dimensional span of
		$s-m$ by Theorem~\ref{thm:slice}. Its nonzero vectors use all
		$M+1$ coordinates. Hence the exact sparsity condition follows. For a
		support of $t$ helpers not containing the intercept, the Gram matrix
		has diagonal $m/M$, off-diagonal $b_2$, and is $c I+b_2\mathbf1\mathbf1^{\mathsf T}$;
		its minimum eigenvalue is at least $c$. If the intercept is present
		and $t\ge1$, the helper-contrast space has eigenvalue $c$, and the
		remaining two-dimensional Gram block is
		\[
		\begin{pmatrix}1&(m/M)\sqrt t\\
			(m/M)\sqrt t&c+tb_2\end{pmatrix}.
		\]
		Its determinant is $c(1-t/M)$, since $b_2-(m/M)^2=-c/M$.
		Its trace is $1+c+tb_2$. The smallest eigenvalue is at least the
		determinant divided by the trace. For a support of size at most $r$
		with an intercept, $t\le r-1$; the displayed bound decreases in $t$.
		An intercept alone has eigenvalue one. Together these cases prove
		\eqref{eq:lineargain}. The constants can depend on $M,m,s_0$;
		no population-uniform conditioning assertion is made.
	\end{proof}
	
	\subsection{Optimal allocation under reachability constraints}
	\label{sec:flowdesign}
	To charge for travel between preparations, we optimize information over
	occupation flows as in average-reward Markov control~\cite{Puterman1994}.
	
	\begin{theorem}[Optimal design under reachability constraints]
		\label{thm:flowdesign}
		\textup{(i)}~Let $C$ be a finite fully observed preparation-state space with
		nonempty finite menus $A(x)$, and $P(y\mid x,a)$ known
		parameter-independent preparation transition probabilities. All
		operations, including travel without measurement, count as one
		step. Given $x,a$, a measurement (if present) is Bernoulli of mean
		$R_{x,a}(\theta)/H$ with known affine rate in an open parameter domain.
		The next preparation-state draw is conditionally independent of the
		measurement and parameter given $x,a$. A travel-only action gives no
		parameter information. Policies may depend on the retained histories
		and choose among the admitted actions. Assume the union of the
		preparation transition supports is strongly connected on $C$, and
		fix a nominal parameter with interior probabilities for every
		measurement. Let $J_{x,a}=u_{x,a}u_{x,a}^{\mathsf T}$, with the
		standardized feature of Theorem~\ref{thm:design}, or $J_{x,a}=0$
		for travel-only operations. Consider the compact occupation polytope
		\begin{equation}\label{eq:flowpoly}
			\mathcal W=\left\{w\ge0:\ \sum_{x,a}w_{x,a}=1,\quad
			\sum_a w_{y,a}=\sum_{x,a}w_{x,a}P(y\mid x,a)\ \ (y\in C)\right\},
		\end{equation}
		and $I(w)=\sum w_{x,a}J_{x,a}$. Suppose some $I(w)$ is positive
		definite in the identifiable coordinates. The closure of the
		asymptotically achievable nominal expected information matrices per
		step is exactly $\{I(w):w\in\mathcal W\}$. This holds for any fixed
		initial preparation state. More precisely all subsequential
		limits of expected information per step for arbitrary common policies
		belong to this set; each point is approximable arbitrarily closely
		by long runs of stationary randomized policies with an irreducible
		preparation chain. A positive-flow optimizer with irreducible
		preparation chain is itself attained in the long-run limit.
		
		\noindent\textup{(ii)}~The determinant-optimal information matrix is the maximizer of
		$\log\det I(w)$ on $\mathcal W$ with $I(w)>0$. A feasible $w_*$
		with positive definite matrix is optimal if and only if, writing
		$s_{x,a}=\operatorname{tr}(I(w_*)^{-1}J_{x,a})$,
		\begin{equation}\label{eq:flowcrit}
			\max_{w\in\mathcal W}\sum_{x,a}w_{x,a}s_{x,a}=p.
		\end{equation}
		Equivalently, there is a potential $v:C\to\mathbb R$ with
		\begin{equation}\label{eq:flowdual}
			s_{x,a}\le p+v(x)-\sum_yP(y\mid x,a)v(y)
			\qquad(x\in C,\ a\in A(x)).
		\end{equation}
		On positive entries of $w_*$ this inequality is equality. These
		conditions replace the unconstrained maximum-sensitivity test;
		individual actions can have sensitivity greater than $p$ if reaching
		or repeating them requires uninformative operations. The criterion concerns information per admitted step at the nominal parameter.
		Charging physical time or reset costs changes the objective.
	\end{theorem}
	\begin{proof}
		\textit{(i)}~For a run of $n$ steps let $w_n(x,a)$ be the expected number of
		uses of $x,a$ divided by $n$, at the nominal parameter. The
		conditional score of each measurement is centered and has covariance
		$J_{x,a}$; action-selection probabilities under a common policy and
		preparation transitions are parameter-independent conditional on
		the observed history. Therefore the total score is a martingale
		sum and its covariance divided by $n$ is $I(w_n)$, also for adaptive
		policies. The empirical expected flow equations have an error
		exactly $(\Prob\{X_0=y\}-\Prob\{X_n=y\})/n$ on the outgoing-minus-
		incoming side, by telescoping. Compactness implies the upper claim.
		
		Choose a policy assigning positive probability to every admitted
		action. Strong connectivity makes its finite preparation chain
		irreducible, with positive stationary distribution, giving a strictly
		positive feasible flow $w^0$. Given any feasible $w$, use
		$w^\varepsilon=(1-\varepsilon)w+\varepsilon w^0$. Its state marginal
		$d^\varepsilon(x)=\sum_a w^\varepsilon_{x,a}$ is positive, and the
		stationary policy $w^\varepsilon_{x,a}/d^\varepsilon(x)$ has invariant
		law $d^\varepsilon$ by \eqref{eq:flowpoly}. It is irreducible
		and its expected average counts converge to $w^\varepsilon$ from
		any initial state by the finite ergodic theorem (periodicity is
		harmless for Ces\`aro averages). This proves achievability in
		closure by letting $\varepsilon\downarrow0$ after a long run. The
		same argument gives attainment for an irreducible optimizer.
		Without strong connectivity or an accessible recurrent realization,
		the flow equations alone need not give achievability from the initial
		state.
		
		\noindent\textit{(ii)}~Continuity of the determinant on the compact polytope and the
		positive definite feasible matrix guarantee a positive definite
		maximizer. For $w_*$ the directional derivative of $\log\det$ along
		$w-w_*$ is $\operatorname{tr}(I(w_*)^{-1}(I(w)-I(w_*)))$
		$=\sum w_{x,a}s_{x,a}-p$. Concavity and this derivative give the
		necessary and sufficient condition \eqref{eq:flowcrit}; equality
		holds at $w_*$. The linear program in that condition is feasible
		and bounded. Its dual, with scalar $c$ for normalization and
		potential $v$ for the balance equations, is to minimize $c$
		subject to $s_{x,a}\le c+v(x)-\sum_yP(y\mid x,a)v(y)$.
		Finite-dimensional linear-programming duality gives an attained
		dual optimum $c=p$ exactly in the optimal case, yielding
		\eqref{eq:flowdual}. Summing the inequality against $w_*$
		cancels the potential and leaves equality; each positive entry
		must therefore saturate it. Conversely summing any such potential
		bound against a feasible flow gives \eqref{eq:flowcrit}.
	\end{proof}
	
	\begin{example}[Information cost of preparation travel]
		\label{ex:travel}
		Take a reference preparation state $o$ and $p$ measurement states
		$x_i$ for $p$ distinct identifiable rate coordinates. A selected
		native excursion from $o$ to $x_i$ and back has exactly $\ell_i\ge2$
		admitted steps, of which exactly one is the measurement at $x_i$;
		all other steps are uninformative. Intermediate states on these
		routes are disjoint, and there is no choice to stay at a measurement
		state. The available excursions are the only operations, with the
		choice made at $o$. Suppose the standardized feature there is the
		$i$th Euclidean unit vector, so $J_i=e_ie_i^{\mathsf T}$. This is
		realizable at nominal rate $H/2$ with rate feature $(H/2)e_i$ and
		small unknown coefficients. Native reachability may, for instance,
		be encoded by an admitted finite preparation coordinate whose
		allowed changes are exactly the successive excursion edges.
		
		If the excursion is selected with probabilities $f_i$ at $o$, the
		occupation balance forces each step of route $i$ to have weight
		$f_i/(\sum_j f_j\ell_j)$, and the information is diagonal with
		entries these weights. More generally every feasible flow has
		route measurement weights $w_i\ge0$ satisfying $\sum_i\ell_i w_i=1$.
		The exact determinant optimum is
		\[
		w_i=\frac1{p\ell_i},\qquad f_i=\frac{\ell_i^{-1}}{\sum_j\ell_j^{-1}},
		\qquad \det I_* =\frac1{p^p\prod_i\ell_i}.
		\]
		Indeed maximizing $\prod_i w_i$ under the displayed constraint is
		equivalent to maximizing $\prod_i(\ell_i w_i)$ on the unit simplex,
		whose unique maximum has equal entries. The freely reset, per-measurement
		optimum has determinant $p^{-p}$. Thus the native travel constraint
		reduces the optimal determinant by a factor $\prod_i\ell_i$ when
		all operations are charged equally. The optimal sensitivity of
		measurement $i$ is $p\ell_i>p$, consistent with the flow criterion
		but incompatible with the independent-reset criterion. The native
		routes can be very unequal in length: the optimum balances the
		fraction of total steps committed to each excursion, not the number
		of measurements. This example compares per-step information, not
		per-trial reset-free waiting times in Section~\ref{sec:design}.
	\end{example}
	
	\subsection{Information from partial observations}
	\label{sec:partial}
	Under partial observation, use Definition~\ref{def:experiment}. A
	letter $z$ combines the recorded outcome with the new readout. Let $T_{az}$
	be its nonnegative instrument matrix, summing unrecorded outcomes, and $M_c$
	the initial readout masks when retained. Keep the given preparations, common
	actions and observed-history policies on reachable states. An unknown
	architecture may itself be a hidden state.
	
	\begin{theorem}[Local recovery from finite words]
		\label{thm:wordrank}
		Consider two such models with $n$ and $n'$ fine states, specified initial laws,
		a common retained alphabet and common admitted experiment menus. Their retained
		transcript laws agree under every common finite retained-history policy if and
		only if their word probabilities agree through operator length $n+n'-1$. Count
		each readout multiplier as a letter. Each model uses its own admitted states. The test requires no identification of
		hidden labels across models.
		
		For a $C^1$ parameter family on a fixed $n$-state admitted space,
		write $p_w(\theta)=\mu_\theta T_w^\theta\one$ for each word
		probability, where the alphabet includes the retained readout
		multipliers if needed. At an interior parameter $\theta_0$, all
		first-order observable directions are spanned by
		\begin{equation}\label{eq:wordrank}
			E_{\rm obs}(\theta_0)=\operatorname{span}
			\{\nabla p_w(\theta_0): |w|\le 2n-1\}.
		\end{equation}
		This is the span of the gradients of all finite transcript probabilities,
		including adaptive experiments. If $p=\dim\theta$ and the span is full,
		choose $p$ words with nonsingular Jacobian $J$ at $\theta_0$ and let
		$\sigma>0$ be its smallest singular value. On a sufficiently small
		closed parameter ball centered at $\theta_0$, their joint signature
		$F(\theta)$ satisfies
		\begin{equation}\label{eq:wordgain}
			\|F(\theta)-F(\theta')\|_2\ge(\sigma/2)\|\theta-\theta'\|_2.
		\end{equation}
		Suppose the true parameter lies on this ball and each word probability can be
		measured with $m$ fresh repetitions of its own admitted experiment. If $m\ge
		(2\eta^2)^{-1}\log(2p/\delta)$, a minimum-distance fit on the ball has error at
		most $4\sqrt p\,\eta/\sigma$ with probability at least $1-\delta$.
		No independent-reset contract is inferred from reachability alone.
	\end{theorem}
	\begin{proof}
		The first assertion is the disjoint-union construction of
		Theorem~\ref{thm:predictive}, with initial difference row
		$(\mu,-\mu')$ and block-diagonal letters. The generated word space
		stabilizes in at most $n+n'-1$ strict increases. Word probabilities
		are cylinder probabilities or their marginals; common retained-history
		policy factors multiply the corresponding cylinder probabilities.
		This gives the claimed equivalence, including randomized choices.
		
		Fix a direction $h$ and denote directional derivatives at $\theta_0$
		by dots. Replace each letter by the signed block operator
		\[
		\widehat T=\begin{pmatrix}T&0\\ \dot T&T\end{pmatrix},\qquad
		\widehat{\one}=\binom{\one}{0},\qquad
		\widehat\mu=(\dot\mu,\mu).
		\]
		By the product rule $\widehat\mu\widehat T_w\widehat{\one}=\dot p_w$,
		including the empty word. The span argument is purely linear and does
		not require the new block matrices to be stochastic or positive.
		Thus if the directional derivatives vanish up to length $2n-1$, they
		vanish at every length. The converse is immediate. Equality of
		annihilators proves \eqref{eq:wordrank}; again adaptive cylinder
		probabilities multiply by parameter-independent policy factors.
		If a word involves omitted readouts, its probability is estimated by
		recording the corresponding marginal event in its actual experiment.
		
		Continuity of the derivative gives a convex ball on which
		$\|DF(\theta)-J\|\le\sigma/2$. Integration along the segment between
		two parameters proves \eqref{eq:wordgain}. Independent Bernoulli
		indicators of the chosen words and Hoeffding's inequality give
		simultaneous coordinate errors at most $\eta$ with probability at
		least $1-\delta$. A minimum-distance fit exists by compactness.
		Its signature is within $2\sqrt p\,\eta$ of the true signature by
		the triangle inequality and optimality. Equation~\eqref{eq:wordgain}
		gives the stated parameter bound. The fit uses the known model family and measures local identifiability and
		conditioning. Finding a global inverse is a different task. A vanishing first derivative alone does not exclude
		higher-order identifiability at a singular parameter.
	\end{proof}
	
	\begin{theorem}[Missing information and observable directions]
		\label{thm:missing}
		Fix a finite admitted experiment with a common retained-history policy,
		and let $C$ be its complete transcript, including the hidden states
		and marks, while $O=o(C)$ is the retained transcript including actions.
		For a $C^1$ model with common finite support in a parameter neighborhood,
		let $S_C=\nabla_\theta\log P_\theta(C)$ be the complete score. Then
		\begin{align}
			S_O&=\Ex_\theta[S_C\mid O],\label{eq:score}\\
			I_C-I_O&=\Ex_\theta\operatorname{Cov}_\theta(S_C\mid O)\succeq0.
			\label{eq:missing}
		\end{align}
		For a direction $h$, $h^{\mathsf T}I_Oh=0$ exactly when
		$\Ex[h^{\mathsf T}S_C\mid O]=0$ almost surely. There is no information
		loss in that direction precisely when $h^{\mathsf T}S_C$ is a retained
		transcript function, up to null sets. For two parameter values with
		common support the exact relative-entropy loss is
		\begin{equation}\label{eq:missingkl}
			D(P_C^\theta\Vert P_C^{\theta'})-D(P_O^\theta\Vert P_O^{\theta'})
			=\Ex_\theta D(P^\theta_{C\mid O}\Vert P^{\theta'}_{C\mid O}).
		\end{equation}
		For dominated path laws on standard Borel spaces assume the
		likelihoods admit differentiation under integration and have
		square-integrable scores. The score and covariance identities still
		hold. For path laws with $P_C^\theta\ll P_C^{\theta'}$ use the
		additive chain rule. Complete relative entropy equals observed
		relative entropy plus the expected conditional relative entropy.
		Subtraction in \eqref{eq:missingkl} requires finite observed
		relative entropy. For all finite controlled experiments in Theorem~\ref{thm:wordrank},
		the intersection of their observed Fisher null spaces is exactly
		$E_{\rm obs}(\theta_0)^\perp$. A finite menu of independent admitted
		experiments with positive allocations attains this common identifiable
		first-order rank. It suffices to include experiments for a basis of
		at most $\dim E_{\rm obs}$ word gradients.
	\end{theorem}
	\begin{proof}
		Differentiation of the finite sum of complete probabilities over a
		retained fiber gives \eqref{eq:score}. Both scores have mean zero
		by normalization. The conditional covariance decomposition proves
		\eqref{eq:missing} and its directional equality criterion.
		Factoring the likelihood ratio into marginal and conditional factors
		gives \eqref{eq:missingkl}. Under the stated dominated
		path-law hypotheses, differentiating the expectation of each
		bounded retained test gives the score identity by conditional
		expectation. Disintegration gives the same likelihood factorization.
		Each log likelihood ratio has integrable negative part under its
		numerator law, by $-t\log t\le1/e$ on $0<t\le1$. This bound also
		applies conditionally, so the additive identity permits infinite
		positive parts. These are the score and
		expected-information forms of the classical missing-information
		principle (cf.~\cite{Louis1982}). For the marked continuous-time
		laws of Theorem~\ref{thm:reachable}, the complete score is the
		compensated jump integral there (plus an initial score if the initial
		law is unknown and differentiable). Conditioning gives the partial
		path score; replacing the complete rate by a naive averaged rate need
		not give the observed information.
		
		For a finite experiment the quadratic form is the sum over positive
		probabilities of squared directional probability derivatives divided
		by their probabilities. Zero-probability events have zero first
		derivative at the interior parameter, by nonnegativity. Thus a
		vanishing form is equivalent to annihilation of its retained cylinder
		gradients. By Theorem~\ref{thm:wordrank}, these annihilators over
		all experiments intersect in exactly the displayed complement.
		A basis of word gradients is obtained from the finite list there;
		observing each full associated experiment gives at least the
		information of its Bernoulli marginal. For independent experiments,
		information adds and the null space of a positive weighted sum of
		positive semidefinite matrices is the intersection of the null spaces.
		A finite experiment attains the rank. The argument leaves the size of the
		positive eigenvalues uncontrolled. Conditional equality of the complete
		laws given observations in \eqref{eq:missingkl} is a stronger
		comparison of parameters than a Fisher equality at one point.
	\end{proof}
	
	Example~\ref{ex:hidden-irreversibility} loses all information about the bias when marks
	are hidden. Selective interventions can enlarge the observed span.
	Parameter-dependent supports or action sets require new tests.
	
	\Needspace{14\baselineskip}
	
	\section{Hidden package states, filtering and adaptive control}\label{sec:latent}
	An observer may see the effect of a package update without seeing which
	interaction was active. We study what can be learned from the timing of
	those effects and how interventions change the information available
	for later decisions.
	
	\subsection{Stability of conditional predictions}
	\label{sec:filter}
	With partial observations the current prediction depends on a conditional law.
	For a known model, we first bound the effect of changes in the parameters and
	of discarding a distant part of the history.
	
	\begin{theorem}[Filter derivatives and finite-memory error]
		\label{thm:filter}
		\textup{(i)}~Work at an interior parameter of the differentiable
		finite model in Theorem~\ref{thm:wordrank} with a common policy.
		For the retained matrices $T_{az}^\theta$, a posterior row law $b$
		and its directional derivative $d$ at a fixed positive-probability
		history obey, for $T=T_{az}^\theta$, $p=bT\one>0$,
		\begin{align}
			b^+&=bT/p,& \dot p&=(dT+b\dot T)\one,\nonumber\\
			d^+&=(dT+b\dot T)/p-b^+\dot p/p.
			\label{eq:tangentfilter}
		\end{align}
		The initial readout is treated by the same normalization. The
		observed score is the sum of the initial readout score and the
		successive conditional scores $\nabla\log p$ (common randomized action
		factors contribute no score). The latter are martingale differences;
		observed information is the sum of their expected conditional
		covariances, with the initial readout information added.
		
		\noindent\textup{(ii)}~For a fixed known parameter, suppose that along every retained word
		in a declared class, the compatible hidden sets $F_0,F_1,\ldots$
		are determined by the retained history, not by the initial prior.
		Suppose each word of $\ell$ steps can be partitioned into $j$ consecutive
		blocks, whose products, restricted to the corresponding endpoint
		sets, have every entry in $[m,M]$ for common $0<m\le M$; these
		restrictions must account for all admissible intermediate paths.
		For a word with such a partition, the two filters from any priors on
		$F_0$ satisfy
		\begin{equation}\label{eq:filterforget}
			\|b_{\ell}-\widetilde b_{\ell}\|_{\rm TV}
			\le(1-m/M)^j.
		\end{equation}
		Suppose this holds for every compatible suffix of $j$ blocks and the compatible
		starting fiber is retained. Start with any prior on that fiber and use only the
		suffix. The conditional total variation error in predicting the next outcome is
		at most $\varepsilon_j=(1-m/M)^j$.
		In an experiment of $J$ future prediction steps (using exact filtering
		until the suffix is available), the full retained transcript discrepancy
		is bounded by $\min(1,J\varepsilon_j)$ uniformly over common
		retained-history policies. The same posterior discrepancy controls the
		law of any common continuation from the given history. The estimate
		concerns forgetting of priors at a known parameter, not parameter
		identification or stability of a derivative filter.
	\end{theorem}
	\begin{proof}
		\textit{(i)}~Bayes' formula gives the first identity and its derivative gives the
		second line of \eqref{eq:tangentfilter}. Factoring the retained
		likelihood into successive conditional probabilities gives the score
		sum. The conditional mean of each new score is zero by
		differentiating $\sum_z p_z=1$. A zero conditional probability
		has zero derivative at an interior parameter by nonnegativity.
		Conditioning on the selected action includes independent policy
		randomization if present. Orthogonality
		of successive martingale differences gives the information sum.
		
		\noindent\textit{(ii)}~For forgetting, fix the complete retained word and its block products
		$B_i$, relabeling the compatible sets at successive block boundaries
		as $F_0,\ldots,F_j$. Each $B_i$ goes from $F_{i-1}$ to $F_i$. The fixed actions
		are exactly those recorded along that word. Define positive backward
		messages $h_j=\one$, $h_{i-1}=B_i h_i$. Conditional on the word, the
		block-endpoint hidden chain has stochastic transitions
		\[
		Q_i(x,y)=\frac{B_i(x,y)h_i(y)}{h_{i-1}(x)}.
		\]
		Its starting law is the prior tilted by $h_0$ and normalized. The
		matrices $Q_i$ do not depend on that prior. The positivity bounds give
		$Q_i(x,y)\ge(m/M)h_i(y)/\sum_{v\in F_i}h_i(v)$.
		Splitting off this common probability mass proves the total variation
		contraction $1-m/M$ for each block; the two tilted starting laws have
		distance at most one. Iteration proves \eqref{eq:filterforget}.
		This finite posterior-kernel argument is related to the classical
		filter-forgetting construction of \cite{DoucEtAl2009}.
		
		The distribution of a retained continuation, including common adaptive
		action choices, is a stochastic kernel applied to the posterior of
		the current hidden state. It cannot increase total variation. In
		particular the next prediction from the suffix differs by at most
		$\varepsilon_j$ on every compatible history. Use maximal coupling of
		these conditional predictions successively: until the first discrepancy
		the actions are the same and the conditional error bound applies.
		The failure probability is at most $J\varepsilon_j$. Incompatible
		histories of the approximate law can be assigned arbitrary admitted
		continuations, since they already count as discrepancies. This proves
		the claim. The positivity hypothesis is on actual compatible block
		matrices, not on all structurally possible states. Conservation, zero-probability branches and deterministic formation constraints
		can violate this hypothesis and limit the scope of the mixing estimate.
	\end{proof}
	
	\subsection{Inferring a hidden selector from package updates}
	\label{sec:hidden-switching}
	Take one package carrier $K$ with selector bit $A$ and target bit $B$.
	Set $\mathsf L(K)=\mathsf R(K)=\{0,1\}^2$, admit every pair and observe
	only $B$. Independently of $B$, the selector jumps from $0$ to $1$ at
	rate $a>0$ and back at $b>0$. A target flip occurs at rate $r_A$ and
	leaves $A$ unchanged. We count these Markov-modulated Poisson
	events~\cite{Ramesh1995} in three disjoint bins.
	
	\begin{theorem}[Four latent parameters from counts]
		\label{thm:latent}
		Let $\kappa=a+b$, $p=a/\kappa$ and $d=r_1-r_0>0$, using the convention
		that state $1$ has the higher rate. Suppose $0<r_0<r_1$ and the
		selector is initialized in its stationary Bernoulli law of parameter
		$p$. Let $N_t$ count actual target flips and let $Z_j$ be the number
		of flips in $[jh,(j+1)h)$ divided by $h>0$. Write
		\[
		\mu=\Ex Z_0,\quad C_1=\operatorname{Cov}(Z_0,Z_1),\quad
		C_2=\operatorname{Cov}(Z_0,Z_2),\quad
		T_3=\Ex\prod_{j=0}^2(Z_j-\mu).
		\]
		With $q=e^{-\kappa h}$ and $F=(1-q)^2/(\kappa h)^2$, the exact
		moment identities are
		\begin{align}
			\mu&=r_0+dp,& C_1&=d^2p(1-p)F,\nonumber\\
			C_2&=q C_1,& T_3&=d^3p(1-p)(1-2p)qF.
			\label{eq:latentmoments}
		\end{align}
		The stationary three-bin law determines all four rates up to exchange
		of the hidden labels. The explicit inverse is
		\begin{align}
			q&=C_2/C_1,& \kappa&=-h^{-1}\log q,& v&=C_1/F,\nonumber\\
			w&=T_3/C_2,& d&=\sqrt{w^2+4v},& p&=(1-w/d)/2,\nonumber\\
			r_0&=\mu-dp,& r_1&=\mu+d(1-p),& (a,b)&=(\kappa p,\kappa(1-p)).
			\label{eq:latentinverse}
		\end{align}
		The inversion is continuously differentiable in a neighborhood of
		any admitted moment vector in the stated nondegenerate range. The
		observable count intensity conditioned on the retained history is
		$r_0+dP_{t-}$, where $P_t$ is the posterior probability of selector
		state $1$. Between recorded flips and at a flip, respectively,
		\begin{equation}\label{eq:countfilter}
			\dot P=a(1-P)-bP-dP(1-P),\qquad
			P^+=\frac{r_1P^-}{r_0+dP^-}.
		\end{equation}
		For this filter take only the count history and the specified selector
		prior, with no extra informative target-state initialization. If $r_0=r_1$,
		the count is an ordinary Poisson process and carries no information
		about the selector rates, irrespective of the number of observations.
	\end{theorem}
	\begin{proof}
		Generate selector transitions autonomously and target flips by
		independent innovations. Conditional on the selector path, target
		flip intensities do not depend on the current target bit, so the count
		has independent Poisson increments with means $\int r_{A_t}\,dt$.
		The count law does not depend on the initial target bit. In particular
		on disjoint intervals the expectation of a product with one
		normalized count per interval equals that of the product of the
		corresponding interval-average intensities. Put $X_t=A_t-p$.
		The two-state transition matrix gives
		$\Ex[X_t\mid A_s]=e^{-\kappa(t-s)}X_s$ for $s\le t$.
		Since $X_t^2=p(1-p)+(1-2p)X_t$, stationarity yields, for
		$s<t<u$,
		\[
		\Ex X_sX_t=p(1-p)e^{-\kappa(t-s)},\qquad
		\Ex X_sX_tX_u=p(1-p)(1-2p)e^{-\kappa(u-s)}.
		\]
		The intensity is $\mu+dX_t$. Integrating the covariance across
		bins $0,1$ yields $h^{-2}\int_0^h\int_h^{2h}e^{-\kappa(t-s)}dt\,ds=F$.
		Moving the second bin one step further multiplies by $q$.
		The middle bin in the three-point formula contributes its length
		$h$, giving the third identity in \eqref{eq:latentmoments}.
		Center each factor at the unconditional stationary mean $\mu$.
		Conditional independence then replaces each factor by its
		interval-average intensity minus $\mu$, with no coincident-bin
		Poisson variance. Since
		$C_1,C_2>0$ and $0<q<1$, the divisions are legitimate. The algebra
		$v=d^2p(1-p)$, $w=d(1-2p)$ gives $w^2+4v=d^2$, proving
		\eqref{eq:latentinverse} and its local differentiability.
		A hidden-label exchange preserves the conditional count law, so
		ordering the rates is a comparison convention, not discovery of a
		physical label.
		
		For the filter, with no new count over $dt$, the unnormalized row
		posterior is multiplied by $I+(Q-\operatorname{diag}(r_0,r_1))dt$
		up to $o(dt)$, where $Q$ is the selector generator. Normalizing
		subtracts the corresponding mean killing rate. The state-one
		coordinate has derivative $a(1-P)-bP-r_1P+(r_0+dP)P$, giving
		\eqref{eq:countfilter}. At a jump Bayes' rule weights the two
		coordinates by their rates. The next infinitesimal count probability
		is $(r_0+dP)dt+o(dt)$, proving the conditional intensity formula.
		Equal rates remove the selector from this construction altogether.
	\end{proof}
	
	\begin{theorem}[Latent recovery from one trajectory]
		\label{thm:latentstat}
		Fix $h>0$ and a known compact parameter class in the ordered coordinates
		$(\kappa,p,r_0,r_1)$ with $\kappa\ge\kappa_*>0$, $p\in[p_*,1-p_*]$
		for $p_*>0$, $r_1-r_0\ge d_*>0$, and $0<r_0<r_1\le H$. No
		stationary initialization is required. Define the stationary raw
		moment vector
		\[
		F_{\rm raw}(\theta)=\Ex_\theta(Z_0,\ Z_0Z_1,\ Z_0Z_2,\ Z_0Z_1Z_2).
		\]
		There exists a finite constant $L_*$ depending only on this class and
		$h$ such that
		\begin{equation}\label{eq:latentstab}
			\|\theta-\theta'\|_2\le L_*\|F_{\rm raw}(\theta)-F_{\rm raw}(\theta')\|_2.
		\end{equation}
		For $0<\eta\le1$, $0<\delta<1$, let
		\begin{align*}
			B_2&=\max(1,H^2+H/h),\\
			L&=\max\{1,\lceil Hh(e-1)+2\log(2\sqrt{3B_2^3}/\eta)\rceil\},\\
			C_L&=\max(1,L/h)^3,\\
			n&=\left\lceil\frac{2C_L^2}{\eta^2}\log(16/\delta)\right\rceil,
			&u&=\kappa_*^{-1}\log(2n/\delta).
		\end{align*}
		Observe $n$ successive blocks of length $3h$ separated by gaps $u$,
		with an initial wait $u$. In each block replace its normalized counts
		by the clipped counts $\min(N_j,L)/h$ (where $N_j$ is that bin's
		count). Let $\widehat F$ be the vector of empirical raw moments
		formed from these clipped counts. A minimum-distance fit on the
		known compact class using $\widehat F$ satisfies
		\begin{equation*}
			\Pr_\theta(\|\widehat\theta-\theta\|_2\le4L_*\eta)\ge1-\delta.
		\end{equation*}
		The total physical horizon is $n(3h+u)$. This uses only the actual
		target flip times or their bin counts, along one continuing trajectory.
		Neither hidden-state observation nor independent resets are required.
		The bounds are sufficient, not optimal.
	\end{theorem}
	\begin{proof}
		The stationary raw moments $m_{1},m_{01},m_{02},m_{012}$ give
		$\mu=m_1$, $C_i=m_{0i}-\mu^2$ and
		$T_3=m_{012}-\mu(2m_{01}+m_{02})+2\mu^3$. This is a polynomial
		map. On the compact parameter class, $q,C_1,C_2,v$ and $d$ are
		bounded away from zero, $q$ is bounded away from one, and all
		moment entries are bounded. The inverse in \eqref{eq:latentinverse}
		is smooth on an open neighborhood of the compact moment image,
		including points not on that image. To get a uniform Lipschitz
		constant, use bounded derivatives on a sufficiently small closed
		neighborhood of the image for pairs with distance less than its
		width; for the remaining pairs divide the parameter diameter by that
		width. This proves \eqref{eq:latentstab}, with the same reasoning
		for the polynomial conversion from raw moments. This inverse conditioning constant may deteriorate at degeneracy.
		
		Conditional on any selector path, the three counts have Poisson
		means at most $Hh$. Their normalized second moments are at most
		$B_2$; disjoint bins are conditionally independent. The second
		moment of any of the four raw products is therefore at most $B_2^3$.
		A Chernoff bound at exponent one gives, for each bin,
		$\Pr(N_j>L)\le \exp(Hh(e-1)-L)$, uniformly over all initial laws.
		Clipping decreases each nonnegative product; by Cauchy--Schwarz,
		its stationary expectation changes by at most
		$\sqrt{3B_2^3}\exp((Hh(e-1)-L)/2)\le\eta/2$.
		Every clipped product lies in $[0,C_L]$.
		
		The autonomous two-state selector transition at time $u$ has total
		variation distance at most $e^{-\kappa u}$ from stationarity, from
		any starting state. Conditional on all prior recorded block counts,
		the next starting selector has a mixture of such rows. Future count
		blocks are a kernel of that selector law, independent of the initial
		target bit. Thus the joint law of the $n$ blocks is within
		$n e^{-\kappa_*u}\le\delta/2$ in total variation of $n$ independent
		stationary blocks: couple sequentially using the conditional law of
		the next block and the stationary block law. This applies also to
		the first block after the initial wait. Under the independent law,
		Hoeffding's inequality and a union bound over four coordinates give
		probability at most $8\exp(-n\eta^2/(2C_L^2))\le\delta/2$ of a
		clipped-mean error exceeding $\eta/2$. Transfer by the preceding
		coupling and add clipping bias. With probability at least $1-\delta$,
		$\|\widehat F-F_{\rm raw}(\theta)\|_\infty\le\eta$.
		A minimum-distance fit exists by compactness. Its signature differs
		from the true one by at most $2\sqrt4\,\eta=4\eta$. Use
		\eqref{eq:latentstab}. The physical rate parameters $(a,b)$
		are smooth functions of the recovered coordinates on the class and
		inherit finite-confidence bounds with their corresponding Lipschitz
		constants. This proof does not model the nonstationary target flip
		sequence itself as independent; only separated count blocks are
		compared with independent stationary blocks.
	\end{proof}
	
	\begin{proposition}[Quartic cost of weak modulation]
		\label{prop:latentdetect}
		In the stationary selector experiment of Theorem~\ref{thm:latent},
		compare the retained count law $P_d^T$ on $[0,T]$ to the homogeneous
		Poisson law $P_0^T$ of the same mean rate $\mu=r_0+dp$. Assume the
		only retained observations are the counts (including event times)
		and any retained initial target bit has the same law in both
		models, independent of the selector and counting innovations. Then
		\begin{equation*}
			D(P_d^T\Vert P_0^T)\le\frac{Td^4}{32\kappa r_0\mu},\qquad
			\|P_d^T-P_0^T\|_{\rm TV}\le
			\sqrt{\frac{Td^4}{64\kappa r_0\mu}}.
		\end{equation*}
		To estimate the binary model label with maximal expected absolute
		error at most $1/4$ therefore requires
		$T\ge16\kappa r_0\mu/d^4$. The same lower bound applies to total
		deterministic observed time for a product of independently initialized
		stationary count experiments. It need not apply to experiments
		retaining the selector, to extra interventions, or to stopping-time
		costs.
		
		Conversely fix $h>0$, and consider the two specified simple hypotheses
		above with common known mean $\mu$. Put $B=H/h+H^2$ with $r_1\le H$,
		\[
		V=B^2+\frac{4BH^2}{1-e^{-2\kappa h}},\qquad
		C_1=d^2p(1-p)F.
		\]
		Use $n$ consecutive disjoint two-bin blocks and the average of
		$(Z_{2j}-\mu)(Z_{2j+1}-\mu)$, $0\le j<n$. A threshold at $C_1/2$
		has both error probabilities at most $1/4$ when
		$n\ge16V/C_1^2$. Thus for fixed $\kappa,p,\mu>0$ with $0<p<1$,
		as $d\downarrow0$ and $r_0=\mu-dp$, the required deterministic
		observation time for this two-model test has order $d^{-4}$.
		The bound concerns detection of a latent rate contrast. The sharp rate for
		estimating all four parameters jointly remains undetermined by this bound.
	\end{proposition}
	\begin{proof}
		Use the filter of \eqref{eq:countfilter} with stationary prior
		$P_0=p$ (here $P_t$ in the filter is a probability, not the path-law
		notation $P_0^T$). Write $\widehat r_t=r_0+dP_{t-}$. In compensated
		form the posterior satisfies
		\[
		dP_t=-\kappa(P_t-p)dt+
		\frac{dP_{t-}(1-P_{t-})}{\widehat r_t}
		(dN_t-\widehat r_tdt).
		\]
		The generator between events and the jump update give this identity
		by direct substitution. By the jump product formula and the count
		compensator, $m(t)=\Ex(P_t-p)^2$ obeys
		\[
		m'(t)=-2\kappa m(t)+
		\Ex\frac{d^2P_t^2(1-P_t)^2}{r_0+dP_t}
		\le-2\kappa m(t)+\frac{d^2}{16r_0},\qquad m(0)=0,
		\]
		for almost every $t$. Hence $m(t)\le d^2/(32\kappa r_0)$.
		The count likelihood relative to the constant intensity $\mu$ is
		the exponential of $\int\log(\widehat r_t/\mu)dN_t-
		\int(\widehat r_t-\mu)dt$. This follows by the conditional
		hazard factorization; bounded strictly positive intensities justify
		expectation with the compensator. The scalar inequality
		$x\log(x/y)-x+y\le(x-y)^2/y$ for $x,y>0$ follows from
		$\log z\le z-1$. Therefore
		\[
		D(P_d^T\Vert P_0^T)\le\mu^{-1}\int_0^T\Ex(\widehat r_t-\mu)^2dt
		\le\frac{Td^4}{32\kappa r_0\mu}.
		\]
		Pinsker's inequality gives the total variation bound. The two-model
		absolute-error inequality of Theorem~\ref{thm:radius} forces
		total variation at least $1/2$ for maximal error $1/4$. Relative
		entropy adds for independent stationary repetitions, proving also
		the stated deterministic total-time obstruction.
		
		For the upper bound let $W_j=(Z_{2j}-\mu)(Z_{2j+1}-\mu)$.
		Conditional on the selector path, each centered count has second
		moment at most $H/h+H^2=B$ and the counts in a block are independent.
		Thus $\Ex W_j^2\le B^2$ and $\Ex|W_j|\le B$. The expectation of a
		future block product from any initial selector lies in $[-H^2,H^2]$
		by its conditional-intensity representation. For blocks $i<j$,
		condition at the end of block $i$ on the fine path and use the
		selector transition over the time $2h(j-i-1)$. The conditional
		expectation of $W_j$ differs from its stationary expectation by at
		most $2H^2 e^{-2\kappa h(j-i-1)}$. This gives
		$|\operatorname{Cov}(W_i,W_j)|\le2BH^2e^{-2\kappa h(j-i-1)}$.
		Summing the geometric series gives variance at most $V/n$ for the
		block average. Under the homogeneous Poisson hypothesis the blocks
		are independent and the variance is at most $B^2/n$; the means under
		the two hypotheses are respectively $C_1$ and zero. Chebyshev's
		inequality gives each threshold error at most $4V/(nC_1^2)$.
		This proves the claimed sufficient time. All constants other than
		$d$ stay bounded and bounded away from their relevant degeneracies
		in the final fixed-parameter comparison, and $C_1$ is proportional
		to $d^2$. Combining both bounds proves the order statement.
	\end{proof}
	
	\begin{corollary}[Fluctuations reveal latent population structure]
		\label{cor:aggregate}
		Take $n$ independently evolving copies of the latent selector--target
		cell in Theorem~\ref{thm:latent}, initialized with independent
		stationary selectors. Observe only the superposed target count, with
		no cell labels or selector readouts, and write $Z_{j,n}$ for its bin
		count divided by $h$. At known $n$, the exact aggregate mean, two
		lagged covariances and centered three-bin moment are $n$ times their
		single-cell values in \eqref{eq:latentmoments}. Consequently the
		three-bin aggregate law at each finite $n$ identifies the four rates
		up to the same label exchange.
		
		For each fixed finite collection of disjoint regular bins, the
		normalized empirical count $Z_{j,n}/n$ converges in probability to
		$\mu$. Its centered fluctuation vector
		$(Z_{j,n}-n\mu)/\sqrt n$ converges to a centered Gaussian vector
		with covariance determined only by $(\mu,v,\kappa)$, where
		$v=d^2p(1-p)$. For bin indices $j$ and $j+l$, $l\ge1$, this covariance
		is $vFq^{l-1}$, while the diagonal entry is
		\begin{equation}\label{eq:aggvar}
			\frac{\mu}{h}+\frac{2v(\kappa h-1+e^{-\kappa h})}{(\kappa h)^2}.
		\end{equation}
		Distinct ordered latent architectures can have identical leading
		empirical count and Gaussian laws at all such bins. In particular,
		with $(\mu,v,\kappa)=(3,1,1)$ compare $p=1/2$ to $p=1/4$, choosing
		$d=\sqrt{v/(p(1-p))}$ and $r_0=\mu-dp$, $r_1=r_0+d$.
		Both choices have positive rates and are not label exchanges.
		Their first three-bin centered fluctuation moment equals
		$n^{-1/2}T_3$, which is zero for the first and nonzero for the
		second. Thus the third-order finite-size statistic restores
		information lost by the leading Gaussian law in this declared class.
		No population-uniform statistical budget for estimating that statistic
		is inferred from its exact value.
	\end{corollary}
	\begin{proof}
		For sums of independent cell vectors, means and covariances add.
		Expanding the product of three centered aggregate entries, every
		term with an index occurring exactly once has mean zero, so the
		centered three-bin moment also adds. Dividing by $n$ therefore
		recovers the four single-cell moments. All needed moments are finite
		since the count intensities are bounded. The ordinary independent
		vector law of large numbers and central limit theorem apply to any
		fixed finite family of bins. Off-diagonal covariances follow by
		integrating the intensity covariance across disjoint bins as before.
		The conditional Poisson variance in a single bin contributes $\mu/h$;
		the variance of its integrated intensity is
		$2v h^{-2}\int_0^h(h-t)e^{-\kappa t}dt$, giving
		\eqref{eq:aggvar}. The two parameter choices have the same
		$\mu,v,\kappa$, hence the same limiting finite-bin Gaussian laws;
		$w=d(1-2p)$ equals zero for $p=1/2$ and $2/\sqrt3$ for $p=1/4$.
		By \eqref{eq:latentmoments}, $T_3=w vqF$ differs.
		The scaling of the centered third moment follows from its additivity
		and the normalization by $n^{3/2}$. The two limits are not assertions
		of exact equality of the finite-population count laws.
	\end{proof}
	
	\paragraph{What disappears at the Gaussian scale?}
	For the two populations in Corollary~\ref{cor:aggregate}, let $\Delta T_3$
	be the difference between their single-cell third moments as defined
	in \eqref{eq:latentmoments}. A report of the centered three-bin
	moment of the fluctuations with absolute error at most $\eta_n$
	distinguishes them with certainty exactly when
	$2\sqrt n\,\eta_n<|\Delta T_3|$. Indeed the two closed intervals of
	possible reports overlap at equality. This is a precision requirement
	on a moment supplied as data. Estimating it from a trajectory is a
	separate sampling problem.
	
	\begin{proposition}[Marked bias without selector observations]
		\label{prop:latentmarks}
		In the latent selector model, split the target flip at selector
		value $i$ and target bit $B$ into two admitted marks $\pm$, with
		rates
		\[
		r_i^\pm(B)=\tfrac12r_i[1\pm\delta_i(-1)^B],\qquad |\delta_i|<1.
		\]
		The entire unmarked selector--target law is independent of the two
		biases, and so is every passive count law in Theorem~\ref{thm:latent}.
		In the stationary joint law (selector Bernoulli $p$, target uniform
		independently), the aggregate process is reversible and the marked
		irreversibility rate of Theorem~\ref{thm:entropy} is
		\begin{equation}\label{eq:latententropy}
			\sigma_{\rm m}=\sum_{i=0}^1\pi_i r_i\delta_i
			\log\frac{1+\delta_i}{1-\delta_i},\qquad
			(\pi_0,\pi_1)=(1-p,p).
		\end{equation}
		Retain now the target marks and pre-jump target bit, but still not
		the selector. Assign each observed jump the signed value
		$\zeta=+(-1)^{B^-}$ for mark $+$ and $-(-1)^{B^-}$ for mark $-$,
		and let $D_j$ be the sum of these signs in bin $j$, divided by $h$.
		For a stationary selector, set $v_i=r_i\delta_i$,
		$m_D=\Ex D_0$ and $C_D=\operatorname{Cov}(D_0,Z_1)$. Then
		\begin{equation}\label{eq:markrecover}
			v_1-v_0=\frac{C_D}{dp(1-p)F},\qquad
			v_0=m_D-p(v_1-v_0),\qquad \delta_i=v_i/r_i,
		\end{equation}
		where $F,d,p$ are those of Theorem~\ref{thm:latent}. Thus the
		enriched target readout recovers both hidden biases and the marked
		irreversibility, up to the same selector-label exchange, on the
		nondegenerate class. On compact classes additionally bounding
		$r_0$ away from zero and $|\delta_i|$ away from one, the recovery
		of these quantities admits finite-confidence single-trajectory
		bounds of the kind in Theorem~\ref{thm:latentstat}.
	\end{proposition}
	\begin{proof}
		Summation of the two rates gives exactly $r_i$ for both target bits;
		the selector transition law is unchanged. Product stationarity and
		aggregate detailed balance follow from symmetric target flips and
		$\pi_0a=\pi_1b$. For each $i$, the stationary marked forward and
		backward fluxes of the $+$ channel are $\pi_i r_i(1\pm\delta_i)/4$.
		The flux difference is $\pi_i r_i\delta_i/2$ and its ratio is
		$(1+\delta_i)/(1-\delta_i)$. The opposite mark reverses both
		signs. Sum the two directed-pair entropy contributions, with zero
		contribution from the selector jumps, to get \eqref{eq:latententropy}.
		The quantity measures irreversibility under the specified mark-preserving
		reversal. Interpreting it as physical entropy production requires additional
		structure.
		
		Conditional on the selector path, the underlying flip count is still
		Poisson. Given its event times and the pre-jump target bits, the mark
		choice, with the above sign adjustment, has mean $\delta_{A_t}$
		and can be generated by independent innovations. The adjusted sign
		law does not depend on the target bit, since the two factors of
		$(-1)^{B^-}$ cancel. Conditional on the selector path the signed counts
		in disjoint bins and the unsigned counts in other bins are independent.
		Their means are respectively the averages of $v_{A_t}$ and $r_{A_t}$.
		The same two-state covariance integration as in
		\eqref{eq:latentmoments} gives $C_D=dp(1-p)(v_1-v_0)F$.
		Stationarity gives $m_D=v_0+p(v_1-v_0)$; these prove
		\eqref{eq:markrecover}. The sign adjustment uses the observed target bit just before the jump. It
		requires no estimate of the selector.
		
		For statistical recovery, add the raw moments $\Ex D_0$ and
		$\Ex D_0Z_1$ to the four in Theorem~\ref{thm:latentstat}.
		Clip by retaining only the first $L$ marked flips in each bin when
		there are more than $L$, using their observed signs. The magnitude
		of a normalized signed count is bounded by the corresponding
		unsigned count. Each product's clipping error is bounded by twice
		the original unsigned product on the event that some count exceeds
		$L$; its second moment and exponential tail are bounded as in that
		theorem. Consequently one may take its cutoff formula with
		$2\sqrt{3B_2^3}$ replaced by $4\sqrt{3B_2^3}$.
		All clipped raw products belong to $[-C_L,C_L]$. With
		$n\ge 8C_L^2\eta^{-2}\log(24/\delta)$ (rounded up) the six-coordinate
		Hoeffding union bound at tolerance $\eta/2$ is at most $\delta/2$.
		The same gap $u$ gives total variation error at most $\delta/2$,
		since adjusted marked block laws depend only on the selector
		initialization, not the target bit. Thus all six raw moments have
		error at most $\eta$ simultaneously with confidence $1-\delta$.
		The compact inverse Lipschitz argument now applies also to
		\eqref{eq:markrecover} and the smooth entropy formula, with a
		finite class-dependent constant; minimum-distance fitting gives
		parameter error at most $2\sqrt6$ times this constant times $\eta$.
		Entropy inherits a finite Lipschitz constant on the bounded class.
		No hidden-state or proposal observation is added. The bound deteriorates near zero rate, vanishing contrast or singular mark
		bias. Identification uses the specified marked library.
	\end{proof}
	
	\subsection{Complementarity of sensors and interventions}
	\label{sec:sensordesign}
	Independent experiments contribute additive information. Joint readouts of
	the same experiment need not.
	
	\begin{theorem}[Joint sensors increase experimental information]
		\label{thm:jointdesign}
		At a nominal regular parameter, let $J_e\succeq0$ be the observed
		Fisher information of each of finitely many admitted independent
		experiment items $e$, which may include a selected sensor tuple and
		native intervention word. Given $I_0\succ0$, define
		\[
		f(S)=\log\det(I_0+\sum_{e\in S}J_e)-\log\det I_0.
		\]
		Then $f$ is nonnegative, monotone and submodular: the gain of adding
		an item cannot increase as the selected item set increases.
		For a cardinality budget $k$, the greedy choice of the largest
		remaining marginal gain at each of $k$ steps attains at least
		$[1-(1-1/k)^k]\ge1-e^{-1}$ times the optimum gain (for $k\ge1$
		and at least $k$ available items). For continuous probability
		allocations $\lambda$ over the menu let $J(\lambda)=\sum_e\lambda_e J_e$
		and $A_\lambda=I_0+J(\lambda)$. A determinant-optimal allocation is
		characterized by
		\[
		\max_e\operatorname{tr}(A_\lambda^{-1}J_e)
		=\operatorname{tr}(A_\lambda^{-1}J(\lambda)).
		\]
		With zero baseline and positive definite $J(\lambda)$ the right
		side is the parameter dimension. With a positive baseline it is
		smaller.
		
		For joint sensors on the same retained trajectory, no unconditional
		submodularity or additive information law holds. There exists an
		admitted two-unit native refresh law with a scalar interaction
		parameter $\theta\in(-1,1)$ such that observing either unit alone
		gives zero Fisher information about $\theta$, while observing both
		at a declared refresh gives $1/(1-\theta^2)$ per event.
	\end{theorem}
	\begin{proof}
		Independence gives additive Fisher information. For an item with
		matrix $J$, the increment at a positive definite base $A$ is
		\[
		\log\det(A+J)-\log\det A
		=\int_0^1\operatorname{tr}[(A+tJ)^{-1}J]dt\ge0.
		\]
		Increasing $A$ in the positive semidefinite order decreases its
		inverse and hence this trace. This proves submodularity. If $S_i$
		is the greedy set after $i$ steps and $S_*$ is an optimal set of at
		most $k$ items, monotonicity and telescoping additions give
		$f(S_*)-f(S_i)\le k\max_{e\notin S_i}[f(S_i\cup\{e\})-f(S_i)]$.
		Iterating the resulting geometric deficit inequality proves the
		stated bound, the classical cardinality-greedy argument of
		\cite{NemhauserEtAl1978}. For a positive allocation on the menu, the null space of the
		added information is the intersection of the observed null spaces
		by Theorem~\ref{thm:missing}. Moving an allocation toward item $e$
		gives directional derivative
		$\operatorname{tr}(A_\lambda^{-1}(J_e-J(\lambda)))$ of the log
		determinant. These derivatives average to zero under $\lambda$.
		Concavity as in Theorem~\ref{thm:design} makes a maximum derivative
		of zero necessary and sufficient. The right side of the criterion is
		the parameter dimension minus $\operatorname{tr}(A_\lambda^{-1}I_0)$. The unbiased estimator of Theorem~\ref{thm:design} requires its
		affine-rate hypothesis, and the allocation comparison assumes
		independent access to the items.
		
		For the joint-sensor counterexample take one two-unit carrier with
		values $U,V\in\{-1,1\}$. At each native refresh it resamples their
		joint state with probabilities
		\[
		\Pr_\theta(U=u,V=v)=(1+\theta uv)/4.
		\]
		The refresh is a state-independent admitted kernel on the binary
		product space and may act at a fixed common clock. Every one-unit
		marginal is a fair sign independently of $\theta$; even the entire
		one-unit refresh transcript is parameter-independent when initialized
		with the same marginal. At a joint refresh the score is
		$uv/(1+\theta uv)$, with variance $1/(1-\theta^2)$.
		Thus the marginal gain of the second sensor given the first is
		positive, whereas adding it to the empty set has zero gain. For
		any positive scalar baseline information, the corresponding log
		determinant gains have the same strict violation of submodularity.
		The two sensors observe a common two-unit interaction. Scores from separate
		experiments can therefore miss the value of a joint sensor and intervention
		design. A native constraint on
		changing preparations further restricts allocations as in
		Theorem~\ref{thm:flowdesign}. Global adaptive design in
		unknown partially observed dynamics is not addressed.
	\end{proof}
	
	\subsection{Alternating residence times under feedback}
	\label{sec:residence-feedback}
	With feedback, the conditional Poisson representation in
	Section~\ref{sec:hidden-switching} can fail. Admit all pairs
	$(i,b)\in\{1,\ldots,m\}\times\{0,1\}$. At $B=b$ the hidden selector $A$ has
	row generator $Q_b$. At $(i,b)$ the target flips alone at rate $r_{ib}>0$.
	Observe only $B$ and its jump times. Both $Q_b$ and the target rates may
	vary with $b$.
	
	Put $R_b=\operatorname{diag}(r_{1b},\ldots,r_{mb})$, $T_b=Q_b-R_b$,
	$D=R_0R_1=\operatorname{diag}(d_i)$, $d_i=r_{i0}r_{i1}$. Assume
	$\alpha_i=\Prob(A_0=i,B_0=0)>0$, as at irreducible stationarity. Write
	$F_\ell$ for the density of the first $\ell$ target waiting times
	\emph{including} $B_0=0$, with $F_0=\alpha\one$ and continuous right
	extension to zero waiting times. Matrix-product representations can be
	nonunique~\cite{RamirezCoboEtAl2010}. The inversion uses selector-preserving flips.
	
	\begin{theorem}[Hidden size and feedback from dwell times]
		\label{thm:feedbackinverse}
		In the cell just described assume the $d_i$ are pairwise distinct. If
		$M\ge m$ is a known finite upper bound, the continuous target transcript
		law determines $m$, both $Q_b$, both $R_b$, and $\alpha$, up to a common
		permutation of the selector labels. In fact the minimal selector
		cardinality among cells of this form with the same transcript law is $m$.
		Only densities of at most $4M-2$ successive waits at zero and their
		first partial derivatives are needed. There is a constructive inverse
		and, for each fixed cardinality, it is locally smooth in a neighborhood
		of the exact signature (using the ordering of the distinct products).
	\end{theorem}
	\begin{proof}
		The sub-Markov kernel of no observed flip during a time $t$ in fiber
		$b$ is $e^{tT_b}$, and a flip has matrix $R_b$. The strong Markov property
		at the target flips gives
		\begin{equation}\label{eq:dwell}
			F_\ell(t_1,\ldots,t_\ell)=
			\alpha e^{t_1T_0}R_0e^{t_2T_1}R_1\cdots
			e^{t_\ell T_{(\ell-1)\bmod 2}}R_{(\ell-1)\bmod 2}\one.
		\end{equation}
		All these densities are analytic in the wait coordinates. Equality of
		transcript laws implies equality on positive waits by continuity, hence
		also equality of the indicated boundary values and derivatives.
		
		Write $z_j=F_{2j}(0)=\alpha D^j\one$ and
		$o_j=F_{2j+1}(0)=\alpha D^jR_0\one$. Define the $M$ by $M$ Hankel
		matrix $H_M=(z_{j+k})_{0\le j,k<M}$. For $V_M=(d_i^j)_{0\le j<M,1\le i\le m}$,
		\begin{equation}\label{eq:hankel}
			H_M=V_M\operatorname{diag}(\alpha_i)V_M^{\mathsf T},
			\qquad \operatorname{rank}H_M=m.
		\end{equation}
		The last equality follows from the Vandermonde determinant and positive
		$\alpha_i$. In an arbitrary competing cell of this type the rank cannot
		exceed its selector cardinality, even if products coincide or some
		initial weights vanish. This proves the minimality statement, not
		identifiability of the true cardinality of unrestricted nonminimal
		representations.
		
		Take the leading $m$ by $m$ block $H=H_m$, and the shifted block
		$H'=(z_{j+k+1})_{0\le j,k<m}$. The eigenvalues of $H'H^{-1}$ are exactly
		the $d_i$, since $H'=V_m\operatorname{diag}(\alpha_i d_i)V_m^{\mathsf T}$.
		Order them increasingly and put $V=V_m$. The column vectors of initial
		weights and of weighted low-fiber rates follow from
		\begin{equation}\label{eq:rateinverse}
			\alpha^{\mathsf T}=V^{-1}(z_j)_{j<m},\qquad
			(\alpha_i r_{i0})_{i=1}^m=V^{-1}(o_j)_{j<m},\qquad
			r_{i1}=d_i/r_{i0}.
		\end{equation}
		Both rates are positive. Define $C=V\operatorname{diag}(\alpha_i)$ and
		$E=V^{\mathsf T}$. For $0\le j,k<m$, record the first partial derivative
		of $F_{2(j+k+1)}$ at zero in coordinate $2j+1$ for $G_0(j,k)$, and in
		coordinate $2j+2$ for $G_1(j,k)$. Differentiating \eqref{eq:dwell}
		yields
		\begin{equation}\label{eq:derivativeinverse}
			\begin{split}
				G_0&=CT_0DE,\qquad G_1=CR_0T_1R_1E,\\
				Q_0&=C^{-1}G_0E^{-1}D^{-1}+R_0,\\
				Q_1&=R_0^{-1}C^{-1}G_1E^{-1}R_1^{-1}+R_1.
			\end{split}
		\end{equation}
		This also identifies the feedback difference $Q_1-Q_0$. The maximum
		required length is $4M-2$. All inversions are of nonsingular matrices.
		For fixed $m$, $H$ is positive definite and the generalized eigenvalues
		are simple. For example one may take the eigenvalues of the symmetric
		matrix $H^{-1/2}H'H^{-1/2}$ on symmetric perturbed blocks. The simple-root
		implicit function theorem, matrix inversion and the strictly positive
		recovered rates show local smoothness. The formulas may be evaluated
		on the symmetric coordinates of the signature; rank selection at the
		union of cardinality classes is a separate discrete step. The ordering
		identifies a common label convention for the two fibers. This proves the
		claims.\end{proof}
	
	If the recovered generator is irreducible, it determines the unique
	stationary mass on both fibers. For nonstationary starts the inverse uses $\alpha>0$ on the zero
	fiber and need not recover the other initial sublaw.
	
	\begin{proposition}[Feedback gauges preserve observed laws]
		\label{prop:feedbackgauge}
		Suppose $Q_0,Q_1$ have strictly positive off-diagonal rates and at least
		two products $d_i$ coincide. For any invertible $S_0$ sufficiently close
		to the identity, satisfying $S_0\one=\one$ and $S_0D=DS_0$, set
		\begin{equation*}
			\begin{split}
				R'_0&=\operatorname{diag}(S_0^{-1}R_0\one),\qquad
				S_1=R_0^{-1}S_0R'_0,\\
				R'_1&=D(R'_0)^{-1},\qquad
				Q'_b=S_b^{-1}(Q_b-R_b)S_b+R'_b.
			\end{split}
		\end{equation*}
		\par
		\noindent\textup{(i)}~These are admitted rates of the same cell type. With a stationary
		initial law the transformed model has exactly the same entire target
		transcript law, including the initial target state. \par
		\noindent\textup{(ii)}~There exist strictly
		positive two-selector examples in which the transformation changes both
		selector dynamics and target rates and is not a permutation. Thus even the complete passive path of the target bit
		can leave the hidden architecture undetermined outside the
		distinct-product contract.
	\end{proposition}
	\begin{proof}
		\textit{(i)}~Near the identity the transformed $R'_0,R'_1$ are positive diagonal.
		We have $S_1\one=\one$, and direct multiplication gives
		$S_0^{-1}R_0S_1=R'_0$, $S_1^{-1}R_1S_0=R'_1$, the latter using
		commutation with $D$. Hence $Q'_b\one=0$ and continuity gives strictly
		positive off-diagonal entries. The full generator in fiber order is
		$\mathcal G=\left(\begin{smallmatrix}T_0&R_0\\R_1&T_1\end{smallmatrix}\right)$.
		The transformed generator is its similarity by $\operatorname{diag}(S_0,S_1)$.
		If $\pi=(\pi_0,\pi_1)$ is its positive stationary row law, then
		$\pi'=(\pi_0 S_0,\pi_1 S_1)$ is a positive normalized stationary law
		for the transformed generator when the transformation is sufficiently
		small. It has the same masses in the two fibers. All residence density
		products, starting in either fiber, telescope under similarity,
		including survival factors at the terminal time because $S_b\one=\one$.
		This gives exact equality of the observable path laws, not just of a
		finite set of moments. The transformations need not be positive maps
		on the full simplex; positivity of the transformed generator and of the
		specified initial law is what is required here.
		
		\noindent\textit{(ii)}~For instance take $R_0=\operatorname{diag}(1,2)$,
		$R_1=\operatorname{diag}(2,1)$, and two-state generators with off-diagonal
		rates $(1,2)$ and $(3,1)$ in fibers zero and one respectively. Take
		$S_0=\left(\begin{smallmatrix}1-t&t\\0&1\end{smallmatrix}\right)$.
		For small positive $t$, the new first rate in fiber zero is
		$(1-2t)/(1-t)$ and the other remains $2$, so there is no common
		permutation. The entry $(Q'_0)_{21}=2(1-t)$ differs as well. This example
		has $Q_0\ne Q_1$ and is genuinely coupled. In the terms of
		Definition~\ref{def:determination}, let the class consist of the
		strictly positive two-selector cells of this type with stationary
		initial law, let $U$ be the entire target transcript law, and let $B$
		be $(Q_0,Q_1,R_0,R_1)$ modulo common permutations of the selector
		labels. The original and transformed cells form a $B$-separation
		witness for $U$, so this class is non-collapsing for $B$ relative to
		$U$. Further parameter restrictions
		may remove the ambiguity even when the products agree.\end{proof}
	
	\begin{proposition}[Information loss near a gauge]
		\label{prop:neargauge}
		There exist two compactly bounded, positive, genuinely coupled families with
		two selectors each. In each family the distinct products are separated by
		$2\epsilon$ for all sufficiently small $\epsilon>0$. The parameter vectors stay
		a fixed positive distance apart even after common label permutations. Yet the
		stationary target transcript laws on $[0,T]$ satisfy
		\begin{equation}\label{eq:neargauge}
			d_{\rm TV}(P_\epsilon^T,\widetilde P_\epsilon^T)
			\le \min\{1,C\epsilon\sqrt{1+T}\}
		\end{equation}
		for a fixed finite $C$. Thus estimating the binary label of these
		two models, coded as zero and one, with maximal expected absolute error at most
		$1/4$ requires $1+T\ge 1/(4C^2\epsilon^2)$. The same example has a
		smallest Hankel eigenvalue of order $\epsilon^2$. Exact recovery away
		from a gauge therefore does not furnish uniform statistical conditioning
		at the gauge. The result gives a lower bound on estimation time. Whether that bound is
		attainable remains undecided.
	\end{proposition}
	\begin{proof}
		Take the distinct observationally equivalent positive models in the
		example of Proposition~\ref{prop:feedbackgauge}, with one fixed
		sufficiently small $t>0$. In each model multiply its first selector's
		fiber-one target rate by $1+\epsilon$ and leave all other rates unchanged.
		At $\epsilon=0$ both products are $2$; at $\epsilon>0$ the products are
		$2(1+\epsilon)$ and $2$. The rate vectors depend continuously on
		$\epsilon$, and the two unperturbed vectors are separated under both
		possible common label permutations. The separation persists for small
		$\epsilon$. All rates stay bounded and positive on the declared edges.
		Their stationary laws are smooth in $\epsilon$: solve the finite
		stationary linear equations with normalization, which are nonsingular
		on the normalized affine space by irreducibility. The entries of each
		stationary law are bounded away from zero near zero, so its relative
		entropy from its own unperturbed law is $O(\epsilon^2)$ by Taylor's
		formula (the linear term vanishes by normalization).
		
		For each full stationary path the relative entropy against its own
		unperturbed path is the initial-law relative entropy plus the expected
		integral of $q\log(q/q_0)-q+q_0$ over its outgoing marked rates, as in
		Theorem~\ref{thm:reachable}. Unchanged rates contribute zero and
		the changed positive rate has integrand $O(\epsilon^2)$ uniformly.
		Consequently each full-path relative entropy is at most
		$C_1(1+T)\epsilon^2$. Projection to the observed bit cannot increase
		relative entropy. Pinsker's inequality followed by the triangle
		inequality through the common unperturbed observed law proves
		\eqref{eq:neargauge}. The two-point risk bound of
		Theorem~\ref{thm:radius} for labels zero and one gives the necessary
		time inequality. For $m=2$, $\det H_2=\alpha_1\alpha_2(d_1-d_2)^2$,
		while the largest eigenvalue stays bounded above and away from zero.
		The two stationary masses stay positive, proving the Hankel eigenvalue
		order. This is a lower bound for the stated near-gauge comparison,
		not the weak-modulation exponent of Proposition~\ref{prop:latentdetect}.
	\end{proof}
	
	\subsection{Selective probes and confidence bounds for the feedback law}
	\label{sec:feedbackstats}
	An intervention on a marked interaction can break the ambiguity in
	Proposition~\ref{prop:feedbackgauge} without revealing the selector.
	
	\begin{theorem}[Selective fields separate latent products]
		\label{thm:feedbackprobe}
		Assume the same cell with positive flip rates, and a known finite
		selector marking library with distinct nonnegative numbers $w_i$ for
		the $m$ labels. Admit a selective field $t\in[0,1]$ multiplying the
		fiber-zero rates by $1+tw_i$, leaving both $Q_b$ and $R_1$ unchanged.
		Every experiment starts with the same positive zero-fiber sublaw
		$\alpha$. A baseline stationary law suffices when it gives positive
		mass to every state of the zero fiber, as under irreducibility.
		Allow a return to the baseline field immediately after a prescribed
		even number of observed flips. From any library of more than $\binom m2$
		distinct strictly positive field strengths, at least one separates all modified products.
		The constant-field residence signatures and a final unperturbed
		fiber-zero wait after $j$ modified pairs ($0\le j<m$) recover all baseline
		rates, both feedback generators, and the native label association,
		without observing $A$. If only an upper bound on the number of active
		labels from a known finite distinct marking library is given, using
		that bound in the field count and taking the largest Hankel rank also
		recovers the active cardinality under the positive-sublaw assumption.
	\end{theorem}
	\begin{proof}
		For two different labels the modified products are
		$d_i(t)=d_i(1+tw_i)$. Their two affine functions are not identical:
		identity would imply $d_i=d_j>0$ and $w_i=w_j$. Thus each pair forbids
		at most one field strength. The asserted field count suffices. The
		maximum of the Hankel ranks over these fields is $m$, because no rank
		can exceed $m$ and a separating field attains it. Apply
		Theorem~\ref{thm:feedbackinverse} at such a field $t_*$ to recover
		$Q_b,R_1$, the modified $R_0(t_*)$ and the ordered weights $\alpha_i$.
		With a positive separating choice,
		the final unperturbed dwell density at zero, after $j$ modified pairs,
		is $\alpha D(t_*)^j R_0\one$. Vandermonde inversion as in
		\eqref{eq:rateinverse} gives the baseline $R_0$ in the same ordering.
		The ratio $[r_{i0}(t_*)/r_{i0}-1]/t_*$ identifies the native mark $w_i$.
		The calculation recovers the baseline generators from the specified
		intervention data.\end{proof}
	
	We implement the inverse from short sequences of observed residence
	intervals on a single path.
	
	\begin{theorem}[Single-path recovery of feedback cells]
		\label{thm:feedbackstat}
		Suppose the actual cell is in a known compact class with $1\le m\le M$,
		$0<r_{\min}\le r_{ib}\le r_{\max}$, bounded $Q_b$, a positive uniform
		lower bound on all off-diagonal selector rates for $m\ge2$, and pairwise
		product separation $|d_i-d_j|\ge g_*>0$. Let $\alpha$ be the zero-fiber
		sublaw of its stationary distribution. From one continuing target
		trajectory starting in any fine state, one can recover the hidden
		cardinality and estimate both feedback generators and flip-rate vectors
		(up to the ordered product convention) with probability at least
		$1-\delta$ and any prescribed positive error. The following explicit
		sufficient signature budget applies.
		
		Put $L=4M-2$, $R_*=(1\vee r_{\max})^L$, and
		$B_*=1\vee\sup\max_b\|T_b\|_\infty$, where the matrix norm is maximum
		absolute row sum. For $0<\delta<1$ and $0<\varepsilon\le1$ set
		\begin{equation}\label{eq:statbudget}
			\begin{split}
				h&=\min\{1,\varepsilon/[2(L+1)B_*^2R_*]\},\\
				Q_*&=3M^2+3M,\quad W=(L+1)h,\\
				n&=\left\lceil
				\left(\frac{32R_*}{\varepsilon^2h^{L+2}}
				+\frac{8}{3\varepsilon h^{L+1}}\right)
				\log\frac{4Q_*}{\delta}\right\rceil.
			\end{split}
		\end{equation}
		Let $u$ be a baseline mixing gap ensuring that the total variation
		distance from stationarity at time $u$, from every fine state, is at
		most $\delta/(2n)$. On the deterministic horizon $n(u+W)$ the complete
		signature used by Theorem~\ref{thm:feedbackinverse}, with all indices
		up to $M$, is estimated within $\varepsilon$ entrywise with probability
		at least $1-\delta$. For sufficiently small $\varepsilon$, a uniform
		rank threshold and stable inversion give error at most $C_*\varepsilon$
		in the rate parameters, for some finite class-dependent $C_*$. The result gives recovery at finite confidence in addition to identifiability. The constants and the
		required smallness of $\varepsilon$ depend on the compact class.
	\end{theorem}
	\begin{proof}
		First use independent stationary start blocks of length $W$. For each
		length $\ell\le L$ in the signature use the indicator of $B_0=0$ and
		all first $\ell$ waits in $[0,h]$; for each required derivative also use
		the corresponding indicator with the differentiated wait in $[h,2h]$.
		No extra terminal condition is imposed after the last observed flip.
		For $\ell=0$ use the event $B_0=0$. Every indicator is computable by time
		$W$, since a qualifying sequence ends by $(\ell+1)h$. The probability
		of a length-$\ell$ box is at most $R_*h^\ell$: the killed semigroups are
		substochastic and every $R_b$ has row norm at most $r_{\max}$. This also
		bounds the variance of its indicator. There are at most $2M$ even
		moment boxes, $M$ odd moment boxes, and $3M^2$ boxes for the two
		derivatives per pair $(j,k)$ (one base and two shifted boxes).
		
		For a base box its probability divided by $h^\ell$ is the mean of
		$F_\ell$ on the box. For a shifted box subtract the base probability and
		divide by $h^{\ell+1}$; this is the box-average of the first partial
		derivative along the translated coordinate segment. For nonnegative waits,
		all first and second partial derivatives have absolute bound
		$B_*^2R_*$ by differentiation of \eqref{eq:dwell} and the
		substochastic semigroup bound. The mean-value estimate gives a bias at
		most $(L+1)hB_*^2R_*\le\varepsilon/2$ for these normalized quantities.
		The zero-length observation has zero bias.
		
		For each length-$\ell$ probability use tolerance
		$z_\ell=\varepsilon h^{\ell+1}/4$. Bernstein's inequality~\cite{Boucheron2013} for independent
		indicators bounds the failure probability by
		$2\exp[-nz_\ell^2/(2R_*h^\ell+2z_\ell/3)]$. The choice of $n$ in
		\eqref{eq:statbudget} bounds the sum of all such probabilities by
		$\delta/2$. For the derivative difference, the two estimation errors
		sum to at most $2z_\ell/h^{\ell+1}=\varepsilon/2$. For the base box the
		normalized error is at most $\varepsilon/4$ since $h\le1$. Thus all
		signature entries are accurate to $\varepsilon$.
		
		Now replace independent blocks by one continuing trajectory. The finite
		joint cell is irreducible with uniformly bounded positive indicated
		rates. A uniform mixing gap exists explicitly: uniformize at a common
		rate $\Lambda$ strictly above the total exit-rate bound. For a fixed
		unit time, the event of exactly two proposals has probability
		$e^{-\Lambda}\Lambda^2/2$. From any state to any other, at most two
		steps suffice (a selector change in the same fiber and a target flip);
		self-proposals pad shorter paths. All required proposal probabilities
		have a uniform positive lower bound. Hence the unit-time transition
		matrix has a common positive entrywise lower bound $c_0$ independent
		of the class. Minorization by the uniform law gives a total variation
		mixing bound $(1-2mc_0)^{\lfloor u\rfloor}$ (one may reduce $c_0$ to
		ensure $0<2Mc_0<1$). Choosing $u$ accordingly proves the stated
		condition and a uniform positive bound on all stationary masses.
		Include a gap of length $u$ \emph{before} every recorded block,
		including the first. At the end of the preceding block, condition on
		both histories up to that instant. Given the actual fine state $x$,
		couple the next fine start of law $P_u(x,\cdot)$ maximally to a
		stationary draw. The draw has the same stationary conditional law for
		every past, hence is independent of that past. The conditional mismatch
		probability is at most $\delta/(2n)$. If gap paths are required, fill in
		the gap from its Markov bridge conditional on the two actual endpoints.
		Use fresh common innovations on matching block starts and the correct
		marginal kernels on a mismatch. The auxiliary blocks are now independent
		and stationary, while the actual blocks have precisely the continuing
		trajectory law. The probability of \emph{any} discrepancy is at most
		$\delta/2$ by summation. In particular the mixing bound conditions at
		the start of the gap, before any of its observations have been revealed.
		This argument requires no access to the hidden starts. In the
		Bernstein bound, with the stated $z_\ell$, the required trial count
		per logarithmic factor is exactly
		\[
		\frac{2R_*h^\ell+2z_\ell/3}{z_\ell^2}
		=\frac{32R_*}{\varepsilon^2 h^{\ell+2}}
		+\frac{8}{3\varepsilon h^{\ell+1}}.
		\]
		This is bounded by the budget with $L$ because $h\le1$ and
		$\ell\le L$. The zero-wait signature is represented by the observed
		initial-bit indicator, not by a density estimate at a zero-probability
		event. All event tests fit within $W$, including a single shifted
		interval. The parameter upper and lower rate bounds are for the
		finite union of cardinality classes; no uniformity as $M\to\infty$
		is used.
		
		For uniform stability put $\lambda_*>0$ equal to a lower bound on the
		smallest positive eigenvalue of $H_M$ throughout the class. Such a
		bound exists: $V_M$ contains the first $m$ Vandermonde rows, $\alpha_i$
		are bounded below, and $d_i$ are separated in a compact positive
		interval. More explicitly $\sigma_{\min}(V_m)$ is bounded below by
		$g_*^{m(m-1)/2}/\|V_m\|^{m-1}$, and the nonzero eigenvalues of $H_M$
		are those of $\operatorname{diag}(\sqrt\alpha)V_M^{\mathsf T}V_M
		\operatorname{diag}(\sqrt\alpha)$. For $M\varepsilon<\lambda_*/4$ the
		empirical symmetric Hankel matrix has exactly $m$ eigenvalues above
		$\lambda_*/2$, by the symmetric perturbation bound. With that rank,
		use the leading blocks and \eqref{eq:rateinverse}--
		\eqref{eq:derivativeinverse}. Local smoothness from
		Theorem~\ref{thm:feedbackinverse} on the separated compact class
		provides a uniform neighborhood and bounded inverse derivatives, hence
		a finite $C_*$ (absorbing the fixed signature dimension). If needed,
		project the estimated rate vector onto the closed compact admissible
		class with the inferred ordering; this increases the error by at most
		a factor of two. This proves the theorem, including recovery of the
		feedback difference.\end{proof}
	
	\begin{corollary}[Feedback recovery at fixed resolution]
		\label{cor:fixedbox}
		For the separated compact classes of Theorem~\ref{thm:feedbackstat}, one
		sufficiently small box width $h_0>0$ works at every requested estimation
		accuracy. The width depends on the class. At that width, the finite vector of
		actual residence-box probabilities is injective up to the ordered product
		convention. Its inverse is
		Lipschitz on each fixed-cardinality image, and the images of different
		cardinalities are positively separated. Fitting the exact finite-width
		probability model therefore recovers the cardinality and the parameters
		within Euclidean error $\eta$ with confidence $1-\delta$, using
		$O(\eta^{-2}\log(2/\delta))$ independent stationary blocks for sufficiently
		small $\eta$ and $0<\delta<1$. For $\delta\le1/2$ this is
		$O(\eta^{-2}\log(1/\delta))$. Along one continuing trajectory, the same block count and
		a mixing gap of order $1+\log(n/\delta)$ suffice. For fixed confidence
		this gives a sufficient physical observation time of order
		$\eta^{-2}(1+|\log\eta|)$. Constants depend on the class, including its
		separation and rate bounds. Uniformity uses separation from the gauge. The bound concerns statistical error
		and leaves the cost of global numerical optimization unspecified.
	\end{corollary}
	\begin{proof}
		Use the ordered rate vector (off-diagonal entries of both $Q_b$ and
		both diagonal rate vectors) as parameter $\theta$ for each $m$;
		the stationary weights are smooth functions of these coordinates by
		irreducibility. Let $F(\theta)$ collect the exact even and odd moments
		and the partial derivatives of Theorem~\ref{thm:feedbackinverse},
		using indices through $M$ regardless of $m$. Let $F_h(\theta)$ collect
		the normalized base boxes and shifted-minus-base differences described
		in Theorem~\ref{thm:feedbackstat}, using their \emph{exact}
		probabilities. These vectors have common fixed dimension across $m$.
		On each separated cardinality class the smooth inverse for $F$ gives a uniform
		lower Lipschitz bound. By compactness, sufficiently close parameters have
		images in a common inverse neighborhood with bounded derivative. For pairs
		farther apart, compactness and injectivity give a positive lower bound on
		signature separation. Thus for
		some $c_*>0$ on each such class,
		\[
		\|F(\theta)-F(\theta')\|\ge c_*\|\theta-\theta'\|.
		\]
		The images for different cardinalities are disjoint by their Hankel
		ranks and are compact, hence separated by a positive distance.
		
		For each fixed $m$ the off-diagonal and flip-rate coordinates lie in a
		convex box of strictly positive bounded rates (no product ordering or
		separation is needed on the enclosing box). The finite stationary
		linear system is nonsingular there, with uniformly bounded derivatives.
		The box-average formulas in the preceding proof give $F_h\to F$ in $C^1$ on
		that box. Indeed, smoothness of the finite matrix exponential allows
		differentiation in the rate coordinates under the integral. The integrands and
		their first rate derivatives converge uniformly as all wait arguments tend to
		zero. In particular the difference
		$F_h-F$ has Lipschitz constant tending to zero on the enclosing box,
		by the mean-value theorem. Choose $h_0$ so this constant is less than
		$c_*/2$ on each cardinality class, and so the uniform signature error
		is less than one quarter of the cross-cardinality separation. Then
		$F_{h_0}$ is injective with the asserted lower Lipschitz bound and
		cross-cardinality separation. Since $F_{h_0}$ is a linear combination
		of actual box probabilities with fixed factors, the box probability
		vector is itself sufficient for these conclusions.
		
		At this fixed width, Bernstein or Hoeffding concentration estimates
		all normalized coordinates to error $O(\eta)$ with $n$ of the stated
		order. Minimize distance between the empirical signature and the
		\emph{exact} $F_{h_0}$ over the compact union of admitted ordered models;
		a minimizer exists. Its signature error from the true model is at most
		twice the estimation error. Cross-cardinality separation and the lower
		Lipschitz bound prove correct cardinality and rate error at most $\eta$
		after adjusting the class-dependent sample constant. The coupling
		argument of Theorem~\ref{thm:feedbackstat} transfers this result
		to one continuing path, with deterministic horizon $n(u+(L+1)h_0)$ and
		$u=O(1+\log(n/\delta))$. This proves the fixed-confidence time order.
		The shrinking-box construction uses a direct algebraic inverse. Here the boxes
		have finite width, so we fit their likelihood probabilities and keep the
		distinction between finite-width means and derivatives at zero.\end{proof}
	
	For the finite library of Theorem~\ref{thm:feedbackprobe}, assume
	the compact rate and mixing hypotheses of Theorem~\ref{thm:feedbackstat}
	except for baseline product separation. Restore the baseline dynamics
	during each gap. As in Theorem~\ref{thm:feedbackstat}, couple the actual
	blocks to independent blocks started in the baseline stationary law,
	allowing for the total coupling error. Apply the box estimates to the modified experiments
	and their final baseline waits, taking a union bound over the finite list.
	Here stationary initialization refers to the baseline, even within a
	block using a field. For $m\ge2$ the maximum over the fields of the
	minimum pairwise product gap is continuous and positive by
	Theorem~\ref{thm:feedbackprobe}, hence uniformly positive on the
	compact class. Thus some field has its $m$th Hankel eigenvalue at
	least a common $\lambda_*>0$, also for $m=1$ by positive initial mass.
	With operator errors below $\lambda_*/4$, the maximum number of
	eigenvalues above $\lambda_*/2$ over the fields equals $m$, since
	every exact rank is at most $m$. Any field attaining that count has
	true $m$th eigenvalue at least $\lambda_*/4$. By compactness and
	\eqref{eq:hankel}, this ensures uniform product separation there
	when $m\ge2$. The inverse and label ratios are then uniformly stable,
	using rounding to the distinct marks in the finite marking library.
	
	\subsection{Filtering a feedback process from its observed history}
	\label{sec:feedbackfilter}
	With known parameters, selector switching yields contraction even without a
	bound on the number of observed flips.
	
	\begin{theorem}[Pathwise contraction of binary filters]
		\label{thm:feedbackfilter}
		\textup{(i)}~For $m=2$, denote the selector states by zero and one. In the currently
		observed fiber $B=b$ let its selector switching rates be $a_b,c_b>0$
		($0\to1$ and $1\to0$), and the target rates $r_{0b},r_{1b}>0$. Admit
		common retained-history controls that replace these rates by declared
		bounded predictable positive rates, with
		$\sqrt{a_bc_b}\ge\gamma>0$ uniformly. Given the observed bit, target jump history and controls actually
		applied, let $p_t$ be the conditional probability of selector one.
		Between target jumps and at target jumps, respectively, it satisfies
		\begin{equation}\label{eq:feedbackfilter}
			\dot p=a_b(1-p)-c_bp-(r_{1b}-r_{0b})p(1-p),\qquad
			p^+=\frac{r_{1b}p^-}{r_{0b}(1-p^-)+r_{1b}p^-},
		\end{equation}
		where the jump uses predictable rates and the selector is unchanged.
		For measurable predictable controls the differential equation holds
		almost everywhere between jumps. The conditional intensity at time $t$
		is $r_{0b}(t)(1-p_{t-})+r_{1b}(t)p_{t-}$ with $b=B_{t-}$.
		The rates themselves need not have left limits. For two filters of the same model and same
		observed path, with arbitrary initial selector laws at the same initial
		bit, one has the pathwise bound
		\begin{equation}\label{eq:feedbackforget}
			|p_t-\widetilde p_t|\le e^{-2\gamma t}.
		\end{equation}
		For interior initial probabilities their log-odds difference also
		contracts at rate $2\gamma$. Fix a retained history and keep its last $s$ units of physical time, including
		the controls actually applied. Start the filter at the known starting bit with
		any compatible initial filter. Under the same model and future retained-history
		policy, the conditional future transcript law then has total variation error at
		most $e^{-2\gamma s}$. \par
		\noindent\textup{(ii)}~Consequently any payoff of
		the future transcript in $[0,1]$, including a measurable recovery test,
		has conditional expectation error bounded by that quantity. Supremizing
		over a common future policy class gives the same bound on its optimal
		conditional value, and the regret of a policy optimal for the approximate
		belief is at most $2e^{-2\gamma s}$ (plus any optimization error).
	\end{theorem}
	\begin{proof}
		\textit{(i)}~During an interval without a target flip, the unnormalized hidden
		row law follows the killed generator in the current observed fiber.
		Normalization yields the first part of \eqref{eq:feedbackfilter};
		Bayes weighting by the diagonal flip matrix gives the jump update and
		predictable intensity. Piecewise or predictable rate controls are
		included through the corresponding time-dependent killed equations.
		For interior probabilities set $l=\log(p/(1-p))$. The equations become
		\[
		\dot l=a_b(1+e^{-l})-c_b(1+e^l)-(r_{1b}-r_{0b}),\qquad
		l^+=l^-+\log(r_{1b}/r_{0b}).
		\]
		The two filters use exactly the same coefficients on the fixed retained
		path. The difference of the log-odds is unchanged at a jump. For
		$l\ge\widetilde l$ put $z=l-\widetilde l$ and $m_0=(l+\widetilde l)/2$.
		Between jumps,
		\[
		\dot z=-2\sinh(z/2)(a_be^{-m_0}+c_be^{m_0})
		\le-4\gamma\sinh(z/2).
		\]
		The order is preserved (equality remains equality), and the same
		inequality applies to the absolute difference in the other order. In
		particular $\dot z\le-2\gamma z$. More strongly,
		$d\tanh(z/4)/dt\le-2\gamma\tanh(z/4)$, using the hyperbolic double-angle
		identity. Jumps leave this difference measure unchanged. For two binary
		probabilities with log-odds difference $z$, their absolute difference
		is at most $\tanh(z/4)$: maximize the difference of two logistic
		functions at fixed displacement, attained when their log-odds have
		opposite signs and equal magnitudes. Therefore
		$|p_t-\widetilde p_t|\le e^{-2\gamma t}\tanh(z_0/4)$.
		Approximation by interior initial laws and continuity of the normalized
		finite path kernel extend the bound to endpoints; the bound is for
		admissible histories with positive likelihood and finite numbers of
		jumps on compact intervals, as ensured almost surely by bounded rates.
		This proves \eqref{eq:feedbackforget}.
		
		\noindent\textit{(ii)}~Given the current bit and selector law, a fixed common future policy
		induces a stochastic kernel to future retained transcripts. Total
		variation cannot increase under that kernel. Applying the bound to the past suffix gives the conditional comparison of
		future laws. The policy retains access to the same recorded history in both
		cases.
		For a $[0,1]$-valued payoff, the expectation difference is bounded by
		total variation. The elementary supremum comparison and the two-error
		optimal-policy comparison prove the value and regret statements.
		They concern a fixed known-model belief approximation, not simultaneous
		learning or policy design under unknown latent parameters.
	\end{proof}
	
	\subsection{From continuous observation to sampled feedback}\label{sec:samplelearning}
	Sampling can hide short residence times or merge flips. We show
	that a sufficiently fine fixed grid distinguishes the laws separated
	by the products $d_i=r_{i0}r_{i1}$ in
	Theorem~\ref{thm:feedbackinverse}.
	Use consecutive blocks of one path in the compact separated class of
	Theorem~\ref{thm:feedbackstat}, from any fine initial state. Order the
	labels by baseline products. For $m\ge2$ the off-diagonal selector rates in
	both fibers are uniformly positive.
	
	\begin{theorem}[Inversion and confidence from sampled bits]
		\label{thm:sampleinverse}
		\textup{(i)}~There is a fixed spacing $\Delta>0$ and a finite family of indicators on blocks
		of $J_0+1$ consecutive observed bits at that spacing. The vector $F(\theta)$ of
		their stationary expectations identifies the minimal hidden cardinality and the
		ordered rate parameters in this class. On each fixed-cardinality class there is $c_*>0$ with
		$\|F(\theta)-F(\theta')\|_\infty\ge c_*\|\theta-\theta'\|_2$;
		images of distinct cardinalities have positive separation. The sampling
		interval and block length depend on the class, not the target accuracy.
		
		\noindent\textup{(ii)}~Observe $n$ consecutive baseline blocks (sharing only their boundary
		bits), with no intervening mixing gaps, and let $\widehat F_n$ be their
		empirical indicator means. Write $q$ for the number of indicators.
		There is a known common lower bound $\beta>0$ on the minorization
		mass of the block-boundary fine transition matrix by the uniform law
		on its own fine space, throughout the class. Put $G=1/\beta$, $C=1+2G$.
		For $0<\delta<1$, with probability at least $1-\delta$ simultaneously
		for all $n\ge1$,
		\begin{equation}\label{eq:confidence}
			\|\widehat F_n-F(\theta)\|_\infty\le
			\zeta_n:=\frac{2G}{n}+C\sqrt{\frac{2}{n}
				\log\frac{2q n(n+1)}{\delta}}.
		\end{equation}
		Thus $\{\vartheta:\|F(\vartheta)-\widehat F_n\|_\infty\le\zeta_n\}$
		is a time-uniform confidence set. Once $2\zeta_n$ is below the
		cross-cardinality separation, it identifies the cardinality and has
		Euclidean diameter at most $2\zeta_n/c_*$. At a prescribed deterministic
		block count, one may instead replace $n(n+1)/\delta$ by $1/\delta$.
		Consequently the sufficient observation time for error $\eta$ at
		confidence $1-\delta$ is $O(\eta^{-2}\log(2/\delta))$ on this fixed class.
		The confidence bound applies to the observed trajectory with its dependence
		across cells intact.
	\end{theorem}
	\begin{proof}
		\textit{(i)}~First use the fixed residence width $h_0$ from
		Corollary~\ref{cor:fixedbox}, and its finite list of base and shifted
		boxes, including the initial bit condition. The maximal number of
		waits is $L=4M-2$, and every indicator is determined by time
		$W=(L+1)h_0$. Denote its exact continuous-observation event by $E$.
		Take $\Delta=h_0/K$ with integer $K$, set $J_0=W/\Delta$, and form
		$E_\Delta$ by counting observed bit changes at grid times and replacing
		the corresponding waits by differences of successive grid times
		(the first wait starts at the block boundary). Apply the same box test
		to these rounded waits, declaring a test false if too few changes have
		been seen by $W$.
		
		Uniformly in the enclosing bounded positive-rate boxes used in the
		proof of Corollary~\ref{cor:fixedbox}, the probability of two or
		more actual target flips in any one sampling interval is at most
		$(r_{\max}\Delta)^2/2$. This follows by domination by a rate
		$r_{\max}$ proposal clock. On the complement of their union, each
		observed change records exactly one actual change, with its time rounded
		up by at most $\Delta$. Each resulting wait error is at most $2\Delta$.
		If the tests differ, some one of the at most $L$ relevant actual waits
		is within $2\Delta$ of a nonzero box endpoint ($h_0$ or $2h_0$), or a
		relevant wait is at most $2\Delta$. Indeed the sum of upper box endpoints
		is at most $W$, a grid boundary, so a qualifying actual sequence is
		not lost by rounding its terminal time up. Every actual wait has
		conditional density bounded by $r_{\max}$ by the target intensity
		bound, including waits starting at a flip. A union bound gives
		$\Prob_\theta(E\triangle E_\Delta)\le C_W\Delta$ uniformly.
		
		The corresponding probabilities converge also in $C^1$ in each
		fixed-cardinality enclosing rate box. To see this, use the complete
		stationary path likelihood on $[0,W]$. Its score consists of the
		initial stationary score and the compensated jump score. The initial
		stationary distribution is smooth, uniformly positive on the compact
		positive box; each allowed rate is uniformly bounded below and above.
		The jump-score bracket therefore gives a uniform second moment bound
		for every parameter score $S_j$. Differentiating probabilities of the
		parameter-independent events yields, by Cauchy--Schwarz,
		\[
		|\partial_j(\Prob_\theta(E_\Delta)-\Prob_\theta(E))|
		\le (\Ex_\theta S_j^2)^{1/2}\Prob_\theta(E\triangle E_\Delta)^{1/2}.
		\]
		Here differentiation under the path integral is justified directly.
		On each enclosing compact positive rate box fix a reference path law
		with all the same edges and a positive initial law. The density is the
		ratio of the initial masses times the product of edge-rate ratios
		and the exponential of the negative integrated escape-rate difference.
		It and its first rate derivatives are bounded in absolute value by
		$C(1+J)C'^{J}$ on $[0,W]$, where $J$ is the complete fine jump count;
		these bounds are integrable under the reference law by Poisson
		domination. The initial stationary law and its derivatives are
		bounded by the finite irreducible stationary linear system.
		This proves the score identity, including the initial stationary
		score. The latter is uniformly bounded; the compensated jump score
		has second moment bounded by the integrated rate times squared
		logarithmic derivative, at most a class-dependent multiple of $W$.
		Thus the $C^1$ error is $O(\sqrt\Delta)$, uniformly on each enclosing
		box even across product coincidences there. The fixed-width inverse
		is used only on the separated subspace. Since $h_0$ is fixed, the finite normalizations and
		shifted differences defining the exact finite-width signature preserve
		this $C^1$ convergence. Choose $K$ large enough that on every enclosing convex box the Lipschitz
		constant of the signature error is less than half the forward lower Lipschitz
		constant of the normalized fixed-width signature. The latter constant is the
		reciprocal of a Lipschitz bound on the inverse.
		Also choose its uniform error less than one quarter of the
		cross-cardinality gap. The same compactness argument as in
		Corollary~\ref{cor:fixedbox} proves the asserted identification
		and lower Lipschitz bound. Passing back from the normalized signature
		to the raw indicator probability vector changes only a fixed constant.
		All tests now use sampled bits alone.
		
		We can also witness minimality directly at the sampled resolution.
		Include among the $q$ indicators the words starting at zero with
		$2j$ consecutive sampled bit changes, $0\le j\le 2M-2$. Their lengths
		fit in $J_0$ transitions. Write $P_{bc}(\Delta)$ for the corresponding
		fiber blocks of the sampled fine matrix. Dividing each word probability
		by $\Delta^{2j}$ gives
		\[
		z_j^\Delta=\alpha
		\bigl[\Delta^{-2}P_{01}(\Delta)P_{10}(\Delta)\bigr]^j\one.
		\]
		The two off-diagonal blocks are $\Delta R_b+O(\Delta^2)$ uniformly by
		the exponential series. Thus the leading $m$ by $m$ Hankel block of
		these moments converges uniformly to $H_m$ of
		\eqref{eq:hankel}, whose least eigenvalue is bounded away from
		zero on each compact separated class. Increase $K$ once if necessary.
		For any competing sampled cell with $m'$ selectors, its Hankel matrix
		factors into rows $\alpha A^j$ and columns $A^k\one$ with $A$ its
		scaled two-transition matrix, so has rank at most $m'$. This proves
		$m'\ge m$ even for this sampled law. The confidence bound uses the
		raw indicators, without division by small powers of $\Delta$.
		For a single allowed cardinality all separation tests across classes
		are vacuous.
		
		\noindent\textit{(ii)}~For concentration let $X_j$ be the unobserved complete cell at block
		boundary $j$, with baseline transition matrix $P$ over time $W$.
		Positivity and uniform bounds give a common minorization by
		uniformization as in Theorem~\ref{thm:feedbackstat} (with time
		$W$ instead of unit time). Take any uniform lower bound $0<\beta<1$
		on its mass. For any one indicator $Y_j$ of block $j$ let
		$f(x)=\Ex[Y_j\mid X_j=x]$ and $\mu=\pi f$, where $\pi$ is the
		baseline stationary law. The series for the finite-state Poisson equation
		\[
		g=\sum_{k\ge0}P^k(f-\mu),\qquad (I-P)g=f-\mu,
		\qquad \|g\|_\infty\le G
		\]
		converges by the minorization total variation bound, since $0\le f\le1$.
		With respect to the complete block-start history,
		$Y_j-f(X_j)+g(X_{j+1})-Pg(X_j)$ has conditional mean zero and absolute
		value at most $C$. Thus
		\[
		\sum_{j=0}^{n-1}(Y_j-\mu)=M_n+g(X_0)-g(X_n),\qquad
		\Prob(|M_n|>t)\le2e^{-t^2/(2nC^2)}.
		\]
		The equality uses no independence within or between blocks. Apply the
		martingale bounded-difference inequality, then the union bound over
		$q$ tests and $n\ge1$, using $\sum_{n\ge1}1/[n(n+1)]=1$. This proves
		\eqref{eq:confidence}. At fixed $n$ use just that union bound.
		Compactness gives a minimum-distance fit. At fixed $n$ the
		empirical indicator vector has finite range, so one may fix a
		minimizer for each possible vector. This is measurable for every $n$.
		Its signature error is at most twice the measurement error by the
		triangle inequality. An approximate fit within $\tau$ of the minimum
		adds $\tau$ to that bound. The inverse and separation bounds now
		give the assertions for the exact fit.
	\end{proof}
	
	\subsection{Robust prediction and conditional values}
	\label{sec:robustfilter}
	The preceding experiments estimate the transition law. To use an estimate for
	control, we also need to know how errors in the law and in the retained history
	affect conditional rewards.
	
	We use a finite controlled sampled instrument with fine states $X$,
	readout $o:X\to O$, and finite common action set $\mathcal A$ available
	in every readout fiber of the reachable component. For parameter
	$\theta$ in a known compact set, $P^a_\theta$ is the one-step fine
	transition matrix, and the only new observation is $o(X_{j+1})$.
	All controllers retain the sampled observations and their actual
	chosen actions. For every $a,x,y$ in this declared component assume
	\begin{equation}\label{eq:positive}
		P^a_\theta(x,y)\ge\epsilon>0,\qquad
		|P^a_\theta(x,y)-P^a_{\vartheta}(x,y)|\le L_P\|\theta-\vartheta\|_2.
	\end{equation}
	Reduce $\epsilon$ if needed so $0<\epsilon<1$ and $0<|X|\epsilon<1$.
	This assumption exceeds reachability. For the feedback cell with fixed
	sampling interval and finite menu, uniformization gives positivity and
	Duhamel's identity gives Lipschitz continuity if controlled rates are
	uniformly positive on their indicated edges and known Lipschitz functions of
	the ordered baseline parameters. Interventions must respect those labels or
	be permutation invariant.
	
	\begin{theorem}[Conditional values under truncated filtering]
		\label{thm:robustfilter}
		Under \eqref{eq:positive} let $\rho=1-\epsilon$,
		$L_0=L_P/\epsilon$, $C_0=2\log(1/\epsilon)$ and
		$C_1=L_P\sqrt{|X|/(2\epsilon)}$. For any common actual action and
		readout history of length $s\ge1$ and arbitrary starting beliefs on
		the corresponding initial fibers, filters using parameters $\theta$
		and $\vartheta$ have discrepancy
		\begin{equation}\label{eq:robustfilter}
			d_{\rm TV}(b_s^\theta,b_s^\vartheta)\le
			B_s(e):=\min\{1,C_0\rho^{s-1}+2L_0 e/\epsilon\},
			\qquad e=\|\theta-\vartheta\|_2 .
		\end{equation}
		The same bound holds when the approximate parameter and the starting point for
		the suffix are chosen from past data. The inequality holds on each realized
		history and requires no conditional independence. For $h$ further steps, any common future retained-history policy
		has future transcript discrepancy at most
		\begin{equation}\label{eq:robustvalue}
			D_{s,h}(e):=\min\{1,B_s(e)+C_1\sqrt h\,e\}.
		\end{equation}
		For any common measurable future payoff in $[0,1]$ this bounds the
		conditional prediction and supremum-value errors. A policy optimized
		in the approximate model is within $2D_{s,h}(e)$ of the true conditional
		optimum, plus its own optimization error. Additive rewards in $[0,1]$
		per step have the corresponding errors multiplied by $h$.
	\end{theorem}
	\begin{proof}
		For positive probability vectors $u,v$ on the same fiber use the
		projective oscillation
		$z(u,v)=\max_i\log(u_i/v_i)-\min_i\log(u_i/v_i)$.
		After a transition and conditioning on the same observed fiber, both
		unnormalized output vectors have entries in $[\epsilon,1]$; even for
		boundary or different initial fibers the output oscillation is at most
		$C_0$. For a fixed matrix and common next fiber, interpolate input
		vectors geometrically by $u_t(i)\propto v_i\exp(t\ell_i)$ with
		$\ell_i=\log(u_i/v_i)$. The derivative of the log ratio of two output
		entries $j,k$ is the difference of the two means of $\ell$ with weights
		\[
		w_j(i)=\frac{u_t(i)P(i,j)}{\sum_i u_t(i)P(i,j)},\qquad
		w_k(i)=\frac{u_t(i)P(i,k)}{\sum_i u_t(i)P(i,k)}.
		\]
		Both probability laws dominate $\epsilon u_t$. Their expectation
		difference is therefore at most $(1-\epsilon)\operatorname{osc}\ell$
		in absolute value. Integrate to obtain $z$-contraction by $\rho$.
		At a fixed input the two matrices have entry log ratios bounded by
		$L_0 e$, by the mean-value bound for the logarithm. Output oscillation
		caused by changing the matrix is at most $2L_0 e$. The triangle
		inequality and the contraction give the recursion $z_{j+1}\le\rho z_j+
		2L_0 e$ after the first step. Finally $d_{\rm TV}(u,v)\le z(u,v)$:
		use the same geometric interpolation and integrate its derivative,
		whose $\ell^1$ norm is at most $\operatorname{osc}\ell$. This proves
		\eqref{eq:robustfilter}. The construction uses no probabilistic
		assumption on how the recorded controls were selected.
		
		Given identical starting fine laws, the relative entropy between the
		complete future path laws with common policy is the sum of expected
		one-step row relative entropies, because the common policy factors
		cancel. For probability rows $p,q$ the inequality $\log t\le t-1$
		gives $D(p\Vert q)\le\sum_y(p_y-q_y)^2/q_y$. By
		\eqref{eq:positive} this is at most $|X|L_P^2e^2/\epsilon$ per step.
		Pinsker's inequality and forgetting the hidden states give discrepancy
		at most $C_1\sqrt h\,e$. For unequal starting beliefs add their total
		variation discrepancy by the stochastic-kernel contraction. This
		proves \eqref{eq:robustvalue} also for history-dependent policies,
		conditioned on a fixed actual past. The payoff and optimal-value
		claims follow by the bounded-payoff and two-error comparisons. A
		policy is evaluated on the same future observation alphabet in both
		models; no comparison of different policy information sets is used.
	\end{proof}
	
	\subsection{Learning and control without resetting the microscopic state}
	\label{sec:jointcontrol}
	
	Estimation and control now take place on the same trajectory. The state reached
	during exploration becomes the starting state for control, so we must bound the
	effect of that initial belief on future rewards.
	
	Let $V_h^\theta(b)$ maximize the expected sum of known rewards
	$g(o,a,o')\in[0,1]$ over $h$ steps from belief $b$ on its readout fiber.
	Policies use sampled observations, past actions and private randomness.
	Backward maximization gives optimal finite policy trees.
	
	\begin{lemma}[Logarithmic span of belief values]
		\label{lem:span}
		Under \eqref{eq:positive} uniformly in $\theta$,
		\begin{equation}\label{eq:span}
			S_h:=\sup_b V_h^\theta(b)-\inf_b V_h^\theta(b)
			\le C_S\log(2+h).
		\end{equation}
		The extrema range over all initial readout fibers and all beliefs in
		those fibers. The span estimate uses additive bounded rewards and a common action set.
		Contraction under arbitrary closed-loop policies would be a stronger property.
	\end{lemma}
	\begin{proof}
		For beliefs on the same fiber the value is $h$-Lipschitz in total
		variation, since any fixed policy has reward in $[0,h]$ and is a
		stochastic experiment from the starting fine law. Consider two
		arbitrary starting beliefs and a policy optimal for the first. For
		$k\le h$ the second system uses this policy's first $k$-step tree with
		the first starting readout as a fixed fictitious initial readout,
		then uses its own optimal continuation based on its true conditional
		belief. This is an admitted history policy because the actions are
		common and the fictitious initial readout is a fixed constant. Couple
		the two first transitions conditional on their fine starts and common
		first action. With probability at least $\omega=|X|\epsilon>0$ the
		fine endpoints agree, since both rows dominate $\epsilon$ times
		counting measure. On this coupling event all later fine transitions
		and observations through step $k$ can be identical using common
		innovations and common first-tree actions. On its complement there
		is no matching requirement. Regardless of the first start, after one
		matched observation both posterior rows on its fiber are positive.
		Along the common $k$-step observation history their true conditional
		beliefs have total variation distance at most $C_0\rho^{k-1}$ by the
		proof of Theorem~\ref{thm:robustfilter} at $e=0$. The beliefs here
		are conditional under their own uncoupled experiment laws, not under
		conditioning on the coupling event. Hence on that event the two
		continuation values differ by at most $(h-k)C_0\rho^{k-1}$. On its
		complement their difference is at most $S_{h-k}$. The first $k$
		expected rewards differ by at most $k$. Since the second system's
		optimal value is at least that of this admissible policy, taking the
		supremum over both starts gives
		\[
		S_h\le k+(1-\omega)S_{h-k}+hC_0\rho^{k-1}.
		\]
		For a given upper horizon $H$, choose one integer $k=O(\log(2+H))$
		with $H C_0\rho^{k-1}\le1$. For $h\le k$ use $S_h\le h$. For
		$k<h\le H$ iterate the displayed inequality with this same $k$; the
		geometric sum gives $S_h\le(k+1)/\omega$. Take $H=h$ to obtain
		\eqref{eq:span}.
	\end{proof}
	
	\begin{theorem}[Regret for a continuing feedback cell]
		\label{thm:jointcontrol}
		Suppose a baseline action has a finite length-$J_0$ sampled signature
		with the uniform inverse and continuing confidence bound of
		Theorem~\ref{thm:sampleinverse}. As in Section~\ref{sec:robustfilter},
		assume \eqref{eq:positive} and the known common control contract
		for every action used, including the baseline. In the feedback cell
		the baseline satisfies this by uniformization at the fixed sampling
		interval and smooth dependence on its rates. The fine space may be unknown among finitely many
		cardinalities, provided a uniform bound holds on each and the baseline
		signature separates the classes; comparisons after correct identification
		use the same ordered fine space. For a deterministic horizon $H$ of
		sampled steps, run the baseline for $l=nJ_0$ steps, fit an admissible
		parameter $\widehat\theta$, and divide the remaining steps into blocks
		of lengths $h_j\le h$, with at most $1+H/h$ blocks (integer $h\ge1$).
		The lengths are fixed in advance or chosen from the learner's past
		at the start of each block, and $1\le l\le H$. At each block start
		reconstruct the estimated-model belief using the last $1\le s\le l$ actually observed steps and applied actions, from any
		starting belief on the initial suffix fiber. Execute an optimal policy
		for that belief and estimated model for the length of the block. Use an
		arbitrary admitted policy if the fit is undefined. Suppose the baseline
		fit has correct cardinality and error at most $e$ with probability at least
		$1-\delta$ uniformly in the true parameter and arbitrary initial fine
		law. \par
		\noindent\textup{(i)}~Then the total expected reward regret relative to the true
		known-model full-horizon optimum, with the same sampled information
		contract and the true initial belief, satisfies
		\begin{equation}\label{eq:regret}
			\mathrm{Reg}_H\le l+(1+H/h)C_S\log(2+h)
			+2H D_{s,h}(e)+H\delta.
		\end{equation}
		\par
		\noindent\textup{(ii)}~In particular, on the compact separated feedback classes with fixed
		control menu specified above, there is a no-reset procedure with
		\begin{equation}\label{eq:rate}
			\mathrm{Reg}_H=O(H^{3/4}\log(2+H))=o(H).
		\end{equation}
		All constants depend on the fixed model class, sampling interval and
		control menu, not on the actual hidden trajectory. The bound gives an achievable regret rate. Optimality of the exponent remains
		undecided.
	\end{theorem}
	\begin{proof}
		\textit{(i)}~All decisions are retained-history decisions. The good event of correct
		fit and estimation error at most $e$ is measurable in the exploration
		history for each fixed true model. On this event, at each later block start, the actual
		true posterior (using the entire past) and the fitted suffix posterior
		satisfy \eqref{eq:robustfilter}: use the actual true posterior at
		the suffix start as the first starting belief. In particular no
		independence of the fitted model from that past suffix is required.
		The conditional true expected reward of the chosen block policy is
		at least $V_{h_j}^\theta(b_{\rm true})-2h_jD_{s,h_j}(e)$ by
		Theorem~\ref{thm:robustfilter}. This is at least
		$\inf_b V_{h_j}^\theta(b)-2h_jD_{s,h}(e)$. To make the comparison precise, put $m_t=\inf_b V_t^\theta(b)$
		and $M_t=\sup_b V_t^\theta(b)$. Let $G$ denote correct identification
		and the stated error bound. This is an exploration event for fixed
		truth. Each block length is measurable at its start, as is existence
		of the block. Multiply each conditional bound by its existence
		indicator and $1_G$, then take expectations and sum, padding with
		empty blocks if needed. Nonnegativity of rewards gives
		\[
		\Ex R_{\rm learn}\ge
		\Ex\!\left[1_G\sum_j m_{h_j}\right]-2H D_{s,h}(e)
		\ge\Ex\sum_j m_{h_j}-H\delta-2H D_{s,h}(e).
		\]
		For \emph{each deterministic} partition of the last $H-l$ steps,
		conditioning the oracle at those deterministic boundaries gives
		$V_H^\theta(b_0)\le l+\sum_j M_{h_j}$. Past information can select
		a continuation tree but cannot exceed the supremum for that length.
		The bound holds for every such numerical list, hence also after averaging
		over the learner's partition. This avoids conditioning the oracle on
		the learner's future. Since Lemma~\ref{lem:span} gives
		$M_t-m_t\le C_S\log(2+t)$,
		subtraction gives \eqref{eq:regret}. If the initial readout is
		random, average the same inequality over its distribution.
		
		\noindent\textit{(ii)}~For large $H$ take $e=H^{-3/8}$, $\delta=H^{-1}$,
		$h=\lfloor H^{1/4}\rfloor$, and $s=O(\log H)$ with
		$C_0\rho^{s-1}\le H^{-1}$. At a prescribed block count,
		Theorem~\ref{thm:sampleinverse} gives $n=O(H^{3/4}\log H)$
		to attain this $e$ and $\delta$ with a minimum-distance fit. For all
		sufficiently large $H$, $s\le l<H$ and the cardinality gap is resolved.
		Substitute in \eqref{eq:regret}: the span term is
		$O(H^{3/4}\log H)$ and the model error term is $O(H^{3/4})$.
		Bound the finitely many smaller horizons by $H$. This proves
		\eqref{eq:rate}. For fixed $\Delta$ the sampled horizon is
		proportional to physical time; the theorem compares rewards charged
		per sampled step. The comparison uses the sampled record. An oracle with access to the unobserved
		paths between samples would have a different information set.
	\end{proof}
	
	Xiong and coauthors use spectral estimation and belief control for an
	average-reward partially observed decision problem~\cite{XiongEtAl2022}. The estimator
	in this theorem uses an invertible finite baseline signature, potentially
	separating several hidden cardinalities. At each block the learner reconstructs
	its belief from a recent suffix of the continuing trajectory. The comparator is
	the known-model finite-horizon optimum. These assumptions and comparators	preclude a direct ordering of the regret rates.
	
	\begin{proposition}[Safety costs of informative actions]
		\label{prop:safelearn}
		\textup{(i)}~In the setting of Theorem~\ref{thm:jointcontrol}, let a block
		failure event be any measurable event of its retained transcript
		(including a declared functional threshold or recovery test). If an
		approximate-model chosen block policy has predicted failure probability
		at most $\alpha_j$, then on the good fit event its true conditional
		failure probability is at most $\min\{1,\alpha_j+D_{s,h_j}(e)\}$.
		In particular an admitted selection rule that ensures these bounds
		and has exploration failure probability at most $\alpha_0$ satisfies,
		for deterministic block lengths and bounds,
		\[
		\Prob(\text{at least one declared failure})\le
		\min\{1,\alpha_0+\delta+\sum_j(\alpha_j+D_{s,h_j}(e))\}.
		\]
		For predictable block lengths or bounds, use the expectation of the
		sum on the right or any deterministic upper bound for it. Existence
		of a feasible such rule remains a separate question.
		
		\noindent\textup{(ii)}~Conversely consider a separate two-model finite admitted instrument
		contract, with the same observed initial law, a common safe menu, and
		identical retained transcript laws for every policy using only that
		menu. Suppose every first action outside the safe menu causes an
		immediate recorded functional failure with conditional probability at
		least $\lambda>0$ in both models. For every adaptive policy with
		probability of any failure at most $\alpha$ in both models, and every
		estimator of the binary model label, the maximal expected absolute
		identification error is at least
		\begin{equation}\label{eq:safetylower}
			\frac12(1-\min\{1,\alpha/\lambda\}).
		\end{equation}
		This bound is sharp over such instrument contracts. In particular,
		error at most $1/4$ can require $\alpha\ge\lambda/2$ even with unlimited
		opportunities for safe observations.
	\end{proposition}
	
	\begin{proof}
		\textit{(i)}~Apply \eqref{eq:robustvalue} to the failure indicator; no positive
		margin assumption on this exact finite transcript event is needed.
		The good fit event is determined by the exploration data for fixed
		truth. Sum the conditional bounds on this event and add the failure
		probabilities of the fit and exploration. The certificate only controls
		the declared retained events, not unobserved microscopic failures.
		
		\noindent\textit{(ii)}~For the separate lower bound couple the two experiments using their
		common safe transcript law and common policy randomization until the
		first action outside the safe menu. The event of such an action by the
		end of the experiment has a common probability $p$ (use finite
		prefixes, or monotone limits for an unbounded horizon). On its
		complement the transcripts coincide. The safety requirement gives
		$\lambda p\le\alpha$. Their full transcript total variation distance
		is therefore at most $p$. The two-point absolute-loss bound of
		Theorem~\ref{thm:radius} yields \eqref{eq:safetylower}.
		For sharpness take a static hidden label with an admitted safe identity
		operation emitting a common symbol. A single probe reveals the label
		and independently sets an absorbing failure flag with probability
		$\lambda$; the flag and revealed label are retained. These are finite
		marked instruments on the label and the flag, with safe observations
		independent of the label. Probe with probability
		$\min\{1,\alpha/\lambda\}$ and report the revealed label.
		Otherwise report $1/2$. The failure probability is
		$\min\{\lambda,\alpha\}$ and the maximal error attains
		\eqref{eq:safetylower}. This example uses a finite experiment and lies outside the uniformly positive
		class in \eqref{eq:positive}. Thus information acquisition and functional
		viability need not be jointly attainable simply by waiting longer.
	\end{proof}
	
	\paragraph{Observation time under population growth.}
	\label{subsec:observation-time}
	The horizon in Theorem~\ref{thm:jointcontrol} counts decisions at fixed size.
	Under population growth the inverse constant, minorization and
	cardinality gap may vary.
	With known cardinality the confidence bound of
	Theorem~\ref{thm:sampleinverse} implies consistency in probability
	if $\delta_n\to0$ and $\zeta_n(\delta_n)/c_*\to0$ along the growing
	family. The bound alone gives no necessity statement.
	
	\begin{remark}[Learning under a policy]
		\label{rem:inference-status}
		The missing-information identity~\cite{Louis1982} tests local
		sensitivity, while finite-word equivalence~\cite{Tzeng1992} tests
		equality of observed laws. In a feedback cell, distinct rate products
		permit recovery up to relabelling (Theorem~\ref{thm:feedbackinverse}).
		Proposition~\ref{prop:feedbackgauge} describes changes of parameters
		that can remain invisible when identifiability fails.
		
		For independent experiments, optimal design~\cite{KieferWolfowitz1960}
		and the greedy bound for submodular objectives~\cite{NemhauserEtAl1978}
		apply to the information matrices. Two sensors on the same path can
		each give zero information in isolation and positive information
		together (Theorem~\ref{thm:jointdesign}). The finite-sample bounds use
		concentration~\cite{Hoeffding1963} and Fano's inequality~\cite{Yu1997}.
		For a continuing policy, self-normalized estimates
		\cite{AbbasiYadkoriEtAl2011} and occupation flows~\cite{Puterman1994}
		account for dependence on the observed path. Theorem~\ref{thm:jointcontrol}
		quantifies the resulting cost of learning during control.
	\end{remark}
	
	\clearpage
	\pagestyle{partheads}
	\markright{What observations determine across models}
	\thispagestyle{plain}
	\begingroup
	\outersectionlevels
	
	\section{What observations determine about a packaging system}
	\label{sec:synthesis}

	The data of Part~\ref{part:foundations} let us ask which features of a
	packaging system enter each prediction. For example, fix the admitted
	states, aggregate generator, clock, observation and proposed limiting
	flow at the corresponding scales. Changing the decomposition into
	marked channels cannot affect the test in
	Theorem~\ref{thm:uniform-law}, but it can change a channel current
	(Theorem~\ref{thm:driventransport}). Identical state dynamics can
	therefore support distinct transport predictions.

	\subsection{From local package records to a global prediction}
	Do the local records admit a common realization? If they do, which
	global quantities do they determine? Table~\ref{tab:core-map} compares
	the hypotheses. The criterion of Section~\ref{sec:global-supports}
	ranges over all nonempty relations on the given alphabets. For
	conserved labels in Theorem~\ref{hoc:thm:profile}, agreement on
	overlaps can coexist with failure of realization
	(Remark~\ref{rem:profile-globalization}). Once a realization exists,
	the number of possible labels is exactly $p^\eta$.
	
	The representation matters through the information it retains. A join
	tree permits assembly of compatible tuples for the full join under
	Proposition~\ref{prop:assembly}. Further admission constraints can
	remove completions, changing the prediction problem in
	Theorem~\ref{thm:exterior-information}. A lattice embedding supplies
	displacements for a spatial current. Predicting a marked replacement
	requires no such geometry.
	
	\begin{table}[!htbp]
		\small
		\renewcommand{\arraystretch}{1.17}
		\caption{Globalization and recovery under the indicated hypotheses}
		\label{tab:core-map}
		\begin{tabularx}{\linewidth}{@{}l>{\raggedright\arraybackslash}X>{\raggedright\arraybackslash}X@{}}
			\toprule
			Result & What is determined & Hypotheses\\
			\midrule
			\multicolumn{3}{@{}l}{\emph{Globalization}}\\
			Sec.~\ref{sec:global-supports} & All compatible supports extend iff the cover admits a join tree after deletion of singleton coordinates & Fixed finite nonempty alphabets, all nonempty admitted relations and covering charts\\
			Prop.~\ref{prop:assembly} & Reduced charts assemble, $m(X)=\bar X$ & Finite join tree, coordinate surjections, equal separator projections and joint separator lifting\\
			Thm.~\ref{thm:reduce} & Gluing commutes with reduction iff $\Delta\equiv0$. The defect bounds path error & Exact local factors, matching separator marginals and state exactness\\
			Thm.~\ref{thm:separatorcount} & Join size, entropy defect and chart-query complexity & Finite join tree with running intersection and, for (iii), labelled nondestructive chart queries\\
			Thm.~\ref{hoc:thm:profile} & Each realizable atlas has $p^\eta$ labels. Rigidity is equivalent to dual generation. The least chart size equals the collective order & Nilpotent Lie algebra over $\mathbb F_p$ of class $c<p$, BCH group and covering supports\\
			\midrule
			\multicolumn{3}{@{}l}{\emph{Inverse recovery}}\\
			Thm.~\ref{thm:radius} & Optimal recovery error & Metric target and retained-data map\\
			Thm.~\ref{thm:reachable} & Rates are identified exactly on reachable edges & Finite states, common positive supports and policies based on retained histories\\
			Thm.~\ref{thm:separatorgauge} & Additive chart rates up to separator gauges and the identifiable dimension & Finite running-intersection join and additive aggregate rate\\
			Thm.~\ref{thm:locking-response} & The locking response through degree five recovers weighted pairs and triples. Degree three can fail & Phase-locking potential, positively weighted carriers of size two or three, connected pair projection and known $\alpha\ne0$\\
			Thm.~\ref{thm:paschjoint} & Phase and transport data recover $(p,q,\delta)$ with Lipschitz inverse & Rings with $N>6$, the two Pasch libraries, common weights and known $\alpha\ge0$ and $\rho$\\
			\midrule
			\multicolumn{3}{@{}l}{\emph{Functional recovery after a shock}}\\
			Prop.~\ref{prop:resiliencetransfer} & Bounds on loss and recovery time from path error & Lipschitz functional readout\\
			Thm.~\ref{thm:recovery-region-transfer} & Transfer of recovery regions and boundaries with sharp boundary error $e/\kappa$ & Uniform transcript bound, compact convex label domain and crossing or margin hypotheses\\
			\bottomrule
		\end{tabularx}
	\end{table}
	
	\Needspace{23\baselineskip}
	\subsection{Prediction errors for different observations of an assembly}
	
	For a scalar target, the minimax absolute error at an attained exact
	observation is half the difference between the supremum and infimum
	on its fiber
	(Theorem~\ref{thm:radius}). The first six rows below each compare two specified systems. Their errors give
	lower bounds on any larger class containing the pair. The last
	three vary a specified parameter or permutation with the remaining
	model data fixed.
	
	\par\smallskip
	\begingroup
	\small
	\setlength{\tabcolsep}{4pt}
	\renewcommand{\arraystretch}{1.26}
	\noindent\begin{tabularx}{\linewidth}{@{}l>{\raggedright\arraybackslash}X>{\raggedright\arraybackslash}Xc>{\raggedright\arraybackslash}X@{}}
		\toprule
		Result & Retained observation & Collective target & Error & Resolving information\\
		\midrule
		\multicolumn{5}{@{}l}{\emph{Two specified systems}}\\
		\ref{cor:formation-flows} & All proper input counts & Limiting active fraction & $(1-q)/2$ & Admission relation\\
		\ref{prop:fluctsep} & Unit hazard and mean limit & $N\operatorname{Var}Y_N(t)$ & $q(1-q)/2$ & Joint reset size\\
		\ref{cg:cor:emergence} & Individual path laws & Pair agreement at $t$ & $\tfrac{59}{120}(1-e^{-2t})$ & Joint path law\\
		\ref{ccc:thm:separation} & Block labels on one orbit & $\log\mu_c$ & $(\log p)/2$ & Last incidence rank\\
		\ref{nrs:thm:ldp} & Stationary block law & Log phase count & $k(\log p)/2$ & Central orbit size\\
		\ref{thm:paschresilience} & Healthy phase law and pair incidence & Minimum restoration per unit & $\lceil n/2\rceil/(12n)$ & Labelled triple supports\\
		\addlinespace[2pt]
		\multicolumn{5}{@{}l}{\emph{Specified parameter and permutation families}}\\
		\ref{thm:driventransport} & Passive occupations & Current slope $J'(0)$ & $dM(\rho)$ & Selective drive\\
		\ref{ex:phase-tree} & Limiting semigroup & Phase $3$ mass in the limit & $1/2$ & Slowest edge\\
		\ref{prop:clockrecovery} & Invariant state density & Radial noise fraction & $1/2$ & Variation of the limiting path\\
		\bottomrule
	\end{tabularx}
	\par\smallskip
	\noindent Here $q=e^{-t}$. In the first row the two binary laws following
	Corollary~\ref{cor:formation-flows} have identical proper completion
	counts. For any common initial limit $p_0\in[0,1]$, their limiting
	fractions differ by $1-q$. Pair agreement refers to the $A_5$
	example following Corollary~\ref{cg:cor:emergence}. For the phase count, $k$ is the number of blocks and
	$0<\mu<\min(\mu_{c,A},\mu_{c,B})$. Restoration follows complete
	removal of type one and precedes the first cascade event.
	The last three comparisons vary the bias in $[-d,d]$, $0\le d<1$,
	permute the three rate exponents, and vary the limiting clock
	$k\in[0,\infty]$ at fixed $r>0$, respectively.
	\par\endgroup
	\medskip
	
	The rows use different classes and targets. In particular, equality
	of projected laws at every size can conceal a difference in the
	stability of a larger system. In each of the group assemblies in
	Section~\ref{sec:conservation-transport}, fix the architecture and attempt rates
	before taking $N\to\infty$. Increasing the final incidence rank by one
	multiplies the central block size by $p$ and divides $\mu_c$ by $p$
	(Theorem~\ref{ccc:thm:separation}). For $\mu>0$ on the matched orbits the
	stationary block counts have the same multinomial law for every
	$N$ (Corollary~\ref{ccc:cor:stationary}). For positive mutation below both uniform thresholds, the ratio of the larger to the smaller number of limiting
	stationary atoms is
	$p^k$ (Theorem~\ref{nrs:thm:ldp}). Each projects to the same
	uniform block vector. In the bistable interval, under the
	hyperbolicity assumption, Theorem~\ref{nrs:thm:ldp}\textup{(iii)}
	reduces selection to comparing $k+1$ directed-tree costs. The
	variational formula alone does not locate a coexistence threshold
	or determine the relative masses at a tie.
	
	\subsection{Changing the observation, clock or intervention}
	
	Changing the observation clock can reveal motion hidden on a shorter
	time scale. In the tricritical model with Gibbs starts and $a_N=N^{-2/3}$,
	the limiting quadratic variation of the rescaled squared radius is
	zero on the $N^{2/3}$ clock and $2bt$ over $[0,t]$ on the $N$ clock
	(Theorems~\ref{thm:mobility} and~\ref{thm:globalmicro}).
	On the first clock the rate of the raw sum of squared jumps can
	stay positive even though the limit has zero quadratic variation
	(see the calculation after Proposition~\ref{prop:clockrecovery}).
	
	Even when a parameter is identifiable, the precision needed to recover
	it depends on the experiment.
	At fixed $l=p+q$ in Theorem~\ref{thm:paschjoint}, the transport
	coefficient $D=59l+2p$ has slope two in $p$. For the normalized
	phase symbol in the finite-ring calculation that follows that theorem,
	the slope is of order $n^{-4}$ at fixed nonzero winding and mode
	with $\alpha>0$. This comparison requires calibrated probes and weights shared
	by the two experiments.
	
	For a finite action library with factored readouts, matched reduced
	initial laws and a common policy on observed histories,
	Corollary~\ref{cor:transfer} transfers weak limits when the cumulative
	error vanishes. A related difficulty arises when a prediction guides
	an intervention.
	Theorem~\ref{thm:feedback} bounds the failure probability by
	$r_N(T)/\eta$ for trajectory error $r_N(T)$ and positive safety margin
	$\eta$. At boundary contact even uniform trajectory convergence can
	fail to predict survival (Example~\ref{ex:boundary}). When recovery is
	observable from a retained transcript, total variation bounds control
	its optimal probability directly. A two-sided crossing condition
	suffices for convergence of the boundary in initial state space.
	Under the linear margins of Theorem~\ref{thm:recovery-region-transfer},
	a uniform probability error $e<\kappa s_0$ moves that boundary by at most
	$e/\kappa$, with equality possible in one step.
	
	Inference also depends on how long the observation lasts.
	Sections~\ref{sec:inference} and~\ref{sec:latent} distinguish
	identification from the precision available in a finite sample.
	Proposition~\ref{prop:feedbackgauge} gives families of parameters
	with identical observed laws. In that setting, extending the
	observation time alone cannot distinguish the alternatives.
	
	\Needspace{32\baselineskip}
	\subsection{Open questions on admission, observation and control}
	\begingroup\setlength{\parskip}{4pt}
	\emph{How much of the admission relation must be retained?}
	Consider a family of assemblies with autonomous observed generators.
	Fix the proposals and observation rule at each size. Which conditions
	on the formation relations guarantee that the static completion
	tables on at most $r$ inputs determine the observed generator for
	some $r$ independent of size
	(Example~\ref{ex:restriction-systems}\textup{(i)})?
	Theorem~\ref{thm:formation-choice}\textup{(iii)} shows why restricting
	the proposals to single inputs alone cannot guarantee such a bound.
	
	\emph{When is there a best admissible observation?}
	For each fixed measurement the midpoint rule attains the minimax
	error in Proposition~\ref{prop:fiber-minimax}. The infimum over a
	family of measurements can nevertheless fail to be attained. Which
	conditions on the permitted package observations and their
	restrictions ensure that some measurement of dimension at most $d$
	attains the infimum for a given output and time horizon?
	
	\emph{What is the cost of recovering information from a trajectory?}
	In the feedback model, Proposition~\ref{prop:neargauge} bounds the
	observation time needed to distinguish two alternatives near a pair
	with identical observed laws. Can an experiment under the same
	sampling assumptions attain that order? For the continuing control
	problem of Theorem~\ref{thm:jointcontrol}, can one improve the
	exponent $3/4$ in the regret bound while keeping the observation
	and control rules fixed?
	\par\endgroup
	\Needspace{10\baselineskip}
	\subsection{Conclusion}
	The framework developed here relates the collective dynamics of
	packaging systems to the selection of local states, the admission of
	joint states and the interactions that act on them. In
	Theorem~\ref{thm:formation-choice} the same inputs, interfaces and
	proposed updates support different autonomous laws. The admission
	relation selects the law even though all proper completion counts
	agree. Corollary~\ref{cor:formation-flows} carries this distinction
	between autonomy and determination to macroscopic trajectories.

	For a finite admission relation, Theorem~\ref{thm:exterior-information}
	characterizes when observing the reduced exterior of a part cannot
	improve optimal uniform prediction for any admissible marked
	replacement. Theorem~\ref{thm:uniform-law} applies more generally to
	finite continuous-time Markov chains observed in a common compact
	Euclidean set. In a packaging system, admission and the channel laws
	supply the generator used to test convergence to a prescribed Lipschitz
	flow on bounded intervals, uniformly over admitted starts.

	The two families of triples on six labels give a complementary
	test. Their pair counts agree, yet their critical parameters in the
	exchange model differ (Corollary~\ref{cor:pasch-critical}). In the
	shock model, even the full phase vector field of the healthy assembly
	at $\alpha=0$ can agree while the minimum restoration costs differ
	(Theorem~\ref{thm:paschresilience}). With the phase potential and
	known $\alpha\ne0$ of Theorem~\ref{thm:locking-response}, a labelled
	detuning experiment recovers the triple weights.
	
	The six clauses of Definition~\ref{def:system} separate the structure
	that produces a collective law from the information needed to predict
	it. To test a proposed record, one may vary admission, carrier
	membership or interaction marks while keeping the record fixed. One
	pair of assemblies with different target values proves that the record
	is insufficient. Determination requires agreement on every pair with
	the same record.
	
	\endgroup
	
	\clearpage
	\pagestyle{plain}
	\phantomsection
	\addcontentsline{toc}{part}{Declaration and references}
	\section*{Declaration of AI use}
	The author used ChatGPT (OpenAI) and Claude (Anthropic) to assist
	with mathematical analysis, the development and revision of proofs,
	symbolic and numerical checks, reference checking and preparation of
	the text. The author is responsible for the arguments, citations and
	conclusions.
	
	\Needspace{8\baselineskip}
	\pdfbookmark[1]{References}{full.references}


\begin{thebibliography}{999}
		\small\raggedright
		\interlinepenalty=10000
		\setlength{\itemsep}{1.6pt}
		\setlength{\parskip}{0pt}
		\bibitem{MaPackaging}
		R. Ma, \emph{Packaging Systems: Intrinsic Structure, Recovery Ranks, and Globalization Theorems},
		preprint, arXiv:2610.33092 (2026). \url{https://arxiv.org/abs/2610.33092}.
		\url{https://doi.org/10.48550/arXiv.2610.33092}.
		
		\bibitem{MaStructural}
		R. Ma, \emph{Structural Packaging: Foundations, Faithful Amalgamation, and Rigidity},
		preprint, arXiv:2611.36628 (2026). \url{https://arxiv.org/abs/2611.36628}.
		\url{https://doi.org/10.48550/arXiv.2611.36628}.
		
		\bibitem{MaDynamical}
		R. Ma, \emph{Dynamical Packaging Systems: Evolution, Invariants, and Local-to-Global Realization},
		preprint, arXiv:2611.41492 (2026). \url{https://arxiv.org/abs/2611.41492}.
		\url{https://doi.org/10.48550/arXiv.2611.41492}.
		
		\bibitem{BattistonEtAl2020}
		F. Battiston, G. Cencetti, I. Iacopini, V. Latora, M. Lucas, A. Patania, J.-G. Young and G. Petri,
		``Networks beyond pairwise interactions: Structure and dynamics,'' \emph{Physics Reports} \textbf{874} (2020), 1--92.
		\url{https://doi.org/10.1016/j.physrep.2020.05.004}.
		
		\bibitem{BattistonEtAl2026}
		F. Battiston, C. Bick, M. Lucas, A. P. Mill\'an, P. S. Skardal, and Y. Zhang, ``Collective dynamics on
		higher-order networks,'' \emph{Nature Reviews Physics}
		\textbf{8} (2026), 146--159.
		\url{https://doi.org/10.1038/s42254-025-00916-3}.
		
		\bibitem{LaRockLambiotte2025}
		T. LaRock and R. Lambiotte, \emph{Exploring the non-uniqueness of node co-occurrence matrices of hypergraphs},
		preprint, arXiv:2506.01479 (2025). \url{https://arxiv.org/abs/2506.01479}.
		\url{https://doi.org/10.48550/arXiv.2506.01479}.
		
		\bibitem{Cozzo2026}
		E. Cozzo, \emph{Neither graphs nor hypergraphs: structural moments of higher-order interactions determine stochastic social-impact dynamics},
		preprint, arXiv:2611.24252 (2026). \url{https://arxiv.org/abs/2611.24252}.
		\url{https://doi.org/10.48550/arXiv.2611.24252}.
		
		\bibitem{PeixotoEtAl2026}
		T. P. Peixoto, L. Peel, T. Gross and M. De Domenico, \emph{Graphs are maximally expressive for higher-order interactions},
		preprint, arXiv:2602.16937 (2026). \url{https://arxiv.org/abs/2602.16937}.
		\url{https://doi.org/10.48550/arXiv.2602.16937}.
		
		\bibitem{RommensEtAl2026}
		C. Rommens, P. Traversa, G. Ferraz de Arruda and Y. Moreno, ``Beyond expressiveness in pairwise and higher-order models,''
		\emph{Frontiers in Complex Systems} \textbf{4} (2026), 2019712.
		\url{https://doi.org/10.3389/fcpxs.2026.2019712}.
		Preprint \url{https://arxiv.org/abs/2609.26031}.
		
		\bibitem{BeeriEtAl1983}
		C. Beeri, R. Fagin, D. Maier and M. Yannakakis,
		``On the desirability of acyclic database schemes,'' \emph{J. ACM} \textbf{30} (1983), 479--513.
		\url{https://doi.org/10.1145/2402.322389}.
		
		\bibitem{KipnisLandim1999}
		C. Kipnis and C. Landim,
		\emph{Scaling Limits of Interacting Particle Systems}, Springer (1999).
		\url{https://doi.org/10.1007/978-3-662-03752-2}.
		
		\bibitem{KemenySnell1976}
		J. G. Kemeny and J. L. Snell, \emph{Finite Markov Chains}, Springer, New York (1976, first published in 1960). ISBN 978-0-387-90192-3.
		\url{https://link.springer.com/book/9780387901923}.
		
		\bibitem{LarsenSkou1991}
		K. G. Larsen and A. Skou, ``Bisimulation through probabilistic testing,''
		\emph{Information and Computation} \textbf{94} (1991), no.~1, 1--28.
		\url{https://doi.org/10.1016/0890-5401(91)90030-6}.
		
		\bibitem{BaierEtAl2000}
		C. Baier, B. Engelen and M. Majster-Cederbaum, ``Deciding bisimilarity and similarity for probabilistic processes,''
		\emph{Journal of Computer and System Sciences} \textbf{60} (2000), no.~1, 187--231.
		\url{https://doi.org/10.1006/jcss.1999.1683}.
		
		\bibitem{Tzeng1992}
		W.-G. Tzeng, ``A polynomial-time algorithm for the
		equivalence of probabilistic automata,'' \emph{SIAM Journal on Computing}
		\textbf{21} (1992), 216--227. \url{https://doi.org/10.1137/0221017}.
		
		\bibitem{LittmanEtAl2001}
		M. L. Littman, R. S. Sutton, and S. Singh,
		``Predictive representations of state,'' \emph{Advances in Neural
			Information Processing Systems 14} (NIPS 2001), 1555--1561.
		\url{https://proceedings.neurips.cc/paper_files/paper/2001/file/1e4d36177d71bbb3558e43af9577d70e-Paper.pdf}.
		
		\bibitem{BianAbate2017}
		G. Bian and A. Abate, ``On the relationship between bisimulation and trace equivalence in an approximate probabilistic context,''
		\emph{Foundations of Software Science and Computation Structures, FoSSaCS 2017, LNCS} \textbf{10203} (2017), 321--337.
		\url{https://doi.org/10.1007/978-3-662-54458-7_19}.
		Extended version \url{https://arxiv.org/abs/1701.04547}.
		
		\bibitem{Freuder1991}
		E. C. Freuder, ``Eliminating interchangeable values in constraint satisfaction problems,'' \emph{Proceedings of the Ninth National Conference on Artificial Intelligence} (AAAI-91), 1991, pp.~227--233. \url{https://cdn.aaai.org/AAAI/1991/AAAI91-036.pdf}.
		
		\bibitem{Donoho1994}
		D. L. Donoho, ``Statistical estimation and optimal recovery,''
		\emph{Annals of Statistics} \textbf{22} (1994), no.~1, 238--270.
		\url{https://doi.org/10.1214/aos/1176325367}.
		
		\bibitem{Traub1988}
		J. F. Traub, G. W. Wasilkowski and H. Wo\'zniakowski,
		\emph{Information-Based Complexity}, Academic Press (1988), Chapter~4.
		\url{https://www.cs.columbia.edu/~henryk/html/body_information_based_complexity.htm}.
		
		\bibitem{Kurtz1970}
		T. G. Kurtz, ``Solutions of Ordinary Differential
		Equations as Limits of Pure Jump Markov Processes,''
		\emph{J. Appl. Probab.} \textbf{7} (1970), 49--58.
		\url{https://doi.org/10.2307/3212147}.
		
		\bibitem{DarlingNorris2008}
		R. W. R. Darling and J. R. Norris, ``Differential equation approximations for Markov chains,''
		\emph{Probability Surveys} \textbf{5} (2008), 37--79.
		\url{https://doi.org/10.1214/07-PS121}.
		Preprint \url{https://arxiv.org/abs/0710.3269}.
		
		\bibitem{EthierKurtz1986}
		S. N. Ethier and T. G. Kurtz,
		\emph{Markov Processes: Characterization and Convergence}, Wiley (1986),
		Chapters 4, 6, 7 and 11. \url{https://doi.org/10.1002/9780470316658}.
		
		\bibitem{Kurtz1978}
		T. G. Kurtz, ``Strong approximation theorems
		for density dependent Markov chains,'' \emph{Stochastic Processes and their
			Applications} \textbf{6} (1978), 223--240.
		\url{https://doi.org/10.1016/0304-4149(78)90020-0}.
		
		\bibitem{Whitt2007}
		W. Whitt, ``Proofs of the martingale FCLT,''
		\emph{Probability Surveys} \textbf{4} (2007), 268--302.
		\url{https://doi.org/10.1214/07-PS122}.
		
		\bibitem{MaliziaEtAl2024}
		F. Malizia, A. Corso, L. V. Gambuzza, G. Russo, V. Latora and M. Frasca,
		``Reconstructing higher-order interactions in coupled dynamical systems,'' \emph{Nat. Commun.} \textbf{15} (2024), 5184.
		\url{https://doi.org/10.1038/s41467-024-49278-x}.
		
		\bibitem{DelabaysEtAl2025}
		R. Delabays, G. De Pasquale, F. D\"orfler,
		and Y. Zhang, ``Hypergraph reconstruction from dynamics,''
		\emph{Nature Communications} \textbf{16} (2025), 2691.
		\url{https://doi.org/10.1038/s41467-025-57664-2}.
		
		\bibitem{AlmeidaEtAl2020}
		L. Almeida, J. Bellver, M. Duprez and Y. Privat, \emph{Minimal cost-time strategies for population replacement using the IIT},
		preprint, arXiv:2004.02469 (2020). \url{https://arxiv.org/abs/2004.02469}.
		\url{https://doi.org/10.48550/arXiv.2004.02469}.
		
		\bibitem{XiongEtAl2022}
		Y. Xiong, N. Chen, X. Gao and X. Zhou, ``Sublinear regret for learning POMDPs,''
		\emph{Production and Operations Management} \textbf{31} (2022), no.~9, 3491--3504.
		\url{https://doi.org/10.1111/poms.13778}.
		Preprint \url{https://arxiv.org/abs/2107.03635}.
		
		\bibitem{Yu1997}
		B. Yu, ``Assouad, Fano, and Le Cam,'' in
		\emph{Festschrift for Lucien Le Cam}, Springer, 1997, 423--435.
		\url{https://doi.org/10.1007/978-1-4612-1880-7_29}.
		
		\bibitem{WolferWatanabe2024}
		G. Wolfer and S. Watanabe, ``Geometric aspects of data-processing of Markov chains,'' \emph{Transactions of Mathematics and Its Applications} \textbf{8} (2024), tnae001.
		\url{https://doi.org/10.1093/imatrm/tnae001}.
		
		\bibitem{PaigeTarjan1987}
		R. Paige and R. E. Tarjan, ``Three partition
		refinement algorithms,'' \emph{SIAM Journal on Computing} \textbf{16}
		(1987), 973--989. \url{https://doi.org/10.1137/0216062}.
		
		\bibitem{Canonne2022}
		C. L. Canonne, \emph{A short note on an inequality between KL and TV},
		preprint, arXiv:2202.07198 (2022), version~2 (2023).
		\url{https://arxiv.org/abs/2202.07198v2}.
		
		\bibitem{HermannKrener1977}
		R. Hermann and A. J. Krener, ``Nonlinear controllability and observability,'' \emph{IEEE Transactions on Automatic Control} \textbf{22} (1977), 728--740. \url{https://doi.org/10.1109/TAC.1977.1101601}.
		
		\bibitem{KschischangEtAl2001}
		F. R. Kschischang, B. J. Frey, and H.-A. Loeliger,
		``Factor graphs and the sum-product algorithm,'' \emph{IEEE Transactions on
			Information Theory} \textbf{47} (2001), 498--519.
		\url{https://doi.org/10.1109/18.910572}.
		
		\bibitem{WainwrightJordan2008}
		M. J. Wainwright and M. I. Jordan, ``Graphical models, exponential families, and variational inference,''
		\emph{Foundations and Trends in Machine Learning} \textbf{1} (2008), no.~1--2, 1--305.
		\url{https://doi.org/10.1561/2200000001}.
		
		\bibitem{AyiEtAl2026}
		N. Ayi, N. Pouradier Duteil, and D. Poyato, ``Mean-field limit of non-exchangeable multi-agent systems over hypergraphs with unbounded rank,''
		\emph{Journal of Nonlinear Science} \textbf{36} (2026), article~118.
		\url{https://doi.org/10.1007/s00332-026-10338-9}.
		Preprint \url{https://arxiv.org/abs/2406.04691v2}.
		
		\bibitem{KuehnXu2025}
		C. Kuehn and C. Xu, ``Vlasov equations on directed
		hypergraph measures,'' \emph{Partial Differential Equations and Applications}
		\textbf{6} (2025), article 9.
		\url{https://doi.org/10.1007/s42985-025-00313-6}.
		
		\bibitem{Doob1942}
		J. L. Doob, ``The Brownian movement and stochastic equations,''
		\emph{Annals of Mathematics} \textbf{43} (1942), no.~2, 351--369.
		\url{https://doi.org/10.2307/1968873}.
		
		\bibitem{AllmeierGast2025}
		S. Allmeier and N. Gast,
		``Accuracy of the Graphon Mean Field Approximation for Interacting
		Particle Systems,'' \emph{Stochastic Systems} \textbf{15} (2025), 273--290.
		\url{https://doi.org/10.1287/stsy.2024.0070}.
		
		\bibitem{LiRabitz1989}
		G. Li and H. Rabitz, ``A general analysis of exact lumping in chemical kinetics,''
		\emph{Chemical Engineering Science} \textbf{44} (1989), no.~6, 1413--1430.
		\url{https://doi.org/10.1016/0009-2509(89)85014-6}.
		
		\bibitem{OvchinnikovEtAl2021}
		A. Ovchinnikov, I. P\'erez Verona, G. Pogudin and M. Tribastone, ``CLUE: Exact maximal reduction of kinetic models by constrained lumping of differential equations,''
		\emph{Bioinformatics} \textbf{37} (2021), no.~12, 1732--1738.
		\url{https://doi.org/10.1093/bioinformatics/btab010}.
		Preprint \url{https://arxiv.org/abs/2004.11961}.
		Correction, \textbf{37} (2021), no.~19, 3385.
		\url{https://doi.org/10.1093/bioinformatics/btab258}.
		
		\bibitem{RozsaToth2004}
		Z. R\'ozsa and J. T\'oth, ``Exact linear lumping in abstract spaces,''
		\emph{Electronic Journal of Qualitative Theory of Differential Equations}, Proc. 7th Coll. QTDE (2004), No.~21, 1--20.
		\url{https://doi.org/10.14232/ejqtde.2003.6.21}.
		\url{https://www.math.u-szeged.hu/ejqtde/p201.pdf}.
		
		\bibitem{StewartEtAl2003}
		I. Stewart, M. Golubitsky,
		and M. Pivato, ``Symmetry groupoids and patterns of synchrony in
		coupled cell networks,'' \emph{SIAM J. Appl. Dyn. Syst.}
		\textbf{2} (2003), 609--646.
		\url{https://doi.org/10.1137/S1111111103419896}.
		
		\bibitem{BruntonEtAl2016}
		S. L. Brunton, B. W. Brunton, J. L.
		Proctor, and J. N. Kutz, ``Koopman invariant subspaces and finite
		linear representations of nonlinear dynamical systems for control,''
		\emph{PLOS ONE} \textbf{11} (2016), e0150171.
		\url{https://doi.org/10.1371/journal.pone.0150171}.
		
		\bibitem{Mollenhauer2022}
		M. Mollenhauer, \emph{On the Statistical Approximation of Conditional Expectation Operators}, doctoral dissertation, Freie Universit\"at Berlin (2022), Appendix~A.2, Theorem~A.2.3.
		\url{https://doi.org/10.17169/refubium-34182}.
		
		\bibitem{EckartYoung1936}
		C. Eckart and G. Young,
		``The approximation of one matrix by another of lower rank,''
		\emph{Psychometrika} \textbf{1} (1936), 211--218.
		\url{https://doi.org/10.1007/BF02288367}.
		
		\bibitem{Antoulas2005}
		A. C. Antoulas,
		\emph{Approximation of Large-Scale Dynamical Systems},
		SIAM (2005). \url{https://doi.org/10.1137/1.9780898718713}.
		
		\bibitem{Matousek2003}
		J. Matou\v{s}ek, \emph{Using the Borsuk--Ulam Theorem: Lectures on Topological Methods in Combinatorics and Geometry}, Springer (2003, electronic edition 2008).
		\url{https://doi.org/10.1007/978-3-540-76649-0}.
		
		\bibitem{Hatcher2002}
		A. Hatcher, \emph{Algebraic Topology}, Cambridge University Press (2002),
		Theorem~2B.3. \url{https://pi.math.cornell.edu/~hatcher/AT/ATpage.html}.
		
		\bibitem{LackerEtAl2023}
		D. Lacker, K. Ramanan and R. Wu,
		``Local weak convergence for sparse networks of interacting processes,''
		\emph{Annals of Applied Probability} \textbf{33} (2023), 843--888.
		\url{https://doi.org/10.1214/22-AAP1830}.
		
		\bibitem{Janson1988}
		S. Janson, ``Normal convergence by higher semiinvariants
		with applications to sums of dependent random variables and random graphs,''
		\emph{Annals of Probability} \textbf{16} (1988), 305--312.
		\url{https://doi.org/10.1214/aop/1176991903}.
		
		\bibitem{Penrose2008}
		M. D. Penrose, ``Existence and spatial limit theorems for lattice and continuum particle systems,''
		\emph{Probability Surveys} \textbf{5} (2008), 1--36.
		\url{https://doi.org/10.1214/07-PS112}.
		Preprint \url{https://arxiv.org/abs/math/0703072}.
		
		\bibitem{GangulyRamanan2024}
		A. Ganguly and K. Ramanan, ``Hydrodynamic limits of non-Markovian interacting particle systems on sparse graphs,''
		\emph{Electronic Journal of Probability} \textbf{29} (2024), 1--63.
		\url{https://doi.org/10.1214/24-EJP1243}.
		Preprint \url{https://arxiv.org/abs/2205.01587}.
		
		\bibitem{BricenoEtAl2026}
		R. Brice\~no, Z. Kosloff and N. Paviato, \emph{Central limit theorems for finitary factors of iid processes}, preprint, arXiv:2609.35332 (2026). \url{https://arxiv.org/abs/2609.35332}. \url{https://doi.org/10.48550/arXiv.2609.35332}.
		
		\bibitem{MacKaySepulchre1995}
		R. S. MacKay and J.-A. Sepulchre, ``Multistability in networks of weakly coupled bistable units,'' \emph{Physica D} \textbf{82} (1995), 243--254. \url{https://doi.org/10.1016/0167-2789(94)00243-J}.
		
		\bibitem{VanGennipEtAl2014}
		Y. van Gennip, N. Guillen, B. Osting, and A. L. Bertozzi, ``Mean Curvature, Threshold Dynamics, and Phase Field Theory on Finite Graphs,'' \emph{Milan Journal of Mathematics} \textbf{82} (2014), 3--65. \url{https://doi.org/10.1007/s00032-014-0216-8}.
		
		\bibitem{KearnesEtAl2018}
		K. Kearnes, P. Mayr, and N. Ru\v{s}kuc, ``Solvable quotients of subdirect products of perfect groups are nilpotent,'' \emph{Bulletin of the London Mathematical Society} \textbf{50} (2018), 1016--1026. \url{https://doi.org/10.1112/blms.12196}.
		
		\bibitem{GreenTao2012}
		B. Green and T. Tao, ``The quantitative behaviour of polynomial orbits on nilmanifolds,'' \emph{Annals of Mathematics} \textbf{175} (2012), 465--540, Section~6 (filtered cube groups). \url{https://doi.org/10.4007/annals.2012.175.2.2}. Erratum, \emph{Annals of Mathematics} \textbf{179} (2014), 1175--1183. \url{https://doi.org/10.4007/annals.2014.179.3.8}.
		
		\bibitem{CicaloEtAl2012}
		S. Cical\`o, W. A. de Graaf and M. Vaughan-Lee, ``An effective version of the Lazard correspondence,'' \emph{Journal of Algebra} \textbf{352} (2012), 430--450. \url{https://doi.org/10.1016/j.jalgebra.2011.11.031}.
		
		\bibitem{Forney2014}
		G. D. Forney, Jr., ``Codes on Graphs: Fundamentals,''
		\emph{IEEE Transactions on Information Theory} \textbf{60} (2014), no.~10, 5809--5826.
		\url{https://doi.org/10.1109/TIT.2014.2346210}.
		Preprint \url{https://arxiv.org/abs/1306.6264v2}.
		
		\bibitem{Kuca2021}
		B. Kuca, ``True complexity of polynomial progressions in finite fields,''
		\emph{Proceedings of the Edinburgh Mathematical Society} \textbf{64} (2021), 448--500.
		\url{https://doi.org/10.1017/S0013091521000262}.
		Preprint \url{https://arxiv.org/abs/2001.05220}.
		
		\bibitem{CastellanoEtAl2009}
		C. Castellano, M. A. Mu\~noz and R. Pastor-Satorras, ``Nonlinear $q$-voter model,'' \emph{Physical Review E} \textbf{80} (2009), 041129. \url{https://doi.org/10.1103/PhysRevE.80.041129}.
		
		\bibitem{NowakEtAl2021}
		B. Nowak, B. Sto\'n and K. Sznajd-Weron, ``Discontinuous phase transitions in the multi-state noisy $q$-voter model: quenched vs. annealed disorder,'' \emph{Scientific Reports} \textbf{11} (2021), 6098. \url{https://doi.org/10.1038/s41598-021-85361-9}.
		
		\bibitem{BenaimLeBoudec2011}
		M. Bena\"im and J.-Y. Le Boudec, \emph{On mean field convergence and stationary regime},
		preprint, arXiv:1111.5710 (2011). \url{https://arxiv.org/abs/1111.5710}.
		\url{https://doi.org/10.48550/arXiv.1111.5710}.
		
		\bibitem{PitmanTang2018}
		J. Pitman and W. Tang, ``Tree formulas, mean first passage times and Kemeny's constant of a Markov chain,'' \emph{Bernoulli} \textbf{24} (2018), 1942--1972. \url{https://doi.org/10.3150/16-BEJ916}.
		
		\bibitem{Rockafellar1970}
		R. T. Rockafellar, \emph{Convex Analysis}, Princeton University Press (1970).
		\url{https://doi.org/10.1515/9781400873173}.
		
		\bibitem{BorkarSundaresan2012}
		V. S. Borkar and R. Sundaresan, ``Asymptotics of the invariant measure in mean field models with jumps,'' \emph{Stochastic Systems} \textbf{2} (2012), 322--380. \url{https://doi.org/10.1287/12-SSY064}.
		
		\bibitem{EllisWang1990}
		R. S. Ellis and K. Wang, ``Limit theorems for the empirical vector of the Curie--Weiss--Potts model,'' \emph{Stochastic Processes and their Applications} \textbf{35} (1990), 59--79. \url{https://doi.org/10.1016/0304-4149(90)90122-9}.
		
		\bibitem{BovierHollander2015}
		A. Bovier and F. den Hollander, \emph{Metastability: A Potential-Theoretic
			Approach}, Springer (2015).
		\url{https://doi.org/10.1007/978-3-319-24777-9}.
		
		\bibitem{HeymannVandenEijnden2008}
		M. Heymann and E. Vanden-Eijnden, ``The geometric minimum action method: A least action principle on the space of curves,'' \emph{Comm. Pure Appl. Math.} \textbf{61} (2008), 1052--1117. \url{https://doi.org/10.1002/cpa.20238}.
		
		\bibitem{Young1993}
		H. P. Young, ``The evolution of conventions,''
		\emph{Econometrica} \textbf{61} (1993), 57--84.
		\url{https://doi.org/10.2307/2951778}.
		
		\bibitem{LocalNormalForms}
		``Local normal forms for dynamical systems,'' \emph{Encyclopedia of Mathematics},
		sections on the Poincar\'e--Dulac theorem and the smooth
		Sternberg--Chen linearization theorem.
		\url{https://encyclopediaofmath.org/wiki/Local_normal_forms_for_dynamical_systems}.
		
		\bibitem{AlgabaEtAl2021}
		A. Algaba, E. Gamero, and C. Garc\'ia, ``Orbital Hypernormal Forms,'' \emph{Symmetry} \textbf{13} (2021), 1500. \url{https://doi.org/10.3390/sym13081500}.
		
		\bibitem{Schwarz1975}
		G.~W. Schwarz, ``Smooth functions invariant under the action of a
		compact Lie group,'' \emph{Topology} \textbf{14} (1975), 63--68.
		\url{https://doi.org/10.1016/0040-9383(75)90036-1}.
		
		\bibitem{BakkerEtAl2021}
		L. Bakker, T. Fisher, and B. Hasselblatt,
		``Centralizers of hyperbolic and kinematic-expansive flows,''
		\emph{Mathematics Research Reports} \textbf{2} (2021), 21--44.
		\url{https://doi.org/10.5802/mrr.8}.
		
		\bibitem{GolubitskyStewart2017}
		M. Golubitsky and I. Stewart,
		``Coordinate Changes for Network Dynamics,''
		\emph{Dynamical Systems} \textbf{32} (2017), 80--116.
		\url{https://doi.org/10.1080/14689367.2016.1235136}.
		
		\bibitem{KrotovEtAl2016}
		D. S. Krotov, I. Yu. Mogilnykh and V. N. Potapov, ``To the theory of $q$-ary Steiner and other-type trades,''
		\emph{Discrete Mathematics} \textbf{339} (2016), 1150--1157.
		\url{https://doi.org/10.1016/j.disc.2015.11.002}.
		Preprint \url{https://arxiv.org/abs/1412.3792}.
		
		\bibitem{MouyebeBloch2026}
		M. R. Mouyebe and A. M. Bloch, \emph{Structural Visibility in Dynamical Systems on Hypergraphs: A Pattern Formation Perspective},
		preprint, arXiv:2607.00256v3 (2026). \url{https://arxiv.org/abs/2607.00256v3}.
		\url{https://doi.org/10.48550/arXiv.2607.00256}.
		
		\bibitem{IacopiniEtAl2019}
		I. Iacopini, G. Petri, A. Barrat,
		and V. Latora, ``Simplicial models of social contagion,''
		\emph{Nature Communications} \textbf{10} (2019), 2485.
		\url{https://doi.org/10.1038/s41467-019-10431-6}.
		
		\bibitem{Kuznetsov1998}
		Y. A. Kuznetsov, \emph{Elements of Applied Bifurcation Theory}, 2nd ed., Springer (1998), Chapter 5.
		\url{https://doi.org/10.1007/b98848}.
		
		\bibitem{GandhiEtAl2020}
		P. Gandhi, M. Golubitsky,
		C. Postlethwaite, I. Stewart, and Y. Wang,
		``Bifurcations on Fully Inhomogeneous Networks,''
		\emph{SIAM J. Appl. Dyn. Syst.} \textbf{19} (2020), 366--411.
		\url{https://doi.org/10.1137/18M1230736}.
		
		\bibitem{NijholtEtAl2017}
		E. Nijholt, B. Rink, and J. Sanders,
		``Center Manifolds of Coupled Cell Networks,''
		\emph{SIAM J. Math. Anal.} \textbf{49} (2017), 4117--4148.
		\url{https://doi.org/10.1137/16M106861X}.
		
		\bibitem{AguiarEtAl2023}
		M. Aguiar, C. Bick, and A. Dias,
		``Network dynamics with higher-order interactions: coupled cell hypernetworks for identical cells and synchrony,''
		\emph{Nonlinearity} \textbf{36} (2023), 4641--4673.
		\url{https://doi.org/10.1088/1361-6544/ace39f}.
		
		\bibitem{VonDerGrachtEtAl2023}
		S. von der Gracht, E. Nijholt, and B. Rink,
		``Hypernetworks: Cluster Synchronization Is a Higher-Order Effect,''
		\emph{SIAM J. Appl. Math.} \textbf{83} (2023), 2329--2353.
		\url{https://doi.org/10.1137/23M1561075}.
		
		\bibitem{ArjevaniField2022}
		Y. Arjevani and M. Field, ``Equivariant bifurcation, quadratic equivariants, and symmetry breaking for the standard representation of $S_k$,''
		\emph{Nonlinearity} \textbf{35} (2022), 2809--2857.
		\url{https://doi.org/10.1088/1361-6544/ac619f}.
		Preprint \url{https://arxiv.org/abs/2107.02422}.
		
		\bibitem{Fan1949}
		K. Fan, ``On a theorem of Weyl concerning eigenvalues of linear
		transformations I,'' \emph{Proceedings of the National Academy of Sciences}
		\textbf{35} (1949), 652--655. \url{https://doi.org/10.1073/pnas.35.11.652}.
		
		\bibitem{HaragusIooss2011}
		M. Haragus and G. Iooss, \emph{Local Bifurcations, Center Manifolds, and
			Normal Forms in Infinite-Dimensional Dynamical Systems}, Springer (2011).
		\url{https://doi.org/10.1007/978-0-85729-112-7}.
		
		\bibitem{Sontag1998}
		E. D. Sontag, \emph{Mathematical Control Theory: Deterministic Finite
			Dimensional Systems}, 2nd ed., Springer (1998).
		\url{https://doi.org/10.1007/978-1-4612-0577-7}.
		
		\bibitem{PetekRomanovski2026}
		T. Petek and V. G. Romanovski, ``On computations of Poincar\'e--Dulac normal forms,''
		\emph{Journal of Differential Equations} \textbf{452} (2026), 113781.
		\url{https://doi.org/10.1016/j.jde.2025.113781}.
		
		\bibitem{FriedliVelenik2017}
		S. Friedli and Y. Velenik, ``The Curie--Weiss model,'' in \emph{Statistical Mechanics of Lattice Systems: A Concrete Mathematical Introduction}, Cambridge University Press (2017), Chapter~2, pp.~60--81. \url{https://doi.org/10.1017/9781316882603.003}.
		
		\bibitem{Danskin1966}
		J. M. Danskin, ``The theory of max-min, with applications,''
		\emph{SIAM Journal on Applied Mathematics} \textbf{14} (1966), no.~4, 641--664.
		\url{https://doi.org/10.1137/0114053}.
		
		\bibitem{EllisNewman1978}
		R. S. Ellis and C. M. Newman,
		``Limit theorems for sums of dependent random variables occurring in
		statistical mechanics,'' \emph{Z. Wahrscheinlichkeitstheorie verw. Gebiete}
		\textbf{44} (1978), 117--139. \url{https://doi.org/10.1007/BF00533049}.
		
		\bibitem{EichelsbacherLowe2010}
		P. Eichelsbacher and M. L\"owe, ``Stein's method for dependent random variables occurring in statistical mechanics,''
		\emph{Electronic Journal of Probability} \textbf{15} (2010), no.~30, 962--988.
		\url{https://doi.org/10.1214/EJP.v15-777}.
		Preprint \url{https://arxiv.org/abs/0908.1909v1}.
		
		\bibitem{Aldous1978}
		D. Aldous, ``Stopping times and tightness,'' \emph{Annals of Probability}
		\textbf{6} (1978), 335--340. \url{https://doi.org/10.1214/aop/1176995579}.
		
		\bibitem{BovierEtAl2001}
		A. Bovier, M. Eckhoff, V. Gayrard and M. Klein, ``Metastability in stochastic dynamics of disordered mean-field models,''
		\emph{Probability Theory and Related Fields} \textbf{119} (2001), 99--161.
		\url{https://doi.org/10.1007/PL00012740}.
		Preprint \url{https://arxiv.org/abs/cond-mat/9811331}.
		
		\bibitem{DommersEtAl2016}
		S. Dommers, C. Giardin\`a, C. Giberti, R. van der Hofstad and M. L. Prioriello, ``Ising critical behavior of inhomogeneous Curie--Weiss models and annealed random graphs,''
		\emph{Communications in Mathematical Physics} \textbf{348} (2016), no.~1, 221--263.
		\url{https://doi.org/10.1007/s00220-016-2752-2}.
		Preprint \url{https://arxiv.org/abs/1509.07327}.
		
		\bibitem{LouEtAl2007}
		J. Lou, A. W. Sandvik and L. Balents,
		``Emergence of $\mathrm{U}(1)$ symmetry in the 3D $XY$ model with
		$Z_q$ anisotropy,'' \emph{Phys. Rev. Lett.} \textbf{99} (2007), 207203.
		\url{https://doi.org/10.1103/PhysRevLett.99.207203}.
		
		\bibitem{DaiPraTovazzi2019}
		P. Dai Pra and D. Tovazzi, ``The dynamics of critical fluctuations in asymmetric Curie--Weiss models,''
		\emph{Stochastic Processes and their Applications} \textbf{129} (2019), 1060--1095.
		\url{https://doi.org/10.1016/j.spa.2018.04.005}.
		Preprint \url{https://arxiv.org/abs/1703.07572}.
		
		\bibitem{ColletDaiPra2012}
		F. Collet and P. Dai Pra, ``The role of disorder in the dynamics of critical fluctuations of mean field models,''
		\emph{Electronic Journal of Probability} \textbf{17} (2012), no.~26, 1--40.
		\url{https://doi.org/10.1214/EJP.v17-1896}.
		Preprint \url{https://arxiv.org/abs/1111.3587}.
		
		\bibitem{CosteniucEtAl2007}
		M. Costeniuc, R. S. Ellis and P. T.-H. Otto, ``Multiple critical behavior of probabilistic limit theorems in the neighborhood of a tricritical point,''
		\emph{Journal of Statistical Physics} \textbf{127} (2007), 495--552.
		\url{https://doi.org/10.1007/s10955-007-9290-4}.
		Preprint \url{https://arxiv.org/abs/cond-mat/0609469}.
		
		\bibitem{LyonsZheng1988}
		T. J. Lyons and W. Zheng, ``A crossing estimate for the canonical process
		on a Dirichlet space and a tightness result,'' \emph{Ast\'erisque}
		\textbf{157--158} (1988), 249--271.
		\url{https://www.numdam.org/item/AST_1988__157-158__249_0.pdf}.
		
		\bibitem{Katzenberger1991}
		G. S. Katzenberger, ``Solutions of a stochastic differential equation forced onto a manifold by a large drift,''
		\emph{Annals of Probability} \textbf{19} (1991), 1587--1628.
		\url{https://doi.org/10.1214/aop/1176990225}.
		
		\bibitem{FreidlinWentzell1993}
		M. I. Freidlin and A. D. Wentzell, ``Diffusion processes on graphs and the averaging principle,''
		\emph{Annals of Probability} \textbf{21} (1993), 2215--2245.
		\url{https://doi.org/10.1214/aop/1176989018}.
		
		\bibitem{Kruk2007}
		L. Kruk, J. Lehoczky, K. Ramanan and S. Shreve,
		``An explicit formula for the Skorokhod map on $[0,a]$,''
		\emph{Annals of Probability} \textbf{35} (2007), 1740--1768.
		\url{https://doi.org/10.1214/009117906000000890}.
		
		\bibitem{BaiesiEtAl2009}
		M. Baiesi, C. Maes and B. Wynants,
		``Nonequilibrium linear response for Markov dynamics, I: Jump processes
		and overdamped diffusions,'' \emph{Journal of Statistical Physics}
		\textbf{137} (2009), 1094--1116.
		\url{https://doi.org/10.1007/s10955-009-9852-8}.
		
		\bibitem{WangRathinam2016}
		T. Wang and M. Rathinam, ``Efficiency of the Girsanov transformation approach for parametric sensitivity analysis of stochastic chemical kinetics,''
		\emph{SIAM/ASA Journal on Uncertainty Quantification} \textbf{4} (2016), 1288--1322.
		\url{https://doi.org/10.1137/140998111}.
		Preprint \url{https://arxiv.org/abs/1412.1005}.
		
		\bibitem{Esposito2012}
		M. Esposito, ``Stochastic thermodynamics under coarse graining,''
		\emph{Physical Review E} \textbf{85} (2012), 041125.
		\url{https://doi.org/10.1103/PhysRevE.85.041125}.
		Erratum, \textbf{86} (2012), 049904.
		\url{https://doi.org/10.1103/PhysRevE.86.049904}.
		Preprint \url{https://arxiv.org/abs/1112.5410}, Eqs.~(71)--(77).
		
		\bibitem{LebowitzSpohn1999}
		J. L. Lebowitz and H. Spohn,
		``A Gallavotti--Cohen-type symmetry in the large deviation functional
		for stochastic dynamics,'' \emph{Journal of Statistical Physics}
		\textbf{95} (1999), 333--365.
		\url{https://doi.org/10.1023/A:1004589714161}.
		
		\bibitem{FalascoEsposito2025}
		G. Falasco and M. Esposito,
		``Macroscopic stochastic thermodynamics,'' \emph{Reviews of Modern Physics}
		\textbf{97} (2025), 015002.
		\url{https://doi.org/10.1103/RevModPhys.97.015002}.
		
		\bibitem{CoverThomas2006}
		T. M. Cover and J. A. Thomas, \emph{Elements of Information
			Theory}, 2nd ed., Wiley (2006). \url{https://doi.org/10.1002/047174882X}.
		
		\bibitem{Funaki2018}
		T. Funaki, ``Hydrodynamic Limit for Exclusion Processes,''
		\emph{Communications in Mathematics and Statistics} \textbf{6} (2018), 417--480.
		\url{https://doi.org/10.1007/s40304-018-0161-x}.
		
		\bibitem{GoncalvesEtAl2009}
		P. Gon\c{c}alves, C. Landim, and C. Toninelli,
		``Hydrodynamic limit for a particle system with degenerate rates,''
		\emph{Annales de l'Institut Henri Poincar\'e, Probabilit\'es et Statistiques}
		\textbf{45} (2009), 887--909.
		\url{https://doi.org/10.1214/09-AIHP210}.
		
		\bibitem{Nahum2024}
		G. S. Nahum, \emph{A gradient model for the Bernstein polynomial basis},
		preprint, arXiv:2411.15954 (2024). \url{https://arxiv.org/abs/2411.15954}.
		\url{https://doi.org/10.48550/arXiv.2411.15954}.
		
		\bibitem{Nahum2025}
		G. S. Nahum, \emph{Continuously parametrised porous media model and scaling limits of kinetically constrained models},
		preprint, arXiv:2504.12524 (2025). \url{https://arxiv.org/abs/2504.12524}.
		\url{https://doi.org/10.48550/arXiv.2504.12524}.
		
		\bibitem{KipnisVaradhan1986}
		C. Kipnis and S. R. S. Varadhan, ``Central limit theorem for additive
		functionals of reversible Markov processes and applications to simple
		exclusions,'' \emph{Communications in Mathematical Physics} \textbf{104}
		(1986), 1--19. \url{https://doi.org/10.1007/BF01210789}.
		
		\bibitem{BertiniEtAl2013}
		L. Bertini, A. Faggionato and D. Gabrielli, ``Large deviation principles for nongradient weakly asymmetric stochastic lattice gases,''
		\emph{Annals of Applied Probability} \textbf{23} (2013), 1--65.
		\url{https://doi.org/10.1214/11-AAP805}.
		Preprint \url{https://arxiv.org/abs/1011.1082}.
		
		\bibitem{DorflerBullo2014}
		F. D\"orfler and F. Bullo,
		``Synchronization in complex networks of phase oscillators: A survey,''
		\emph{Automatica} \textbf{50} (2014), 1539--1564.
		\url{https://doi.org/10.1016/j.automatica.2014.04.012}.
		
		\bibitem{SkardalArenas2019}
		P. S. Skardal and A. Arenas,
		``Abrupt desynchronization and extensive multistability in globally
		coupled oscillator simplexes,'' \emph{Physical Review Letters}
		\textbf{122} (2019), 248301.
		\url{https://doi.org/10.1103/PhysRevLett.122.248301}.
		
		\bibitem{GastEtAl2012}
		N. Gast, B. Gaujal and J.-Y. Le Boudec, ``Mean field for Markov decision processes: from discrete to continuous optimization,''
		\emph{IEEE Transactions on Automatic Control} \textbf{57} (2012), no.~9, 2266--2280.
		\url{https://doi.org/10.1109/TAC.2012.2186176}.
		Preprint \url{https://arxiv.org/abs/1004.2342}.
		
		\bibitem{BianconiDorogovtsev2024}
		G. Bianconi and S. N. Dorogovtsev,
		``Nature of hypergraph $k$-core percolation problems,''
		\emph{Physical Review E} \textbf{109} (2024), 014307.
		\url{https://doi.org/10.1103/PhysRevE.109.014307}.
		
		\bibitem{AngluinChen2006}
		D. Angluin and J. Chen,
		``Learning a hidden hypergraph,'' \emph{Journal of Machine Learning Research}
		\textbf{7} (2006), 2215--2236.
		\url{https://www.jmlr.org/papers/v7/angluin06a.html}.
		
		\bibitem{BurgarthEtAl2013}
		D. Burgarth, D. D'Alessandro, L. Hogben,
		S. Severini, and M. Young, ``Zero forcing, linear and quantum
		controllability for systems evolving on networks,'' \emph{IEEE Transactions
			on Automatic Control} \textbf{58} (2013), 2349--2354.
		\url{https://doi.org/10.1109/TAC.2013.2250075}.
		
		\bibitem{Faggionato2024}
		A. Faggionato, ``Graphical constructions of simple
		exclusion processes with applications to random environments,''
		\emph{ALEA, Latin American Journal of Probability and Mathematical
			Statistics} \textbf{21} (2024), 1949--1983.
		\url{https://doi.org/10.30757/ALEA.v21-74}.
		
		\bibitem{Boucheron2013}
		S. Boucheron, G. Lugosi and P. Massart, \emph{Concentration Inequalities:
			A Nonasymptotic Theory of Independence}, Oxford University Press (2013).
		\url{https://doi.org/10.1093/acprof:oso/9780199535255.001.0001}.
		
		\bibitem{Hoeffding1963}
		W. Hoeffding, ``Probability inequalities for sums
		of bounded random variables,'' \emph{Journal of the American Statistical
			Association} \textbf{58} (1963), 13--30.
		\url{https://doi.org/10.1080/01621459.1963.10500830}.
		
		\bibitem{ODonnell2014}
		R. O'Donnell, \emph{Analysis of Boolean Functions}, Cambridge University Press (2014).
		\url{https://doi.org/10.1017/CBO9781139814782}.
		Updated edition \url{https://arxiv.org/abs/2105.10386}.
		
		\bibitem{KieferWolfowitz1960}
		J. Kiefer and J. Wolfowitz,
		``The equivalence of two extremum problems,'' \emph{Canadian Journal
			of Mathematics} \textbf{12} (1960), 363--366.
		\url{https://doi.org/10.4153/CJM-1960-030-4}.
		
		\bibitem{Elfving1952}
		G. Elfving, ``Optimum allocation in linear regression theory,''
		\emph{Annals of Mathematical Statistics} \textbf{23} (1952), 255--262.
		\url{https://doi.org/10.1214/aoms/1177729442}.
		
		\bibitem{Kiefer1974}
		J. Kiefer, ``General equivalence theory for optimum designs (approximate theory),''
		\emph{Annals of Statistics} \textbf{2} (1974), 849--879.
		\url{https://doi.org/10.1214/aos/1176342810}.
		
		\bibitem{Gottlieb1966}
		D. H. Gottlieb, ``A certain class of incidence
		matrices,'' \emph{Proceedings of the American Mathematical Society}
		\textbf{17} (1966), 1233--1237. \url{https://doi.org/10.1090/S0002-9939-1966-0204305-9}.
		
		\bibitem{AbbasiYadkoriEtAl2011}
		Y. Abbasi-Yadkori, D. P\'al, and C. Szepesv\'ari, \emph{Online least squares estimation with self-normalized processes: an application to bandit problems},
		preprint, arXiv:1102.2670 (2011). \url{https://arxiv.org/abs/1102.2670}.
		\url{https://doi.org/10.48550/arXiv.1102.2670}.
		
		\bibitem{Puterman1994}
		M. L. Puterman, \emph{Markov Decision Processes: Discrete Stochastic
			Dynamic Programming}, Wiley (1994), Chapter~8, ``Average Reward and
		Related Criteria,'' pp.~331--440.
		\url{https://doi.org/10.1002/9780470316887.ch8}.
		
		\bibitem{Louis1982}
		T. A. Louis, ``Finding the observed information
		matrix when using the EM algorithm,'' \emph{Journal of the Royal
			Statistical Society, Series B} \textbf{44} (1982), 226--233.
		\url{https://doi.org/10.1111/j.2517-6161.1982.tb01203.x}.
		
		\bibitem{DoucEtAl2009}
		R. Douc, E. Moulines and Y. Ritov, ``Forgetting of
		the initial condition for the filter in general state-space hidden
		Markov chain: a coupling approach,'' \emph{Electronic Journal of
			Probability} \textbf{14} (2009), 27--49.
		\url{https://doi.org/10.1214/EJP.v14-593}.
		
		\bibitem{Ramesh1995}
		N. I. Ramesh, ``Statistical analysis on
		Markov-modulated Poisson processes,'' \emph{Environmetrics} \textbf{6}
		(1995), 165--179. \url{https://doi.org/10.1002/env.3170060207}.
		
		\bibitem{NemhauserEtAl1978}
		G. L. Nemhauser, L. A. Wolsey and M. L. Fisher,
		``An analysis of approximations for maximizing submodular set
		functions---I,'' \emph{Mathematical Programming} \textbf{14} (1978),
		265--294. \url{https://doi.org/10.1007/bf01588971}.
		
		\bibitem{RamirezCoboEtAl2010}
		P. Ram\'irez-Cobo, R. E. Lillo and M. P. Wiper,
		``Nonidentifiability of the two-state Markovian arrival process,''
		\emph{Journal of Applied Probability} \textbf{47} (2010), 630--649.
		\url{https://doi.org/10.1239/jap/1285335400}.
	\end{thebibliography}
\end{document}